\documentclass[a4paper,11pt,notitlepage]{report}
\usepackage[utf8]{inputenc}
\usepackage[T1]{fontenc}
\usepackage{lmodern}
\usepackage[english]{babel}
\usepackage{amsmath,amssymb,amsthm}
\usepackage{mathtools}
\usepackage{booktabs}
\usepackage{array}
\usepackage{float}
\usepackage{tikz}
\usetikzlibrary{arrows.meta}
\usetikzlibrary{external}
\usepackage{enumitem}
\usepackage[a4paper,margin=2.5cm]{geometry}
\usepackage{hyperref}
\hypersetup{colorlinks=true, allcolors=blue}
\usepackage{csquotes}
\usepackage[numbers,sort]{natbib}

\usepackage{fancyhdr}
\usepackage{parskip}
\usepackage{placeins}
\usepackage{etoc}%
\counterwithout{figure}{chapter}
\counterwithout{table}{chapter}
\counterwithout{equation}{chapter}
\newcommand{\chaptertoc}{%
  \etocsettocstyle{\noindent\rule{\linewidth}{0.4pt}\par\smallskip\noindent\textbf{Contents of this chapter}\par\smallskip}{\noindent\rule{\linewidth}{0.4pt}\par\bigskip}%
  \etocsetnexttocdepth{section}\localtableofcontents}
\fancypagestyle{plain}{\fancyhf{}\fancyfoot[C]{\thepage}}
\newtheoremstyle{thmsp}{12pt plus 4pt minus 2pt}{12pt plus 4pt minus 2pt}{\itshape}{}{\bfseries}{.}{.5em}{}
\newtheoremstyle{defsp}{12pt plus 4pt minus 2pt}{12pt plus 4pt minus 2pt}{\normalfont}{}{\bfseries}{.}{.5em}{}
\newtheoremstyle{remsp}{12pt plus 4pt minus 2pt}{12pt plus 4pt minus 2pt}{\normalfont}{}{\itshape}{.}{.5em}{}
\theoremstyle{thmsp}
\newtheorem{theorem}{Theorem}[chapter]
\newtheorem{proposition}[theorem]{Proposition}
\newtheorem{lemma}[theorem]{Lemma}
\newtheorem{corollary}[theorem]{Corollary}
\theoremstyle{defsp}
\newtheorem{definition}[theorem]{Definition}
\newtheorem{question}[theorem]{Question}

\theoremstyle{remsp}
\newtheorem{remark}[theorem]{Remark}

\newcommand{\stH}{\textup{[H]}}
\newcommand{\stV}{\textup{[V]}}
\newcommand{\stX}{\textup{[X]}}
\newcommand{\stO}{\textup{[O]}}

\newcommand{\at}{a_t}
\newcommand{\cT}{\mathcal{T}}
\newcommand{\cH}{\mathcal{H}}
\newcommand{\cK}{\mathcal{K}}
\newcommand{\cR}{\mathcal{R}}
\newcommand{\cC}{\mathcal{C}}
\newcommand{\clog}[1]{\lceil\log_2 #1\rceil}
\DeclareMathOperator{\dist}{dist}

\newcommand{\kingboard}[4]{%
  \begin{tikzpicture}[scale=#2]
    \foreach \i in {0,...,\numexpr#1-1\relax}{
      \foreach \j in {0,...,\numexpr#1-1\relax}{
        \draw[gray!60] (\j,\i) rectangle (\j+1,\i+1);
      }
    }
    \foreach \i/\j/\cc/\lab in {#3}{
      \fill[\cc] (\j+0.06,\i+0.06) rectangle (\j+0.94,\i+0.94);
      \node at (\j+0.5,\i+0.5) {\lab};
    }
    #4
  \end{tikzpicture}%
}
\newcommand{\kingrect}[4]{%
  \begin{tikzpicture}[scale=#3]
    \foreach \i in {0,...,\numexpr#1-1\relax}{
      \foreach \j in {0,...,\numexpr#2-1\relax}{
        \draw[gray!60] (\j,\i) rectangle (\j+1,\i+1);
      }
    }
    \foreach \i/\j/\cc/\lab in {#4}{
      \fill[\cc] (\j+0.06,\i+0.06) rectangle (\j+0.94,\i+0.94);
      \node at (\j+0.5,\i+0.5) {\lab};
    }
  \end{tikzpicture}%
}

\title{How many stacks?\\ Total acquisition on five planar lattices}
\author{Hervé Hocquard\\[1mm]
\small Univ. Bordeaux, CNRS, Bordeaux INP, LaBRI, UMR 5800, F-33400 Talence, France\\
\small \texttt{herve.hocquard@u-bordeaux.fr}}
\date{}

\begin{document}
\maketitle

\begin{abstract}\noindent
In the total acquisition game on a graph $G$, every vertex initially carries one token, and the whole stack of a vertex may be moved onto an adjacent non-empty vertex whose stack is at least as high. The total acquisition number $\at(G)$ is the minimum number of non-empty vertices at the end of the game. We study this game on five lattices: the three regular tilings of the plane, that is, the triangular grid (maximum degree $3$), the square grid ($4$) and the hexagonal grid ($6$), the king grid of the chessboard ($8$), and the Cairo tiling by pentagons, which fills the gap of the degree $5$. For each of them we determine the largest stack $M$ that can be built, and compare it with the bound $2^\Delta$ given by the doubling lemma: $M=8$, $16$, $32$, $66$ and $24$ respectively. So the degree $5$ is where the bound $2^\Delta$ ceases to be attained; the two other Archimedean lattices of degree $5$ give the same value $24$. A uniform \emph{crown budget} explains why $M=2^\Delta$ for $\Delta\le 4$ and why $M$ falls far below $2^\Delta$ for $\Delta\ge6$. Viewing a final stack through its \emph{footprint}, the set of vertices its tokens come from, turns the game into a tiling problem. On the triangular grid $\cT_n$ we obtain the complete list of the $19$ constructible footprints, by hand, and we prove that the boundary costs exactly $n/8$ plus a constant: $\at(\cT_n)\ge\lceil(n^2+n+18)/8\rceil$ for $n\ge12$, by hand, and $\lceil(n^2+n+28)/8\rceil\le\at(\cT_n)\le\lceil(n^2+n+36)/8\rceil$ for all $n\ge30$, so that $\at(\cT_n)$ is known up to one stack for every $n$; the right-hand side is the exact value for $n\equiv3$ or $4\pmod8$, $n\ge91$, and the exact values are given for $n\le16$. On the square grid we give tiling-and-recursion proofs for all rectangles $m\times n$, and on the king grid we prove that $\cK_n$ can be gathered into a single stack if and only if $n\le 8$, and that the volume bound is exact on all large boards: $\at(\cK_{a,b})=\lceil ab/66\rceil$ for all $a,b\ge132$. On the hexagonal grid we determine the value for all hexagons: $\at(\cH_n)=\lceil(3n^2-3n+1)/32\rceil$ for every $n\ne5$, and $\at(\cH_5)=3$; the volume bound is also attained on all parallelograms with both sides at least $11$. On the Cairo tiling the value is determined on all boards and on all tori with even sides at least $4$; it is $\lceil ab/24\rceil$ for all $a,b\ge9$, with four exceptions. Finally, on the toroidal versions of the four other lattices, where there is no boundary, we show that the volume bound is attained on all square and hexagonal tori of width at least $4$, on all triangular tori and on all king tori with both sides at least $132$, we determine the largest stack on all king tori and the values for widths at most $6$, and we show that tori of width $3$ have densities $1/15$ (square) and $1/21$ (hexagonal and king), proved by hand. Throughout, every statement is marked according to whether it is proved by hand (constructions being checkable on a figure), certified by a short computer-verifiable certificate, or obtained by exhaustive computation.
\end{abstract}

\clearpage
\tableofcontents

\chapter{Introduction}\label{sec:intro}
\chaptertoc

\section{The game}

Let $G$ be a finite simple graph. Each vertex of $G$ carries one token. A \emph{move} takes the whole stack of tokens of a vertex $u$ and puts it on an adjacent vertex $v$, provided that $v$ is non-empty and carries at least as many tokens as $u$; we call this condition the \emph{golden rule}. The game ends when no move is possible, and $\at(G)$, the \emph{total acquisition number} of $G$, is the minimum number of non-empty vertices at the end of a game. The dual question is to determine the largest stack $M(G)$ that can be built on $G$.

The game was introduced by \citet{lampert1995acquisition}, who proved in particular that a stack can only double at each step, and that $\at(G)\le\lfloor(n+1)/3\rfloor$ for every connected graph $G$ on $n$ vertices; the graphs attaining this bound were characterized by \citet{lesaulnier2013extremal}, and \citet{slater2008some} proved that deciding whether $\at(G)=1$ is NP-complete. \citet{lesaulnier2013total} studied trees, and \citet{macdonald2014total} (MWW in what follows) studied grids $P_m\square P_n$, where they determined $\at$ exactly except for some rectangles of width $5$. Random graphs \citep{bal2016total}, random geometric graphs \citep{infeld2017total} and the randomly weighted path \citep{godbole2017total} have also been studied, as well as several variants: a competitive version \citep{slater2004competitive}, fractional acquisition \citep{wenger2014fractional}, unit acquisition \citep{johnson2019unit}, and weighted total acquisition, whose complexity was studied by \citet{bagan2021weighted}. The problem was met independently, in the setting of mathematical outreach (Maths à Modeler), on square boards with tokens; this led to a didactic study of square and rectangular boards \citep{daho2026aa}, to classroom activities \citep{daho2026b}, and to articles on the hexagonal grid \citep{daho2026c} and on the triangular grid \citep{daho2026tri}. The present paper collects the mathematical side of this work, with complete proofs, and goes beyond those texts.

\paragraph{Origin.} The problem was presented to the author around 2016 by Paul Dorbec and Claire Perrot (née Pennarun), as a workshop of the Maths à Modeler project, within its Bordeaux branch, the first one created. The author tested it for two years in middle schools (\emph{collèges}), then, in spring 2018, with a \emph{première S} class (students aged 16--17) of a high school in Blanquefort, in two consecutive one-hour lessons, and he presented it at the Maths à Modeler days on 29 June 2018. Preparing these sessions required a substantial amount of mathematical work, carried out with the PhD students and interns of the time, notably Dimitri Lajou, Théo Pierron, Rohan Fossé, Paul Ouvrard, Alexandre Blanché, Tobias Castanet, Jason Schoeters and Antonin Lentz. The author wrote these results up after that meeting, in November--December 2018, in a working document entitled \emph{Empilement avec jetons}. The group worked without knowing the earlier literature. Only later, after a talk on the complexity of weighted total acquisition, from the work of \citet{bagan2021weighted}, at the Journées Graphes et Algorithmes in Brussels (13--15 November 2019), did the author find the papers of Lampert and Slater and of MWW. Some of their results had been rediscovered independently, with a rather different approach based on tilings. The author returned to the problem in 2025, after some six years away from it, at the urging of Mickael Da Ronch, which led to the joint articles cited above. In a separate work, the author determined the $5\times n$ strips, disproving Conjecture~12 of MWW \citep{hh5xn}. The present paper gathers all these results.

\section{Five lattices}

\begin{figure}[H]
\centering
\setlength{\tabcolsep}{4pt}\begin{tabular}{ccccc}
\begin{tikzpicture}
\filldraw[fill=white,draw=black!60] (-0.300,-0.520)--(0.300,-0.520)--(0.000,0.000)--cycle;
\filldraw[fill=white,draw=black!60] (-0.600,-1.039)--(0.000,-1.039)--(-0.300,-0.520)--cycle;
\filldraw[fill=white,draw=black!60] (-0.300,-0.520)--(0.300,-0.520)--(0.000,-1.039)--cycle;
\filldraw[fill=white,draw=black!60] (0.000,-1.039)--(0.600,-1.039)--(0.300,-0.520)--cycle;
\filldraw[fill=white,draw=black!60] (-0.900,-1.559)--(-0.300,-1.559)--(-0.600,-1.039)--cycle;
\filldraw[fill=white,draw=black!60] (-0.600,-1.039)--(0.000,-1.039)--(-0.300,-1.559)--cycle;
\filldraw[fill=orange!45,draw=black!60] (-0.300,-1.559)--(0.300,-1.559)--(0.000,-1.039)--cycle;
\filldraw[fill=white,draw=black!60] (0.000,-1.039)--(0.600,-1.039)--(0.300,-1.559)--cycle;
\filldraw[fill=white,draw=black!60] (0.300,-1.559)--(0.900,-1.559)--(0.600,-1.039)--cycle;
\filldraw[fill=white,draw=black!60] (-1.200,-2.078)--(-0.600,-2.078)--(-0.900,-1.559)--cycle;
\filldraw[fill=white,draw=black!60] (-0.900,-1.559)--(-0.300,-1.559)--(-0.600,-2.078)--cycle;
\filldraw[fill=orange!45,draw=black!60] (-0.600,-2.078)--(0.000,-2.078)--(-0.300,-1.559)--cycle;
\filldraw[fill=red!50,draw=black!60] (-0.300,-1.559)--(0.300,-1.559)--(0.000,-2.078)--cycle;
\filldraw[fill=orange!45,draw=black!60] (0.000,-2.078)--(0.600,-2.078)--(0.300,-1.559)--cycle;
\filldraw[fill=white,draw=black!60] (0.300,-1.559)--(0.900,-1.559)--(0.600,-2.078)--cycle;
\filldraw[fill=white,draw=black!60] (0.600,-2.078)--(1.200,-2.078)--(0.900,-1.559)--cycle;
\filldraw[fill=white,draw=black!60] (-1.500,-2.598)--(-0.900,-2.598)--(-1.200,-2.078)--cycle;
\filldraw[fill=white,draw=black!60] (-1.200,-2.078)--(-0.600,-2.078)--(-0.900,-2.598)--cycle;
\filldraw[fill=white,draw=black!60] (-0.900,-2.598)--(-0.300,-2.598)--(-0.600,-2.078)--cycle;
\filldraw[fill=white,draw=black!60] (-0.600,-2.078)--(0.000,-2.078)--(-0.300,-2.598)--cycle;
\filldraw[fill=white,draw=black!60] (-0.300,-2.598)--(0.300,-2.598)--(0.000,-2.078)--cycle;
\filldraw[fill=white,draw=black!60] (0.000,-2.078)--(0.600,-2.078)--(0.300,-2.598)--cycle;
\filldraw[fill=white,draw=black!60] (0.300,-2.598)--(0.900,-2.598)--(0.600,-2.078)--cycle;
\filldraw[fill=white,draw=black!60] (0.600,-2.078)--(1.200,-2.078)--(0.900,-2.598)--cycle;
\filldraw[fill=white,draw=black!60] (0.900,-2.598)--(1.500,-2.598)--(1.200,-2.078)--cycle;
\end{tikzpicture} &
\begin{tikzpicture}[scale=0.42,>={Stealth[length=1.5mm,width=1.4mm]}]
\draw[gray!60] (0,0) grid (5,5);
\fill[red!50] (2.05,2.05) rectangle (2.95,2.95);
\fill[orange!45] (1.05,2.05) rectangle (1.95,2.95);
\fill[orange!45] (3.05,2.05) rectangle (3.95,2.95);
\fill[orange!45] (2.05,1.05) rectangle (2.95,1.95);
\fill[orange!45] (2.05,3.05) rectangle (2.95,3.95);
\node at (0.5,4.5) {$2$}; \node at (1.5,4.5) {$3$};
\draw[->,line width=0.9pt,green!50!black] (0.3,5.35) -- (1.7,5.35);
\draw[->,line width=0.9pt,red] (1.7,6.05) -- (0.3,6.05);
\draw[red,line width=0.9pt] (1.02,5.87) -- (1.32,6.23) (1.02,6.23) -- (1.32,5.87);
\end{tikzpicture} &
\input{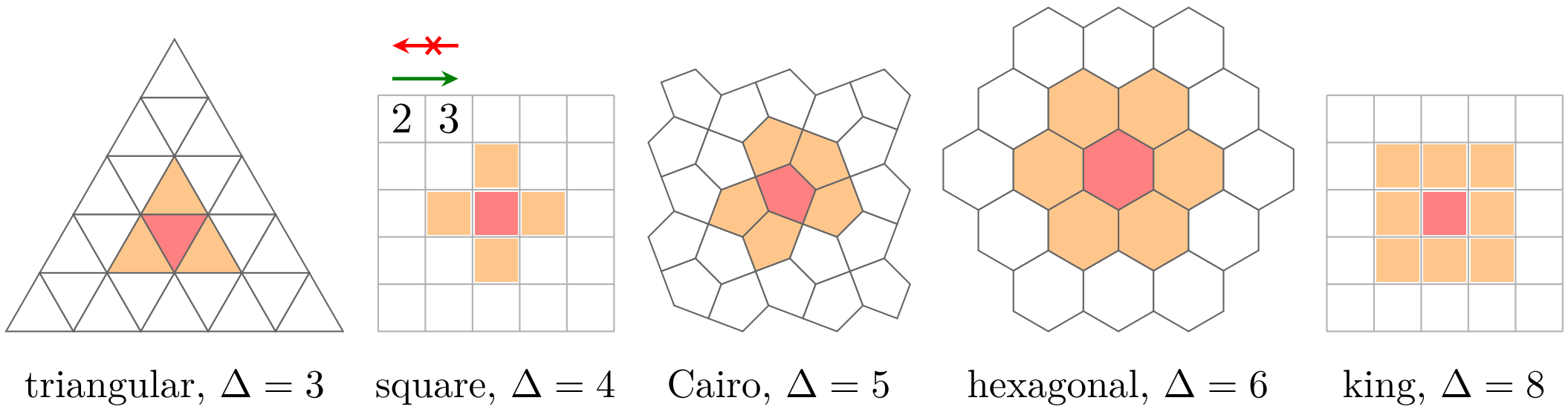} &
\begin{tikzpicture}
\filldraw[fill=white,draw=black!60] (-0.312,-0.900)--(-0.624,-0.720)--(-0.935,-0.900)--(-0.935,-1.260)--(-0.624,-1.440)--(-0.312,-1.260)--cycle;
\filldraw[fill=white,draw=black!60] (-0.624,-0.360)--(-0.935,-0.180)--(-1.247,-0.360)--(-1.247,-0.720)--(-0.935,-0.900)--(-0.624,-0.720)--cycle;
\filldraw[fill=white,draw=black!60] (-0.935,0.180)--(-1.247,0.360)--(-1.559,0.180)--(-1.559,-0.180)--(-1.247,-0.360)--(-0.935,-0.180)--cycle;
\filldraw[fill=white,draw=black!60] (0.312,-0.900)--(0.000,-0.720)--(-0.312,-0.900)--(-0.312,-1.260)--(-0.000,-1.440)--(0.312,-1.260)--cycle;
\filldraw[fill=orange!45,draw=black!60] (0.000,-0.360)--(-0.312,-0.180)--(-0.624,-0.360)--(-0.624,-0.720)--(-0.312,-0.900)--(-0.000,-0.720)--cycle;
\filldraw[fill=orange!45,draw=black!60] (-0.312,0.180)--(-0.624,0.360)--(-0.935,0.180)--(-0.935,-0.180)--(-0.624,-0.360)--(-0.312,-0.180)--cycle;
\filldraw[fill=white,draw=black!60] (-0.624,0.720)--(-0.935,0.900)--(-1.247,0.720)--(-1.247,0.360)--(-0.935,0.180)--(-0.624,0.360)--cycle;
\filldraw[fill=white,draw=black!60] (0.935,-0.900)--(0.624,-0.720)--(0.312,-0.900)--(0.312,-1.260)--(0.624,-1.440)--(0.935,-1.260)--cycle;
\filldraw[fill=orange!45,draw=black!60] (0.624,-0.360)--(0.312,-0.180)--(-0.000,-0.360)--(0.000,-0.720)--(0.312,-0.900)--(0.624,-0.720)--cycle;
\filldraw[fill=red!50,draw=black!60] (0.312,0.180)--(0.000,0.360)--(-0.312,0.180)--(-0.312,-0.180)--(-0.000,-0.360)--(0.312,-0.180)--cycle;
\filldraw[fill=orange!45,draw=black!60] (0.000,0.720)--(-0.312,0.900)--(-0.624,0.720)--(-0.624,0.360)--(-0.312,0.180)--(-0.000,0.360)--cycle;
\filldraw[fill=white,draw=black!60] (-0.312,1.260)--(-0.624,1.440)--(-0.935,1.260)--(-0.935,0.900)--(-0.624,0.720)--(-0.312,0.900)--cycle;
\filldraw[fill=white,draw=black!60] (1.247,-0.360)--(0.935,-0.180)--(0.624,-0.360)--(0.624,-0.720)--(0.935,-0.900)--(1.247,-0.720)--cycle;
\filldraw[fill=orange!45,draw=black!60] (0.935,0.180)--(0.624,0.360)--(0.312,0.180)--(0.312,-0.180)--(0.624,-0.360)--(0.935,-0.180)--cycle;
\filldraw[fill=orange!45,draw=black!60] (0.624,0.720)--(0.312,0.900)--(-0.000,0.720)--(0.000,0.360)--(0.312,0.180)--(0.624,0.360)--cycle;
\filldraw[fill=white,draw=black!60] (0.312,1.260)--(0.000,1.440)--(-0.312,1.260)--(-0.312,0.900)--(-0.000,0.720)--(0.312,0.900)--cycle;
\filldraw[fill=white,draw=black!60] (1.559,0.180)--(1.247,0.360)--(0.935,0.180)--(0.935,-0.180)--(1.247,-0.360)--(1.559,-0.180)--cycle;
\filldraw[fill=white,draw=black!60] (1.247,0.720)--(0.935,0.900)--(0.624,0.720)--(0.624,0.360)--(0.935,0.180)--(1.247,0.360)--cycle;
\filldraw[fill=white,draw=black!60] (0.935,1.260)--(0.624,1.440)--(0.312,1.260)--(0.312,0.900)--(0.624,0.720)--(0.935,0.900)--cycle;
\end{tikzpicture} &
\begin{tikzpicture}[scale=0.42]
\draw[gray!60] (0,0) grid (5,5);
\fill[red!50] (2.05,2.05) rectangle (2.95,2.95);
\fill[orange!45] (1.05,1.05) rectangle (1.95,1.95);
\fill[orange!45] (1.05,2.05) rectangle (1.95,2.95);
\fill[orange!45] (1.05,3.05) rectangle (1.95,3.95);
\fill[orange!45] (2.05,1.05) rectangle (2.95,1.95);
\fill[orange!45] (2.05,3.05) rectangle (2.95,3.95);
\fill[orange!45] (3.05,1.05) rectangle (3.95,1.95);
\fill[orange!45] (3.05,2.05) rectangle (3.95,2.95);
\fill[orange!45] (3.05,3.05) rectangle (3.95,3.95);
\end{tikzpicture}\\[1mm]
{\small triangular, $\Delta=3$} & {\small square, $\Delta=4$} & {\small Cairo, $\Delta=5$} & {\small hexagonal, $\Delta=6$} & {\small king, $\Delta=8$}
\end{tabular}
\caption{The five lattices: a cell (red) and its neighbours (orange). On the square grid, a stack of $2$ tokens may move onto an adjacent stack of $3$ (green arrow), but not the converse (red arrow).}
\label{fig:lattices}
\end{figure}

\begin{figure}[tbp]
\centering
\begin{minipage}[b]{0.5\textwidth}\centering\input{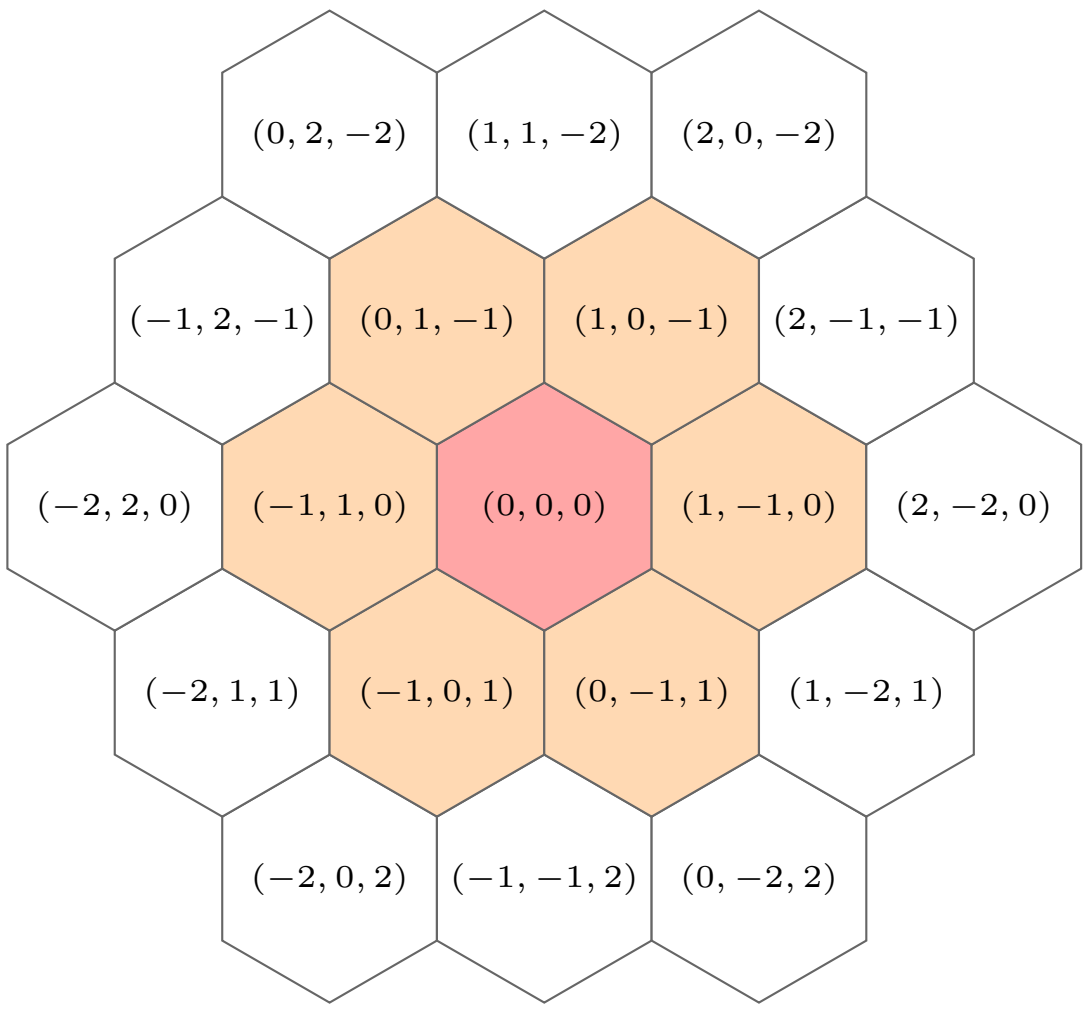}\par\smallskip\footnotesize (a) $\cH_3$, cube coordinates $(x,y,z)$\end{minipage}\hspace{2em}
\begin{minipage}[b]{0.35\textwidth}\centering\input{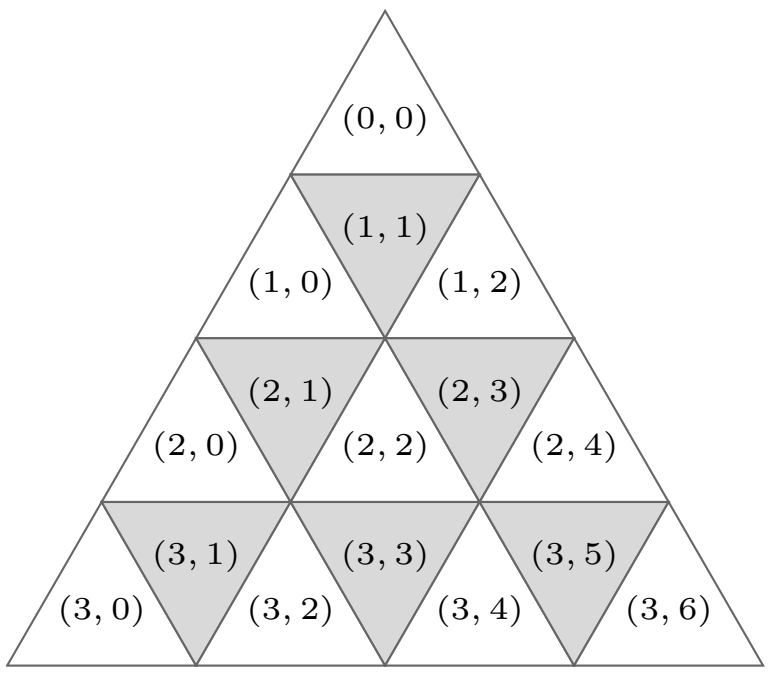}\par\smallskip\footnotesize (b) $\cT_4$, cells $T_{r,c}$ labelled $(r,c)$\end{minipage}

\bigskip
\begin{minipage}[b]{0.5\textwidth}\centering\input{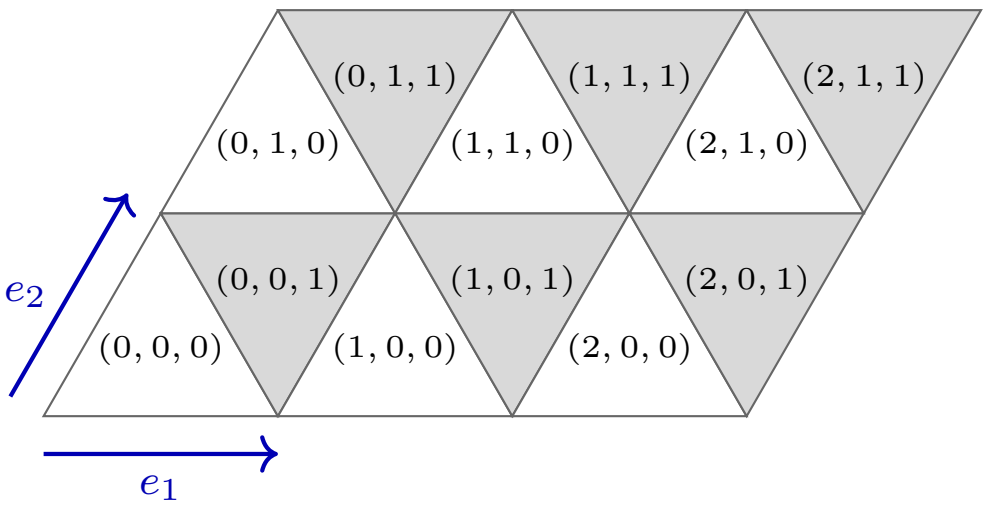}\par\smallskip\footnotesize (c) oblique coordinates $(a,b,t)$\end{minipage}
\caption{Coordinates. (a) Hexagonal grid: each cell is a triple $(x,y,z)$ with $x+y+z=0$; $z$ is constant on each horizontal row, and the six neighbours of a cell (orange around the red centre $O=(0,0,0)$) differ from it by a permutation of $(1,-1,0)$. The board $\cH_n$ is the set of cells at distance at most $n-1$ from $O$, the distance being $\max(|x-x'|,|y-y'|,|z-z'|)$. On the hexagonal tori we keep only $(q,r)=(x,y)$. (b) Triangular grid: $r$ is the row counted from the apex and $c$ the position in the row; upward cells (white) have $c$ even, downward cells (grey) $c$ odd. (c) The triangular grid in oblique coordinates, used for the triangular tori: the rhombus $ae_1+be_2$ is cut into the upward cell $(a,b,0)$ and the downward cell $(a,b,1)$.}
\label{fig:coords}
\end{figure}

We consider five families of graphs, all of them finite pieces of a planar lattice (Figure~\ref{fig:lattices}).
\begin{itemize}[leftmargin=*]
\item The \emph{triangular grid} $\cT_n$: an equilateral triangle of side $n$ cut into $n^2$ unit triangles, two cells being adjacent when they share a side. Its cell graph is a subgraph of the hexagonal (honeycomb) lattice; its maximum degree is $\Delta=3$.
\item The \emph{square grid} $\cR_{m,n}=P_m\square P_n$, with $\Delta=4$ (rook adjacency).
\item The \emph{Cairo tiling} $\cC_{a,b}$: $a$ columns and $b$ rows of congruent pentagons, each having at most five neighbours, with $\Delta=5$. Its cell graph is the square lattice with one diagonal in every other unit square. When $a$ and $b$ are even there are two boards, $\cC^{\circ}_{a,b}$ and $\cC^{\times}_{a,b}$ (Section~\ref{subsec:cairo-setting}).
\item The \emph{hexagonal grid} $\cH_n$: a hexagon of side $n$ made of $3n^2-3n+1$ hexagonal cells. Its cell graph is a subgraph of the triangular lattice; $\Delta=6$.
\item The \emph{king grid} $\cK_{m,n}=P_m\boxtimes P_n$, where two cells are adjacent when a chess king can move from one to the other; $\Delta=8$. We write $\cK_n=\cK_{n,n}$.
\end{itemize}
Note the usual crossing of names: the cells of the triangular grid form a piece of the honeycomb lattice, and the cells of the hexagonal grid a piece of the triangular lattice. The coordinates used for the triangular and hexagonal grids and tori are shown in Figure~\ref{fig:coords}; those of the Cairo tiling, which need a rule for the fifth neighbour, are given at the beginning of its chapter (Figure~\ref{fig:cairo-coord}).

\section{Status marks}

Some of our results rely on computers. To keep the reader informed of what is proved and how, every statement carries one of the following marks.
\begin{itemize}[leftmargin=*]
\item \stH: proved by hand in this paper (or in the cited reference, when indicated); this includes explicit constructions, such as tilings and fusion trees, which the reader can check on a figure.
\item \stV: a lower bound certified by a short certificate (integer weights, a potential function) whose verification, on the finite list of the footprints when needed, is independent of the program that found it.
\item \stX: an exhaustive computation without short certificate (constraint programming, transfer matrices, exhaustive search on fusion trees).
\item \stO: an open question.
\end{itemize}

\section{Results}

Table~\ref{tab:summary} summarises the state of the art on the five lattices. The new results of this paper are listed below; results from co-authored works are only recalled, with new proofs or presentations when needed.

\begin{table}[H]
\centering
\small
\begin{tabular}{l c c c >{\raggedright\arraybackslash}p{7.2cm}}
\toprule
lattice & $\Delta$ & $2^\Delta$ & $M$ & total acquisition number\\
\midrule
triangular $\cT_n$ & $3$ & $8$ & $8$ \stH & $\lceil(n^2+n+18)/8\rceil\le\at(\cT_n)$ for $n\ge12$ \stH; $\lceil(n^2+n+28)/8\rceil$ \stX\ or one more \stH\ for every $n\ge30$; $\lceil(n^2+n+36)/8\rceil$ if $n\ge91$ and $n\equiv3,4\pmod8$ \stX; exact for $n\le16$ (Tables~\ref{tab:tri-values} and~\ref{tab:tri-summary})\\
square $\cR_{m,n}$ & $4$ & $16$ & $16$ \stH & known for all $m,n$; $\lceil mn/16\rceil$ for $m,n\ge 7$\\
Cairo $\cC_{a,b}$ & $5$ & $32$ & $24$ \stH & known for all $a,b$ (Table~\ref{tab:cairo-summary}); $\lceil ab/24\rceil$ for $a,b\ge9$ \stH, except four boards which need one more stack \stV\\
hexagonal $\cH_n$ & $6$ & $64$ & $32$ \stH & $\at(\cH_n)=\lceil(3n^2-3n+1)/32\rceil$ for every $n\ne5$, $\at(\cH_5)=3$ \stH\\
king $\cK_{m,n}$ & $8$ & $256$ & $66$ \stH & $\at(\cK_n)=1$ iff $n\le8$; $\at(\cK_9)=2$, $\at(\cK_{10})=3$ \stH; $\at(\cK_n)=4$ for $11\le n\le14$ \stH; $\at(\cK_n)=\lceil n^2/66\rceil$ for $n\ge15$, except possibly for $24$ values of $n$, all at most $94$ \stH; $\at(\cK_{m,n})=\lceil mn/66\rceil$ for all $m,n\ge132$ \stH\\
\bottomrule
\end{tabular}
\caption{The game on five planar lattices.}
\label{tab:summary}
\end{table}

\begin{enumerate}[leftmargin=*]
\item \emph{A uniform crown budget} (Chapter~\ref{sec:tools}): in any graph, a stack of $N$ tokens built on a vertex $C$ satisfies $L(N)\le|B_2(C)|-1$, where $B_2(C)$ is the ball of radius $2$ around $C$ and $L$ is an explicit function. This gives $N\le 12$, $18$, $33$, $36$ and $68$ on the five lattices.
\item \emph{The largest stack on the king grid is $66$} \stH\ (Theorem~\ref{thm:king66}); consequently $\cK_n$ can be gathered into one stack if and only if $n\le 8$.
\item \emph{Square grid} (Chapter~\ref{sec:square}): new proofs, by tilings and recursions, of the values of $\at(\cR_{m,n})$ obtained by MWW, including a frame lemma $n\to n+8$; the strip $5\times n$, determined in \citet{hh5xn}, with the complete proof of the upper bound (a block of $38$ columns in $13$ stacks) and the certified lower bound; a short exhaustive proof that $5\times26$ and $5\times29$ need one more stack than the general formula (Proposition~\ref{prop:sq-defect}).
\item \emph{King grid} (Chapter~\ref{sec:king}): the exact value on all large boards, $\at(\cK_{a,b})=\lceil ab/66\rceil$ for all $a,b\ge132$, with a proof by hand for very large boards based on six drawings (Theorems~\ref{thm:king-exact} and~\ref{thm:king-exact-hand}): the boundary costs nothing; the exact values of $\at(\cK_n)$ for $n\le20$ and, with at most $24$ exceptions, for every $n$ (Theorem~\ref{thm:king-squares}); the maximum stack in strips of width $a\le 7$; the complete lists of the rectangles that can be gathered into one stack and into two stacks; and a periodic tiling of the plane by stacks of $66$. All the lower bounds of this chapter are now proved by hand.
\item \emph{Triangular grid} (Chapter~\ref{sec:tri}): the complete list of the $19$ constructible footprints, entirely by hand; a direct proof that a constructible footprint contains at most $4$ upward cells, which gives $\at(\cT_n)\ge\lceil n(n+1)/8\rceil$; a proof by hand of $\at(\cT_n)\ge\lceil(n^2+n+18)/8\rceil$ for every $n\ge12$ (Theorem~\ref{thm:tri-hand}), which gives $\at(\cT_{15})=33$; the bound $\at(\cT_n)\ge\lceil(n^2+n+28)/8\rceil$ for $n\ge30$, with finite computations; a construction in three sectors giving $\at(\cT_n)\le\lceil(n^2+n+36)/8\rceil$ for every $n\ge147$, and explicit partitions for the smaller values. So the boundary costs exactly $n/8$ plus a constant, and $\at(\cT_n)$ is known up to one stack for every $n$; for $n\equiv3,4\pmod8$ and $n\ge91$, it is exactly $\lceil(n^2+n+36)/8\rceil$ (Theorem~\ref{thm:tri-14}). The formula conjectured in an earlier version of this text is false; the first counterexample, a partition of $\cT_{15}$ into $33$ stacks, is due to Ethan Mitchell~\cite{mitchell2026triangle}.
\item \emph{Hexagonal grid} (Chapter~\ref{sec:hex}): $\at(\cH_5)=3$, by hand, with the joint budget of two stacks; $\at(\cH_n)=\lceil(3n^2-3n+1)/32\rceil$ for every $n\ne5$, by cutting the hexagon into three rhombi and an induction from $n-32$ to $n$, so that the boundary costs at most one stack; $\at=\lceil mn/32\rceil$ on all $m\times n$ parallelograms with $m,n\ge11$, and on most of the narrower ones, down to the width $6$ (Theorem~\ref{thm:hp-narrow}), with proofs by hand or short certificates for the six known exceptions; $\at(HP(5,n))=\lceil n/6\rceil$ for every $n\ge7$ (Theorem~\ref{thm:hp5}); a stack of $32$ whose translates tile the plane.
\item \emph{Cairo tiling} (Chapter~\ref{sec:cairo}): the largest stack has $24$ tokens, by hand, as on the two other Archimedean lattices of degree $5$, so that the bound $2^\Delta$ ceases to be attained at the degree $5$; $\at=\lceil mn/24\rceil$ on every torus with even sides at least $4$, by hand; $\at(\cC_{a,b})=\lceil ab/24\rceil$ for all $a,b\ge9$ with exactly four exceptions; the exact value on all the strips of width at most $8$, by hand except the board $6\times7$ and the lower bound for the width $7$.
\item \emph{Toroidal grids} (Chapter~\ref{sec:torus}): without boundary, $\at=\lceil mn/16\rceil$ on every square torus $C_m\square C_n$ with $m,n\ge4$ and $\at=\lceil mn/4\rceil$ on every triangular torus (whereas the triangular cylinders of odd height never reach their volume bound when the circumference is large; the exact value is given for the heights $3$, $5$, $7$ and $9$, Theorem~\ref{thm:tri-cyl579}), and $\at=\lceil mn/32\rceil$ on every hexagonal torus with $m,n\ge4$; the largest stack on every hexagonal and king torus, by hand ($32$ and $66$ on wide tori); tori of width $3$ have density $1/15$ (square) and $1/21$ (hexagonal, king), by hand; on king tori, $\at=\lceil n/8\rceil$ for the widths $4$ and $5$ and $\lceil n/9\rceil$ for the width $6$, by hand; $\at(KT(m,n))=\lceil mn/66\rceil$ for all $m,n\ge132$; perfect tilings of king tori by stacks of $66$, the smallest being that of $KT(11,12)$ by two stacks; perfect tilings that are not lattice tilings.
\end{enumerate}

\paragraph{Plan.} Chapter~\ref{sec:tools} gathers the tools valid in any graph and compares, on the five lattices, the degree bound with the crown budget. Each of the next five chapters treats one lattice and begins with its largest stack: the square grid (Chapter~\ref{sec:square}), the setting of MWW, with square boards first, then rectangles, then the strip of width $5$; the king grid (Chapter~\ref{sec:king}), played on the same boards with more moves; the triangular grid (Chapter~\ref{sec:tri}); the hexagonal grid (Chapter~\ref{sec:hex}); and the Cairo tiling (Chapter~\ref{sec:cairo}), whose degree lies between those of the square and hexagonal grids, with its tori. Chapter~\ref{sec:torus} removes the boundary, Chapter~\ref{sec:compare} compares the five lattices, and Chapter~\ref{sec:open} collects the open questions.

\chapter{Tools on an arbitrary graph}\label{sec:tools}
\chaptertoc

Throughout this chapter, $G$ is a finite simple graph and $|P|$ denotes the number of tokens of a stack $P$.

\section{Doubling and the ladder condition}

Two consequences of the rules are used constantly. First, a vertex that has become empty stays empty for ever, since a move onto an empty vertex is forbidden; in particular each vertex moves at most once, and a vertex receives the stack of each of its neighbours at most once. Second, the first stack absorbed by a vertex has exactly one token, since the absorbing vertex carries one token at that moment.

Fix a vertex $C$, the \emph{target}. The sizes $d_1,d_2,\dots,d_k$ of the stacks absorbed successively by $C$ form its \emph{absorption sequence}. The golden rule reads $d_j\le 1+d_1+\dots+d_{j-1}$ for every $j$; we call this the \emph{ladder condition}. If the sizes are reordered increasingly, the ladder condition still holds, and conversely any multiset of sizes satisfying the ladder condition in increasing order can be absorbed in that order.

\begin{lemma}[Doubling, {\cite{lampert1995acquisition}}]\label{lem:doubling}
A vertex that has absorbed $k$ stacks carries at most $2^k$ tokens. Hence $M(G)\le 2^{\Delta(G)}$. \stH
\end{lemma}

\begin{proof}
Each absorption at most doubles the stack, by the golden rule. The target receives at most one stack from each neighbour.
\end{proof}

\section{Fusion trees}

\begin{definition}
Consider a game producing a stack on a vertex $C$. Its \emph{fusion tree} joins every vertex $u\neq C$ whose token ends on $C$ to the vertex $p(u)$ onto which $u$ moved; $p(u)$ is the \emph{parent} of $u$ and $u$ a \emph{child} of $p(u)$. The \emph{depth} of a vertex is its distance to $C$ in the fusion tree.
\end{definition}

Since each vertex moves at most once, and always after having received all its tokens, the fusion tree is a tree rooted at $C$, all of whose edges are edges of $G$; the stack brought by a vertex $u$ to its parent has exactly as many tokens as the subtree rooted at $u$. MWW observed that fusion trees characterise constructible stacks: a stack of $s$ tokens can be built on $C$ if and only if $G$ contains a tree $T$ on $s$ vertices, rooted at $C$, such that at each vertex the sizes of the subtrees of its children satisfy the ladder condition. Such a tree is played from the leaves to the root, each vertex absorbing its children by increasing size.

For an integer $s\ge 1$ we write $\clog{s}$ for the least integer $m$ with $2^m\ge s$.

\begin{lemma}[Number of children]\label{lem:children}
A vertex that brings a stack of $s$ tokens to its parent has at least $\clog{s}$ children. \stH
\end{lemma}

\begin{proof}
This is Lemma~\ref{lem:doubling} applied to that vertex.
\end{proof}

\begin{lemma}[Range]\label{lem:range}
A token that moves $d$ times ends in a stack of at least $2^d$ tokens. In particular, a stack $P$ built on $C$ contains no token from a vertex at distance more than $\log_2|P|$ from $C$, and every vertex of depth $d$ in its fusion tree is at distance at most $d$ from $C$ in $G$. \stH
\end{lemma}

\begin{proof}
Each time the stack containing the token moves, it lands on a stack at least as high, so its size at least doubles; it never decreases. Each move follows an edge of $G$.
\end{proof}

\section{Footprints: from a game to a partition}

\begin{definition}
The \emph{footprint} of a final stack is the set of vertices its tokens come from. A set $S\subseteq V(G)$ is \emph{constructible} if, starting with one token on each vertex of $S$, all tokens can be gathered into a single stack by moves between vertices of $S$ obeying the golden rule; equivalently, $G[S]$ contains a spanning fusion tree.
\end{definition}

\begin{lemma}[Locality]\label{lem:locality}
The footprint of a final stack is constructible, and all moves contributing to that stack take place between vertices of the footprint. \stH
\end{lemma}

\begin{proof}
Moves merge stacks entirely, so the history of a final stack $P$ is a tree of fusions whose leaves are the initial tokens of its footprint $E$. By induction along this history, every intermediate stack sits on a vertex of $E$: this holds for the initial tokens, and when an intermediate stack moves, it lands on another intermediate stack of the same history (otherwise foreign tokens would enter $P$), hence on a vertex of $E$. The same moves, played on $E$ alone, gather $E$ into one stack.
\end{proof}

\begin{theorem}[Reformulation]\label{thm:reformulation}
$\at(G)$ is the minimum number of parts of a partition of $V(G)$ into constructible sets. \stH
\end{theorem}

\begin{proof}
A finished game with $k$ stacks partitions $V(G)$ into $k$ footprints, which are constructible by Lemma~\ref{lem:locality}. Conversely, given a partition into $k$ constructible sets, the games internal to the parts do not interact, and played one after the other they end with $k$ stacks.
\end{proof}

This is a mere reformulation, close to the spanning forests of MWW, but it changes the point of view: the game becomes a tiling problem whose tiles are the constructible sets. On a lattice, the tiles are polyominoes (square and king grids), polyiamonds (triangular grid) or polyhexes (hexagonal grid), considered up to the symmetries of the lattice.

\section{Weights and the linear relaxation}

\begin{lemma}[Weights]\label{lem:weights}
Let $p\colon V(G)\to\mathbb{R}$ be a weight function, and suppose that every constructible set $S$ satisfies $p(S)=\sum_{v\in S}p(v)\le \mu$, with $\mu>0$. Then $\at(G)\ge p(V(G))/\mu$. \stH
\end{lemma}

\begin{proof}
Sum the inequality over the parts of an optimal partition (Theorem~\ref{thm:reformulation}).
\end{proof}

The best bound given by Lemma~\ref{lem:weights} is the value of the linear relaxation of the exact cover problem of Theorem~\ref{thm:reformulation}: by linear programming duality, the maximum of $p(V)$ subject to $p(S)\le 1$ for all constructible $S$ equals the minimum of $\sum_S x_S$ over all non-negative $x$ with $\sum_{S\ni v}x_S=1$ for every vertex $v$. Since the constraints of the primal problem are equalities, the weights may be negative, and in our applications they are. The weights are found by computer, but checking them only requires to list the positions of the tiles: they are certificates in the sense of the mark \stV.

Simple weights already give useful bounds: weight $1$ on every vertex gives the \emph{volume bound} $\at(G)\ge\lceil|V(G)|/M(G)\rceil$; weight $1$ on a set of vertices no two of which can lie in a common footprint gives a lower bound equal to the size of that set (Chapter~\ref{sec:tri}).

\section{The cost of an absorption sequence}

A vertex that brings a stack of $t$ tokens occupies, together with its children, at least
\[
\gamma(t)=1+\clog{t}
\]
vertices (Lemma~\ref{lem:children}). We call $\gamma(t)$ the \emph{cost} of the stack, and the cost of an absorption sequence is the sum of the costs of the absorbed stacks.

\begin{lemma}[Cost]\label{lem:cost}
Write an integer $P\ge 2$ as $P=2^m+r$ with $m\ge0$ and $1\le r\le 2^m$, and set
\[
L(P)=\frac{m(m+1)}{2}+1+\clog{r}.
\]
If a vertex goes from $1$ to $P$ tokens by absorbing stacks of sizes $t_1,\dots,t_k$, then $\gamma(t_1)+\dots+\gamma(t_k)\ge L(P)$. \stH
\end{lemma}

The function $L$ is non-decreasing, and $L(2^{m+1})=(m+1)(m+2)/2$ is exactly the cost of the sequence $[1,2,\dots,2^m]$. Table~\ref{tab:L} lists the values used below.

\begin{table}[H]
\centering
\begin{tabular}{l*{14}{c}}
\toprule
$P$ & $8$ & $12$ & $13$ & $16$ & $18$ & $19$ & $31$ & $32$ & $33$ & $34$ & $36$ & $37$ & $68$ & $69$\\
\midrule
$L(P)$ & $6$ & $9$ & $10$ & $10$ & $12$ & $13$ & $15$ & $15$ & $16$ & $17$ & $18$ & $19$ & $24$ & $25$\\
\bottomrule
\end{tabular}
\caption{Some values of $L(P)$; also $L(67)=24$, $L(66)=23$, $L(64)=21$.}
\label{tab:L}
\end{table}

\begin{proof}
By induction on $k$. If $k=1$, the vertex absorbs one token and $P=2=2^0+1$, with cost $\gamma(1)=1=L(2)$. Let $k\ge2$, let $t=t_k$ be the last absorbed stack and $P'=P-t\ge 2$ the size just before. By induction the first $k-1$ absorptions cost at least $L(P')$, and the golden rule gives $t\le P'$. It suffices to show
\begin{equation}\label{eq:cost-step}
L(P)\le \gamma(t)+L(P').
\end{equation}
Write $P'=2^a+u$ with $1\le u\le 2^a$. We use twice that $x\le 2y$ implies $\clog{x}\le 1+\clog{y}$.

\emph{Case $u+t\le 2^a$.} Then $L(P)=\frac{a(a+1)}{2}+1+\clog{u+t}$. As $u+t$ is at most twice the larger of $u$ and $t$, we get $\clog{u+t}\le 1+\clog{u}+\clog{t}=\clog{u}+\gamma(t)$, which is~\eqref{eq:cost-step}.

\emph{Case $u+t>2^a$.} Then $P=2^{a+1}+r$ with $r=u+t-2^a\in[1,2^{a+1}]$, and~\eqref{eq:cost-step} reads $a+\clog{r}\le\clog{u}+\clog{t}$.
If $t>2^a$, then $\clog{t}\ge a+1$, and $t\le P'=2^a+u$ gives $r\le 2u$, hence $\clog{r}\le1+\clog{u}$.
If $t\le 2^a$, then $r\le u$ and $r\le t$. If moreover $t>2^{a-1}$, then $\clog{t}\ge a$ and $\clog{u}\ge\clog{r}$; otherwise $u=r+2^a-t>2^{a-1}$, so $\clog{u}\ge a$ and $\clog{t}\ge\clog{r}$.
\end{proof}

\section{The crown budget}

For a vertex $C$ of $G$, let $B_2(C)$ be the set of vertices at distance at most $2$ from $C$.

\begin{proposition}[Crown budget]\label{prop:budget}
A stack of $N$ tokens built on a vertex $C$ of $G$ satisfies
\[
L(N)\ \le\ k+\sum_{i=1}^k c_i\ \le\ |B_2(C)|-1,
\]
where $k$ is the number of children of $C$ in a fusion tree and $c_1,\dots,c_k$ are the numbers of children of these children. \stH
\end{proposition}

\begin{proof}
Let $s_1,\dots,s_k$ be the sizes of the stacks brought by the children of $C$. By Lemma~\ref{lem:children}, $1+c_i\ge\gamma(s_i)$, and Lemma~\ref{lem:cost} applied to $C$ gives $\sum_i\gamma(s_i)\ge L(N)$. On the other hand, $C$, its children and its grandchildren are distinct vertices of depth at most $2$, hence lie in $B_2(C)$ by Lemma~\ref{lem:range}.
\end{proof}

When equality holds, every vertex of $B_2(C)$ has depth at most $2$ and every child of $C$ bringing $s_i$ tokens has exactly $\clog{s_i}$ children. We call this situation \emph{saturation}; it is the starting point of the proof of Theorem~\ref{thm:king66}.

\section{Degree bound and crown budget on the five lattices}\label{subsec:crowns}

On each of the five lattices, $|B_2(C)|$ is at most the size of the ball of radius $2$ in the infinite lattice: $1+3+6=10$ (triangular grid), $1+4+8=13$ (square grid), $1+5+11=17$ (Cairo tiling), $1+6+12=19$ (hexagonal grid) and $1+8+16=25$ (king grid). Proposition~\ref{prop:budget} and the values of Table~\ref{tab:L} give the \emph{budget} column of Table~\ref{tab:crowns}; Lemma~\ref{lem:doubling} gives the \emph{degree bound} column.

\begin{table}[H]
\centering
\begin{tabular}{l c c c c c c}
\toprule
lattice & $\Delta$ & degree bound $2^\Delta$ & $|B_2|$ & budget & $M$ & $M/2^\Delta$\\
\midrule
triangular & $3$ & $8$ & $10$ & $12$ & $8$ & $1$\\
square & $4$ & $16$ & $13$ & $18$ & $16$ & $1$\\
Cairo & $5$ & $32$ & $17$ & $33$ & $24$ & $3/4$\\
hexagonal & $6$ & $64$ & $19$ & $36$ & $32$ & $1/2$\\
king & $8$ & $256$ & $25$ & $68$ & $66$ & $\approx 0.26$\\
\bottomrule
\end{tabular}
\caption{Degree bound, crown budget and largest stack.}
\label{tab:crowns}
\end{table}

For $\Delta\le4$ the degree bound is the smaller one, and it is attained; beyond, it is no longer attained. For $\Delta=5$ the two bounds are close to each other, and neither is attained: what limits the stacks is the shape of the first crown (Theorem~\ref{thm:cairo24}). For $\Delta\ge6$ the budget is much smaller than $2^\Delta$, because the crowns around $C$ grow linearly ($3j$, $4j$, $6j$ and $8j$ cells at distance $j$ on the triangular, square, hexagonal and king grids) while the stacks have to double at each step. The budget is not attained on the hexagonal and king grids: in both cases a finer analysis of the shape of the first crown is needed.

The largest stack is determined at the beginning of each of the following chapters.

\chapter{The square grid}\label{sec:square}
\chaptertoc

We write $\cR_{m,n}=P_m\square P_n$ ($m$ rows, $n$ columns). The values of $\at(\cR_{m,n})$ were determined by MWW for all $m,n\ne5$; the strip of width $5$ was determined by the author \citep{hh5xn}, and its upper bound is proved in full in Section~\ref{subsec:sq-five}. The values below are therefore not new for $m,n\neq5$; what is new is the method: tilings and recursions (a frame lemma $n\to n+8$, perfect strips, propagation rules), a short proof of the case $m=3$, and a certificate-based proof for $m=6$. Table~\ref{tab:sq-all} summarises the complete determination. After the tools and the largest stack, we treat square boards (Section~\ref{subsec:sq-squares}), then rectangles of heights at most $4$, $6$, and at least $7$ (Sections~\ref{subsec:sq-small} to~\ref{subsec:sq-rect}), and finally the strip of width $5$ (Section~\ref{subsec:sq-five}), the only one where the values are new.

\begin{table}[H]
\centering
\small
\begin{tabular}{>{\raggedright}p{2.6cm}>{\raggedright}p{3.2cm}>{\raggedright}p{2.9cm}>{\raggedright\arraybackslash}p{5.4cm}}
\toprule
rectangle ($m\le n$) & $\at(\cR_{m,n})$ & first proved in & proof given here\\
\midrule
$n\times n$, $n\ne5$ & $\lceil n^2/16\rceil$ & MWW, Thm.~8 & frame lemma and eight bases \stH\\
$m\le4$ & $\lceil n/4\rceil$ & MWW, Thms.~7, 10 & folding; excess lemma for $m=3$ \stH\\
$6\times n$, $n\ge6$ & $\lceil(3n+4)/8\rceil$ & MWW, Thm.~9 & lower bound by hand in MWW, checked by a potential certificate \stV; periodic construction \stH\\
$m,n\ge7$ & $\lceil mn/16\rceil$ & MWW, Thm.~8 & perfect strips, frame, rules, bases \stH\\
$5\times5$ & $3$ & stated by \citet{lampert1995acquisition} & range and deep tokens \stH\\
$5\times n$, $n\ge6$ & $\lceil13n/38\rceil$, except $10$ for $n=26$, $11$ for $n=29$ & \citet{hh5xn} & block of $38$ columns and bases \stH; certificate \stV; $n=26,29$ \stX\\
\bottomrule
\end{tabular}
\caption{The total acquisition number of all rectangular grids.}
\label{tab:sq-all}
\end{table}

\section{Tools}\label{subsec:sq-tools}

By Lemma~\ref{lem:doubling}, every stack has at most $16$ tokens, and $\at(P)\ge\lceil|P|/16\rceil$ for every polyomino $P$. A polyomino $P$ is a \emph{tile} if $\at(P)=1$; by Theorem~\ref{thm:reformulation}, $\at(P)$ is the minimum number of tiles in a partition of $P$, and if $P$ is the disjoint union of $R_1,\dots,R_k$ then $\at(P)\le\sum_i\at(R_i)$. A tiling is \emph{perfect} if all its tiles have $16$ cells. The $2\times2$, $3\times3$ and $4\times4$ squares are tiles (stacks of $4$, $9$, $16$); the $4\times4$ square is the basic perfect tile.

The list of all tiles of sizes $1$ to $16$ was established by two independent enumerations, the first being the C++ program of Dimitri Lajou \stX; it is used only by the transfer-matrix computations of Sections~\ref{subsec:sq-six} and~\ref{subsec:sq-five} and by the search for base tilings.

Table~\ref{tab:sq-tiles} gives the number of rooted tiles (pairs formed by a tile and the root of a stack built on it) up to the $8$ symmetries of the square, as in \citet{hh5xn}.

\begin{table}[H]
\centering
\small\setlength{\tabcolsep}{3.5pt}
\begin{tabular}{l*{16}{c}}
\toprule
size & 1&2&3&4&5&6&7&8&9&10&11&12&13&14&15&16\\
\midrule
rooted tiles & 1&1&2&6&5&14&22&93&41&66&62&209&112&213&185&921\\
\bottomrule
\end{tabular}
\caption{Number of rooted tiles of the square grid up to symmetry, by size \stX.}
\label{tab:sq-tiles}
\end{table}

\begin{remark}[Transfer matrices for strips]\label{rem:sq-tm}
Scanning a strip $\cR_{m,n}$ column by column, with as state the set of cells of the next columns already covered, turns $\at(\cR_{m,n})$ into a shortest path; the values eventually become periodic, $V_{n+p}=V_n+c$ for $n\ge n_0$. The sizes of the computation are as follows \stX.
\begin{center}\small
\begin{tabular}{c r r r l}
\toprule
$m$ & tile shapes & placements & states & period\\
\midrule
$1$ & $4$ & $4$ & $4$ & $n_0=1$, $p=4$, $c=1$\\
$2$ & $52$ & $56$ & $37$ & $n_0=1$, $p=4$, $c=1$\\
$3$ & $592$ & $648$ & $531$ & $n_0=5$, $p=4$, $c=1$\\
$4$ & $3\,481$ & $4\,129$ & $8\,045$ & $n_0=4$, $p=4$, $c=1$\\
$5$ & $8\,017$ & $12\,146$ & $87\,114$ & $n_0=62$, $p=38$, $c=13$\\
$6$ & $10\,170$ & $22\,316$ & $945\,683$ & $n_0=18$, $p=8$, $c=3$\\
\bottomrule
\end{tabular}
\end{center}
This reproduces all the values of MWW for $m\le4$ and $m=6$, and gives the strip of width $5$ of \citet{hh5xn}. For $m=6$ and $n=1,\dots,26$ the values are $2$, $2$, $2$, $2$, $3$, $3$, $4$, $4$, $4$, $5$, $5$, $5$, $6$, $6$, $7$, $7$, $7$, $8$, $8$, $8$, $9$, $9$, $10$, $10$, $10$, $11$.
\end{remark}

\paragraph{Folding.} If the tokens of each column of $\cR_{m,n}$ are first gathered on a fixed row, the board becomes a path with $m$ tokens per cell, which is played exactly like $\cR_{1,n}$ since moves only depend on the ratios of the stacks. For $m\le4$ a column folds onto one cell (for $m=3$: top and bottom onto the centre; for $m=4$: $1\to2$, $4\to3$, then $3\to2$).

\section{The largest stack}\label{subsec:sq-max}

\begin{theorem}[{\cite{lampert1995acquisition}}]
A stack on the square grid has at most $16$ tokens, and $16$ is attained on $\cR_{4,4}$. \stH
\end{theorem}

\begin{figure}[H]
\centering
\input{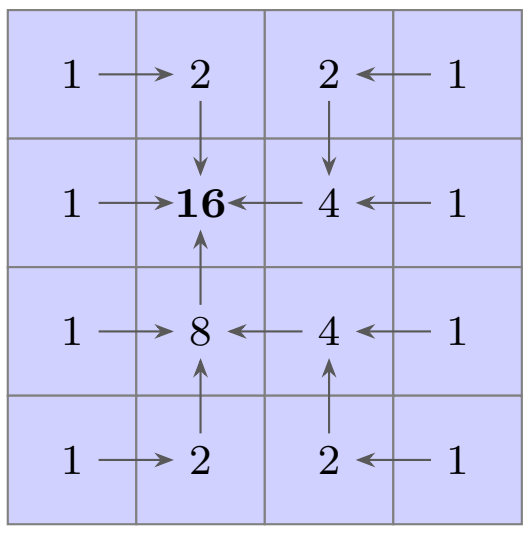}
\caption{A stack of $16$ tokens on $\cR_{4,4}$. In each cell: the number of tokens it carries just before moving; in bold, the root with the size of the stack. Each cell absorbs the stacks it receives by increasing size.}
\label{fig:sq-16}
\end{figure}

\begin{proof}
The bound is Lemma~\ref{lem:doubling} with $\Delta=4$. On $\cR_{4,4}$, gather each $2\times2$ block into a stack of $4$ on its cell closest to the centre ($1$ onto $1$, then $2$ onto $2$), then the four central cells into one stack ($4$ onto $4$ twice, then $8$ onto $8$); see Figure~\ref{fig:sq-16}.
\end{proof}

Here the crown budget allows $18$ tokens; it is the degree of the target, not the size of the second crown, that limits the stack.

\section{Square grids}\label{subsec:sq-squares}

\begin{lemma}[Frame]\label{lem:sq-frame}
For every $n\ge1$, the difference between $\cR_{n+8,n+8}$ and a copy of $\cR_{n,n}$ placed in a corner is a disjoint union of exactly $n+4$ tiles of $16$ cells. Consequently $\at(\cR_{n+8,n+8})\le\at(\cR_{n,n})+n+4$. \stH
\end{lemma}

\begin{figure}[H]
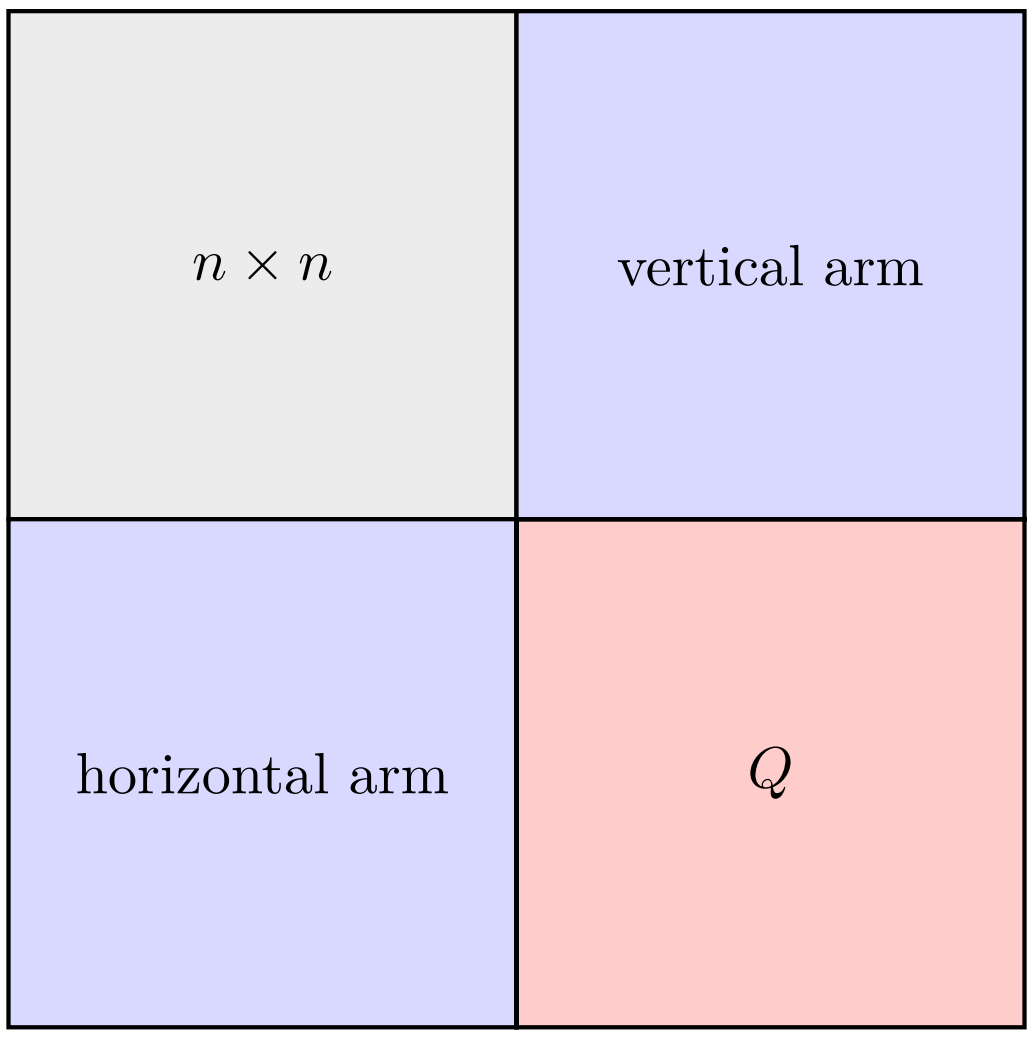

\centering

\caption{The frame of $\cR_{n+8,n+8}$ around $\cR_{n,n}$ (schematic; proportions are not respected).}
\label{fig:sq-frame}
\end{figure}

\begin{figure}[H]
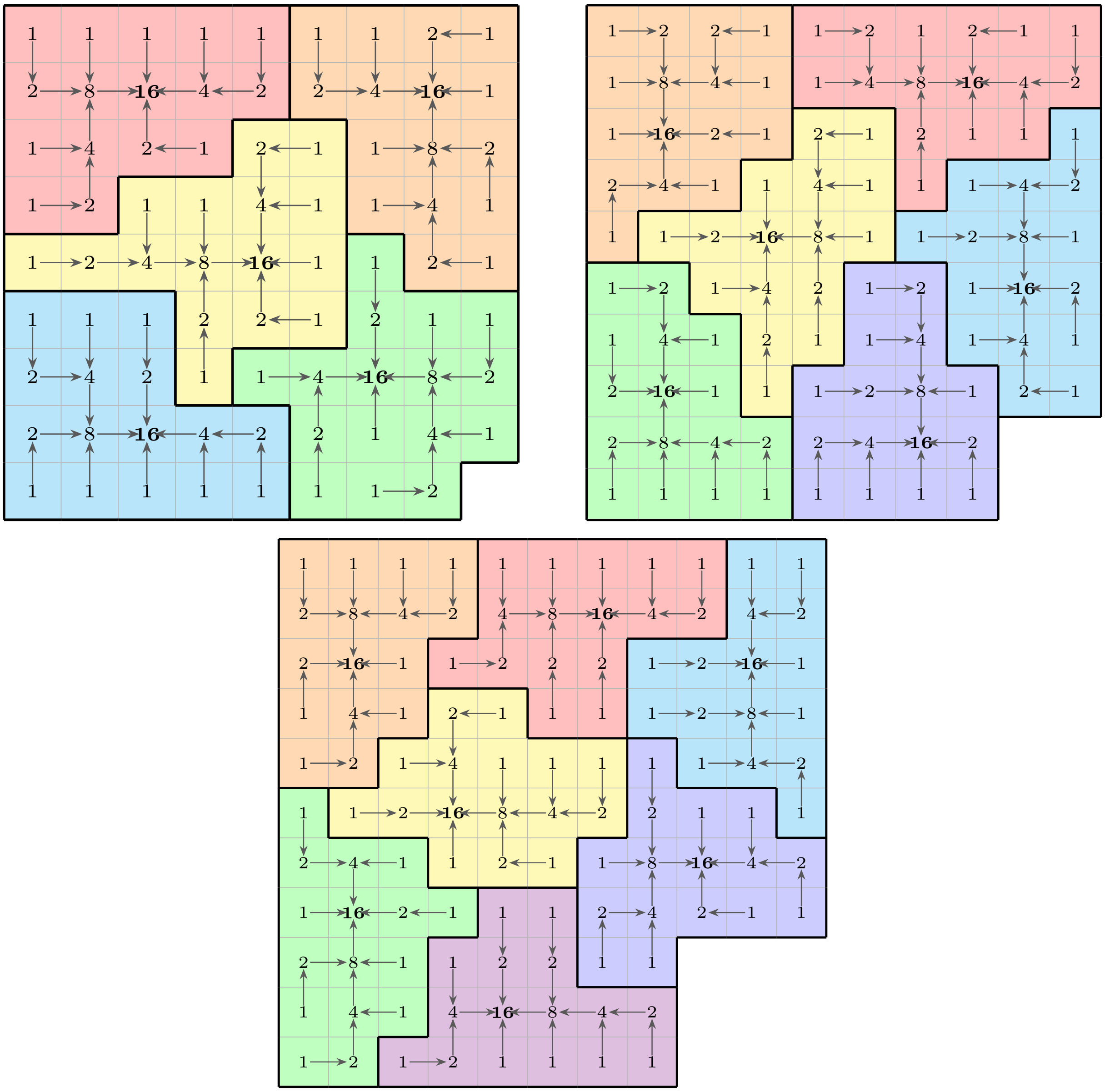

\centering
\resizebox{0.47\textwidth}{!}{%
}
\caption{The corners of the frame: $C_1$ ($80$ cells, $5$ tiles, top left), $C_2$ ($96$ cells, $6$ tiles, top right) and $C_3$ ($112$ cells, $7$ tiles, bottom). In each corner the square $Q$ is the $8\times8$ square at the top left, and the heels have $r$ rows or columns.}
\label{fig:sq-corners}
\end{figure}

\begin{proof}
The frame consists of an $8\times8$ square $Q$ in the opposite corner, an arm $8\times n$ and an arm $n\times8$ (Figure~\ref{fig:sq-frame}). Let $r=n\bmod4$. In each arm, set apart the \emph{heel} of $r$ rows (or columns) touching $Q$; the rest of the two arms consists of $8\times(n-r)$ rectangles with $n-r\equiv0\pmod4$, tiled by $n-r$ squares $4\times4$. The \emph{corner} $Q\cup$ heels has $64+16r$ cells; for $r=0$ it is tiled by four $4\times4$ squares, and for $r=1,2,3$ by $4+r$ tiles of $16$ cells (Figure~\ref{fig:sq-corners}). The total is $n+4$.
\end{proof}

Since $(n+8)^2=n^2+16(n+4)$, we have $\lceil(n+8)^2/16\rceil=\lceil n^2/16\rceil+n+4$: the frame preserves optimality.

\begin{theorem}[MWW]\label{thm:sq-nn}
For $n\neq5$, $\at(\cR_{n,n})=\lceil n^2/16\rceil$. \stH
\end{theorem}

\begin{figure}[H]
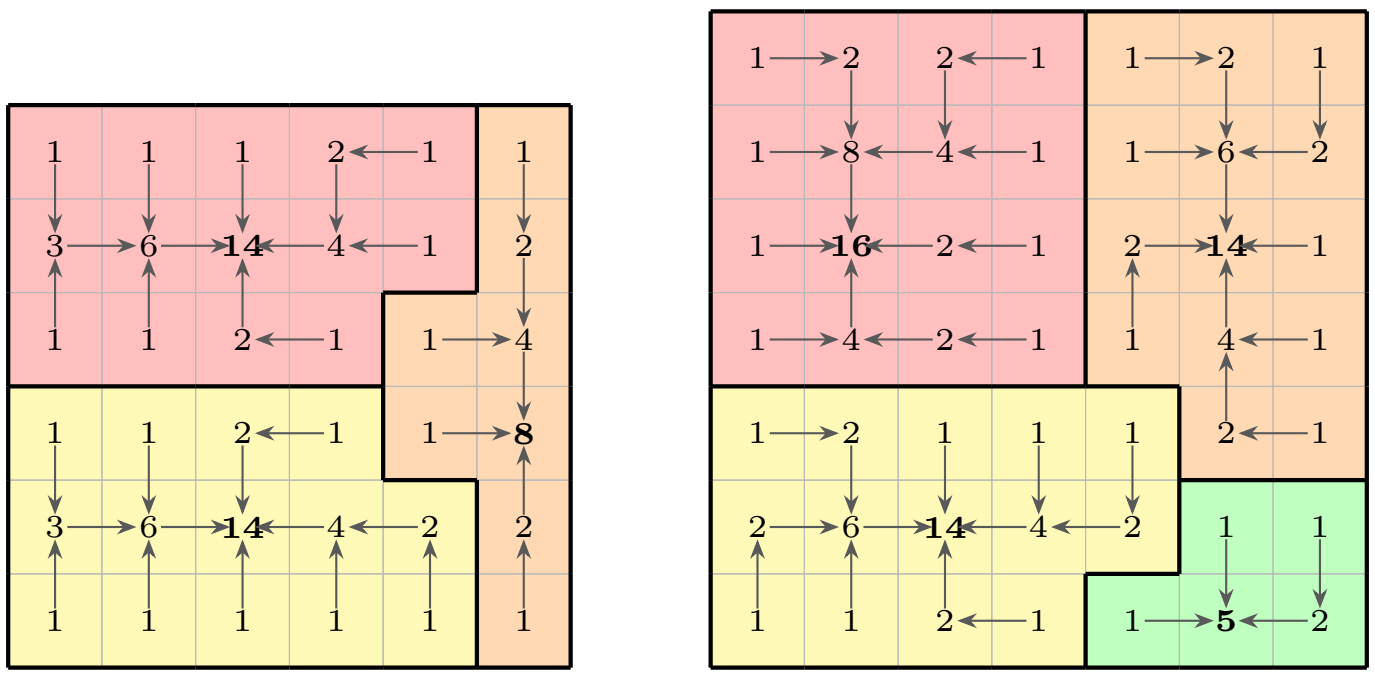

\centering
%
\caption{Tilings of $\cR_{6,6}$ ($3$ tiles) and $\cR_{7,7}$ ($4$ tiles).}
\label{fig:sq-bases}
\end{figure}

\begin{figure}[H]
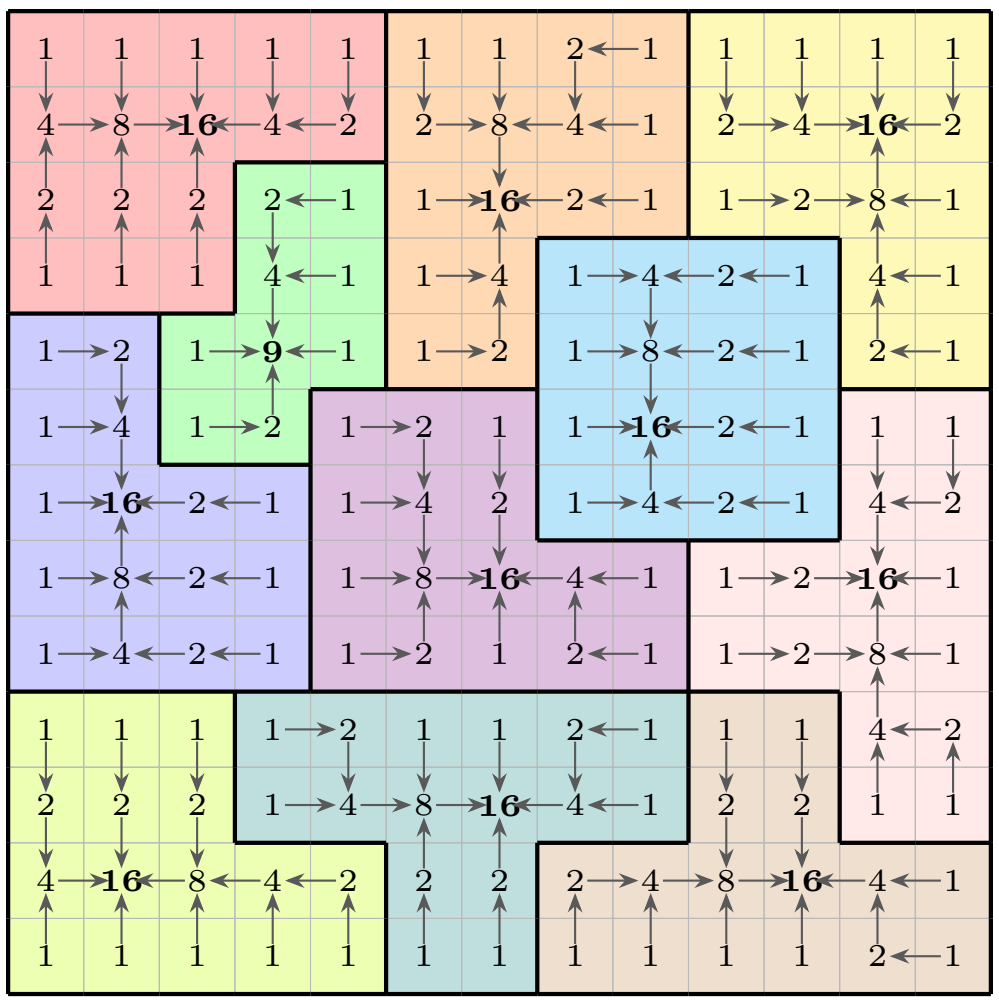

\centering
%
\caption{A tiling of $\cR_{13,13}$ into $11$ tiles (ten tiles of $16$ cells and one of $9$ cells), after J.~Blasselle; each tile was checked by a program.}
\label{fig:sq-13}
\end{figure}

\begin{proof}
The lower bound is the volume bound. The bases $n\in\{1,2,3,4,6,7,8,13\}$ are tiled with $\lceil n^2/16\rceil$ tiles: one tile for $n\le4$, four $4\times4$ squares for $n=8$, and the tilings of Figures~\ref{fig:sq-bases} and~\ref{fig:sq-13} for $n=6,7,13$ ($3$, $4$ and $11$ tiles; the tiling of $13\times13$ is that of a note by J.~Blasselle). For $n\ge9$, $n\ne13$, the frame lemma applied to $n-8\ge1$, $n-8\ne5$, concludes by induction. The eight bases cover all classes modulo $8$; the class of $5$ is reached only from $13$, which is why $13\times13$ is a base.
\end{proof}

\section{Heights at most $4$}\label{subsec:sq-small}

\begin{proposition}[MWW]\label{prop:sq-124}
For $m\in\{1,2,4\}$ and $n\ge1$, $\at(\cR_{m,n})=\lceil n/4\rceil$. \stH
\end{proposition}

\begin{figure}[H]
\centering
\resizebox{\textwidth}{!}{\input{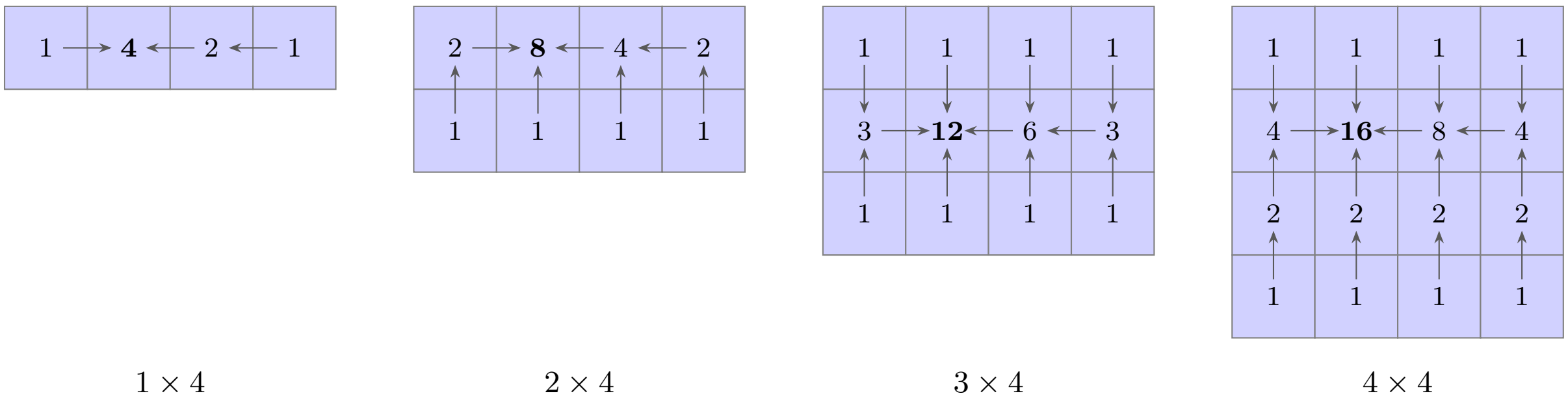}}
\caption{The folding of a strip of height $m\le4$: each column is first gathered onto one cell, then the row of four column stacks collapses as a path of four cells. A block $m\times4$ gives one stack of $4m$ tokens, and a strip $m\times n$ is cut into $\lceil n/4\rceil$ such blocks (the last one possibly shorter). For $m=3$ the stack has only $12$ tokens, whereas $16$ fit in height $3$ (Figure~\ref{fig:sq-3x8}). Same conventions as in Figure~\ref{fig:sq-16}.}
\label{fig:sq-fold}
\end{figure}

\begin{proof}
Fold, then cut the path into blocks of four cells, each of which collapses ($1\to2$, $4\to3$, $3\to2$): each block $m\times4$ is gathered into one stack of $4m$ tokens (Figure~\ref{fig:sq-fold}). Conversely, the maximum degree is $2$, $3$, $4$, so a stack has at most $4m$ tokens.
\end{proof}

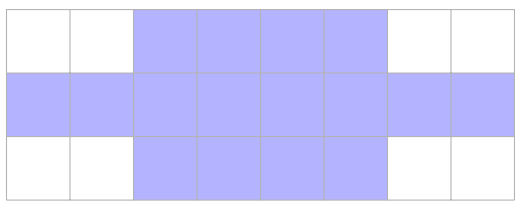
\begin{figure}[H]
\centering
\begin{tikzpicture}[scale=0.42]
\foreach \x/\y in {2/2,3/2,4/2,5/2,0/1,1/1,2/1,3/1,4/1,5/1,6/1,7/1,2/0,3/0,4/0,5/0}
  \fill[blue!30] (\x,\y) rectangle (\x+1,\y+1);
\draw[step=1,gray!60,very thin] (0,0) grid (8,3);
\end{tikzpicture}
\caption{A stack of $16$ tokens in $\cR_{3,8}$ with $8$ central cells.}
\label{fig:sq-3x8}
\end{figure}

Folding also gives $\at(\cR_{3,n})\le\lceil n/4\rceil$, but the counting argument fails for $m=3$: a stack can have $16$ tokens, more than the $12$ tokens of four columns (Figure~\ref{fig:sq-3x8}). MWW prove the lower bound by a long case analysis; we replace it by a single inequality. Write $t_x,c_x,b_x$ for the top, central and bottom cells of column $x$; top and bottom cells are \emph{boundary} cells. For a tile $P$, let $b(P)$ and $c(P)$ be its numbers of boundary and central cells, and $h(P)=b(P)-c(P)$ its \emph{excess}.

\begin{lemma}[Excess]\label{lem:excess}
Every tile $T$ of $\cR_{3,n}$ satisfies $h(T)\le4$. \stH
\end{lemma}

\begin{theorem}[MWW]\label{thm:sq-3}
$\at(\cR_{3,n})=\lceil n/4\rceil$ for every $n\ge1$. \stH
\end{theorem}

\begin{proof}
The upper bound is the folding. For a partition into $k$ tiles, each column contributes $2-1=1$ to $\sum_ih(T_i)$, so $n\le4k$ by Lemma~\ref{lem:excess}.
\end{proof}

In terms of Lemma~\ref{lem:weights}, this is the weighting $+1,-1,+1$ of the three rows; with non-negative weights the best bound is only about $n/5.2$.

\begin{proof}[Proof of Lemma~\ref{lem:excess}]
Let $r$ be the root of $T$.

\emph{Case 1: $r$ is a boundary cell.} Then $r$ has at most three neighbours and $|T|\le8$. If $c(T)=0$, $T$ lies in one boundary row and $|T|\le4$. If $c(T)\ge2$, then $h(T)\le8-4$. If $c(T)=1$, let $c$ be the central cell; its single top neighbour forces the top cells of $T$ to form a segment $S\ni r$. If $r$ is not above $c$, its children are among its two horizontal neighbours and $|T|\le4$. If $r$ is above $c$, its children are the left part of $S$, the right part of $S$ and the stack of $c$; each of their roots has a single available direction, so each has at most $2$ cells, and the ladder condition gives $|T|\le6$, i.e.\ $h(T)\le4$.

\emph{Case 2: $r=c_0$ is central.} Its children are tiles $U,D,L,R$ rooted at $t_0,b_0,c_{-1},c_1$ (possibly absent, with size and excess $0$), pairwise disjoint, and
\begin{equation}\label{eq:excess}
h(T)=-1+h(U)+h(D)+h(L)+h(R).
\end{equation}
\emph{Shape of $U$:} $t_0$ can only absorb $t_{-1}$ and $t_1$, with sizes $1$ then at most $2$; so $U$ is $\{t_0\}$ ($h=1$), $\{t_0,t_{\pm1}\}$ ($h=2$), $\{t_{-1},t_0,t_1\}$ ($h=3$), or $\{t_{-1},t_0,t_1,z\}$ with $z=t_{\pm2}$ ($h=4$) or $z=c_{\pm1}$ ($h=2$). In particular $h(U)\le|U|$, and $|U|\ge3$ implies $t_{\pm1}\in U$. The same holds for $D$.

\emph{Bounds for $L$}, depending on the cells occupied by $U$ and $D$: (A) always $h(L)\le|L|-2$, since its root is central; (B) if exactly one of $t_{-1},b_{-1}$ is occupied, then $|L|\le4$ and $h(L)\le0$; (C) if $t_0,b_0$ are occupied and $t_{-1},b_{-1}$ free, then $h(L)\le2$; (D) if $t_{-1},b_{-1}$ are occupied, then $L\subseteq\{c_{-1},c_{-2}\}$ and $h(L)\le-1$. For (B), say $t_{-1}$ is occupied: the root has at most two children, from $b_{-1}$ and from $c_{-2}$, of sizes $1$ and at most $2$, and the excess of each is at most $1$ or $2$ (from $b_{-1}$) and $-1$ or $0$ (from $c_{-2}$). For (C), $L$ cannot cross column $0$, so the children from $t_{-1}$, $b_{-1}$ lie in $\{t_{-1},t_{-2}\}$ and $\{b_{-1},b_{-2}\}$ and their excess equals their size; with $L'$ the child from $c_{-2}$: if $L'$ is absent, $h(L)\le-1+1+2$; if both other children have size $2$, (D) applies to $L'$ and $h(L)\le-1+4-1$; if exactly one has size $2$, (B) applies to $L'$ and $h(L)\le-1+2+1+0$; otherwise $|L'|\le3$, $h(L')\le1$ by (A), and $h(L)\le2$. The same holds for $R$.

We conclude with~\eqref{eq:excess}, up to symmetry; one child has size $1$.
\begin{itemize}
\item $U,D$ absent: two children of sizes $1$ and $\le2$, so $h(T)\le-2$.
\item $U$ present, $D$ absent: if $|U|\ge3$, (B) applies to $L,R$ and $h(T)\le3$; if $|U|=2$ with $t_1\in U$, (B) applies to $R$ and $|L|\le4$ gives $h(L)\le2$, so $h(T)\le3$; if $|U|=1$, the sizes of $L,R$ are at most $2$ and $4$, so $h(T)\le2$ by (A).
\item $U,D$ present: if $|U|=|D|=1$, (C) applies to $L,R$, the smaller has at most $3$ cells and excess $\le1$, and $h(T)\le4$; if $|U|=2$ and $|D|=1$, (B) applies to $R$ and (C) to $L$: $h(T)\le4$; if $|U|=|D|=2$ on the same side, (D) applies to $R$, (C) to $L$, and the child of size $1$ has excess $-1$: $h(T)\le4$; if $|U|=|D|=2$ on opposite sides, (B) applies to $L,R$: $h(T)\le3$; if $|U|\ge3$ and $|D|=1$: $h(T)\le-1+4+1=4$; if $|U|\ge3$ and $|D|=2$: $h(T)\le-1+6-1=4$; if $|U|,|D|\ge3$, (D) applies to $L,R$, whose sizes are $1,1$ (then $h(U)+h(D)\le7$) or $1,2$ (excesses $-1,-2$), and $h(T)\le4$.\qedhere
\end{itemize}
\end{proof}

\begin{remark}[Other proofs for height $3$]
The excess lemma was found through a computer proof. A potential certificate with $(A,B,K)=(4,1,0)$ on the $531$ states of the strip of height $3$ (see Theorem~\ref{thm:sq-6} for the definition) proves $\at(\cR_{3,n})\ge n/4$; the linear potential $\varphi(s)=$ (number of boundary cells sticking out) $-$ (number of central cells sticking out) satisfies all $3\,074$ transition inequalities, and telescoping it stack by stack gives exactly Lemma~\ref{lem:excess}. A program confirms the maximum of $h(T)$: by size $s=1,\dots,8$ for a root on the boundary, $1,2,3,4,3,4,3,4$; by size $s=1,\dots,16$ for a central root, $-1,0,1,2,1,2,3,4,3,4,3,4,3,4,3,4$. A naive recursion that only keeps the type of the root and the direction of its parent proves the lemma for boundary roots and for central roots up to $10$ tokens, but gives bounds $5$ to $8$ beyond: the disjointness of the children, used in the proof above, is necessary.
\end{remark}

For $m=4,5,6$ the best weighting of the rows gives slopes $1/4$, $1/3$ and $3/8$: the counting bound for $m=4,6$, and for $m=5$ the bound $\lceil n/3\rceil$ of MWW, strictly below $13/38$. The excess lemma is special to height $3$.

\section{Width six}\label{subsec:sq-six}

MWW proved that $\at(\cR_{6,n})=\lceil6n/16\rceil$ if $n\equiv1,3,4,6\pmod 8$ and $\lceil6n/16\rceil+1$ otherwise, for $n\ge6$; in one piece:

\begin{theorem}[MWW]\label{thm:sq-6}
For every $n\ge6$, $\at(\cR_{6,n})=\lceil(3n+4)/8\rceil$; and $\at(\cR_{6,n})=2,2,2,2,3$ for $n=1,\dots,5$. \stH\ (the lower bound is proved by hand in MWW; we also give an independent certificate \stV).
\end{theorem}

\begin{proof}[Lower bound, by a certificate]
MWW prove the lower bound by hand: in an optimal tiling, some set of $k$ tiles covers at most $16k-8$ cells, by a case analysis on the corners of the strip. We give an independent proof by computer. As in \citet{hh5xn}, $\at(\cR_{6,n})$ is the minimum number of tiles in an exact cover of the strip by translates of the tiles of height at most $6$; scanning column by column, a \emph{state} is the set of cells of the following columns already covered. A \emph{potential certificate} with parameters $(A,B,K)$ is a function $\psi$ on states with $\psi(\emptyset)=0$ such that every one-column transition $s\to t$ placing $c$ tiles satisfies $\psi(t)\le\psi(s)+Ac-B$ if $t\ne\emptyset$ and $K\le\psi(s)+Ac-B$ if $t=\emptyset$; summing along a tiling gives $A\at-Bn\ge K$. There are $10\,170$ tile shapes of height at most $6$ and $945\,683$ reachable states; a certificate with $(A,B,K)=(8,3,4)$ is checked by a single pass over the $75\,866\,582$ transitions, by a program independent of the one that found it. Hence $8\at(\cR_{6,n})-3n\ge4$.
\end{proof}

\begin{figure}[H]
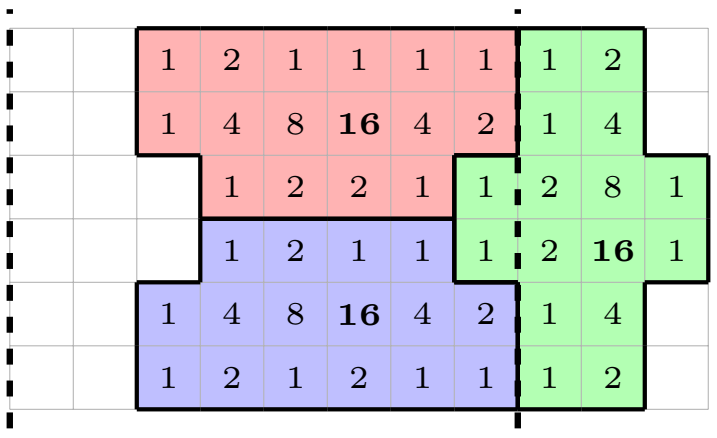

\centering

\caption{The period of $6\times n$: three stacks of $16$ tokens anchored in columns $j$ to $j+7$ (between the dashed lines). The white cells of columns $j$ to $j+2$ form the staircase frontier $S$ and are covered by the previous block; the cells beyond column $j+8$ cover the frontier of the next block.}
\label{fig:sq-six}
\end{figure}

\begin{figure}[H]
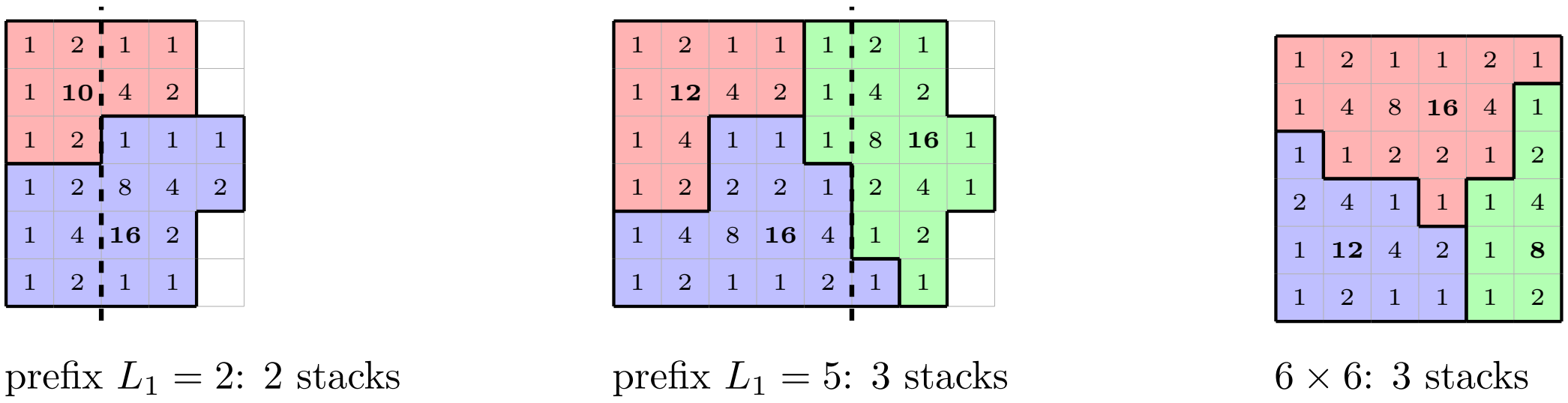

\centering
\begin{minipage}[b]{0.27\linewidth}
%
\\[1mm]{\small $6\times 6$: $3$ stacks}\end{minipage}
\caption{Prefixes from the empty state to the frontier $S$ (the dashed line is the end of column $L_1$; the cells beyond it are those of $S$), and a stacking of $6\times6$. In each cell: the number of tokens it carries just before moving; in bold: the root, with the size of the stack.}
\label{fig:sq-six-pre}
\end{figure}

\begin{figure}[H]
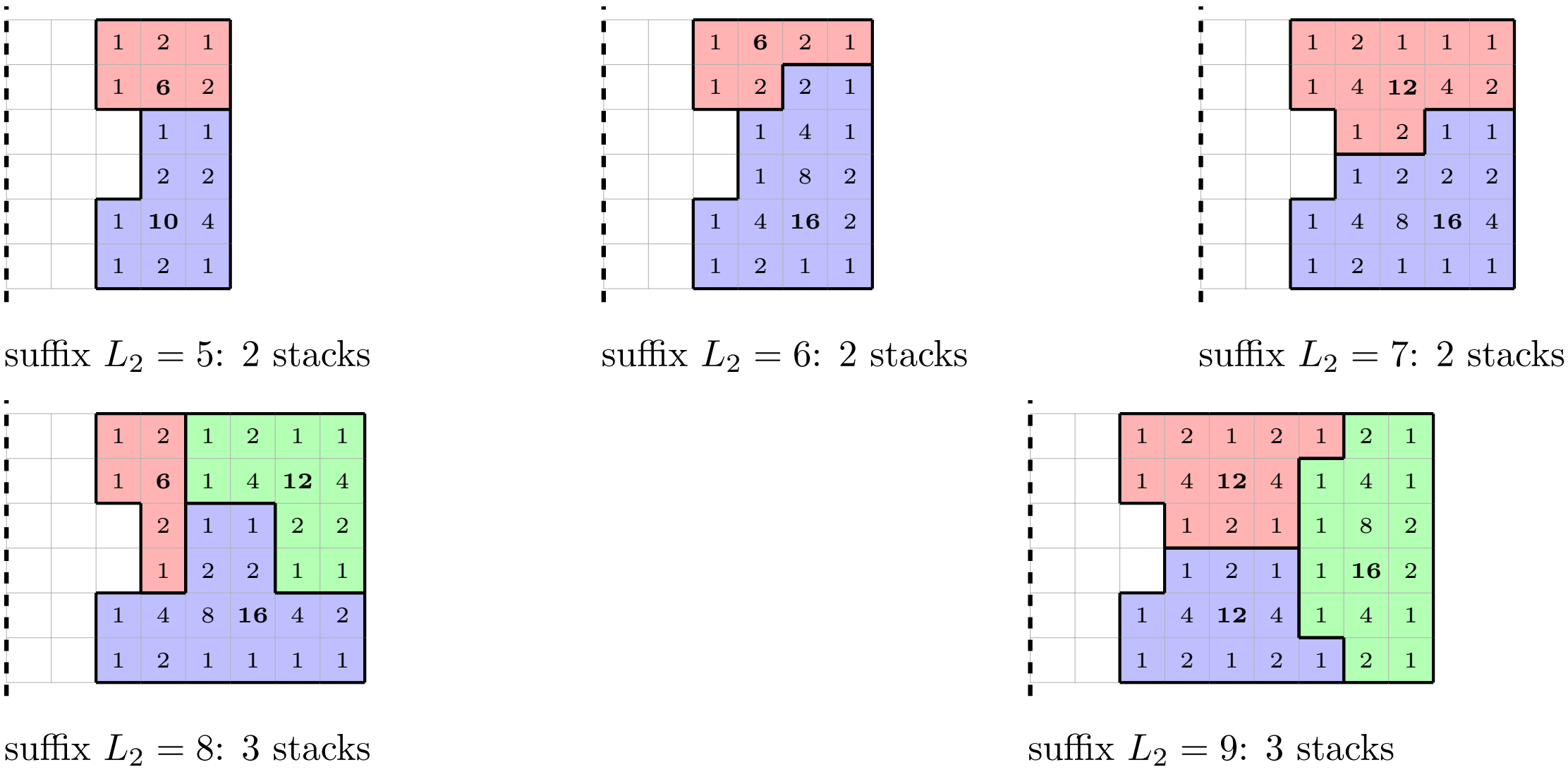

\centering
\begin{minipage}[b]{0.30\linewidth}
%
\\[1mm]{\small suffix $L_2=9$: $3$ stacks}\end{minipage}
\caption{Suffixes from the frontier $S$ to the empty state, in $L_2$ columns (the white cells are those of $S$, covered by the previous block).}
\label{fig:sq-six-suf}
\end{figure}

\begin{figure}[H]
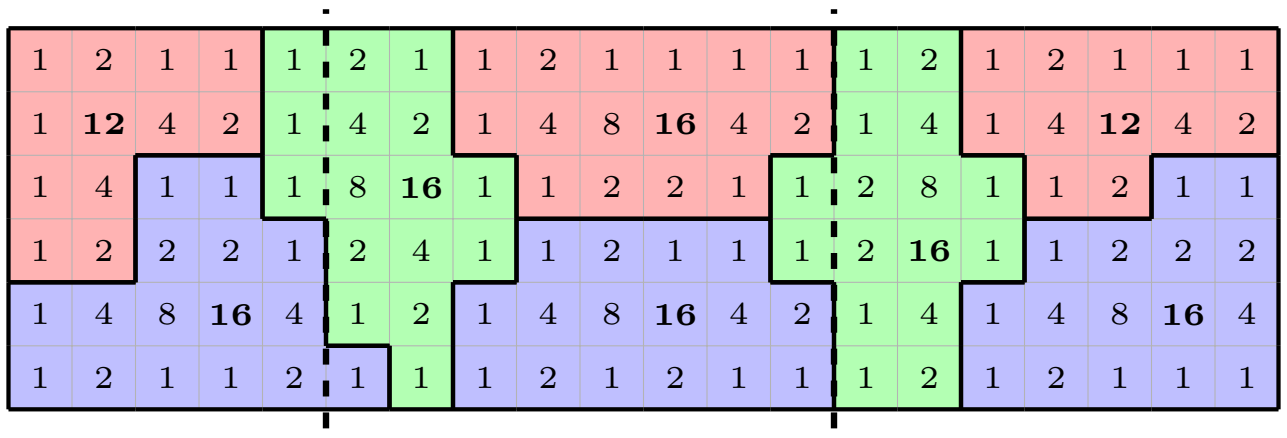

\centering
%
\caption{$\at(6\times 20)\le 8$: prefix $L_1=5$, one period, suffix $L_2=7$. Here $8\cdot 8-3\cdot 20=4$: six stacks of $16$ tokens and two of $12$.}
\label{fig:sq-six-20}
\end{figure}

\begin{proof}[Upper bound]
Juxtaposition cannot work, since $\cR_{6,8}$ needs $4$ stacks while one needs $3$ per $8$ columns. Among the transitions for which the certificate is tight, there is a cycle of length $8$ through the staircase state $S$ (all cells of the next two columns and the two middle cells of the third one), placing $3$ tiles of $16$ cells; inserting it along the frontier $S$ gives $\at(\cR_{6,n+8})\le\at(\cR_{6,n})+3$. Two prefixes (from the empty state to $S$ in $2$ and $5$ columns, with $2$ and $3$ stacks) and five suffixes (from $S$ to the empty state in $5,6,7$ columns with $2$ stacks, and in $8,9$ columns with $3$ stacks) cover all residues of $n$ modulo $8$ for $n\ge7$; $\cR_{6,6}$ takes $3$ stacks. All pieces are drawn in Figures~\ref{fig:sq-six} to~\ref{fig:sq-six-20} and can be checked by hand; for $6\le n\le100$ the resulting tilings were replayed move by move by an independent program.
\end{proof}

\begin{remark}[No weighting proof]\label{rem:sq-frac6}
The linear relaxation of the exact cover problem on the strip $\cR_{6,n}$ (arbitrary real weights on the cells, every placed tile of weight at most $1$) has value $4$, $5.825$, $6.95$ and $8.825$ for $n=10,15,18,23$, whereas $\at(\cR_{6,n})=5,7,8,10$: for these $n$ no weighting of the cells of any kind proves the lower bound, which explains why MWW's proof has to use integrality.
\end{remark}

\begin{remark}[A longer period for $6\times n$]
The first period found for $6\times n$ had $16$ columns and $6$ stacks of $16$ tokens, through the same staircase state $S$; with prefixes and suffixes of up to $16$ columns it gives the same values. In the graph of the transitions for which the certificate is tight ($98$ states, $191$ edges), $8$ states lie on a tight cycle of length $8$ and cost $3$, which gives the period used above; this period has the same parameters as the tile used by MWW. Juxtaposing rectangles does not work for $m=6$, since $\cR_{6,8}$ needs $4$ stacks.
\end{remark}

\section{Rectangles with both sides at least $7$}\label{subsec:sq-rect}

Call a rectangle $a\times b$ \emph{good} if $\at(\cR_{a,b})=\lceil ab/16\rceil$.

\begin{theorem}[MWW]\label{thm:sq-rect}
Every rectangle $a\times b$ with $a,b\ge7$ is good. \stH
\end{theorem}

Unlike the proof of MWW, which cuts $a\times b$ into four blocks according to the residues of $a$ and $b$ modulo $16$, ours propagates goodness from small rectangles.

\begin{lemma}[Perfect strips]\label{lem:sq-perfect}
(i) For every $m\ge7$, $\cR_{16,m}$ is a union of $m$ tiles of $16$ cells. (ii) For every even $m\ge8$, $\cR_{8,m}$ is a union of $m/2$ tiles of $16$ cells. \stH
\end{lemma}

\begin{figure}[H]
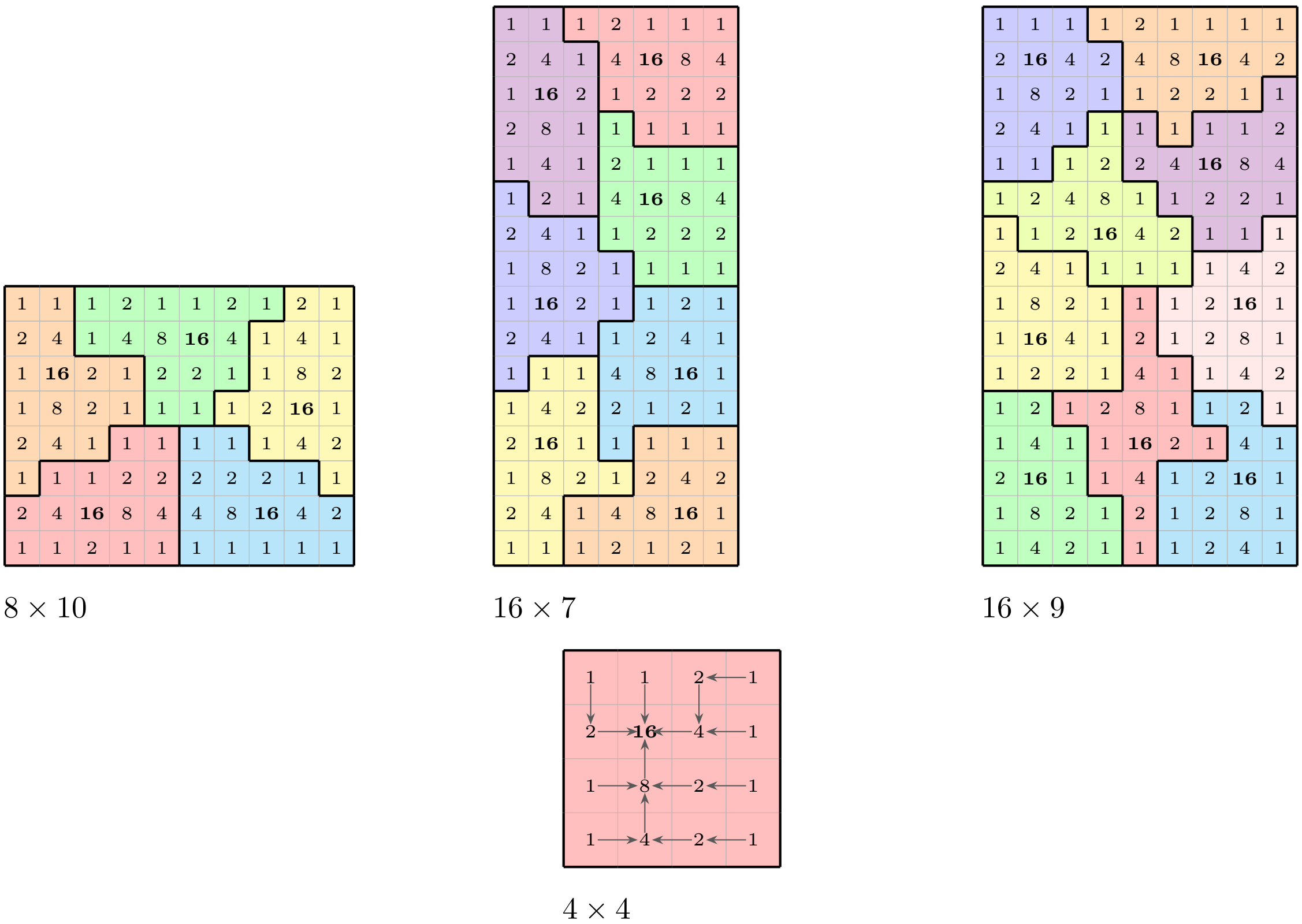

\centering
\begin{minipage}[t]{0.3\textwidth} 
\\[1mm]{\small $4\times4$}\end{minipage}
\caption{The perfect pieces ($4\times4$ at the bottom, then $8\times10$ with $5$ tiles, $16\times7$ with $7$ tiles and $16\times9$ with $9$ tiles).}
\label{fig:sq-perfect}
\end{figure}

\begin{proof}
Squares $4\times4$ tile every rectangle with both sides multiples of $4$. For (ii) with $m\equiv2\pmod4$, juxtapose a perfect tiling of $8\times10$ (five tiles) and $8\times(m-10)$. For (i), with $m\equiv3$, $1$, $2\pmod4$, juxtapose perfect tilings of $16\times7$ (seven tiles), $16\times9$ (nine tiles), or two copies of $8\times10$, with $16\times(m-7)$, $16\times(m-9)$, $16\times(m-10)$. The perfect pieces are shown in Figure~\ref{fig:sq-perfect}.
\end{proof}

\begin{lemma}[Frame for odd sides]\label{lem:sq-frame-odd}
Let $a,b\ge1$ be odd. The difference between $\cR_{a+8,b+8}$ and a copy of $\cR_{a,b}$ in a corner is a disjoint union of $\frac{a+b}{2}+4$ tiles of $16$ cells; hence if $a\times b$ is good, so is $(a+8)\times(b+8)$. \stH
\end{lemma}

\begin{figure}[H]
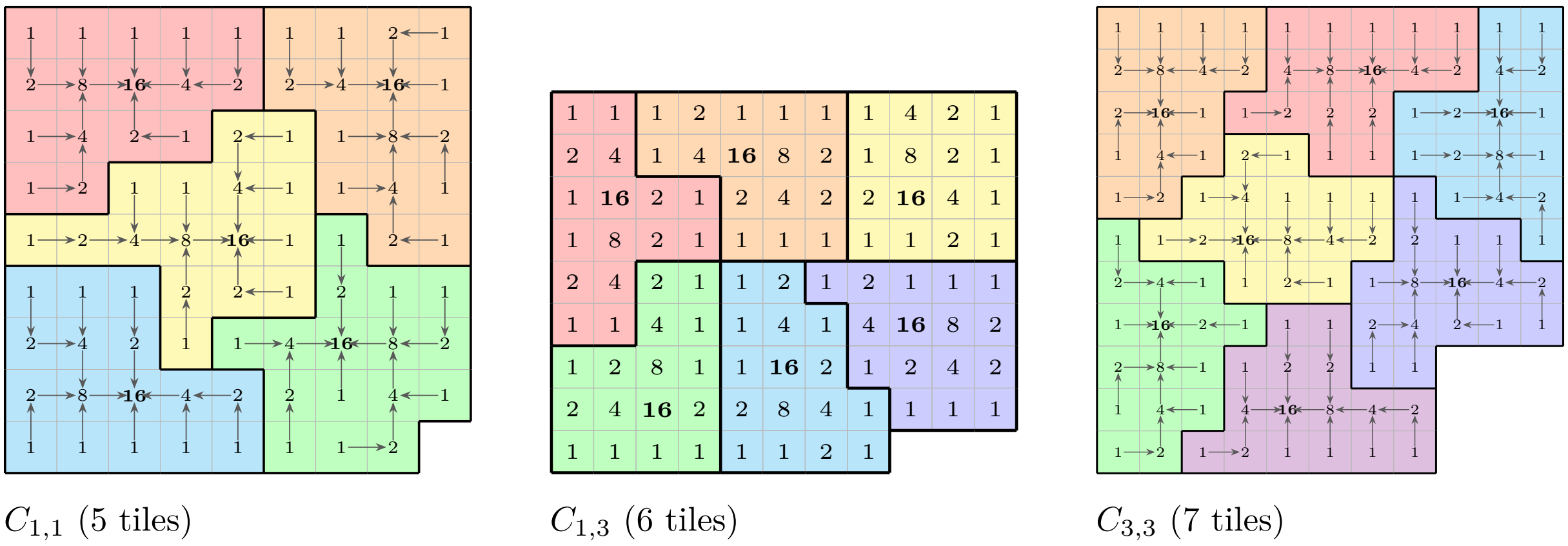

\centering
\begin{minipage}[t]{0.3\textwidth} \resizebox{\linewidth}{!}{%
}\\[1mm]{\small $C_{3,3}$ ($7$ tiles)}\end{minipage}
\caption{The corner pieces. The corner $C_{3,1}$ is the transpose of $C_{1,3}$.}
\label{fig:sq-rect-corners}
\end{figure}

\begin{proof}
With $r=a\bmod4$, $s=b\bmod4\in\{1,3\}$, the frame splits into a corner $C_{r,s}$ (an $8\times8$ square with heels of $s$ columns and $r$ rows, $64+8(r+s)$ cells) and two arms of $8\times(b-s)$ and $(a-r)\times8$ cells, tiled by $\frac{b-s}{2}+\frac{a-r}{2}$ squares $4\times4$. The corner is tiled by $4+\frac{r+s}{2}$ tiles (Figure~\ref{fig:sq-rect-corners}). Finally $(a+8)(b+8)=ab+16(\frac{a+b}2+4)$.
\end{proof}

\begin{lemma}[Propagation rules]\label{lem:sq-rules}
($R_8$) If $a\ge8$ is even and $a\times b$ is good, so is $a\times(b+8)$. ($R_{16}$) If $a\ge7$ and $a\times b$ is good, so is $a\times(b+16)$. ($R_{\mathrm{frame}}$) If $a,b$ are odd and $a\times b$ is good, so is $(a+8)\times(b+8)$. ($R_{\mathrm{cut}}$) If $a\times b$ splits into two good rectangles whose values $\lceil\cdot/16\rceil$ add up to $\lceil ab/16\rceil$, it is good. \stH
\end{lemma}

\begin{proof}
Lemmas~\ref{lem:sq-perfect} and~\ref{lem:sq-frame-odd}, with $\lceil a(b+8)/16\rceil=\lceil ab/16\rceil+a/2$ and $\lceil a(b+16)/16\rceil=\lceil ab/16\rceil+a$, and the volume bound.
\end{proof}

\begin{proof}[Proof of Theorem~\ref{thm:sq-rect}]
By induction on $a+b$, with $7\le a\le b$. If $b\ge23$, apply $R_{16}$ to $a\times(b-16)$. The $136$ rectangles with $7\le a\le b\le22$ are each obtained from a square (Theorem~\ref{thm:sq-nn}), a perfect strip, one of $19$ base rectangles tiled explicitly (Figures~\ref{fig:sq-rect-bases} to~\ref{fig:sq-rect-bases-4}), or a rectangle of smaller area by one of the rules; the complete list is given in Appendix~\ref{app:sq}. The bases are $7\times8$, $7\times9$, \dots, $7\times15$, $8\times9$, $9\times10$, \dots, $9\times13$, $10\times11$, \dots, $10\times14$, $11\times13$ and $13\times17$.
\end{proof}

\begin{figure}[H]
\centering
\begin{minipage}[t]{0.48\textwidth}
%
\\[1mm]{\small $7\times12$ : $6$ tiles (12, 12, 14, 14, 16, 16)}
\end{minipage}
\caption{Base rectangles (1/4). In parentheses: the sizes of the stacks.}
\label{fig:sq-rect-bases}
\end{figure}

\begin{figure}[H]
\centering
\begin{minipage}[t]{0.48\textwidth}
%
\\[1mm]{\small $9\times12$ : $7$ tiles (12, 16, 16, 16, 16, 16, 16)}
\end{minipage}
\caption{Base rectangles (2/4). In parentheses: the sizes of the stacks.}
\label{fig:sq-rect-bases-2}
\end{figure}

\begin{figure}[H]
\centering
\begin{minipage}[t]{0.48\textwidth}
%
\\[1mm]{\small $11\times13$ : $9$ tiles (15, 16, 16, 16, 16, 16, 16, 16, 16)}
\end{minipage}
\caption{Base rectangles (3/4). In parentheses: the sizes of the stacks.}
\label{fig:sq-rect-bases-3}
\end{figure}

\begin{figure}[H]
\centering
\begin{minipage}[t]{0.48\textwidth}
%
\\[1mm]{\small $13\times17$ : $14$ tiles (13, 16, 16, 16, 16, 16, 16, 16, 16, 16, 16, 16, 16, 16)}
\end{minipage}
\caption{Base rectangles (4/4). In parentheses: the sizes of the stacks.}
\label{fig:sq-rect-bases-4}
\end{figure}

Every base tiling was replayed tile by tile by a program checking the golden rule; the list of Appendix~\ref{app:sq} was produced and checked by a program (parity, sizes, numbers of tiles).
\section{Width five}\label{subsec:sq-five}

The deep-tokens argument below is the special case $j=4$ of Lemma~\ref{lem:profile}, given here with a direct proof.

\begin{lemma}[Deep tokens]\label{lem:deep}
A stack containing the tokens of two cells other than its root, each of which moved at least $j\ge1$ times, has at least $3\cdot2^{j-1}$ tokens. In particular, on the square grid, two cells at distance at least $4$ from the root of a stack cannot both belong to it. \stH
\end{lemma}

\begin{proof}
By induction on $j$; for $j=1$ the stack contains the root and the two cells. For $j\ge2$, both tokens reach the root $u$ with stacks of neighbours of $u$, in which they already moved at least $j-1$ times; by Lemma~\ref{lem:range} each such stack has at least $2^{j-1}$ tokens. If they come with the same stack, it has at least $3\cdot2^{j-2}$ tokens by induction, and $u$ carries at least as many before absorbing it. If they come with two different stacks, $u$ carries at least $2^{j-1}$ tokens when the first one arrives, and then receives both: at least $3\cdot2^{j-1}$. For $j=4$ this gives $24>16$.
\end{proof}

\begin{theorem}\label{thm:sq-55}
$\at(\cR_{5,5})=3$. \stH
\end{theorem}

\begin{figure}[H]
\centering
\begin{tikzpicture}[>={Stealth[length=1.3mm]}]
\fill[orange!30] (-0.310,2.170) rectangle +(0.620,0.620);
\fill[orange!30] (0.310,2.170) rectangle +(0.620,0.620);
\fill[orange!30] (0.930,2.170) rectangle +(0.620,0.620);
\fill[orange!30] (1.550,2.170) rectangle +(0.620,0.620);
\fill[red!25] (2.170,2.170) rectangle +(0.620,0.620);
\fill[orange!30] (-0.310,1.550) rectangle +(0.620,0.620);
\fill[orange!30] (0.310,1.550) rectangle +(0.620,0.620);
\fill[orange!30] (0.930,1.550) rectangle +(0.620,0.620);
\fill[orange!30] (1.550,1.550) rectangle +(0.620,0.620);
\fill[orange!30] (2.170,1.550) rectangle +(0.620,0.620);
\fill[orange!30] (-0.310,0.930) rectangle +(0.620,0.620);
\fill[orange!30] (0.310,0.930) rectangle +(0.620,0.620);
\fill[orange!30] (0.930,0.930) rectangle +(0.620,0.620);
\fill[orange!30] (1.550,0.930) rectangle +(0.620,0.620);
\fill[orange!30] (2.170,0.930) rectangle +(0.620,0.620);
\fill[orange!30] (-0.310,0.310) rectangle +(0.620,0.620);
\fill[orange!30] (0.310,0.310) rectangle +(0.620,0.620);
\fill[yellow!35] (0.930,0.310) rectangle +(0.620,0.620);
\fill[yellow!35] (1.550,0.310) rectangle +(0.620,0.620);
\fill[yellow!35] (2.170,0.310) rectangle +(0.620,0.620);
\fill[yellow!35] (-0.310,-0.310) rectangle +(0.620,0.620);
\fill[yellow!35] (0.310,-0.310) rectangle +(0.620,0.620);
\fill[yellow!35] (0.930,-0.310) rectangle +(0.620,0.620);
\fill[yellow!35] (1.550,-0.310) rectangle +(0.620,0.620);
\fill[yellow!35] (2.170,-0.310) rectangle +(0.620,0.620);
\draw[gray!55,very thin] (-0.310,2.170) rectangle +(0.620,0.620);
\draw[gray!55,very thin] (0.310,2.170) rectangle +(0.620,0.620);
\draw[gray!55,very thin] (0.930,2.170) rectangle +(0.620,0.620);
\draw[gray!55,very thin] (1.550,2.170) rectangle +(0.620,0.620);
\draw[gray!55,very thin] (2.170,2.170) rectangle +(0.620,0.620);
\draw[gray!55,very thin] (-0.310,1.550) rectangle +(0.620,0.620);
\draw[gray!55,very thin] (0.310,1.550) rectangle +(0.620,0.620);
\draw[gray!55,very thin] (0.930,1.550) rectangle +(0.620,0.620);
\draw[gray!55,very thin] (1.550,1.550) rectangle +(0.620,0.620);
\draw[gray!55,very thin] (2.170,1.550) rectangle +(0.620,0.620);
\draw[gray!55,very thin] (-0.310,0.930) rectangle +(0.620,0.620);
\draw[gray!55,very thin] (0.310,0.930) rectangle +(0.620,0.620);
\draw[gray!55,very thin] (0.930,0.930) rectangle +(0.620,0.620);
\draw[gray!55,very thin] (1.550,0.930) rectangle +(0.620,0.620);
\draw[gray!55,very thin] (2.170,0.930) rectangle +(0.620,0.620);
\draw[gray!55,very thin] (-0.310,0.310) rectangle +(0.620,0.620);
\draw[gray!55,very thin] (0.310,0.310) rectangle +(0.620,0.620);
\draw[gray!55,very thin] (0.930,0.310) rectangle +(0.620,0.620);
\draw[gray!55,very thin] (1.550,0.310) rectangle +(0.620,0.620);
\draw[gray!55,very thin] (2.170,0.310) rectangle +(0.620,0.620);
\draw[gray!55,very thin] (-0.310,-0.310) rectangle +(0.620,0.620);
\draw[gray!55,very thin] (0.310,-0.310) rectangle +(0.620,0.620);
\draw[gray!55,very thin] (0.930,-0.310) rectangle +(0.620,0.620);
\draw[gray!55,very thin] (1.550,-0.310) rectangle +(0.620,0.620);
\draw[gray!55,very thin] (2.170,-0.310) rectangle +(0.620,0.620);
\draw[thick] (2.170,2.170) -- (2.170,2.790);
\draw[thick] (2.790,2.170) -- (2.790,2.790);
\draw[thick] (2.170,2.170) -- (2.790,2.170);
\draw[thick] (2.790,1.550) -- (2.790,2.170);
\draw[thick] (0.930,0.930) -- (1.550,0.930);
\draw[thick] (1.550,0.930) -- (2.170,0.930);
\draw[thick] (2.790,0.930) -- (2.790,1.550);
\draw[thick] (2.170,0.930) -- (2.790,0.930);
\draw[thick] (-0.310,0.310) -- (0.310,0.310);
\draw[thick] (0.930,0.310) -- (0.930,0.930);
\draw[thick] (0.310,0.310) -- (0.930,0.310);
\draw[thick] (2.790,0.310) -- (2.790,0.930);
\draw[thick] (-0.310,-0.310) -- (0.310,-0.310);
\draw[thick] (0.310,-0.310) -- (0.930,-0.310);
\draw[thick] (0.930,-0.310) -- (1.550,-0.310);
\draw[thick] (1.550,-0.310) -- (2.170,-0.310);
\draw[thick] (2.790,-0.310) -- (2.790,0.310);
\draw[thick] (2.170,-0.310) -- (2.790,-0.310);
\draw[thick] (-0.310,2.790) -- (0.310,2.790);
\draw[thick] (-0.310,2.170) -- (-0.310,2.790);
\draw[thick] (0.310,2.790) -- (0.930,2.790);
\draw[thick] (0.930,2.790) -- (1.550,2.790);
\draw[thick] (1.550,2.790) -- (2.170,2.790);
\draw[thick] (2.170,2.790) -- (2.790,2.790);
\draw[thick] (-0.310,1.550) -- (-0.310,2.170);
\draw[thick] (-0.310,0.930) -- (-0.310,1.550);
\draw[thick] (-0.310,0.310) -- (-0.310,0.930);
\draw[thick] (-0.310,-0.310) -- (-0.310,0.310);
\node[font=\tiny] at (0.000,2.480) {1};
\node[font=\tiny] at (0.620,2.480) {1};
\node[font=\tiny] at (1.240,2.480) {2};
\node[font=\tiny] at (1.860,2.480) {1};
\node[font=\tiny] at (2.480,2.480) {\textbf{1}};
\node[font=\tiny] at (0.000,1.860) {2};
\node[font=\tiny] at (0.620,1.860) {8};
\node[font=\tiny] at (1.240,1.860) {\textbf{16}};
\node[font=\tiny] at (1.860,1.860) {4};
\node[font=\tiny] at (2.480,1.860) {1};
\node[font=\tiny] at (0.000,1.240) {1};
\node[font=\tiny] at (0.620,1.240) {4};
\node[font=\tiny] at (1.240,1.240) {1};
\node[font=\tiny] at (1.860,1.240) {2};
\node[font=\tiny] at (2.480,1.240) {1};
\node[font=\tiny] at (0.000,0.620) {1};
\node[font=\tiny] at (0.620,0.620) {2};
\node[font=\tiny] at (1.240,0.620) {1};
\node[font=\tiny] at (1.860,0.620) {2};
\node[font=\tiny] at (2.480,0.620) {1};
\node[font=\tiny] at (0.000,0.000) {1};
\node[font=\tiny] at (0.620,0.000) {2};
\node[font=\tiny] at (1.240,0.000) {4};
\node[font=\tiny] at (1.860,0.000) {\textbf{8}};
\node[font=\tiny] at (2.480,0.000) {1};
\draw[->,gray!70!black,shorten >=2.3pt,shorten <=2.3pt] (0.000,2.480) -- (0.000,1.860);
\draw[->,gray!70!black,shorten >=2.3pt,shorten <=2.3pt] (0.620,2.480) -- (0.620,1.860);
\draw[->,gray!70!black,shorten >=2.3pt,shorten <=2.3pt] (1.240,2.480) -- (1.240,1.860);
\draw[->,gray!70!black,shorten >=2.3pt,shorten <=2.3pt] (1.860,2.480) -- (1.240,2.480);
\draw[->,gray!70!black,shorten >=2.3pt,shorten <=2.3pt] (0.000,1.860) -- (0.620,1.860);
\draw[->,gray!70!black,shorten >=2.3pt,shorten <=2.3pt] (0.620,1.860) -- (1.240,1.860);
\draw[->,gray!70!black,shorten >=2.3pt,shorten <=2.3pt] (1.860,1.860) -- (1.240,1.860);
\draw[->,gray!70!black,shorten >=2.3pt,shorten <=2.3pt] (2.480,1.860) -- (1.860,1.860);
\draw[->,gray!70!black,shorten >=2.3pt,shorten <=2.3pt] (0.000,1.240) -- (0.620,1.240);
\draw[->,gray!70!black,shorten >=2.3pt,shorten <=2.3pt] (0.620,1.240) -- (0.620,1.860);
\draw[->,gray!70!black,shorten >=2.3pt,shorten <=2.3pt] (1.240,1.240) -- (1.240,1.860);
\draw[->,gray!70!black,shorten >=2.3pt,shorten <=2.3pt] (1.860,1.240) -- (1.860,1.860);
\draw[->,gray!70!black,shorten >=2.3pt,shorten <=2.3pt] (2.480,1.240) -- (1.860,1.240);
\draw[->,gray!70!black,shorten >=2.3pt,shorten <=2.3pt] (0.000,0.620) -- (0.620,0.620);
\draw[->,gray!70!black,shorten >=2.3pt,shorten <=2.3pt] (0.620,0.620) -- (0.620,1.240);
\draw[->,gray!70!black,shorten >=2.3pt,shorten <=2.3pt] (1.240,0.620) -- (1.240,0.000);
\draw[->,gray!70!black,shorten >=2.3pt,shorten <=2.3pt] (1.860,0.620) -- (1.860,0.000);
\draw[->,gray!70!black,shorten >=2.3pt,shorten <=2.3pt] (2.480,0.620) -- (1.860,0.620);
\draw[->,gray!70!black,shorten >=2.3pt,shorten <=2.3pt] (0.000,0.000) -- (0.620,0.000);
\draw[->,gray!70!black,shorten >=2.3pt,shorten <=2.3pt] (0.620,0.000) -- (1.240,0.000);
\draw[->,gray!70!black,shorten >=2.3pt,shorten <=2.3pt] (1.240,0.000) -- (1.860,0.000);
\draw[->,gray!70!black,shorten >=2.3pt,shorten <=2.3pt] (2.480,0.000) -- (1.860,0.000);
\end{tikzpicture}
\caption{A partition of $\cR_{5,5}$ into three stacks of $1$, $8$ and $16$ tokens. In each cell: the number of tokens it carries just before moving; in bold, the roots with the sizes of the stacks.}
\label{fig:sq-55}
\end{figure}
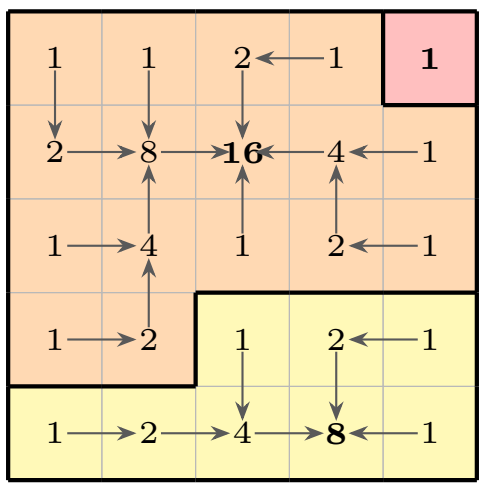

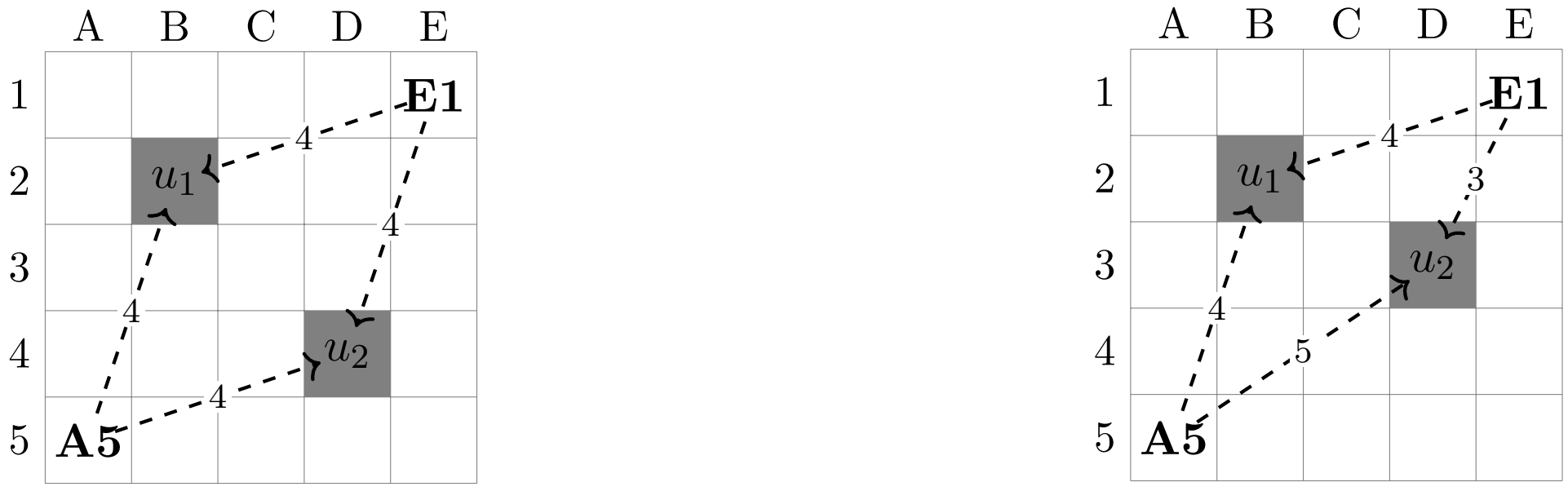
\begin{figure}[H]
\centering
\begin{minipage}{0.45\textwidth}
\textbf{Case 1: $\{u_1,u_2\}=\{B2,D4\}$}\par\vspace{3mm}
\begin{tikzpicture}[scale=0.7]
\draw[step=1cm,gray,very thin] (0,0) grid (5,5);
\draw (0.5,5.3) node {\small A};
\draw (1.5,5.3) node {\small B};
\draw (2.5,5.3) node {\small C};
\draw (3.5,5.3) node {\small D};
\draw (4.5,5.3) node {\small E};
\draw (-0.3,4.5) node {\small 1};
\draw (-0.3,3.5) node {\small 2};
\draw (-0.3,2.5) node {\small 3};
\draw (-0.3,1.5) node {\small 4};
\draw (-0.3,0.5) node {\small 5};
\fill[black!50] (1,3) rectangle (2,4);
\node at (1.50,3.50) {$u_1$};
\fill[black!50] (3,1) rectangle (4,2);
\node at (3.50,1.50) {$u_2$};
\node at (0.50,0.50) {\textbf{A5}};
\node at (4.50,4.50) {\textbf{E1}};
\draw[->,thick,dashed] (0.60,0.81) -- (1.40,3.19) node[midway,fill=white,inner sep=1pt,font=\scriptsize] {4};
\draw[->,thick,dashed] (0.81,0.60) -- (3.19,1.40) node[midway,fill=white,inner sep=1pt,font=\scriptsize] {4};
\draw[->,thick,dashed] (4.40,4.19) -- (3.60,1.81) node[midway,fill=white,inner sep=1pt,font=\scriptsize] {4};
\draw[->,thick,dashed] (4.19,4.40) -- (1.81,3.60) node[midway,fill=white,inner sep=1pt,font=\scriptsize] {4};
\end{tikzpicture}
\end{minipage}\hfill
\begin{minipage}{0.45\textwidth}
\textbf{Case 2: $u_1=B2$, $u_2=D3$}\par\vspace{3mm}
\begin{tikzpicture}[scale=0.7]
\draw[step=1cm,gray,very thin] (0,0) grid (5,5);
\draw (0.5,5.3) node {\small A};
\draw (1.5,5.3) node {\small B};
\draw (2.5,5.3) node {\small C};
\draw (3.5,5.3) node {\small D};
\draw (4.5,5.3) node {\small E};
\draw (-0.3,4.5) node {\small 1};
\draw (-0.3,3.5) node {\small 2};
\draw (-0.3,2.5) node {\small 3};
\draw (-0.3,1.5) node {\small 4};
\draw (-0.3,0.5) node {\small 5};
\fill[black!50] (1,3) rectangle (2,4);
\node at (1.50,3.50) {$u_1$};
\fill[black!50] (3,2) rectangle (4,3);
\node at (3.50,2.50) {$u_2$};
\node at (0.50,0.50) {\textbf{A5}};
\node at (4.50,4.50) {\textbf{E1}};
\draw[->,thick,dashed] (0.60,0.81) -- (1.40,3.19) node[midway,fill=white,inner sep=1pt,font=\scriptsize] {4};
\draw[->,thick,dashed] (0.77,0.68) -- (3.23,2.32) node[midway,fill=white,inner sep=1pt,font=\scriptsize] {5};
\draw[->,thick,dashed] (4.19,4.40) -- (1.81,3.60) node[midway,fill=white,inner sep=1pt,font=\scriptsize] {4};
\draw[->,thick,dashed] (4.35,4.20) -- (3.65,2.80) node[midway,fill=white,inner sep=1pt,font=\scriptsize] {3};
\end{tikzpicture}
\end{minipage}
\caption{The two possible positions of the roots $u_1,u_2$ (grey) in the central square of $\cR_{5,5}$, up to symmetry. The dashed arrows carry the distance from the corner to the root.}
\label{fig:sq-55-cases}
\end{figure}

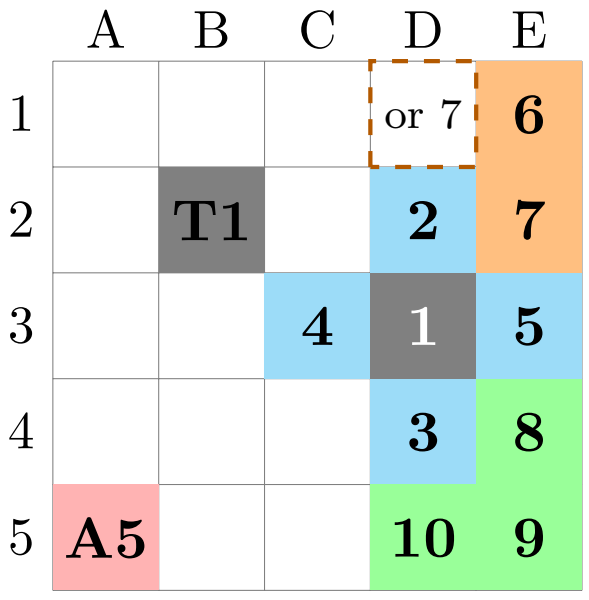
\begin{figure}[H]
\centering
\begin{tikzpicture}[scale=0.7]
\draw[step=1cm,gray,very thin] (0,0) grid (5,5);
\draw (0.5,5.3) node {\small A};
\draw (1.5,5.3) node {\small B};
\draw (2.5,5.3) node {\small C};
\draw (3.5,5.3) node {\small D};
\draw (4.5,5.3) node {\small E};
\draw (-0.3,4.5) node {\small 1};
\draw (-0.3,3.5) node {\small 2};
\draw (-0.3,2.5) node {\small 3};
\draw (-0.3,1.5) node {\small 4};
\draw (-0.3,0.5) node {\small 5};
\fill[black!50] (1,3) rectangle (2,4);
\node at (1.50,3.50) {\textbf{T1}};
\fill[black!50] (3,2) rectangle (4,3);
\node at (3.50,2.50) {\textbf{\textcolor{white}{1}}};
\fill[cyan!35] (3,3) rectangle (4,4);
\node at (3.50,3.50) {\textbf{2}};
\fill[cyan!35] (3,1) rectangle (4,2);
\node at (3.50,1.50) {\textbf{3}};
\fill[cyan!35] (2,2) rectangle (3,3);
\node at (2.50,2.50) {\textbf{4}};
\fill[cyan!35] (4,2) rectangle (5,3);
\node at (4.50,2.50) {\textbf{5}};
\fill[orange!50] (4,4) rectangle (5,5);
\node at (4.50,4.50) {\textbf{6}};
\fill[orange!50] (4,3) rectangle (5,4);
\node at (4.50,3.50) {\textbf{7}};
\fill[green!40] (4,1) rectangle (5,2);
\node at (4.50,1.50) {\textbf{8}};
\fill[green!40] (4,0) rectangle (5,1);
\node at (4.50,0.50) {\textbf{9}};
\fill[green!40] (3,0) rectangle (4,1);
\node at (3.50,0.50) {\textbf{10}};
\fill[red!30] (0,0) rectangle (1,1);
\node at (0.50,0.50) {\textbf{A5}};
\draw[orange!70!black,thick,dashed] (3,4) rectangle (4,5); \node[font=\scriptsize] at (3.5,4.5) {or 7};
\end{tikzpicture}
\caption{Case 2: the ten tokens forced into $T_2$ (grey: $D3$; blue: its four neighbours; green: $E4$, $E5$, $D5$; orange: $E1$ and $E2$ or $D1$). The corner $A5$ (red) is in $T_1$.}
\label{fig:sq-55-count}
\end{figure}

\begin{proof}
A partition into stacks of $1$, $8$ and $16$ tokens is shown in Figure~\ref{fig:sq-55}. Suppose the board is reduced to two stacks $T_1,T_2$ with roots $u_1,u_2$; then $|T_i|\ge9$. A boundary cell has at most $3$ neighbours, so $u_1,u_2$ lie in the central $3\times3$ square; a stack of at least $9$ tokens has absorbed four stacks (Lemma~\ref{lem:children}), so all four neighbours of $u_i$ moved onto $u_i$; hence $u_1,u_2$ are not adjacent and have no common neighbour: $\dist(u_1,u_2)\ge3$. Label columns $A$--$E$ and rows $1$--$5$. Up to symmetry, $\{u_1,u_2\}=\{B2,D4\}$ or $\{B2,D3\}$ (Figure~\ref{fig:sq-55-cases}).

If $\{u_1,u_2\}=\{B2,D4\}$, the corners $A5$ and $E1$ are at distance $4$ from both roots: each lies in a stack of $16$ tokens (Lemma~\ref{lem:range}); they cannot share it (Lemma~\ref{lem:deep}), and two stacks of $16$ exceed $25$.

If $u_1=B2$, $u_2=D3$, the corner $A5$ is at distance $5$ from $D3$, so it lies in $T_1$, which has $16$ tokens; thus $|T_2|=9$. The corner $E1$ is at distance $4$ from $B2$, so it is not in $T_1$ (Lemma~\ref{lem:deep}); it is in $T_2$. The cells $E4,E5,D5$ are at distance at least $5$ from $B2$, so they are in $T_2$. Since $|T_2|\ge9$, $T_2$ contains the four neighbours $D2,D4,C3,E3$ of $D3$. Finally the token of $E1$ reaches $D3$ along a path whose second cell is $E2$ or $D1$, a cell distinct from all the previous ones, whose token travels with that of $E1$. This gives ten distinct cells in $T_2$ (Figure~\ref{fig:sq-55-count}): a contradiction.
\end{proof}

The value $\at(\cR_{5,5})=3$ was stated without proof by Lampert and Slater and is not proved by MWW. A first proof, by a long case analysis, was obtained in 2018 within the Maths à Modeler group; the argument by doubling used above goes back to an idea of Dimitri Lajou, and was first published in \citet{daho2026aa}.

For longer strips of width $5$ the answer is the following; it disproves Conjecture~12 of MWW, which predicted the slope $11/32$ of their $5\times32$ tiling. We give the whole proof of the upper bound below; the lower bound is computer-certified.

\begin{theorem}[{\cite{hh5xn}}]\label{thm:sq-5n}
For $n\ge6$, $\at(\cR_{5,n})=\lceil13n/38\rceil$, except $\at(\cR_{5,26})=10$ and $\at(\cR_{5,29})=11$. \stH\ for the upper bound (a block $5\times38$ gathered into $13$ stacks, eleven of $16$ and two of $7$, and fifteen base tilings, all drawn below), \stV\ for the lower bound (a potential certificate on $87\,114$ transfer-matrix states), \stX\ for the lower bounds of the two exceptions (Proposition~\ref{prop:sq-defect}).
\end{theorem}

\begin{figure}[p]
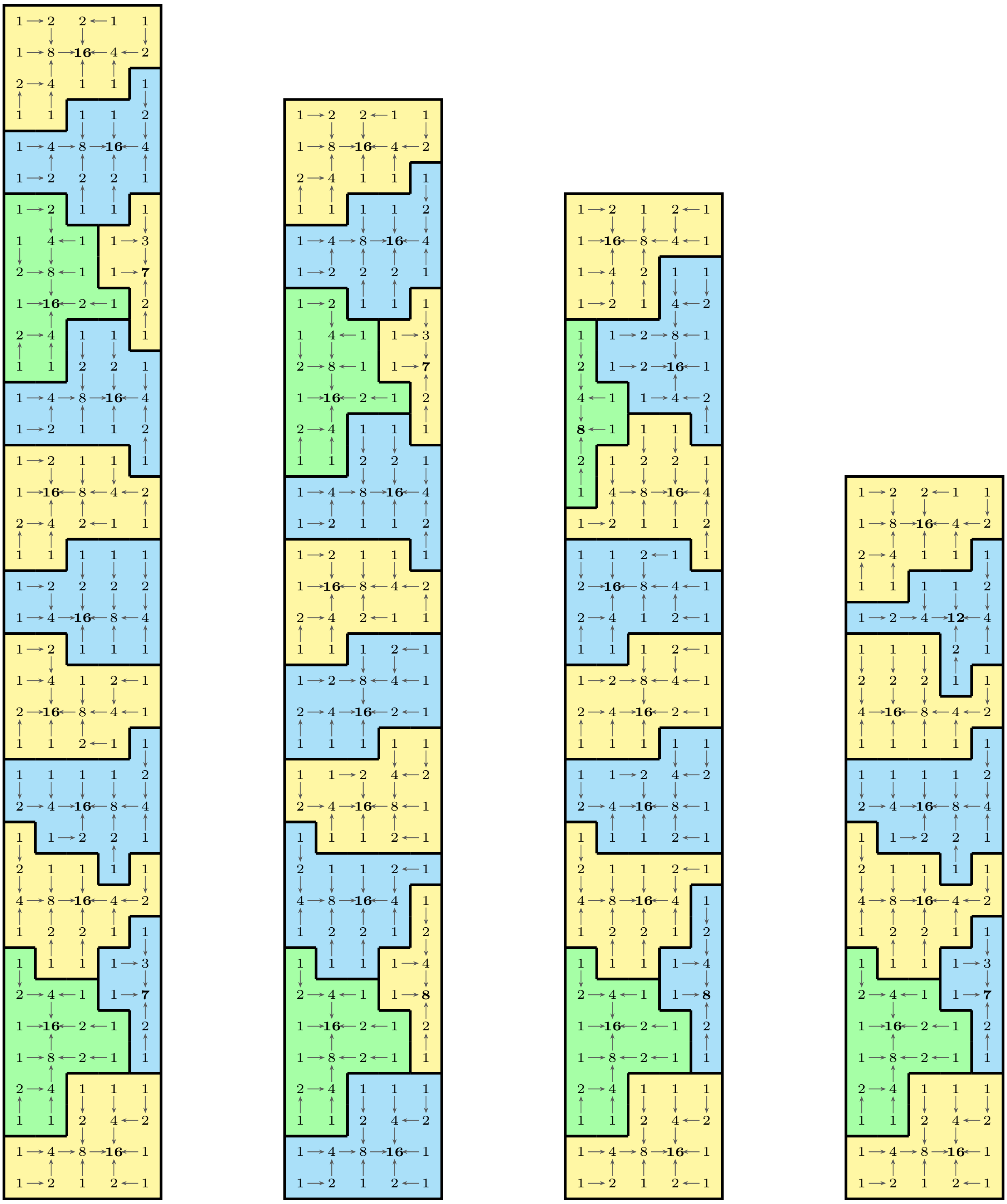

\centering
\begin{minipage}[t]{2.6cm}\centering\input{figures/fig_sq_5x38}\par\smallskip\footnotesize (a) $5\times38$: $13$\end{minipage}\hfill\begin{minipage}[t]{2.6cm}\centering\input{figures/fig_sq_5x35}\par\smallskip\footnotesize (b) $5\times35$: $12$\end{minipage}\hfill\begin{minipage}[t]{2.6cm}\centering\input{figures/fig_sq_5x32}\par\smallskip\footnotesize (c) $5\times32$: $11$\end{minipage}\hfill\begin{minipage}[t]{2.6cm}\centering\input{figures/fig_sq_5x23}\par\smallskip\footnotesize (d) $5\times23$: $8$\end{minipage}
\caption{(a) $\at(\cR_{5,38})\le13$: eleven stacks of $16$ tokens and two of $7$; repeating this block gives $\at(\cR_{5,38k})\le13k$. (b)--(d) The bases $5\times35$, $5\times32$ and $5\times23$. The strips are drawn vertically (five columns, $n$ rows). Thick borders: the stacks; bold: the targets with their final stacks; other cells: size of the stack when it moves, with an arrow to the cell that absorbs it.}
\label{fig:sq-5x38}
\end{figure}

\begin{figure}[p]
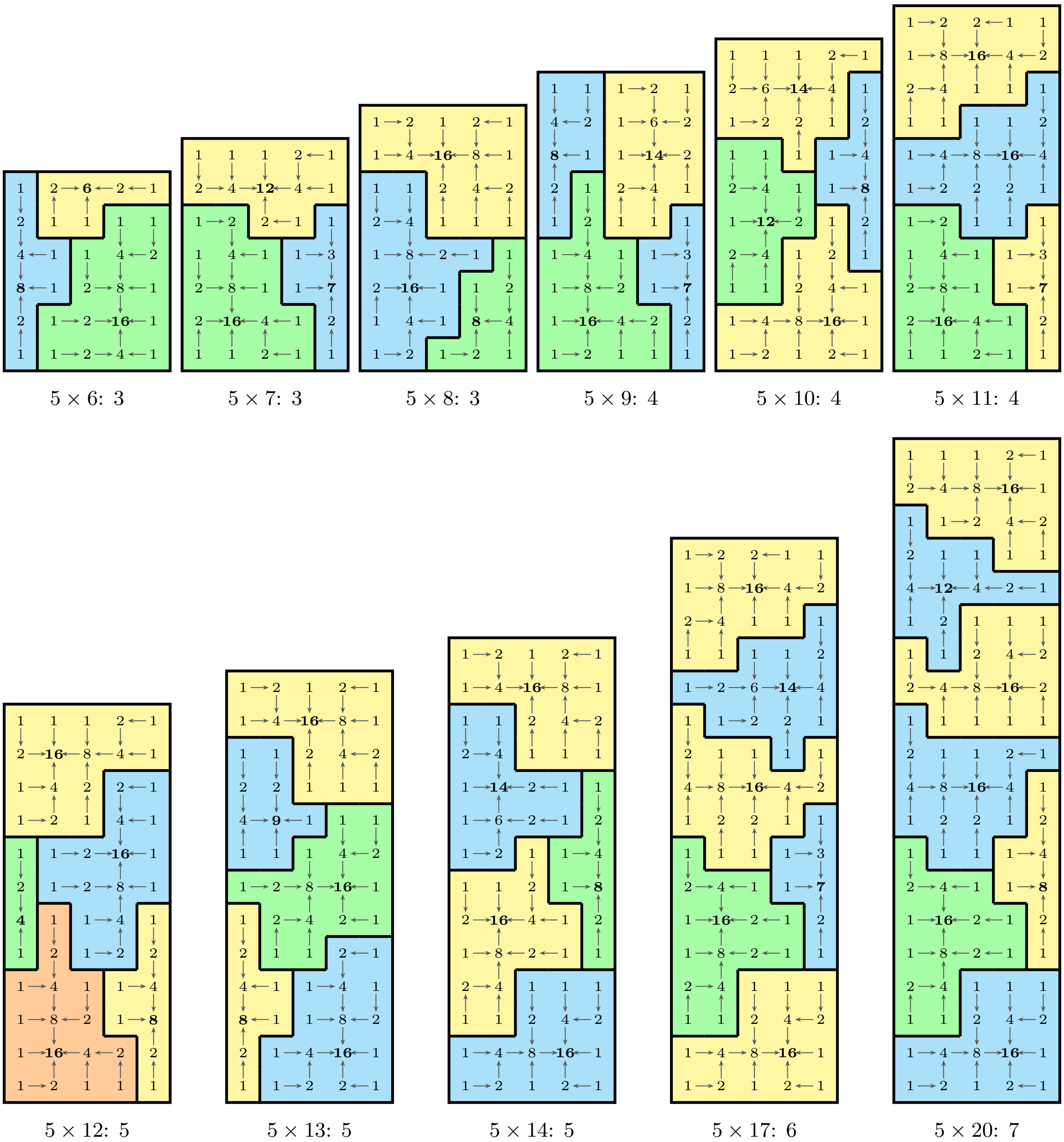

\centering
\begin{minipage}[t]{2.6cm}\centering\input{figures/fig_sq_5x6}\par\smallskip\footnotesize $5\times6$: $3$\end{minipage}\hfill\begin{minipage}[t]{2.6cm}\centering\input{figures/fig_sq_5x7}\par\smallskip\footnotesize $5\times7$: $3$\end{minipage}\hfill\begin{minipage}[t]{2.6cm}\centering\input{figures/fig_sq_5x8}\par\smallskip\footnotesize $5\times8$: $3$\end{minipage}\hfill\begin{minipage}[t]{2.6cm}\centering\input{figures/fig_sq_5x9}\par\smallskip\footnotesize $5\times9$: $4$\end{minipage}\hfill\begin{minipage}[t]{2.6cm}\centering\input{figures/fig_sq_5x10}\par\smallskip\footnotesize $5\times10$: $4$\end{minipage}\hfill\begin{minipage}[t]{2.6cm}\centering\input{figures/fig_sq_5x11}\par\smallskip\footnotesize $5\times11$: $4$\end{minipage}

\bigskip
\begin{minipage}[t]{2.6cm}\centering\input{figures/fig_sq_5x12}\par\smallskip\footnotesize $5\times12$: $5$\end{minipage}\hfill\begin{minipage}[t]{2.6cm}\centering\input{figures/fig_sq_5x13}\par\smallskip\footnotesize $5\times13$: $5$\end{minipage}\hfill\begin{minipage}[t]{2.6cm}\centering\input{figures/fig_sq_5x14}\par\smallskip\footnotesize $5\times14$: $5$\end{minipage}\hfill\begin{minipage}[t]{2.6cm}\centering\input{figures/fig_sq_5x17}\par\smallskip\footnotesize $5\times17$: $6$\end{minipage}\hfill\begin{minipage}[t]{2.6cm}\centering\input{figures/fig_sq_5x20}\par\smallskip\footnotesize $5\times20$: $7$\end{minipage}
\caption{Base stackings of $5\times n$ for $6\le n\le14$ and $n=17,20$, with the number of stacks, drawn vertically as in Figure~\ref{fig:sq-5x38}.}
\label{fig:sq-5n-bases}
\end{figure}

\begin{proof}[Proof of the upper bound]
\emph{Juxtaposition.} If the cells of a grid are split into two parts, the two parts can be played independently, so $\at(\cR_{5,p+q})\le\at(\cR_{5,p})+\at(\cR_{5,q})$: the strip $5\times(p+q)$ is a strip $5\times p$ next to a strip $5\times q$.

\emph{The block of $38$ columns.} Figure~\ref{fig:sq-5x38} gathers $5\times38$ into $13$ stacks, eleven of $16$ tokens and two of $7$. Since $13\cdot32=416<418=11\cdot38$, repeating this block beats the slope $11/32$: $\at(\cR_{5,38k})\le13k<11\cdot38k/32-c$ for any constant $c$ and $k$ large enough, which already disproves Conjecture~12 of MWW.

\emph{Bases.} Figures~\ref{fig:sq-5x38} and~\ref{fig:sq-5n-bases} give stackings of $5\times n$ into $\lceil13n/38\rceil$ stacks for the fifteen bases $n\in\{6,\dots,14,17,20,23,32,35,38\}$. Every other length $15\le n\le67$ is a juxtaposition of two shorter ones (Table~\ref{tab:sq-5n-juxt}), with the announced number of stacks: this gives $\lceil13n/38\rceil$ stacks, and $\lceil13n/38\rceil+1$ for $n=26=6+20$ and $n=29=6+23$.

\emph{Induction.} By juxtaposition with the block, $\at(\cR_{5,n+38})\le\at(\cR_{5,n})+13$, and $\lceil13(n+38)/38\rceil=\lceil13n/38\rceil+13$. The bound $\lceil13n/38\rceil$ holds for the $38$ consecutive lengths $30\le n\le67$, hence for every $n\ge30$, and the bases and the table cover $6\le n\le29$.
\end{proof}

All the stackings of this proof can be checked on the figures with the golden rule; they were also replayed move by move by an independent program.

\begin{table}[H]
\centering\footnotesize\setlength{\tabcolsep}{4pt}
\begin{tabular}{rc|rc|rc|rc}
\toprule
$n=p+q$ & $\at$ & $n=p+q$ & $\at$ & $n=p+q$ & $\at$ & $n=p+q$ & $\at$\\
\midrule
$15=7+8$ & $6$ & $30=7+23$ & $11$ & $45=7+38$ & $16$ & $57=8+49$ & $20$\\
$16=8+8$ & $6$ & $31=8+23$ & $11$ & $46=8+38$ & $16$ & $58=20+38$ & $20$\\
$18=7+11$ & $7$ & $33=8+25$ & $12$ & $47=7+40$ & $17$ & $59=7+52$ & $21$\\
$19=8+11$ & $7$ & $34=11+23$ & $12$ & $48=8+40$ & $17$ & $60=8+52$ & $21$\\
$21=7+14$ & $8$ & $36=8+28$ & $13$ & $49=11+38$ & $17$ & $61=23+38$ & $21$\\
$22=8+14$ & $8$ & $37=14+23$ & $13$ & $50=7+43$ & $18$ & $62=7+55$ & $22$\\
$24=7+17$ & $9$ & $39=7+32$ & $14$ & $51=8+43$ & $18$ & $63=8+55$ & $22$\\
$25=8+17$ & $9$ & $40=8+32$ & $14$ & $52=14+38$ & $18$ & $64=32+32$ & $22$\\
$26=6+20$ & $10$ & $41=6+35$ & $15$ & $53=7+46$ & $19$ & $65=7+58$ & $23$\\
$27=7+20$ & $10$ & $42=7+35$ & $15$ & $54=8+46$ & $19$ & $66=8+58$ & $23$\\
$28=8+20$ & $10$ & $43=8+35$ & $15$ & $55=17+38$ & $19$ & $67=32+35$ & $23$\\
$29=6+23$ & $11$ & $44=6+38$ & $16$ & $56=7+49$ & $20$ &  & \\
\bottomrule
\end{tabular}
\caption{Juxtapositions $5\times n=5\times p\,\|\,5\times q$ giving $\at(\cR_{5,n})\le\at(\cR_{5,p})+\at(\cR_{5,q})$, equal to the value of Theorem~\ref{thm:sq-5n} (second column), for the lengths $15\le n\le67$ that are not bases. Each $p$ and $q$ is a base of Figures~\ref{fig:sq-5x38} and~\ref{fig:sq-5n-bases} or appears earlier in the table.}
\label{tab:sq-5n-juxt}
\end{table}

By hand, the weighting $1/6$ on the cells of the two outer rows gives the lower bound $\at(\cR_{5,n})\ge\lceil n/3\rceil$, proved by hand by MWW \stH, which is the best that any weighting can give (remark below); the gap with $\lceil13n/38\rceil$ is at most $\lceil n/114\rceil+1$ stacks.

The fractional relaxation only gives a slope $1/3$ per column, below the true slope $13/38$: as for $6\times n$ above and for the triangular grid (Chapter~\ref{sec:tri}), the obstruction is integral (Chapter~\ref{sec:compare}).

\paragraph{The two exceptions.} We now show that $5\times26$ and $5\times29$ need one more stack. Call \emph{defect} of a stack the number $6-e$, where $e$ is its number of cells in the two outer rows. By MWW, $e\le6$, so the defect is nonnegative. A partition of $\cR_{5,n}$ into $k$ stacks has total defect $6k-2n$.

\begin{proposition}\label{prop:sq-defect}
For every $n\ge1$, a partition of $\cR_{5,n}$ has total defect at least $2$, and the value $2$ occurs only for $n\in\{8,11,14,17,20,23,32,35,38\}$. In particular $\at(\cR_{5,26})\ge10$ and $\at(\cR_{5,29})\ge11$. \stX\end{proposition}
\begin{proof}
Nine stacks for $n=26$, or ten for $n=29$, would have total defect $54-52=2$ or $60-58=2$. Fill the board from the left, each new stack covering the first empty cell, column by column. The stacks of defect $0$, $1$, $2$ have $112$, $708$ and $2\,118$ placements up to horizontal translation. We follow all the fillings of total defect at most $2$; the state is the set of the cells already covered beyond the full columns, with the defect spent.
\begin{itemize}
\item With defect $0$, there are $103$ states, and at most $7$ columns are full. So each end of the board costs at least $1$.
\item With defect at most $1$, there are $1\,445$ states, and at most $31$ columns are full; no clean end is reached.
\item With defect at most $2$, there are $10\,807$ states, and at most $45$ columns are full. A clean end is reached exactly for the nine lengths of the statement.\qedhere
\end{itemize}
\end{proof}
So a partition of $\cR_{5,26}$ into nine stacks would have one stack of defect $1$ near each end and only stacks of defect $0$ between them, and this does not exist. Two programs written separately give this result, each in a few seconds: they list the stacks again, and fill the first incomplete column in two different orders ($10\,807$ states are found with the first order, $10\,921$ with the second). The nine lengths of the statement are exactly those with $\at(\cR_{5,n})=(n+1)/3$. This argument does not use the large certificate of Theorem~\ref{thm:sq-5n}, which remains necessary for the slope $13/38$.

\begin{remark}[Why the lower bound for $5\times n$ is not proved by hand]\label{rem:sq-5n-hand}
We tried to replace the certificate by a hand argument, as we did for the tori of width $3$ (Chapter~\ref{sec:torus}), and we explain why this does not work. On a torus of width $3$, a stack of $15$ or $16$ tokens fills four consecutive columns with at most two cells on each side, so that large stacks behave like rigid blocks and the small stacks needed between them can be counted column by column. In a strip of width $5$ there is no such rigidity: the stacks of $16$ tokens have $106$ different column profiles (up to reflection), of widths $4$ to $8$, from $(4,4,4,4)$ to $(1,1,3,3,3,3,1,1)$, and those of $15$ tokens have $67$. Moreover the fractional relaxation has value exactly $1/3$ per column, so no weighting or discharging argument can go beyond the bound $\lceil n/3\rceil$ of MWW: the gap $13/38-1/3=1/114$ per column comes only from integrality, over periods of $38$ columns. In fact, the optimal weighting is $1/6$ on each cell of the two outer rows and $0$ elsewhere: the bound $\lceil n/3\rceil$ says that a stack contains at most $6$ cells of the outer rows, and even on the finite strip the linear optimum is $26/3$ for $n=26$. Going beyond $n/3$ amounts to showing that the \emph{full} stacks, those with exactly $6$ cells in the outer rows, cannot cover long portions of the strip on their own. There are $112$ placements of full stacks (one shape of $8$ cells in two orientations, the others of $16$ cells, with $33$ column profiles). A computer search shows that full stacks cannot cover the first $8$ columns of the strip, nor $26$ consecutive columns anywhere. The first fact gives $\at(\cR_{5,n})\ge\lceil(n+1)/3\rceil$ (see Proposition~\ref{prop:sq-defect}; this is the best bound of the form $(n+c)/3$, since $\at(\cR_{5,8})=3$), and the second one a slope $1/3+1/198$, but a hand proof of these two facts would be a long case analysis. The lower bound therefore remains computer-certified (\stV), and the two exceptions $n=26,29$ rest on a short exhaustive enumeration (\stX); a human proof of either would be welcome (Chapter~\ref{sec:open}).
\end{remark}

\chapter{The king grid}\label{sec:king}
\chaptertoc

We number the rows of $\cK_{a,b}$ from $0$ to $a-1$ and its columns from $0$ to $b-1$, and assume $a\le b$. The king distance between $(i,j)$ and $(i',j')$ is $\max(|i-i'|,|j-j'|)$, so the ball $B_d(C)$ of radius $d$ around a cell $C$ is the rectangle formed by the rows and columns at distance at most $d$ from those of $C$ that exist on the board. By Theorem~\ref{thm:king66}, every stack has at most $66$ tokens, hence the volume bound $\at(\cK_{a,b})\ge\lceil ab/66\rceil$.

\section{The largest stack}\label{subsec:king-max}

On the king grid, the distance between cells $(x,y)$ and $(x',y')$ is $\max(|x-x'|,|y-y'|)$, and the \emph{crown} $j$ around a cell $C$, the set of cells at distance $j$ from $C$, has $8j$ cells in an unbounded board. The first crown contains four \emph{orthogonal} cells, sharing a side with $C$, and four \emph{diagonal} cells, sharing only a corner. The neighbours of a cell of the first crown lying in the second crown are its \emph{doors}: an orthogonal cell has $3$ doors and $4$ neighbours in the first crown; a diagonal cell has $5$ doors and $2$ neighbours in the first crown, namely the two orthogonal cells next to it.

\begin{proposition}\label{prop:king64}
The board $\cK_8$ can be gathered into a single stack of $64$ tokens, and a stack of $66$ tokens can be built on $\cK_9$. \stH
\end{proposition}

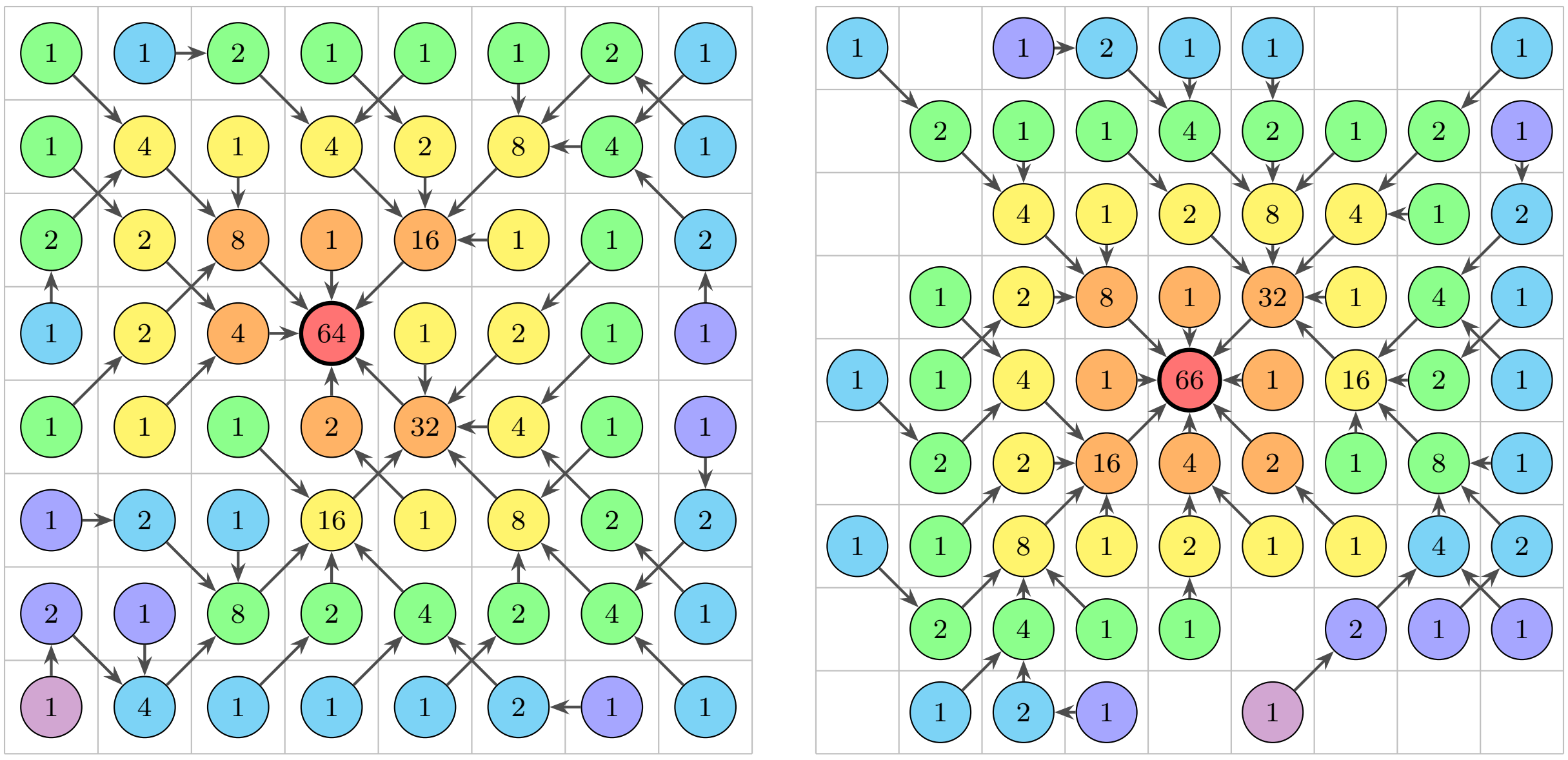
\begin{figure}[H]
\centering
\resizebox{0.48\textwidth}{!}{%
\begin{tikzpicture}[x=0.95cm,y=0.95cm,>={Stealth[length=2mm]}]
  \draw[gray!50] (-0.5,-0.5) -- (7.5,-0.5);
  \draw[gray!50] (-0.5,-0.5) -- (-0.5,7.5);
  \draw[gray!50] (-0.5,0.5) -- (7.5,0.5);
  \draw[gray!50] (0.5,-0.5) -- (0.5,7.5);
  \draw[gray!50] (-0.5,1.5) -- (7.5,1.5);
  \draw[gray!50] (1.5,-0.5) -- (1.5,7.5);
  \draw[gray!50] (-0.5,2.5) -- (7.5,2.5);
  \draw[gray!50] (2.5,-0.5) -- (2.5,7.5);
  \draw[gray!50] (-0.5,3.5) -- (7.5,3.5);
  \draw[gray!50] (3.5,-0.5) -- (3.5,7.5);
  \draw[gray!50] (-0.5,4.5) -- (7.5,4.5);
  \draw[gray!50] (4.5,-0.5) -- (4.5,7.5);
  \draw[gray!50] (-0.5,5.5) -- (7.5,5.5);
  \draw[gray!50] (5.5,-0.5) -- (5.5,7.5);
  \draw[gray!50] (-0.5,6.5) -- (7.5,6.5);
  \draw[gray!50] (6.5,-0.5) -- (6.5,7.5);
  \draw[gray!50] (-0.5,7.5) -- (7.5,7.5);
  \draw[gray!50] (7.5,-0.5) -- (7.5,7.5);
  \node[draw,circle,inner sep=1pt,minimum size=6.2mm,font=\scriptsize,fill=red!55,very thick] (c3_3) at (3,4) {64};
  \node[draw,circle,inner sep=1pt,minimum size=6.2mm,font=\scriptsize,fill=orange!60] (c2_3) at (3,5) {1};
  \node[draw,circle,inner sep=1pt,minimum size=6.2mm,font=\scriptsize,fill=orange!60] (c4_3) at (3,3) {2};
  \node[draw,circle,inner sep=1pt,minimum size=6.2mm,font=\scriptsize,fill=yellow!70] (c5_4) at (4,2) {1};
  \node[draw,circle,inner sep=1pt,minimum size=6.2mm,font=\scriptsize,fill=orange!60] (c3_2) at (2,4) {4};
  \node[draw,circle,inner sep=1pt,minimum size=6.2mm,font=\scriptsize,fill=yellow!70] (c4_1) at (1,3) {1};
  \node[draw,circle,inner sep=1pt,minimum size=6.2mm,font=\scriptsize,fill=yellow!70] (c2_1) at (1,5) {2};
  \node[draw,circle,inner sep=1pt,minimum size=6.2mm,font=\scriptsize,fill=green!45] (c1_0) at (0,6) {1};
  \node[draw,circle,inner sep=1pt,minimum size=6.2mm,font=\scriptsize,fill=orange!60] (c2_2) at (2,5) {8};
  \node[draw,circle,inner sep=1pt,minimum size=6.2mm,font=\scriptsize,fill=yellow!70] (c1_2) at (2,6) {1};
  \node[draw,circle,inner sep=1pt,minimum size=6.2mm,font=\scriptsize,fill=yellow!70] (c3_1) at (1,4) {2};
  \node[draw,circle,inner sep=1pt,minimum size=6.2mm,font=\scriptsize,fill=green!45] (c4_0) at (0,3) {1};
  \node[draw,circle,inner sep=1pt,minimum size=6.2mm,font=\scriptsize,fill=yellow!70] (c1_1) at (1,6) {4};
  \node[draw,circle,inner sep=1pt,minimum size=6.2mm,font=\scriptsize,fill=green!45] (c0_0) at (0,7) {1};
  \node[draw,circle,inner sep=1pt,minimum size=6.2mm,font=\scriptsize,fill=green!45] (c2_0) at (0,5) {2};
  \node[draw,circle,inner sep=1pt,minimum size=6.2mm,font=\scriptsize,fill=cyan!45] (c3_0) at (0,4) {1};
  \node[draw,circle,inner sep=1pt,minimum size=6.2mm,font=\scriptsize,fill=orange!60] (c2_4) at (4,5) {16};
  \node[draw,circle,inner sep=1pt,minimum size=6.2mm,font=\scriptsize,fill=yellow!70] (c2_5) at (5,5) {1};
  \node[draw,circle,inner sep=1pt,minimum size=6.2mm,font=\scriptsize,fill=yellow!70] (c1_4) at (4,6) {2};
  \node[draw,circle,inner sep=1pt,minimum size=6.2mm,font=\scriptsize,fill=green!45] (c0_3) at (3,7) {1};
  \node[draw,circle,inner sep=1pt,minimum size=6.2mm,font=\scriptsize,fill=yellow!70] (c1_3) at (3,6) {4};
  \node[draw,circle,inner sep=1pt,minimum size=6.2mm,font=\scriptsize,fill=green!45] (c0_4) at (4,7) {1};
  \node[draw,circle,inner sep=1pt,minimum size=6.2mm,font=\scriptsize,fill=green!45] (c0_2) at (2,7) {2};
  \node[draw,circle,inner sep=1pt,minimum size=6.2mm,font=\scriptsize,fill=cyan!45] (c0_1) at (1,7) {1};
  \node[draw,circle,inner sep=1pt,minimum size=6.2mm,font=\scriptsize,fill=yellow!70] (c1_5) at (5,6) {8};
  \node[draw,circle,inner sep=1pt,minimum size=6.2mm,font=\scriptsize,fill=green!45] (c0_5) at (5,7) {1};
  \node[draw,circle,inner sep=1pt,minimum size=6.2mm,font=\scriptsize,fill=green!45] (c0_6) at (6,7) {2};
  \node[draw,circle,inner sep=1pt,minimum size=6.2mm,font=\scriptsize,fill=cyan!45] (c1_7) at (7,6) {1};
  \node[draw,circle,inner sep=1pt,minimum size=6.2mm,font=\scriptsize,fill=green!45] (c1_6) at (6,6) {4};
  \node[draw,circle,inner sep=1pt,minimum size=6.2mm,font=\scriptsize,fill=cyan!45] (c0_7) at (7,7) {1};
  \node[draw,circle,inner sep=1pt,minimum size=6.2mm,font=\scriptsize,fill=cyan!45] (c2_7) at (7,5) {2};
  \node[draw,circle,inner sep=1pt,minimum size=6.2mm,font=\scriptsize,fill=blue!35] (c3_7) at (7,4) {1};
  \node[draw,circle,inner sep=1pt,minimum size=6.2mm,font=\scriptsize,fill=orange!60] (c4_4) at (4,3) {32};
  \node[draw,circle,inner sep=1pt,minimum size=6.2mm,font=\scriptsize,fill=yellow!70] (c3_4) at (4,4) {1};
  \node[draw,circle,inner sep=1pt,minimum size=6.2mm,font=\scriptsize,fill=yellow!70] (c3_5) at (5,4) {2};
  \node[draw,circle,inner sep=1pt,minimum size=6.2mm,font=\scriptsize,fill=green!45] (c2_6) at (6,5) {1};
  \node[draw,circle,inner sep=1pt,minimum size=6.2mm,font=\scriptsize,fill=yellow!70] (c4_5) at (5,3) {4};
  \node[draw,circle,inner sep=1pt,minimum size=6.2mm,font=\scriptsize,fill=green!45] (c3_6) at (6,4) {1};
  \node[draw,circle,inner sep=1pt,minimum size=6.2mm,font=\scriptsize,fill=green!45] (c5_6) at (6,2) {2};
  \node[draw,circle,inner sep=1pt,minimum size=6.2mm,font=\scriptsize,fill=cyan!45] (c6_7) at (7,1) {1};
  \node[draw,circle,inner sep=1pt,minimum size=6.2mm,font=\scriptsize,fill=yellow!70] (c5_5) at (5,2) {8};
  \node[draw,circle,inner sep=1pt,minimum size=6.2mm,font=\scriptsize,fill=green!45] (c4_6) at (6,3) {1};
  \node[draw,circle,inner sep=1pt,minimum size=6.2mm,font=\scriptsize,fill=green!45] (c6_5) at (5,1) {2};
  \node[draw,circle,inner sep=1pt,minimum size=6.2mm,font=\scriptsize,fill=cyan!45] (c7_4) at (4,0) {1};
  \node[draw,circle,inner sep=1pt,minimum size=6.2mm,font=\scriptsize,fill=green!45] (c6_6) at (6,1) {4};
  \node[draw,circle,inner sep=1pt,minimum size=6.2mm,font=\scriptsize,fill=cyan!45] (c7_7) at (7,0) {1};
  \node[draw,circle,inner sep=1pt,minimum size=6.2mm,font=\scriptsize,fill=cyan!45] (c5_7) at (7,2) {2};
  \node[draw,circle,inner sep=1pt,minimum size=6.2mm,font=\scriptsize,fill=blue!35] (c4_7) at (7,3) {1};
  \node[draw,circle,inner sep=1pt,minimum size=6.2mm,font=\scriptsize,fill=yellow!70] (c5_3) at (3,2) {16};
  \node[draw,circle,inner sep=1pt,minimum size=6.2mm,font=\scriptsize,fill=green!45] (c4_2) at (2,3) {1};
  \node[draw,circle,inner sep=1pt,minimum size=6.2mm,font=\scriptsize,fill=green!45] (c6_3) at (3,1) {2};
  \node[draw,circle,inner sep=1pt,minimum size=6.2mm,font=\scriptsize,fill=cyan!45] (c7_2) at (2,0) {1};
  \node[draw,circle,inner sep=1pt,minimum size=6.2mm,font=\scriptsize,fill=green!45] (c6_4) at (4,1) {4};
  \node[draw,circle,inner sep=1pt,minimum size=6.2mm,font=\scriptsize,fill=cyan!45] (c7_3) at (3,0) {1};
  \node[draw,circle,inner sep=1pt,minimum size=6.2mm,font=\scriptsize,fill=cyan!45] (c7_5) at (5,0) {2};
  \node[draw,circle,inner sep=1pt,minimum size=6.2mm,font=\scriptsize,fill=blue!35] (c7_6) at (6,0) {1};
  \node[draw,circle,inner sep=1pt,minimum size=6.2mm,font=\scriptsize,fill=green!45] (c6_2) at (2,1) {8};
  \node[draw,circle,inner sep=1pt,minimum size=6.2mm,font=\scriptsize,fill=cyan!45] (c5_2) at (2,2) {1};
  \node[draw,circle,inner sep=1pt,minimum size=6.2mm,font=\scriptsize,fill=cyan!45] (c5_1) at (1,2) {2};
  \node[draw,circle,inner sep=1pt,minimum size=6.2mm,font=\scriptsize,fill=blue!35] (c5_0) at (0,2) {1};
  \node[draw,circle,inner sep=1pt,minimum size=6.2mm,font=\scriptsize,fill=cyan!45] (c7_1) at (1,0) {4};
  \node[draw,circle,inner sep=1pt,minimum size=6.2mm,font=\scriptsize,fill=blue!35] (c6_1) at (1,1) {1};
  \node[draw,circle,inner sep=1pt,minimum size=6.2mm,font=\scriptsize,fill=blue!35] (c6_0) at (0,1) {2};
  \node[draw,circle,inner sep=1pt,minimum size=6.2mm,font=\scriptsize,fill=violet!35] (c7_0) at (0,0) {1};
  \draw[->,thick,black!70] (c2_3) -- (c3_3);
  \draw[->,thick,black!70] (c4_3) -- (c3_3);
  \draw[->,thick,black!70] (c5_4) -- (c4_3);
  \draw[->,thick,black!70] (c3_2) -- (c3_3);
  \draw[->,thick,black!70] (c4_1) -- (c3_2);
  \draw[->,thick,black!70] (c2_1) -- (c3_2);
  \draw[->,thick,black!70] (c1_0) -- (c2_1);
  \draw[->,thick,black!70] (c2_2) -- (c3_3);
  \draw[->,thick,black!70] (c1_2) -- (c2_2);
  \draw[->,thick,black!70] (c3_1) -- (c2_2);
  \draw[->,thick,black!70] (c4_0) -- (c3_1);
  \draw[->,thick,black!70] (c1_1) -- (c2_2);
  \draw[->,thick,black!70] (c0_0) -- (c1_1);
  \draw[->,thick,black!70] (c2_0) -- (c1_1);
  \draw[->,thick,black!70] (c3_0) -- (c2_0);
  \draw[->,thick,black!70] (c2_4) -- (c3_3);
  \draw[->,thick,black!70] (c2_5) -- (c2_4);
  \draw[->,thick,black!70] (c1_4) -- (c2_4);
  \draw[->,thick,black!70] (c0_3) -- (c1_4);
  \draw[->,thick,black!70] (c1_3) -- (c2_4);
  \draw[->,thick,black!70] (c0_4) -- (c1_3);
  \draw[->,thick,black!70] (c0_2) -- (c1_3);
  \draw[->,thick,black!70] (c0_1) -- (c0_2);
  \draw[->,thick,black!70] (c1_5) -- (c2_4);
  \draw[->,thick,black!70] (c0_5) -- (c1_5);
  \draw[->,thick,black!70] (c0_6) -- (c1_5);
  \draw[->,thick,black!70] (c1_7) -- (c0_6);
  \draw[->,thick,black!70] (c1_6) -- (c1_5);
  \draw[->,thick,black!70] (c0_7) -- (c1_6);
  \draw[->,thick,black!70] (c2_7) -- (c1_6);
  \draw[->,thick,black!70] (c3_7) -- (c2_7);
  \draw[->,thick,black!70] (c4_4) -- (c3_3);
  \draw[->,thick,black!70] (c3_4) -- (c4_4);
  \draw[->,thick,black!70] (c3_5) -- (c4_4);
  \draw[->,thick,black!70] (c2_6) -- (c3_5);
  \draw[->,thick,black!70] (c4_5) -- (c4_4);
  \draw[->,thick,black!70] (c3_6) -- (c4_5);
  \draw[->,thick,black!70] (c5_6) -- (c4_5);
  \draw[->,thick,black!70] (c6_7) -- (c5_6);
  \draw[->,thick,black!70] (c5_5) -- (c4_4);
  \draw[->,thick,black!70] (c4_6) -- (c5_5);
  \draw[->,thick,black!70] (c6_5) -- (c5_5);
  \draw[->,thick,black!70] (c7_4) -- (c6_5);
  \draw[->,thick,black!70] (c6_6) -- (c5_5);
  \draw[->,thick,black!70] (c7_7) -- (c6_6);
  \draw[->,thick,black!70] (c5_7) -- (c6_6);
  \draw[->,thick,black!70] (c4_7) -- (c5_7);
  \draw[->,thick,black!70] (c5_3) -- (c4_4);
  \draw[->,thick,black!70] (c4_2) -- (c5_3);
  \draw[->,thick,black!70] (c6_3) -- (c5_3);
  \draw[->,thick,black!70] (c7_2) -- (c6_3);
  \draw[->,thick,black!70] (c6_4) -- (c5_3);
  \draw[->,thick,black!70] (c7_3) -- (c6_4);
  \draw[->,thick,black!70] (c7_5) -- (c6_4);
  \draw[->,thick,black!70] (c7_6) -- (c7_5);
  \draw[->,thick,black!70] (c6_2) -- (c5_3);
  \draw[->,thick,black!70] (c5_2) -- (c6_2);
  \draw[->,thick,black!70] (c5_1) -- (c6_2);
  \draw[->,thick,black!70] (c5_0) -- (c5_1);
  \draw[->,thick,black!70] (c7_1) -- (c6_2);
  \draw[->,thick,black!70] (c6_1) -- (c7_1);
  \draw[->,thick,black!70] (c6_0) -- (c7_1);
  \draw[->,thick,black!70] (c7_0) -- (c6_0);
\end{tikzpicture}}\hfill
\resizebox{0.48\textwidth}{!}{%
\begin{tikzpicture}[x=0.85cm,y=0.85cm,>={Stealth[length=2mm]}]
  \draw[gray!50] (-0.5,-0.5) -- (8.5,-0.5);
  \draw[gray!50] (-0.5,-0.5) -- (-0.5,8.5);
  \draw[gray!50] (-0.5,0.5) -- (8.5,0.5);
  \draw[gray!50] (0.5,-0.5) -- (0.5,8.5);
  \draw[gray!50] (-0.5,1.5) -- (8.5,1.5);
  \draw[gray!50] (1.5,-0.5) -- (1.5,8.5);
  \draw[gray!50] (-0.5,2.5) -- (8.5,2.5);
  \draw[gray!50] (2.5,-0.5) -- (2.5,8.5);
  \draw[gray!50] (-0.5,3.5) -- (8.5,3.5);
  \draw[gray!50] (3.5,-0.5) -- (3.5,8.5);
  \draw[gray!50] (-0.5,4.5) -- (8.5,4.5);
  \draw[gray!50] (4.5,-0.5) -- (4.5,8.5);
  \draw[gray!50] (-0.5,5.5) -- (8.5,5.5);
  \draw[gray!50] (5.5,-0.5) -- (5.5,8.5);
  \draw[gray!50] (-0.5,6.5) -- (8.5,6.5);
  \draw[gray!50] (6.5,-0.5) -- (6.5,8.5);
  \draw[gray!50] (-0.5,7.5) -- (8.5,7.5);
  \draw[gray!50] (7.5,-0.5) -- (7.5,8.5);
  \draw[gray!50] (-0.5,8.5) -- (8.5,8.5);
  \draw[gray!50] (8.5,-0.5) -- (8.5,8.5);
  \node[draw,circle,inner sep=1pt,minimum size=6.2mm,font=\scriptsize,fill=red!55,very thick] (c4_4) at (4,4) {66};
  \node[draw,circle,inner sep=1pt,minimum size=6.2mm,font=\scriptsize,fill=orange!60] (c4_3) at (3,4) {1};
  \node[draw,circle,inner sep=1pt,minimum size=6.2mm,font=\scriptsize,fill=orange!60] (c5_5) at (5,3) {2};
  \node[draw,circle,inner sep=1pt,minimum size=6.2mm,font=\scriptsize,fill=yellow!70] (c6_6) at (6,2) {1};
  \node[draw,circle,inner sep=1pt,minimum size=6.2mm,font=\scriptsize,fill=orange!60] (c5_4) at (4,3) {4};
  \node[draw,circle,inner sep=1pt,minimum size=6.2mm,font=\scriptsize,fill=yellow!70] (c6_5) at (5,2) {1};
  \node[draw,circle,inner sep=1pt,minimum size=6.2mm,font=\scriptsize,fill=yellow!70] (c6_4) at (4,2) {2};
  \node[draw,circle,inner sep=1pt,minimum size=6.2mm,font=\scriptsize,fill=green!45] (c7_4) at (4,1) {1};
  \node[draw,circle,inner sep=1pt,minimum size=6.2mm,font=\scriptsize,fill=orange!60] (c3_3) at (3,5) {8};
  \node[draw,circle,inner sep=1pt,minimum size=6.2mm,font=\scriptsize,fill=yellow!70] (c2_3) at (3,6) {1};
  \node[draw,circle,inner sep=1pt,minimum size=6.2mm,font=\scriptsize,fill=yellow!70] (c3_2) at (2,5) {2};
  \node[draw,circle,inner sep=1pt,minimum size=6.2mm,font=\scriptsize,fill=green!45] (c4_1) at (1,4) {1};
  \node[draw,circle,inner sep=1pt,minimum size=6.2mm,font=\scriptsize,fill=yellow!70] (c2_2) at (2,6) {4};
  \node[draw,circle,inner sep=1pt,minimum size=6.2mm,font=\scriptsize,fill=green!45] (c1_2) at (2,7) {1};
  \node[draw,circle,inner sep=1pt,minimum size=6.2mm,font=\scriptsize,fill=green!45] (c1_1) at (1,7) {2};
  \node[draw,circle,inner sep=1pt,minimum size=6.2mm,font=\scriptsize,fill=cyan!45] (c0_0) at (0,8) {1};
  \node[draw,circle,inner sep=1pt,minimum size=6.2mm,font=\scriptsize,fill=orange!60] (c5_3) at (3,3) {16};
  \node[draw,circle,inner sep=1pt,minimum size=6.2mm,font=\scriptsize,fill=yellow!70] (c6_3) at (3,2) {1};
  \node[draw,circle,inner sep=1pt,minimum size=6.2mm,font=\scriptsize,fill=yellow!70] (c5_2) at (2,3) {2};
  \node[draw,circle,inner sep=1pt,minimum size=6.2mm,font=\scriptsize,fill=green!45] (c6_1) at (1,2) {1};
  \node[draw,circle,inner sep=1pt,minimum size=6.2mm,font=\scriptsize,fill=yellow!70] (c4_2) at (2,4) {4};
  \node[draw,circle,inner sep=1pt,minimum size=6.2mm,font=\scriptsize,fill=green!45] (c3_1) at (1,5) {1};
  \node[draw,circle,inner sep=1pt,minimum size=6.2mm,font=\scriptsize,fill=green!45] (c5_1) at (1,3) {2};
  \node[draw,circle,inner sep=1pt,minimum size=6.2mm,font=\scriptsize,fill=cyan!45] (c4_0) at (0,4) {1};
  \node[draw,circle,inner sep=1pt,minimum size=6.2mm,font=\scriptsize,fill=yellow!70] (c6_2) at (2,2) {8};
  \node[draw,circle,inner sep=1pt,minimum size=6.2mm,font=\scriptsize,fill=green!45] (c7_3) at (3,1) {1};
  \node[draw,circle,inner sep=1pt,minimum size=6.2mm,font=\scriptsize,fill=green!45] (c7_1) at (1,1) {2};
  \node[draw,circle,inner sep=1pt,minimum size=6.2mm,font=\scriptsize,fill=cyan!45] (c6_0) at (0,2) {1};
  \node[draw,circle,inner sep=1pt,minimum size=6.2mm,font=\scriptsize,fill=green!45] (c7_2) at (2,1) {4};
  \node[draw,circle,inner sep=1pt,minimum size=6.2mm,font=\scriptsize,fill=cyan!45] (c8_1) at (1,0) {1};
  \node[draw,circle,inner sep=1pt,minimum size=6.2mm,font=\scriptsize,fill=cyan!45] (c8_2) at (2,0) {2};
  \node[draw,circle,inner sep=1pt,minimum size=6.2mm,font=\scriptsize,fill=blue!35] (c8_3) at (3,0) {1};
  \node[draw,circle,inner sep=1pt,minimum size=6.2mm,font=\scriptsize,fill=orange!60] (c3_5) at (5,5) {32};
  \node[draw,circle,inner sep=1pt,minimum size=6.2mm,font=\scriptsize,fill=yellow!70] (c3_6) at (6,5) {1};
  \node[draw,circle,inner sep=1pt,minimum size=6.2mm,font=\scriptsize,fill=yellow!70] (c2_4) at (4,6) {2};
  \node[draw,circle,inner sep=1pt,minimum size=6.2mm,font=\scriptsize,fill=green!45] (c1_3) at (3,7) {1};
  \node[draw,circle,inner sep=1pt,minimum size=6.2mm,font=\scriptsize,fill=yellow!70] (c2_6) at (6,6) {4};
  \node[draw,circle,inner sep=1pt,minimum size=6.2mm,font=\scriptsize,fill=green!45] (c2_7) at (7,6) {1};
  \node[draw,circle,inner sep=1pt,minimum size=6.2mm,font=\scriptsize,fill=green!45] (c1_7) at (7,7) {2};
  \node[draw,circle,inner sep=1pt,minimum size=6.2mm,font=\scriptsize,fill=cyan!45] (c0_8) at (8,8) {1};
  \node[draw,circle,inner sep=1pt,minimum size=6.2mm,font=\scriptsize,fill=yellow!70] (c2_5) at (5,6) {8};
  \node[draw,circle,inner sep=1pt,minimum size=6.2mm,font=\scriptsize,fill=green!45] (c1_6) at (6,7) {1};
  \node[draw,circle,inner sep=1pt,minimum size=6.2mm,font=\scriptsize,fill=green!45] (c1_5) at (5,7) {2};
  \node[draw,circle,inner sep=1pt,minimum size=6.2mm,font=\scriptsize,fill=cyan!45] (c0_5) at (5,8) {1};
  \node[draw,circle,inner sep=1pt,minimum size=6.2mm,font=\scriptsize,fill=green!45] (c1_4) at (4,7) {4};
  \node[draw,circle,inner sep=1pt,minimum size=6.2mm,font=\scriptsize,fill=cyan!45] (c0_4) at (4,8) {1};
  \node[draw,circle,inner sep=1pt,minimum size=6.2mm,font=\scriptsize,fill=cyan!45] (c0_3) at (3,8) {2};
  \node[draw,circle,inner sep=1pt,minimum size=6.2mm,font=\scriptsize,fill=blue!35] (c0_2) at (2,8) {1};
  \node[draw,circle,inner sep=1pt,minimum size=6.2mm,font=\scriptsize,fill=yellow!70] (c4_6) at (6,4) {16};
  \node[draw,circle,inner sep=1pt,minimum size=6.2mm,font=\scriptsize,fill=green!45] (c5_6) at (6,3) {1};
  \node[draw,circle,inner sep=1pt,minimum size=6.2mm,font=\scriptsize,fill=green!45] (c4_7) at (7,4) {2};
  \node[draw,circle,inner sep=1pt,minimum size=6.2mm,font=\scriptsize,fill=cyan!45] (c3_8) at (8,5) {1};
  \node[draw,circle,inner sep=1pt,minimum size=6.2mm,font=\scriptsize,fill=green!45] (c3_7) at (7,5) {4};
  \node[draw,circle,inner sep=1pt,minimum size=6.2mm,font=\scriptsize,fill=cyan!45] (c4_8) at (8,4) {1};
  \node[draw,circle,inner sep=1pt,minimum size=6.2mm,font=\scriptsize,fill=cyan!45] (c2_8) at (8,6) {2};
  \node[draw,circle,inner sep=1pt,minimum size=6.2mm,font=\scriptsize,fill=blue!35] (c1_8) at (8,7) {1};
  \node[draw,circle,inner sep=1pt,minimum size=6.2mm,font=\scriptsize,fill=green!45] (c5_7) at (7,3) {8};
  \node[draw,circle,inner sep=1pt,minimum size=6.2mm,font=\scriptsize,fill=cyan!45] (c5_8) at (8,3) {1};
  \node[draw,circle,inner sep=1pt,minimum size=6.2mm,font=\scriptsize,fill=cyan!45] (c6_8) at (8,2) {2};
  \node[draw,circle,inner sep=1pt,minimum size=6.2mm,font=\scriptsize,fill=blue!35] (c7_7) at (7,1) {1};
  \node[draw,circle,inner sep=1pt,minimum size=6.2mm,font=\scriptsize,fill=cyan!45] (c6_7) at (7,2) {4};
  \node[draw,circle,inner sep=1pt,minimum size=6.2mm,font=\scriptsize,fill=blue!35] (c7_8) at (8,1) {1};
  \node[draw,circle,inner sep=1pt,minimum size=6.2mm,font=\scriptsize,fill=blue!35] (c7_6) at (6,1) {2};
  \node[draw,circle,inner sep=1pt,minimum size=6.2mm,font=\scriptsize,fill=violet!35] (c8_5) at (5,0) {1};
  \node[draw,circle,inner sep=1pt,minimum size=6.2mm,font=\scriptsize,fill=orange!60] (c4_5) at (5,4) {1};
  \node[draw,circle,inner sep=1pt,minimum size=6.2mm,font=\scriptsize,fill=orange!60] (c3_4) at (4,5) {1};
  \draw[->,thick,black!70] (c4_3) -- (c4_4);
  \draw[->,thick,black!70] (c5_5) -- (c4_4);
  \draw[->,thick,black!70] (c6_6) -- (c5_5);
  \draw[->,thick,black!70] (c5_4) -- (c4_4);
  \draw[->,thick,black!70] (c6_5) -- (c5_4);
  \draw[->,thick,black!70] (c6_4) -- (c5_4);
  \draw[->,thick,black!70] (c7_4) -- (c6_4);
  \draw[->,thick,black!70] (c3_3) -- (c4_4);
  \draw[->,thick,black!70] (c2_3) -- (c3_3);
  \draw[->,thick,black!70] (c3_2) -- (c3_3);
  \draw[->,thick,black!70] (c4_1) -- (c3_2);
  \draw[->,thick,black!70] (c2_2) -- (c3_3);
  \draw[->,thick,black!70] (c1_2) -- (c2_2);
  \draw[->,thick,black!70] (c1_1) -- (c2_2);
  \draw[->,thick,black!70] (c0_0) -- (c1_1);
  \draw[->,thick,black!70] (c5_3) -- (c4_4);
  \draw[->,thick,black!70] (c6_3) -- (c5_3);
  \draw[->,thick,black!70] (c5_2) -- (c5_3);
  \draw[->,thick,black!70] (c6_1) -- (c5_2);
  \draw[->,thick,black!70] (c4_2) -- (c5_3);
  \draw[->,thick,black!70] (c3_1) -- (c4_2);
  \draw[->,thick,black!70] (c5_1) -- (c4_2);
  \draw[->,thick,black!70] (c4_0) -- (c5_1);
  \draw[->,thick,black!70] (c6_2) -- (c5_3);
  \draw[->,thick,black!70] (c7_3) -- (c6_2);
  \draw[->,thick,black!70] (c7_1) -- (c6_2);
  \draw[->,thick,black!70] (c6_0) -- (c7_1);
  \draw[->,thick,black!70] (c7_2) -- (c6_2);
  \draw[->,thick,black!70] (c8_1) -- (c7_2);
  \draw[->,thick,black!70] (c8_2) -- (c7_2);
  \draw[->,thick,black!70] (c8_3) -- (c8_2);
  \draw[->,thick,black!70] (c3_5) -- (c4_4);
  \draw[->,thick,black!70] (c3_6) -- (c3_5);
  \draw[->,thick,black!70] (c2_4) -- (c3_5);
  \draw[->,thick,black!70] (c1_3) -- (c2_4);
  \draw[->,thick,black!70] (c2_6) -- (c3_5);
  \draw[->,thick,black!70] (c2_7) -- (c2_6);
  \draw[->,thick,black!70] (c1_7) -- (c2_6);
  \draw[->,thick,black!70] (c0_8) -- (c1_7);
  \draw[->,thick,black!70] (c2_5) -- (c3_5);
  \draw[->,thick,black!70] (c1_6) -- (c2_5);
  \draw[->,thick,black!70] (c1_5) -- (c2_5);
  \draw[->,thick,black!70] (c0_5) -- (c1_5);
  \draw[->,thick,black!70] (c1_4) -- (c2_5);
  \draw[->,thick,black!70] (c0_4) -- (c1_4);
  \draw[->,thick,black!70] (c0_3) -- (c1_4);
  \draw[->,thick,black!70] (c0_2) -- (c0_3);
  \draw[->,thick,black!70] (c4_6) -- (c3_5);
  \draw[->,thick,black!70] (c5_6) -- (c4_6);
  \draw[->,thick,black!70] (c4_7) -- (c4_6);
  \draw[->,thick,black!70] (c3_8) -- (c4_7);
  \draw[->,thick,black!70] (c3_7) -- (c4_6);
  \draw[->,thick,black!70] (c4_8) -- (c3_7);
  \draw[->,thick,black!70] (c2_8) -- (c3_7);
  \draw[->,thick,black!70] (c1_8) -- (c2_8);
  \draw[->,thick,black!70] (c5_7) -- (c4_6);
  \draw[->,thick,black!70] (c5_8) -- (c5_7);
  \draw[->,thick,black!70] (c6_8) -- (c5_7);
  \draw[->,thick,black!70] (c7_7) -- (c6_8);
  \draw[->,thick,black!70] (c6_7) -- (c5_7);
  \draw[->,thick,black!70] (c7_8) -- (c6_7);
  \draw[->,thick,black!70] (c7_6) -- (c6_7);
  \draw[->,thick,black!70] (c8_5) -- (c7_6);
  \draw[->,thick,black!70] (c4_5) -- (c4_4);
  \draw[->,thick,black!70] (c3_4) -- (c4_4);
\end{tikzpicture}}
\caption{Left: a stack of $64$ tokens on $\cK_8$; the target (thick border) absorbs $1,2,4,8,16,32$. Right: a stack of $66$ tokens on $\cK_9$; the central cell absorbs its eight neighbours, bringing $1,1,1,2,4,8,16,32$ tokens; the $15$ cells without a disc are not used. Each cell carries the size of its stack when it moves, arrows show the moves, and colours show the depth, from the root (red) to the deepest leaves.}
\label{fig:king64}
\end{figure}

\begin{proof}
The binomial tree $B_6$, whose root absorbs stacks of $1,2,4,8,16,32$ built in the same way, embeds in $\cK_8$ with its root on a central cell (Figure~\ref{fig:king64}). Adding two leaves attached to the root gives the absorption sequence $[1,1,1,2,4,8,16,32]$, which satisfies the ladder condition and yields $1+1+1+1+2+4+8+16+32=66$ tokens; the corresponding tree embeds in $\cK_9$ with its root on the central cell.
\end{proof}

\begin{theorem}\label{thm:king66}
A stack on the king grid has at most $66$ tokens. \stH
\end{theorem}

\begin{figure}[H]
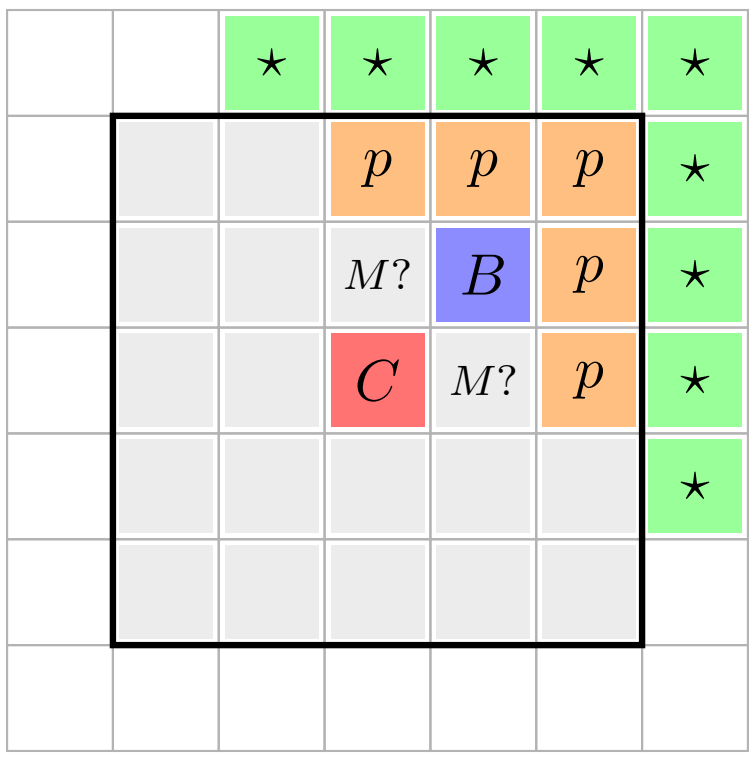

\centering
\kingboard{7}{0.7}{1/1/gray!15/{}, 2/1/gray!15/{}, 3/1/gray!15/{}, 4/1/gray!15/{}, 5/1/gray!15/{}, 1/2/gray!15/{}, 2/2/gray!15/{}, 3/2/gray!15/{}, 4/2/gray!15/{}, 5/2/gray!15/{}, 6/2/green!40/{$\star$}, 1/3/gray!15/{}, 2/3/gray!15/{}, 3/3/red!55/{$C$}, 4/3/gray!15/{\scriptsize $M$?}, 5/3/orange!50/{$p$}, 6/3/green!40/{$\star$}, 1/4/gray!15/{}, 2/4/gray!15/{}, 3/4/gray!15/{\scriptsize $M$?}, 4/4/blue!45/{$B$}, 5/4/orange!50/{$p$}, 6/4/green!40/{$\star$}, 1/5/gray!15/{}, 2/5/gray!15/{}, 3/5/orange!50/{$p$}, 4/5/orange!50/{$p$}, 5/5/orange!50/{$p$}, 6/5/green!40/{$\star$}, 2/6/green!40/{$\star$}, 3/6/green!40/{$\star$}, 4/6/green!40/{$\star$}, 5/6/green!40/{$\star$}, 6/6/green!40/{$\star$}}{\draw[very thick,black] (1,1) rectangle (6,6);}
\caption{Step 4 of the proof of Theorem~\ref{thm:king66}. The $5\times5$ square (bold) is saturated. The diagonal cell $B$ can have as children its $5$ doors $p$ (and possibly the cell $M$, which then has no child). The grandchildren of $B$ lie among the $9$ cells $\star$ of the third crown.}
\label{fig:king-crown3}
\end{figure}

\begin{proof}
Consider a stack of $N$ tokens on a cell $C$, with $k$ children bringing $s_1,\dots,s_k$ tokens, the $i$-th child having $c_i$ children.

\emph{Step 1: budget.} By Proposition~\ref{prop:budget} with $|B_2(C)|\le25$, we get $L(N)\le24$, hence $N\le68$ since $L(69)=25$. Suppose, for a contradiction, that $N\in\{67,68\}$.

\emph{Step 2: saturation.} As $L(67)=L(68)=24$, all inequalities of Proposition~\ref{prop:budget} are equalities: the $5\times5$ square $B_2(C)$ lies entirely in the board, all its cells have depth at most $2$, and the $i$-th child of $C$ has exactly $\clog{s_i}$ children. Moreover $k\ge7$, since $N>2^6$; so at most one cell of the first crown, which we call $M$, is not a child of $C$.

\emph{Step 3: a large stack enters through a diagonal cell.} Order the stacks absorbed by $C$ increasingly and let $t$ be the last one. As $C$ absorbs at most $8$ stacks of total $N-1\ge66$, we have $t\ge9$. Suppose $t\le30$. Before its last absorption $C$ has $N-t$ tokens, with $37\le N-t\le 59$; writing $N-t=32+r$, Lemma~\ref{lem:cost} gives
\[
\sum_{i}\gamma(s_i)\ \ge\ \gamma(t)+L(N-t)=\gamma(t)+16+\clog{r}.
\]
If $9\le t\le16$, then $\gamma(t)=5$ and $r\ge19$, so the cost is at least $26$. If $17\le t\le30$, then $\gamma(t)=6$ and $r\ge5$, so the cost is at least $25$. Both contradict $\sum_i\gamma(s_i)\le24$. Hence some neighbour $B$ of $C$ brings $s_B\ge31$ tokens; the ladder condition gives $s_B\le 1+(N-1-s_B)$, so $s_B\le34$, and by Step~2, $B$ has exactly $\clog{s_B}\in\{5,6\}$ children.

An orthogonal cell has $7$ neighbours other than $C$: its $3$ doors and $4$ cells of the first crown. Its children are not children of $C$, so they lie among its doors and $M$: it has at most $4$ children and brings at most $2^4=16$ tokens. Therefore $B$ is a diagonal cell, whose possible children are its $5$ doors and possibly $M$.

\emph{Step 4: the third crown is too small.} The grandchildren of $B$ have depth $3$, hence lie outside $B_2(C)$ by Step~2. If $M$ is a child of $B$, it has no child, since all its neighbours lie in $B_2(C)$. A child of $B$ lying on a door has its children in the third crown; the neighbours of the $5$ doors of $B$ in the third crown are only $9$ cells (Figure~\ref{fig:king-crown3}). So $B$ has at most $9$ grandchildren.

On the other hand, if $B$ absorbs stacks of sizes $t_1,\dots,t_j$ with $j=\clog{s_B}$, its children have at least $\clog{t_i}$ children each (Lemma~\ref{lem:children}), and Lemma~\ref{lem:cost} applied to $B$ gives
\[
\sum_{i=1}^{j}\clog{t_i}=\sum_{i=1}^{j}\gamma(t_i)-j\ \ge\ L(s_B)-\clog{s_B},
\]
which equals $15-5=10$ for $s_B\in\{31,32\}$, $16-6=10$ for $s_B=33$ and $17-6=11$ for $s_B=34$. Thus $B$ has at least $10$ grandchildren on distinct cells among $9$: a contradiction.
\end{proof}

\begin{corollary}\label{cor:king-one-stack}
$\at(\cK_n)=1$ if and only if $n\le 8$. \stH
\end{corollary}

\begin{proof}
For $n\ge9$ the board has $n^2\ge81>66$ tokens. For $n\le 8$, see Proposition~\ref{prop:king64} and Section~\ref{subsec:king-one} for $n=6,7$ (the cases $n\le5$ are immediate or shown there as well).
\end{proof}

\begin{remark}
Step~1 only sees the \emph{number} of cells of the first two crowns. What concludes is their \emph{shape}: an orthogonal cell has only $3$ doors, which forces the large stack to enter through a diagonal cell, whose third crown is too narrow. On the hexagonal grid the maximum is reached through a lateral fusion; on the king grid, on the contrary, the stack of $66$ of Proposition~\ref{prop:king64} is obtained by a target that absorbs all eight of its neighbours.
\end{remark}

\section{The profile lemma}\label{subsec:king-profile}

The cost lemma (Lemma~\ref{lem:cost}) controls the cells of depth $1$ and $2$. The following lemma controls all depths at once; it holds for ladder trees in any graph. A \emph{ladder tree} is a rooted tree in which, at every vertex, the sizes of the subtrees of the children satisfy the ladder condition; by Chapter~\ref{sec:tools}, fusion trees are exactly ladder trees embedded in the graph.

For $n\ge0$ let $s_2(n)$ be the number of ones in the binary expansion of $n$. For $t\ge1$ and $j\ge1$ set
\[
F(t,j)=\#\{0\le n<t: s_2(n)\ge j\},\qquad \kappa_d(t)=t-F(t,d+1)=\#\{0\le n<t: s_2(n)\le d\}.
\]

\begin{lemma}[Profile]\label{lem:profile}
A ladder tree with $t$ vertices has at most $F(t,j)$ vertices of depth at least $j$, for every $j\ge1$; equivalently, at least $\kappa_d(t)$ vertices of depth at most $d$, for every $d\ge0$. These bounds are attained simultaneously for all $j$ by the tree on $\{0,\dots,t-1\}$ in which the parent of $n\ge1$ is $n$ with its lowest binary one removed. \stH
\end{lemma}

\begin{proof}
\emph{The extremal tree.} The depth of $n$ is $s_2(n)$. The children of $n$ are the $n+2^i<t$ with $2^i$ smaller than the lowest power of $2$ in $n$ (all powers if $n=0$), and the subtree of $n+2^i$ lies in $\{n+2^i+m:0\le m<2^i\}$. If $n$ absorbs its children in the order $i=0,1,2,\dots$, it carries exactly $2^i$ tokens when it absorbs $n+2^i$, so the ladder condition holds.

\emph{A recursion.} Splitting even and odd integers, and setting $F(t,j)=t$ for $j\le0$,
\begin{equation}\label{eq:F-rec}
F(t,j)=F(\lceil t/2\rceil,j)+F(\lfloor t/2\rfloor,j-1).
\end{equation}

\emph{Key inequality.} For $0\le v\le u$ and all $j$,
\begin{equation}\label{eq:F-key}
F(u,j)+F(v,j-1)\le F(u+v,j).
\end{equation}
This is an equality for $j\le1$, obvious for $v=0$, and for $u=v$ it is the equality~\eqref{eq:F-rec} for $t=2u$. Otherwise let $j\ge2$ and $1\le v<u$, and write $u=2a$ or $2a+1$ and $v=2b$ or $2b+1$. We bound the left-hand side by the sum of two brackets $F(x,j)+F(y,j-1)$ and $F(x',j-1)+F(y',j-2)$ with $x\ge y$, $x'\ge y'$, $x+y=\lceil(u+v)/2\rceil$ and $x'+y'=\lfloor(u+v)/2\rfloor$. If $u$ and $v$ are not both odd, expanding the two terms by~\eqref{eq:F-rec} and grouping them gives exactly two such brackets, for instance $[F(a,j)+F(b,j-1)]+[F(a,j-1)+F(b,j-2)]$ when both are even. If both are odd, then $b<a$ and the expansion is $F(a+1,j)+F(a,j-1)+F(b+1,j-1)+F(b,j-2)$. Passing from $b$ to $b+1$ adds $1$ to $F(\cdot,i)$ if $s_2(b)\ge i$ and $0$ otherwise, so $F(b+1,j-1)-F(b,j-1)\le F(b+1,j-2)-F(b,j-2)$; hence the expansion is at most $[F(a+1,j)+F(b,j-1)]+[F(a,j-1)+F(b+1,j-2)]$. By induction on $u+v$, each bracket is at most the corresponding term of~\eqref{eq:F-rec} for $F(u+v,j)$.

\emph{Upper bound.} By induction on $t$. Let $S$ be the subtree of the largest child of the root and $T'$ the rest; the ladder condition gives $v=|S|\le u=|T'|$. The vertices of depth at least $j$ are those of $T'$ and those of depth at least $j-1$ in $S$; by induction and~\eqref{eq:F-key} there are at most $F(u,j)+F(v,j-1)\le F(t,j)$ of them.
\end{proof}

For $d=2$ one recovers the cost lemma: $L(P)=\kappa_2(P)-1$, the root being counted in $\kappa_2$. For $t=2^k$, $\kappa_d(2^k)=\sum_{i\le d}\binom ki$. In particular a stack of $t$ tokens has depth at most $\lfloor\log_2 t\rfloor$, so every stack fits in the $13\times13$ square centred at its root, and a stack containing two cells of depth at least $j$ has at least $2^j+2^{j-1}$ tokens. Table~\ref{tab:kappa} lists the values used below.

\begin{table}[H]
\centering
\small
\begin{tabular}{l*{11}{c}}
\toprule
$t$ & $9$ & $13$ & $23$ & $25$ & $35$ & $41$ & $43$ & $58$ & $65$ & $66$ & $67$\\
\midrule
$\kappa_1(t)$ & $5$ & $5$ & $6$ & $6$ & $7$ & $7$ & $7$ & $7$ & $8$ & $8$ & $8$\\
$\kappa_2(t)$ & $8$ & $11$ & $15$ & $16$ & $19$ & $21$ & $21$ & $22$ & $23$ & $24$ & $25$\\
$\kappa_3(t)$ & $9$ & $13$ & $22$ & $23$ & $29$ & $34$ & $36$ & $42$ & $43$ & $44$ & $45$\\
$\kappa_4(t)$ & $9$ & $13$ & $23$ & $25$ & $34$ & $40$ & $42$ & $55$ & $58$ & $59$ & $60$\\
\bottomrule
\end{tabular}

\medskip
\begin{tabular}{l*{12}{c}}
\toprule
$t$ & $44$ & $45$ & $46$ & $47$ & $48$ & $49$ & $50$ & $51$ & $52$ & $53$ & $54$ & $55$\\
\midrule
$\kappa_3(t)$ & $36$ & $37$ & $37$ & $37$ & $37$ & $38$ & $39$ & $40$ & $40$ & $41$ & $41$ & $41$\\
$\kappa_4(t)$ & $43$ & $44$ & $45$ & $46$ & $46$ & $47$ & $48$ & $49$ & $50$ & $51$ & $52$ & $53$\\
\midrule
$t$ & $56$ & $57$ & $58$ & $59$ & $60$ & $61$ & $62$ & $63$ & $64$ & $65$ & $66$ &\\
\midrule
$\kappa_3(t)$ & $41$ & $42$ & $42$ & $42$ & $42$ & $42$ & $42$ & $42$ & $42$ & $43$ & $44$ &\\
$\kappa_4(t)$ & $53$ & $54$ & $55$ & $56$ & $56$ & $57$ & $57$ & $57$ & $57$ & $58$ & $59$ &\\
\bottomrule
\end{tabular}
\caption{Values of $\kappa_d(t)$, the minimum number of cells of depth at most $d$ in a stack of $t$ tokens.}
\label{tab:kappa}
\end{table}

\begin{lemma}[Joint budget]\label{lem:joint}
If a board $\cK_{a,b}$ is reduced to stacks of $N_1,\dots,N_k$ tokens with roots $C_1,\dots,C_k$, then for all $d_1,\dots,d_k\ge0$,
\[
\kappa_{d_1}(N_1)+\dots+\kappa_{d_k}(N_k)\ \le\ \#\bigl(B_{d_1}(C_1)\cup\dots\cup B_{d_k}(C_k)\bigr). \qquad\stH
\]
\end{lemma}

\begin{proof}
The cells of depth at most $d_i$ of the $i$-th stack lie in $B_{d_i}(C_i)$ (Lemma~\ref{lem:range}); the stacks are disjoint; apply Lemma~\ref{lem:profile} to each.
\end{proof}

When a budget is attained exactly, the shape of the stack is almost forced. We then use the decomposition from the proof of Lemma~\ref{lem:profile}. For a ladder tree $T$, let $D_T(j)$ be its number of vertices of depth at least $j$.

\begin{lemma}[Decomposition]\label{lem:decomp}
Let $T$ be a ladder tree with $t$ vertices, $S$ the subtree of the largest child of the root, with $v$ vertices, and $T'$ the rest, with $u=t-v\ge v$ vertices. For every $j\ge1$, $D_T(j)=D_{T'}(j)+D_S(j-1)$, $D_{T'}(j)\le F(u,j)$ and $D_S(j-1)\le F(v,j-1)$. \stH
\end{lemma}

\begin{remark}[Joint budget inside a stack]\label{rem:joint-inside}
In a stack with target $C$, let $s$ be the root of $S$. The trees $S$ and $T'$ are two disjoint ladder trees, with adjacent roots $s$ and $C$. So the proof of Lemma~\ref{lem:joint} applies to them as if they were two stacks: in any graph, for all $d,d'\ge0$,
\[
\kappa_d(u)+\kappa_{d'}(v)\ \le\ \#\bigl(B_d(C)\cup B_{d'}(s)\bigr). \qquad\stH
\]
\end{remark}

\begin{lemma}[Two roots]\label{lem:two-roots}
Let a stack of $N$ tokens, $57\le N\le66$, have root $C$; let $S$, $s$, $v$, $T'$, $u=N-v$ be as in Lemma~\ref{lem:decomp}. Then $u\le36$. Consequently the cells of the stack at distance at least $5$ from both $C$ and $s$ are at most $1$ if $N\le63$ and at most $2$ if $N\ge64$; those at distance at least $4$ from both are at most $11$ if $N\le63$ and at most $12$ if $N\ge64$. \stH
\end{lemma}

\begin{proof}
At most $25$ cells are within distance $2$ of $C$, so $F(u,3)+F(v,2)\ge N-25$, which reads $\kappa_2(u)+\clog{v}\le24$. We have $v\ge5$. If $u\ge37$: $\kappa_2(u)=20$ for $37\le u\le40$ (then $v\ge17$, $\clog v\ge5$), $21$ for $41\le u\le48$ (then $v\ge9$, $\clog v\ge4$), $22$ for $49\le u\le64$ ($\clog v\ge3$); the sum is always at least $25$. So $u\le36$, $F(u,5)\le1$, $F(u,4)\le6$; and $v\le33$ gives $F(v,5)\le1$, $F(v,4)\le6$, while $N\le63$ gives $v\le31$, $F(v,5)=0$, $F(v,4)\le5$. A cell of $T'$ has depth at least its distance to $C$, a cell of $S$ depth in $S$ at least its distance to $s$.
\end{proof}

\section{Stacks near a side, and strips}\label{subsec:king-strips}

\begin{proposition}\label{prop:king-side}
On any board, a stack whose root lies in a corner has at most $8$ tokens; on the first row, at most $24$; on the second row, at most $40$; on the third row, at most $64$. These bounds are attained. \stH
\end{proposition}

\begin{figure}[H]
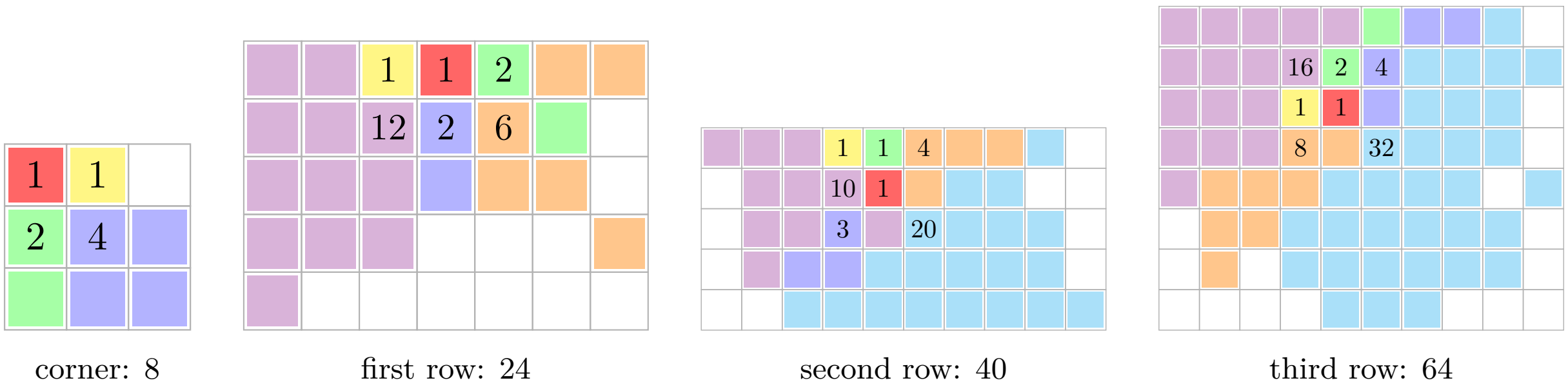

\centering
\begin{minipage}[b]{0.12\textwidth}\centering\resizebox{\textwidth}{!}{\kingrect{3}{3}{0.6}{2/0/red!60/{1}, 2/1/yellow!60/{1}, 1/0/green!35/{2}, 1/1/blue!30/{4}, 1/2/blue!30/{}, 0/0/green!35/{}, 0/1/blue!30/{}, 0/2/blue!30/{}}}\par\smallskip\footnotesize corner: $8$\end{minipage}\hfill
\begin{minipage}[b]{0.26\textwidth}\centering\resizebox{\textwidth}{!}{\kingrect{5}{7}{0.6}{4/0/violet!30/{}, 4/1/violet!30/{}, 4/2/yellow!60/{1}, 4/3/red!60/{1}, 4/4/green!35/{2}, 4/5/orange!45/{}, 4/6/orange!45/{}, 3/0/violet!30/{}, 3/1/violet!30/{}, 3/2/violet!30/{12}, 3/3/blue!30/{2}, 3/4/orange!45/{6}, 3/5/green!35/{}, 2/0/violet!30/{}, 2/1/violet!30/{}, 2/2/violet!30/{}, 2/3/blue!30/{}, 2/4/orange!45/{}, 2/5/orange!45/{}, 1/0/violet!30/{}, 1/1/violet!30/{}, 1/2/violet!30/{}, 1/6/orange!45/{}, 0/0/violet!30/{}}}\par\smallskip\footnotesize first row: $24$\end{minipage}\hfill
\begin{minipage}[b]{0.26\textwidth}\centering\resizebox{\textwidth}{!}{\kingrect{5}{10}{0.6}{4/0/violet!30/{}, 4/1/violet!30/{}, 4/2/violet!30/{}, 4/3/yellow!60/{1}, 4/4/green!35/{1}, 4/5/orange!45/{4}, 4/6/orange!45/{}, 4/7/orange!45/{}, 4/8/cyan!30/{}, 3/1/violet!30/{}, 3/2/violet!30/{}, 3/3/violet!30/{10}, 3/4/red!60/{1}, 3/5/orange!45/{}, 3/6/cyan!30/{}, 3/7/cyan!30/{}, 2/1/violet!30/{}, 2/2/violet!30/{}, 2/3/blue!30/{3}, 2/4/violet!30/{}, 2/5/cyan!30/{20}, 2/6/cyan!30/{}, 2/7/cyan!30/{}, 2/8/cyan!30/{}, 1/1/violet!30/{}, 1/2/blue!30/{}, 1/3/blue!30/{}, 1/4/cyan!30/{}, 1/5/cyan!30/{}, 1/6/cyan!30/{}, 1/7/cyan!30/{}, 1/8/cyan!30/{}, 0/2/cyan!30/{}, 0/3/cyan!30/{}, 0/4/cyan!30/{}, 0/5/cyan!30/{}, 0/6/cyan!30/{}, 0/7/cyan!30/{}, 0/8/cyan!30/{}, 0/9/cyan!30/{}}}\par\smallskip\footnotesize second row: $40$\end{minipage}\hfill
\begin{minipage}[b]{0.26\textwidth}\centering\resizebox{\textwidth}{!}{\kingrect{8}{10}{0.6}{7/0/violet!30/{}, 7/1/violet!30/{}, 7/2/violet!30/{}, 7/3/violet!30/{}, 7/4/violet!30/{}, 7/5/green!35/{}, 7/6/blue!30/{}, 7/7/blue!30/{}, 7/8/cyan!30/{}, 6/0/violet!30/{}, 6/1/violet!30/{}, 6/2/violet!30/{}, 6/3/violet!30/{16}, 6/4/green!35/{2}, 6/5/blue!30/{4}, 6/6/cyan!30/{}, 6/7/cyan!30/{}, 6/8/cyan!30/{}, 6/9/cyan!30/{}, 5/0/violet!30/{}, 5/1/violet!30/{}, 5/2/violet!30/{}, 5/3/yellow!60/{1}, 5/4/red!60/{1}, 5/5/blue!30/{}, 5/6/cyan!30/{}, 5/7/cyan!30/{}, 5/8/cyan!30/{}, 4/0/violet!30/{}, 4/1/violet!30/{}, 4/2/violet!30/{}, 4/3/orange!45/{8}, 4/4/orange!45/{}, 4/5/cyan!30/{32}, 4/6/cyan!30/{}, 4/7/cyan!30/{}, 4/8/cyan!30/{}, 3/0/violet!30/{}, 3/1/orange!45/{}, 3/2/orange!45/{}, 3/3/orange!45/{}, 3/4/cyan!30/{}, 3/5/cyan!30/{}, 3/6/cyan!30/{}, 3/7/cyan!30/{}, 3/9/cyan!30/{}, 2/1/orange!45/{}, 2/2/orange!45/{}, 2/3/cyan!30/{}, 2/4/cyan!30/{}, 2/5/cyan!30/{}, 2/6/cyan!30/{}, 2/7/cyan!30/{}, 2/8/cyan!30/{}, 1/1/orange!45/{}, 1/3/cyan!30/{}, 1/4/cyan!30/{}, 1/5/cyan!30/{}, 1/6/cyan!30/{}, 1/7/cyan!30/{}, 1/8/cyan!30/{}, 0/4/cyan!30/{}, 0/5/cyan!30/{}, 0/6/cyan!30/{}}}\par\smallskip\footnotesize third row: $64$\end{minipage}
\caption{The bounds of Proposition~\ref{prop:king-side} are attained. The side of the board is at the top of each picture; each colour is a zone first gathered into one stack, whose number gives its size and position, and the target (red) then absorbs these stacks by increasing size (corner: $1,2,4$; first row: $1,2,2,6,12$; second row: $1,1,3,4,10,20$; third row: $1,2,4,8,16,32$). The moves are given in Appendix~\ref{app:king}.}
\label{fig:king-sides}
\end{figure}

\begin{proof}
Lemma~\ref{lem:joint} with a single stack and a single radius. Corner, $d=1$: $4<\kappa_1(9)=5$. First row, $d=2$: $3\times5=15<\kappa_2(25)=16$. Second row, $d=2$: $4\times5=20<\kappa_2(41)=21$. Third row, $d=3$: $6\times7=42<\kappa_3(65)=43$. Constructions are shown in Figure~\ref{fig:king-sides}.
\end{proof}

Let $M_a$ be the largest stack on a strip of width $a$ (infinite in the other direction). Since a stack fits in a $13\times13$ square, it is also the largest stack on any $a\times b$ rectangle with $b\ge13$.

\begin{theorem}\label{thm:king-strips}
$M_1=4$, $M_2=12$, $M_3=22$, $M_4=34$, $M_5=42$, $M_6=56$ and $M_7=64$. \stH
\end{theorem}

\begin{figure}[H]
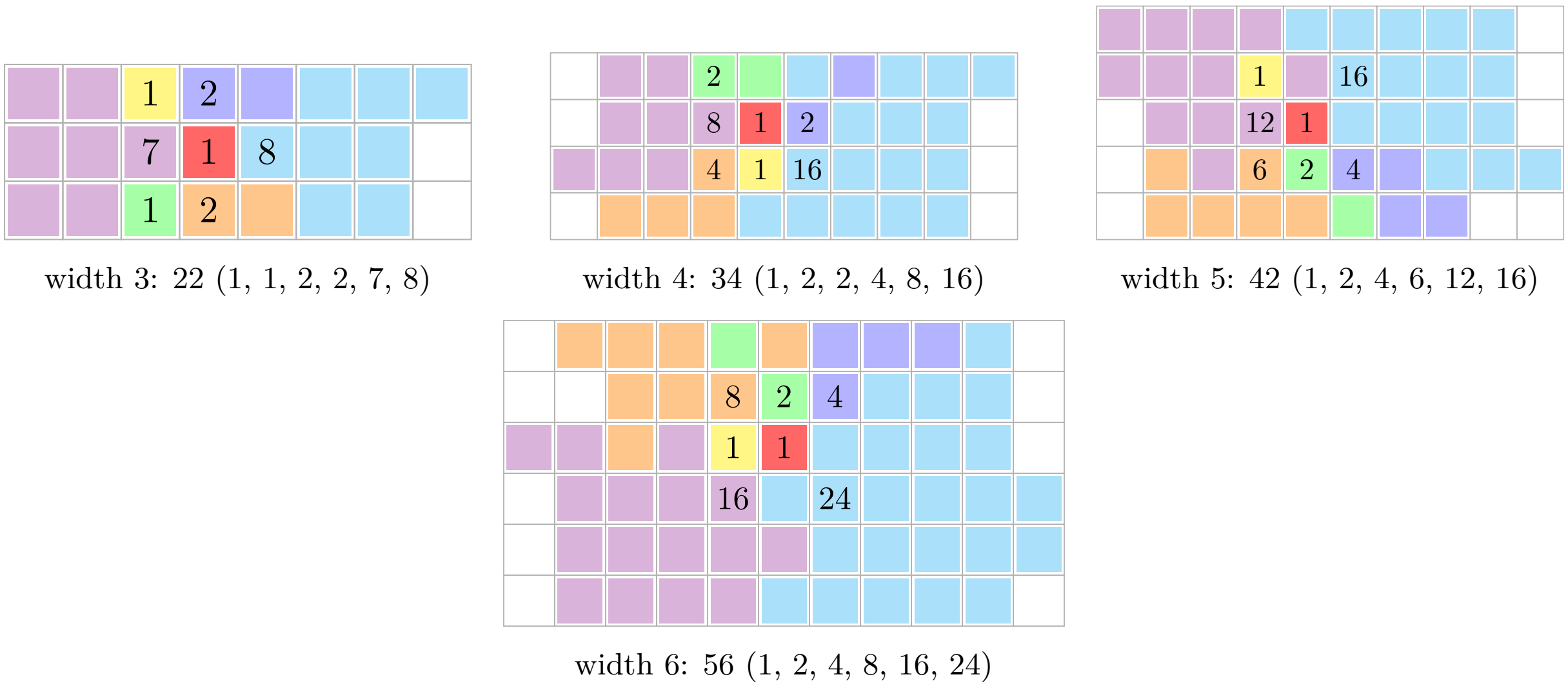

\centering
\begin{minipage}[b]{0.3\textwidth}\centering\resizebox{\textwidth}{!}{\kingrect{3}{8}{0.6}{2/0/violet!30/{}, 2/1/violet!30/{}, 2/2/yellow!60/{1}, 2/3/blue!30/{2}, 2/4/blue!30/{}, 2/5/cyan!30/{}, 2/6/cyan!30/{}, 2/7/cyan!30/{}, 1/0/violet!30/{}, 1/1/violet!30/{}, 1/2/violet!30/{7}, 1/3/red!60/{1}, 1/4/cyan!30/{8}, 1/5/cyan!30/{}, 1/6/cyan!30/{}, 0/0/violet!30/{}, 0/1/violet!30/{}, 0/2/green!35/{1}, 0/3/orange!45/{2}, 0/4/orange!45/{}, 0/5/cyan!30/{}, 0/6/cyan!30/{}}}\par\smallskip\footnotesize width $3$: $22$ (1, 1, 2, 2, 7, 8)\end{minipage}\hfill
\begin{minipage}[b]{0.3\textwidth}\centering\resizebox{\textwidth}{!}{\kingrect{4}{10}{0.6}{3/1/violet!30/{}, 3/2/violet!30/{}, 3/3/green!35/{2}, 3/4/green!35/{}, 3/5/cyan!30/{}, 3/6/blue!30/{}, 3/7/cyan!30/{}, 3/8/cyan!30/{}, 3/9/cyan!30/{}, 2/1/violet!30/{}, 2/2/violet!30/{}, 2/3/violet!30/{8}, 2/4/red!60/{1}, 2/5/blue!30/{2}, 2/6/cyan!30/{}, 2/7/cyan!30/{}, 2/8/cyan!30/{}, 1/0/violet!30/{}, 1/1/violet!30/{}, 1/2/violet!30/{}, 1/3/orange!45/{4}, 1/4/yellow!60/{1}, 1/5/cyan!30/{16}, 1/6/cyan!30/{}, 1/7/cyan!30/{}, 1/8/cyan!30/{}, 0/1/orange!45/{}, 0/2/orange!45/{}, 0/3/orange!45/{}, 0/4/cyan!30/{}, 0/5/cyan!30/{}, 0/6/cyan!30/{}, 0/7/cyan!30/{}, 0/8/cyan!30/{}}}\par\smallskip\footnotesize width $4$: $34$ (1, 2, 2, 4, 8, 16)\end{minipage}\hfill
\begin{minipage}[b]{0.3\textwidth}\centering\resizebox{\textwidth}{!}{\kingrect{5}{10}{0.6}{4/0/violet!30/{}, 4/1/violet!30/{}, 4/2/violet!30/{}, 4/3/violet!30/{}, 4/4/cyan!30/{}, 4/5/cyan!30/{}, 4/6/cyan!30/{}, 4/7/cyan!30/{}, 4/8/cyan!30/{}, 3/0/violet!30/{}, 3/1/violet!30/{}, 3/2/violet!30/{}, 3/3/yellow!60/{1}, 3/4/violet!30/{}, 3/5/cyan!30/{16}, 3/6/cyan!30/{}, 3/7/cyan!30/{}, 3/8/cyan!30/{}, 2/1/violet!30/{}, 2/2/violet!30/{}, 2/3/violet!30/{12}, 2/4/red!60/{1}, 2/5/cyan!30/{}, 2/6/cyan!30/{}, 2/7/cyan!30/{}, 2/8/cyan!30/{}, 1/1/orange!45/{}, 1/2/violet!30/{}, 1/3/orange!45/{6}, 1/4/green!35/{2}, 1/5/blue!30/{4}, 1/6/blue!30/{}, 1/7/cyan!30/{}, 1/8/cyan!30/{}, 1/9/cyan!30/{}, 0/1/orange!45/{}, 0/2/orange!45/{}, 0/3/orange!45/{}, 0/4/orange!45/{}, 0/5/green!35/{}, 0/6/blue!30/{}, 0/7/blue!30/{}}}\par\smallskip\footnotesize width $5$: $42$ (1, 2, 4, 6, 12, 16)\end{minipage}\par\medskip
\begin{minipage}[b]{0.36\textwidth}\centering\resizebox{\textwidth}{!}{\kingrect{6}{11}{0.6}{5/1/orange!45/{}, 5/2/orange!45/{}, 5/3/orange!45/{}, 5/4/green!35/{}, 5/5/orange!45/{}, 5/6/blue!30/{}, 5/7/blue!30/{}, 5/8/blue!30/{}, 5/9/cyan!30/{}, 4/2/orange!45/{}, 4/3/orange!45/{}, 4/4/orange!45/{8}, 4/5/green!35/{2}, 4/6/blue!30/{4}, 4/7/cyan!30/{}, 4/8/cyan!30/{}, 4/9/cyan!30/{}, 3/0/violet!30/{}, 3/1/violet!30/{}, 3/2/orange!45/{}, 3/3/violet!30/{}, 3/4/yellow!60/{1}, 3/5/red!60/{1}, 3/6/cyan!30/{}, 3/7/cyan!30/{}, 3/8/cyan!30/{}, 3/9/cyan!30/{}, 2/1/violet!30/{}, 2/2/violet!30/{}, 2/3/violet!30/{}, 2/4/violet!30/{16}, 2/5/cyan!30/{}, 2/6/cyan!30/{24}, 2/7/cyan!30/{}, 2/8/cyan!30/{}, 2/9/cyan!30/{}, 2/10/cyan!30/{}, 1/1/violet!30/{}, 1/2/violet!30/{}, 1/3/violet!30/{}, 1/4/violet!30/{}, 1/5/violet!30/{}, 1/6/cyan!30/{}, 1/7/cyan!30/{}, 1/8/cyan!30/{}, 1/9/cyan!30/{}, 1/10/cyan!30/{}, 0/1/violet!30/{}, 0/2/violet!30/{}, 0/3/violet!30/{}, 0/4/violet!30/{}, 0/5/cyan!30/{}, 0/6/cyan!30/{}, 0/7/cyan!30/{}, 0/8/cyan!30/{}, 0/9/cyan!30/{}}}\par\smallskip\footnotesize width $6$: $56$ (1, 2, 4, 8, 16, 24)\end{minipage}
\caption{Maximum stacks on strips of width $3$, $4$, $5$ and $6$. Each colour is a zone first gathered into one stack, whose number gives its size and position; the target (red) then absorbs these stacks by increasing size, in the order indicated. White cells are not used. The stack of $64$ in width $7$ and all the moves are given in Appendix~\ref{app:king}.}
\label{fig:king-strips}
\end{figure}

\begin{proof}
\emph{Upper bounds for $a\le5$}, by Lemma~\ref{lem:joint} with one radius: $a=1$, $d=1$: $3<\kappa_1(5)=4$; $a=2$, $d=2$: $10<\kappa_2(13)=11$; $a=3$, $d=3$: $21<\kappa_3(23)=22$; $a=4$, $d=3$: $28<\kappa_3(35)=29$; $a=5$, $d=3$: $35<\kappa_3(43)=36$. For $a=6$ the budget ($d=4$, $54<\kappa_4(58)=55$) only gives $M_6\le57$, and $57$ is excluded by Proposition~\ref{prop:M6}.

\emph{Upper bound for $a=7$.} Number the rows from $0$ to $6$, and suppose that a stack has $N\ge65$ tokens; then $N\in\{65,66\}$ (Theorem~\ref{thm:king66}). By Proposition~\ref{prop:king-side}, its root $C$ is on the middle row. With the notation of Lemma~\ref{lem:decomp}, $33\le u\le36$ by Lemma~\ref{lem:two-roots}, so $29\le v\le33$, and
\[
\begin{array}{c|cccc}
u&33&34&35&36\\\hline
\kappa_2(u)&17&18&19&19
\end{array}
\qquad\qquad
\begin{array}{c|ccccc}
v&29&30&31&32&33\\\hline
\kappa_2(v)&16&16&16&16&17\\
\kappa_3(v)&26&26&26&26&27
\end{array}
\]
Hence $\kappa_2(u)+\kappa_2(v)\ge33$ and $\kappa_2(u)+\kappa_3(v)\ge43$. If the root $s$ of $S$ is on the middle row, $B_2(C)\cup B_2(s)$ has at most $5\times6=30<33$ cells. Otherwise $s$ is, by symmetry, on the row above; then $B_2(C)\subset B_3(s)$, and $B_3(s)$ has at most $6\times7=42<43$ cells. Both cases contradict Remark~\ref{rem:joint-inside}.

\emph{Constructions.} The rectangles $1\times4$ and $2\times6$ can be gathered into one stack (Theorem~\ref{thm:king-one}); stacks of $22$, $34$, $42$, $56$ on strips of width $3$, $4$, $5$, $6$ are shown in Figure~\ref{fig:king-strips}, and a stack of $64$ on a strip of width $7$ in Figure~\ref{fig:king-tree-w7_64}. The root of the last one is on the third row.
\end{proof}

\begin{proposition}\label{prop:M6}
A stack on a strip of width $6$ has at most $56$ tokens. \stH
\end{proposition}

\begin{proof}
Suppose a stack of $57$ tokens has its root in column $j$. As $\kappa_4(57)=54=6\times9$ and $\kappa_3(57)=42=6\times7$, both budgets are attained: the $54$ cells of columns $j-4$ to $j+4$ belong to the stack, those of columns $j-3$ to $j+3$ are exactly the cells of depth at most $3$, and those of columns $j\pm4$ have depth exactly $4$. The $3$ remaining cells have depth $5$ (the depth is at most $\lfloor\log_2 57\rfloor=5$), so they lie in columns $j\pm5$; thus $D_T(5)=3$, and each of the columns $j-4$, $j+4$ contains six cells of depth $4$.

With the notation of Lemma~\ref{lem:decomp}, $3=D_T(5)\le F(u,5)+F(v,4)$ with $u=57-v$ and $v\le28$. The integers below $57$ with at least five ones are $31,47,55$, and those below $28$ with at least four ones are $15,23,27$; hence $F(u,5)+F(v,4)\ge3$ only for $v=28$ ($F(29,5)=0$, $F(28,4)=3$), for $v\in\{24,25\}$ ($F(u,5)=1$, $F(v,4)=2$), and for $v=1$, which is excluded since a root whose children are all leaves carries at most $9$ tokens. In all cases $D_S(4)\ge2$: $S$ contains a cell of depth $5$.

A cell of depth $5$ is at distance $5$ from the root, so the path from it to the root changes column at each step, always in the same direction. If $S$ contains a cell of column $j+5$, its root is in column $j+1$; the six cells of column $j-4$, of depth $4$, descend from a child of the root in column $j-1$ and are not in $S$. (Exchange left and right otherwise.) So $T'$ contains at least six cells of depth $4$. If $v=28$, then $D_{T'}(4)\le F(29,4)=3<6$. If $v\in\{24,25\}$, then $D_S(4)\le F(v,4)=2$, so $T'$ also contains a cell of depth $5$, and $D_{T'}(4)\ge7>6=F(32,4)=F(33,4)$. Contradiction.
\end{proof}

\section{Rectangles that can be gathered into one stack}\label{subsec:king-one}

\begin{proposition}\label{prop:king79}
The rectangle $\cK_{7,9}$ cannot be gathered into one stack. \stH
\end{proposition}

\begin{proof}
Suppose a stack of $63$ tokens has root $(r,c)$. As $\kappa_4(63)=57$, and $B_4(r,c)$ has at most $56$ cells unless it is the whole board, we get $c=4$ and $r\in\{2,3,4\}$; by symmetry $r\in\{2,3\}$. Let $S$, $T'$, $u$ and $v\le31$ be as in Lemma~\ref{lem:decomp}, and let $s$ be the root of $S$, adjacent to $(r,4)$. As $|S|\le31$, its depth is at most $4$, so its cells are at distance at most $4$ from $s$ and at most $F(31,4)=5$ of them are at distance $4$ from $s$. Recall that $F(u,4)=6$ for $32\le u\le39$.

\emph{Root $(3,4)$.} The $63-25=38$ cells at distance at least $3$ from the root have depth at least $3$, and $F(u,3)+F(v,2)\ge38$ only for $v\le4$ (excluded, eight children at most) or $v\ge27$. So $u\le36$ and $D_{T'}(4)\le6$. The $14$ cells of columns $0$ and $8$ have depth at least $4$. If $s$ is in column $3$, the seven cells of column $8$ are at distance $5$ from $s$, hence in $T'$, and $D_{T'}(4)\ge7$; similarly for column $5$. If $s$ is in column $4$, columns $0$ and $8$ are at distance $4$ from $s$: at most five of their cells are in $S$, so $D_{T'}(4)\ge9$.

\emph{Root $(2,4)$.} The cells at distance at most $3$ from the root (rows $0$--$5$, columns $1$--$7$) are $42=\kappa_3(63)$: the budget is attained, and the $21$ cells of row $6$ and columns $0$, $8$ are exactly those of depth at least $4$. Then $F(u,4)+F(v,3)\ge21$ forces $v=31$, $u=32$, $D_{T'}(4)\le6$. If $s$ is in column $3$ or $5$, seven cells of column $8$ or $0$ are at distance $5$ from $s$; if $s=(1,4)$, the nine cells of row $6$ are; if $s=(3,4)$, at most five of the fourteen cells of columns $0$, $8$ are in $S$. In all cases $T'$ contains more than six cells of depth at least $4$.
\end{proof}

\begin{theorem}\label{thm:king-one}
For $a\le b$, the rectangle $\cK_{a,b}$ can be gathered into one stack if and only if
\[
b\le 4\ (a=1),\quad 6\ (a=2),\quad 7\ (a=3),\quad 8\ (a=4,5),\quad 9\ (a=6),\quad 8\ (a=7,8).
\]
\stH
\end{theorem}

\begin{proof}
For $a\le6$, the next rectangle has $a(b+1)>M_a$ cells: $5>4$, $14>12$, $24>22$, $36>34$, $45>42$, $60>56$. For $a\ge7$, $\cK_{7,10}$ and $\cK_{8,9}$ have more than $66$ cells, and $\cK_{7,9}$ is Proposition~\ref{prop:king79}. The constructions are in Figure~\ref{fig:king-one} and Appendix~\ref{app:king}: the squares up to $8\times8$ (Proposition~\ref{prop:king64} for $8\times8$), and the maximal rectangles $2\times6$, $3\times7$, $4\times8$, $5\times8$, $6\times9$, $7\times8$; all smaller rectangles are gathered as well.
\end{proof}

In particular $\at(\cK_n)=1$ exactly for $n\le8$ (Corollary~\ref{cor:king-one-stack}).

\section{Rectangles that can be gathered into two stacks}\label{subsec:king-two}

A rectangle that splits into two rectangles of Theorem~\ref{thm:king-one} can be gathered into two stacks. The main result of this section is the following.

\begin{theorem}\label{thm:king-two}
Among the rectangles $\cK_{a,b}$ with $a\le b$ and $ab\le132$ that cannot be gathered into one stack:
\begin{enumerate}
\item the following can be gathered into two stacks \stH: the $59$ rectangles that split into two rectangles of Theorem~\ref{thm:king-one}, and $\cK_{9,9}$, $\cK_{9,10}$, $\cK_{9,11}$, $\cK_{9,13}$, $\cK_{9,14}$, $\cK_{7,17}$ (Table~\ref{tab:king-two});
\item the following cannot \stH: the strips $\cK_{a,b}$ with $a\le6$ and $ab>2M_a$, among them $\cK_{6,19}$; and $\cK_{4,17}$, $\cK_{10,10}$, $\cK_{10,11}$, $\cK_{11,11}$, $\cK_{11,12}$, $\cK_{10,12}$, $\cK_{10,13}$, $\cK_{7,18}$.
\end{enumerate}
\end{theorem}

\begin{table}[H]
\centering
\begin{tabular}{lll}
\toprule
rectangle & stacks & remark\\
\midrule
$9\times9$ & $65+16$ & the large root absorbs $1,1,2,4,8,16,32$\\
$9\times10$ & $60+30$ & \\
$9\times11$ & $50+49$ & \\
$9\times13$ & $62+55$ & \\
$9\times14$ & $63+63$ & \\
$7\times17$ & $60+59$ & roots on the third row\\
\bottomrule
\end{tabular}
\caption{Rectangles gathered into two stacks that do not split into two one-stack rectangles. The footprints are shown in Figure~\ref{fig:king-two} and the games in Appendix~\ref{app:king}.}
\label{tab:king-two}
\end{table}

The strips are settled by Theorem~\ref{thm:king-strips}. The other impossibilities are proved below.

\begin{proposition}\label{prop:king417}
$\cK_{4,17}$ cannot be gathered into two stacks. \stH
\end{proposition}

\begin{proof}
As $M_4=34$ and $4\times17=68$, both stacks have $34$ tokens; let $j_1\le j_2$ be the columns of their roots. Since $\kappa_3(34)=28=4\times7$, for each stack the $28$ cells within three columns of its root exist, belong to it, and are exactly its cells of depth at most $3$; so $3\le j_1$, $j_2\le13$ and $j_2-j_1\ge7$. Each stack has $6$ cells of depth at least $4$, at most $F(34,5)=1$ of depth $5$ and none deeper, all in the columns at distance $4$ or $5$ from its root.

The second stack has no cell left of column $j_2-5\ge j_1+2$, so columns $0$ to $j_1-4$ belong to the first stack at depth at least $4$: $4(j_1-3)\le6$, so $j_1\in\{3,4\}$. If $j_1=3$, the six deep cells are in columns $7$ and $8$, which contain at most $4$ and $1$ of them: impossible. So $j_1=4$ and by symmetry $j_2=12$; the first stack contains column $0$ (four deep cells) and two cells of column $8$.

By Lemma~\ref{lem:decomp}, $6=D_T(4)\le F(u,4)+F(v,3)$ with $u=34-v$, $v\le17$; this holds only for $v\in\{16,17\}$ (with $F(u,4)=1$, $F(v,3)=5$) or $v\le2$ (excluded). So $S$ contains five of the six deep cells: at least three of column $0$ and at least one of column $8$. The root of $S$ is in a column $c\in\{3,4,5\}$; $S$ has depth at most $4$ and at most $F(17,4)=1$ vertex of depth $4$, so at least two of its cells of column $0$ have depth $3$ in $S$, which forces $c\le3$; but then its cell of column $8$ is at distance $5$ from its root. Contradiction.
\end{proof}

For the large boards we use the following elementary lemma on two squares.

\begin{lemma}[Two squares of radius $4$]\label{lem:two-squares}
Let $a,b\ge10$ and $C_1,C_2$ be cells of $\cK_{a,b}$ such that no row and no column lies entirely outside $B_4(C_1)\cup B_4(C_2)$. Then, after exchanging $C_1,C_2$ and reflecting the board left to right if necessary, $C_1=(i_1,j_1)$ and $C_2=(i_2,j_2)$ with $i_1\le4$, $i_2\ge a-5$, $j_1\le4$, $j_2\ge b-5$, and the number of cells outside $B_4(C_1)\cup B_4(C_2)$ is
\[
u=\alpha\beta'+\alpha'\beta,\qquad \alpha=i_2-4,\ \alpha'=a-5-i_1,\ \beta=j_2-4,\ \beta'=b-5-j_1. \qquad\stH
\]
\end{lemma}

\begin{proof}
Let $I_k$, $J_k$ be the sets of rows and columns of $B_4(C_k)$; $I_k$ consists of at most $9<a$ consecutive rows and $J_k$ of at most $9<b$ consecutive columns. Every row lies in $I_1\cup I_2$; if the last row is in $I_2$, then $I_2$ misses row $0$, which is in $I_1$; so $I_1$ is rows $0$ to $i_1+4$ with $i_1\le4$ and $I_2$ is rows $i_2-4$ to $a-1$ with $i_2\ge a-5$. Similarly for columns, up to a reflection. A cell $(x,y)$ lies outside the union if and only if either $x$ is only in $I_1$ (the first $\alpha$ rows) and $y$ only in $J_2$ (the last $\beta'$ columns), or $x$ only in $I_2$ ($\alpha'$ rows) and $y$ only in $J_1$ ($\beta$ columns).
\end{proof}

We also use that if $C_1,C_2$ are offset by $\delta_\ell\le7$ rows and $\delta_c\le7$ columns, then
\begin{equation}\label{eq:B3union}
\#\bigl(B_3(C_1)\cup B_3(C_2)\bigr)\le 98-(7-\delta_\ell)(7-\delta_c).
\end{equation}

\begin{table}[H]
\centering
\small
\begin{tabular}{llccc}
\toprule
board & $(N_1,N_2)$ & $\kappa_4+\kappa_4$ & $\kappa_3+\kappa_3$ & $\kappa_4(N_1)+\kappa_3(N_2)$\\
\midrule
$10\times11$ & $(55,55),\dots,(66,44)$ & $\ge102$ & $\ge79$ & $\ge94$\\
$11\times11$ & $(61,60),\dots,(66,55)$ & $\ge111$ & $\ge84$ & \\
$11\times12$ & $(66,66)$ & $118$ & $88$ & \\
\bottomrule
\end{tabular}
\caption{Minimum number of cells occupied by two stacks of $N_1\ge N_2$ tokens within distance $4$ (resp.\ $3$) of their roots, over all possible sizes (computed from Table~\ref{tab:kappa}).}
\label{tab:king-thresholds}
\end{table}

\begin{proposition}\label{prop:king-three}
$\cK_{11,12}$, $\cK_{11,11}$ and $\cK_{10,11}$ cannot be gathered into two stacks. \stH
\end{proposition}

\begin{proof}
Suppose the board is reduced to two stacks of $N_1\ge N_2$ tokens with roots $C_1,C_2$, and let $u$ be the number of cells outside $B_4(C_1)\cup B_4(C_2)$. Lemma~\ref{lem:joint} with $d_1=d_2=4$ gives $u\le ab-\kappa_4(N_1)-\kappa_4(N_2)$.

\emph{$11\times12$.} Here $N_1=N_2=66$ and $u\le14$. A row in only one square has at least $3$ cells outside the union; if a whole row were outside, the ten other rows would all lie in both squares, which have only $9$ rows. Similarly, a column in only one square has at least $2$ cells outside, and no column is entirely outside. Lemma~\ref{lem:two-squares} gives $\alpha,\alpha'\ge2$, $\beta,\beta'\ge3$ and $\alpha\beta'+\alpha'\beta\le14$, so $\alpha=\alpha'=2$ and $\beta+\beta'\le7$: $\delta_\ell=2$, $\delta_c\le4$, and~\eqref{eq:B3union} gives at most $83<88$ cells in $B_3(C_1)\cup B_3(C_2)$, contradicting Lemma~\ref{lem:joint} with $d_1=d_2=3$.

\emph{$11\times11$.} Here $u\le10$, so no row or column is outside. Lemma~\ref{lem:two-squares} gives $\alpha,\alpha',\beta,\beta'\ge2$ with $\alpha\beta'+\alpha'\beta\le10$: three of them equal $2$ and the fourth is $2$ or $3$. So $\delta_\ell,\delta_c\le3$, one of them equal to $2$, and~\eqref{eq:B3union} gives at most $78<84$.

\emph{$10\times11$.} Here $u\le8$, and Lemma~\ref{lem:two-squares} gives $\alpha,\alpha'\ge1$, $\beta,\beta'\ge2$, $\alpha\beta'+\alpha'\beta\le8$, with offsets $\delta_\ell=\alpha+\alpha'-1$ and $\delta_c=\beta+\beta'-2$. The radius-$3$ budget and~\eqref{eq:B3union} require $(8-\alpha-\alpha')(9-\beta-\beta')\le19$. If $\alpha+\alpha'=4$, then $\beta=\beta'=2$ and the product is $20$. If $\alpha+\alpha'=3$, then $\beta+\beta'\ge6$, which leaves $(\alpha,\alpha',\beta,\beta')=(1,2,2,4)$ or $(2,1,4,2)$, i.e.\ roots $(3,2),(5,6)$ or $(4,4),(6,8)$, whose radius-$3$ squares (of $42$ and $49$ cells, with $15$ in common) cover $76<79$ cells. If $\alpha=\alpha'=1$, then $i_1=4$, $i_2=5$ and $6\le\beta+\beta'\le8$; counting exactly, with the sides of the board, the union of the two radius-$3$ squares reaches $79$ only for the root pairs $\{(4,3),(5,7)\}$, $\{(4,2),(5,7)\}$, $\{(4,3),(5,8)\}$ (Table~\ref{tab:king-1011}). For these, Lemma~\ref{lem:joint} with radius $4$ for the large stack (root $G$) and radius $3$ for the small one (root $S$) requires $\#(B_4(G)\cup B_3(S))\ge94$, whereas this union has $93$ or $91$ cells in the six possible assignments.
\end{proof}

\begin{table}[H]
\centering
\footnotesize\setlength{\tabcolsep}{2.5pt}
\begin{tabular}{l*{12}{c}}
\toprule
$(j_1,j_2)$ & $(2,6)$ & $(3,7)$ & $(4,8)$ & $(1,6)$ & $(2,7)$ & $(3,8)$ & $(4,9)$ & $(0,6)$ & $(1,7)$ & $(2,8)$ & $(3,9)$ & $(4,10)$\\
\midrule
union & $73$ & $\mathbf{80}$ & $73$ & $72$ & $\mathbf{79}$ & $\mathbf{79}$ & $72$ & $71$ & $78$ & $78$ & $78$ & $71$\\
\bottomrule
\end{tabular}
\caption{$\cK_{10,11}$, roots $(4,j_1)$ and $(5,j_2)$: size of $B_3(C_1)\cup B_3(C_2)$.}
\label{tab:king-1011}
\end{table}

\begin{proposition}\label{prop:king1010}
$\cK_{10}$ cannot be gathered into two stacks; hence $\at(\cK_{10})=3$. \stH
\end{proposition}

\begin{proof}
Suppose $\cK_{10}$ is reduced to two stacks of $N_1\ge N_2$ tokens, $50\le N_1\le66$, with roots $C_1=(i_1,j_1)$, $C_2=(i_2,j_2)$. Write $u=100-\#(B_4(C_1)\cup B_4(C_2))$, $n_{33}=\#(B_3(C_1)\cup B_3(C_2))$, $n_{43}=\#(B_4(C_1)\cup B_3(C_2))$, $n_{32}=\#(B_3(C_1)\cup B_2(C_2))$ and $m_{55}=100-\#(B_5(C_1)\cup B_5(C_2))$. Lemma~\ref{lem:joint} gives lower bounds on $n_{33}$, $n_{43}$, $n_{32}$ and upper bounds on $u$, $m_{55}$, computed from Table~\ref{tab:kappa}: in all cases $u\le8$, so Lemma~\ref{lem:two-squares} applies.

\emph{Case $N_1\le59$.} Then $u\le4$ and $n_{33}\ge76$. With $A=\alpha+\alpha'$ and $B=\beta+\beta'$, the identity $\alpha\beta'+\alpha'\beta-(A+B-2)=(\alpha-1)(\beta'-1)+(\alpha'-1)(\beta-1)\ge0$ gives $A+B\le6$; the offsets are $A-1$ and $B-1$, and~\eqref{eq:B3union} gives $n_{33}\le98-(8-A)(8-B)\le74$.

\emph{Case $N_1\ge60$.} By symmetry $i_1\le j_1\le4$, and $\kappa_4(N_1)\ge56$ (and $\ge57$ if $N_1\ge61$) forces $C_1\in\{(2,4),(3,3),(3,4),(4,4)\}$, or $C_1=(2,3)$ with $N_1=60$. Then $i_2,j_2\ge5$ and $u=(i_2-4)(5-j_1)+(5-i_1)(j_2-4)$. Listing all pairs with $u\le8$ and computing $n_{33}$, $n_{43}$, $n_{32}$, $m_{55}$ exactly (Table~\ref{tab:king-1010}):
\begin{itemize}
\item if $60\le N_1\le63$, one needs $u\le7$, $n_{33}\ge73$, $n_{43}\ge88$, $n_{32}\ge62$ and $m_{55}=0$ (both stacks have fewer than $64$ tokens, so every cell is within distance $5$ of its root); no pair satisfies all five conditions;
\item if $N_1\ge64$, one needs $u\le8$, $n_{33}\ge72$, $n_{43}\ge87$, $n_{32}\ge61$, $m_{55}\le1$; only $C_1=(3,4)$ with $C_2\in\{(6,6),(7,6),(8,6)\}$ remains.
\end{itemize}
For these three pairs, decompose the large stack as in Lemma~\ref{lem:decomp}, with $s$ the root of $S$. At most $25$ cells are within distance $2$ of $C_1$, so $D_T(3)\ge N_1-25$. Since the root has at most $8$ children, $v\ge(N_1-1)/8>7$; with $D_T(3)\le F(N_1-v,3)+F(v,2)$ (Lemma~\ref{lem:decomp}), this forces $28\le v\le 33$ and $u'=N_1-v\le38$; hence $F(u',5)$, $F(v,5)$, $F(N_2,5)\le1$ and $F(u',4)\le6$. The cells at distance at least $5$ from $C_1$, from $s$ and from $C_2$ are therefore at most $3$. The cells $(8,0),(8,1),(9,0),(9,1),(0,9),(1,9)$ are at distance at least $5$ from $C_1$ and $C_2$. If $s$ is in row $2$ or $3$, the four cells $(8,0),(8,1),(9,0),(9,1)$ are also far from $s$; if $s\in\{(4,3),(4,4)\}$, the four cells $(9,0),(9,1),(0,9),(1,9)$ are; if $s=(4,5)$, the ten cells of column $0$ and $(9,1)$ are at distance at least $4$ from $C_1$ and at least $5$ from $s$ and $C_2$, and there can be at most $F(u',4)+F(v,5)+F(N_2,5)\le8$ of them. Contradiction in all cases.

Finally $\cK_{10}$ is gathered into three stacks of $63$, $21$ and $16$ tokens (Appendix~\ref{app:king}).
\end{proof}

\begin{table}[H]
\centering
\footnotesize\setlength{\tabcolsep}{3.5pt}
\begin{tabular}{llccccc@{\qquad}llccccc}
\toprule
$C_1$ & $C_2$ & $u$ & $n_{33}$ & $n_{43}$ & $m_{55}$ & $n_{32}$ & $C_1$ & $C_2$ & $u$ & $n_{33}$ & $n_{43}$ & $m_{55}$ & $n_{32}$\\
\midrule
$(2,3)$ & $(5,5)$ & $5$ & $71$ & $75$ & $0$ & $55$ & $(3,4)$ & $(7,5)$ & $5$ & $73$ & $86$ & $0$ & $64$\\
$(2,3)$ & $(6,5)$ & $7$ & $76$ & $81$ & $1$ & $59$ & $(3,4)$ & $(7,6)$ & $7$ & $76$ & $90$ & $1$ & $66$\\
$(2,4)$ & $(5,5)$ & $4$ & $67$ & $77$ & $0$ & $52$ & $(3,4)$ & $(8,5)$ & $6$ & $72$ & $86$ & $0$ & $64$\\
$(2,4)$ & $(5,6)$ & $7$ & $71$ & $82$ & $2$ & $55$ & $(3,4)$ & $(8,6)$ & $8$ & $74$ & $89$ & $1$ & $65$\\
$(2,4)$ & $(6,5)$ & $5$ & $73$ & $84$ & $0$ & $57$ & $(3,4)$ & $(9,5)$ & $7$ & $71$ & $86$ & $0$ & $64$\\
$(2,4)$ & $(6,6)$ & $8$ & $76$ & $88$ & $2$ & $59$ & $(4,4)$ & $(5,5)$ & $2$ & $62$ & $81$ & $0$ & $49$\\
$(2,4)$ & $(7,5)$ & $6$ & $72$ & $84$ & $0$ & $62$ & $(4,4)$ & $(5,6)$ & $3$ & $68$ & $88$ & $0$ & $54$\\
$(2,4)$ & $(8,5)$ & $7$ & $71$ & $84$ & $0$ & $62$ & $(4,4)$ & $(5,7)$ & $4$ & $67$ & $88$ & $0$ & $59$\\
$(2,4)$ & $(9,5)$ & $8$ & $70$ & $84$ & $0$ & $57$ & $(4,4)$ & $(5,8)$ & $5$ & $66$ & $88$ & $0$ & $59$\\
$(3,3)$ & $(5,5)$ & $4$ & $73$ & $77$ & $0$ & $58$ & $(4,4)$ & $(5,9)$ & $6$ & $65$ & $88$ & $0$ & $59$\\
$(3,3)$ & $(5,6)$ & $6$ & $78$ & $83$ & $1$ & $62$ & $(4,4)$ & $(6,6)$ & $4$ & $73$ & $94$ & $0$ & $58$\\
$(3,3)$ & $(5,7)$ & $8$ & $76$ & $82$ & $2$ & $66$ & $(4,4)$ & $(6,7)$ & $5$ & $71$ & $93$ & $0$ & $62$\\
$(3,3)$ & $(6,6)$ & $8$ & $82$ & $88$ & $2$ & $65$ & $(4,4)$ & $(6,8)$ & $6$ & $69$ & $92$ & $0$ & $61$\\
$(3,4)$ & $(5,5)$ & $3$ & $68$ & $79$ & $0$ & $54$ & $(4,4)$ & $(6,9)$ & $7$ & $67$ & $91$ & $0$ & $60$\\
$(3,4)$ & $(5,6)$ & $5$ & $73$ & $85$ & $1$ & $58$ & $(4,4)$ & $(7,7)$ & $6$ & $69$ & $92$ & $0$ & $65$\\
$(3,4)$ & $(5,7)$ & $7$ & $71$ & $84$ & $2$ & $62$ & $(4,4)$ & $(7,8)$ & $7$ & $67$ & $91$ & $0$ & $63$\\
$(3,4)$ & $(6,5)$ & $4$ & $74$ & $86$ & $0$ & $59$ & $(4,4)$ & $(7,9)$ & $8$ & $65$ & $90$ & $0$ & $61$\\
$(3,4)$ & $(6,6)$ & $6$ & $78$ & $91$ & $1$ & $62$ & $(4,4)$ & $(8,8)$ & $8$ & $65$ & $90$ & $0$ & $61$\\
$(3,4)$ & $(6,7)$ & $8$ & $75$ & $89$ & $2$ & $65$ & & & & & & &\\
\bottomrule
\end{tabular}
\caption{$\cK_{10}$, $N_1\ge60$: root pairs with $u\le8$.}
\label{tab:king-1010}
\end{table}

For $\cK_{10,12}$ and $\cK_{10,13}$ both stacks are large, and Lemma~\ref{lem:two-roots} suffices.

Call \emph{pair} the set $\{C,s\}$ attached to a large stack by Lemma~\ref{lem:two-roots}, and say that a pair \emph{straddles} if it has one cell in row $4$ and the other in row $5$ of a board with rows $0$ to $9$. Row $0$ is within distance $4$ of the cells of rows $0$--$4$ and within distance $3$ of those of rows $0$--$3$; symmetrically for row $9$. The cells of a row within distance $4$ (resp.\ $3$) of a pair are at most $10$ (resp.\ $8$), and at most $9$ (resp.\ $7$) if only one cell of the pair is close enough.

\begin{proposition}\label{prop:king1013}
$\cK_{10,13}$ cannot be gathered into two stacks. \stH
\end{proposition}

\begin{proof}
Both stacks have at least $64$ tokens; let $P,Q$ be their pairs. By Lemma~\ref{lem:two-roots}, at most $4$ cells are at distance at least $5$ from the four cells of $P\cup Q$, and at most $24$ at distance at least $4$. A non-straddling pair is within distance $4$ of only one of rows $0$ and $9$; if neither pair straddles, either one of these rows is far from all four cells ($13$ cells) or each of them has at least $13-10=3$ far cells; so some pair, say $P$, straddles. Then no cell of rows $0$ and $9$ is within distance $3$ of $P$. If $Q$ also straddles, the $26$ cells of these rows are at distance at least $4$ from all four cells. Otherwise, up to a vertical reflection, $Q$ lies in rows $0$--$4$, and the cells at distance at least $4$ from all four cells include: all $13$ cells of row $9$; at least $6$ cells of row $8$ (close only to the cell of $P$ in row $5$); at least $5$ cells of row $0$, and at least $6$ if only one cell of $Q$ is in rows $0$--$3$; and, if $Q$ lies in rows $0$--$3$, at least $5$ cells of row $7$. This gives at least $29$ or $25$ cells, more than $24$.
\end{proof}

\begin{proposition}\label{prop:king718}
$\cK_{7,18}$ cannot be gathered into two stacks; hence $\at(\cK_{7,18})=3$. \stH
\end{proposition}

\begin{proof}
Suppose it is, into stacks of $N\ge N'$ tokens, $N+N'=126$, so $63\le N\le66$ and $60\le N'\le63$. As $F(66,5)=F(64,5)=7$, $F(63,5)=6$, $F(62,5)=5$ and $F(61,5)=4$, we have $F(N,5)+F(N',5)\le12$: at most $12$ cells are at distance at least $5$ from both roots. So at most one column (of $7$ cells) is at distance at least $5$ from both roots. The balls of radius $4$ cover at most $9$ columns each; let $x$ and $y$ be the distances from the root of the left stack to the first column and from the root of the right stack to the last column. The number of columns which are not reached is at least $\max(0,x-4)+\max(0,y-4)+\max(0,8-x-y)$; it is at most $1$ only for
\[
\{x,y\}\in\bigl\{\{4,4\},\{3,4\},\{4,5\},\{3,5\}\bigr\}.
\]
In particular, the first column is at distance at least $12$ from the root of the right stack, so it is entirely in the left stack; similarly, the last column is in the right stack. If $x=5$, the left stack has $7$ cells of depth at least $5$, so it has at least $64$ tokens, since $F(63,5)=6$; similarly if $y=5$.

By symmetry, let the left stack be the one of $N\ge63$ tokens. Let $C$ be its root, in column $x$, and take $S$, its root $s$, $T'$, $u$, $v$ as in Lemma~\ref{lem:decomp}. By Lemma~\ref{lem:two-roots}, $u\le36$; also $v\le33$, and $v\ge32$ implies $N\ge64$. Thus:
\begin{itemize}
\item $T'$ has at most $F(u,4)\le6$ cells of depth at least $4$, and at most one of depth at least $5$;
\item $S$ has at most $F(v,4)\le6$ cells at distance at least $4$ from $s$ (at most $5$ if $v\le31$), and at most $F(v,5)\le1$ at distance at least $5$ (none if $v\le31$).
\end{itemize}
Let $R$ be the set of the cells of the left stack in columns $8$ and beyond. Columns $0$ to $7$ have $56$ cells, so $|R|\ge N-56\ge7$, and $|R|\ge8$ if $v\ge32$.

We also use the following fact: in a ladder tree with at most $47$ vertices, a child of the root whose subtree has at least $16$ vertices is the largest child, so removing it leaves a ladder tree. (If two children had at least $16$ vertices, the others would have at least $15$ in all by the ladder condition, and $1+15+16+16=48$.)

\emph{Case $x=3$.} Then $y=4$, since $y=5$ would give $N'\ge64$. The cells at distance at most $4$ from $C$ are in columns $0$ to $7$: there are $56<57\le\kappa_4(N)$ of them, a contradiction.

\emph{Case $x=4$.} The cells of column $0$ and those of $R$ are at distance at least $4$ from $C$; there are at least $14$ of them.

If $s$ is in column $4$, they are also at distance at least $4$ from $s$. So at most $6$ of them are in $S$, and at least $8$ are in $T'$, which contains at most $6$.

If $s$ is in column $3$, the cells of $R$ are at distance at least $5$ from $s$. If $v\le31$, the seven cells or more of $R$ are all in $T'$; if $v\ge32$, at least $8-1=7$ of them are. This is a contradiction.

If $s$ is in column $5$, the seven cells of column $0$ are at distance at least $5$ from $s$. If $v\le31$, they are all in $T'$, a contradiction. So $v\in\{32,33\}$, exactly one of them, say $q$, is in $S$, and the six others are the only cells of $T'$ of depth at least $4$. Hence $R\subset S$. The cell $q$ has depth $5$ in $S$, so the path from $q$ to $s$ goes through one cell of each of the columns $0,\dots,5$; let $s'$ be its cell in column $4$, a child of $s$. The subtree of $s'$ contains a cell of depth $4$, so it has at least $16$ tokens, and exactly $16$ because it is at most half of $v\le33$. The cells of $R$ are at distance at least $4$ from $s'$; as $F(16,4)=1$, and $q$ has depth $4$ in this subtree, none of them is in it. So $R$ lies in the rest of $S$, a ladder tree with root $s$ and at most $17$ tokens, at distance at least $3$ from $s$: $|R|\le F(17,3)=5$, whereas $|R|\ge8$.

\emph{Case $x=5$.} The seven cells of column $0$ have depth at least $5$. At most one of them is in $T'$ and at most six in $S$, where they have depth at least $4$. So there is exactly one, $q$, in $T'$, and six in $S$, whence $v\ge32$; as $S$ has at most one cell of depth at least $5$, $s$ is in column $4$. These six cells are the only cells of $S$ of depth at least $4$. The cells of $R$ are at distance at least $4$ from $s$, so $R\subset T'$. As before, $q$ has depth $5$ in $T'$, its ancestor $C'$ in column $4$ is a child of $C$, and the subtree of $C'$ has at least $16$ tokens and at most $u/2\le17$, since $u=N-v\le34$. As $F(17,4)=1$, it contains no cell of $R$, which is at distance at least $4$ from $C'$. So $R$ lies in the rest of $T'$, which has at most $34-16=18$ tokens and root $C$, at distance at least $3$ from $C$: $|R|\le F(18,3)=5$, whereas $|R|\ge8$.

All cases are impossible. Three stacks are enough: cut the rectangle into three rectangles $\cK_{7,6}$ (Theorem~\ref{thm:king-one}).
\end{proof}

\begin{proposition}\label{prop:king1012}
$\cK_{10,12}$ cannot be gathered into two stacks. \stH
\end{proposition}

\begin{proof}
Let $N_1\ge N_2$, so $N_2\ge54$.

\emph{Case $N_1\le63$.} Then $N_2\ge57$, and with pairs $P,Q$, at most $2$ cells are far (distance $\ge5$) from all four cells and at most $22$ at distance $\ge4$. If a pair does not straddle, it is at distance at least $5$ from one of rows $0$, $9$, which is then close only to the other pair and contains at least $2$ far cells, or $3$ if the other pair straddles; this forces both pairs to straddle, and then the $24$ cells of rows $0$ and $9$ are at distance at least $4$ from all four cells.

\emph{Case $N_1\ge64$.} Then $N_2\le56$; let $P=\{C_1,s\}$ and $C_2=(\rho,\gamma)$. With $F(N_2,5)\le3$ and $F(N_2,4)\le15$, at most $5$ cells are at distance $\ge5$ from $C_1,s,C_2$, and at most $27$ at distance $\ge4$. Let $P$ occupy rows $t\le t'$ and columns $c\le c'$. A row or column outside both radius-$4$ rectangles would contain at least $10$ far cells, so, up to reflections, $\rho\ge5$, $t\le4$, the rectangle of $P$ contains column $0$ and stops at column $c'+4\le9$, and that of $C_2$ starts at column $\gamma-4\ge3$; counting as in Lemma~\ref{lem:two-squares}, $(\rho-4)(7-c')+\max(0,5-t')(\gamma-4)\le5$. This leaves (i) $t'=4$, $\rho=5$, $c'=5$, $\gamma=7$; or (ii) $t'=5$ ($P$ straddles) with $\rho=5$, or $\rho=6$ and $c'=5$. Counting cells at distance at least $4$ from the three roots: in case (ii) with $\rho=5$, rows $0$ and $9$ ($24$ cells) and at least $4$ cells of row $1$, total $\ge28$; in case (ii) with $\rho=6$, $c'=5$: row $0$ ($12$), at least $5$ in row $9$, $8$ in column $0$ (rows $1$--$8$) and $6$ in columns $9$--$11$ of rows $1$, $2$, total $\ge31$; in case (i): row $9$ ($12$), at least $5$ in row $8$, $8$ in column $0$ and $8$ in column $11$, total $\ge33$. Always more than $27$.
\end{proof}

\section{Square boards}\label{subsec:king-squares}

\begin{theorem}\label{thm:king-squares}
$\at(\cK_n)=1$ for $n\le8$, $\at(\cK_9)=2$, $\at(\cK_{10})=3$, $\at(\cK_n)=4$ for $11\le n\le14$, and
\[
\at(\cK_n)=\left\lceil\frac{n^2}{66}\right\rceil\qquad\text{for every }n\ge15,
\]
except possibly for the $24$ values $n=21$, $28$--$31$, $35$, $37$--$39$, $42$, $45$--$48$, $50$, $53$, $55$, $56$, $58$, $59$, $61$, $63$, $72$, $94$. \stH\ (partitions checked by program)
\end{theorem}

\begin{proof}
The volume bound gives $\lceil n^2/66\rceil$, which is $2$ for $n=9$, $4$ for $n=15,16$ and $5$ for $n=17$. Corollary~\ref{cor:king-one-stack} handles $n\le8$; $\cK_9$ is gathered into stacks of $65$ and $16$ (Table~\ref{tab:king-two}); $\cK_{10}$ is Proposition~\ref{prop:king1010}; $\cK_{11}$, $\cK_{12}$, $\cK_{13}$, $\cK_{14}$ can be cut into four one-stack rectangles ($6\times6$, $6\times5$, $5\times6$, $5\times5$; four $6\times6$; $7\times7$, $7\times6$, $6\times7$, $6\times6$; four $7\times7$). $\cK_{15}$ is cut into $8\times8$, $8\times7$, $7\times8$, $7\times7$, and $\cK_{16}$ into four copies of $\cK_8$. A partition of $\cK_{17}$ into $5$ stacks is given in Figure~\ref{fig:king-17}. For $n\ge95$ the formula is Theorem~\ref{thm:king-exact} below. For $18\le n\le94$, the partitions are obtained by cutting the board, by straight cuts and pinwheels as in Section~\ref{subsec:king-exact}, into rectangles whose partition is known, except those of $\cK_{19}$, $\cK_{20}$ and $\cK_{22}$, which were found directly; for these three boards the same numbers of stacks were first obtained by Mitchell~\cite{mitchell2026boards}. All these partitions are given in the data and were replayed move by move.

It remains to prove that $\cK_n$ cannot be gathered into three stacks for $11\le n\le14$. Among three stacks, one contains two of the four corners, which are at distance $n-1$. A stack containing a cell of depth $p$ has at least $2^p$ tokens (Lemma~\ref{lem:profile}: $F(t,p)\ge1$ requires $t\ge2^p$).

\emph{$n=14$.} One of the two corners is at distance at least $7$ from the root, so the stack has at least $2^7=128>66$ tokens.

\emph{$n=13$.} The distance is $12$ and depth $7$ is excluded, so both corners have depth exactly $6$. But two cells of depth at least $6$ require $F(t,6)\ge2$, and the first two integers with at least six binary ones are $63$ and $95$, so $t\ge96>66$.

\emph{$n=12$.} This is Proposition~\ref{prop:king-twelve} below.

\emph{$n=11$.} This is Proposition~\ref{prop:king-eleven} below.
\end{proof}

\begin{proposition}\label{prop:king-twelve}
$\cK_{12}$ cannot be gathered into three stacks. \stH
\end{proposition}

\begin{proof}
Rows and columns are numbered from $0$ to $11$, $B_r(C)$ is the ball of radius $r$, and we use Lemma~\ref{lem:profile} through the following values. For $t\le66$: $F(t,7)=0$; $F(t,6)=0$ if $t\le63$ and $1$ if $t\ge64$; $F(t,5)\le1$ if $t\le47$, $F(t,5)=2$ if $48\le t\le55$, and $F(t,5)\le7$; $F(16,4)=1$ and $F(16,5)=0$. Moreover $\kappa_3(t)\ge37$ for $t\ge48$, $\kappa_3(t)\ge41$ for $t\ge56$ and $\kappa_3(t)\ge42$ for $t\ge64$.

Suppose that $\cK_{12}$ is reduced to three stacks. One of them, $P$, contains two corners. They are at distance $11$, so one of them is at distance at least $6$ from the root; hence $|P|\ge64$, that corner has depth $6$, it is the only cell of $P$ of depth $6$, and the other corner is at distance at most $5$ from the root. The other two stacks $Q$, $R$ have together between $78$ and $80$ tokens. Similarly:
\begin{equation}\label{eq:k12-cross}
\text{if $Q$ or $R$ meets two opposite sides, it has at least $64$ tokens, and the other one has at most $16$.}
\end{equation}

\emph{First case: the two corners are opposite,} say $(0,0)$ and $(11,11)$, the latter of depth $6$. The root of $P$ is then $(5,5)$, and $P$ contains no other cell of row $11$ or of column $11$. If $Q$ (say) meets two opposite sides, say the columns $0$ and $11$, its root is in column $5$ or $6$, and the balls of radius $4$ centred at the roots of $P$ and $Q$ lie in columns $1$ to $10$ and leave at least $38$ cells uncovered. (Their union has at most $9$ columns of $11$ cells if the root of $Q$ is in column $5$; in column $6$, at most $8\times11+9+9=106$ cells.) These cells have depth at least $5$ in $P$ or $Q$, or belong to $R$: there are at most $7+7+16=30$ of them, a contradiction. Otherwise, neither $Q$ nor $R$ contains both $(11,0)$ and $(0,11)$; say $(11,0)\in Q$ and $(0,11)\in R$. Then $R$ does not meet row $11$ and $Q$ does not meet column $11$, so $Q$ contains $(11,0),\dots,(11,10)$ and $R$ contains $(0,11),\dots,(10,11)$. Each of them contains two cells at distance $10$, hence has two cells of depth at least $5$ or one of depth at least $6$, and so at least $48$ tokens: $96>80$, a contradiction.

\emph{Second case: the two corners are on a side,} say $(0,11)$ and $(11,11)$, the latter of depth $6$. The root of $P$ is $(5,j)$, and $j\ge6$ since only one of the two corners is at distance $6$. Consequently, $P$ contains no other cell of row $11$ and no cell of column $0$, and at most $7$ cells in rows $0$, $10$ and $11$ together, two of which are the corners.

\emph{Neither $Q$ nor $R$ meets both rows $0$ and $11$.} Suppose that $Q$ does. By~\eqref{eq:k12-cross}, $|R|\le16$, so $R$ lies in a ball of radius $4$ and has at most $9$ cells in a row. The root of $Q$ is in row $5$ or $6$. If it is in row $5$, then $Q$ has at most one cell in row $11$, as $P$ does, and $R$ has at least $10$, a contradiction. If it is in row $6$, then $Q$ has at most one cell in row $0$ and $P$ at most $6$, so $R$ meets row $0$ and does not meet row $11$; the latter would have at most one cell in $P$ and $6$ in $Q$ (which has at most $7$ cells of depth at least $5$, one of them in row $0$), a contradiction.

As $P$ has at most $7$ cells in row $0$ and one in row $11$, each of these rows meets $Q$ or $R$. So one of the two stacks, say $Q$, contains the eleven cells $(11,0),\dots,(11,10)$ and no cell of row $0$, and $R$ contains $(0,0)$ and does not meet row $11$. Let $(a,c)$ be the root of $Q$. As $(11,0)$ and $(11,10)$ are at distance $10$, either $c=5$ and both have depth $5$ or more, so $|Q|\ge48$, or $c\in\{4,6\}$ and $|Q|\ge64$. Moreover $a\ge7$, since otherwise the eleven cells have depth at least $5$. Finally $|R|\le144-64-48=32$.

If $|Q|\le55$, then $(11,0)$ and $(11,10)$ are the only cells of $Q$ of depth at least $5$; as the root of $Q$ is in column $5$, the cells $(0,0),\dots,(10,0)$ are all in $R$. Two of them are at distance $10$, so $|R|\ge48$, a contradiction. So $|Q|\ge56$, and Lemma~\ref{lem:joint} with radii $3$ gives
\begin{equation}\label{eq:k12-B3}
\#\bigl(B_3(5,j)\cup B_3(a,c)\bigr)\ \ge\ 42+41=83,\qquad\text{and}\ \ge84\ \text{ if }|Q|\ge64 .
\end{equation}
The ball $B_3(5,j)$ is made of the rows $2$ to $8$ and of the columns $j-3$ to $\min(j+3,11)$; the ball $B_3(a,c)$, of the rows $a-3$ to $\min(a+3,11)$ and of the columns $c-3$ to $c+3$. They share the rows $a-3$ to $8$ and the columns $j-3$ to $c+3$, so their union has
\[
f(j,a)=7\min(7,15-j)+7\min(7,15-a)-(12-a)(c+7-j)
\]
cells. For a fixed $j$, the maximum is reached at $a=8$: from $a=7$ to $8$ the overlap decreases and the sizes of the balls do not change, and from $a\ge8$ to $a+1$ the ball loses $7$ cells and the overlap at most $c+7-j\le7$. Similarly, for a fixed $a$ the maximum is reached at $j=8$. As $f(8,8)=98-4(c-1)$ is $86$, $82$, $78$ for $c=4,5,6$, only $c=4$ is possible, with $|Q|\ge64$. Then the four neighbouring values are $f(7,8)=f(8,9)=82$ and $f(9,8)=f(8,7)=83$, so only $j=a=8$ gives at least $84$. So $P$ has root $(5,8)$, $Q$ has root $(8,4)$, and $|Q|\ge64$, whence $|R|\le16$.

The cells outside $B_4(5,8)\cup B_4(8,4)$ are the $16$ cells of rows and columns $0$ to $3$, the eight cells $(0,4),\dots,(0,11)$ and the six cells of rows $10$, $11$ and columns $9$ to $11$: $30$ in all. They have depth at least $5$ in $P$ or in $Q$, or belong to $R$, and $30=7+7+16$. So $|R|=16$, $R$ lies entirely among these $30$ cells, and $P$ and $Q$ contain exactly $7$ of them each. The unique cell of depth $6$ of $Q$ is $(11,10)$, and that of $P$ is $(11,11)$. So the only cells among the $30$ that can belong to $Q$ are $(10,9)$, $(11,9)$, $(11,10)$ and $(3,0),\dots,(3,3)$; there are seven of them, and all are in $Q$. As $R$ contains $(0,0)$ and has radius at most $4$, it does not meet row $10$; thus $(10,10)$, $(10,11)$, $(11,11)$ are in $P$. The other four cells of $P$ and the $16$ cells of $R$ form the set of the $20$ cells
\[
(i,j),\ 0\le i\le2,\ 0\le j\le3,\qquad\text{and}\qquad (0,4),\dots,(0,11).
\]
So $R$ contains at least four of the cells $(0,4),\dots,(0,11)$, hence a cell $(0,y)$ with $y\ge7$, and $y\le8$ because $(0,0)\in R$. If $y=8$, the two cells $(0,0)$ and $(0,8)$ have depth $4$, whereas $F(16,4)=1$. So $y=7$, and $R$ consists of the $12$ cells of the $3\times4$ rectangle and of $(0,4),\dots,(0,7)$. Its root is in column $3$ or $4$; it is not $(0,4)$, which is at distance $4$ from the three cells of column $0$. So it is in column $3$ and $(0,7)$ has depth $4$: its ancestors are $(0,6)$, $(0,5)$, $(0,4)$ and the root. In a stack of $16$ tokens, a child of the root whose subtree contains a cell of depth $4$ carries at least $8$ tokens (Lemma~\ref{lem:range}), hence exactly $8$. So $(0,4)$ collects $8$ tokens with a cell of depth $3$ in its subtree; its child $(0,5)$ carries at least $4$ tokens, hence exactly $4$, when it is absorbed by $(0,4)$, which must then have collected $3$ other tokens by itself: it has at least two other children. But the only cells of $R$ adjacent to $(0,4)$ are $(0,5)$, $(0,3)$ and $(1,3)$, one of which is the root. This contradiction ends the proof.
\end{proof}

\begin{proposition}\label{prop:king-eleven}
$\cK_{11}$ cannot be gathered into three stacks. \stH
\end{proposition}

Rows and columns are numbered from $0$ to $10$. We use Lemma~\ref{lem:profile} through Table~\ref{tab:k11}. The following remarks are used repeatedly.
\begin{itemize}
\item[(a)] For $t\le66$: $F(t,7)=0$; $F(t,6)=0$ for $t\le63$ and $F(t,6)=1$ for $t\ge64$. A stack that contains two cells of depth at least $5$ has at least $48$ tokens; one that contains a cell of depth $5$ (resp.\ $6$) has at least $32$ (resp.\ $64$) tokens.
\item[(b)] A stack that contains ten consecutive cells of a row or of a column has at least $32$ tokens, since two of them are at distance $9$.
\end{itemize}
When a stack $P$ has $p\ge57$ tokens, $C$ is its root and $S$, $s$, $T'$, $u$, $v$ are as in Lemma~\ref{lem:decomp}. By Lemma~\ref{lem:two-roots}, $u\le36$, and $v\le33$; so
\begin{equation}\label{eq:k11-split}
\begin{aligned}
&T'\text{ has at most one cell of depth at least }5\text{, and none of depth }6;\\
&S\text{ has at most one cell at distance at least }5\text{ from }s,
\end{aligned}
\end{equation}
and none if $v\le31$; moreover, no cell of $S$ is at distance $6$ from $s$, and $T'$ (resp.\ $S$) has at most $6$ cells at distance at least $4$ from $C$ (resp.\ from $s$).

\begin{table}[H]
\centering\small
\begin{tabular}{l|cccccccccc}
$F(t,5)=$ & $0$ & $1$ & $2$ & $3$ & $4$ & $5$ & $6$ & $7$\\
for $t$ in & $[1,31]$ & $[32,47]$ & $[48,55]$ & $[56,59]$ & $[60,61]$ & $62$ & $63$ & $[64,66]$\\\hline
$F(t,4)=$ & $0$ & $1$ & $2$ & $3$ & $4$ & $5$ & $6$ & $7$ & $8,9,10$\\
for $t$ in & $[1,15]$ & $[16,23]$ & $[24,27]$ & $[28,29]$ & $30$ & $31$ & $[32,39]$ & $[40,43]$ & $[44,45],46,47$\\\hline
$F(t,3)=$ & $0$ & $1$ & $2$ & & & & & \\
for $t$ in & $[1,7]$ & $[8,11]$ & $[12,13]$ & & & & &
\end{tabular}
\caption{Values of $F$ used for $\cK_{11}$.}
\label{tab:k11}
\end{table}

\begin{lemma}[Opposite sides]\label{lem:k11-cross}
In a partition of $\cK_{11}$ into three stacks, at most one stack meets both rows $0$ and $10$; likewise for the columns $0$ and $10$. \stH
\end{lemma}

\begin{proof}
A stack that meets both rows has its root in row $4$, $5$ or $6$ (its cells are at distance at most $6$ from the root). If the root is in row $5$, the stack has two cells of depth at least $5$, hence at least $48$ tokens; otherwise it has at least $64$ tokens. Suppose that $X$ and $Y$ meet both rows, and let $Z$ be the third stack.

If both roots are in row $5$, then $|Z|\le121-96=25$; so $Z$ has radius at most $4$, meets at most one of the two rows, and in at most $9$ cells. So $X$ and $Y$ contain at least $13$ of the $22$ cells of rows $0$ and $10$, all at distance at least $5$ from their roots. As $F(t,5)\le7$, and $F(t,5)\ge6$ only for $t\ge63$, we get $|X|+|Y|\ge64+63>121$.

If the root of $X$ is in row $5$ and that of $Y$ is not, say it is in row $4$, then $|X|\le121-64-1=56$, so $X$ has at most $3$ cells in rows $0$ and $10$, one of them in row $0$: at most $2$ in row $10$. All the cells of row $10$ are at distance at least $6$ from the root of $Y$, so $Y$ contains at most one of them. Finally $|Z|\le121-48-64=9$, so $Z$ has radius at most $3$ and at most $7$ cells in row $10$. In all $2+1+7<11$.

If neither root is in row $5$, then $|X|+|Y|\ge128$.
\end{proof}

\begin{proof}[Proof of Proposition~\ref{prop:king-eleven}]
Suppose that $\cK_{11}$ is partitioned into three stacks. One of them contains two corners.

\medskip
\textbf{Case I: a stack $P$ contains two corners on the same side}, say $A=(0,10)$ and $B=(10,10)$. Let $p=|P|$ and $C=(i,j)$. The distances from $C$ to $A$ and $B$ are at most $6$, and not both equal to $6$; so $i\in\{4,5,6\}$ and $j\ge5$. If $i=5$, both have depth at least $5$, and $p\ge48$; if $i\ne5$, then $p\ge64$. By Lemma~\ref{lem:k11-cross}, no other stack meets both rows $0$ and $10$.

\emph{Step 1. We may suppose, up to a reflection, that $i\in\{4,5\}$ and that $B$ is the only cell of $P$ in row $10$; let $x$ be the number of cells of $P$ in row $0$. If $i=5$, then $x\le F(p,5)-1$; if $i=4$, then $x\le6$.}

If $i=4$, row $10$ is at distance $6$ from $C$, so $P$ has only one cell there. As $B$ has depth $6$, it is in $S$ by~\eqref{eq:k11-split}, at depth $5$ in $S$, and the path from $B$ to $C$ goes up one row at each step; so $s$ is in row $5$, and $v\ge32$. Row $0$ is at distance at least $5$ from $s$, and $S$ has only one cell at distance at least $5$ from $s$, which is $B$. So the cells of $P$ in row $0$ are in $T'$, at distance at least $4$ from $C$: $x\le6$.

If $i=5$, the cells of $P$ in rows $0$ and $10$ have depth at least $5$. If $p\le56$, there are at most $3$ of them, so one of the two rows contains only one. If $p\ge57$ and $s$ is in row $5$, they are at distance at least $5$ from $C$ and from $s$, so there are at most two. If $p\ge57$ and $s$ is in row $4$ (resp.\ $6$), row $10$ (resp.\ $0$) is at distance at least $6$ from $s$, so $P$ has at most one cell there, which is in $T'$. In all cases one of the two rows contains only its corner, say row $10$, and $x+1\le F(p,5)$.

\emph{Step 2. If $p\ne56$, $P$ has no cell in column $0$. If $p=56$, it has at most one, and in this case $A$ is the only cell of $P$ in row $0$, outside column $0$.}

Column $0$ is at distance at least $j$ from $C$. Suppose that $P$ contains a cell $z$ of column $0$, so $j\in\{5,6\}$.

Let $i=4$. If $j=6$, then $z$ and $B$ both have depth $6$, a contradiction. If $j=5$, then $A$, $B$ and $z$ have depth at least $5$. By Step~1, $B$ is the only cell of $S$ at distance at least $5$ from $s$, $s$ is in row $5$, and in a column at least $5$ because $B$ is at distance at most $5$ from $s$. So $A$ and $z$ are at distance at least $5$ from $s$: they are both in $T'$, contradicting~\eqref{eq:k11-split}.

Let $i=5$ and $j=6$. Then $z$ has depth $6$, so $z\in S$, $z$ has depth $5$ in $S$, and $s$ is in column $5$. At most one of $A$, $B$ is in $T'$; the other one is at distance at least $5$ from $s$, like $z$, a contradiction.

Let $i=j=5$. Then $A$, $B$, $z$ are at distance $5$ from $C$, so $p\ge56$. If $p=56$, there is no other cell of depth at least $5$, which is the announced exception. Suppose $p\ge57$, and let $(a,c)$ be the position of $s$, with $a,c\in\{4,5,6\}$. By~\eqref{eq:k11-split}, at most one of the three cells is in $T'$, and at most one of those in $S$ is at distance at least $5$ from $s$, none being at distance $6$. If $a=5$, then $A$ and $B$ are at distance at least $5$ from $s$: one is in $T'$, the other one in $S$, and $z$ is in $S$ at distance at most $4$ from $s$; so $c=4$, and $A$, $B$ are at distance $6$ from $s$, a contradiction. If $a=4$, $B$ is at distance $6$ from $s$, so $B\in T'$ and $A,z\in S$; they are at distance at least $10-c$ and $c$ from $s$: one of these numbers is $6$, or both are $5$, a contradiction. If $a=6$, exchange $A$ and $B$.

\emph{Step 3. One of the two other stacks, $Q$, contains $(10,0),\dots,(10,9)$ and does not meet row $0$; the other one, $R$, does not meet row $10$ and contains all the cells of row $0$ that are not in $P$.}

By Step~1, $P$ contains at most $6$ cells of row $0$, since $x\le6$; so $Q$ or $R$ meets row $0$, and one of them meets row $10$. As none of them meets both rows, the statement follows.

Let $q=|Q|$, $r=|R|$, so $p+q+r=121$, and $q\ge32$ by~(b).

\emph{Step 4. If $q\le51$, then $Q$ contains at most $Y(q)=F(q-16,4)-1$ of the cells $(0,0),\dots,(9,0)$:}
\[
\begin{array}{c|cccccc}
q&[32,39]&[40,43]&[44,45]&46&47&[48,51]\\\hline
Y(q)&0&1&2&3&4&5
\end{array}
\]

As $q<64$, the root of $Q$ is at distance at most $5$ from $(10,0)$ and from $(10,9)$, so it is in column $4$ or $5$. Since $(10,0)\in Q$, it is enough to prove that $Q$ has at most $F(q-16,4)$ cells in column $0$.

If the root is in column $5$, column $0$ is at distance at least $5$ from it, so $Q$ has at most $F(q,5)$ cells there; and $F(q,5)\le1\le F(q-16,4)$ for $q\le47$, $F(q,5)=2<6=F(q-16,4)$ for $48\le q\le51$.

If the root is in column $4$, then $(10,9)$ has depth $5$, and the path from it to the root changes column at each step: it goes through a child $w$ of the root in column $5$. The subtree of $w$ contains a cell of depth $4$, so it has $q_2$ tokens with $16\le q_2\le q/2<32$; column $0$ is at distance at least $5$ from $w$, so this subtree does not meet it. The rest of $Q$ has at most $q-16$ tokens, and column $0$ is at distance at least $4$ from its root. If $w$ is a child of maximum size, the rest is a ladder tree, and it has at most $F(q-16,4)$ cells in column $0$. Otherwise, let $w'$ be a largest child, with $q_3\ge17$ tokens. By Lemma~\ref{lem:decomp}, removing the subtree of $w'$ leaves a ladder tree; $w$ is its largest child, since another child of at least $16$ tokens would give $q\ge16+17+16+16$. Removing also the subtree of $w$ leaves a ladder tree with $b\ge q_2\ge16$ tokens. So $q\ge49$, $b\le q-33\le18$ and $q_3\le q-32\le19$. This last tree has at most $F(18,4)=1$ cell in column $0$, and the subtree of $w'$, whose root is at distance at least $3$ from column $0$, has at most $F(19,3)=5$. The total is at most $6=F(q-16,4)$.

\emph{Step 5. $p\ge60$.} Suppose $p\le59$. Then $i=5$ and $x\le2$, so $R$ contains at least nine cells of row $0$. At most seven of them are at distance at most $3$ from its root $(e,f)$, so $F(r,4)\ge2$ and $r\ge24$. Hence $q\le121-48-24=49$, and $r\le121-48-32=41$, so $R$ has at most one cell at distance at least $5$ from its root. The table and Table~\ref{tab:k11} give $F(r,4)+Y(q)\le8$ whenever $24\le r\le41$, $32\le q\le49$ and $q+r\le73$: indeed $Y(q)\le1$ if $r\ge30$, and otherwise $F(r,4)\le3$ and $Y(q)\le5$.

\emph{If $f\ge4$,} all the cells of $R$ in column $0$ are at distance at least $4$ from its root. By Steps~2 and~4, there are at least $10-1-Y(q)$ of them, so $F(r,4)+Y(q)\ge9$, a contradiction.

\emph{If $f\le3$,} the cells $(0,8)$ and $(0,9)$ are at distance at least $5$ from the root of $R$, so one of them is not in $R$; it is in $P$. So $x=2$ and $p\ge56$, $P$ does not meet column $0$ (in the exceptional case of Step~2, $A$ is the only cell of $P$ in row $0$ outside column $0$), and the other cell is in $R$, so $r\ge32$. Then $q\le121-56-32=33$ and $Y(q)=0$: $R$ contains $(0,0),\dots,(9,0)$. If $e\ge5$, the cells of $R$ in row $0$, at least nine, are at distance at least $5$ from the root; if $e\le4$, $(9,0)$ is a second cell of $R$ at distance at least $5$. Both are impossible.

\emph{Step 6. $q\le51$.} By Step~5, $P$ does not meet column $0$, $q+r\le61$, and
\[
x\le3\text{ if }p\in\{60,61\},\qquad x\le4\text{ if }p=62,\qquad x\le5\text{ if }p=63,\qquad x\le6\text{ if }p\ge64 .
\]
Suppose $q\ge52$, so $r\le69-p$. If $p\le61$, $R$ has at least eight cells in row $0$, one of them at distance at least $4$ from its root, so $r\ge16$, a contradiction. If $p\ge62$, $R$ has at least $11-x$ cells in row $0$, which is $7$, $6$, $5$ for $p=62$, $p=63$, $p\ge64$, and $r\le69-p$ is at most $7$, $6$, $5$ respectively. So $R$ consists of at least five cells of row $0$; its root has at most two neighbours in $R$, so $r\le4$, a contradiction.

\emph{Step 7. End of Case~I.} Let $y\le Y(q)\le5$ be the number of cells of $Q$ among $(0,0),\dots,(9,0)$. Then $R$ contains $11-x$ cells of row $0$ and $10-y$ cells of column $0$, and $(0,0)$ is in both lines; so
\begin{equation}\label{eq:k11-L}
r\ge20-x-y .
\end{equation}
At most $2d+1$ cells of a line are at distance at most $d$ from the root of $R$, and if $(0,0)$ is at distance more than $d$ from it, one of the two lines is entirely at distance more than $d$. In both cases we get, for $d\in\{2,3\}$,
\begin{equation}\label{eq:k11-far}
\max(0,10-2d-x)+\max(0,9-2d-y)\ \le\ F(r,d+1).
\end{equation}
Take first $d=3$: $\max(0,4-x)+\max(0,3-y)\le F(r,4)$. As $r\le61-q\le29$, there are three cases.
\begin{itemize}
\item $24\le r\le29$. Then $q\le37$ and $y=0$, so $F(r,4)\ge3$ and $r\ge28$. Then $p\le121-32-28=61$ and $x\le3$, so the left-hand side is at least $4>F(29,4)=3$.
\item $16\le r\le23$. Then $F(r,4)=1$, so $y\ge2$ and $q\ge44$. Then $p\le121-44-16=61$, $x\le3$, $q\le121-60-16=45$, so $y\le2$ and the left-hand side is at least $2$.
\item $r\le15$. Then $F(r,4)=0$, so $x\ge4$ and $y\ge3$; hence $p\ge62$, and $q\ge46$, $47$, $48$ if $y=3$, $4$, $5$.
\end{itemize}
In the last case, take $d=2$: $(6-x)+(5-y)\le F(r,3)$, where $F(r,3)\le1$ if $r\le11$, and $F(r,3)\le2$ if $r\le13$.
\begin{itemize}
\item $p=62$. Then $x=4$ and $r\le13$, so the left-hand side is $2$ and $y=5$; but then $q\ge48$ and $r\le11$.
\item $p=63$. Then $r\le12$. If $r=12$, then $q=46$, $y=3$ and $x\le5$: the left-hand side is at least $3$. So $r\le11$, $x=5$ and $y=5$, whence $q\ge48$ and $r\le10$, and~\eqref{eq:k11-L} is an equality.
\item $p\ge64$. Then $r\le11$, so $x+y\ge10$. If $y=4$, then $x=6$, $q\ge47$ and $r\le10=20-x-y$. If $y=5$, then $q\ge48$ and $r\le9\le20-x-y$. So~\eqref{eq:k11-L} is an equality again.
\end{itemize}
So $r=20-x-y\ge9$, and $R$ consists of cells of row $0$ and of column $0$ only. But a cell of these two lines has at most three neighbours in them, so the root of $R$ absorbs at most three stacks and $r\le2^3$. This contradiction ends Case~I.

\medskip
\textbf{Case II: no stack contains two corners on the same side.} Then a stack $P$ contains two opposite corners, say $A=(0,0)$ and $B=(10,10)$, and no other corner. By Lemma~\ref{lem:k11-cross}, applied to the rows and to the columns, no other stack meets two opposite sides. So $(10,0)$ and $(0,10)$ are in two different stacks $Q$ and $R$, and
\begin{equation}\label{eq:k11-lines}
Q\supset(\text{row }10\cup\text{column }0)\setminus P,\qquad R\supset(\text{row }0\cup\text{column }10)\setminus P .
\end{equation}
Let $p,q,r$ be the sizes. A \emph{full line} is a side of the board without one of its corners. By~(b), a stack that contains a full line has at least $32$ tokens. If $Q$ contains row $10$ without $B$ and column $0$ without $A$, then $q\ge48$: let $(a,c)$ be its root. If $c\ge5$, or if $a\le5$, at least ten cells of $Q$ are at distance at least $5$ from the root, which is impossible; so $a\ge6$ and $c\le4$, and $(10,9)$, $(1,0)$ are both at distance at least $5$. The same holds for $R$.

Let $C=(i,j)$ be the root of $P$. The distances to $A$ and $B$ are $\max(i,j)$ and $10-\min(i,j)$; they are at most $6$ and not both equal to $6$. So, up to the central symmetry (which exchanges $A$ and $B$) and to the transposition (which exchanges $Q$ and $R$), $C\in\{(5,5),(4,4),(4,5)\}$.

\emph{$C=(5,5)$.} All the cells of the sides are at distance $5$ from $C$, so $p\ge48$ and $P$ contains at most $F(p,5)-2$ of them besides $A$ and $B$. If $p\le59$, this number is at most $1$. So one of $Q$, $R$ contains two full lines and the other one at least one: $q+r\ge48+32=80$, whereas $q+r\le73$. Suppose $p\ge60$; then $q+r\le61$, and it is enough to show that each of $Q$, $R$ contains a full line. If $s$ is in row $5$, the rows $0$ and $10$ are at distance at least $5$ from $C$ and from $s$, so $A$ and $B$ are the only cells of $P$ there by~\eqref{eq:k11-split}: $Q$ contains the rest of row $10$ and $R$ the rest of row $0$. If $s$ is in column $5$, the same holds for the columns. If $s=(4,4)$, row $10$ and column $10$ are at distance at least $6$ from $s$, so all the cells of $P$ there are in $T'$, and $B$ is the only one: $Q$ contains the rest of row $10$ and $R$ the rest of column $10$. The case $s=(6,6)$ is symmetric. If $s=(4,6)$ or $(6,4)$, $A$ and $B$ are at distance $6$ from $s$, so both are in $T'$, a contradiction.

\emph{$C=(4,4)$.} Then $B$ is at distance $6$ from $C$, so $p\ge64$, and $B$ is the only cell of $P$ in row $10$ and in column $10$. So $Q$ and $R$ contain a full line each, and $p+q+r\ge64+64$.

\emph{$C=(4,5)$.} Then $B$ is at distance $6$ from $C$, so $p\ge64$ and $B$ is the only cell of $P$ in row $10$. By~\eqref{eq:k11-split}, $B\in S$, at depth $5$ in $S$; the path from $B$ to $C$ goes up one row at each step, so $s$ is in row $5$, and in column $5$ or $6$, since $B$ is at distance $5$ from $s$; and $B$ is the only cell of $S$ at distance at least $5$ from $s$. Row $0$ and column $0$ are at distance at least $5$ from $s$, so their cells in $P$ are in $T'$. In particular $A\in T'$, and it is the only cell of $T'$ at distance at least $5$ from $C$. Hence $A$ is the only cell of $P$ in column $0$. So $Q$ contains two full lines, $q\ge48$ and $r\le121-64-48=9$. The cells of $P$ in row $0$ are in $T'$, at distance at least $4$ from $C$: there are at most six, and $R$ contains at least five cells of row $0$. Column $10$ is at distance $5$ from $C$ and does not contain $A$, so its cells in $P$ are in $S$; they are at distance at least $4$ from $s$, so there are at most six, including $B$, and $R$ contains at least five of the cells $(0,10),\dots,(9,10)$. As $(0,10)$ is counted twice, $r\ge9$. So $r=9$ and $R$ is contained in the union of row $0$ and column $10$; as above, its root has at most three neighbours in $R$, so $r\le8$, a contradiction.
\end{proof}

The corner argument is specific to three stacks: for $n=14$ the volume bound alone gives only $3$, since $3\times66=198\ge196$. In an earlier version of this text, the statements on $M_7$, $\cK_{7,18}$, $\cK_{11}$ and $\cK_{12}$ relied on exhaustive searches by two independent programs; the proofs by hand given here confirm them.

\begin{remark}[The case of $\cK_{11}$ by computer]\label{rem:k11-short}
The joint budget of three stacks leaves $5\,393$ configurations of roots and sizes, which the two programs excluded. The joint budget inside the stacks (Remark~\ref{rem:joint-inside}) disposes of nearly all of them: replace the largest stack by its two subtrees $T'$ and $S$, for every position of the largest child and every size $v$, and apply Lemma~\ref{lem:joint} to the four trees obtained; only $773$ configurations survive for at least one choice. After the same operation on the second stack, $20$ survive, and an exhaustive search excludes them after fewer than $600$ nodes in all.
\end{remark}

\begin{figure}[H]
\centering
\input{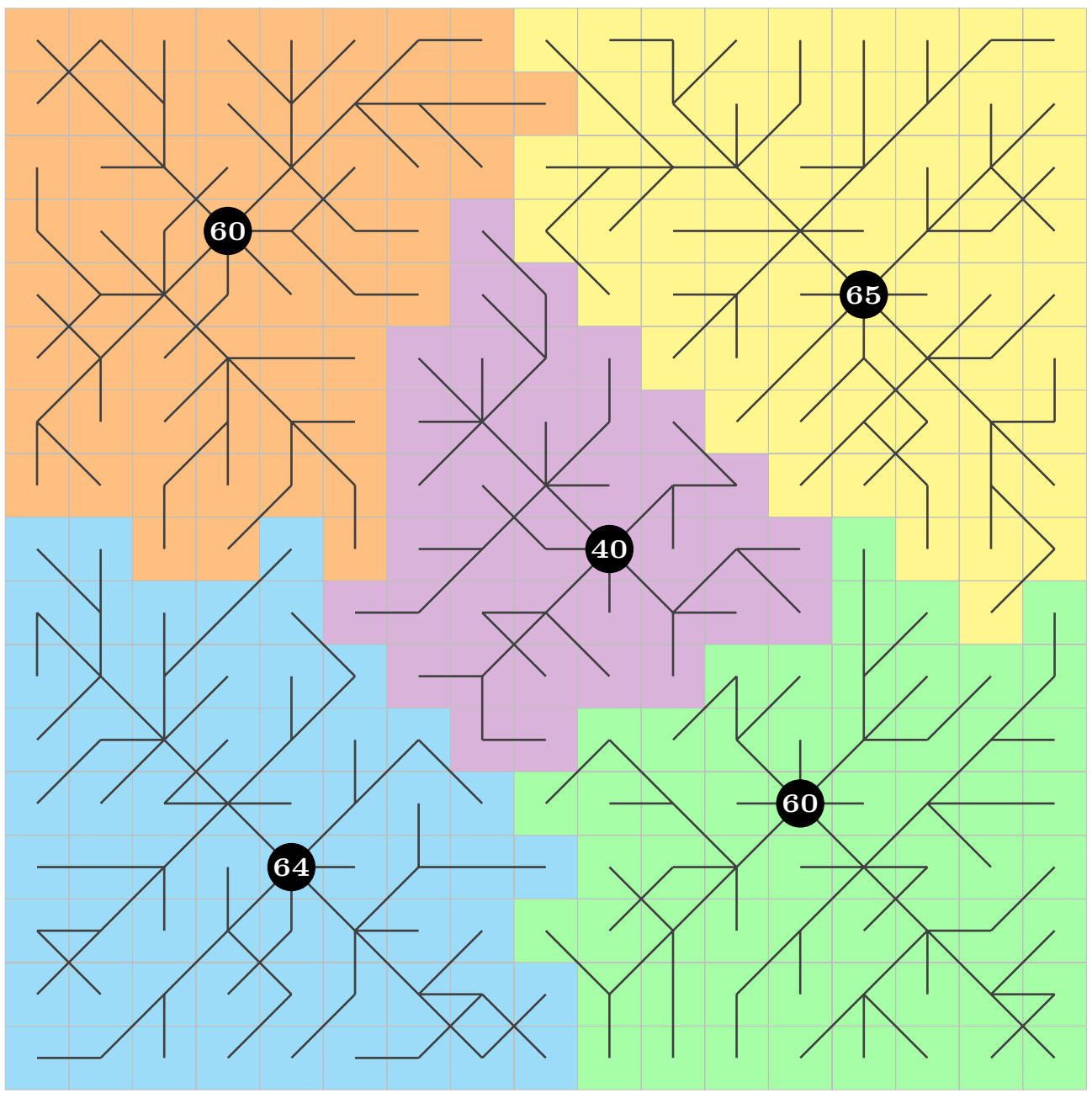}
\caption{$\at(\cK_{17})\le5$: stacks of $65$, $64$, $60$, $60$ and $40$ tokens. The segments are the edges of the fusion trees; each target carries its final size.}
\label{fig:king-17}
\end{figure}

The values $\at(\cK_{18})=5$~\cite{mitchell2026triangle}, $\at(\cK_{19})=6$, $\at(\cK_{20})=7$, $\at(\cK_{22})=8$ and $\at(\cK_{23})=9$~\cite{mitchell2026boards} are due to Ethan Mitchell; they were open in an earlier version of this text. He also obtained the volume bound for $n=25$, $26$, $27$, $28$, $33$ and $36$ (personal communication). We later found our own partitions with our programs for all these values of $n$ except $n=28$, where our constructions do not reach the volume bound; they are in the data.

\section{Density $1/66$ and the boundary}\label{subsec:king-density}

\begin{theorem}\label{thm:king-tiling}
There is a stack $P$ of $66$ cells whose translates by the lattice $\Lambda$ generated by $(11,0)$ and $(3,6)$ partition the plane. Consequently there is a constant $K$ such that $ab/66\le\at(\cK_{a,b})\le ab/66+K(a+b)$ for all $a,b$. \stH
\end{theorem}

\begin{figure}[H]
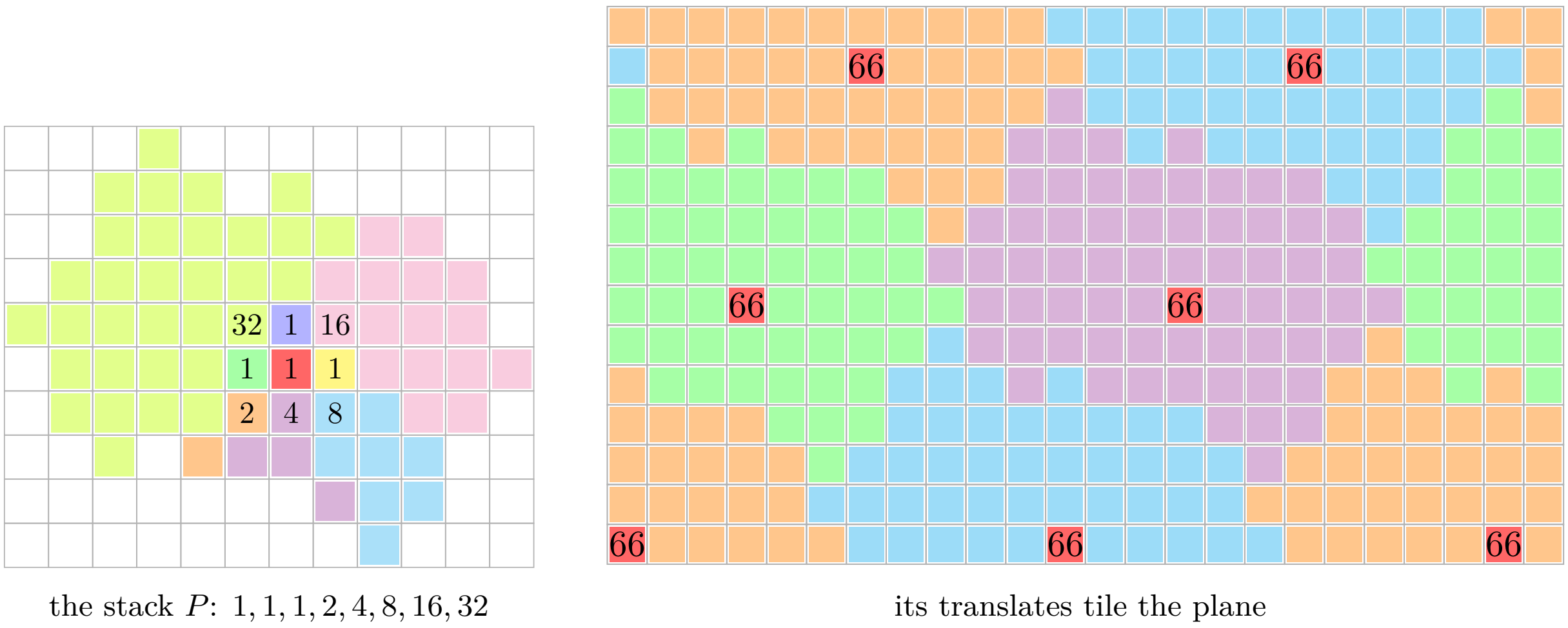

\centering
\begin{minipage}[b]{0.34\textwidth}\centering\resizebox{\textwidth}{!}{\kingrect{10}{12}{0.55}{9/3/lime!45/{}, 8/2/lime!45/{}, 8/3/lime!45/{}, 8/4/lime!45/{}, 8/6/lime!45/{}, 7/2/lime!45/{}, 7/3/lime!45/{}, 7/4/lime!45/{}, 7/5/lime!45/{}, 7/6/lime!45/{}, 7/7/lime!45/{}, 7/8/magenta!25/{}, 7/9/magenta!25/{}, 6/1/lime!45/{}, 6/2/lime!45/{}, 6/3/lime!45/{}, 6/4/lime!45/{}, 6/5/lime!45/{}, 6/6/lime!45/{}, 6/7/magenta!25/{}, 6/8/magenta!25/{}, 6/9/magenta!25/{}, 6/10/magenta!25/{}, 5/0/lime!45/{}, 5/1/lime!45/{}, 5/2/lime!45/{}, 5/3/lime!45/{}, 5/4/lime!45/{}, 5/5/lime!45/{32}, 5/6/blue!30/{1}, 5/7/magenta!25/{16}, 5/8/magenta!25/{}, 5/9/magenta!25/{}, 5/10/magenta!25/{}, 4/1/lime!45/{}, 4/2/lime!45/{}, 4/3/lime!45/{}, 4/4/lime!45/{}, 4/5/green!35/{1}, 4/6/red!60/{1}, 4/7/yellow!60/{1}, 4/8/magenta!25/{}, 4/9/magenta!25/{}, 4/10/magenta!25/{}, 4/11/magenta!25/{}, 3/1/lime!45/{}, 3/2/lime!45/{}, 3/3/lime!45/{}, 3/4/lime!45/{}, 3/5/orange!45/{2}, 3/6/violet!30/{4}, 3/7/cyan!30/{8}, 3/8/cyan!30/{}, 3/9/magenta!25/{}, 3/10/magenta!25/{}, 2/2/lime!45/{}, 2/4/orange!45/{}, 2/5/violet!30/{}, 2/6/violet!30/{}, 2/7/cyan!30/{}, 2/8/cyan!30/{}, 2/9/cyan!30/{}, 1/7/violet!30/{}, 1/8/cyan!30/{}, 1/9/cyan!30/{}, 0/8/cyan!30/{}}}\par\smallskip\footnotesize the stack $P$: $1,1,1,2,4,8,16,32$\end{minipage}\hfill
\begin{minipage}[b]{0.62\textwidth}\centering\resizebox{\textwidth}{!}{\kingrect{14}{24}{0.42}{0/0/red!60/{66}, 0/1/orange!45/{}, 0/2/orange!45/{}, 0/3/orange!45/{}, 0/4/orange!45/{}, 0/5/orange!45/{}, 0/6/cyan!35/{}, 0/7/cyan!35/{}, 0/8/cyan!35/{}, 0/9/cyan!35/{}, 0/10/cyan!35/{}, 0/11/red!60/{66}, 0/12/cyan!35/{}, 0/13/cyan!35/{}, 0/14/cyan!35/{}, 0/15/cyan!35/{}, 0/16/cyan!35/{}, 0/17/orange!45/{}, 0/18/orange!45/{}, 0/19/orange!45/{}, 0/20/orange!45/{}, 0/21/orange!45/{}, 0/22/red!60/{66}, 0/23/orange!45/{}, 1/0/orange!45/{}, 1/1/orange!45/{}, 1/2/orange!45/{}, 1/3/orange!45/{}, 1/4/orange!45/{}, 1/5/cyan!35/{}, 1/6/cyan!35/{}, 1/7/cyan!35/{}, 1/8/cyan!35/{}, 1/9/cyan!35/{}, 1/10/cyan!35/{}, 1/11/cyan!35/{}, 1/12/cyan!35/{}, 1/13/cyan!35/{}, 1/14/cyan!35/{}, 1/15/cyan!35/{}, 1/16/orange!45/{}, 1/17/orange!45/{}, 1/18/orange!45/{}, 1/19/orange!45/{}, 1/20/orange!45/{}, 1/21/orange!45/{}, 1/22/orange!45/{}, 1/23/orange!45/{}, 2/0/orange!45/{}, 2/1/orange!45/{}, 2/2/orange!45/{}, 2/3/orange!45/{}, 2/4/orange!45/{}, 2/5/green!35/{}, 2/6/cyan!35/{}, 2/7/cyan!35/{}, 2/8/cyan!35/{}, 2/9/cyan!35/{}, 2/10/cyan!35/{}, 2/11/cyan!35/{}, 2/12/cyan!35/{}, 2/13/cyan!35/{}, 2/14/cyan!35/{}, 2/15/cyan!35/{}, 2/16/violet!30/{}, 2/17/orange!45/{}, 2/18/orange!45/{}, 2/19/orange!45/{}, 2/20/orange!45/{}, 2/21/orange!45/{}, 2/22/orange!45/{}, 2/23/orange!45/{}, 3/0/orange!45/{}, 3/1/orange!45/{}, 3/2/orange!45/{}, 3/3/orange!45/{}, 3/4/green!35/{}, 3/5/green!35/{}, 3/6/green!35/{}, 3/7/cyan!35/{}, 3/8/cyan!35/{}, 3/9/cyan!35/{}, 3/10/cyan!35/{}, 3/11/cyan!35/{}, 3/12/cyan!35/{}, 3/13/cyan!35/{}, 3/14/cyan!35/{}, 3/15/violet!30/{}, 3/16/violet!30/{}, 3/17/violet!30/{}, 3/18/orange!45/{}, 3/19/orange!45/{}, 3/20/orange!45/{}, 3/21/orange!45/{}, 3/22/orange!45/{}, 3/23/orange!45/{}, 4/0/orange!45/{}, 4/1/green!35/{}, 4/2/green!35/{}, 4/3/green!35/{}, 4/4/green!35/{}, 4/5/green!35/{}, 4/6/green!35/{}, 4/7/cyan!35/{}, 4/8/cyan!35/{}, 4/9/cyan!35/{}, 4/10/violet!30/{}, 4/11/cyan!35/{}, 4/12/violet!30/{}, 4/13/violet!30/{}, 4/14/violet!30/{}, 4/15/violet!30/{}, 4/16/violet!30/{}, 4/17/violet!30/{}, 4/18/orange!45/{}, 4/19/orange!45/{}, 4/20/orange!45/{}, 4/21/green!35/{}, 4/22/orange!45/{}, 4/23/green!35/{}, 5/0/green!35/{}, 5/1/green!35/{}, 5/2/green!35/{}, 5/3/green!35/{}, 5/4/green!35/{}, 5/5/green!35/{}, 5/6/green!35/{}, 5/7/green!35/{}, 5/8/cyan!35/{}, 5/9/violet!30/{}, 5/10/violet!30/{}, 5/11/violet!30/{}, 5/12/violet!30/{}, 5/13/violet!30/{}, 5/14/violet!30/{}, 5/15/violet!30/{}, 5/16/violet!30/{}, 5/17/violet!30/{}, 5/18/violet!30/{}, 5/19/orange!45/{}, 5/20/green!35/{}, 5/21/green!35/{}, 5/22/green!35/{}, 5/23/green!35/{}, 6/0/green!35/{}, 6/1/green!35/{}, 6/2/green!35/{}, 6/3/red!60/{66}, 6/4/green!35/{}, 6/5/green!35/{}, 6/6/green!35/{}, 6/7/green!35/{}, 6/8/green!35/{}, 6/9/violet!30/{}, 6/10/violet!30/{}, 6/11/violet!30/{}, 6/12/violet!30/{}, 6/13/violet!30/{}, 6/14/red!60/{66}, 6/15/violet!30/{}, 6/16/violet!30/{}, 6/17/violet!30/{}, 6/18/violet!30/{}, 6/19/violet!30/{}, 6/20/green!35/{}, 6/21/green!35/{}, 6/22/green!35/{}, 6/23/green!35/{}, 7/0/green!35/{}, 7/1/green!35/{}, 7/2/green!35/{}, 7/3/green!35/{}, 7/4/green!35/{}, 7/5/green!35/{}, 7/6/green!35/{}, 7/7/green!35/{}, 7/8/violet!30/{}, 7/9/violet!30/{}, 7/10/violet!30/{}, 7/11/violet!30/{}, 7/12/violet!30/{}, 7/13/violet!30/{}, 7/14/violet!30/{}, 7/15/violet!30/{}, 7/16/violet!30/{}, 7/17/violet!30/{}, 7/18/violet!30/{}, 7/19/green!35/{}, 7/20/green!35/{}, 7/21/green!35/{}, 7/22/green!35/{}, 7/23/green!35/{}, 8/0/green!35/{}, 8/1/green!35/{}, 8/2/green!35/{}, 8/3/green!35/{}, 8/4/green!35/{}, 8/5/green!35/{}, 8/6/green!35/{}, 8/7/green!35/{}, 8/8/orange!45/{}, 8/9/violet!30/{}, 8/10/violet!30/{}, 8/11/violet!30/{}, 8/12/violet!30/{}, 8/13/violet!30/{}, 8/14/violet!30/{}, 8/15/violet!30/{}, 8/16/violet!30/{}, 8/17/violet!30/{}, 8/18/violet!30/{}, 8/19/cyan!35/{}, 8/20/green!35/{}, 8/21/green!35/{}, 8/22/green!35/{}, 8/23/green!35/{}, 9/0/green!35/{}, 9/1/green!35/{}, 9/2/green!35/{}, 9/3/green!35/{}, 9/4/green!35/{}, 9/5/green!35/{}, 9/6/green!35/{}, 9/7/orange!45/{}, 9/8/orange!45/{}, 9/9/orange!45/{}, 9/10/violet!30/{}, 9/11/violet!30/{}, 9/12/violet!30/{}, 9/13/violet!30/{}, 9/14/violet!30/{}, 9/15/violet!30/{}, 9/16/violet!30/{}, 9/17/violet!30/{}, 9/18/cyan!35/{}, 9/19/cyan!35/{}, 9/20/cyan!35/{}, 9/21/green!35/{}, 9/22/green!35/{}, 9/23/green!35/{}, 10/0/green!35/{}, 10/1/green!35/{}, 10/2/orange!45/{}, 10/3/green!35/{}, 10/4/orange!45/{}, 10/5/orange!45/{}, 10/6/orange!45/{}, 10/7/orange!45/{}, 10/8/orange!45/{}, 10/9/orange!45/{}, 10/10/violet!30/{}, 10/11/violet!30/{}, 10/12/violet!30/{}, 10/13/cyan!35/{}, 10/14/violet!30/{}, 10/15/cyan!35/{}, 10/16/cyan!35/{}, 10/17/cyan!35/{}, 10/18/cyan!35/{}, 10/19/cyan!35/{}, 10/20/cyan!35/{}, 10/21/green!35/{}, 10/22/green!35/{}, 10/23/green!35/{}, 11/0/green!35/{}, 11/1/orange!45/{}, 11/2/orange!45/{}, 11/3/orange!45/{}, 11/4/orange!45/{}, 11/5/orange!45/{}, 11/6/orange!45/{}, 11/7/orange!45/{}, 11/8/orange!45/{}, 11/9/orange!45/{}, 11/10/orange!45/{}, 11/11/violet!30/{}, 11/12/cyan!35/{}, 11/13/cyan!35/{}, 11/14/cyan!35/{}, 11/15/cyan!35/{}, 11/16/cyan!35/{}, 11/17/cyan!35/{}, 11/18/cyan!35/{}, 11/19/cyan!35/{}, 11/20/cyan!35/{}, 11/21/cyan!35/{}, 11/22/green!35/{}, 11/23/orange!45/{}, 12/0/cyan!35/{}, 12/1/orange!45/{}, 12/2/orange!45/{}, 12/3/orange!45/{}, 12/4/orange!45/{}, 12/5/orange!45/{}, 12/6/red!60/{66}, 12/7/orange!45/{}, 12/8/orange!45/{}, 12/9/orange!45/{}, 12/10/orange!45/{}, 12/11/orange!45/{}, 12/12/cyan!35/{}, 12/13/cyan!35/{}, 12/14/cyan!35/{}, 12/15/cyan!35/{}, 12/16/cyan!35/{}, 12/17/red!60/{66}, 12/18/cyan!35/{}, 12/19/cyan!35/{}, 12/20/cyan!35/{}, 12/21/cyan!35/{}, 12/22/cyan!35/{}, 12/23/orange!45/{}, 13/0/orange!45/{}, 13/1/orange!45/{}, 13/2/orange!45/{}, 13/3/orange!45/{}, 13/4/orange!45/{}, 13/5/orange!45/{}, 13/6/orange!45/{}, 13/7/orange!45/{}, 13/8/orange!45/{}, 13/9/orange!45/{}, 13/10/orange!45/{}, 13/11/cyan!35/{}, 13/12/cyan!35/{}, 13/13/cyan!35/{}, 13/14/cyan!35/{}, 13/15/cyan!35/{}, 13/16/cyan!35/{}, 13/17/cyan!35/{}, 13/18/cyan!35/{}, 13/19/cyan!35/{}, 13/20/cyan!35/{}, 13/21/cyan!35/{}, 13/22/orange!45/{}, 13/23/orange!45/{}}}\par\smallskip\footnotesize its translates tile the plane\end{minipage}
\caption{Left: a stack $P$ of $66$ tokens; the target (red) absorbs the eight coloured zones, first gathered into stacks of $1,1,1,2,4,8,16$ and $32$ tokens. Right: a piece of the tiling of the plane by the translates of $P$ under the lattice generated by $(11,0)$ and $(3,6)$; each translate has a colour, and its target carries the number $66$.}
\label{fig:king-tiling}
\end{figure}

\begin{proof}
The tile is shown in Figure~\ref{fig:king-tiling}; checking that its translates partition the plane amounts to checking that it contains exactly one cell of each class modulo $\Lambda$. For the upper bound, superimpose the tiling on the rectangle: the translates entirely inside give stacks of $66$, at most $ab/66$ of them; the other cells are within distance $12$ of the sides (a stack fits in a $13\times13$ square), at most $24(a+b)$ of them, and each forms a stack.
\end{proof}

The error term of this simple argument is far from the truth: the next section shows that the boundary of a large board costs nothing at all. The tilings used there are not lattice tilings. Joining a side to the lattice tiling of Theorem~\ref{thm:king-tiling} is indeed subject to an arithmetic constraint on the period of the junction, which we record here.

Fix a lattice $\Lambda$ of index $66$ and a stack $P$ of $66$ cells with root $r$ whose translates by $\Lambda$ tile the plane. Let $\varphi$ be a linear form with coprime integer coefficients (e.g.\ $\varphi(x,y)=y$ for a horizontal side), $g$ the gcd of the values of $\varphi$ on $\Lambda$, and $v$ a generator of $\Lambda\cap\ker\varphi$, the smallest period of the tiling along the side. Set $S=\sum_{c\in P}\varphi(c-r)$. A \emph{junction of period $mv$} ($m\ge1$) is a tiling of the half-plane $\{\varphi\ge0\}$ by stacks of $66$, invariant under translation by $mv$, which contains all translates of $P$ lying in $\{\varphi\ge T\}$ for some $T$. The roots of the translates of $P$ all have the same value of $\varphi$ modulo $g$; call it $\rho\in[0,g)$.

\begin{proposition}\label{prop:king-invariant}
The number $(S-33(g-1))/g$ is an integer, and if a junction of period $mv$ exists, then \stH
\[
m\Bigl(\frac{S-33(g-1)}{g}+\frac{66}{g}\rho\Bigr)\equiv0\pmod{66}.
\]
In particular a junction of minimal period ($m=1$) exists, for a suitable position of the side, only if $S\equiv33(g-1)\pmod{66}$.
\end{proposition}

\begin{proof}
\emph{Counting.} Two translates $P+\lambda$ differ by a multiple of $v$ if and only if $\varphi$ takes the same value on their roots; so, modulo $v$, there is exactly one translate $P_k$ for each integer $k$, the one whose root satisfies $\varphi=\rho+gk$. With $h_c=\varphi(c-r)$, the cell of $P_k$ corresponding to $c$ satisfies $\varphi=\rho+gk+h_c$. Up to increasing $T$, the translates kept by the junction are the $P_k$ with $k\ge k_0$; the other cells of the half-plane form a region $F$ invariant under $v$. In one period of $F$, the cell $c$ of $P_k$ ($k<k_0$) is present if and only if $k\ge-\lfloor(\rho+h_c)/g\rfloor$, so one period of $F$ has
\[
f=66k_0+\sum_{c\in P}\Bigl\lfloor\frac{\rho+h_c}{g}\Bigr\rfloor
\]
cells. \emph{Remainders.} Write $\rho+h_c=gq_c+e_c$ with $0\le e_c<g$. Since $P$ contains one cell of each class modulo $\Lambda$, and $\varphi$ maps these $66$ classes onto the $g$ classes modulo $g$, each $66/g$ times, each remainder occurs $66/g$ times: $\sum_ce_c=33(g-1)$. Hence $\sum_cq_c=(S+66\rho-33(g-1))/g$, an integer. \emph{Conclusion.} The stacks of the junction that are not kept translates tile $F$; the translation by $mv$ permutes them without fixed points, so a period of length $mv$ of $F$, with $mf$ cells, is tiled by stacks of $66$, and $66\mid mf$.
\end{proof}

For $\Lambda=\langle(11,0),(3,6)\rangle$ and a horizontal side, $g=6$, $v=(11,0)$, and the condition for $m=1$ is $S\equiv33\pmod{66}$. The tile of Figure~\ref{fig:king-tiling} has $S=39$: the number of cells to cover per period of $11$ columns is congruent to $45+11\rho$ modulo $66$, that is $45,56,1,12,23$ or $34$, never $0$. This tile therefore admits no horizontal junction of period $11$; the proposition does not exclude a longer period (e.g.\ $m=11$, $\rho=3$). Other stacks of $66$ tiling the plane with the same lattice have $S=33$. For a vertical side ($\varphi(x,y)=x$, $g=1$, $v=(0,66)$) the condition for $m=1$ is $S\equiv0\pmod{66}$. The condition is only necessary: for the lattices $\langle(11,0),(s,6)\rangle$, $s=3,\dots,8$, about $50$ regions of $132$ to $264$ cells between a straight side and the tiling, periodic of period $11$, were searched by simulated annealing for a partition into stacks of $66$, and none was found.

\section{The exact value on large boards}\label{subsec:king-exact}

We now show that $\lceil ab/66\rceil$ is the exact value as soon as both sides are large enough.

\begin{theorem}\label{thm:king-exact}
For all $a,b\ge132$, \stH\ (six drawings and an induction, for all large sides; the threshold $132$ uses $2\,216$ starting boards assembled and replayed by program)
\[
\at(\cK_{a,b})=\left\lceil\frac{ab}{66}\right\rceil .
\]
More precisely, the formula holds for all $a,b\ge95$, except possibly for five boards, up to transposition: $101\times113$, $102\times121$, $113\times139$, $119\times127$ and $131\times133$.
\end{theorem}

The lower bound is the volume bound. Section~\ref{subsec:king-exact-hand} proves the formula by hand for all large sides, from six drawings; Section~\ref{subsec:king-exact-threshold} lowers the threshold by an induction of step $66$.

\paragraph{Credit.} In an earlier version of this text we asked whether the half-plane of the king grid can be tiled by stacks of $66$, and whether $\at(\cK_{a,b})=ab/66+O(1)$. Both questions were answered positively by Ethan Mitchell~\cite{mitchell2026halfplane}, who announced a tiling of the strip of height $8$, with period $33$, by four stacks of $66$. Starting from these dimensions, we then found the perfect rectangle $8\times33$, which he obtained independently; its copies tile the half-plane directly. The perfect rectangles of height $9$, the cores of loss $1$, the induction on the loss and the exact formula, with its corollary on tori (Corollary~\ref{cor:king-tori-exact}), are new.

\subsection{Six drawings}

Call a rectangle $h\times w$ \emph{perfect} if it can be partitioned into $hw/66$ stacks of $66$. The \emph{loss} of $(a,b)$ is the integer $t\in\{0,\dots,65\}$ such that $ab+t\equiv0\pmod{66}$. The formula for $(a,b)$ means that $a\times b$ can be partitioned into stacks whose sizes fall short of $66$ by $t$ tokens in total.

\begin{lemma}\label{lem:king-drawings}
The rectangles $8\times33$, $9\times44$ and $9\times66$ are perfect. The rectangles $17\times31$, $25\times29$ and $23\times43$, of loss $1$, can be partitioned into $8$, $11$ and $15$ stacks. \stH
\end{lemma}

\begin{figure}[tbp]
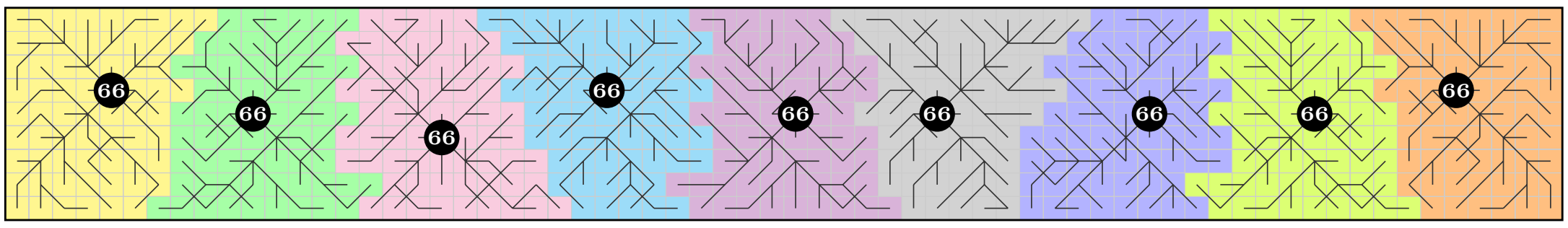

\centering
\resizebox{0.45\textwidth}{!}{\input{figures/fig_roi_8_33_4}}\par\smallskip{\footnotesize $8\times33$: $4$ stacks of $66$}\par\bigskip
\resizebox{0.6\textwidth}{!}{\input{figures/fig_roi_9_44_6}}\par\smallskip{\footnotesize $9\times44$: $6$ stacks of $66$}\par\bigskip
\resizebox{0.9\textwidth}{!}{\input{figures/fig_roi_9_66_9}}\par\smallskip{\footnotesize $9\times66$: $9$ stacks of $66$}
\caption{Three perfect rectangles. One colour per stack; the segments are the edges of the fusion trees, and a black disc marks each target and carries the size of the stack.}
\label{fig:king-perfect}
\end{figure}

\begin{figure}[tbp]
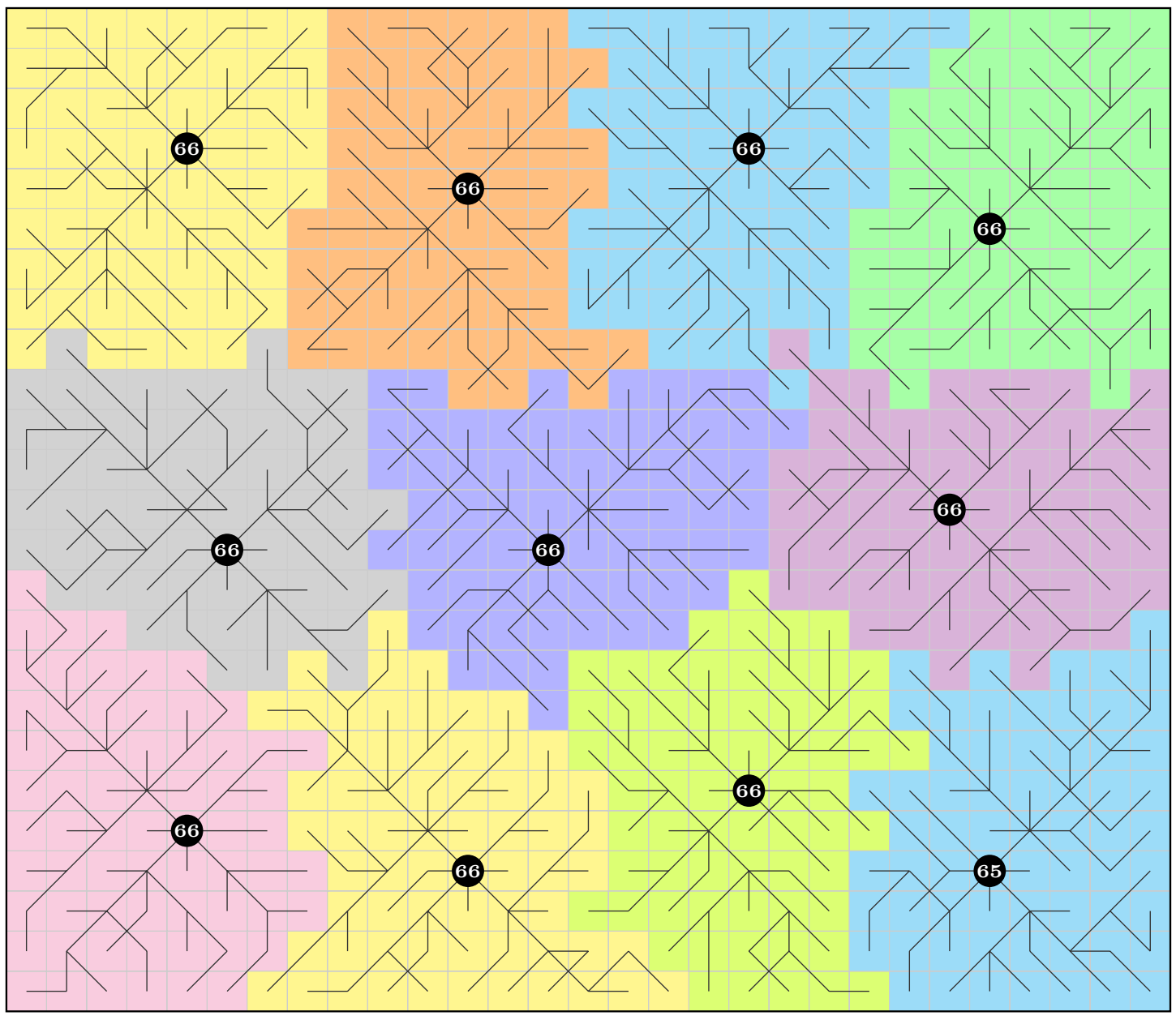

\centering
\resizebox{0.66\textwidth}{!}{\input{figures/fig_roi_17_31_8}}\par\smallskip{\footnotesize $17\times31$: seven stacks of $66$ and one of $65$}\par\bigskip
\resizebox{0.6\textwidth}{!}{\input{figures/fig_roi_25_29_11}}\par\smallskip{\footnotesize $25\times29$: ten stacks of $66$ and one of $65$}
\caption{Two cores of loss $1$ (same conventions as in Figure~\ref{fig:king-perfect}).}
\label{fig:king-cores}
\end{figure}

\begin{figure}[tbp]
\centering
\resizebox{0.85\textwidth}{!}{\input{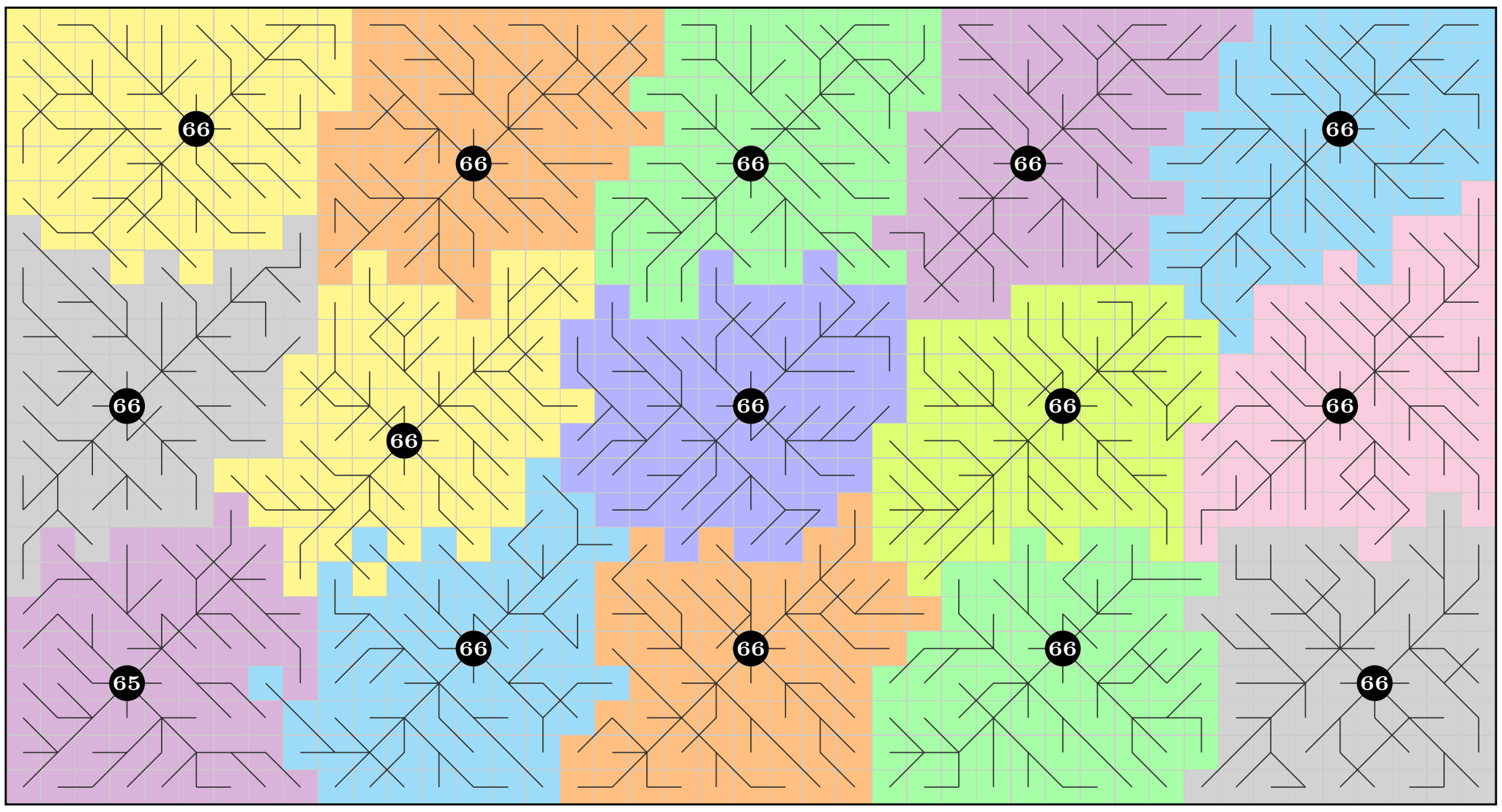}}\par\smallskip{\footnotesize $23\times43$: fourteen stacks of $66$ and one of $65$}
\caption{The third core of loss $1$.}
\label{fig:king-core3}
\end{figure}

\begin{proof}
See Figures~\ref{fig:king-perfect}, \ref{fig:king-cores} and~\ref{fig:king-core3}. Each partition was also replayed move by move by program.
\end{proof}

\subsection{All large sides, by hand}\label{subsec:king-exact-hand}

\begin{lemma}[Perfect rectangles]\label{lem:king-perfect}
If $66\mid hw$ and $h,w\ge231$, then $h\times w$ is perfect. \stH
\end{lemma}

\begin{proof}
We juxtapose perfect rectangles with a common side, and transpose freely.

\emph{(a) $h\times66$ is perfect for every $h\ge56$}, since $h=8i+9j$ with $i,j\ge0$, and $8\times66$ (twice $8\times33$) and $9\times66$ are perfect.

\emph{(b) $h\times33$ is perfect for every even $h\ge192$.} Indeed $33\times66$ is cut into $9\times66$ and three $8\times66$, so $66\times33$ is perfect, as is $8\times33$; and $h/2=4i+33j$ with $i,j\ge0$ as soon as $h/2\ge96$.

\emph{(c) $h\times22q$ is perfect for every multiple $h\ge60$ of $3$, if $22q\ge192$.} Indeed $9\times22q$ is perfect for every $q\ge2$ (juxtapose $9\times44$ and $9\times66$), and so is $33\times22q$ by (b), transposed; and $h/3=3i+11j$ as soon as $h/3\ge20$.

Now let $66\mid hw$ with $h,w\ge231$. Up to transposition, $11\mid w$. If $66\mid w$, use (a). If $33\mid w$ and $w$ is odd, then $h$ is even: use (b). If $22\mid w$ and $3\nmid w$, then $3\mid h$: use (c). Otherwise $w$ is divisible neither by $2$ nor by $3$, and $6\mid h$: write $w=33+(w-33)$, where $w-33$ is an even multiple of $11$, at least $198$, and conclude by (b) and (c).
\end{proof}

\begin{figure}[H]
\centering
\begin{tikzpicture}[scale=.55]
\draw[fill=yellow!35](0,0) rectangle (7,-3);\draw[fill=cyan!25](7,0) rectangle (11,-5.5);\draw[fill=cyan!25](3,-5.5) rectangle (11,-8);\draw[fill=cyan!25](0,-3) rectangle (3,-8);\draw[fill=orange!40](3,-3) rectangle (7,-5.5);
\node at (3.5,-1.5){\small$h_1\times w_1$};\node at (9,-2.7){\small$h_2\times(b{-}w_1)$};\node at (7,-6.75){\small$(a{-}h_2)\times(b{-}w_2)$};\node[rotate=90] at (1.5,-5.5){\small$(a{-}h_1)\times w_2$};\node at (5,-4.25){\small centre};
\end{tikzpicture}
\caption{A pinwheel.}
\label{fig:king-pinwheel}
\end{figure}
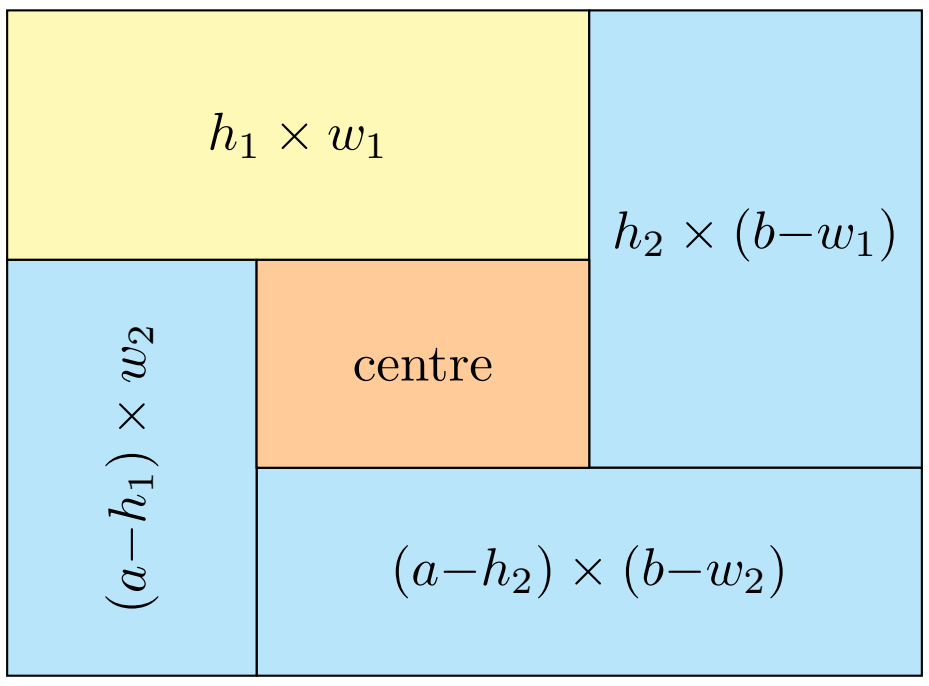

\paragraph{Pinwheels.} Let $0\le h_1\le h_2\le a$ and $0\le w_2\le w_1\le b$. The rectangle $a\times b$ is the disjoint union of four arms and a centre (Figure~\ref{fig:king-pinwheel}):
\[
h_1\times w_1,\quad h_2\times(b-w_1),\quad (a-h_2)\times(b-w_2),\quad (a-h_1)\times w_2,\quad\text{and the centre }(h_2-h_1)\times(w_1-w_2).
\]
We shall only prescribe the residues of $h_1,h_2,w_1,w_2$ modulo $2$, $3$ and $11$, separately: by the Chinese remainder theorem they determine the residues modulo $66$, and if $a$ and $b$ are large enough one can choose integers with these residues for which the four arms and the centre have sides as large as needed (or a centre of prescribed dimensions, if its residues fit).

\begin{lemma}[Loss $1$]\label{lem:king-loss1}
The formula holds for all $(a,b)$ of loss $1$ with $a,b\ge570$. \stH
\end{lemma}

\begin{proof}
Here $ab\equiv-1\pmod p$ for $p=2,3,11$, so $a$ is invertible modulo $p$ and $b\equiv-1/a$. We first show that one of the three cores of Lemma~\ref{lem:king-drawings}, possibly transposed, denoted by $\alpha\times\beta$, satisfies $(\alpha,\beta)\equiv\pm(a,b)$ modulo each $p$, where the sign may depend on $p$. As $\beta\equiv-1/\alpha$ too, it suffices that $\alpha\equiv\pm a$. This is automatic modulo $2$ and $3$. Modulo $11$, the sides of the cores are $17\equiv-5$, $31\equiv-2$, $25\equiv3$, $29\equiv-4$, $23\equiv1$, $43\equiv-1$: up to sign, these are $1,\dots,5$, that is, all nonzero residues.

Place this core at the centre of a pinwheel whose arms are perfect. Modulo $p$, take
\[
(h_1,h_2,w_1,w_2)\equiv(0,a,b,0)\ \text{ if the sign is }+,\qquad (a,0,0,b)\ \text{ if the sign is }-.
\]
In both cases the areas of the four arms vanish modulo $p$, and $(h_2-h_1,w_1-w_2)\equiv\pm(a,b)\equiv(\alpha,\beta)$. So we can choose $h_1,w_2\in[231,296]$ with the right residues modulo $66$, $h_2=h_1+\alpha$ and $w_1=w_2+\beta$. As $\alpha,\beta\le43$, we get $a-h_2\ge570-296-43=231$, and similarly for $b-w_1$: the arms have sides at least $231$ and areas divisible by $66$, so they are perfect by Lemma~\ref{lem:king-perfect}. The total loss is $1$.
\end{proof}

\begin{theorem}\label{thm:king-exact-hand}
$\at(\cK_{a,b})=\lceil ab/66\rceil$ for all $a,b\ge60\,154$. \stH
\end{theorem}

\begin{proof}
We show by induction on $t\in\{1,\dots,65\}$ that the formula holds for all $(a,b)$ of loss $t$ with $a,b\ge N_t$, where $N_1=570$ and $N_t=N_{t-1}+931$. The case $t=0$ is Lemma~\ref{lem:king-perfect}, and $t=1$ is Lemma~\ref{lem:king-loss1}. Let $t\ge2$ and let $(a,b)$ have loss $t$. For each $p\in\{2,3,11\}$, choose modulo $p$
\[
(h_1,h_2,w_1,w_2)\equiv
\begin{cases}
(-1/b,\ a,\ b,\ 0)&\text{if }p\nmid b,\\
(a,\ 0,\ -1/a,\ 0)&\text{if }p\mid b,\ p\nmid a,\\
(1,\ 0,\ -1,\ 0)&\text{if }p\mid a,\ p\mid b.
\end{cases}
\]
In each case $h_1w_1\equiv-1$ and the three other arms have area $0$ modulo $p$, so the centre has area $ab+1$ modulo $p$. For instance, in the second case the arms have areas $-1$, $0$, $ab\equiv0$ and $0$, and the centre $(-a)(-1/a)=1\equiv ab+1$.

Hence, modulo $66$, the first arm has loss $1$, the three others have loss $0$, and the centre has loss $t-1$. Choose, with these residues, $h_1\in[N_1,N_1+65]$, $h_2-h_1\in[N_{t-1},N_{t-1}+65]$, $w_2\in[231,296]$ and $w_1-w_2\in[N_{t-1},N_{t-1}+65]$. Then $w_1\ge N_1$, and $a-h_2$ and $b-w_1$ are at least $231$, because $a,b\ge N_t=N_1+N_{t-1}+361$. So the first arm follows the formula (Lemma~\ref{lem:king-loss1}), the three others are perfect (Lemma~\ref{lem:king-perfect}), and the centre follows the formula by induction. The total loss is $1+(t-1)=t$, which gives $(ab+t)/66=\lceil ab/66\rceil$ stacks. Finally $N_{65}=570+64\cdot931=60\,154$.
\end{proof}

\begin{remark}
If boards are cut only into rectangles, three cores are necessary: a loss of $1$ can only come from a single imperfect piece, and the sums $\sum x^iy^j$ over the cells $(i,j)$, evaluated at $p$-th roots of unity, show that the sides of this piece must be congruent to $\pm(a,b)$ modulo $p$.
\end{remark}

\subsection{The thresholds $132$ and $95$}\label{subsec:king-exact-threshold}

\begin{figure}[tbp]
\centering
\resizebox{0.75\textwidth}{!}{\input{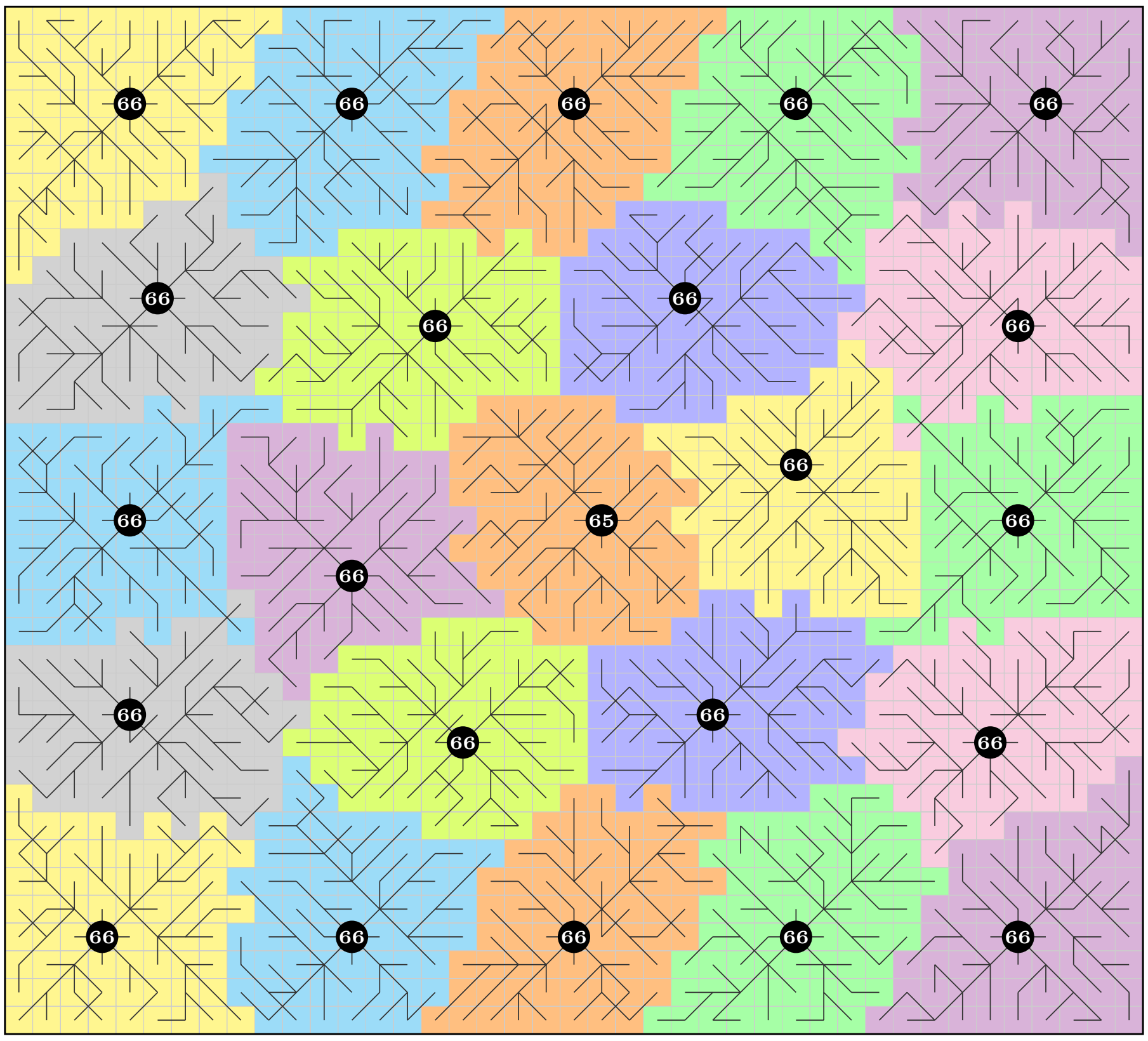}}
\caption{$37\times41$: twenty-two stacks of $66$ and one of $65$. The partition is invariant under a half-turn, and the stack of $65$ occupies the centre.}
\label{fig:king-core4}
\end{figure}

\begin{proof}[Proof of Theorem~\ref{thm:king-exact}]
If $b\ge66+95$, cut $a\times b$ into $a\times66$, which is perfect by (a) in the proof of Lemma~\ref{lem:king-perfect}, and $a\times(b-66)$. As $\lceil ab/66\rceil=a+\lceil a(b-66)/66\rceil$, the formula for $(a,b-66)$ gives that for $(a,b)$; similarly for $a$. So it suffices to treat the $2\,211$ boards with $95\le a\le b\le160$. The five possible exceptions are among them; so that they do not propagate, we also treat the ten boards obtained by adding $66$ to one of their sides. This makes $2\,211-5+10=2\,216$ boards.

A program cuts them, by straight cuts and pinwheels, into rectangles that are already partitioned. There are $39$ such bricks in all, among them the perfect rectangles $8\times33$, $9\times44$, $9\times66$, $16\times33$, $15\times44$ and $24\times44$; four cores of loss $1$, those of Lemma~\ref{lem:king-drawings} and $37\times41$ in $23$ stacks (Figure~\ref{fig:king-core4}); and the square $52\times52$ in $41$ stacks (forty of $66$ and one of $64$), which settles $118\times118$. The cuts and the partitions are given in the data. The $2\,216$ partitions were assembled and replayed move by move.
\end{proof}

The core $37\times41$ was searched for with a half-turn symmetry: a stack of $65$ with a symmetric footprint is fixed at the centre, and half of the other cells have to be covered by eleven stacks of $66$. The square $52\times52$ was found in the same way with a symmetry of order $4$: a stack of $64$ at the centre and ten stacks of $66$, each repeated four times. For the five remaining boards nothing is excluded: for instance a partition of $33\times42$ into $21$ stacks would settle $102\times121$, and one of $21\times44$ into $14$ stacks would settle $131\times133$.

For small sides the formula fails: $\at(\cK_{10})=3$ whereas $\lceil100/66\rceil=2$, and narrow strips stay far from the volume bound, since $M_a<66$ for $a\le7$ (Theorem~\ref{thm:king-strips}).

\FloatBarrier
\section{Open questions on the king grid}

\begin{question}\label{q:king-small}
For which boards is $\at(\cK_{a,b})>\lceil ab/66\rceil$? Are there finitely many of them with $a,b\ge8$? In particular, does the formula hold for the five boards excepted in Theorem~\ref{thm:king-exact} and for the squares excepted in Theorem~\ref{thm:king-squares}?
\end{question}

\chapter{The triangular grid}\label{sec:tri}
\chaptertoc

The results of Sections~\ref{subsec:tri-setting} to~\ref{subsec:tri-small} and the band construction of Section~\ref{subsec:tri-upper} also appear, in French and for a different readership, in \citet{daho2026tri}; we give them here in graph language, with new proofs where indicated. The direct proof of Lemma~\ref{lem:tri-capacity}, the hand proofs of the lower bounds for $\cT_5$ and $\cT_6$, the weight certificates, the study of the tips (Section~\ref{subsec:tri-tips}), the edge patterns, the strip-dependent phases, the three sectors (Section~\ref{subsec:tri-sectors}), the lower bound of Section~\ref{subsec:tri-28} and the exact values for $n\ge7$ are new. The best bounds known for each $n$ are collected in Section~\ref{subsec:tri-values}.

\section{Setting}\label{subsec:tri-setting}

We index the cells of $\cT_n$ as $T_{r,c}$ (Figure~\ref{fig:coords}(b)), where $r\in\{0,\dots,n-1\}$ is the row counted from the apex and $c\in\{0,\dots,2r\}$ the position in the row. The cell $T_{r,c}$ points up if $c$ is even and down if $c$ is odd. Its neighbours are $T_{r,c-1}$ and $T_{r,c+1}$ (when they exist), together with $T_{r+1,c+1}$ if it points up, or $T_{r-1,c-1}$ if it points down. Every edge of the cell graph joins an up cell to a down cell: the graph is bipartite and subcubic, the three corners have degree~$1$, and two neighbours of a cell are never adjacent. Row $r$ has $r+1$ up cells and $r$ down cells, so $\cT_n$ has
\[
U_n=\frac{n(n+1)}{2}\ \text{up cells and}\ D_n=\frac{n(n-1)}{2}\ \text{down cells},\qquad U_n+D_n=n^2.
\]
For a set $P$ of cells, $u(P)$ denotes its number of up cells.

\begin{lemma}[Absorption sequences]\label{lem:tri-sequences}
The possible absorption sequences of a target building a stack of $s$ tokens on the triangular grid are \stH:
\begin{center}
\begin{tabular}{c|ccccccc}
$s$ & $2$ & $3$ & $4$ & $5$ & $6$ & $7$ & $8$\\
\hline
sequences & $[1]$ & $[1,1]$ & $[1,2]$, $[1,1,1]$ & $[1,1,2]$, $[1,2,1]$ & $[1,1,3]$, $[1,2,2]$ & $[1,2,3]$ & $[1,2,4]$
\end{tabular}
\end{center}
In particular, for $s\ge5$ the target absorbs the stacks of its three neighbours; we then say that it is \emph{saturated}.
\end{lemma}

\begin{proof}
Direct enumeration from the ladder condition, with at most three terms (Lemma~\ref{lem:doubling}). For $s\ge5$, the sum $s-1\ge4$ of the terms requires three of them.
\end{proof}

\section{The largest stack}\label{subsec:tri-max}

\begin{theorem}[{\cite{daho2026tri}}]\label{thm:tri8}
A stack on the triangular grid has at most $8$ tokens; for $n\ge4$ the largest stack on $\cT_n$ has exactly $8$ tokens. \stH
\end{theorem}

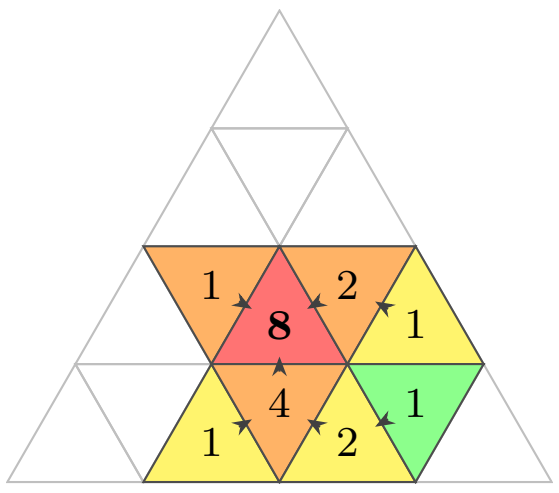
\begin{figure}[H]
\centering
\begin{tikzpicture}[>={Stealth[length=1.3mm]}]
\draw[gray!50] (-0.450,-0.779)--(0.450,-0.779)--(0.000,0.000)--cycle;
\draw[gray!50] (-0.900,-1.559)--(0.000,-1.559)--(-0.450,-0.779)--cycle;
\draw[gray!50] (-0.450,-0.779)--(0.450,-0.779)--(0.000,-1.559)--cycle;
\draw[gray!50] (0.000,-1.559)--(0.900,-1.559)--(0.450,-0.779)--cycle;
\draw[gray!50] (-1.350,-2.338)--(-0.450,-2.338)--(-0.900,-1.559)--cycle;
\draw[gray!50] (-0.900,-1.559)--(0.000,-1.559)--(-0.450,-2.338)--cycle;
\draw[gray!50] (-0.450,-2.338)--(0.450,-2.338)--(0.000,-1.559)--cycle;
\draw[gray!50] (0.000,-1.559)--(0.900,-1.559)--(0.450,-2.338)--cycle;
\draw[gray!50] (0.450,-2.338)--(1.350,-2.338)--(0.900,-1.559)--cycle;
\draw[gray!50] (-1.800,-3.118)--(-0.900,-3.118)--(-1.350,-2.338)--cycle;
\draw[gray!50] (-1.350,-2.338)--(-0.450,-2.338)--(-0.900,-3.118)--cycle;
\draw[gray!50] (-0.900,-3.118)--(0.000,-3.118)--(-0.450,-2.338)--cycle;
\draw[gray!50] (-0.450,-2.338)--(0.450,-2.338)--(0.000,-3.118)--cycle;
\draw[gray!50] (0.000,-3.118)--(0.900,-3.118)--(0.450,-2.338)--cycle;
\draw[gray!50] (0.450,-2.338)--(1.350,-2.338)--(0.900,-3.118)--cycle;
\draw[gray!50] (0.900,-3.118)--(1.800,-3.118)--(1.350,-2.338)--cycle;
\filldraw[fill=orange!60,draw=black!70] (-0.900,-1.559)--(0.000,-1.559)--(-0.450,-2.338)--cycle;
\filldraw[fill=red!55,draw=black!70] (-0.450,-2.338)--(0.450,-2.338)--(0.000,-1.559)--cycle;
\filldraw[fill=orange!60,draw=black!70] (0.000,-1.559)--(0.900,-1.559)--(0.450,-2.338)--cycle;
\filldraw[fill=yellow!70,draw=black!70] (0.450,-2.338)--(1.350,-2.338)--(0.900,-1.559)--cycle;
\filldraw[fill=yellow!70,draw=black!70] (-0.900,-3.118)--(0.000,-3.118)--(-0.450,-2.338)--cycle;
\filldraw[fill=orange!60,draw=black!70] (-0.450,-2.338)--(0.450,-2.338)--(0.000,-3.118)--cycle;
\filldraw[fill=yellow!70,draw=black!70] (0.000,-3.118)--(0.900,-3.118)--(0.450,-2.338)--cycle;
\filldraw[fill=green!45,draw=black!70] (0.450,-2.338)--(1.350,-2.338)--(0.900,-3.118)--cycle;
\draw[->,black!75,shorten >=0.21cm,shorten <=0.21cm] (-0.450,-1.819)--(0.000,-2.078);
\draw[->,black!75,shorten >=0.21cm,shorten <=0.21cm] (0.450,-1.819)--(0.000,-2.078);
\draw[->,black!75,shorten >=0.21cm,shorten <=0.21cm] (0.900,-2.078)--(0.450,-1.819);
\draw[->,black!75,shorten >=0.21cm,shorten <=0.21cm] (-0.450,-2.858)--(0.000,-2.598);
\draw[->,black!75,shorten >=0.21cm,shorten <=0.21cm] (0.000,-2.598)--(0.000,-2.078);
\draw[->,black!75,shorten >=0.21cm,shorten <=0.21cm] (0.450,-2.858)--(0.000,-2.598);
\draw[->,black!75,shorten >=0.21cm,shorten <=0.21cm] (0.900,-2.598)--(0.450,-2.858);
\node[font=\scriptsize,inner sep=0pt] at (-0.450,-1.819) {1};
\node[font=\scriptsize,inner sep=0pt] at (0.000,-2.078) {\textbf{8}};
\node[font=\scriptsize,inner sep=0pt] at (0.450,-1.819) {2};
\node[font=\scriptsize,inner sep=0pt] at (0.900,-2.078) {1};
\node[font=\scriptsize,inner sep=0pt] at (-0.450,-2.858) {1};
\node[font=\scriptsize,inner sep=0pt] at (0.000,-2.598) {4};
\node[font=\scriptsize,inner sep=0pt] at (0.450,-2.858) {2};
\node[font=\scriptsize,inner sep=0pt] at (0.900,-2.598) {1};
\end{tikzpicture}
\caption{A stack of $8$ tokens on $\cT_4$, on the footprint $8.1$: the target (red) absorbs stacks of $1$, $2$ and $4$ tokens. Each cell carries the size of its stack when it moves; arrows show the moves.}
\label{fig:tri8}
\end{figure}

\begin{proof}
Every cell has at most $3$ neighbours, so Lemma~\ref{lem:doubling} gives at most $2^3=8$ tokens. The absorption sequence $[1,2,4]$ is realised on the $8$-cell footprint of Figure~\ref{fig:tri8}, which fits in $\cT_4$.
\end{proof}

A stack of $8$ is obtained only by the sequence $[1,2,4]$, the stack of $4$ by $[1,2]$ and the stack of $2$ by $[1]$; hence it contains $\binom{3}{d}$ tokens that moved $d$ times, for $d=0,1,2,3$. This $1,3,3,1$ structure is used in Section~\ref{subsec:tri-capacity}.

\section{Constructible footprints}\label{subsec:tri-footprints}

Constructible sets are polyiamonds (connected sets of cells). Up to isometry there are $1$, $1$, $1$, $3$, $4$, $12$, $24$ and $66$ polyiamonds with $1,\dots,8$ cells, and no constructible set has more than $8$ cells (Theorem~\ref{thm:tri8}).

\begin{theorem}\label{thm:tri19}
Up to isometry, the numbers of constructible polyiamonds of sizes $1,\dots,8$ are $1,1,1,3,1,4,2,6$: there are $19$ constructible footprints in all. \stH
\end{theorem}

The proof occupies the rest of this section. An exhaustive enumeration by computer, validated by a move-by-move replay of the game, gives the same counts; it is used only as a check.

\begin{lemma}[Paths]\label{lem:tri-paths}
If the cell graph of a polyiamond $E$ is a path, no stack of more than $4$ tokens can be built on $E$. \stH
\end{lemma}

\begin{proof}
By Lemma~\ref{lem:locality}, the moves stay inside $E$, so the target receives at most two stacks.
\end{proof}

\begin{figure}[H]
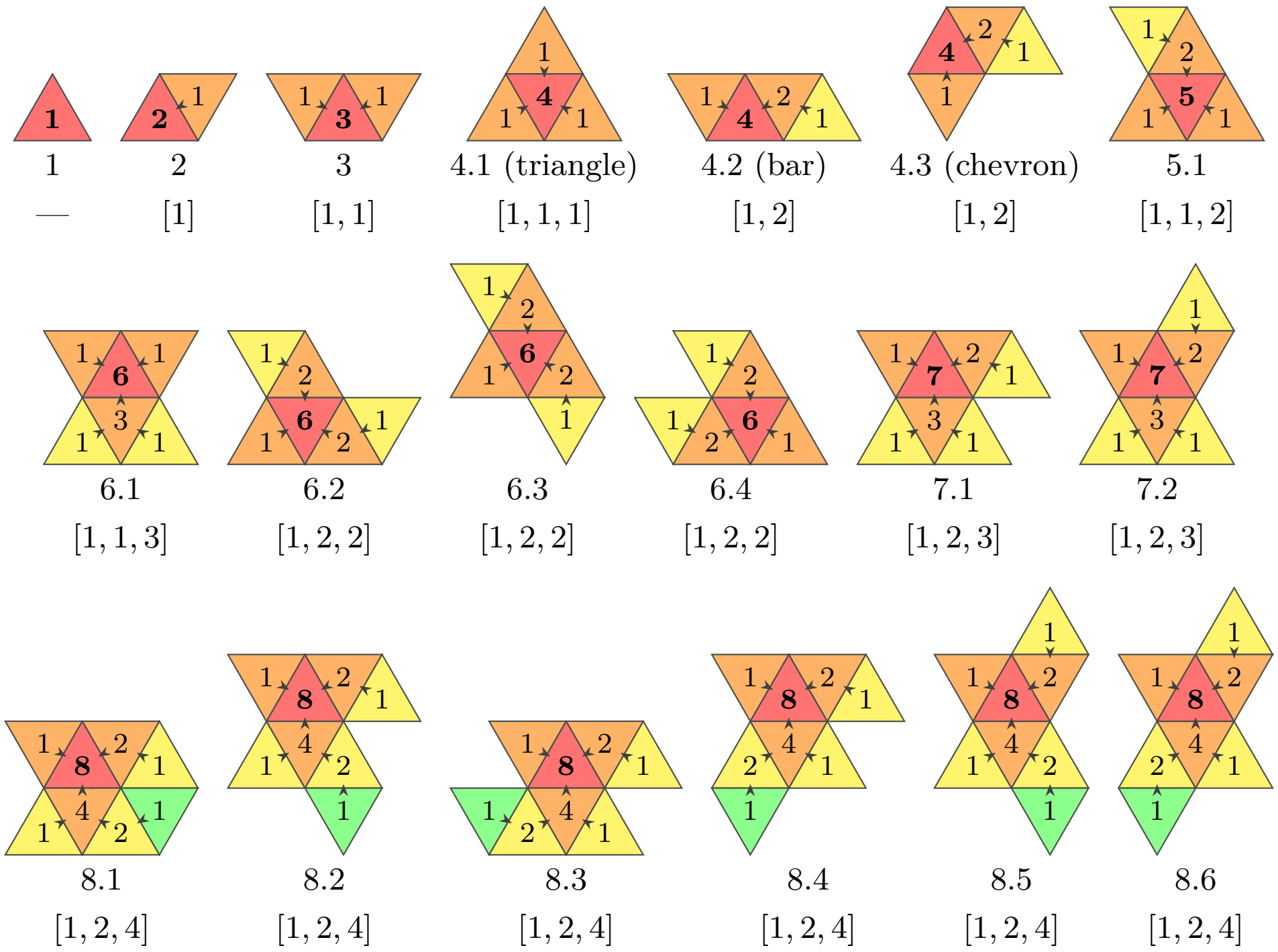

\centering\setlength{\tabcolsep}{2pt}

\end{tabular}
\caption{The $19$ constructible footprints of the triangular grid, with one fusion tree for each. The target is in red (bold: the size of the final stack); each cell carries the size of its stack when it moves, arrows show the moves, and colours show the depth. Below each shape: its name and the absorption sequence of the target. For sizes $6$, $7$ and $8$ the decomposition of Proposition~\ref{prop:tri67} and Theorem~\ref{thm:tri8shapes} is read on the children of the target.}
\label{fig:tri-catalogue}
\end{figure}

\paragraph{Sizes $1$ to $5$.} The cell, the domino and the triamond are constructible (the triamond by the sequence $[1,1]$ on its central cell). The three tetriamonds are constructible: the \emph{bar} and the \emph{chevron} by $[1,2]$, the \emph{triangle} of side $2$ by $[1,1,1]$ on its central cell. Note that the target of a triangle is saturated as soon as the stack has $4$ tokens: a stack of $4$ built as a triangle can never move. Three of the four pentiamonds are paths, hence not constructible; the fourth, a triangle of side $2$ with a down cell attached to its apex (shape $5.1$ in Figure~\ref{fig:tri-catalogue}), is constructible by the sequence $[1,1,2]$ on the centre of the triangle, the stack of $2$ being built on the apex and the attached cell.

\paragraph{Sizes $6$ and $7$.} By Lemma~\ref{lem:tri-sequences}, the target $C$ is saturated: its three neighbours $u_1,u_2,u_3$ each bring a stack. A stack of $1$ is the token of a neighbour; a stack of $2$ has for footprint a domino containing the neighbour that brings it; a stack of $3$ is built by the sequence $[1,1]$ on the neighbour that brings it, which absorbs its two other neighbours, so its footprint is a triamond whose central cell is that neighbour.

\begin{proposition}\label{prop:tri67}
A polyiamond of size $6$ or $7$ is constructible if and only if it is the disjoint union of a target $C$ and of three pieces brought by the neighbours $u_1,u_2,u_3$ of $C$, of one of the following forms \stH:
\begin{itemize}
\item size $6$, sequence $[1,1,3]$: the cells $u_1$ and $u_2$, and a triamond with central cell $u_3$;
\item size $6$, sequence $[1,2,2]$: the cell $u_1$, and two dominoes containing $u_2$ and $u_3$ respectively;
\item size $7$, sequence $[1,2,3]$: the cell $u_1$, a domino containing $u_2$, and a triamond with central cell $u_3$.
\end{itemize}
Up to isometry, this gives exactly four hexiamonds and two heptiamonds.
\end{proposition}

\begin{proof}
Necessity follows from the discussion above. Conversely, in each configuration, build the stacks of $2$ and $3$ first, then let $C$ absorb the pieces by increasing size. It remains to list by hand the placements of the dominoes and of the triamond around $C$, discarding overlaps and identifying isometric shapes; one finds the shapes $6.1$ to $6.4$ and $7.1$, $7.2$ of Figure~\ref{fig:tri-catalogue}.
\end{proof}

\paragraph{Size $8$.}

\begin{theorem}\label{thm:tri8shapes}
A polyiamond of size $8$ is constructible if and only if it is a disjoint union
\[
E=\{C\}\sqcup\{u_1\}\sqcup D\sqcup Q,
\]
where $u_1,u_2,u_3$ are the neighbours of $C$, $D$ is a domino containing $u_2$, and $Q$ is a bar or a chevron (not a triangle) on which a stack of $4$ can be built with target $u_3$. Up to isometry there are exactly six such shapes, $8.1$ to $8.6$. \stH
\end{theorem}

\begin{proof}
The absorption sequence of $C$ is $[1,2,4]$ (Lemma~\ref{lem:tri-sequences}). The stack of $1$ is the token of a neighbour $u_1$; the stack of $2$ comes from a domino containing $u_2$; the stack of $4$ comes from a tetriamond with target $u_3$, which cannot be the triangle, since a stack of $4$ built as a triangle cannot move. Conversely, build the stacks of $2$ and $4$ on $D$ and $Q$, then let $C$ absorb $1$, $2$ and $4$ tokens in this order. The finite list of choices of $u_1$, $D$ and $Q$, examined by hand up to isometry, gives six shapes.
\end{proof}

\begin{corollary}\label{cor:tri-two-saturated}
Every constructible octiamond contains exactly two saturated cells (cells whose three neighbours belong to it), and they are adjacent: the target $C$ and the cell $u_3$ that brings the stack of $4$. \stH
\end{corollary}

\begin{proof}
$C$ is saturated, and $u_3$ has two neighbours in $Q$ besides $C$. Inspection of the six shapes shows no other saturated cell.
\end{proof}

Corollary~\ref{cor:tri-two-saturated} is a fast necessary criterion: among the $66$ octiamonds, only $13$ contain two adjacent saturated cells; six of them are the shapes $8.1$ to $8.6$, and for the seven others one checks by hand that no choice of $u_1$, $D$, $Q$ works. This completes the proof of Theorem~\ref{thm:tri19}.

\section{Capacity and the lower bound}\label{subsec:tri-capacity}

\begin{lemma}[Capacity]\label{lem:tri-capacity}
The maximum of $u(P)$ over constructible footprints $P$ of size $s$ is \stH:
\begin{center}
\begin{tabular}{c|cccccccc}
$s$ & $1$ & $2$ & $3$ & $4$ & $5$ & $6$ & $7$ & $8$\\
\hline
$\max u(P)$ & $1$ & $1$ & $2$ & $3$ & $3$ & $3$ & $4$ & $4$
\end{tabular}
\end{center}
The value $3$ for $s=4$ is reached only by an upward triangle; footprints of size $6$ always have $u=3$, and footprints of size $8$ always have $u=4$. In particular, every constructible footprint contains at most $4$ up cells.
\end{lemma}

\begin{proof}
A rotation by $60^\circ$ about a lattice vertex exchanges up and down cells, so a shape with $a$ cells of one orientation and $b$ of the other has $u=\max(a,b)$ in a suitable position. The table is read on the $19$ shapes of Theorem~\ref{thm:tri19}.

We also give a direct proof of the last statement, which does not use the catalogue. Let $P$ be a constructible footprint with $u$ up cells and $d$ down cells. Its fusion tree has $u+d$ vertices and $u+d-1$ edges, each joining an up cell to a down cell; since a down cell has at most three neighbours, $u+d-1\le 3d$, that is, $u\le 2d+1$. Suppose $u\ge5$. Then $d\ge2$, and $u+d\le 8$ (Theorem~\ref{thm:tri8}) leaves $(u,d)\in\{(5,2),(6,2),(5,3)\}$; the case $(6,2)$ violates $u\le 2d+1$.
\begin{itemize}
\item $(u,d)=(5,3)$: the stack has $8$ tokens, so $1+3=4$ tokens moved an even number of times and $3+1=4$ an odd number of times (the $1,3,3,1$ structure of Theorem~\ref{thm:tri8}). A token moves along the edges of the fusion tree and changes orientation at each move, so $4$ cells have the orientation of the target and $4$ the other one, contradicting $u=5$.
\item $(u,d)=(5,2)$: the stack has $7$ tokens and the sequence $[1,2,3]$ (Lemma~\ref{lem:tri-sequences}). The target has degree $3$ in the fusion tree, and so has the neighbour bringing the stack of $3$ (two children and its parent). These two cells are adjacent, hence of different orientations: one of them is an up cell of degree $3$. Counting the $6$ edges of the tree by their up ends, this cell carries $3$ and the four other up cells carry at least one each: at least $7>6$, a contradiction.\qedhere
\end{itemize}
\end{proof}

\begin{proposition}\label{prop:tri-lower}
For every $n\ge1$, $\at(\cT_n)\ge\lceil n(n+1)/8\rceil$. \stH
\end{proposition}

\begin{proof}
Apply Lemma~\ref{lem:weights} with weight $1$ on up cells and $0$ on down cells: the total weight is $U_n=n(n+1)/2$, and every constructible set weighs at most $4$ by Lemma~\ref{lem:tri-capacity}.
\end{proof}

This improves the volume bound $\lceil n^2/8\rceil$ by about $n/8$. It is convenient to measure the loss of each piece.

\begin{definition}
The \emph{deficit} of a constructible footprint $P$ is $\delta(P)=4-u(P)\ge0$.
\end{definition}

\begin{lemma}[Deficit count]\label{lem:tri-deficit}
Every partition of $\cT_n$ into $k$ constructible sets $P_1,\dots,P_k$ satisfies \stH
\[
k=\frac{n(n+1)}{8}+\frac14\sum_{i=1}^k\delta(P_i).
\]
\end{lemma}

\begin{proof}
The pieces cover the $U_n$ up cells exactly once, so $4k=\sum_i\bigl(u(P_i)+\delta(P_i)\bigr)=U_n+\sum_i\delta(P_i)$.
\end{proof}

Minimising the number of stacks thus amounts to minimising the total deficit. Octiamonds have deficit $0$.

\section{Small grids and weight certificates}\label{subsec:tri-small}

For $n=1,2$, one stack suffices: in $\cT_2$ the central down cell absorbs its three neighbours. For larger $n$ the lower bounds come from the corners and, more generally, from weights.

A corner $x$ of $\cT_n$ ($n\ge3$) has a single neighbour $N$. The two other neighbours $w$, $w'$ of $N$ lie on the two sides through $x$ and have degree $2$; let $z$ (resp.\ $z'$) be the other neighbour of $w$ (resp.\ $w'$).

\begin{lemma}[Corner lemma, {\cite{daho2026tri}}]\label{lem:tri-corner}
Let $x$ be a corner of $\cT_n$, $n\ge3$. \stH
\begin{enumerate}
\item A stack brought by $w$ to $N$ has at most $2$ tokens, those of $w$ and $z$; similarly for $w'$.
\item The final stack containing the token of $x$ lies on $x$, $N$, $w$ or $w'$. If it lies on $x$, it contains only the tokens of $x$ and $N$. If it lies on $w$, then $w$ absorbed exactly two stacks, that of $z$ and then that of $N$, the latter with at least $2$ tokens (and symmetrically for $w'$).
\end{enumerate}
\end{lemma}

\begin{proof}
(1) Before moving onto $N$, the cell $w$ can only have absorbed the stack of $z$, and a first absorption is a single token. (2) If the token of $x$ never moves, the stack is on $x$, which can absorb only the single token of $N$. Otherwise it moves onto $N$, whose stack then has at least $2$ tokens; if this stack moves again, it goes to $w$ or $w'$ (as $x$ is empty), say $w$, which must already carry at least $2$ tokens and therefore has absorbed $z$. Afterwards both neighbours of $w$ are empty, so its stack is final.
\end{proof}

\begin{theorem}[{\cite{daho2026tri}}]\label{thm:tri34}
$\at(\cT_3)=3$ and $\at(\cT_4)=4$. \stH
\end{theorem}

\begin{figure}[H]
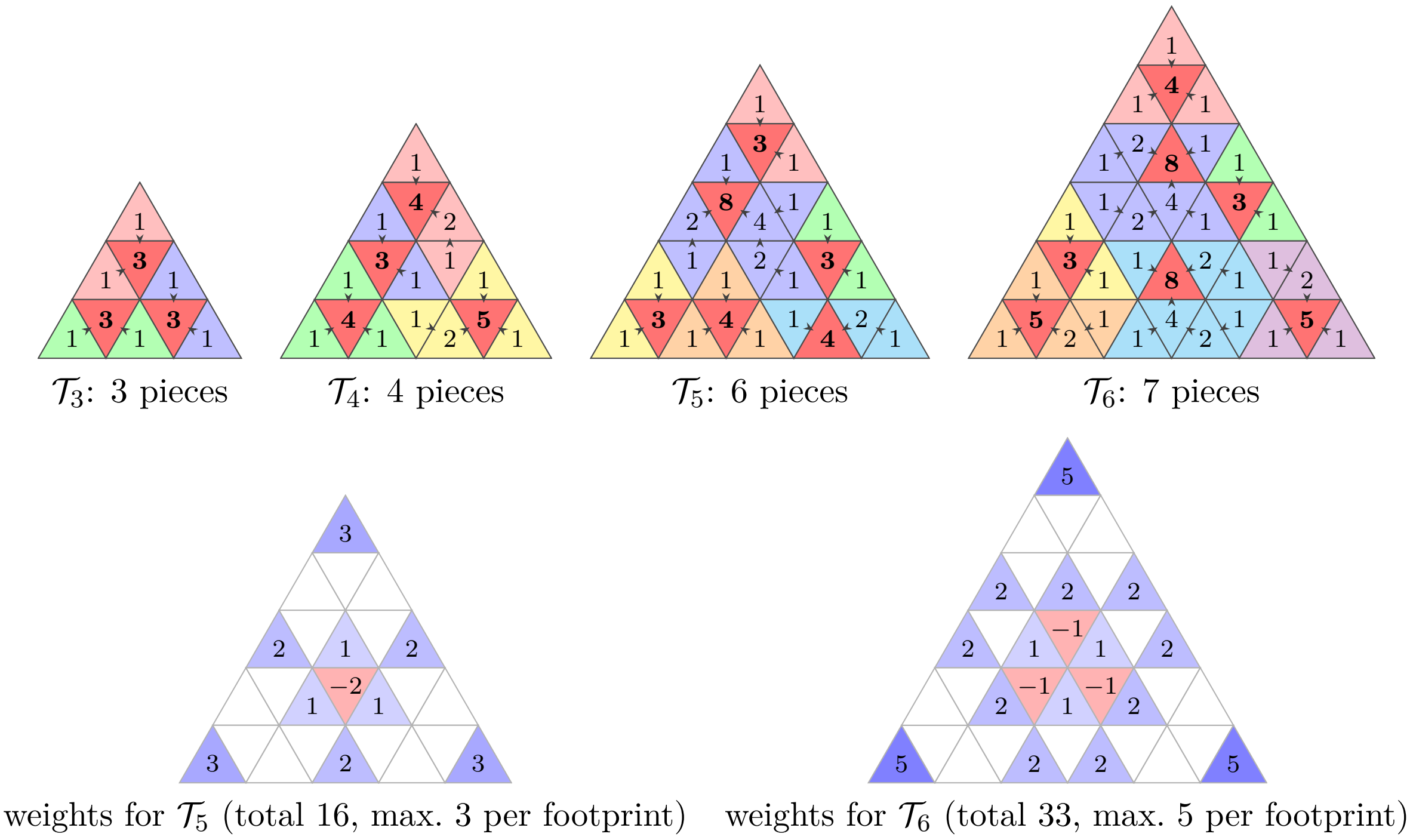

\centering
}
\caption{Top: optimal partitions of $\cT_3,\dots,\cT_6$ into constructible footprints, each with a fusion tree (bold: the target and the size of its stack). Bottom: the weight certificates of Theorem~\ref{thm:tri56} (blank cells have weight $0$).}
\label{fig:tri-small}
\end{figure}

\begin{proof}
\emph{$\cT_3$.} Suppose the tokens of two corners, say $T_{0,0}$ and $T_{2,0}$, end in the same stack, on a cell $R$. By Lemma~\ref{lem:tri-corner}, $R$ lies in $\{T_{0,0},T_{1,1},T_{1,0},T_{1,2}\}\cap\{T_{2,0},T_{2,1},T_{1,0},T_{2,2}\}$, so $R=T_{1,0}$, and $R$ absorbed the stacks of $T_{1,1}$ and $T_{2,1}$, each with at least $2$ tokens. This contradicts the fact that a first absorption is a single token. By symmetry, the three corners end in three different stacks.

\emph{$\cT_4$.} The four special cells are the three corners and the central cell $T_{2,2}$. By Lemma~\ref{lem:tri-corner}, the stack containing a corner lies on one of four cells around that corner, and these three sets are disjoint, so two corners never share a stack. For the corner $x=T_{0,0}$, with $N=T_{1,1}$, $w=T_{1,0}$, $z=T_{2,1}$, $w'=T_{1,2}$, $z'=T_{2,3}$, suppose the centre joins the stack of $x$. A stack on $x$ or $N$ only contains tokens of $x,N,w,z,w',z'$, which do not include $T_{2,2}$. A stack on $w$ consists of $w$, the stack brought by $z$ and the stack brought by $N$; the latter only contains tokens of $x$, $N$, $w'$, $z'$, so the centre comes with $z$, in a stack of at least $2$ tokens, while the stack of $N$ also has at least $2$ tokens: again the first absorption of $w$ is not a single token. The case of $w'$ is symmetric.

The upper bounds come from explicit partitions into $3$ and $4$ constructible pieces (Figure~\ref{fig:tri-small}).
\end{proof}

\begin{proposition}[Corner deficits]\label{prop:tri-corners}
For every $n\ge5$, $\at(\cT_n)\ge\left\lceil\dfrac{n^2+n+6}{8}\right\rceil$. \stH
\end{proposition}

\begin{proof}
For $n\ge5$ the zones $\{x,N,w,z,w',z'\}$ of the three corners are disjoint, and by Lemma~\ref{lem:tri-corner} the stack containing a corner lies inside its zone (see the proof of Theorem~\ref{thm:tri34}). A zone contains only three up cells ($x$, $w$, $w'$), so each of the three corner stacks has deficit at least $1$. Lemma~\ref{lem:tri-deficit} gives $k\ge n(n+1)/8+3/4$.
\end{proof}

This bound gives $8,10,12,15,18,21$ for $n=7,\dots,12$, one less than the best weight certificates in each case. It is improved by hand in Section~\ref{subsec:tri-tips}, where the first five rows of each corner are studied.

The proof for $\cT_4$ is an instance of Lemma~\ref{lem:weights} with weight $1$ on four cells. Finding the best weights is a linear program; its optimal weights, rounded to integers, give the following certificates.

\begin{theorem}\label{thm:tri56}
$\at(\cT_5)=6$ and $\at(\cT_6)=7$. \stH
\end{theorem}

We first give a hand proof for $\cT_5$. By Lemma~\ref{lem:tri-sequences} and Theorem~\ref{thm:tri8shapes}, the depth of a token in the fusion tree (the number of times it has moved) is at most $2$ in a stack of at most $7$ tokens, and in a stack of $8$ tokens exactly one token has depth $3$: the leaf of the domino absorbed by the cell $u_3$ that brings the stack of $4$. Moreover the cell graph is bipartite (up cells and down cells), so the depth of a token has the parity of its distance to the target, and is at least this distance.

\begin{proof}[Lower bound for $\cT_5$, by hand]
The \emph{zone} of a corner $x$ is $\{x,N,w,z,w',z'\}$; by Lemma~\ref{lem:tri-corner} and the proof of Theorem~\ref{thm:tri34}, the stack containing the token of $x$ lies inside the zone of $x$. In $\cT_5$ the three zones are disjoint and leave out exactly seven cells: the middles of the sides $S_1=T_{2,0}$, $S_2=T_{2,4}$, $S_3=T_{4,4}$, the centre $O=T_{3,3}$, and its three neighbours $I_3=T_{2,2}$, $I_1=T_{3,4}$, $I_2=T_{3,2}$, where $I_k$ is the neighbour of $O$ lying between the two side middles other than $S_k$ (so $I_3$ lies between $S_1$ and $S_2$). Hence the three corners lie in three different stacks, none of which contains these seven cells. Suppose that $\cT_5$ is gathered into at most $5$ stacks; then the seven cells are covered by at most two remaining stacks $P$ and $Q$. Two side middles are at distance $4$, and the only geodesic from $S_1$ to $S_2$ is $S_1,T_{2,1},I_3,T_{2,3},S_2$; the same holds for the other pairs by symmetry.

\emph{Claim 1. A stack containing $S_1$ and $S_2$ contains $O$ and $I_3$, but neither $I_1$, $I_2$ nor $S_3$.} Let $C$ be its target and $a,b$ the depths of $S_1,S_2$. The tree path from $S_1$ to $S_2$ has length $a+b\ge4$, and $a\equiv b\pmod 2$ since $d(S_1,S_2)$ is even; since at most one token has depth $3$, $(a,b)\in\{(2,2),(1,3),(3,1)\}$. If $(a,b)=(2,2)$, then $C$ is at distance $2$ from $S_1$ and $S_2$, so $C=I_3$, and $C$ receives two stacks of at least $2$ tokens from $T_{2,1}$ and $T_{2,3}$; by Lemma~\ref{lem:tri-sequences} it is saturated and receives the single token of its third neighbour $O$. The stacks brought by $T_{2,1}$ and $T_{2,3}$ consist of cells adjacent to $T_{2,1}$, $T_{2,3}$ or to their neighbours $S_1$, $T_{1,0}$, $S_2$, $T_{1,2}$, that is, cells of rows $1$ to $3$ other than $I_1,I_2,O$. If $(a,b)=(1,3)$, then $C$ is a neighbour of $S_1$ at distance $1$ or $3$ from $S_2$, so $C=T_{2,1}$; the stack has $8$ tokens and the path $T_{2,1},I_3,T_{2,3},S_2$ is a tree path, so $I_3$ brings the stack of $4$, made of the domino $\{T_{2,3},S_2\}$ and of a single token, which is $O$. The rest of the stack is made of $T_{2,1}$ and of a single token and a domino brought by $S_1$ and $T_{1,0}$, which lie in $\{S_1,T_{3,1},T_{1,0},T_{1,1}\}$. The case $(3,1)$ is symmetric. In all cases the claim holds.

\emph{Claim 2. No stack contains $S_3$, $I_2$ and $I_1$ without $O$.} In such a stack, the neighbours of $I_2$ lie in $\{T_{3,1},T_{4,3}\}$, those of $I_1$ in $\{T_{3,5},T_{4,5}\}$, and those of $S_3$ in $\{T_{4,3},T_{4,5}\}$; the distance from $I_2$ to $I_1$ inside the stack is at least $4$. As above, the depths $(a,b)$ of $I_2,I_1$ are $(2,2)$, $(1,3)$ or $(3,1)$. If $(2,2)$, the target is a common neighbour of a neighbour of $I_2$ and of a neighbour of $I_1$, hence $S_3$, which has only two neighbours and cannot carry a stack of $5$ or more tokens (it receives at most two stacks), whereas the stack contains $I_2,T_{4,3},S_3,T_{4,5},I_1$. If $(1,3)$, the target is $T_{3,1}$ or $T_{4,3}$ and is joined to $I_1$ by a tree path of length $3$; only $T_{4,3},S_3,T_{4,5},I_1$ qualifies, so $S_3$ brings the stack of $4$, which requires two neighbours of $S_3$ other than the target: impossible. The case $(3,1)$ is symmetric.

Now no stack contains the three side middles (by Claim 1, a stack containing $S_1$ and $S_2$ does not contain $S_3$), so one of $P$, $Q$, say $P$, contains exactly two of them, say $S_1$ and $S_2$ by symmetry. By Claim 1, $P$ contains $O$ but not $I_1$, $I_2$, $S_3$, so $Q$ contains $S_3$, $I_1$, $I_2$ and not $O$, contradicting Claim 2. Hence $\at(\cT_5)\ge6$.
\end{proof}

\begin{proof}[Lower bound for $\cT_6$, by hand]
In a constructible footprint of $7$ or $8$ cells, the target $C$ and the cell $u_3$ that brings the largest stack have degree $3$ in the fusion tree, and they are adjacent (Lemma~\ref{lem:tri-sequences}, Proposition~\ref{prop:tri67}, Theorem~\ref{thm:tri8shapes}); one of them is an up cell and the other a down cell, and both have their three neighbours in the footprint. We call them the two \emph{hubs} of the footprint.

Suppose that $\cT_6$ is gathered into $k\le6$ stacks. By Lemma~\ref{lem:tri-deficit}, the total deficit is $4k-21\le3$. The three zones of the corners are disjoint, each contains exactly three up cells ($x$, $w$, $w'$), and the stack containing a corner lies inside its zone, so each of the three corner stacks has deficit at least $1$. Hence $k=6$, each corner stack contains the three up cells of its zone, and the three other stacks $P_1,P_2,P_3$ have deficit $0$: each has $4$ up cells, hence $7$ or $8$ cells (Lemma~\ref{lem:tri-capacity}), and none of them contains an up cell of a zone.

The up hub of $P_i$ is an up cell with three neighbours, outside the zones: one of the six cells $a=T_{2,2}$, $b=T_{3,2}$, $c=T_{3,4}$, $d=T_{4,2}$, $e=T_{4,4}$, $f=T_{4,6}$. Their sets of neighbours are $\{T_{2,1},T_{2,3},T_{3,3}\}$, $\{T_{3,1},T_{3,3},T_{4,3}\}$, $\{T_{3,3},T_{3,5},T_{4,5}\}$, $\{T_{4,1},T_{4,3},T_{5,3}\}$, $\{T_{4,3},T_{4,5},T_{5,5}\}$, $\{T_{4,5},T_{4,7},T_{5,7}\}$, and they must be pairwise disjoint for the three hubs. Since $T_{3,3}$ is a neighbour of $a,b,c$, $T_{4,3}$ of $b,d,e$, and $T_{4,5}$ of $c,e,f$, the only possibility is $\{a,d,f\}$: say $a\in P_1$ and $d\in P_2$.

The down hub of $P_1$ is a neighbour of $a$ whose three neighbours lie in $P_1$. It is not $T_{2,1}$, which is adjacent to the up cell $T_{1,0}$ of a zone, nor $T_{2,3}$, adjacent to $T_{1,2}$; so it is $T_{3,3}$, and $b=T_{3,2}\in P_1$. In the same way, the down hub of $P_2$ is not $T_{4,1}$ (adjacent to $T_{4,0}$) nor $T_{5,3}$ (adjacent to $T_{5,2}$), so it is $T_{4,3}$, and $b\in P_2$. This contradiction proves $\at(\cT_6)\ge7$.
\end{proof}

\begin{remark}[Weight certificates]
\emph{$\cT_5$.} The following certificate gives an independent check of the lower bound. Give weight $3$ to the corners $T_{0,0}$, $T_{4,0}$, $T_{4,8}$, weight $2$ to the cells $T_{2,0}$, $T_{2,4}$, $T_{4,4}$ in the middle of the sides, weight $1$ to the three neighbours $T_{2,2}$, $T_{3,2}$, $T_{3,4}$ of the central cell, weight $-2$ to the central cell $T_{3,3}$, and $0$ elsewhere. The total weight is $16$, and a check of the $488$ positions of the $19$ footprints in $\cT_5$ shows that no constructible set weighs more than $3$. Lemma~\ref{lem:weights} gives $\at(\cT_5)\ge 16/3$, hence $\ge6$.

\emph{$\cT_6$.} Likewise, give weight $5$ to the corners $T_{0,0}$, $T_{5,0}$, $T_{5,10}$; weight $2$ to $T_{2,0}$, $T_{2,2}$, $T_{2,4}$, $T_{3,0}$, $T_{3,6}$, $T_{4,2}$, $T_{4,6}$, $T_{5,4}$, $T_{5,6}$; weight $1$ to $T_{3,2}$, $T_{3,4}$, $T_{4,4}$; weight $-1$ to $T_{3,3}$, $T_{4,3}$, $T_{4,5}$; and $0$ elsewhere. The total weight is $33$, and no constructible set weighs more than $5$ ($909$ positions checked), so $\at(\cT_6)\ge 33/5$, hence $\ge7$.

Partitions into $6$ and $7$ pieces are shown in Figure~\ref{fig:tri-small}.
\end{remark}

The method of weights has limits: for $\cT_7$ the best weights give only $9$, while $\at(\cT_7)=10$. For $n=12$ integer weights certify $\at(\cT_{12})\ge22$ ($6291$ positions checked); the weights are given in the data repository. More strikingly, we computed the optimal fractional bound for $n\le 40$: it exceeds $n(n+1)/8$ by an amount that stabilises around $1.81$ from $n=16$ on. The true value exceeds $n(n+1)/8$ by more, at least $2.25$ for $n\ge12$ (Theorem~\ref{thm:tri-hand}); this difference comes from integrality (Chapter~\ref{sec:compare}).

\section{A lower bound by hand: the tips}\label{subsec:tri-tips}

We now improve the lower bound of Proposition~\ref{prop:tri-corners} by studying the first five rows below each corner. By Lemma~\ref{lem:tri-deficit}, everything is expressed in terms of deficits. We say that a stack is \emph{null} if its deficit is $0$, and we write $\langle r,c\rangle$ for the cell $T_{r,c}$. An up cell on a side of $\cT_n$ has only two neighbours, or one if it is a corner.

\begin{lemma}[Hubs]\label{lem:tri-hubs}
A null stack $P$ has $7$ or $8$ cells. It contains two adjacent cells $h$ (up) and $g$ (down), its \emph{hubs}, whose three neighbours all lie in $P$. Every cell of $P$ is at distance at most $2$, within $P$, from one of the hubs. \stH
\end{lemma}

\begin{proof}
By Lemma~\ref{lem:tri-capacity}, $u(P)=4$ forces $7$ or $8$ cells. The target $C$ absorbs $[1,2,3]$ or $[1,2,4]$, so its three neighbours are in $P$. The neighbour $u_3$ that brings the stack of $3$ or $4$ has absorbed $[1,1]$, $[1,2]$ (a stack of $4$ built by $[1,1,1]$ would need three neighbours other than $C$): its three neighbours are also in $P$. A stack of $1$ or $2$ brought to $C$ stays at distance at most $2$ from $C$, and the cells of the stack of $3$ or $4$ are at distance at most $2$ from $u_3$.
\end{proof}

The two hubs and their neighbours form $6$ cells, $3$ up cells ($h$ and the two other neighbours of $g$) and $3$ down cells. So $P$ contains \emph{exactly one} other up cell and \emph{at most one} other down cell. We call a cell \emph{blocked} if one of its neighbours is missing (side of the board) or belongs to another stack: such a cell cannot be a hub. We use constantly the following consequence: \emph{if $c\in P$ and $P$ is null, some non-blocked hub of $P$ is at distance at most $2$ from $c$}.

\begin{figure}[H]
\centering
\input{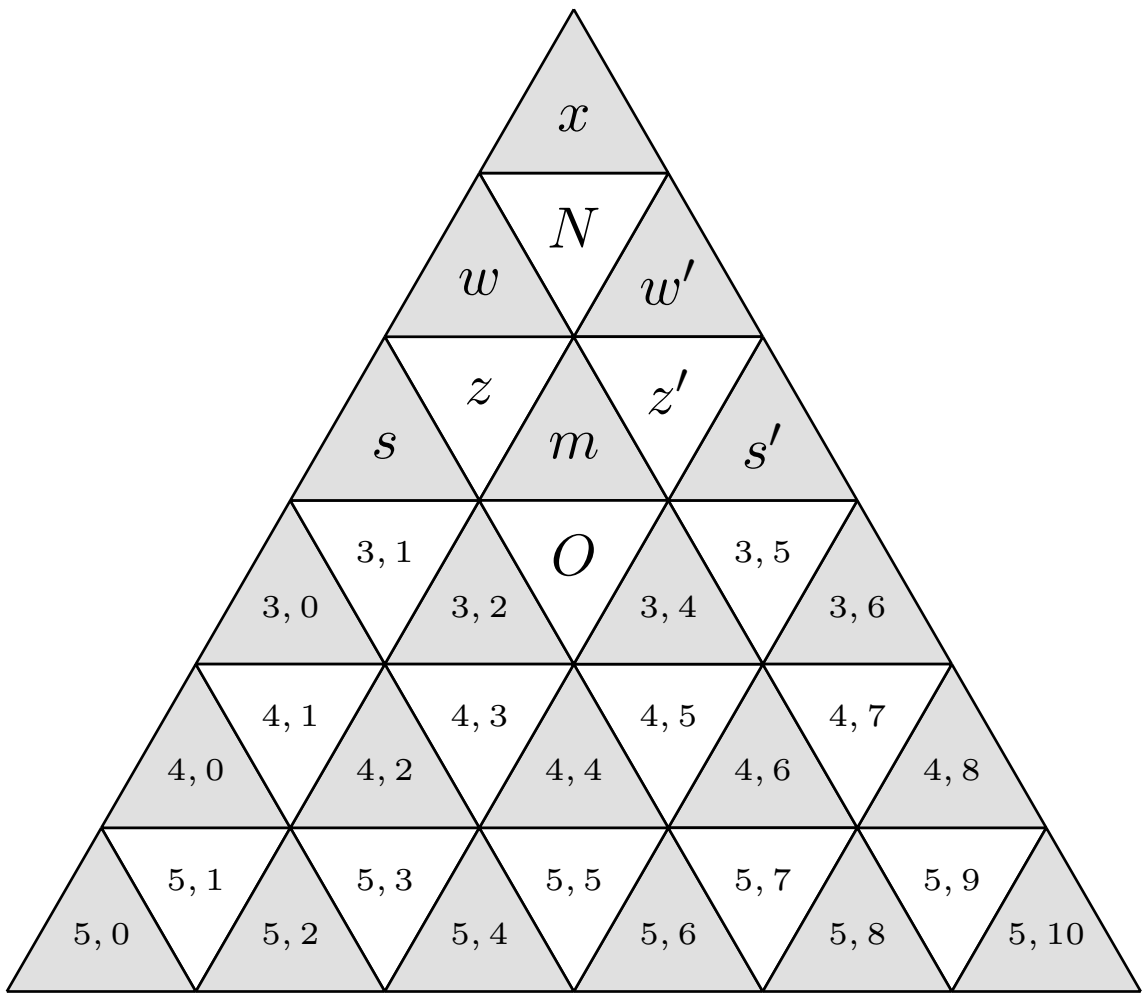}
\caption{A tip of the board and the names of the cells.}
\label{fig:tri-tip}
\end{figure}

\paragraph{Notation} (Figure~\ref{fig:tri-tip}). $x=\langle0,0\rangle$, $w=\langle1,0\rangle$, $N=\langle1,1\rangle$, $w'=\langle1,2\rangle$, $s=\langle2,0\rangle$, $z=\langle2,1\rangle$, $m=\langle2,2\rangle$, $z'=\langle2,3\rangle$, $s'=\langle2,4\rangle$, $O=\langle3,3\rangle$. The reflection exchanges $w,s,z$ and $w',s',z'$. Let $K$ be the stack containing $x$. By Lemma~\ref{lem:tri-corner}, $K\subseteq\{x,N,w,w',z,z'\}$. So $\delta(K)\ge1$, and $\delta(K)=1$ exactly when $K$ contains $x,w,w'$ (hence $N$).

\begin{lemma}[Three rows]\label{lem:tri-three}
Let $n\ge5$. If $\delta(K)=1$ and a null stack $Q$ contains $s$, then $O\in Q$ and $s'\notin Q$. Consequently $s$ and $s'$ are not both in null stacks, and the stacks that meet the first three rows have total deficit at least $2$. \stH
\end{lemma}

\begin{proof}
The cells $s$ (side) and $z,z'$ (neighbours of $w,w'\in K$) are blocked. Within distance $2$ of $s$, the only possible hubs are $m$, $\langle3,1\rangle$ and $\langle3,2\rangle$, since $\langle3,0\rangle$ is on the side. If $\langle3,1\rangle$ is a hub, the other hub is one of its neighbours $s,\langle3,0\rangle,\langle3,2\rangle$, hence $\langle3,2\rangle$. So the up hub is $h=m$ or $h=\langle3,2\rangle$; as $O$ is a neighbour of both, $O\in Q$.

If $s'\in Q$, the mirror argument gives $h\in\{m,\langle3,4\rangle\}$, so $h=m$. The other hub is then $O$, since $z,z'$ are blocked, and $Q$ contains $m,\langle3,2\rangle,\langle3,4\rangle,s,s'$: five up cells, which is impossible.

If $s$ and $s'$ were in null stacks, both stacks would contain $O$, hence be equal: a contradiction. Finally, either $\delta(K)\ge2$, or $\delta(K)=1$ and the stack of $s$ or that of $s'$, distinct from $K$, has deficit at least $1$.
\end{proof}

\begin{lemma}[Five rows]\label{lem:tri-five}
Let $n\ge7$. The stacks that meet the first five rows have total deficit at least $3$. \stH
\end{lemma}

\begin{proof}
Suppose that this total is at most $2$.

\emph{Step 0: situation (S) is impossible.} We call (S) the following situation: stacks of total deficit $2$ cover the first three rows and $O$, and contain no other cell, except possibly $\langle3,1\rangle$ and $\langle3,5\rangle$. All other stacks meeting the first five rows are then null. The cells $\langle3,1\rangle,\langle3,2\rangle,\langle3,4\rangle,\langle3,5\rangle$ are blocked, by $s$, $O$, $O$, $s'$ respectively.
\begin{itemize}
\item Let $X$ be the stack of $\langle3,0\rangle$. A hub at distance at most $2$ is $\langle4,1\rangle$ or $\langle4,2\rangle$, as $\langle4,0\rangle$ is on the side; if it is $\langle4,1\rangle$, the other one is $\langle4,2\rangle$. So $\langle4,2\rangle$ is a hub, and $\langle4,1\rangle,\langle4,3\rangle,\langle5,3\rangle\in X$.
\item The stack of $\langle3,2\rangle$ has a hub among $\langle4,3\rangle,\langle4,2\rangle,\langle4,4\rangle$; in all cases it contains $\langle4,3\rangle$. So it is $X$.
\item The second hub of $X$ is $\langle4,1\rangle$ or $\langle4,3\rangle$: with $\langle5,3\rangle$, $X$ would have the five up cells $\langle3,0\rangle,\langle3,2\rangle,\langle4,2\rangle,\langle5,2\rangle,\langle5,4\rangle$. So $X$ contains, besides $\langle3,0\rangle,\langle3,2\rangle,\langle4,2\rangle$, a single up cell, $\langle4,0\rangle$ or $\langle4,4\rangle$.
\item By symmetry, a stack $X'$ contains $\langle3,4\rangle,\langle3,6\rangle,\langle4,5\rangle,\langle4,6\rangle,\langle4,7\rangle,\langle5,7\rangle$ and exactly one of $\langle4,4\rangle,\langle4,8\rangle$; and $X'\ne X$.
\end{itemize}
If $\langle4,4\rangle$ is neither in $X$ nor in $X'$, its stack is null; but $\langle4,3\rangle,\langle4,5\rangle,\langle4,2\rangle,\langle4,6\rangle$ are taken, and $\langle5,4\rangle,\langle5,6\rangle$ are blocked by $\langle5,3\rangle$ and $\langle5,7\rangle$; so $\langle5,5\rangle$ has no possible second hub, a contradiction. Otherwise, by symmetry, $\langle4,4\rangle\in X$. Then $\langle4,0\rangle\notin X$, and its stack is null; but $\langle4,1\rangle$ is taken, $\langle5,2\rangle$ is blocked by $\langle5,3\rangle$, and $\langle5,1\rangle$ has no possible second hub, since $\langle4,0\rangle$ and $\langle5,0\rangle$ are on the side: a contradiction.

\emph{Case A: $\delta(K)=2$.} Then $K$ contains $x$ and only one of $w,w'$, say $w$, and the other stacks are null. Let $Q$ be the stack of $w'$. The cells $w'$ (a neighbour of $N\in K$) and $s'$ (side) are blocked, so a hub is $z'$ or $m$, and if it is $z'$ the other one is $m$. So $m$ is a hub, and $z,z',O\in Q$. If $s\notin Q$, the stack of $s$ is null and its hub near $s$ is $\langle3,1\rangle$ or $\langle3,2\rangle$; but $\langle3,2\rangle$ is blocked by $O$, $\langle3,0\rangle$ is on the side, so $\langle3,1\rangle$ has no second hub: a contradiction. So $s\in Q$. The second hub of $Q$ is neither $z$ (blocked by $w$) nor $O$ (otherwise $\langle3,2\rangle,\langle3,4\rangle,m,w',s\in Q$): it is $z'$, and $Q$ contains $w',m,s',s,z,z',O$, plus at most one down cell, which can only be $\langle3,1\rangle$ or $\langle3,5\rangle$. This is situation (S).

\emph{Case B: $\delta(K)=1$.} By Lemma~\ref{lem:tri-three}, a stack $R$ with $\delta(R)=1$ contains $s$ or $s'$, and the other stacks are null. By symmetry, let $s'\in R$. As $u(R)=3$, $R$ does not have $8$ cells (Lemma~\ref{lem:tri-capacity}); and if $R$ has at least $5$ cells, its target has its three neighbours in $R$ and absorbs $[1,1,2]$ or $[1,2,1]$, $[1,1,3]$, $[1,2,2]$ or $[1,2,3]$ (Lemma~\ref{lem:tri-sequences}).

\emph{B1: $s\in R$.} Two cells of a stack are at distance at most $5$ in its fusion tree, and the only path from $s$ to $s'$ that is short enough and avoids $K$ is $s,z,m,z',s'$. So the up cells of $R$ are $s,m,s'$. The target has its three neighbours in $R$: it is neither $s$ nor $s'$, nor a down cell, since no down cell has $s,m,s'$ as neighbours. So it is $m$, hence $O\in R$, and $R$ contains at most one other cell, $\langle3,1\rangle$ or $\langle3,5\rangle$. This is situation (S).

\emph{B2: $s\notin R$.} Let $Q$ be the stack of $s$. It is null, so $O\in Q$, and the proof of Lemma~\ref{lem:tri-three} gives $h=m$, $g=O$, or $h=\langle3,2\rangle$ and $g\in\{\langle3,1\rangle,O,\langle4,3\rangle\}$. So the up cells of $Q$ are as follows.
\begin{center}
\begin{tabular}{cll}
(a)& $h=m,\ g=O$: & $m,\langle3,2\rangle,\langle3,4\rangle,s$;\\
(b)& $h=\langle3,2\rangle,\ g=O$: & $m,\langle3,2\rangle,\langle3,4\rangle,s$, and $\langle3,1\rangle,\langle4,3\rangle\in Q$;\\
(c)& $h=\langle3,2\rangle,\ g=\langle3,1\rangle$: & $s,\langle3,0\rangle,\langle3,2\rangle$ and another one, and $\langle4,3\rangle\in Q$;\\
(d)& $h=\langle3,2\rangle,\ g=\langle4,3\rangle$: & $s,\langle3,2\rangle,\langle4,2\rangle,\langle4,4\rangle$.
\end{tabular}
\end{center}

\emph{Fact 1. $m\in Q$.} Otherwise we are in case (c) or (d). The stack of $m$ is not null: $m$ is blocked by $O\in Q$, $z$ by $w$ and $z'$ by $w'$; the paths from $m$ that avoid $K$ and $Q$ lead, at distance $2$, only to $s'$, which is on the side. So $m\in R$. As $O,s\in Q$, $R$ contains $m,z',s'$, and its third up cell comes through $\langle3,5\rangle$: it is $V=\langle3,4\rangle$ or $V=\langle3,6\rangle$. So $R$ has at least $5$ cells. Its target is neither $m$ nor $\langle3,4\rangle$ (blocked by $O$), nor $s'$ or $\langle3,6\rangle$ (side), nor a down cell, since none has $m,s',V$ as neighbours: a contradiction.

\emph{Fact 2. $R$ does not contain $\langle3,5\rangle$ and $\langle3,6\rangle$ without $\langle3,4\rangle$.} Otherwise the third up cell $U$ of $R$ is $\langle4,6\rangle$ or $\langle4,8\rangle$, reached through $\langle4,7\rangle$; it cannot be $m$, by Fact 1. So $R$ contains the path $s',\langle3,5\rangle,\langle3,6\rangle,\langle4,7\rangle,U$. No down cell has $s',\langle3,6\rangle,U$ as neighbours, and $s',\langle3,6\rangle,\langle4,8\rangle$ are on the side; so the target is $U=\langle4,6\rangle$. It receives from $\langle4,7\rangle$ a stack containing $\langle4,7\rangle,\langle3,6\rangle,\langle3,5\rangle,s'$, hence at least $4$ tokens, which the sequences above exclude.

\emph{Fact 3. If $\langle4,3\rangle\in Q$, then $R$ does not contain $\langle3,5\rangle$ and $\langle3,4\rangle$ without $\langle3,6\rangle$.} The proof is the same: the third up cell comes through $\langle4,5\rangle$ and is $\langle4,4\rangle$ or $\langle4,6\rangle$. But $s'$ is on the side, $\langle3,4\rangle$ is blocked by $O$ and $\langle4,4\rangle$ by $\langle4,3\rangle$; the target would be $\langle4,6\rangle$ and would receive from $\langle4,5\rangle$ a stack containing $\langle4,5\rangle,\langle3,4\rangle,\langle3,5\rangle,s'$, which is impossible.

\emph{Conclusion of B2.} As $m\in Q$, the cell $z'$ leads from $s'$ to no free up cell; so $\langle3,5\rangle\in R$, and $R$ contains $\langle3,4\rangle$ or $\langle3,6\rangle$. In cases (a) and (b), $\langle3,4\rangle\in Q$, and Fact~2 gives a contradiction. Case (d) is excluded by Fact~1. There remains case (c) with $Q\ni s,m,\langle3,0\rangle,\langle3,2\rangle,\langle3,1\rangle,O,\langle4,3\rangle$. By Facts~2 and~3, $R\ni s',\langle3,4\rangle,\langle3,6\rangle,\langle3,5\rangle$. The cells $z$ and $z'$ have all their neighbours in $K,Q,R$, so they belong to one of these stacks (alone, they would have deficit $4$). So the first four rows and $\langle4,3\rangle$ are covered, and the other stacks are null. The down cells of row $4$ are blocked by row $3$ (this also holds for $\langle4,5\rangle$ and $\langle4,7\rangle$, even if one of them is in $R$); row $6$ exists because $n\ge7$; and $\langle4,2\rangle,\langle4,4\rangle$ are blocked by $\langle4,3\rangle$.
\begin{itemize}
\item Let $Y$ be the stack of $\langle4,0\rangle$. A hub is $\langle5,1\rangle$ or $\langle5,2\rangle$, so $\langle5,2\rangle$ is a hub and $\langle5,1\rangle,\langle5,3\rangle\in Y$. The stack of $\langle4,2\rangle$ has a hub among $\langle5,3\rangle,\langle5,2\rangle,\langle5,4\rangle$, so it contains $\langle5,3\rangle$: it is $Y$. The up cells of $Y$ are $\langle4,0\rangle,\langle4,2\rangle,\langle5,2\rangle$ and, according to the second hub, $\langle5,0\rangle$ or $\langle5,4\rangle$ (with $\langle6,3\rangle$ there would be five of them). So $\langle4,4\rangle\notin Y$.
\item Let $W$ be the stack of $\langle4,8\rangle$. A hub is $\langle4,6\rangle$, $\langle5,9\rangle$ or $\langle5,8\rangle$, and if it is $\langle5,9\rangle$ the second hub is $\langle5,8\rangle$; so $\langle5,7\rangle\in W$. The stack of $\langle4,6\rangle$ has a hub among $\langle4,6\rangle,\langle5,7\rangle,\langle5,6\rangle,\langle5,8\rangle$, so it contains $\langle5,7\rangle$: it is $W$. The up hub of $W$ is $\langle4,6\rangle$ or $\langle5,8\rangle$. In the first case the second hub is $\langle5,7\rangle$, and the up cells of $W$ are $\langle4,6\rangle,\langle4,8\rangle,\langle5,6\rangle,\langle5,8\rangle$. In the second case they are $\langle4,6\rangle,\langle4,8\rangle,\langle5,8\rangle$ and $\langle5,6\rangle$ or $\langle5,10\rangle$. So $\langle4,4\rangle\notin W$.
\item Consider the stack of $\langle4,4\rangle$: $\langle4,5\rangle$ is blocked, $\langle4,6\rangle$ is in $W$, $\langle5,4\rangle$ is blocked by $\langle5,3\rangle$, $\langle5,6\rangle$ by $\langle5,7\rangle$, and $\langle5,5\rangle$ has no second hub: a contradiction.\qedhere
\end{itemize}
\end{proof}

\begin{theorem}\label{thm:tri-hand}
For every $n\ge12$, \stH
\[
\at(\cT_n)\ge\left\lceil\frac{n^2+n+18}{8}\right\rceil .
\]
For every $n\ge8$, $\at(\cT_n)\ge\lceil(n^2+n+12)/8\rceil$.
\end{theorem}

\begin{proof}
We apply Lemma~\ref{lem:tri-five} to the three tips, that is, to the five rows below each corner. It suffices that no stack meets two tips. Two cells of a stack are at distance at most $3+2=5$, since two different branches of the fusion tree have depths at most $3$ and $2$. The neighbours of a down cell of a tip of $h$ rows lie in this tip, so a shortest path from one tip to another goes, up to its ends, from an up cell of the first to an up cell of the second. Two steps change the row of an up cell by at most $1$, and one has to go from row $h-1$ to a row at least $n-h$: the distance is at least $2(n-2h+1)$, which is at least $6$ if $n\ge2h+2$. For $h=5$ and $n\ge12$, the total deficit is at least $9$, and Lemma~\ref{lem:tri-deficit} gives $k\ge(n(n+1)/2+9)/4=(n^2+n+18)/8$. For $h=3$ and $n\ge8$, Lemma~\ref{lem:tri-three} gives a total deficit of at least $6$.
\end{proof}

The hypothesis $n\ge12$ cannot be dropped: $\at(\cT_9)=14$ corresponds to a total deficit of $11$, but some stacks of $\cT_9$ meet two tips of five rows. Every step of the proof of Lemma~\ref{lem:tri-five} was also checked by a program that enumerates the positions of the footprints.

\begin{corollary}\label{cor:tri-15}
$\at(\cT_{15})=33$. \stH
\end{corollary}

\begin{figure}[H]
\centering
\input{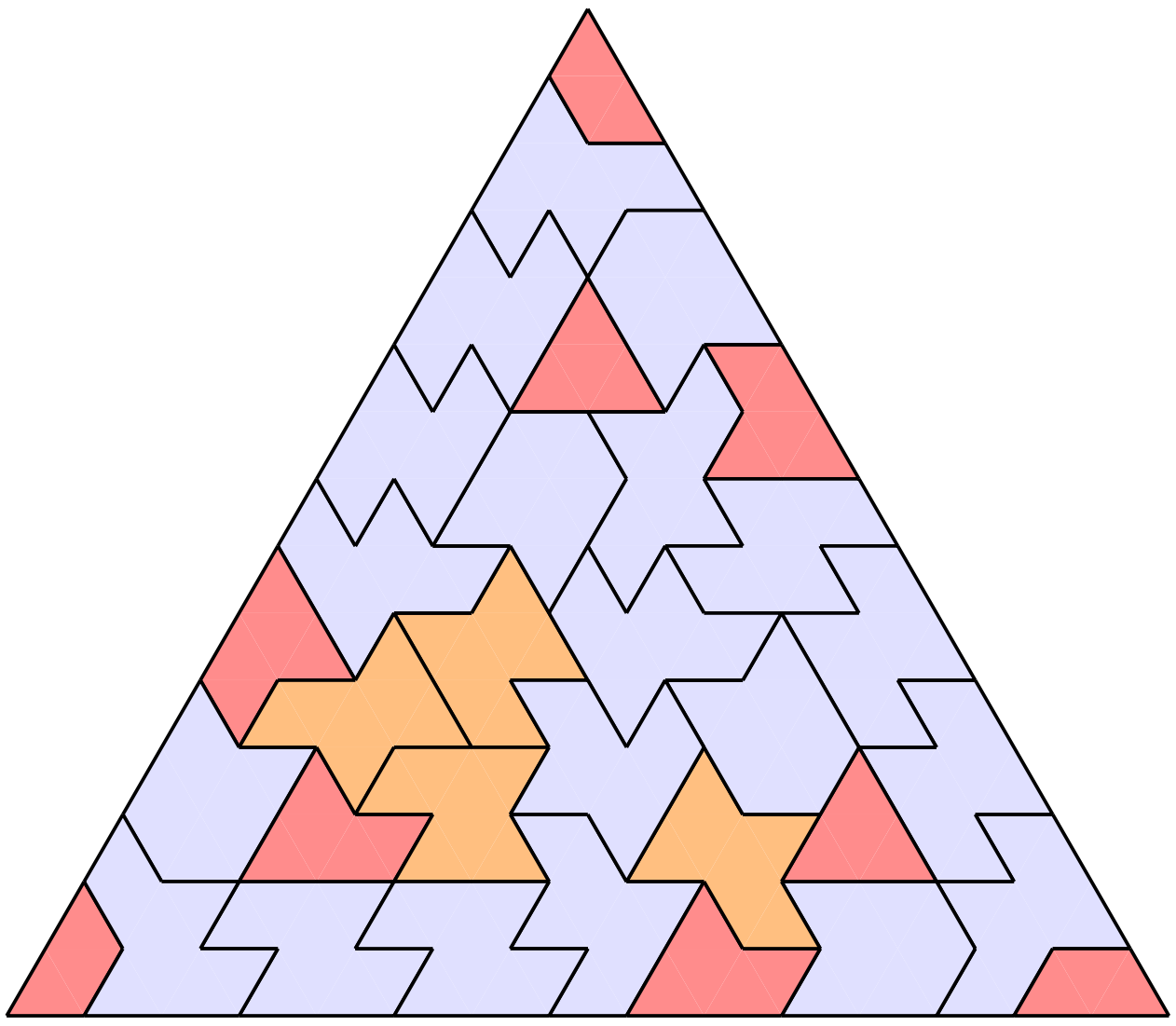}
\caption{$\cT_{15}$ in $33$ stacks, of total deficit $12$. Blue: $8$ cells; orange: null stacks of $7$ cells; red: stacks of positive deficit.}
\label{fig:tri-15}
\end{figure}

\begin{proof}
Theorem~\ref{thm:tri-hand} gives $\at(\cT_{15})\ge\lceil258/8\rceil=33$. The first partition into $33$ stacks is due to Ethan Mitchell~\cite{mitchell2026triangle}. Figure~\ref{fig:tri-15} shows another one, found afterwards by our programs; up to the symmetries of $\cT_{15}$, the two have $12$ stacks in common.
\end{proof}

\section{Upper bounds with horizontal bands}\label{subsec:tri-upper}

\begin{proposition}[Bands, {\cite{daho2026tri}}]\label{prop:tri-bands}
For every $n\ge1$, \stH
\[
\at(\cT_n)\le\begin{cases}\dfrac{n(n+6)}{8} & n \text{ even},\\[2mm] \dfrac{n^2+8n-1}{8} & n\text{ odd}.\end{cases}
\]
\end{proposition}

\begin{proof}
For $0\le k\le\lfloor n/2\rfloor-1$, the band $\mathcal{B}_k$ made of rows $2k$ and $2k+1$ has $8k+4$ cells. For $0\le i\le k-1$ the sets
\[
P_i=\{T_{2k,4i+j}:1\le j\le4\}\cup\{T_{2k+1,4i+j}:2\le j\le 5\}
\]
are translates of the octiamond $8.1$, pairwise disjoint; they cover all of $\mathcal{B}_k$ except the triamond $\{T_{2k,0},T_{2k+1,0},T_{2k+1,1}\}$ and the single cell $T_{2k+1,4k+2}$. So $\mathcal{B}_k$ is partitioned into $k+2$ constructible pieces. If $n=2m$, summing over the bands gives $\sum_{k<m}(k+2)=m(m+3)/2=n(n+6)/8$. If $n=2m+1$ is odd, the bands cover $\cT_{n-1}$ and the last row, a path of $2n-1=4m+1$ cells, is cut into $m$ bars of $4$ cells and a single cell, which adds $m+1=(2n+2)/4$ pieces, for a total of $\frac{(n-1)(n+5)}{8}+\frac{2n+2}{4}=\frac{n^2+8n-1}{8}$.
\end{proof}

With Proposition~\ref{prop:tri-lower}, $(n^2+n)/8\le\at(\cT_n)\le(n^2+8n)/8$, so $\at(\cT_n)\sim n^2/8$: the density $8=2^3$ is asymptotically attained, and only the boundary costs. The constructions of this section keep horizontal bands in the whole board; the two slanted sides then cost a deficit proportional to $n$. They remain the best ones for some small boards. For large $n$ they are superseded by the three sectors of Section~\ref{subsec:tri-sectors}, where the boundary costs a constant. In the band construction, each band contains a triamond (deficit $2$) and a single cell (deficit $3$): the total deficit is $5n/2$ for even $n$, all of it along the two slanted sides.

\begin{figure}[H]
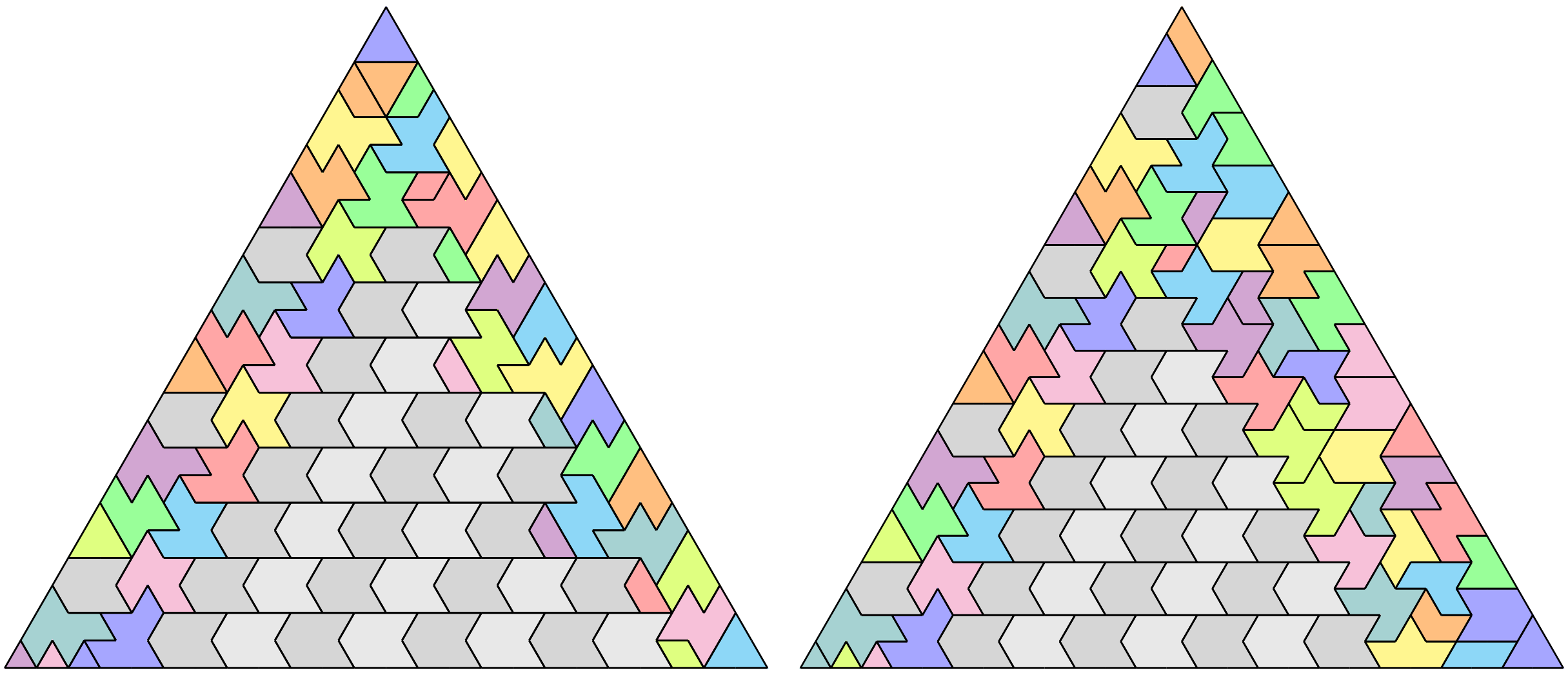

\centering
\resizebox{0.49\textwidth}{!}{%
%
}
\caption{The partitions of $\cT_{24}$ ($86$ pieces, left) and $\cT_{25}$ ($92$ pieces, right) given by the construction of Theorem~\ref{thm:tri-patterns}. The lattice pieces $R_{r,a}$ (copies of $8.1$) are in grey; the coloured pieces form the left pattern (period $6$), the right pattern (period $6$ for even $n$, $8$ for odd $n$) and the patches near the corners.}
\label{fig:tri-patterns}
\end{figure}

\paragraph{Edge patterns.} The core of the grid is tiled by the lattice of translates
\[
R_{r,a}=\{T_{r,a+j}:0\le j\le 3\}\cup\{T_{r+1,a+j}:1\le j\le4\},\qquad r\equiv n \pmod 2,\ a\equiv0\pmod4,
\]
of the octiamond $8.1$. Along each slanted side, the ends of the bands are replaced by a periodic \emph{pattern}, found by constraint programming (Figure~\ref{fig:tri-patterns}):
\begin{itemize}
\item along the left side, a pattern of $6$ pieces with period $6$ rows (an upward triangle, a heptiamond $7.1$, two copies of $8.2$ and two of $8.4$), of total deficit $1$;
\item along the right side, for even $n$, a pattern of $7$ pieces with period $6$ rows (two triamonds, two copies of $6.4$, one each of $7.1$, $8.3$ and $8.4$), of total deficit $6$;
\item along the right side, for odd $n$, a pattern of $14$ pieces with period $8$ rows, of total deficit $8$.
\end{itemize}

\begin{theorem}\label{thm:tri-patterns}
For every $n\ge1$, \stH\ for the construction and the recursion (the $33$ initial counts of Table~\ref{tab:tri-kn} were checked by program, and the constant follows from them by hand),
\[
\at(\cT_n)\le\frac{n^2}{8}+\frac{5n}{12}+\frac{13}{3}.
\]
\end{theorem}

\begin{proof}
Place the left patterns along the left side, then the right patterns along the right side, then the pieces $R_{r,a}$, keeping at each step only the pieces contained in $\cT_n$ and disjoint from those already placed. The patterns fit exactly into the lattice, so the only remaining cells lie near the three corners, in a number bounded independently of $n$; they are partitioned into a minimum number of constructible pieces. The lattice pieces have deficit $0$, the left side costs $1$ every $6$ rows and the right side $6$ every $6$ rows (or $8$ every $8$), so the total deficit is $n/6+n+O(1)$, and Lemma~\ref{lem:tri-deficit} gives
\[
\frac{n(n+1)}{8}+\frac{7n}{24}+O(1)=\frac{n^2}{8}+\frac{5n}{12}+O(1)
\]
pieces. The construction is periodic with period $24$ in $n$: adding $24$ rows adds a deficit of $4+24=28$, so the number $k(n)$ of pieces satisfies $k(n+24)=k(n)+\frac14(U_{n+24}-U_n+28)=k(n)+6n+82$ for $n\ge10$, and $k(n)-n^2/8-5n/12$ depends only on $n\bmod 24$. Hence it suffices to know $k(n)$ for $1\le n\le 33$; these values are given in Table~\ref{tab:tri-kn}, together with the excess $k(n)-n^2/8-5n/12$. The largest excess is $13/3$, attained for $n\equiv4\pmod 6$, $n\ge10$; since the excess is periodic with period $24$ from $n=10$ on, this proves the bound for every $n$. A program built the partition for every $n\le200$, checked that it is a partition of $\cT_n$ into constructible pieces, and checked the recursion and the table.
\end{proof}

\begin{table}[H]
\centering\small
\begin{tabular}{r*{11}{c}}
\toprule
$n$ & 1&2&3&4&5&6&7&8&9&10&11\\
$k(n)$ & 1&1&3&5&6&10&11&13&15&21&23\\
excess & $\frac{11}{24}$&$-\frac13$&$\frac58$&$\frac43$&$\frac{19}{24}$&$3$&$\frac{47}{24}$&$\frac53$&$\frac98$&$\frac{13}3$&$\frac{79}{24}$\\
\midrule
$n$ & 12&13&14&15&16&17&18&19&20&21&22\\
$k(n)$ & 27&30&33&37&43&46&52&57&61&66&74\\
excess & $4$&$\frac{83}{24}$&$\frac83$&$\frac{21}8$&$\frac{13}3$&$\frac{67}{24}$&$4$&$\frac{95}{24}$&$\frac83$&$\frac{17}8$&$\frac{13}3$\\
\midrule
$n$ & 23&24&25&26&27&28&29&30&31&32&33\\
$k(n)$ & 79&86&92&98&105&114&120&129&137&144&152\\
excess & $\frac{79}{24}$&$4$&$\frac{83}{24}$&$\frac83$&$\frac{21}8$&$\frac{13}3$&$\frac{67}{24}$&$4$&$\frac{95}{24}$&$\frac83$&$\frac{17}8$\\
\bottomrule
\end{tabular}
\caption{Number $k(n)$ of pieces of the edge-pattern construction and excess $k(n)-n^2/8-5n/12$, for $1\le n\le33$. For $n\ge10$, $k(n+24)=k(n)+6n+82$ and the excess has period $24$.}
\label{tab:tri-kn}
\end{table}

The new bound beats the band construction for $n=9$, $n=11$ and every $n\ge13$; for $n=24$ it uses $86$ pieces, against $90$ for the bands, whereas the value is $78$ or $79$ (Table~\ref{tab:tri-summary}). It is superseded by Theorem~\ref{thm:tri-phases} below; we keep it because its patterns are fixed and simpler to describe, and because the comparison shows where the gain comes from (the right side).

\begin{remark}[Chirality]
In this construction the right side costs six times as much as the left side. This comes from the lattice pieces, which are not symmetric with respect to a vertical axis. One may tile the right half with the mirror lattice, so as to use the cheap pattern on both sides, but the two lattices must then be joined along a \emph{seam}; our experiments indicate that the seam costs more than it saves. For this lattice, no pattern of deficit $0$ exists on either side among patterns of period at most $12$.
\end{remark}

\paragraph{Strip-dependent phases.} The lattice $R_{r,a}$ is a union of horizontal \emph{strips} (rows $r$ and $r+1$, $r\equiv n\pmod 2$), each tiled by the translates of $8.1$ by $4$ cells; nothing forces two strips to have the same phase. Give the $j$-th strip its own phase $\varphi_j\in\mathbb{Z}/4$ (its pieces are the $R_{r,a}$ with $a\equiv\varphi_j\pmod 4$). Reading the right side in a mirror, a strip of phase $\varphi$ whose upper row is $r$ becomes a strip of phase $2r-3-\varphi\pmod 4$ along a left side; so the phases seen by the two sides are linked, strip by strip. For every sequence of phases of period $P\le10$ rows (and about half of the sequences of period $12$), we computed by CP-SAT, with proof of optimality, the least deficit of a side pattern in a transition zone of $12$ columns. One side alone can cost as little as $1$ every $6$ rows, but the two sides together never cost less than $1$ every $2$ rows. This value is attained with period $8$: phases $(0,0,1,1)$ for even $n$ and $(0,1,2,3)$ for odd $n$, with a deficit of $2$ every $8$ rows on \emph{each} side (Figure~\ref{fig:tri-phases}). The chirality of the previous construction disappears: the right side now costs as much as the left one.

\begin{theorem}\label{thm:tri-phases}
\stH\ (partitions checked by program for $n\le207$, and periodic extension). For every $n\ge7$,
\[
\at(\cT_n)\le\left\lceil\frac{n^2+2n+10}{8}\right\rceil.
\]
In particular $\at(\cT_n)\le n(n+2)/8+17/8$ for every $n\ge1$.
\end{theorem}

\begin{proof}
Lay the side patterns of period $8$ along both slanted sides, fill the strips with copies of $8.1$ of the prescribed phases, and partition the few remaining cells near the corners optimally. Then re-optimise exactly, by CP-SAT, all the pieces that meet the three corner zones (the cells at distance less than $10$ rows from a corner), keeping the other pieces. The side patterns contribute a deficit $n/2+O(1)$, so by Lemma~\ref{lem:tri-deficit} the number of pieces is $n(n+1)/8+n/8+O(1)=n(n+2)/8+O(1)$.

For $n\le39$ each partition was computed directly (for $n\le10$ the optimal partitions of Table~\ref{tab:tri-values} are used; for $n=14$, $17$, $23$, partitions into $30$, $42$ and $74$ pieces were obtained by a scan of the board cell by cell that keeps only the most promising states). For each residue class modulo $8$ we fixed a base value $n_0\in\{26,29,30,40,41,43,44,47\}$; for $n=n_0+8t$ the partition of $\cT_n$ is the periodic construction in which the three corner zones are replaced by the corner zones of the partition of $\cT_{n_0}$, translated. Adding $8$ rows adds $2n+10$ pieces, which is exactly the increase of $\lceil (n^2+2n+10)/8\rceil$ since $(n+8)^2+2(n+8)-n^2-2n=16n+80$. A program built the partition for every $n\le207$ and checked that it is a partition of $\cT_n$ into constructible pieces with the announced number of pieces. Since the corner zones and the periodic parts do not change with $t$, the same holds for every $n$. For $n\le6$ the exact values of Table~\ref{tab:tri-values} satisfy the last inequality.
\end{proof}

\input{figures/fig_tri_phases}

For $n=24$ this gives $80$ pieces, against $86$ for Theorem~\ref{thm:tri-patterns}; the gap grows like $n/6$. The formula is exact for $n=5$, $7\le n\le14$ (Table~\ref{tab:tri-values}).

\begin{remark}[A conjecture that turned out to be false]\label{rem:tri-false}
In an earlier version of this text we conjectured that the bound of Theorem~\ref{thm:tri-phases} is the exact value for every $n\ge7$. Ethan Mitchell disproved this with a partition of $\cT_{15}$ into $33$ stacks, where the formula gives $34$~\cite{mitchell2026triangle}. In fact the linear term $n/4$ is wrong: we show in Section~\ref{subsec:tri-sectors} that $\at(\cT_n)=n(n+1)/8+O(1)$, so that the term $n/8$ of the lower bound is the right one. This last fact was obtained independently by E.~Mitchell (personal communication). Our error was to believe that the bands had to keep one direction in the whole board. We expected that joining bands of two directions along a seam would cost more than the sides; the seams described below cost nothing.
\end{remark}

\begin{remark}[Data on side patterns and seams]\label{rem:tri-side-data}
We record the computations behind the constructions with horizontal bands. All values are optimal (CP-SAT, transition zone of $12$ columns), and are deficits per period of $P$ rows.
\begin{itemize}[leftmargin=*]
\item \emph{Rigid lattice} (all strips of the same phase $\varphi$), left side: for $P=6$, deficit $1$, $3$, $6$, $8$ for $\varphi=0,2,1,3$; for $P=8$, deficit $8$ for $\varphi=1,3$; for $P=12$, at most $12$ for $\varphi=1,3$. The right side sees phase $\varphi$ as $1-\varphi$ (or $3-\varphi$, according to the parity of the rows), which is why Theorem~\ref{thm:tri-patterns} pays $1$ on the left and $6$ on the right.
\item \emph{Free phases}, one side alone: the least deficit is $1,2,1,2,2,2$ for $P=2,4,6,8,10,12$ (that is, $1/6$ per row at best, for $P=6$ and $P=12$).
\item \emph{Free phases}, both sides with linked phases: the least total is $3,6,5,4,5$ for $P=2,4,6,8,10$, that is $1.5$, $1.5$, $0.83$, $0.5$ and $0.5$ per row; among the sequences of period $12$ examined (about half of them), none goes below $0.5$.
\item \emph{Seams} between the lattice and its mirror image, periodic of period $P$ rows with a shift of $s$ columns: for $(P,s)\in\{(2,0),(2,4),(4,0),(4,4),(4,8)\}$, the least cost is $0.375$ piece per row (and $0.625$ for $P=2$ with the other relative phase). A mirror-symmetric construction would save $1/4-1/24\approx0.21$ piece per row on the right side of Theorem~\ref{thm:tri-patterns}, less than the cost of the seam.
\item \emph{Other routes.} Without the exact re-optimisation of the corners, the periodic construction of Theorem~\ref{thm:tri-phases} gives $k(n)\le n(n+2)/8+33/8$, with an excess periodic of period $16$ in $n$. A direct CP-SAT search on $\cT_n$ with horizontal strips imposed at distance at least $10$ from the slanted sides, and free pieces near them, found $23$, $39$ and $59$ pieces for $n=12,16,20$ in two minutes, against $23$, $38$ and $57$ for the construction.
\end{itemize}
\end{remark}

\section{Three sectors: the boundary costs a constant}\label{subsec:tri-sectors}

\begin{figure}[p]
\centering
\includegraphics[width=\textwidth]{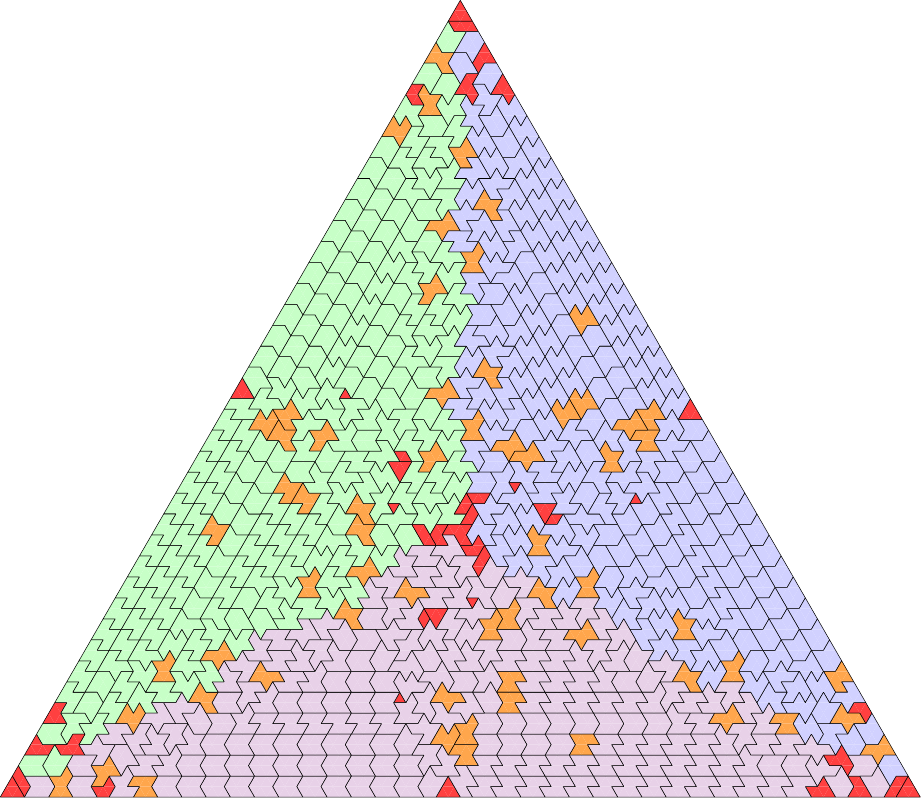}
\caption{The structure of the three sectors on $\cT_{76}$: one colour for each direction of bands; orange: stacks of $7$ cells; red: stacks of positive deficit, all of them near the corners, the middles of the sides and the centre. This partition shows the structure; it is not optimal ($752$ stacks).}
\label{fig:tri-76}
\end{figure}

A side costs nothing if the bands near it are parallel to it. The construction of this section uses, in each of three sectors, the bands parallel to the nearest side (Figure~\ref{fig:tri-76}). Everything then depends on the junctions.

\begin{theorem}\label{thm:tri-ring}
For every $n\ge1$, $\displaystyle\at(\cT_n)\le\frac{n(n+1)}8+44$. \stH\ (base partitions checked by program, and periodic extension by hand.)
\end{theorem}

\begin{proof}
\emph{Junctions.} Two junctions are needed, both made only of stacks of deficit $0$:
\begin{itemize}
\item along each bisector of the triangle, between two directions of bands;
\item at the middle of each side, where the phase of the bands changes. This second junction is necessary in our constructions, because the phases accepted by the two ends of a side are incompatible.
\end{itemize}
Both exist for $n$ even and for $n$ odd. The first one is repeated identically every $8$ rows counted from the side; so is the second one, with a regular shift that keeps it at the middle of the side.

\emph{The rule.} The depth of a cell is counted from the nearest side. In a sector, the \emph{block} $m$ is made of the rows of depth $8m$ to $8m+7$. It contains, from one end to the other: the bisector junction, translated by $8m$ rows; four bands of two rows, each repeating the same stack every two steps; the middle junction, at the middle of the side; four bands with the other phase; the junction of the other bisector.

\emph{Recursion.} The length of the block $m$ of $\cT_n$ depends only on $n-24m$. So the block $m+1$ of $\cT_{n+24}$ is a translate of the block $m$ of $\cT_n$, and the block $0$ of $\cT_{n+24}$ is the block $0$ of $\cT_n$, whose bands are lengthened on each side of the middle by a whole number of periods. In other words, one goes from $\cT_n$ to $\cT_{n+24}$ by adding $8$ rows along each side, in a ring that contains only stacks of deficit $0$. The number $k(n)$ of stacks satisfies
\[
k(n+24)=k(n)+\frac{U_{n+24}-U_n}4=k(n)+6n+75 .
\]

\emph{Base cases.} The rule leaves holes near the three corners, at the middle of the three sides and at the centre. They are filled once for each $n$ from $72$ to $95$, and these fillings are then translated without change. A program built and checked the partitions for $n$, $n+24$ and $n+48$ in the $24$ cases: a new block appears twice in them, and the recursion applies afterwards. The total deficit is at most $175$, so $k(n)\le U_n/4+175/4=n(n+1)/8+43.75$. For $7\le n<72$, Theorem~\ref{thm:tri-phases} gives $\at(\cT_n)\le n(n+1)/8+(n+17)/8\le n(n+1)/8+11$, and $\at(\cT_n)\le7$ for $n\le6$.
\end{proof}

A separate program, which replays every stack move by move, accepted for instance the partition of $\cT_{292}$ into $10\,718$ stacks, against $10\,733$ for Theorem~\ref{thm:tri-phases}.

For large $n$, better fillings of the corners, of the middles of the sides and of the centre bring the constant very close to the lower bounds.

\begin{theorem}\label{thm:tri-36}
For every $n\ge147$, $\displaystyle\at(\cT_n)\le\left\lceil\frac{n^2+n+36}8\right\rceil$. \stH\ ($24$ base partitions checked by program, and periodic extension by hand.)
\end{theorem}

\begin{figure}[p]
\centering
\includegraphics[width=\textwidth]{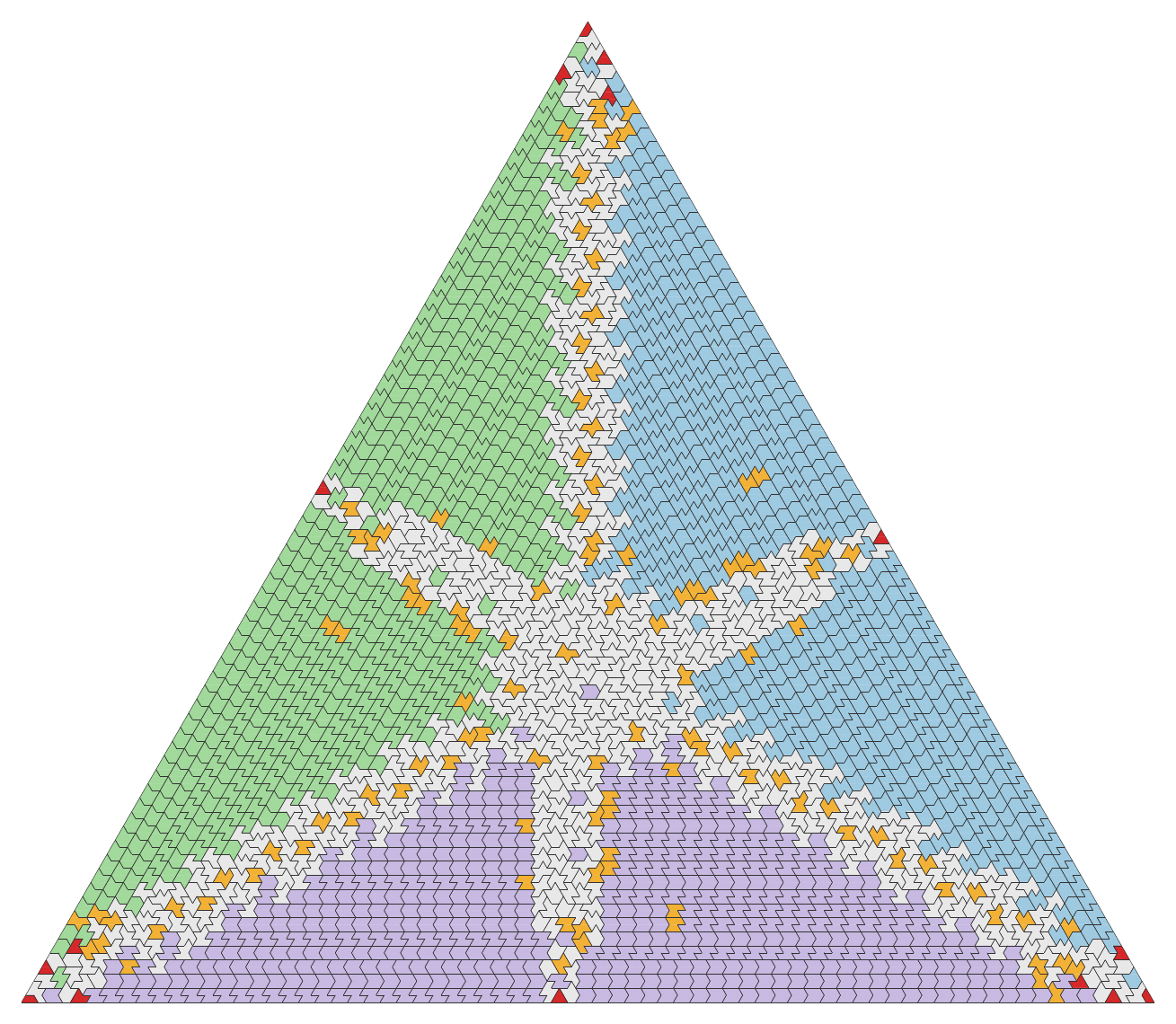}
\caption{$\cT_{139}$ in $2\,437$ stacks, of total deficit $18$. The border is invariant under the rotation of order $3$. One colour for each direction of bands; grey: junctions and centre; orange: stacks of $7$ cells; red: the stacks of positive deficit, all of them at the tips and at the middles of the sides.}
\label{fig:tri-139}
\end{figure}

\begin{proof}
We keep the three sectors and the junctions of Theorem~\ref{thm:tri-ring}, and change the fillings.

\emph{A border of deficit $18$.} There is one for $n$ even and one for $n$ odd, both invariant under the rotation of order $3$, so that two pieces describe them:
\begin{itemize}
\item a \emph{tip} of deficit $5$, whose stacks of positive deficit all meet the first eleven rows, and which joins the periodic structure exactly;
\item a \emph{foot} of deficit $1$, at the middle of the side, which joins the periodic middle junction after $14$ rows.
\end{itemize}
Each is repeated three times. The deficit of the border is $3\times5+3\times1=18$, and the rest of the periodic structure has deficit $0$ (Figure~\ref{fig:tri-139}).

\emph{A border of deficit $19$.} For some residues of $n$ we use another border: three tips of deficit $5$ and three feet of deficits $1$, $1$ and $2$. Its periodic pattern is shifted with respect to the previous one.

\emph{The centre.} There remains a hole around the centre, whose shape depends only on $n$ modulo $24$ and on the border. By Lemma~\ref{lem:tri-deficit} the total deficit $d$ satisfies $d\equiv-U_n\pmod4$, so the deficit of the centre is known modulo $4$. In each of the $24$ cases there is a filling with the least deficit allowed by this congruence:
\begin{center}
\begin{tabular}{lcccc}
\toprule
$n$ modulo $8$ & $3,4$ & $1,6$ & $0,7$ & $2,5$\\
\midrule
deficit of the border & $18$ & $19$ & $19$ & $19$\\
deficit of the centre & $0$ & $0$ & $1$ & $2$\\
total deficit $d$ & $18$ & $19$ & $20$ & $21$\\
\bottomrule
\end{tabular}
\end{center}
In the four cases $d$ is the least integer $\ge18$ congruent to $-U_n$ modulo $4$, hence $(U_n+d)/4=\lceil(U_n+18)/4\rceil=\lceil(n^2+n+36)/8\rceil$.

\emph{Recursion.} It is that of Theorem~\ref{thm:tri-ring}: one goes from $\cT_n$ to $\cT_{n+24}$ by adding a ring of deficit $0$. The tips and the feet do not move with respect to the sides, the centre is translated by $8$ rows, and the bands are lengthened by a whole number of periods. The number of stacks increases by $6n+75$, exactly as $\lceil(n^2+n+36)/8\rceil$ does. The $24$ base partitions are those of $\cT_{147},\dots,\cT_{170}$; they were checked cell by cell, and so were those obtained for $n+24$ and $n+48$, so that a new block of the ring appears twice, and the recursion applies afterwards. A second program, written separately, applies the recursion literally to a partition: in each band of two rows, on each side of the middle, it cuts the band between two consecutive translates of the same stack and inserts six more copies; it duplicates a ring of $8$ rows; and it checks the result. It was run for three steps in the $24$ classes, starting from $\cT_n$ with $147\le n\le170$, except in the classes of $150$, $152$, $154$ and $158$, where the ring is complete only from the next partition, that of $\cT_{n+24}$, on.
\end{proof}

The bound of Theorem~\ref{thm:tri-36} also holds for the smaller values of $n$, down to $n=16$, by explicit partitions.

\begin{proposition}\label{prop:tri-mid}
For every $n$ with $16\le n\le146$, one has $\at(\cT_n)\le\lceil(n^2+n+36)/8\rceil$. \stH\ (Partitions given in the data and checked by program.)
\end{proposition}

\section{A better lower bound: tips and sides}\label{subsec:tri-28}

The hand proof of Section~\ref{subsec:tri-tips} gives a total deficit of at least $9$. Finite computations raise it to $14$.

\begin{lemma}[Eleven rows]\label{lem:tri-eleven}
Let $n\ge18$. The stacks that meet the first eleven rows of a tip have total deficit at least $4$. \stX
\end{lemma}

This is an exhaustive scan, cell by cell, which keeps at most $2\,714$ configurations; two programs written separately agree. Ten rows are not enough. For $n\ge23$ no stack of positive deficit meets the first eleven rows of two tips, so the total deficit is at least $12$, as in the proof of Theorem~\ref{thm:tri-hand}. This gives a first bound.

\begin{corollary}\label{cor:tri-24}
For every $n\ge23$, $\at(\cT_n)\ge\lceil(n^2+n+24)/8\rceil$. \stX
\end{corollary}

This bound was also obtained by E.~Mitchell (personal communication).

\begin{corollary}\label{cor:tri-18-22}
For $18\le n\le22$, the total deficit of a partition of $\cT_n$ is at least $11$. In particular $\at(\cT_{18})\ge46$, $\at(\cT_{19})\ge51$, $\at(\cT_{20})\ge56$ and $\at(\cT_{21})\ge61$. \stX
\end{corollary}

\begin{proof}
For these values of $n$, no stack of positive deficit meets the first five rows of a tip and the first eleven rows of another one, and none meets the first eleven rows of the three tips. By Lemma~\ref{lem:tri-five}, the stacks that meet the first five rows of the tips have total deficit at least $9$. Suppose that the total deficit is at most $10$. Then at least two tips have deficit exactly $3$ on their first five rows. If a third one has deficit $4$, nothing remains; if not, there remains at most one stack, of deficit $1$, and it meets the first eleven rows of at most two tips. In both cases, the stacks that meet the first eleven rows of some tip have total deficit $3$, which contradicts Lemma~\ref{lem:tri-eleven}. So the total deficit is at least $11$; it is congruent to $-U_n$ modulo $4$ (Lemma~\ref{lem:tri-deficit}), hence at least $13$, $14$, $14$ and $13$ for $n=18$, $19$, $20$ and $21$.
\end{proof}

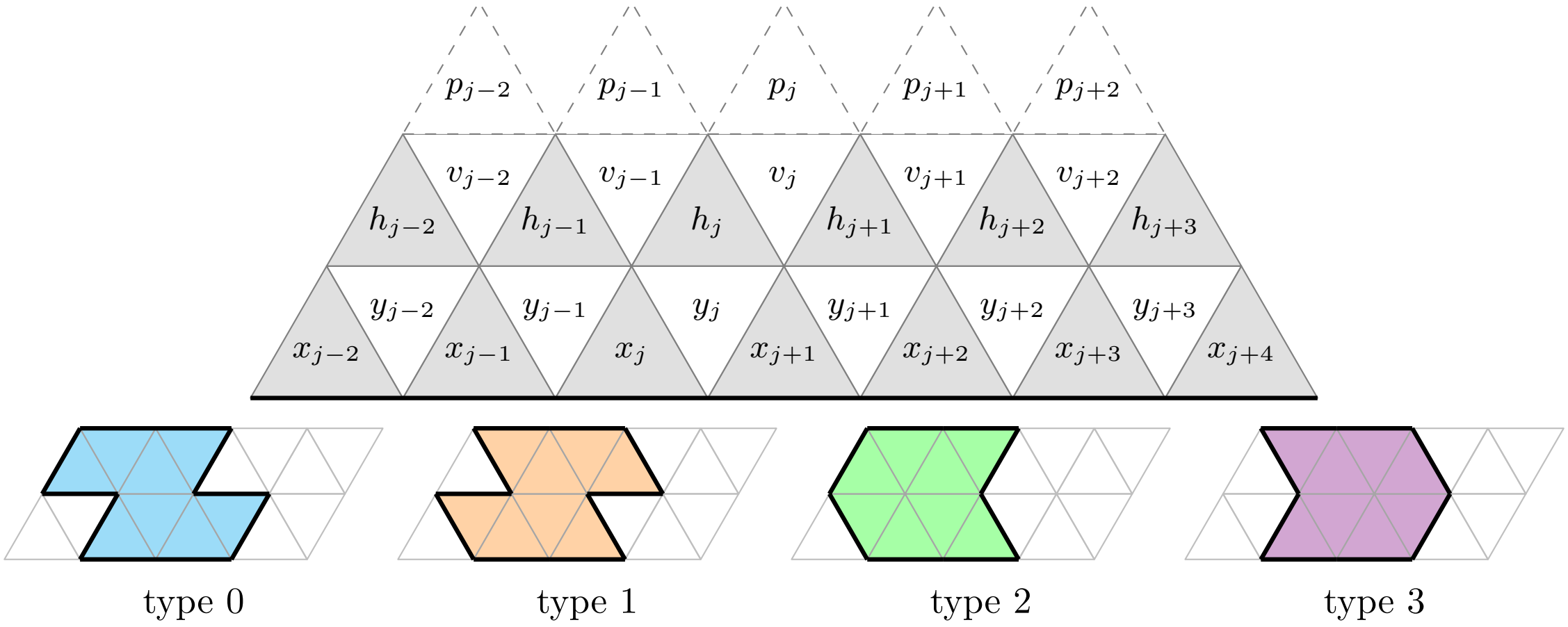
\begin{figure}[H]
\centering
\begin{tikzpicture}[x=1.45cm,y=1.45cm,line join=round,every node/.style={font=\footnotesize,inner sep=0pt}]
\draw[gray,fill=black!12] (0.000,0.000)--(1.000,0.000)--(0.500,0.866)--cycle;
\node at (0.500,0.289) {$x_{j-2}$};
\draw[gray,fill=black!12] (1.000,0.000)--(2.000,0.000)--(1.500,0.866)--cycle;
\node at (1.500,0.289) {$x_{j-1}$};
\draw[gray,fill=black!12] (2.000,0.000)--(3.000,0.000)--(2.500,0.866)--cycle;
\node at (2.500,0.289) {$x_{j}$};
\draw[gray,fill=black!12] (3.000,0.000)--(4.000,0.000)--(3.500,0.866)--cycle;
\node at (3.500,0.289) {$x_{j+1}$};
\draw[gray,fill=black!12] (4.000,0.000)--(5.000,0.000)--(4.500,0.866)--cycle;
\node at (4.500,0.289) {$x_{j+2}$};
\draw[gray,fill=black!12] (5.000,0.000)--(6.000,0.000)--(5.500,0.866)--cycle;
\node at (5.500,0.289) {$x_{j+3}$};
\draw[gray,fill=black!12] (6.000,0.000)--(7.000,0.000)--(6.500,0.866)--cycle;
\node at (6.500,0.289) {$x_{j+4}$};
\draw[gray,fill=white] (0.500,0.866)--(1.500,0.866)--(1.000,0.000)--cycle;
\node at (1.000,0.577) {$y_{j-2}$};
\draw[gray,fill=white] (1.500,0.866)--(2.500,0.866)--(2.000,0.000)--cycle;
\node at (2.000,0.577) {$y_{j-1}$};
\draw[gray,fill=white] (2.500,0.866)--(3.500,0.866)--(3.000,0.000)--cycle;
\node at (3.000,0.577) {$y_{j}$};
\draw[gray,fill=white] (3.500,0.866)--(4.500,0.866)--(4.000,0.000)--cycle;
\node at (4.000,0.577) {$y_{j+1}$};
\draw[gray,fill=white] (4.500,0.866)--(5.500,0.866)--(5.000,0.000)--cycle;
\node at (5.000,0.577) {$y_{j+2}$};
\draw[gray,fill=white] (5.500,0.866)--(6.500,0.866)--(6.000,0.000)--cycle;
\node at (6.000,0.577) {$y_{j+3}$};
\draw[gray,fill=black!12] (0.500,0.866)--(1.500,0.866)--(1.000,1.732)--cycle;
\node at (1.000,1.155) {$h_{j-2}$};
\draw[gray,fill=black!12] (1.500,0.866)--(2.500,0.866)--(2.000,1.732)--cycle;
\node at (2.000,1.155) {$h_{j-1}$};
\draw[gray,fill=black!12] (2.500,0.866)--(3.500,0.866)--(3.000,1.732)--cycle;
\node at (3.000,1.155) {$h_{j}$};
\draw[gray,fill=black!12] (3.500,0.866)--(4.500,0.866)--(4.000,1.732)--cycle;
\node at (4.000,1.155) {$h_{j+1}$};
\draw[gray,fill=black!12] (4.500,0.866)--(5.500,0.866)--(5.000,1.732)--cycle;
\node at (5.000,1.155) {$h_{j+2}$};
\draw[gray,fill=black!12] (5.500,0.866)--(6.500,0.866)--(6.000,1.732)--cycle;
\node at (6.000,1.155) {$h_{j+3}$};
\draw[gray,fill=white] (1.000,1.732)--(2.000,1.732)--(1.500,0.866)--cycle;
\node at (1.500,1.443) {$v_{j-2}$};
\draw[gray,fill=white] (2.000,1.732)--(3.000,1.732)--(2.500,0.866)--cycle;
\node at (2.500,1.443) {$v_{j-1}$};
\draw[gray,fill=white] (3.000,1.732)--(4.000,1.732)--(3.500,0.866)--cycle;
\node at (3.500,1.443) {$v_{j}$};
\draw[gray,fill=white] (4.000,1.732)--(5.000,1.732)--(4.500,0.866)--cycle;
\node at (4.500,1.443) {$v_{j+1}$};
\draw[gray,fill=white] (5.000,1.732)--(6.000,1.732)--(5.500,0.866)--cycle;
\node at (5.500,1.443) {$v_{j+2}$};
\draw[gray,dashed,fill=white] (1.000,1.732)--(2.000,1.732)--(1.500,2.598)--cycle;
\node at (1.500,2.021) {$p_{j-2}$};
\draw[gray,dashed,fill=white] (2.000,1.732)--(3.000,1.732)--(2.500,2.598)--cycle;
\node at (2.500,2.021) {$p_{j-1}$};
\draw[gray,dashed,fill=white] (3.000,1.732)--(4.000,1.732)--(3.500,2.598)--cycle;
\node at (3.500,2.021) {$p_{j}$};
\draw[gray,dashed,fill=white] (4.000,1.732)--(5.000,1.732)--(4.500,2.598)--cycle;
\node at (4.500,2.021) {$p_{j+1}$};
\draw[gray,dashed,fill=white] (5.000,1.732)--(6.000,1.732)--(5.500,2.598)--cycle;
\node at (5.500,2.021) {$p_{j+2}$};
\draw[very thick] (0,0)--(7,0);
\end{tikzpicture}

\medskip
\begin{tikzpicture}[scale=0.72,line join=round]
\draw[gray!50] (6.000,0.000) -- (7.000,0.000) -- (6.500,0.866) -- cycle;
\draw[gray!50] (7.000,0.000) -- (6.500,0.866) -- (7.500,0.866) -- cycle;
\draw[gray!50] (6.500,0.866) -- (7.500,0.866) -- (7.000,1.732) -- cycle;
\draw[gray!50] (7.500,0.866) -- (7.000,1.732) -- (8.000,1.732) -- cycle;
\draw[gray!50] (7.000,0.000) -- (8.000,0.000) -- (7.500,0.866) -- cycle;
\draw[gray!50] (8.000,0.000) -- (7.500,0.866) -- (8.500,0.866) -- cycle;
\draw[gray!50] (7.500,0.866) -- (8.500,0.866) -- (8.000,1.732) -- cycle;
\draw[gray!50] (8.500,0.866) -- (8.000,1.732) -- (9.000,1.732) -- cycle;
\draw[gray!50] (8.000,0.000) -- (9.000,0.000) -- (8.500,0.866) -- cycle;
\draw[gray!50] (9.000,0.000) -- (8.500,0.866) -- (9.500,0.866) -- cycle;
\draw[gray!50] (8.500,0.866) -- (9.500,0.866) -- (9.000,1.732) -- cycle;
\draw[gray!50] (9.500,0.866) -- (9.000,1.732) -- (10.000,1.732) -- cycle;
\draw[gray!50] (9.000,0.000) -- (10.000,0.000) -- (9.500,0.866) -- cycle;
\draw[gray!50] (10.000,0.000) -- (9.500,0.866) -- (10.500,0.866) -- cycle;
\draw[gray!50] (9.500,0.866) -- (10.500,0.866) -- (10.000,1.732) -- cycle;
\draw[gray!50] (10.500,0.866) -- (10.000,1.732) -- (11.000,1.732) -- cycle;
\draw[gray!70,fill=cyan!35] (7.000,0.000) -- (8.000,0.000) -- (7.500,0.866) -- cycle;
\draw[gray!70,fill=cyan!35] (8.000,0.000) -- (7.500,0.866) -- (8.500,0.866) -- cycle;
\draw[gray!70,fill=cyan!35] (8.000,0.000) -- (9.000,0.000) -- (8.500,0.866) -- cycle;
\draw[gray!70,fill=cyan!35] (9.000,0.000) -- (8.500,0.866) -- (9.500,0.866) -- cycle;
\draw[gray!70,fill=cyan!35] (6.500,0.866) -- (7.500,0.866) -- (7.000,1.732) -- cycle;
\draw[gray!70,fill=cyan!35] (7.500,0.866) -- (7.000,1.732) -- (8.000,1.732) -- cycle;
\draw[gray!70,fill=cyan!35] (7.500,0.866) -- (8.500,0.866) -- (8.000,1.732) -- cycle;
\draw[gray!70,fill=cyan!35] (8.500,0.866) -- (8.000,1.732) -- (9.000,1.732) -- cycle;
\draw[very thick] (7.000,0.000)--(8.000,0.000);
\draw[very thick] (7.000,0.000)--(7.500,0.866);
\draw[very thick] (8.000,0.000)--(9.000,0.000);
\draw[very thick] (9.500,0.866)--(8.500,0.866);
\draw[very thick] (9.500,0.866)--(9.000,0.000);
\draw[very thick] (6.500,0.866)--(7.500,0.866);
\draw[very thick] (6.500,0.866)--(7.000,1.732);
\draw[very thick] (8.000,1.732)--(7.000,1.732);
\draw[very thick] (8.000,1.732)--(9.000,1.732);
\draw[very thick] (9.000,1.732)--(8.500,0.866);
\node[font=\small] at (8.500,-0.6) {type $0$};
\draw[gray!50] (11.200,0.000) -- (12.200,0.000) -- (11.700,0.866) -- cycle;
\draw[gray!50] (12.200,0.000) -- (11.700,0.866) -- (12.700,0.866) -- cycle;
\draw[gray!50] (11.700,0.866) -- (12.700,0.866) -- (12.200,1.732) -- cycle;
\draw[gray!50] (12.700,0.866) -- (12.200,1.732) -- (13.200,1.732) -- cycle;
\draw[gray!50] (12.200,0.000) -- (13.200,0.000) -- (12.700,0.866) -- cycle;
\draw[gray!50] (13.200,0.000) -- (12.700,0.866) -- (13.700,0.866) -- cycle;
\draw[gray!50] (12.700,0.866) -- (13.700,0.866) -- (13.200,1.732) -- cycle;
\draw[gray!50] (13.700,0.866) -- (13.200,1.732) -- (14.200,1.732) -- cycle;
\draw[gray!50] (13.200,0.000) -- (14.200,0.000) -- (13.700,0.866) -- cycle;
\draw[gray!50] (14.200,0.000) -- (13.700,0.866) -- (14.700,0.866) -- cycle;
\draw[gray!50] (13.700,0.866) -- (14.700,0.866) -- (14.200,1.732) -- cycle;
\draw[gray!50] (14.700,0.866) -- (14.200,1.732) -- (15.200,1.732) -- cycle;
\draw[gray!50] (14.200,0.000) -- (15.200,0.000) -- (14.700,0.866) -- cycle;
\draw[gray!50] (15.200,0.000) -- (14.700,0.866) -- (15.700,0.866) -- cycle;
\draw[gray!50] (14.700,0.866) -- (15.700,0.866) -- (15.200,1.732) -- cycle;
\draw[gray!50] (15.700,0.866) -- (15.200,1.732) -- (16.200,1.732) -- cycle;
\draw[gray!70,fill=orange!35] (12.200,0.000) -- (11.700,0.866) -- (12.700,0.866) -- cycle;
\draw[gray!70,fill=orange!35] (12.200,0.000) -- (13.200,0.000) -- (12.700,0.866) -- cycle;
\draw[gray!70,fill=orange!35] (13.200,0.000) -- (12.700,0.866) -- (13.700,0.866) -- cycle;
\draw[gray!70,fill=orange!35] (13.200,0.000) -- (14.200,0.000) -- (13.700,0.866) -- cycle;
\draw[gray!70,fill=orange!35] (12.700,0.866) -- (12.200,1.732) -- (13.200,1.732) -- cycle;
\draw[gray!70,fill=orange!35] (12.700,0.866) -- (13.700,0.866) -- (13.200,1.732) -- cycle;
\draw[gray!70,fill=orange!35] (13.700,0.866) -- (13.200,1.732) -- (14.200,1.732) -- cycle;
\draw[gray!70,fill=orange!35] (13.700,0.866) -- (14.700,0.866) -- (14.200,1.732) -- cycle;
\draw[very thick] (12.200,0.000)--(11.700,0.866);
\draw[very thick] (11.700,0.866)--(12.700,0.866);
\draw[very thick] (12.200,0.000)--(13.200,0.000);
\draw[very thick] (13.200,0.000)--(14.200,0.000);
\draw[very thick] (13.700,0.866)--(14.200,0.000);
\draw[very thick] (12.700,0.866)--(12.200,1.732);
\draw[very thick] (13.200,1.732)--(12.200,1.732);
\draw[very thick] (13.200,1.732)--(14.200,1.732);
\draw[very thick] (14.700,0.866)--(13.700,0.866);
\draw[very thick] (14.700,0.866)--(14.200,1.732);
\node[font=\small] at (13.700,-0.6) {type $1$};
\draw[gray!50] (16.400,0.000) -- (17.400,0.000) -- (16.900,0.866) -- cycle;
\draw[gray!50] (17.400,0.000) -- (16.900,0.866) -- (17.900,0.866) -- cycle;
\draw[gray!50] (16.900,0.866) -- (17.900,0.866) -- (17.400,1.732) -- cycle;
\draw[gray!50] (17.900,0.866) -- (17.400,1.732) -- (18.400,1.732) -- cycle;
\draw[gray!50] (17.400,0.000) -- (18.400,0.000) -- (17.900,0.866) -- cycle;
\draw[gray!50] (18.400,0.000) -- (17.900,0.866) -- (18.900,0.866) -- cycle;
\draw[gray!50] (17.900,0.866) -- (18.900,0.866) -- (18.400,1.732) -- cycle;
\draw[gray!50] (18.900,0.866) -- (18.400,1.732) -- (19.400,1.732) -- cycle;
\draw[gray!50] (18.400,0.000) -- (19.400,0.000) -- (18.900,0.866) -- cycle;
\draw[gray!50] (19.400,0.000) -- (18.900,0.866) -- (19.900,0.866) -- cycle;
\draw[gray!50] (18.900,0.866) -- (19.900,0.866) -- (19.400,1.732) -- cycle;
\draw[gray!50] (19.900,0.866) -- (19.400,1.732) -- (20.400,1.732) -- cycle;
\draw[gray!50] (19.400,0.000) -- (20.400,0.000) -- (19.900,0.866) -- cycle;
\draw[gray!50] (20.400,0.000) -- (19.900,0.866) -- (20.900,0.866) -- cycle;
\draw[gray!50] (19.900,0.866) -- (20.900,0.866) -- (20.400,1.732) -- cycle;
\draw[gray!50] (20.900,0.866) -- (20.400,1.732) -- (21.400,1.732) -- cycle;
\draw[gray!70,fill=green!35] (17.400,0.000) -- (16.900,0.866) -- (17.900,0.866) -- cycle;
\draw[gray!70,fill=green!35] (17.400,0.000) -- (18.400,0.000) -- (17.900,0.866) -- cycle;
\draw[gray!70,fill=green!35] (18.400,0.000) -- (17.900,0.866) -- (18.900,0.866) -- cycle;
\draw[gray!70,fill=green!35] (18.400,0.000) -- (19.400,0.000) -- (18.900,0.866) -- cycle;
\draw[gray!70,fill=green!35] (16.900,0.866) -- (17.900,0.866) -- (17.400,1.732) -- cycle;
\draw[gray!70,fill=green!35] (17.900,0.866) -- (17.400,1.732) -- (18.400,1.732) -- cycle;
\draw[gray!70,fill=green!35] (17.900,0.866) -- (18.900,0.866) -- (18.400,1.732) -- cycle;
\draw[gray!70,fill=green!35] (18.900,0.866) -- (18.400,1.732) -- (19.400,1.732) -- cycle;
\draw[very thick] (17.400,0.000)--(16.900,0.866);
\draw[very thick] (17.400,0.000)--(18.400,0.000);
\draw[very thick] (18.400,0.000)--(19.400,0.000);
\draw[very thick] (18.900,0.866)--(19.400,0.000);
\draw[very thick] (16.900,0.866)--(17.400,1.732);
\draw[very thick] (18.400,1.732)--(17.400,1.732);
\draw[very thick] (18.400,1.732)--(19.400,1.732);
\draw[very thick] (19.400,1.732)--(18.900,0.866);
\node[font=\small] at (18.900,-0.6) {type $2$};
\draw[gray!50] (21.600,0.000) -- (22.600,0.000) -- (22.100,0.866) -- cycle;
\draw[gray!50] (22.600,0.000) -- (22.100,0.866) -- (23.100,0.866) -- cycle;
\draw[gray!50] (22.100,0.866) -- (23.100,0.866) -- (22.600,1.732) -- cycle;
\draw[gray!50] (23.100,0.866) -- (22.600,1.732) -- (23.600,1.732) -- cycle;
\draw[gray!50] (22.600,0.000) -- (23.600,0.000) -- (23.100,0.866) -- cycle;
\draw[gray!50] (23.600,0.000) -- (23.100,0.866) -- (24.100,0.866) -- cycle;
\draw[gray!50] (23.100,0.866) -- (24.100,0.866) -- (23.600,1.732) -- cycle;
\draw[gray!50] (24.100,0.866) -- (23.600,1.732) -- (24.600,1.732) -- cycle;
\draw[gray!50] (23.600,0.000) -- (24.600,0.000) -- (24.100,0.866) -- cycle;
\draw[gray!50] (24.600,0.000) -- (24.100,0.866) -- (25.100,0.866) -- cycle;
\draw[gray!50] (24.100,0.866) -- (25.100,0.866) -- (24.600,1.732) -- cycle;
\draw[gray!50] (25.100,0.866) -- (24.600,1.732) -- (25.600,1.732) -- cycle;
\draw[gray!50] (24.600,0.000) -- (25.600,0.000) -- (25.100,0.866) -- cycle;
\draw[gray!50] (25.600,0.000) -- (25.100,0.866) -- (26.100,0.866) -- cycle;
\draw[gray!50] (25.100,0.866) -- (26.100,0.866) -- (25.600,1.732) -- cycle;
\draw[gray!50] (26.100,0.866) -- (25.600,1.732) -- (26.600,1.732) -- cycle;
\draw[gray!70,fill=violet!35] (22.600,0.000) -- (23.600,0.000) -- (23.100,0.866) -- cycle;
\draw[gray!70,fill=violet!35] (23.600,0.000) -- (23.100,0.866) -- (24.100,0.866) -- cycle;
\draw[gray!70,fill=violet!35] (23.600,0.000) -- (24.600,0.000) -- (24.100,0.866) -- cycle;
\draw[gray!70,fill=violet!35] (24.600,0.000) -- (24.100,0.866) -- (25.100,0.866) -- cycle;
\draw[gray!70,fill=violet!35] (23.100,0.866) -- (22.600,1.732) -- (23.600,1.732) -- cycle;
\draw[gray!70,fill=violet!35] (23.100,0.866) -- (24.100,0.866) -- (23.600,1.732) -- cycle;
\draw[gray!70,fill=violet!35] (24.100,0.866) -- (23.600,1.732) -- (24.600,1.732) -- cycle;
\draw[gray!70,fill=violet!35] (24.100,0.866) -- (25.100,0.866) -- (24.600,1.732) -- cycle;
\draw[very thick] (22.600,0.000)--(23.600,0.000);
\draw[very thick] (22.600,0.000)--(23.100,0.866);
\draw[very thick] (23.600,0.000)--(24.600,0.000);
\draw[very thick] (25.100,0.866)--(24.600,0.000);
\draw[very thick] (23.100,0.866)--(22.600,1.732);
\draw[very thick] (23.600,1.732)--(22.600,1.732);
\draw[very thick] (23.600,1.732)--(24.600,1.732);
\draw[very thick] (25.100,0.866)--(24.600,1.732);
\node[font=\small] at (24.100,-0.6) {type $3$};
\end{tikzpicture}
\caption{The band along a side (the side is at the bottom): names of the cells, and the stacks $P_j$ of the four types.}
\label{fig:tri-band}
\end{figure}

\paragraph{The band along a side.} Consider the first two rows along a side, read from left to right (Figure~\ref{fig:tri-band}). In the row along the side lie the up cells $x_j$ and, between $x_j$ and $x_{j+1}$, the down cell $y_j$. In the second row, $h_j$ is the up cell adjacent to $y_j$, and $v_j$ is the down cell between $h_j$ and $h_{j+1}$. In the third row, $p_j$ is the up cell adjacent to $v_j$. So the neighbours of $x_j$ are $y_{j-1},y_j$; those of $y_j$ are $x_j,x_{j+1},h_j$; those of $h_j$ are $y_j,v_{j-1},v_j$; and those of $v_j$ are $h_j,h_{j+1},p_j$.

\begin{lemma}[Sides of deficit $0$]\label{lem:tri-types}
Suppose that all the stacks that meet a portion of this band have deficit $0$. Then, inside this portion:
\begin{enumerate}
\item for all $j$ of one parity there is a stack $P_j$ that contains the six cells $x_j$, $x_{j+1}$, $y_j$, $h_j$, $v_{j-1}$, $v_j$, with exactly one more up cell and at most one more down cell;
\item the two cells $h_{j+1}$ and $y_{j+1}$ left between $P_j$ and $P_{j+2}$ each belong to $P_j$ or to $P_{j+2}$, which gives four types:
\begin{center}\begin{tabular}{lcccc}
type & $0$ & $1$ & $2$ & $3$\\\hline
$h_{j+1}$ belongs to the stack on its & right & left & right & left\\
$y_{j+1}$ belongs to the stack on its & left & right & right & left
\end{tabular}\end{center}
\item if $h_{j+1}\in P_{j+2}$, then $h_{j+3}\in P_{j+4}$, and so on to the right; the same holds for the cells $y$.
\end{enumerate}
So the type changes at most twice along the portion. From left to right, the only possible changes are from type $3$ to $0$, $1$ or $2$, and from type $0$ or $1$ to $2$. A reflection exchanges the types $0$ and $1$, and the types $2$ and $3$. \stH
\end{lemma}

\begin{proof}
Let $P$ be the stack of $x_j$. The cell $x_j$ has only two neighbours, so it is not a hub. By Lemma~\ref{lem:tri-hubs}, some hub of $P$ is at distance at most $2$ from $x_j$: it is $y_{j-1}$, $y_j$, $h_{j-1}$ or $h_j$. If it is $y_i$, the other hub is a neighbour of $y_i$ which is not of the form $x_k$, that is, $h_i$. In all cases $h_i$ is a hub of $P$ for some $i\in\{j-1,j\}$, and $y_i,v_{i-1},v_i\in P$.

The stack $P$ contains both $x_i$ and $x_{i+1}$. Indeed it contains one of them, namely $x_j$. Suppose that it contains $x_i$ but not $x_{i+1}$. The stack $P'$ of $x_{i+1}$ has $h_i$ or $h_{i+1}$ as a hub. Since $h_i\in P$, it is $h_{i+1}$, so $v_i\in P'$; but $v_i\in P$, a contradiction. The other case is symmetric, with $v_{i-1}$.

So the cells $x_k$ are grouped into consecutive pairs $\{x_i,x_{i+1}\}$, and all these indices $i$ have the same parity. The corresponding stack $P_i$ contains the six cells of~(1), three of which are up. A null stack has $4$ up cells and at most $4$ down cells, which proves~(1).

The neighbours of $h_{j+1}$ are $v_j\in P_j$, $v_{j+1}\in P_{j+2}$ and $y_{j+1}$; those of $y_{j+1}$ are $x_{j+1}\in P_j$, $x_{j+2}\in P_{j+2}$ and $h_{j+1}$. A stack is connected, so another stack containing $h_{j+1}$ or $y_{j+1}$ would be contained in $\{h_{j+1},y_{j+1}\}$ and would not have deficit $0$. This proves~(2).

The stack $P_{j+2}$ has only one more up cell, so it cannot contain both $h_{j+1}$ and $h_{j+3}$. If it contains $h_{j+1}$, then $h_{j+3}\in P_{j+4}$. The same argument applies to the cells $y$, with the only remaining down cell. This proves~(3). So each of the two lines of the table changes at most once, from left to right, and always from ``left'' to ``right''.
\end{proof}

A \emph{regular band} of type $t\in\{0,1,2,3\}$ is the covering of the two rows by the stack of type $t$ of Figure~\ref{fig:tri-band}, repeated every two steps. In a side of deficit $0$, at most one stack $P_j$ leaves the two rows, by the single cell $p_{j-1}$ or $p_j$: this happens only if $P_j$ takes neither $h_{j-1}$ nor $h_{j+1}$, so $h$ passes there from left to right. This explains why the boundary of a large board looks regular in all the constructions. (As a check, a program listed all the coverings with deficit $0$ of nine columns of the band, $2\,212$ in number; they all satisfy the lemma.)

\begin{lemma}[Tips of deficit $4$]\label{lem:tri-tip4}
Suppose that the stacks of positive deficit that meet the first fifteen rows of a tip have total deficit exactly $4$. \stX
\begin{enumerate}
\item On the two rows along a side of the tip, the stacks that meet these fifteen rows cover, beyond them, one of only five sets of cells.
\item If, in addition, the band that leaves the tip along the side on its right has deficit $0$, then far from the tip it has type $0$ or $2$.
\end{enumerate}
\end{lemma}

Both parts are exhaustive scans. The first one ends with $915\,684$ configurations at the fifteenth row, and the five sets are read on them. In the second one, if type $1$ or $3$ is imposed, no configuration is left at the fifteenth row, after at most $108\,706$ configurations. For each scan, two programs written separately give the same counts.

\begin{lemma}\label{lem:tri-side}
Let $n\ge31$. If the stacks of positive deficit that meet the first fifteen rows of a tip have total deficit exactly $4$, and if the same holds for a second tip, then some other stack of positive deficit meets the two rows along the side that joins them. \stX
\end{lemma}

\begin{proof}
Suppose that the rest of this band has deficit $0$. Let first $n\ge50$. At the left tip it has type $0$ or $2$ (Lemma~\ref{lem:tri-tip4}). At the right tip, seen in a mirror, it also has type $0$ or $2$; read from left to right, it therefore has type $1$ or $3$. But from type $0$ or $2$ one can only reach the types $0$ and $2$ (Lemma~\ref{lem:tri-types}), a contradiction. For $31\le n\le49$, no stack meets the first fifteen rows of both tips. The part of the band between them is bounded by two of the five sets of Lemma~\ref{lem:tri-tip4}, the second one reflected, and a program checked that in none of the $25$ cases can this part be covered with stacks of deficit $0$. (It was run up to $n=61$.)
\end{proof}

\begin{theorem}\label{thm:tri-28}
For every $n\ge30$, $\displaystyle\at(\cT_n)\ge\left\lceil\frac{n^2+n+28}8\right\rceil$. For $n\ge31$, the total deficit of a partition of $\cT_n$ is at least $14$. \stX
\end{theorem}

\begin{proof}
For $n=30$ both this bound and that of Corollary~\ref{cor:tri-24} are equal to $120$.

Let $n\ge32$. No stack of positive deficit meets the first fifteen rows of two different tips, so the total deficit $d$ is at least $12$ (Lemma~\ref{lem:tri-eleven}). Suppose $d\le13$. Then the three tips have deficit $4$ on their first fifteen rows, except for at most one additional unit of deficit, which is carried either by a tip or by one stack that meets no tip. In the first case, consider the side that joins the two other tips. In the second case, this stack meets the band of at most one side, and we consider another side. In all cases some side contradicts Lemma~\ref{lem:tri-side}. So $d\ge14$.

Let $n=31$. Then $d\equiv0\pmod4$ by Lemma~\ref{lem:tri-deficit}, and $d\ge12$; it remains to exclude $d=12$. In that case every stack of positive deficit meets the first eleven rows of exactly one tip, with total deficit $4$ at each tip. Such a stack does not meet the first fifteen rows of another tip, so Lemma~\ref{lem:tri-side} gives again a contradiction.

Lemma~\ref{lem:tri-deficit} concludes.
\end{proof}

\begin{corollary}\label{cor:tri-gap}
For every $n\ge30$, \stX
\[
\left\lceil\frac{n^2+n+28}8\right\rceil\le\at(\cT_n)\le\left\lceil\frac{n^2+n+28}8\right\rceil+1.
\]
\end{corollary}

\begin{proof}
Combine Theorems~\ref{thm:tri-28} and~\ref{thm:tri-36} and Proposition~\ref{prop:tri-mid}.
\end{proof}

\section{The total deficit $14$ is impossible}\label{subsec:tri-14}

The upper bound of Theorem~\ref{thm:tri-36} is the exact value for one large $n$ out of four.

\begin{theorem}\label{thm:tri-14}
For every $n\ge90$, no partition of $\cT_n$ has total deficit $14$. Hence, for every $n\ge91$ with $n\equiv3$ or $4\pmod8$, \stX
\[
\at(\cT_n)=\left\lceil\frac{n^2+n+36}8\right\rceil .
\]
\end{theorem}

The second statement follows from the first one. If $n\equiv3,4\pmod8$, then $d\equiv2\pmod4$ by Lemma~\ref{lem:tri-deficit}; since $d\ge14$ (Theorem~\ref{thm:tri-28}) and $d\ne14$, we get $d\ge18$, and Theorem~\ref{thm:tri-36} and Proposition~\ref{prop:tri-mid} reach this value. The proof of the first statement combines a short argument with exhaustive scans. Let $n\ge90$, and fix a partition of total deficit $14$. The \emph{zone} of a tip is made of its first fifteen rows, and $L$ denotes the total deficit of the stacks that meet it; such a stack meets only one zone, and $L\ge4$ for each tip (Lemma~\ref{lem:tri-eleven}).

\paragraph{Step 1: two cases.} Between two tips with $L=4$, some stack of positive deficit outside the zones meets the two rows along the side (Lemma~\ref{lem:tri-side}), and the same stack cannot play this role for two sides. If the three tips have $L=4$, three more stacks of positive deficit are needed, but only $2$ units remain. If two tips have $L=4$ and the third one $L=6$, nothing remains for the side between the first two. Three tips with $L\ge5$ give $d\ge15$. Two cases are left:
\begin{itemize}
\item \emph{Case I}: $L=4,4,5$, and one stack $U$ of deficit $1$, outside the zones, meets the two rows along the side that joins the two tips with $L=4$;
\item \emph{Case II}: $L=4,5,5$, and there is no other stack of positive deficit.
\end{itemize}

\paragraph{Step 2: reading a side.} Consider the first eight rows of a side, that is, its first four bands; call them the \emph{ribbon}. The rows of a tip cut the ribbon across: the \emph{cut} $r$ separates the cells of the rows $<r$ from the others. Its \emph{trace} is the set of the cells of the ribbon beyond the cut that belong to a stack having also a cell of the ribbon before the cut. A cut is \emph{regular} if its trace is the one left by four regular bands (Lemma~\ref{lem:tri-types}). A regular band is given by its type and by the parity of its position, which makes $8$ \emph{letters}; so a regular cut carries a \emph{word} of four letters, the first one being that of the band along the side.

\begin{lemma}[Regular cuts]\label{lem:tri-cuts}
Suppose that all the stacks that meet the $34$ consecutive rows $r,\dots,r+33$ of the ribbon have deficit $0$. Then at least one of the $25$ cuts $r+10,\dots,r+34$ is regular. \stX
\end{lemma}

A trace is contained in three rows, since a stack never spans more than four. The program starts from every trace that can occur at the cut $r+3$: in the rows $r,r+1,r+2$ a cell is covered either by a stack of deficit $0$ or by an unknown stack that comes from before. This gives $955\,099$ traces. It then covers the rows one by one with stacks of deficit $0$, in all possible ways. After seven rows it begins to discard the regular traces; there are $4\,096=8^4$ of them, one for each word. At most $24$ consecutive cuts can avoid them. Two programs written separately find the same number of traces at every row.

For longer sides this computation can be replaced by a proof by hand. Number the four bands of the ribbon $1,2,3,4$ from the side, and let $x^s_j,y^s_j,h^s_j,v^s_j$ be the cells of band $s$, named as in Figure~\ref{fig:tri-band} with the same indices $j$ in all the bands: the up cell $p_j$ adjacent to $v^s_j$ is $x^{s+1}_j$. The only adjacencies between two consecutive bands are the pairs $v^s_j,x^{s+1}_j$.

\begin{lemma}[Joint]\label{lem:tri-joint}
Suppose that all the stacks that meet the ribbon at an index $j\in J$ have deficit $0$, where $J$ is a set of $99$ consecutive indices. Then there is a \emph{joint}: an index $\alpha\in J$ and, in each band $s$, an index $i_s\in\{\alpha+1,\alpha+2\}$ and two different stacks $P^s_{i_s}$ and $P^s_{i_s+2}$ such that
\[
x^s_i,\,x^s_{i+1},\,y^s_i,\,h^s_i,\,v^s_{i-1},\,v^s_i\in P^s_i\qquad(i=i_s\text{ and }i=i_s+2),
\]
each of the two cells $h^s_{i_s+1}$, $y^s_{i_s+1}$ belonging to one of these two stacks. Moreover, no stack meets both the part of the ribbon on the left of the joint and the part on its right. \stH
\end{lemma}

\begin{proof}
\emph{One band.} Let $[\alpha,\beta]\subset J$ be an interval such that, for all $j\in[\alpha,\beta]$, the cell $v^{s-1}_j$ lies in a stack contained in band $s-1$ (no condition if $s=1$). For these $j$, the stack of $x^s_j$ does not contain $v^{s-1}_j$, so $x^s_j$ behaves like a cell along the side: it is not a hub, and only $y^s_{j-1}$ and $y^s_j$ can be its neighbours in its stack. The proof of Lemma~\ref{lem:tri-types} applies to $x^s_j$ whenever $j-2,\dots,j+2$ are in the interval. So the cells $x^s_j$ with $\alpha+2\le j\le\beta-2$ are grouped in pairs in stacks $P_{i_1},P_{i_1+2},\dots,P_{i_2}$, with $i_1\le\alpha+2$ and $i_2\ge\beta-3$.

The hubs of $P_i$ are $h_i$ and $y_i$: if the second one were $v_{i-1}$ or $v_i$, then $P_i$ would contain five up cells. So the fourth up cell of $P_i$ is $h_{i-1}$, $h_{i+1}$, $p_{i-1}$ or $p_i$, and its possible fourth down cell is $y_{i-1}$ or $y_{i+1}$. If the fourth up cell is $h_{i\pm1}$, the stack $P_i$ is contained in the band. By item~(3) of Lemma~\ref{lem:tri-types}, the cells $h$ lying between two consecutive stacks go first to the stack on the left, then to the stack on the right. So exactly one stack $P_{i^*}$ receives none of them: $P_i$ contains $h_{i+1}$ for $i<i^*$, and $h_{i-1}$ for $i>i^*$. Hence all the stacks $P_i$, except perhaps $P_{i^*}$, are contained in the band, and $v^s_j$ lies in a stack contained in band $s$ for all $j$ in $[i_1-1,\,i^*-2]\cup[i^*+1,\,i_2]$. So one interval gives at most two intervals for the next band, contained in it, and at most $6$ indices are lost, since $i_2-i_1\ge(\beta-\alpha+1)-6$.

\emph{Three bands.} Start from $J$ and apply this to the bands $1$, $2$, $3$. We get at most $2$, then $4$, then $8$ intervals, and at most $6+2\cdot6+4\cdot6=42$ indices are lost. At least $57>8\cdot7$ remain, so one of the eight intervals, say $[\alpha,\beta]$, has at least $8$ indices.

\emph{The joint.} For $s\le3$, the cells $v^s_\alpha,\dots,v^s_{\alpha+4}$ lie in stacks $P^s_i$ contained in band $s$; let $i_s$ be the one of $\alpha+1,\alpha+2$ with the right parity. For $s=4$, apply the first step to $[\alpha,\beta]$ and take $i_4=i_1\in\{\alpha+1,\alpha+2\}$; the stack $P^4_{i_4+2}$ exists because $i_2\ge\beta-3\ge\alpha+4$. The cells $h^s_{i_s+1}$ and $y^s_{i_s+1}$ belong to one of the two stacks, as in item~(2) of Lemma~\ref{lem:tri-types}.

\emph{Separation.} The stacks $P^s_{i_s}$ are on the left of the joint and the stacks $P^s_{i_s+2}$ on its right: for $s\le3$ they are contained in their band, and for $s=4$ they leave it by at most one cell, above the ribbon. Let $Q$ be another stack. Inside a band, the six cells of $P^s_{i_s}$ separate the left from the right, so $Q$ cannot change sides. If $Q$ goes from band $s$ to band $s+1\le4$ through $v^s_k,x^{s+1}_k$, then $k\le i_s-2\le\alpha$ or $k\ge i_s+3\ge\alpha+4$; both cells are on the left in the first case, and on the right in the second. Finally, if $Q$ leaves the ribbon above band $4$ on one side and comes back on the other, it contains two up cells $p_k$ and $p_{k'}$ of the ninth row with $k'-k\ge5$. These two cells are at distance at least $10$, whereas a stack has depth at most $3$, so two of its cells are at distance at most $6$.
\end{proof}

A joint plays exactly the role of a regular cut in what follows: in each band, the type is given by the stacks that contain $h^s_{i_s+1}$ and $y^s_{i_s+1}$, and the parity by that of $i_s$. If $n\ge168$, there are at least $99$ consecutive indices at distance at least $35$ from both tips. So for $n\ge168$ everything that concerns the sides is proved by hand in this section, and the computer is used only for the tips; Lemma~\ref{lem:tri-cuts} is needed only for $90\le n<168$.

\emph{Both tips can read a regular cut.} Let $n\ge90$, and consider a side whose ribbon has deficit $0$ outside the zones. A stack that meets the zone of a tip $P$ is contained in the first $18$ rows of $P$. So Lemma~\ref{lem:tri-cuts} applies from the row $20$ of $P$: there is a regular cut $c$ with $30\le c\le54$; let $w$ be its word. Keep the stacks that have a cell of the ribbon before this cut, and cover the rest of the ribbon by the regular bands of $w$. A regular band stays in its two rows, and the trace is the regular one, so the ribbon is again covered exactly, and all the later cuts are regular with word $w$. Seen from the other tip $Q$, we do the opposite: we keep the stacks that have no cell of the ribbon before the cut, and put the regular bands before it. The rows of $Q$ are inclined in the other direction, but this does not matter: a cell of the ribbon that is changed lies on a row of $P$ of index at most $c+2$, hence on a row of $Q$ of index at least $n-3-c\ge33$. The scans below look at the inside of the board only in the first $24$ rows of $P$ and in the first $26$ rows of $Q$ (we choose for $P$ the tip whose scan is the shorter one), so they see no difference. Read from $Q$, the word $w$ becomes its mirror image $\overline w$: the types $0,1$ are exchanged, and so are $2,3$, and the parities change according to that of $n$.

\paragraph{Step 3: what a tip can show.} A program covers a tip row by row, in all possible ways, with total deficit $L$ for the stacks that meet the zone and with deficit $0$ afterwards. It then computes all the words that a regular cut can carry on each of the two sides of the tip, at any distance. Let $M_4$ be the set of the words that a tip with $L=4$ can show on one side, when nothing is asked of the other side beyond the $22$ rows that are scanned. It has $497$ words, all of them beginning with a letter of type $0$ or $2$, in accordance with Lemma~\ref{lem:tri-tip4}.

\paragraph{Step 4: Case II is impossible.} Let $A$ be the tip with $L=4$, and $B$, $C$ the two others. A regular cut of the side $BC$ carries a word $w$ read from $B$ and $\overline w$ read from $C$. Since the types are exchanged by $0\leftrightarrow1$ and $2\leftrightarrow3$, one of the two words, say that of $B$, begins with type $t\in\{1,3\}$. The words read from $A$ on its two sides are in $M_4$. The program computes the set $D_t$ of the words of type $t$ that a tip with $L=5$ can show on one side when its other side shows the mirror image of a word of $M_4$. It then looks for a tip with $L=5$ that shows the mirror image of a word of $M_4$ on one side and the mirror image of a word of $D_t$ on the other. There is none, for $t=1$ and $t=3$ and for both parities of $n$.

\paragraph{Step 5: Case I is impossible.} Let $A$ and $C$ be the tips with $L=4$, and $B$ the tip with $L=5$. The stack $U$ meets one of the first two rows along $AC$; it does not meet the first $22$ rows of both $A$ and $C$, and we call $C$ a tip whose first $22$ rows it avoids. The sides $BA$ and $BC$ have deficit $0$ outside the zones. No regular cut is needed on $AC$: the word that $C$ shows to $B$ is in $M_4$, whatever happens on the side $CA$. The word that $A$ shows to $B$ begins with type $0$ or $2$ (Lemma~\ref{lem:tri-tip4}), so the one that $B$ shows to $A$ begins with type $1$ or $3$. The program computes the set $D'$ of these words, given that the other side of $B$ shows the mirror image of a word of $M_4$. It then looks for a tip $A$ with $L=4$ that shows to $B$ the mirror image of a word of $D'$. Here the stack $U$ is allowed anywhere on the two rows along $AC$ outside the zone, and nothing is asked of the side $AC$ beyond the $24$ rows that are scanned. There is no such configuration, for both parities of $n$. This proves the theorem. \hfill$\square$

\paragraph{The computations.} For $n$ odd the program finds $|D_3|=31$, $|D_1|=32$ and $|D'|=39$, and for $n$ even $|D_3|=|D_1|=72$ and $|D'|=88$. The scans that must find nothing stop after $19$ rows ($n$ odd) or $22$ rows ($n$ even) in Case II, and after $16$ rows in Case I; the largest list has about $39$ million configurations. The whole computation takes about twenty minutes for each parity.

All the steps were checked again, for both parities and for every $n\ge90$, by a second program of a different kind. It rebuilds the list of the stacks from the rules of the game and translates each step into a Boolean formula: one variable for each position of a stack, each cell of the scanned region covered exactly once, the prescribed total deficit in the zone, and a ribbon that ends with a regular cut of a prescribed word. The formula says that a tip shows a word outside $M_4$, $D_t$ or $D'$, or that one of the configurations excluded in Steps~4 and~5 exists. For each parity, a standard SAT solver (Kissat) proves that all these formulas are unsatisfiable. In particular the side $AC$ of Case~I is treated here without any regular cut. In these formulas the ribbon is $28$ rows longer than the scanned region, and this is enough for all lengths: from any trace, every word that can be read at some distance can already be read after $15$ or $16$ rows (checked on the $955\,099$ traces). As a test, the tip of an actual partition of $\cT_{139}$ satisfies the formulas. (A third program, the first one we wrote, treats only the case where the side $AC$ also contains a regular cut; it agrees with the two others.)

\begin{question}\label{q:tri-gap}
\stO\ Is $\at(\cT_n)=\lceil(n^2+n+36)/8\rceil$ for every large $n$? The total deficit is fixed modulo $4$ by the class of $n$ modulo $8$. Theorem~\ref{thm:tri-14} settles the classes $3$ and $4$. In each other class the formula is exact if and only if one single value of the total deficit is impossible: $15$ for $n\equiv1,6$, $16$ for $n\equiv0,7$ and $17$ for $n\equiv2,5\pmod8$.
\end{question}

The formula cannot hold for all $n$: it gives $86$ for $n=25$ and $121$ for $n=30$, whereas $\at(\cT_{25})=85$ and $\at(\cT_{30})=120$. In a small triangle the sides are too short to impose this additional deficit.

\section{Exact values and summary}\label{subsec:tri-values}

By Theorem~\ref{thm:reformulation}, computing $\at(\cT_n)$ is an exact cover problem over the positions of the $19$ footprints. We solved it by constraint programming (CP-SAT) for $n\le10$, with proof of optimality, and by dynamic programming with pruning by weights for $11\le n\le14$; for $n=15$ and $16$ the lower bound is that of Theorem~\ref{thm:tri-hand}. Every optimal partition was checked by an independent program (exact cover and constructibility of each piece by replay). Table~\ref{tab:tri-values} gives the results.

\begin{table}[H]
\centering
\small\setlength{\tabcolsep}{4.5pt}
\begin{tabular}{c|cccccccccccccccc}
$n$ & 1 & 2 & 3 & 4 & 5 & 6 & 7 & 8 & 9 & 10 & 11 & 12 & 13 & 14 & 15 & 16\\
\hline
$\lceil n(n+1)/8\rceil$ & 1 & 1 & 2 & 3 & 4 & 6 & 7 & 9 & 12 & 14 & 17 & 20 & 23 & 27 & 30 & 34\\
by hand & 1 & 1 & 3 & 4 & 6 & 7 & 8 & 11 & 13 & 16 & 18 & 22 & 25 & 29 & 33 & 37\\
best weights & 1 & 1 & 3 & 4 & 6 & 7 & 9 & 11 & 13 & 16 & 19 & 22 & 25 & 29 & 32 & 36\\
\hline
$\at(\cT_n)$ & 1 & 1 & 3 & 4 & 6 & 7 & 10 & 12 & 14 & 17 & 20 & 23 & 26 & 30 & 33 & 37\\
status & \stH & \stH & \stH & \stH & \stH & \stH & \stX & \stX & \stX & \stX & \stX & \stX & \stX & \stX & \stH & \stH
\end{tabular}
\caption{Values of $\at(\cT_n)$ for $n\le16$. The mark \stX\ concerns the lower bounds; the upper bounds are explicit partitions \stH. The line ``by hand'' uses Theorems~\ref{thm:tri34}, \ref{thm:tri56} and~\ref{thm:tri-hand} and Proposition~\ref{prop:tri-corners}.}
\label{tab:tri-values}
\end{table}

\begin{remark}[The computations for $11\le n\le14$]
Constraint programming did not decide these cases in $20$ to $100$ minutes. The lower bounds come from an exhaustive dynamic programming that scans the board and keeps the possible sets of cells already covered. A state is discarded when the number of pieces already placed, plus the weight of the remaining cells for a feasible weighting (Lemma~\ref{lem:weights}), exceeds the target; the weightings are recomputed along the scan by linear programming, rounded to integers and checked on all the positions of the footprints, so that the pruning is exact. For $n=14$ there are $9\,173$ positions, and the search for $29$ pieces ends after about $4$ million states and $24$ minutes; it was run twice, with different weightings, and so was the search for $25$ pieces when $n=13$. The value $\at(\cT_{13})=26$ was also proved by Ethan Mitchell~\cite{mitchell2026triangle}, with another certificate. The list of positions was recomputed by an independent program.
\end{remark}

\paragraph{Summary.} Table~\ref{tab:tri-ranges} collects the best general bounds, and Table~\ref{tab:tri-summary} gives the best known bounds for $17\le n\le52$. Beyond $n=16$ the value is known exactly for $n=18$, $19$, $20$, $25$ and $30$; for the other values of the table the two bounds differ by one. For $n\ge53$ they also differ by one, or are equal: this is the case for all $n\equiv3,4\pmod8$ with $n\ge91$ (Theorem~\ref{thm:tri-14}). So $\at(\cT_n)$ is known up to one stack for every $n$.

The value $\at(\cT_{20})=56$ was first reached by E.~Mitchell, who had also obtained partitions with the numbers of stacks of the table for $n=18$, $19$, $22$, $23$ and $24$ (personal communication). We later found our own partitions with our programs; those given in the data, for all the values of $n$ of the table, are ours.

\begin{table}[H]
\centering\small
\begin{tabular}{l l l l}
\toprule
bound & range & status & source\\
\midrule
$\at(\cT_n)\ge\lceil(n^2+n+18)/8\rceil$ & $n\ge12$ & \stH & Theorem~\ref{thm:tri-hand}\\
$\at(\cT_n)\ge\lceil(n^2+n+24)/8\rceil$ & $n\ge23$ & \stX & Corollary~\ref{cor:tri-24}\\
$\at(\cT_n)\ge\lceil(n^2+n+28)/8\rceil$ & $n\ge30$ & \stX & Theorem~\ref{thm:tri-28}\\
\midrule
$\at(\cT_n)\le\lceil(n^2+2n+10)/8\rceil$ & $n\ge7$ & \stH & Theorem~\ref{thm:tri-phases}\\
$\at(\cT_n)\le n(n+1)/8+44$ & $n\ge1$ & \stH & Theorem~\ref{thm:tri-ring}\\
$\at(\cT_n)\le\lceil(n^2+n+36)/8\rceil$ & $n\ge16$ & \stH & Th.~\ref{thm:tri-36}, Prop.~\ref{prop:tri-mid}\\
\midrule
$\at(\cT_n)=\lceil(n^2+n+36)/8\rceil$ & $n\ge91$, $n\equiv3,4\pmod8$ & \stX & Theorem~\ref{thm:tri-14}\\
\bottomrule
\end{tabular}
\caption{General bounds for $\at(\cT_n)$.}
\label{tab:tri-ranges}
\end{table}

\begin{table}[H]
\centering\small\renewcommand{\arraystretch}{1.15}\setlength{\tabcolsep}{5pt}
\begin{tabular}{l|ccccccccc}
$n$ & $17$ & $18$ & $19$ & $20$ & $21$ & $22$ & $23$ & $24$ & $25$\\
$\at(\cT_n)$ & 41--42 & \textbf{46} & \textbf{51} & \textbf{56} & 61--62 & 66--67 & 72--73 & 78--79 & \textbf{85}\\
\hline
$n$ & $26$ & $27$ & $28$ & $29$ & $30$ & $31$ & $32$ & $33$ & $34$\\
$\at(\cT_n)$ & 91--92 & 98--99 & 105--106 & 112--113 & \textbf{120} & 128--129 & 136--137 & 144--145 & 153--154\\
\hline
$n$ & $35$ & $36$ & $37$ & $38$ & $39$ & $40$ & $41$ & $42$ & $43$\\
$\at(\cT_n)$ & 161--162 & 170--171 & 180--181 & 189--190 & 199--200 & 209--210 & 219--220 & 230--231 & 240--241\\
\hline
$n$ & $44$ & $45$ & $46$ & $47$ & $48$ & $49$ & $50$ & $51$ & $52$\\
$\at(\cT_n)$ & 251--252 & 263--264 & 274--275 & 286--287 & 298--299 & 310--311 & 323--324 & 335--336 & 348--349\\
\end{tabular}
\caption{Bounds for $\at(\cT_n)$, $17\le n\le52$; a single number is the exact value.}
\label{tab:tri-summary}
\end{table}

\chapter{The hexagonal grid}\label{sec:hex}
\chaptertoc

We use cube coordinates (Figure~\ref{fig:coords}(a)): the cells of the hexagonal grid are the triples $(x,y,z)\in\mathbb{Z}^3$ with $x+y+z=0$, two cells are adjacent when their difference is a permutation of $(1,-1,0)$, and the distance is $\dist(u,v)=\max(|x-x'|,|y-y'|,|z-z'|)$. The board $\cH_n$ is the ball of radius $n-1$ around $O=(0,0,0)$; the crown $j$ around a cell has $6j$ cells in the infinite grid, so $\cH_n$ has $1+6(1+2+\dots+(n-1))=3n^2-3n+1$ cells (the centred hexagonal numbers). The six corners of $\cH_n$ have a zero coordinate.

\section{The largest stack}\label{subsec:hex32}

Fix a target $C$. Its first crown has six cells, each adjacent to two others of the first crown. The second crown has twelve cells: six of them are adjacent to exactly one cell of the first crown, the other six to two. The neighbours of a first-crown cell in the second crown are its three \emph{doors}; exactly one of them, its \emph{private door}, is adjacent to no other cell of the first crown.

\begin{theorem}[{\cite{daho2026c}}]\label{thm:hex32full}
A stack on the hexagonal grid has at most $32$ tokens. A stack in which all six neighbours of the target move onto the target has at most $28$ tokens; a stack of $32$ tokens is obtained only with the absorption sequence $[1,2,4,8,16]$. For $n\ge4$, $\cH_n$ carries a stack of $32$ tokens. \stH
\end{theorem}

\begin{figure}[H]
\centering
\input{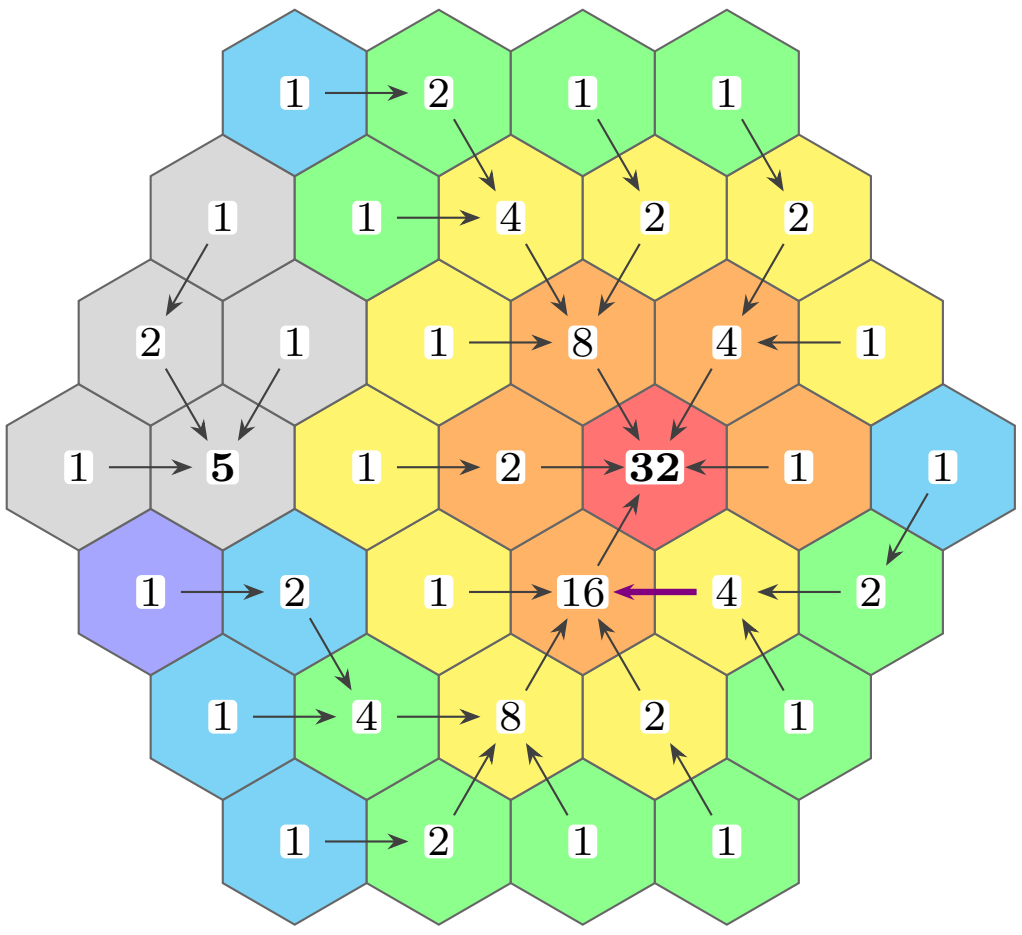}
\caption{A partition of $\cH_4$ into a stack of $32$ and a stack of $5$ (grey). The target of the stack of $32$ (bold) is at distance $1$ from the centre; colours show the depth, each cell carries the size of its stack when it moves, and the thick violet arrow is the lateral fusion: a neighbour of the target gives its stack to another neighbour.}
\label{fig:hex32}
\end{figure}

\begin{proof}[Proof, following \citet{daho2026c}]
Let $N$ be the size of a stack on $C$. If some neighbour of $C$ does not move onto $C$, then $C$ absorbs at most five stacks and $N\le2^5$ by Lemma~\ref{lem:doubling}; equality forces every absorption to double the stack, hence the sequence $[1,2,4,8,16]$.

Suppose now that all six neighbours move onto $C$. Each of them moves once, so none of them absorbed another neighbour of $C$: their children are doors, and a door is the child of at most one of them. Let $d_1\le\dots\le d_6$ be the sizes of the six stacks, and $c_i$ the number of children of the cell bringing $d_i$; then $c_i\le3$ and $d_i\le2^{c_i}$ (Lemma~\ref{lem:children}). The first stack absorbed by $C$ has one token, so some neighbour has no child; its private door is the child of no neighbour, hence $\sum_ic_i\le11$. Call the $i$-th stack \emph{large} if $d_i\ge5$; then $c_i=3$ and $d_i\le8$. A small stack has $d_i\le\min(4,2^{c_i})$, although its cell may have up to three children; since $\min(4,2^c)\le1+\frac32c$ for $c\in\{0,1,2,3\}$, we get $d_i\le1+\frac32c_i$. Let $g$ be the number of large stacks, so $3g\le11$, and let $\sigma$ be the total of the small stacks, whose cells have at most $11-3g$ children; then $\sigma\le(6-g)+\frac32(11-3g)$.
\begin{itemize}
\item $g=0$: $N\le1+6\cdot4=25$.
\item $g=1$: $\sigma\le5+12$, so $N\le1+17+8=26$.
\item $g=2$: $\sigma\le4+7.5$, so $\sigma\le11$ and $N\le1+11+16=28$.
\item $g=3$: the three small stacks are $d_1,d_2,d_3$, with at most two children in all. By the ladder condition $d_1=1$, $d_2\le2$, $d_3\le1+d_1+d_2$. If one of them has two children and the others none, then $d_3\le3$; if two of them have one child each, then $d_2,d_3\le2$; in all cases $\sigma\le5$. The ladder condition gives $d_4\le1+\sigma\le6$, and $N\le1+5+6+8+8=28$.
\end{itemize}
So $N\le28$ in this case, and $N\le32$ in all cases.

\emph{Construction.} Let $V$ be a neighbour of $C$ and $M$ a neighbour of $C$ adjacent to $V$. The cell $V$ absorbs stacks of $1$ and $2$ built behind two of its doors, then the stack of $4$ of $M$ (the lateral fusion), then a stack of $8$ built behind its private door, and brings $16$ tokens to $C$; the four other neighbours bring $1$, $2$, $4$ and $8$ tokens. The tree is the binomial tree with $32$ vertices; it fits in $\cH_4$ if the target is placed at distance $1$ from the centre (Figure~\ref{fig:hex32}).
\end{proof}

In this example, each stack of $2^k$ is built by the absorption sequence $[1,2,\dots,2^{k-1}]$, so the fusion tree is the binomial tree $B_5$, and one of the six neighbours of the target is a grandchild of the target, which is the lateral fusion. The tree of a stack of $32$ is not forced, however: a stack of $4$, for instance, can also be built by the sequence $[1,1,1]$.

The bound $32$ also has a very short proof, by the joint budget inside a stack (Remark~\ref{rem:joint-inside}). It gives the largest stack on the square and triangular grids as well, and it only uses the number of cells of a few balls.

\begin{proposition}\label{prop:hex32-short}
A stack on the hexagonal, square or triangular grid, or on a torus obtained as a quotient of this grid, has at most $32$, $16$ or $8$ tokens, respectively. \stH
\end{proposition}

\begin{proof}
Let $N$ be the number of tokens and $C$ the root, and let $S$, its root $s$, $v=|S|\le u=|T'|$ be as in Lemma~\ref{lem:decomp}. The integers with at most one binary one are $0$ and the powers of $2$, so $\kappa_1(t)=1+\clog{t}$. In a quotient the balls, and the unions of two balls, are images of those of the grid, so they are not larger.

\emph{Hexagonal grid.} Suppose $N\ge33$. Since $C$ has at most six neighbours, $6v\ge N-1\ge32$, so $v\ge6$. If $v\ge9$, then $u\ge17$ and $\kappa_1(u)+\kappa_1(v)\ge6+5=11$, whereas $B_1(C)\cup B_1(s)$ has at most $7+7-4=10$ cells. If $6\le v\le8$, then $u\ge25$ and $\kappa_2(u)+\kappa_1(v)\ge16+4=20$, whereas $B_1(s)\subset B_2(C)$, which has at most $19$ cells.

\emph{Square grid.} Suppose $N\ge17$; then $4v\ge16$ and $v\ge4$. If $v\ge5$, then $u\ge9$ and $\kappa_1(u)+\kappa_1(v)\ge5+4=9$, whereas $B_1(C)\cup B_1(s)$ has at most $8$ cells. If $v=4$, then $u\ge13$ and $\kappa_2(u)+\kappa_1(v)\ge11+3=14$, whereas $B_2(C)$ has at most $13$ cells.

\emph{Triangular grid.} Suppose $N\ge9$; then $3v\ge8$, so $v\ge3$, $u\ge5$ and $\kappa_1(u)+\kappa_1(v)\ge4+3=7$, whereas $B_1(C)\cup B_1(s)$ has at most $6$ cells.

In all cases Remark~\ref{rem:joint-inside} is contradicted.
\end{proof}

\section{Small boards}\label{subsec:hex-small}

By Theorem~\ref{thm:hex32full}, $\at(\cH_n)\ge\lceil(3n^2-3n+1)/32\rceil$. The number of cells $3n^2-3n+1$ is never a multiple of $32$ \citep{daho2026c}: since $n(n-1)$ is even, it is odd. Hence no board $\cH_n$ is a disjoint union of stacks of $32$, and every partition of $\cH_n$ has at least one stack of fewer than $32$ tokens. \stH

\begin{proposition}[{\cite{daho2026c}}]\label{prop:hex-small}
$\at(\cH_1)=\at(\cH_2)=\at(\cH_3)=1$ and $\at(\cH_4)=2$. \stH
\end{proposition}

\begin{figure}[H]
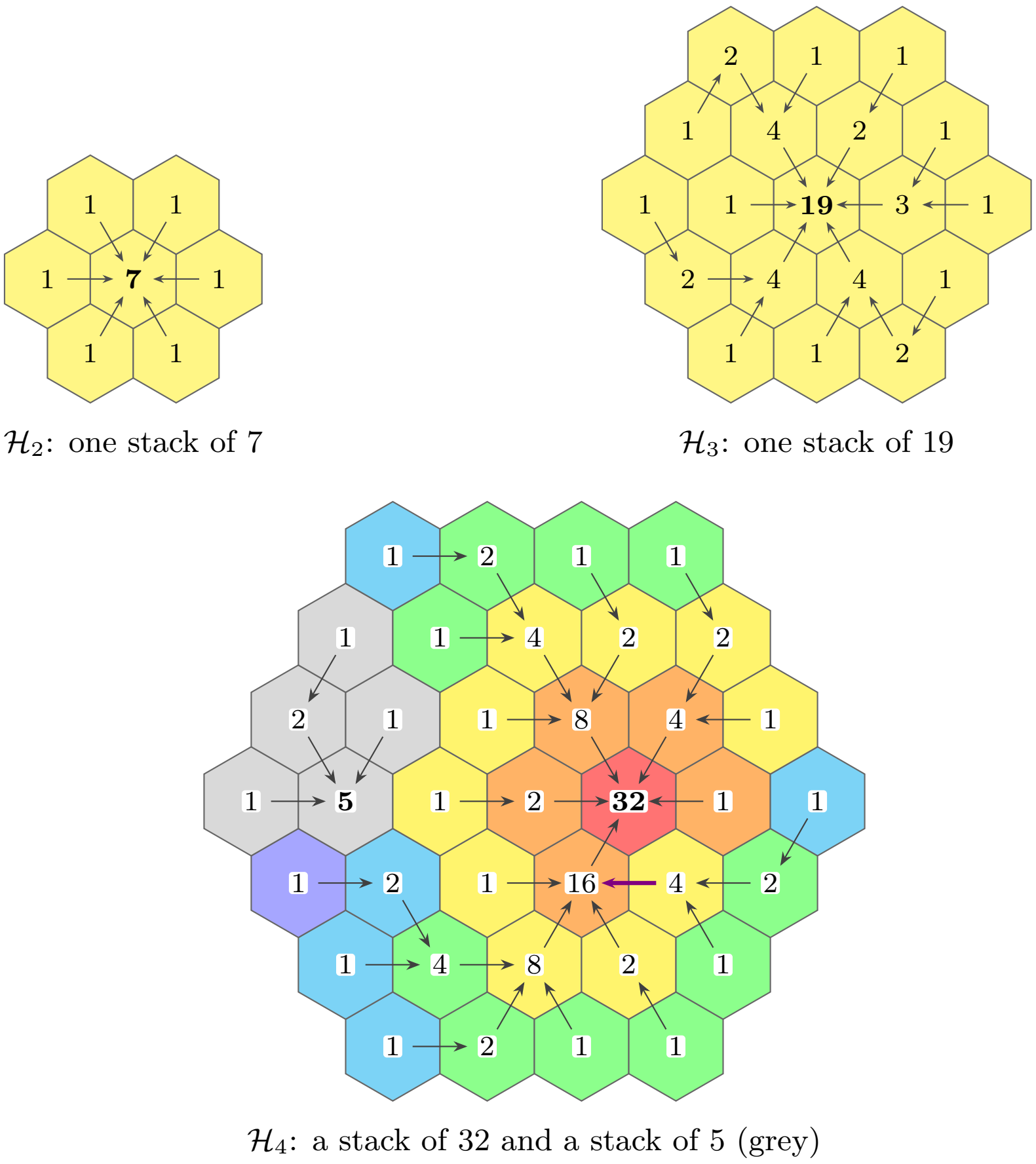

\centering
\begin{minipage}[b]{0.3\textwidth}\centering\input{figures/fig_hex_H2}\par\smallskip\footnotesize $\cH_2$: one stack of $7$\end{minipage}\hspace{2em}
\begin{minipage}[b]{0.45\textwidth}\centering\input{figures/fig_hex_H3}\par\smallskip\footnotesize $\cH_3$: one stack of $19$\end{minipage}

\bigskip
\begin{minipage}[b]{0.6\textwidth}\centering\input{figures/fig_hex_H4}\par\smallskip\footnotesize $\cH_4$: a stack of $32$ and a stack of $5$ (grey)\end{minipage}
\caption{Optimal partitions of $\cH_2$ and $\cH_3$ (one stack) and of $\cH_4$ (two stacks, as in Figure~\ref{fig:hex32}). Bold: the target and its final stack; other cells: size of the stack when it moves, with an arrow to the cell that absorbs it.}
\label{fig:hex23}
\end{figure}

\begin{proof}
On $\cH_2$ the centre absorbs its six neighbours one by one. A single stack of $19$ on $\cH_3$ is drawn in Figure~\ref{fig:hex23} (another one is given in \citet{daho2026c}). As $37>32$, $\cH_4$ needs two stacks, and the partition $37=32+5$ of Figure~\ref{fig:hex23} (or Figure~\ref{fig:hex32}) gives two.
\end{proof}

\begin{figure}[H]
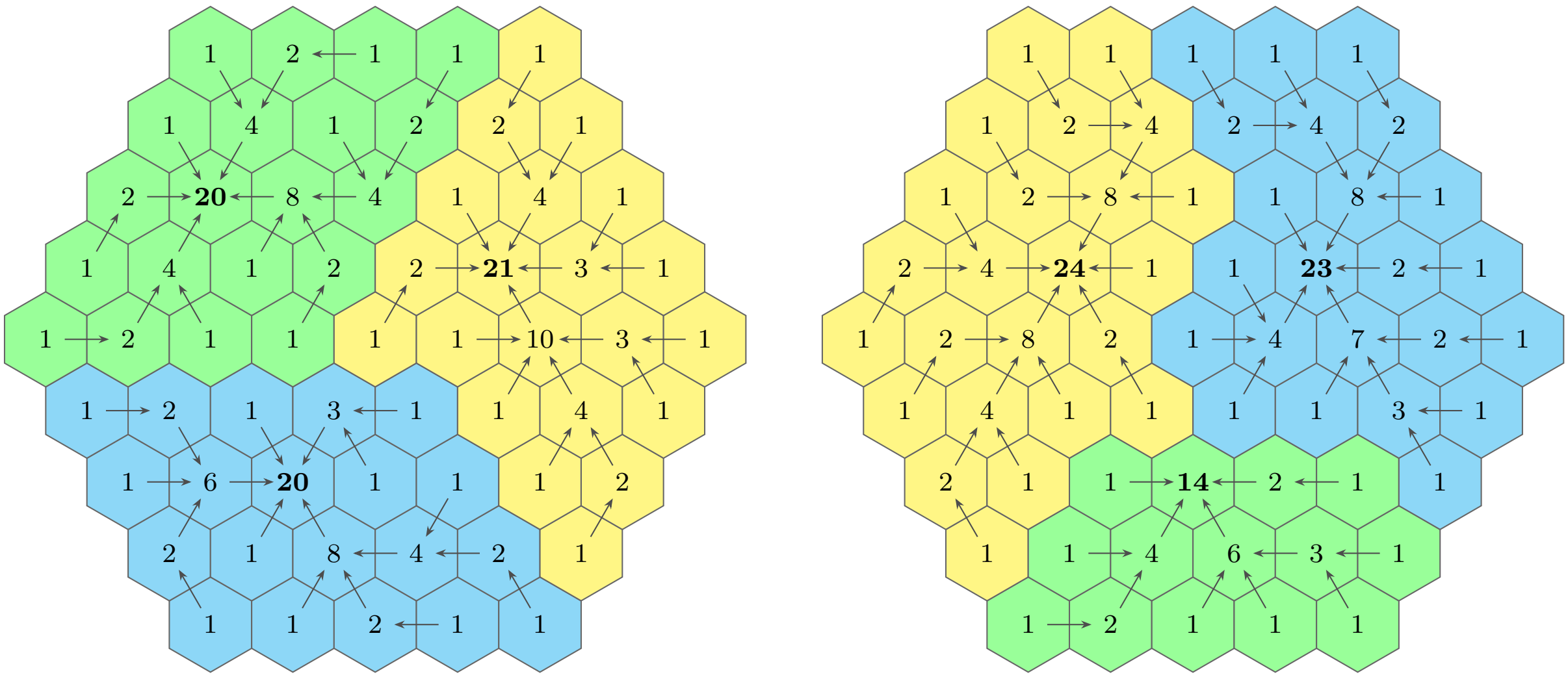

\centering
\begin{minipage}[b]{0.48\textwidth}\centering\resizebox{\linewidth}{!}{\input{figures/fig_hex_H5b}}\par\smallskip\footnotesize (a) stacks of $20$, $20$ and $21$\end{minipage}\hfill
\begin{minipage}[b]{0.48\textwidth}\centering\resizebox{\linewidth}{!}{\input{figures/fig_hex_H5}}\par\smallskip\footnotesize (b) stacks of $24$, $23$ and $14$\end{minipage}
\caption{Two partitions of $\cH_5$ into three stacks. (a) The balanced partition $61=20+20+21$ of \citet{daho2026c}, here with targets $(-2,0,2)$, $(-1,3,-2)$ and $(2,-1,-1)$. (b) Stacks of $24$, $23$ and $14$ tokens, whose targets are the rotations by $120^\circ$ of $(2,-1,-1)$. Same conventions as in Figure~\ref{fig:hex23}.}
\label{fig:hex5}
\end{figure}

The board $\cH_5$ has $61$ cells, so it needs at least two stacks, and \citet{daho2026c} give a partition into three stacks of $20$, $20$ and $21$ tokens (Figure~\ref{fig:hex5}(a)), leaving the value open. We settle it with the joint budget. Lemmas~\ref{lem:profile} and~\ref{lem:joint} hold in any graph, with balls taken for the graph distance; the values used are, for $29\le N\le32$,
\[
\kappa_2(N)=16,\qquad \kappa_3(N)=26,\qquad F(N,4)=N-26,\qquad F(N,5)=\begin{cases}1&N=32,\\0&N\le31.\end{cases}
\]

\begin{theorem}\label{thm:hex5}
$\at(\cH_5)=3$. \stH
\end{theorem}

\begin{proof}
The upper bound is given by either partition of Figure~\ref{fig:hex5}: into stacks of $20$, $20$ and $21$ tokens, as in \citet{daho2026c}, or into stacks of $14$, $23$ and $24$. Suppose $\cH_5$ is reduced to two stacks of $N_1\ge N_2$ tokens with roots $C_1$, $C_2$. As $N_1\le32$ and $N_1+N_2=61$, both sizes lie between $29$ and $32$.

\emph{Single roots.} By Lemma~\ref{lem:joint} with one stack, $|B_2(C_i)|\ge16$ and $|B_3(C_i)|\ge26$. In $\cH_5$, a cell at distance at most $2$ from $O$ has $|B_2|=19$ and $|B_3|\ge30$; a cell at distance $3$ has $|B_2|=16$ and $|B_3|=26$ if it has no zero coordinate, $|B_2|=14$ otherwise; a cell at distance $4$ has $|B_2|\le12$. So $C_1$ and $C_2$ lie among the $31$ cells formed by $B_2(O)$ and the twelve cells of the third crown with no zero coordinate.

\emph{Pairs.} Lemma~\ref{lem:joint} with radii $2,2$ requires $|B_2(C_1)\cup B_2(C_2)|\ge32$. Up to the twelve symmetries of the board, this leaves the $21$ pairs of Table~\ref{tab:hex5}. With radii $3,3$, the cells at distance at least $4$ from both roots have depth at least $4$, so there are at most $F(N_1,4)+F(N_2,4)=N_1+N_2-52=9$ of them. This excludes all pairs but the first two of the table.

\emph{Pair $C_1=(-2,1,1)$, $C_2=(2,-1,-1)$.} The two opposite corners $(0,-4,4)$ and $(0,4,-4)$ are at distance $5$ from both roots, so they have depth $5$ in their stacks. A stack has at most $F(N,5)\le1$ such cell, with equality only if $N=32$, and the two stacks cannot both have $32$ tokens: contradiction.

\emph{Pair $(-2,1,1)$, $(1,-1,0)$.} Lemma~\ref{lem:joint} with radius $3$ for the stack rooted at $(-2,1,1)$ and radius $2$ for the other one requires $\kappa_3+\kappa_2=26+16=42$ cells in $B_3(-2,1,1)\cup B_2(1,-1,0)$, which has only $41$ cells.
\end{proof}

\begin{table}[H]
\centering
\footnotesize\setlength{\tabcolsep}{3pt}
\begin{tabular}{ccccccc}
\toprule
$C_1$ & $C_2$ & $\dist(O,C_1)$ & $\dist(O,C_2)$ & $\dist(C_1,C_2)$ & $|B_2(C_1)\cup B_2(C_2)|$ & far cells\\
\midrule
$(-2,1,1)$ & $(2,-1,-1)$ & $2$ & $2$ & $4$ & $35$ & $8$\\
$(-2,1,1)$ & $(1,-1,0)$ & $2$ & $1$ & $3$ & $32$ & $9$\\
$(-3,1,2)$ & $(1,0,-1)$ & $3$ & $1$ & $4$ & $33$ & $10$\\
$(-3,1,2)$ & $(2,-1,-1)$ & $3$ & $2$ & $5$ & $35$ & $10$\\
$(-2,0,2)$ & $(1,0,-1)$ & $2$ & $1$ & $3$ & $34$ & $10$\\
$(-2,0,2)$ & $(1,1,-2)$ & $2$ & $2$ & $4$ & $36$ & $10$\\
$(-2,0,2)$ & $(2,0,-2)$ & $2$ & $2$ & $4$ & $37$ & $10$\\
$(-3,1,2)$ & $(1,-1,0)$ & $3$ & $1$ & $4$ & $32$ & $11$\\
$(-3,1,2)$ & $(1,1,-2)$ & $3$ & $2$ & $4$ & $34$ & $11$\\
$(-3,1,2)$ & $(2,0,-2)$ & $3$ & $2$ & $5$ & $35$ & $11$\\
$(-2,1,1)$ & $(1,-2,1)$ & $2$ & $2$ & $3$ & $34$ & $11$\\
$(-3,1,2)$ & $(3,-1,-2)$ & $3$ & $3$ & $6$ & $32$ & $12$\\
$(-2,0,2)$ & $(0,1,-1)$ & $2$ & $1$ & $3$ & $32$ & $12$\\
$(-3,1,2)$ & $(2,-2,0)$ & $3$ & $2$ & $5$ & $35$ & $13$\\
$(-3,1,2)$ & $(2,1,-3)$ & $3$ & $3$ & $5$ & $32$ & $13$\\
$(-3,1,2)$ & $(3,-2,-1)$ & $3$ & $3$ & $6$ & $32$ & $13$\\
$(-3,1,2)$ & $(1,-2,1)$ & $3$ & $2$ & $4$ & $33$ & $14$\\
$(-2,0,2)$ & $(0,2,-2)$ & $2$ & $2$ & $4$ & $35$ & $14$\\
$(-3,1,2)$ & $(1,2,-3)$ & $3$ & $3$ & $5$ & $32$ & $15$\\
$(-2,0,2)$ & $(-1,2,-1)$ & $2$ & $2$ & $3$ & $32$ & $16$\\
$(-3,1,2)$ & $(0,2,-2)$ & $3$ & $2$ & $4$ & $33$ & $17$\\
\bottomrule
\end{tabular}
\caption{$\cH_5$: pairs of roots allowed by the single budgets and by the radius-$2$ joint budget, up to symmetry; the last column counts the cells at distance at least $4$ from both roots.}
\label{tab:hex5}
\end{table}

\begin{figure}[H]
\centering
\resizebox{0.55\textwidth}{!}{\input{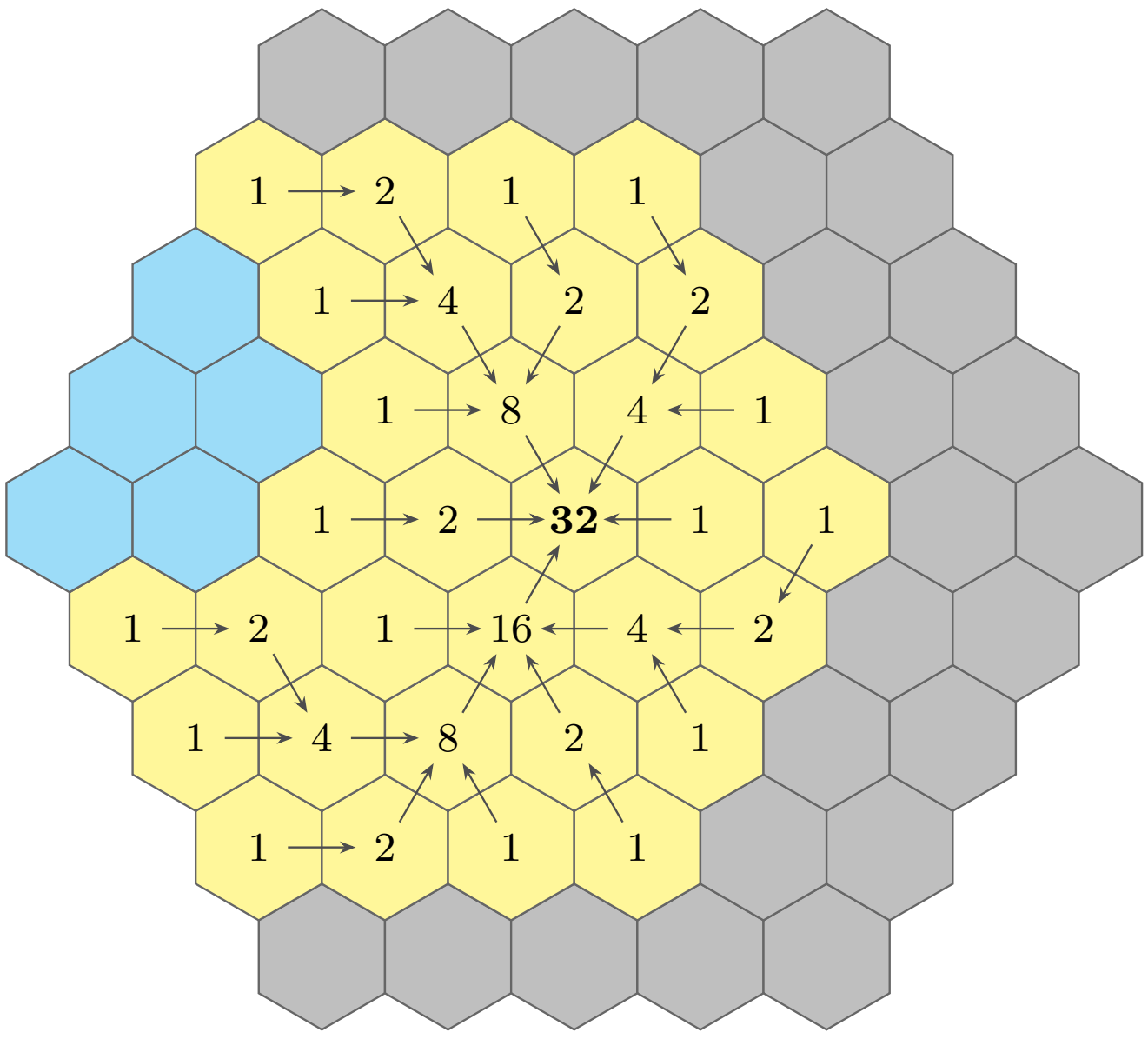}}
\caption{A stack of $32$ (yellow, target in bold at the centre) on $\cH_5$. The $29$ remaining cells form two components, of $24$ cells (grey) and $5$ cells (blue).}
\label{fig:hex5cut}
\end{figure}

\begin{remark}
A stack of $32$ built at the centre of $\cH_5$ does not help: it disconnects the rest of the board, and since a stack never crosses an empty cell, each component of the remaining cells gives at least one more stack. For instance, the stack of $32$ of Figure~\ref{fig:hex32}, moved so that its target is the centre of $\cH_5$, leaves two components of $24$ and $5$ cells (Figure~\ref{fig:hex5cut}); the centred stack of $32$ of \citet{daho2026c} leaves two components of $17$ and $12$ cells. Either construction leads to at least three stacks. The proof above shows that the obstruction does not depend on the construction: no pair of roots can carry two stacks of total $61$.
\end{remark}

\begin{proposition}\label{prop:hex6}
$\at(\cH_6)=3$ and $\at(\cH_7)=4$. \stH
\end{proposition}

\begin{figure}[H]
\centering
\resizebox{0.62\textwidth}{!}{\input{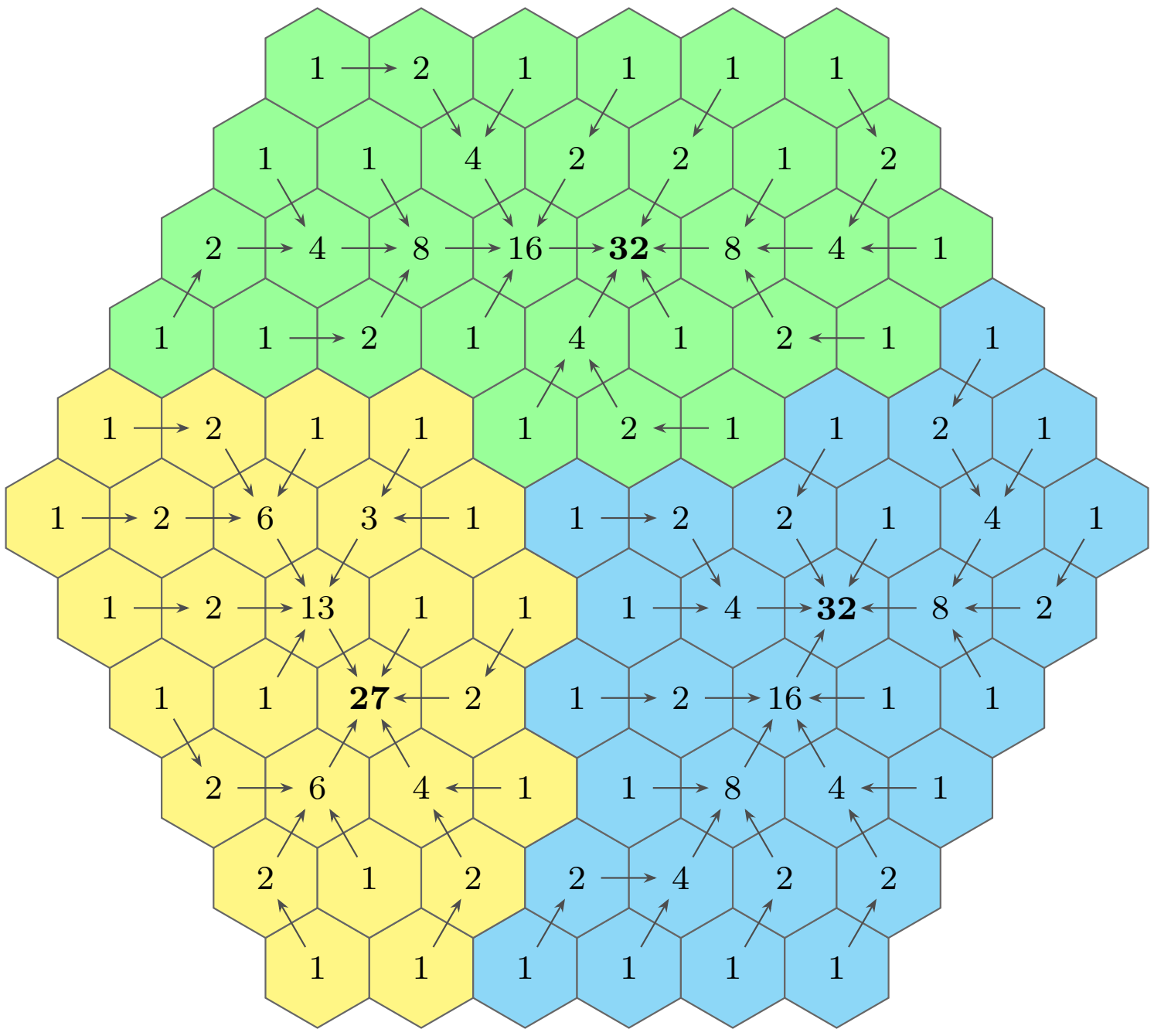}}
\caption{$\at(\cH_6)\le3$: stacks of $32$ (blue and green) and $27$ (yellow). Bold: the targets and their final stacks; other cells: size of the stack when it moves, with an arrow to the cell that absorbs it.}
\label{fig:hex6}
\end{figure}

\begin{figure}[H]
\centering
\resizebox{0.7\textwidth}{!}{\input{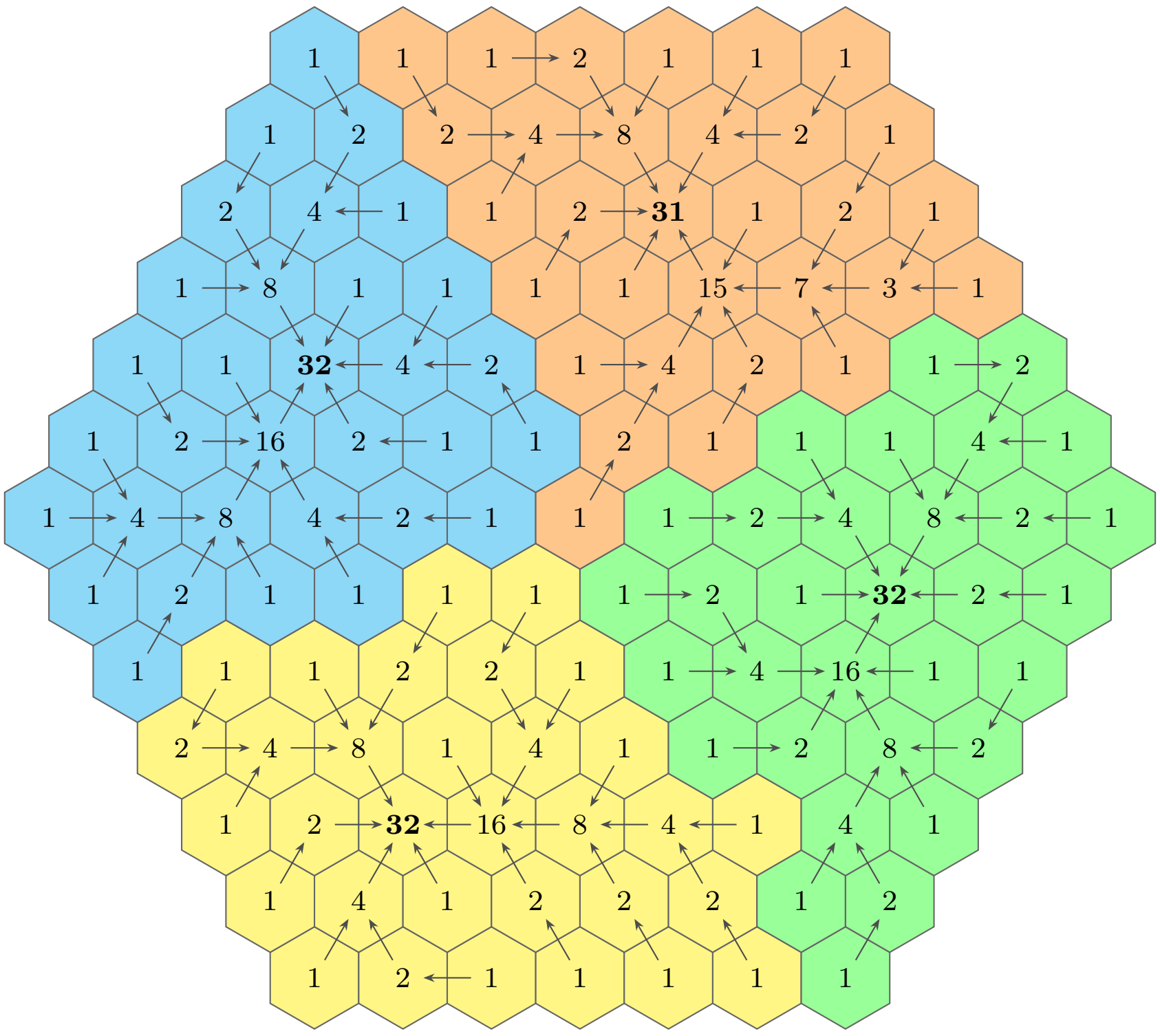}}
\caption{$\at(\cH_7)\le4$: three stacks of $32$ (yellow, blue, green) and a stack of $31$ (orange). Same conventions as in Figure~\ref{fig:hex6}.}
\label{fig:hex7}
\end{figure}

\begin{proof}
$\cH_6$ has $91>2\cdot32$ cells and $\cH_7$ has $127>3\cdot32$ cells, so the lower bounds follow from Theorem~\ref{thm:hex32full}. Figure~\ref{fig:hex6} gathers $\cH_6$ into three stacks of $32$, $32$ and $27$ tokens, on the cells $(2,1,-3)$, $(2,-3,1)$ and $(-3,1,2)$ of the third crown, and Figure~\ref{fig:hex7} gathers $\cH_7$ into stacks of $32$, $32$, $32$ and $31$ tokens, on the cells $(-4,0,4)$, $(-2,4,-2)$, $(3,-4,1)$ and $(3,1,-4)$ of the fourth crown. Each cell carries the size of its stack when it moves, and an arrow points to the cell that absorbs it. At every cell, the incoming stacks are absorbed by increasing size, and each one is at most $1$ plus the sum of the previous ones; this is checked on the figures.
\end{proof}

Since $127=4\cdot32-1$, the partition of $\cH_7$ is almost perfect: three of its stacks have the maximum size (Theorem~\ref{thm:hex32full}), and the fourth misses one token. For $\cH_6$, the joint budget does not exclude three stacks: $3\,996$ configurations of sizes and roots pass all the tests of Lemma~\ref{lem:joint} with radii at most $5$ ($339$ up to the $12$ symmetries of the hexagon). For $\cH_7$, the joint budget leaves $1\,836$ triples of roots for the three stacks of $32$ (up to symmetry), and $510$ of them admit a root for the stack of $31$. Both constructions were found by examining these configurations one by one by constraint programming (fusion forests with fixed roots and sizes), and checked by an independent move-by-move replay. Thus $\at(\cH_n)$ is known for $n\le7$: $1,1,1,2,3,3,4$.

The same method, with the roots chosen among sets invariant under a rotation of order $6$ or $3$ (or among the points of a sublattice), settles the next five boards.

\begin{proposition}\label{prop:hex810}
$\at(\cH_8)=6$, $\at(\cH_9)=7$, $\at(\cH_{10})=9$, $\at(\cH_{11})=11$ and $\at(\cH_{12})=13$. \stH
\end{proposition}

\begin{figure}[H]
\centering
\resizebox{0.9\textwidth}{!}{\input{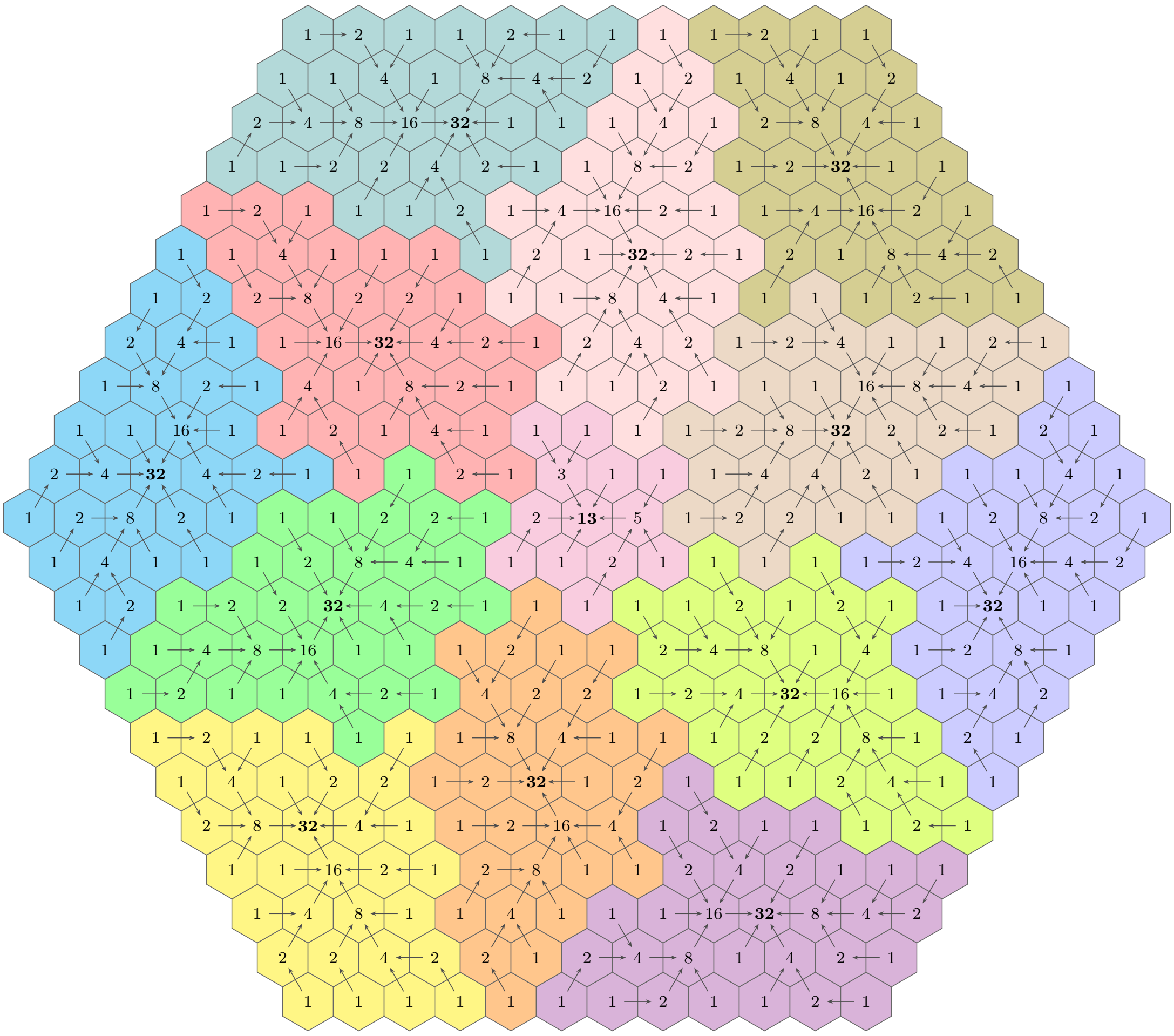}}
\caption{$\at(\cH_{12})\le13$: twelve stacks of $32$ and one of $13$ (Proposition~\ref{prop:hex810}). Same conventions as in Figure~\ref{fig:hex6}.}
\label{fig:hex12}
\end{figure}

\begin{proof}
The boards have $169>5\cdot32$, $217>6\cdot32$, $271>8\cdot32$, $331>10\cdot32$ and $397>12\cdot32$ cells. The constructions are drawn in Figures~\ref{fig:hex8} to~\ref{fig:hex12}, with the conventions of Figure~\ref{fig:hex6}:
\begin{itemize}
\item $\cH_8$: stacks $32,32,32,25,24,24$, with targets $(\pm5,\mp5,0)$, $(\pm5,0,\mp5)$, $(0,-4,4)$, $(0,3,-3)$;
\item $\cH_9$: six stacks of $32$ and one of $25$, with targets $O$ and the six rotations of $(-6,4,2)$;
\item $\cH_{10}$: stacks $32,32,32,32,32,32,30,28,21$, with targets the rotations by $120^\circ$ of $(-7,1,6)$, $(-7,6,1)$ and $(-2,-2,4)$;
\item $\cH_{11}$: nine stacks of $32$, one of $30$ and one of $13$, with targets $O$, the six rotations of $(-8,0,8)$, and $\pm(6,-3,-3)$, $\pm(2,3,-5)$;
\item $\cH_{12}$: twelve stacks of $32$ and one of $13$, with targets $O$, the six rotations of $(-6,4,2)$, and the rotations by $120^\circ$ of $(-9,1,8)$ and of $(-7,9,-2)$.\qedhere
\end{itemize}
\end{proof}

Hence $\at(\cH_n)=\lceil(3n^2-3n+1)/32\rceil$ for every $n\le12$ except $n=5$; Theorem~\ref{thm:hex-exact} below extends this to every $n\ne5$. Note how tight these partitions are: in $\cH_{12}$ all stacks but one have the maximum size $32$; $\cH_9$ misses the bound $7\cdot32=224$ by only $7$ tokens, and its targets lie on a sublattice of index $28$ (the centre and a hexagon of radius $6$).

In these partitions, the stacks of $32$ touch the boundary: a stack of $32$ fits in a ball of radius $5$ around its target, but needs far fewer than the $91$ cells of this ball.

\begin{remark}[Straight boundaries cost nothing]\label{rem:hex-side}
Let $B=\{(x,y,z):0\le z\le7\}$ be a strip of width $8$ of the hexagonal grid. The $32$ cells
$(-3,-2,5)$, $(-3,-3,6)$, $(-3,-4,7)$, $(-2,-1,3)$, $(-2,-2,4)$, $(-2,-3,5)$, $(-2,-4,6)$, $(-2,-5,7)$, $(-1,-1,2)$, $(-1,-2,3)$, $(-1,-3,4)$, $(-1,-4,5)$, $(-1,-5,6)$, $(-1,-6,7)$, $(0,0,0)$, $(0,-1,1)$, $(0,-2,2)$, $(0,-3,3)$, $(0,-4,4)$, $(0,-5,5)$, $(0,-6,6)$, $(0,-7,7)$, $(1,-1,0)$, $(1,-2,1)$, $(1,-3,2)$, $(1,-4,3)$, $(1,-5,4)$, $(2,-2,0)$, $(2,-3,1)$, $(2,-4,2)$, $(3,-3,0)$, $(3,-4,1)$
form a constructible set (with target $(0,-3,3)$), whose translates by multiples of $(4,-4,0)$ partition $B$ \stH. Thus a straight side of a board costs nothing by itself, and only the corners remain to be treated. A first idea is to add to $\cH_n$ a crown of width $32$ partitioned into stacks of $32$ (the width must be a multiple of $32$, since a crown of width $w$ has $3w(2n+w-1)$ cells), with such strips along the sides. This does not work well: with the tile above and $36$ other tiles of the strip, and in about $160$ configurations of phases, no partition of the corner regions was found. Cutting the board into three rhombi, as in Section~\ref{subsec:hex-exact}, avoids the corners altogether.
\end{remark}

\begin{figure}[H]
\centering
\resizebox{0.62\textwidth}{!}{\input{figures/fig_hex_H8}}
\caption{$\at(\cH_{8})\le6$ (Proposition~\ref{prop:hex810}). Bold: the targets and their final stacks; other cells: size of the stack when it moves, with an arrow to the cell that absorbs it.}
\label{fig:hex8}
\end{figure}

\begin{figure}[H]
\centering
\resizebox{0.7\textwidth}{!}{\input{figures/fig_hex_H9}}
\caption{$\at(\cH_{9})\le7$ (Proposition~\ref{prop:hex810}). Bold: the targets and their final stacks; other cells: size of the stack when it moves, with an arrow to the cell that absorbs it.}
\label{fig:hex9}
\end{figure}

\begin{figure}[H]
\centering
\resizebox{0.8\textwidth}{!}{\input{figures/fig_hex_H10}}
\caption{$\at(\cH_{10})\le9$ (Proposition~\ref{prop:hex810}). Bold: the targets and their final stacks; other cells: size of the stack when it moves, with an arrow to the cell that absorbs it.}
\label{fig:hex10}
\end{figure}

\begin{figure}[H]
\centering
\resizebox{0.85\textwidth}{!}{\input{figures/fig_hex_H11}}
\caption{$\at(\cH_{11})\le11$ (Proposition~\ref{prop:hex810}). Same conventions as in Figure~\ref{fig:hex6}.}
\label{fig:hex11}
\end{figure}

\section{Density $1/32$}\label{subsec:hex-density}

\begin{theorem}\label{thm:hex-tiling}
Let $P$ be the set of the following $32$ cells, labelled $0$ to $31$:
\begin{center}\footnotesize
\begin{tabular}{llll}
$0\colon(0,0,0)$ & $8\colon(-1,1,0)$ & $16\colon(1,-1,0)$ & $24\colon(1,-2,1)$\\
$1\colon(1,0,-1)$ & $9\colon(-2,1,1)$ & $17\colon(0,-1,1)$ & $25\colon(1,-3,2)$\\
$2\colon(-1,0,1)$ & $10\colon(-1,2,-1)$ & $18\colon(2,-2,0)$ & $26\colon(2,-3,1)$\\
$3\colon(-2,0,2)$ & $11\colon(-1,3,-2)$ & $19\colon(3,-3,0)$ & $27\colon(3,-4,1)$\\
$4\colon(0,1,-1)$ & $12\colon(-2,2,0)$ & $20\colon(2,-1,-1)$ & $28\colon(0,-2,2)$\\
$5\colon(1,1,-2)$ & $13\colon(-3,2,1)$ & $21\colon(3,-1,-2)$ & $29\colon(0,-3,3)$\\
$6\colon(0,2,-2)$ & $14\colon(-2,3,-1)$ & $22\colon(2,0,-2)$ & $30\colon(-1,-1,2)$\\
$7\colon(1,2,-3)$ & $15\colon(-2,4,-2)$ & $23\colon(3,0,-3)$ & $31\colon(-2,-1,3)$
\end{tabular}
\end{center}
Then $P$ is constructible, with the fusion tree in which the parent of the cell labelled $m\ge1$ is the cell labelled $m$ with its lowest binary one removed; and the translates of $P$ by the lattice $\Lambda$ generated by $(8,0,-8)$ and $(2,4,-6)$ partition the plane. Consequently $(3n^2-3n+1)/32\le\at(\cH_n)\le 3n^2/32+O(n)$. \stH
\end{theorem}

\begin{proof}
Each cell is adjacent to its parent, which can be read on the list, and the fusion tree is the binomial tree $B_5$ of Lemma~\ref{lem:profile}, so $P$ is gathered into a stack of $32$ on the cell $0$; the lateral fusion is the cell $17$, a neighbour of the root whose parent is $16$. The lattice $\Lambda$ has index $8\cdot4=32$, and one checks that the $32$ cells lie in distinct classes modulo $\Lambda$. For the upper bound, superimpose the tiling on $\cH_n$: the translates contained in $\cH_n$ give stacks of $32$, and the other cells lie within distance $10$ of the boundary (a stack of $32$ fits in a ball of radius $5$ around its root), so there are $O(n)$ of them, each forming its own stack.
\end{proof}

The tile was found by a backtracking search for an embedding of $B_5$ as a spanning tree of the torus $\mathbb{Z}^2/\Lambda$, among the lattices of index $32$ in Hermite normal form; such embeddings exist for several lattices. It was checked by an independent program (classes modulo $\Lambda$, adjacency, and a move-by-move replay of the game). Thus the density $1/32$ is attained on the hexagonal grid as on the four other lattices. The error term $O(n)$ of this simple argument is far from the truth: the next section shows that the boundary costs at most one stack.

\section{Parallelograms and the exact value}\label{subsec:hex-exact}

We write $(q,r)$ for the cell $(q,r,-q-r)$. For $m,n\ge1$, let $HP(m,n)$ be the \emph{parallelogram} $\{(q,r):0\le q<m,\ 0\le r<n\}$ of the hexagonal grid; it has $mn$ cells, and $HP(m,n)\cong HP(n,m)$. We say that $HP(m,n)$ is \emph{perfect} if it can be partitioned into $mn/32$ stacks of $32$. Two perfect parallelograms with a common side length can be juxtaposed.

\begin{lemma}[Perfect parallelograms]\label{lem:hp-perfect}
The parallelogram $HP(8,4k)$ is perfect for every $k\ge3$, $HP(16,b)$ for every even $b\ge12$, and $HP(a,32)$ for $a=8$ and every $a\ge10$. \stH
\end{lemma}

\begin{figure}[H]
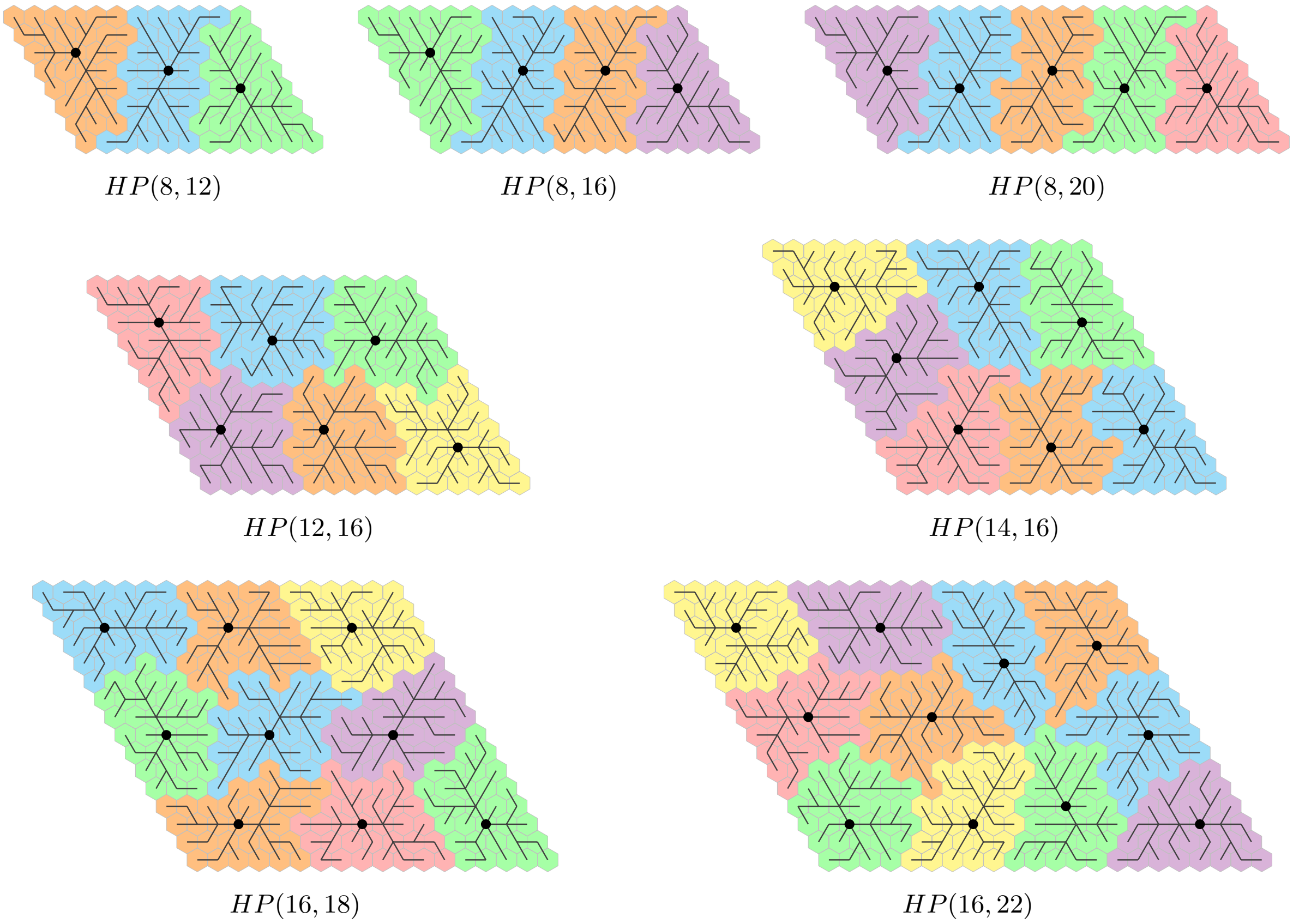

\centering
\begin{minipage}[b]{0.26\textwidth}\centering\input{figures/fig_hp_8_12}\par\smallskip\footnotesize $HP(8,12)$\end{minipage}\hfill
\begin{minipage}[b]{0.32\textwidth}\centering\input{figures/fig_hp_8_16}\par\smallskip\footnotesize $HP(8,16)$\end{minipage}\hfill
\begin{minipage}[b]{0.4\textwidth}\centering\input{figures/fig_hp_8_20}\par\smallskip\footnotesize $HP(8,20)$\end{minipage}

\bigskip
\begin{minipage}[b]{0.48\textwidth}\centering\input{figures/fig_hp_12_16}\par\smallskip\footnotesize $HP(12,16)$\end{minipage}\hfill
\begin{minipage}[b]{0.48\textwidth}\centering\input{figures/fig_hp_14_16}\par\smallskip\footnotesize $HP(14,16)$\end{minipage}

\bigskip
\begin{minipage}[b]{0.46\textwidth}\centering\input{figures/fig_hp_16_18}\par\smallskip\footnotesize $HP(16,18)$\end{minipage}\hfill
\begin{minipage}[b]{0.52\textwidth}\centering\input{figures/fig_hp_16_22}\par\smallskip\footnotesize $HP(16,22)$\end{minipage}
\caption{Perfect parallelograms, drawn with $r$ horizontal. Each colour is a stack of $32$; the segments are the edges of its fusion tree and the dot is its target. The size of a stack when it moves is the number of cells of its subtree, and each cell absorbs the stacks it receives by increasing size.}
\label{fig:hp-small}
\end{figure}

\begin{figure}[p]
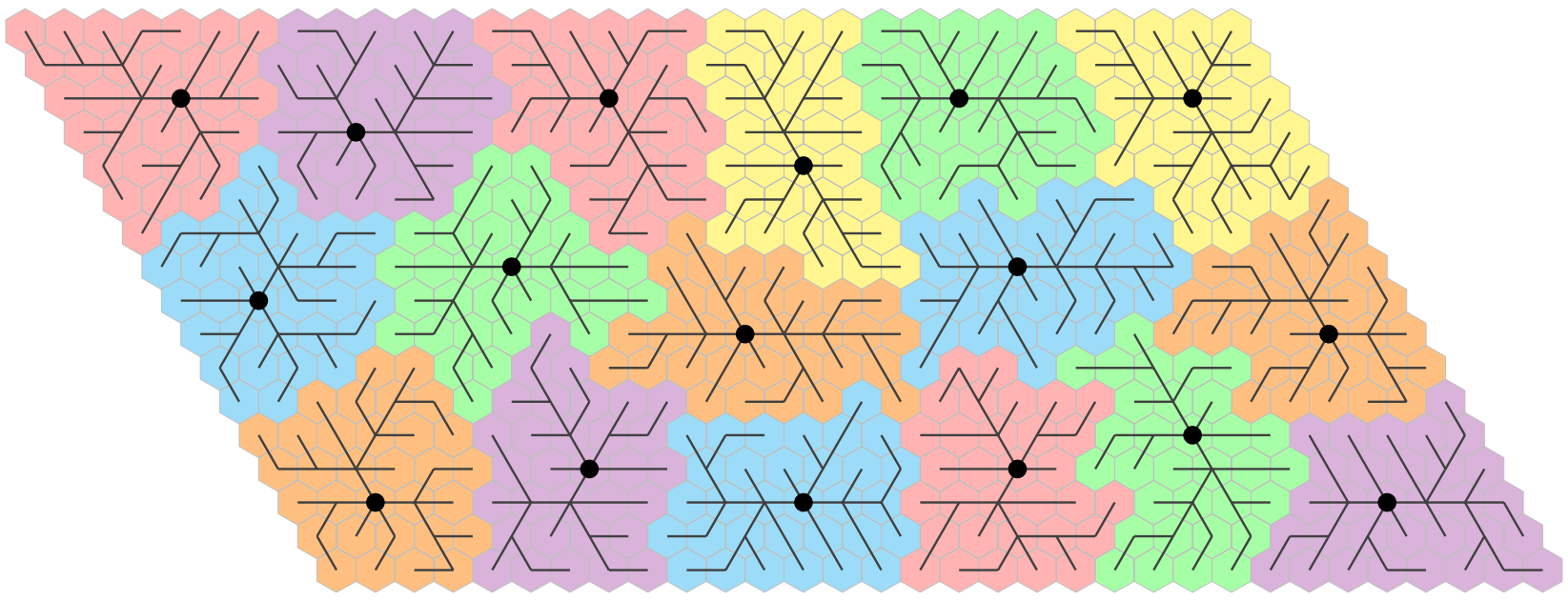

\centering
\input{figures/fig_hp_10_32}\par\smallskip{\footnotesize $HP(10,32)$}\par\medskip
\input{figures/fig_hp_11_32}\par\smallskip{\footnotesize $HP(11,32)$}\par\medskip
\input{figures/fig_hp_13_32}\par\smallskip{\footnotesize $HP(13,32)$}\par\medskip
\input{figures/fig_hp_15_32}\par\smallskip{\footnotesize $HP(15,32)$}\par\medskip
\input{figures/fig_hp_17_32}\par\smallskip{\footnotesize $HP(17,32)$}
\caption{Perfect parallelograms of length $32$. Same conventions as in Figure~\ref{fig:hp-small}.}
\label{fig:hp-32}
\end{figure}

\begin{proof}
Figure~\ref{fig:hp-small} gives perfect partitions of $HP(8,12)$, $HP(8,16)$, $HP(8,20)$, and of $HP(16,b)$ for $b=12,14,18,22$. The first three give $HP(8,4k)$ for every $k\ge3$ by juxtaposition, in particular $HP(8,32)$, and $HP(16,b)$ for $b=16,20$; since every even $b\ge24$ is a sum of integers of $\{12,14,16,18,20,22\}$, this proves the second statement, which contains $HP(12,32)$ and $HP(14,32)$. Figure~\ref{fig:hp-32} gives $HP(10,32)$, $HP(11,32)$, $HP(13,32)$, $HP(15,32)$ and $HP(17,32)$. Adding $HP(8,32)$ to $HP(8,32)$, $HP(10,32)$ and $HP(11,32)$ gives $a=16,18,19$. So all $a\in\{10,\dots,19\}$ are obtained, and every $a\ge20$ is a sum of integers of this interval.
\end{proof}

\begin{theorem}\label{thm:hp}
For all $m,n\ge11$, $\at(HP(m,n))=\lceil mn/32\rceil$. \stH\ (base partitions checked by program).
\end{theorem}

\begin{proof}
The lower bound is Theorem~\ref{thm:hex32full}. If $n\ge43$, then $HP(m,n)$ is the union of $HP(m,n-32)$ and of $HP(m,32)$, which is perfect by Lemma~\ref{lem:hp-perfect}, and $\lceil mn/32\rceil=\lceil m(n-32)/32\rceil+m$; likewise for $m$. So it suffices to treat the $528$ parallelograms with $11\le m\le n\le42$. Each of them was partitioned explicitly into $\lceil mn/32\rceil$ stacks, by cutting off perfect parallelograms and partitioning the remaining core; the $528$ partitions are in the data, and were assembled and replayed move by move by an independent program (which also replayed all $11\le m\le n<75$).
\end{proof}

The condition $m,n\ge11$ is not optimal. Theorem~\ref{thm:hp-narrow} below describes what happens on narrower parallelograms. We first treat its exceptions: three of them by hand, the three others with short certificates.

\begin{proposition}\label{prop:hp88}
$HP(8,8)$ cannot be gathered into two stacks. \stH
\end{proposition}

\begin{proof}
The cells are the pairs $(q,r)$ with $0\le q,r\le7$, and the distance is $\max(|q-q'|,|r-r'|,|q+r-q'-r'|)$. Suppose that there are only two stacks; each has $32$ tokens. Take one of them, with root $C$, and let $S$, $s$, $v$, $T'$, $u=32-v$ be as in Lemma~\ref{lem:decomp}. Since $C$ has at most six neighbours, $6v\ge31$, so $6\le v\le16$. For these values the definition of $F$ gives
\[
\kappa_2(u)+\kappa_2(v)\ge22\qquad\text{and}\qquad F(u,4)+F(v,4)\le2 .
\]
So at least $22$ cells of the stack are at distance at most $2$ from $C$ or $s$, and at most two are at distance at least $4$ from both (Remark~\ref{rem:joint-inside}).

\emph{The roots.} In the plane, the balls of radius $2$ around two adjacent cells cover together $19+5=24$ cells, so at most two of these are outside the board. If a root has $q=1$, three cells of its ball have $q=-1$, namely $(-1,r)$, $(-1,r+1)$ and $(-1,r+2)$, and there are more of them if $q=0$. The three other sides are treated in the same way. So the two pairs of roots, one for each stack, lie in the square $2\le q,r\le5$.

\emph{The corners.} Call a cell \emph{far} if it is at distance at least $4$ from the four roots; there are at most four far cells. The cells $(0,0)$ and $(7,7)$ are far. The cells $(0,1)$ and $(1,0)$ are far unless $(2,2)$ is a root, and $(6,7)$ and $(7,6)$ are far unless $(5,5)$ is a root. If neither $(2,2)$ nor $(5,5)$ is a root, there are six far cells, a contradiction.

Suppose that both are roots. They belong to two different pairs, and up to the reflection $(q,r)\mapsto(r,q)$ the first pair is $\{(2,2),(2,3)\}$. The cells at distance at most $3$ from this pair have $q\le5$ and $r\le6$; those at distance at most $3$ from the other pair, which is $\{(5,5),(5,4)\}$ or $\{(5,5),(4,5)\}$, have $q\ge1$ and $r\ge1$. So $(0,7)$, $(7,0)$ and $(6,0)$ are far as well, which makes five far cells.

By the central symmetry, there remains the case where $(2,2)$ is a root and $(5,5)$ is not. Then $(0,0)$, $(7,7)$, $(6,7)$ and $(7,6)$ are the four far cells. The pair of $(2,2)$ is $\{(2,2),(2,3)\}$ or $\{(2,2),(3,2)\}$, and the cells at distance at most $3$ from it have $q\le6$ and $r\le6$. So $(0,7)$ and $(7,0)$ are at distance at most $3$ from the other pair. A root at distance at most $3$ from $(0,7)$ has $q\le3$ and $r\ge4$, and a root at distance at most $3$ from $(7,0)$ has $q\ge4$ and $r\le3$. Since the two roots of the pair are adjacent, they are $(3,4)$ and $(4,3)$. But then $(5,7)$ is a fifth far cell.
\end{proof}

For the next boards we use the same tools on three stacks. The cells of $HP(m,n)$ are the pairs $(q,r)$ with $0\le q<m$ and $0\le r<n$, written $qr$ when no confusion is possible. Let us recall what is needed. $F(t,j)$ is the number of $x<t$ whose binary expansion has at least $j$ digits $1$; a stack of $t$ tokens has at most $F(t,j)$ cells at distance at least $j$ from its root (Lemma~\ref{lem:profile}). A stack of $t\le32$ tokens is the union of a stack $T'$ of $u$ tokens with root $C$ and a stack $S$ of $v$ tokens with root $s$ adjacent to $C$, where $u+v=t$ and $v\le t/2$ (Lemma~\ref{lem:decomp}); moreover $v\ge(t-1)/6$, since $C$ has at most six neighbours. In the next two proofs, the \emph{depth} of a cell is its distance to the root of its part. We use the following facts, read on the values of $F$.
\begin{itemize}
\item[(F1)] Every depth is at most $4$, and at most two cells have depth $4$. If two cells of the same part have depth $4$, this part has at least $24$ tokens; if it is the part of $C$, the children of $C$ in $T'$ (at most five) have at most $1,2,4,v,v$ tokens, so $u\le8+2v$ and $v\ge8$. If each part has a cell of depth $4$, then $u=v=16$. In both cases $t=32$.
\item[(F2)] The number of cells at distance at most $2$ from $\{C,s\}$ is at least $20$ if $t\ge26$ and at least $22$ if $t=32$.
\item[(F3)] A root with $\delta$ free neighbours gathers at most $2^\delta$ tokens. A cell of a side of the board which is not a corner has four neighbours, so if $C$ and $s$ are on the same side, then $t\le8+8=16$.
\end{itemize}
In the plane, the balls of radius $2$ around two adjacent cells cover together $24$ cells: $19$ for the first one and $5$ more. If $C$ and $s$ both have $q=1$, four of them have $q=-1$, so at most $20$ remain. If one has $q=0$ and the other $q=1$, at most $17$ remain. The same holds near the other sides.

\begin{proposition}\label{prop:hp910}
$HP(9,10)$ cannot be gathered into three stacks. \stH\end{proposition}
\begin{proof}
Mark the ten cells of the four groups
\[A=\{00,01,10\},\quad B=\{08,09\},\quad A'=\{89,88,79\},\quad B'=\{81,80\}.\]
The half turn $(q,r)\mapsto(8-q,9-r)$ exchanges $A$ and $A'$, $B$ and $B'$. We show that a stack contains at most three marked cells. Then three stacks contain at most nine of them, a contradiction. Since the board has $90$ cells, each of the three stacks has $t\ge26$ tokens.

Two cells of the same stack at distance $D$ have depths of sum at least $D-1$. This gives the following lower bounds for the sum of the depths:
\begin{center}\begin{tabular}{c|cccc}&$08$&$09$&$81$&$80$\\\hline$00$&$7$&$8$&$8$&$7$\\$01$&$6$&$7$&$7$&$7$\\$10$&$7$&$8$&$7$&$6$\end{tabular}\qquad\begin{tabular}{c|cc}&$81$&$80$\\\hline$08$&$7$&$7$\\$09$&$7$&$8$\end{tabular}\end{center}
The cells of $A$ and those of $A'$ are at distance at least $15$, so no stack meets both. A root at distance at most $4$ from a cell of $A$ has $q+r\le5$; from a cell of $B$, $q\le4$ and $r\ge4$; from a cell of $B'$, $q\ge4$ and $r\le5$. If a stack meets $A$, $B$ and $B'$, one of its two roots is at distance at most $4$ from cells of two of these groups. For $A$ and $B$ it has $q\le1$, and the other root, near $B'$, has $q\ge4$; for $A$ and $B'$ it has $r\le1$, and the other root has $r\ge4$; for $B$ and $B'$ it has $q=4$ and $r\ge4$, and the other root has $q+r\le5$. In each case the two roots are not adjacent. So a stack meets at most two groups, and by the half turn there are three cases left: $B\cup B'$, $A\cup B$ and $A\cup B'$. Suppose that a stack contains four marked cells.

\emph{Case $B\cup B'$.} The cells $09$ and $80$ have depth $4$, so $08$ and $81$ have depth at most $3$, and the sum of their depths is at least $7$, a contradiction.

\emph{Case $A\cup B$.} Suppose first that the stack contains $B$ and two cells of $A$. One of these two cells is $00$ or $10$; it has depth $4$, and $09$ too. So the two other cells, $08$ and one cell of $A$, have depth $3$ and this cell is $01$. (If the two cells of $A$ are $00$ and $10$, three cells have depth $4$.) The root near $08$ has $q\le3$, $r\ge5$, and the root near $01$ has $q+r\le4$; since they are adjacent, they are $05$ and $04$, which contradicts (F3).

Otherwise the stack contains $A$ and one cell of $B$. If it is $09$, the cells $00$, $10$ and $09$ have depth $4$, a contradiction. So it is $08$. If $08$ has depth at most $3$, then $00$ has depth $4$ and the roots are again $05$ and $04$. If $08$ has depth $4$, at least one of the cells $00$ and $10$ has depth $3$. The root near this cell has $q+r\le4$, and is not $04$, which is at distance $4$ from both; the root near $08$ has $q\le4$, $r\ge4$. So the roots are $\{03,04\}$, excluded by (F3), or $\{13,04\}$, with only $17$ cells at distance at most $2$, or $\{13,14\}$. In the last case $00$ and $08$ have depth $4$ with respect to $13$ and to $14$, so $t=32$, but only $20$ cells are at distance at most $2$. This contradicts (F2).

\emph{Case $A\cup B'$.} Here is what a root $(q,r)$ satisfies: at distance at most $4$ from $81$ or $80$, $q\ge4$; at most $3$, $q\ge5$; at distance at most $3$ from $00$ or $01$, $q\le3$; at distance at most $4$ from $00$, $q+r\le4$; at distance at most $3$ from $10$, $q+r\le4$.

(a) The stack contains $B'$, $00$ and another cell $a$ of $A$. Then $00$ and $81$ have depth $4$, so $80$ and $a$ have depth $3$. The root near $80$ has $q\ge5$, so the root near $a$ has $q\ge4$; hence $a=10$ and the roots are $40$ and $50$, which contradicts (F3).

(b) It contains $B'$, $01$ and $10$ but not $00$. If $01$ has depth at most $3$, then $80$ and $81$ have depth $4$ and $10$ has depth $3$. The roots have $q=3$ and $q=4$; the second one is at distance $4$ from $81$, so it is not $40$, and the first one, near $01$, is $30$ or $31$. So they are $31$ and $41$. Both cells $80$ and $81$ belong to the part of $41$, which has at least $24$ tokens. The part of $31$ has at most $8$ tokens, so at most one cell of depth $3$; but $01$ and $10$ are at distance $4$ from $41$, a contradiction. If $01$ has depth $4$, there is one other cell of depth $4$, and it is $10$ or $81$; so $80$ has depth $3$ and its root has $q\ge5$, $r\le3$. The root near $01$ is adjacent to it, and is $40$ or $41$. The pairs are $\{40,50\}$, excluded by (F3), $\{41,50\}$, with only $17$ cells at distance at most $2$, and $\{41,51\}$. For the last one, $01$ and $10$ are at distance $4$ from $41$ and $5$ from $51$, so the part of $41$ has at least $24$ tokens. But $80$ and $81$ then have depth $3$ in the other part, which has at most $8$ tokens, a contradiction.

(c) It contains $A$ and $81$ only. Then $00$ and $81$ have depth $4$ and $01$, $10$ have depth $3$. As in (b), the roots are $31$ and $41$, and the cells $00$ and $81$ are in different parts. So $t=32$, but only $20$ cells are at distance at most $2$.

(d) It contains $A$ and $80$ only. If $80$ has depth at most $3$, its root has $q\ge5$, and $00$ has depth $4$, so the roots are $40$ and $50$, excluded by (F3). If $80$ has depth $4$, one of the cells $00$ and $01$ has depth $3$, so the roots have $q=3$ and $q=4$, and the first one is $30$ or $31$. The pairs are $\{30,40\}$, excluded by (F3), $\{31,40\}$, with only $17$ cells at distance at most $2$, and $\{31,41\}$; in the last case $00$ and $80$ have depth $4$ in different parts, so $t=32$ with only $20$ cells at distance at most $2$.
\end{proof}

\begin{proposition}\label{prop:hp99}
$HP(9,9)$ cannot be gathered into three stacks. \stH\end{proposition}
\begin{proof}
The board has $81$ cells, so three stacks would each have $t\ge17$ tokens. The symmetries of the board are generated by $(q,r)\mapsto(r,q)$ and $(q,r)\mapsto(8-q,8-r)$. Every cell of a stack is at distance at most $4$ from one of the two roots. We show first that some sets of cells are not contained in a stack.

(1) \emph{$\{00,08\}$ and $\{00,18\}$.} A root at distance at most $4$ from $00$ has $q+r\le4$; a root at distance at most $4$ from $08$ has $q\le4$, $r\ge4$; from $18$, $q\le5$, $r\ge4$ and $q+r\ge5$. So the two roots are $\{03,04\}$, $\{04,05\}$, $\{04,13\}$, $\{04,14\}$ or $\{13,14\}$. The first two contradict (F3). For the three others, $00$ and the second cell both have depth $4$, so $t=32$ and at least $22$ cells are at distance at most $2$ from the roots. There are at most $17$ such cells for $\{04,13\}$ and $\{04,14\}$, and at most $20$ for $\{13,14\}$, a contradiction.

(2) \emph{$\{00,07,70\}$.} One of the two roots is at distance at most $4$ from two of these cells. If it is near $00$ and $07$, it has $q+r\le4$ and $r\ge3$, so $q\le1$; the other one, near $70$, has $q\ge3$. The case of $00$ and $70$ is symmetric. If it is near $07$ and $70$, it has $q,r\ge3$, so $q+r\ge6$, and the other one, near $00$, has $q+r\le4$. The two roots are never adjacent.

(3) \emph{$\{00,70,06\}$.} The roots near $00$, $70$ and $06$ satisfy respectively $q+r\le4$; $q\ge3$ and $r\le4$; $q\le4$ and $r\ge2$. No cell satisfies the three conditions. The two roots satisfy them together only if they are $\{22,31\}$, $\{22,32\}$ or $\{31,32\}$, and then the three cells have depth $4$, a contradiction.

(4) \emph{$\{08,80,18,70\}$.} Each of $08$, $18$ is at distance $8$ from each of $80$, $70$, so the sum of their depths is at least $7$. Since at most two cells have depth $4$, up to the half turn $08$ and $18$ have depth $3$ and $80$, $70$ have depth $4$. The root near $08$ has $q\le3$ and $r\ge5$, the root near $80$ has $q\ge4$ and $r\le4$, so they are $35$ and $44$. Both cells $80$ and $70$ are in the part of $44$, which has at least $24$ tokens. Then $08$ and $18$, at distance $4$ from $44$, have depth $3$ in the other part, which has at most $8$ tokens; but $F(8,3)=1$, a contradiction.

\emph{The corners.} Suppose that there are three stacks. By (1) and its images, the only two corners that may be in the same stack are $08$ and $80$. So the stacks are $P\ni00$, $Q\ni88$ and $R\ni08,80$. By the images of (1), $18,81\notin P$ and $07,70\notin Q$. By (2), $07$ and $70$ are not both in $P$, so $R$ contains one of them; in the same way $R$ contains $18$ or $81$. By (4) and its image by the transposition, $R$ contains neither $\{18,70\}$ nor $\{07,81\}$. So, up to the transposition,
\[07,18\in R,\qquad 70\in P,\qquad 81\in Q .\]

\emph{The stack $R$.} The cell $80$ is at distance $8$ from $08$, $07$ and $18$. At most two cells have depth $4$, so $80$ has depth $4$ and at least two of the cells $08$, $07$, $18$ have depth $3$. The root near $80$ has $q\ge4$, $r\le4$, and a root at distance at most $3$ from two of the cells $08,07,18$ has $q\le3$, $r\ge5$. (If these two cells had different roots, the root $(q,r)$ with $q\ge4$, $r\le4$ would be at distance at most $3$ from one of them, which is not the case.) So the roots of $R$ are $44$ and $35$.

By (3), $06\notin P$, and $06$ is at distance $10$ from $88$, so $06\notin Q$. Hence $06\in R$ and, by the symmetry $(q,r)\mapsto(8-r,8-q)$, which preserves $R$ and exchanges $P$ and $Q$, also $28\in R$. The five cells $08,07,18,06,28$ are at distance $3$ from $35$ and $4$ from $44$, and $80$ is at distance $4$ from $44$ and $5$ from $35$. If the part of $44$ had two cells of depth $4$, the other one would have at most $8$ tokens, and at most one cell of depth $3$: impossible. So the five cells are in the part of $35$. Since $F(v,3)\ge5$ only for $v\ge16$, and the part of $44$ also has at least $16$ tokens, $R$ has $32$ tokens, and since $F(16,3)=5$ and $F(16,4)=1$ these six cells are the only ones at such depths. So $05$, which is at distance $3$ from $35$ and $4$ from $44$, is not in $R$, and neither is $38$.

\emph{Conclusion.} The cell $05$ is at distance $11$ from $88$, so $05\in P$. We show that two of the three cells $00$, $05$, $70$ of $P$ have depth $4$. Otherwise two of them have depth at most $3$. A root at distance at most $3$ from $00$ has $q+r\le3$; from $05$, $q\le3$ and $r\ge2$; from $70$, $q\ge4$, $r\le3$.
\begin{itemize}
\item If they are $00$ and $05$, the root near $70$ has $q\ge3$, $r\le4$. If one root is near both $00$ and $05$, it has $q\le1$. If not, one of the two roots is also the one near $70$: near $00$ it is $30$, whose neighbours have $r\le1$; near $05$ it has $q=3$, $r\ge2$, and the other one would have $q+r\le3$. Each time the roots are not adjacent.
\item If they are $00$ and $70$, the roots are $30$ and $40$, which contradicts (F3).
\item If they are $05$ and $70$, the roots have $q=3$, $r\ge2$ and $q=4$, $r\ge1$, so none is at distance at most $4$ from $00$.
\end{itemize}
So $P$ has $32$ tokens by (F1). By the symmetry $(q,r)\mapsto(8-r,8-q)$, $Q$ contains $38$ and has $32$ tokens. The three stacks have $96$ tokens, but the board has $81$ cells.
\end{proof}

\emph{Tables of weights.} For the three other exceptional boards we have no proof by hand, but short certificates. Split a stack into $C$ and $s$ as above, and possibly split again the largest part, by removing its largest child. A part of $x$ tokens has at most $F(x,j)$ cells at distance at least $j$ from its root. For a given table of weights, the largest weight of a set of $t$ cells satisfying these conditions is computed exactly by a minimum cost flow, for each position of the roots and each choice of the sizes.

\begin{proposition}\label{prop:hp1016}
$HP(10,16)$ cannot be gathered into five stacks. \stV\end{proposition}
\begin{proof}
The five stacks would all have $32$ tokens. The weights of the following table have sum $716$. A stack of $32$ tokens has weight at most $142$ ($6\,698$ cases with two roots), and $5\cdot142=710<716$. The table is invariant under the half turn; a dot is a $0$.
\end{proof}
\begin{center}\footnotesize$\setlength{\arraycolsep}{3pt}\begin{array}{r|rrrrrrrrrrrrrrrr}
q\backslash r&0&1&2&3&4&5&6&7&8&9&10&11&12&13&14&15\\\hline\rule{0pt}{2.3ex}
0&29&23&\cdot&\cdot&\cdot&11&12&11&29&17&2&1&1&9&16&29\\
1&29&11&3&3&\cdot&\cdot&1&11&17&1&\cdot&1&\cdot&6&6&27\\
2&8&\cdot&1&\cdot&\cdot&\cdot&\cdot&1&1&\cdot&\cdot&\cdot&\cdot&\cdot&\cdot&12\\
3&\cdot&\cdot&\cdot&\cdot&\cdot&\cdot&11&1&1&\cdot&\cdot&\cdot&\cdot&\cdot&1&11\\
4&\cdot&\cdot&\cdot&\cdot&\cdot&1&1&1&1&\cdot&\cdot&\cdot&\cdot&\cdot&\cdot&\cdot\\
5&\cdot&\cdot&\cdot&\cdot&\cdot&\cdot&\cdot&1&1&1&1&\cdot&\cdot&\cdot&\cdot&\cdot\\
6&11&1&\cdot&\cdot&\cdot&\cdot&\cdot&1&1&11&\cdot&\cdot&\cdot&\cdot&\cdot&\cdot\\
7&12&\cdot&\cdot&\cdot&\cdot&\cdot&\cdot&1&1&\cdot&\cdot&\cdot&\cdot&1&\cdot&8\\
8&27&6&6&\cdot&1&\cdot&1&17&11&1&\cdot&\cdot&3&3&11&29\\
9&29&16&9&1&1&2&17&29&11&12&11&\cdot&\cdot&\cdot&23&29\\
\end{array}$\end{center}

\begin{proposition}\label{prop:hp811}
$HP(8,11)$ cannot be gathered into three stacks. \stV\end{proposition}
\begin{proof}
Three stacks would have $88=32+32+24$ cells, so sizes from $24$ to $32$. Two cells of a stack are at distance at most $9$. The corner $00$ is at distance $10$ from $0{,}10$ and $17$ from $7{,}10$, and $70$ is at distance $10$ from $0{,}10$ and from $7{,}10$. So the only corners that may be together are $00$ and $70$, or $0{,}10$ and $7{,}10$. There are four corners and three stacks, so up to the half turn one stack $P$ contains $00$ and $70$, and there are two cases.

\emph{Case 1: a second stack $Q$ contains $0{,}10$ and $7{,}10$.} Take the $26$ marked cells of the first table. The largest number of marked cells in a stack, for each size, is as follows (the other sizes are impossible for $P$ and $Q$).
\begin{center}\begin{tabular}{l|ccccccccc}
$t$&24&25&26&27&28&29&30&31&32\\\hline\rule{0pt}{2.5ex} $P$, $Q$&4&4&5&&&&&&7\\third stack&11&11&11&11&12&12&12&13&14\end{tabular}\end{center}
For three sizes of sum $88$, the total is at most $25<26$.

\emph{Case 2: $0{,}10\in Q$ and $7{,}10\in R$.} With the second table, of sum $92$, the bounds are as follows.
\begin{center}\begin{tabular}{l|ccccccccc}
$t$&24&25&26&27&28&29&30&31&32\\\hline\rule{0pt}{2.5ex} $P$&4&4&5&&&&&&12\\$R$&34&34&38&34&38&38&38&38&42\\$Q$&37&37&38&39&41&41&41&42&45\end{tabular}\end{center}
For three sizes of sum $88$, the total is at most $91<92$. In both cases three roots are used, with $472\,614$ positions and sizes (15 seconds).
\end{proof}
\begin{center}\footnotesize$\setlength{\arraycolsep}{3pt}\begin{array}{r|rrrrrrrrrrr}
q\backslash r&0&1&2&3&4&5&6&7&8&9&10\\\hline\rule{0pt}{2.3ex}
0&\cdot&1&1&1&1&1&1&1&1&1&\cdot\\
1&1&\cdot&\cdot&\cdot&1&\cdot&1&1&\cdot&\cdot&\cdot\\
2&\cdot&\cdot&\cdot&\cdot&\cdot&\cdot&\cdot&\cdot&\cdot&\cdot&\cdot\\
3&\cdot&\cdot&\cdot&\cdot&\cdot&\cdot&\cdot&\cdot&\cdot&\cdot&\cdot\\
4&\cdot&\cdot&\cdot&\cdot&\cdot&\cdot&\cdot&\cdot&\cdot&\cdot&\cdot\\
5&\cdot&\cdot&\cdot&\cdot&1&\cdot&\cdot&\cdot&\cdot&\cdot&\cdot\\
6&\cdot&\cdot&\cdot&1&\cdot&\cdot&1&\cdot&\cdot&\cdot&1\\
7&\cdot&1&1&1&1&1&1&1&1&1&\cdot\\
\end{array}$\qquad$\setlength{\arraycolsep}{3pt}\begin{array}{r|rrrrrrrrrrr}
q\backslash r&0&1&2&3&4&5&6&7&8&9&10\\\hline\rule{0pt}{2.3ex}
0&\cdot&1&1&1&1&2&4&4&4&4&\cdot\\
1&1&\cdot&\cdot&\cdot&1&1&4&\cdot&\cdot&4&4\\
2&\cdot&\cdot&\cdot&\cdot&1&\cdot&\cdot&\cdot&\cdot&\cdot&2\\
3&\cdot&\cdot&\cdot&\cdot&\cdot&\cdot&\cdot&\cdot&\cdot&1&1\\
4&\cdot&\cdot&\cdot&\cdot&\cdot&\cdot&\cdot&\cdot&\cdot&\cdot&1\\
5&\cdot&\cdot&\cdot&\cdot&2&\cdot&\cdot&\cdot&\cdot&\cdot&1\\
6&\cdot&\cdot&2&4&\cdot&\cdot&2&\cdot&\cdot&\cdot&4\\
7&\cdot&4&4&4&4&2&4&4&4&4&\cdot\\
\end{array}$\end{center}

\begin{proposition}\label{prop:hp917}
$HP(9,17)$ cannot be gathered into five stacks, so $\at(HP(9,17))=6$. \stV\end{proposition}
\begin{proof}
Five stacks would have $153$ tokens, so each one has at least $25$ tokens. The weights of the following table have sum $56$, and a stack of $25$ to $32$ tokens has weight at most $11$ ($46\,210$ cases with two roots). But $5\cdot11=55<56$. Six stacks are enough, by juxtaposition of $HP(9,6)$ and $HP(9,11)$ ($2+4$ stacks).
\end{proof}
\begin{center}\footnotesize$\setlength{\arraycolsep}{3pt}\begin{array}{r|rrrrrrrrrrrrrrrrr}
q\backslash r&0&1&2&3&4&5&6&7&8&9&10&11&12&13&14&15&16\\\hline\rule{0pt}{2.3ex}
0&1&2&2&\cdot&\cdot&\cdot&1&1&2&2&1&1&\cdot&1&1&2&2\\
1&2&2&\cdot&\cdot&\cdot&\cdot&\cdot&1&1&\cdot&\cdot&\cdot&\cdot&\cdot&\cdot&1&1\\
2&\cdot&\cdot&\cdot&\cdot&\cdot&\cdot&\cdot&\cdot&\cdot&\cdot&\cdot&\cdot&\cdot&\cdot&\cdot&\cdot&1\\
3&\cdot&\cdot&\cdot&\cdot&\cdot&\cdot&\cdot&\cdot&\cdot&\cdot&\cdot&\cdot&\cdot&\cdot&\cdot&\cdot&\cdot\\
4&\cdot&\cdot&\cdot&\cdot&\cdot&\cdot&\cdot&\cdot&\cdot&\cdot&\cdot&\cdot&\cdot&\cdot&\cdot&\cdot&\cdot\\
5&\cdot&\cdot&\cdot&\cdot&\cdot&\cdot&\cdot&\cdot&\cdot&\cdot&\cdot&\cdot&\cdot&\cdot&\cdot&\cdot&\cdot\\
6&1&\cdot&\cdot&\cdot&\cdot&\cdot&\cdot&\cdot&\cdot&\cdot&\cdot&\cdot&\cdot&\cdot&\cdot&\cdot&\cdot\\
7&1&1&\cdot&\cdot&\cdot&\cdot&\cdot&\cdot&1&1&\cdot&\cdot&\cdot&\cdot&\cdot&2&2\\
8&2&2&1&1&\cdot&1&1&2&2&1&1&\cdot&\cdot&\cdot&2&2&1\\
\end{array}$\end{center}

These tables were found by one program and checked by another one, written separately. For $HP(8,11)$ and $HP(10,16)$ they replace the exhaustive searches of an earlier version of this text.

\begin{theorem}[Narrow parallelograms]\label{thm:hp-narrow}
Let $6\le m\le10$ and $n\ge m$. Then $\at(HP(m,n))=\lceil mn/32\rceil$ in each of the following cases: \stH\ (partitions checked by program)
\begin{enumerate}
\item $m=6$ or $m=7$, for every $n$;
\item $m=8$, for every $n$ except $n=8$ and $n=11$;
\item $m=9$, for $11\le n\le44$, except $n=17$, and except possibly for $n\in\{24,31,32,38,39\}$;
\item $m=10$, for every $n$ except $n=16$, and except possibly for $n=22$.
\end{enumerate}
The six boards $HP(8,8)$, $HP(8,11)$, $HP(9,9)$, $HP(9,10)$, $HP(9,17)$ and $HP(10,16)$ need exactly one stack more than the volume bound. Their values are $3$, $4$ and $4$ for $HP(8,8)$, $HP(9,9)$ and $HP(9,10)$ \stH, and $4$, $6$ and $6$ for $HP(8,11)$, $HP(9,17)$ and $HP(10,16)$ \stV.

On the contrary, for each $m\le4$, $\at(HP(m,n))>\lceil mn/32\rceil$ for every large $n$. \stH
\end{theorem}

\begin{proof}
The lower bound is Theorem~\ref{thm:hex32full}. For the upper bound, the parallelograms $HP(6,16)$, $HP(7,32)$, $HP(8,12)$ and $HP(10,32)$ are perfect. If $HP(m,p)$ is perfect, a partition of $HP(m,n)$ into $\lceil mn/32\rceil$ stacks gives one of $HP(m,n+p)$ into $\lceil m(n+p)/32\rceil$ stacks. So it suffices to treat $6\le n\le21$ for $m=6$; $7\le n\le38$ for $m=7$; $n=9$, $10$ and $12\le n\le23$ for $m=8$; $10\le n\le41$ with $n\ne16,22$, and $n=48,54$, for $m=10$; and the values of the statement for $m=9$. These partitions are in the data, except the following ones, which are juxtapositions of two boards already obtained or given in the data (we write $n=n_1+n_2$ for the cut of $HP(m,n)$ into $HP(m,n_1)$ and $HP(m,n_2)$):
\begin{itemize}
\item $m=7$: $33=6+27$, $35=8+27$, $36=9+27$, $38=6+32$;
\item $m=8$: $18=6+12$, $22=6+16$, $23=7+16$;
\item $m=9$: $33=5+28$, $34=6+28$, $35=7+28$, $36=6+30$, $37=7+30$, $40=5+35$, $41=6+35$, $42=7+35$, $43=6+37$, $44=7+37$;
\item $m=10$: $34=6+28$, $36=5+31$, $37=5+32$, $38=6+32$, $39=5+34$, $40=5+35$, $41=6+35$, $54=19+35$.
\end{itemize}

\emph{Exceptions.} The lower bounds are Propositions~\ref{prop:hp88}, \ref{prop:hp910}, \ref{prop:hp99}, \ref{prop:hp1016}, \ref{prop:hp811} and~\ref{prop:hp917}. The values of $HP(8,11)$, $HP(9,9)$ and $HP(9,10)$ were first announced by E.~Mitchell (personal communication); the proofs given here are ours. Partitions with one more stack are in the data; for $HP(9,17)$, juxtapose $HP(9,6)$ and $HP(9,11)$ ($2+4$ stacks).

\emph{Width at most $4$.} In a strip of width $4$, a ball of radius $3$ has at most $6+7+6+5=24$ cells, whereas $\kappa_3(27)=25$. So a stack has at most $26$ tokens there, and also in narrower strips; hence $\at(HP(m,n))\ge mn/26$.
\end{proof}

Between the widths $4$ and $6$, the width $5$ has its own density.

\begin{theorem}[Width $5$]\label{thm:hp5}
$\at(HP(5,n))=\lceil n/6\rceil$ for every $n\ge7$. \stH\ for the partitions, \stX\ for the lower bound
\end{theorem}

\begin{proof}
In a strip of width $5$ a stack can have $32$ tokens, but such stacks cannot fill the strip.

\emph{Upper bound.} We have partitions of $HP(5,n)$ into two stacks for $7\le n\le12$ and of $HP(5,18)$ into three stacks (in the data); the other lengths follow by juxtaposition.

\emph{Lower bound.} Give to a stack of $t$ tokens the \emph{gain} $t-30$, at most $2$. A partition into $k$ stacks has total gain $5n-30k$, so we have to show that the total gain is never positive.

Order the stacks of a partition so that each one contains the first cell which is not yet covered, column by column. Suppose that the total gain is positive, and cut the sequence where the partial sum is minimum for the last time. After this cut, all the partial sums counted from the cut are positive.

(1) \emph{End of the sequence.} A program explores all the sequences of stacks whose partial sums are all positive, starting from an arbitrary set of covered cells (the cells of the $11$ columns that follow the first empty cell are considered as unknown, because a stack of at most $32$ tokens has width at most $11$). The set of the states becomes stable after five steps, and the gain is never more than $8$. So the minimum partial sum is at least $-7$.

(2) \emph{Beginning.} From the clean left end, the program explores all the sequences whose partial sums $\sigma$ all satisfy $\sigma\ge-7$. These sums are never more than $4$, so only stacks of at least $19$ tokens are used: the first stack of at most $18$ tokens would have a gain of at most $-12$, and the partial sum would fall from at most $4$ to at most $-8$. There are $3\,207\,020$ such stacks up to translation. The exploration ends, and a clean right end is never reached with a positive gain.
\end{proof}
Two programs, with two different orders of the cells, give this result. They find respectively $5\,099\,858$ and $13\,393\,342$ states in step (2). The second one recomputes the list of stacks and runs in one minute. No weighting of the rows can prove the result: with the true list of stacks, it gives only the slope $5/32$.

\begin{theorem}\label{thm:hex-exact}
For every $n\ne5$,
\[
\at(\cH_n)=\left\lceil\frac{3n^2-3n+1}{32}\right\rceil,
\]
and $\at(\cH_5)=3$. In particular, the boundary of $\cH_n$ costs at most one stack. \stH\ (base partitions checked by program)
\end{theorem}

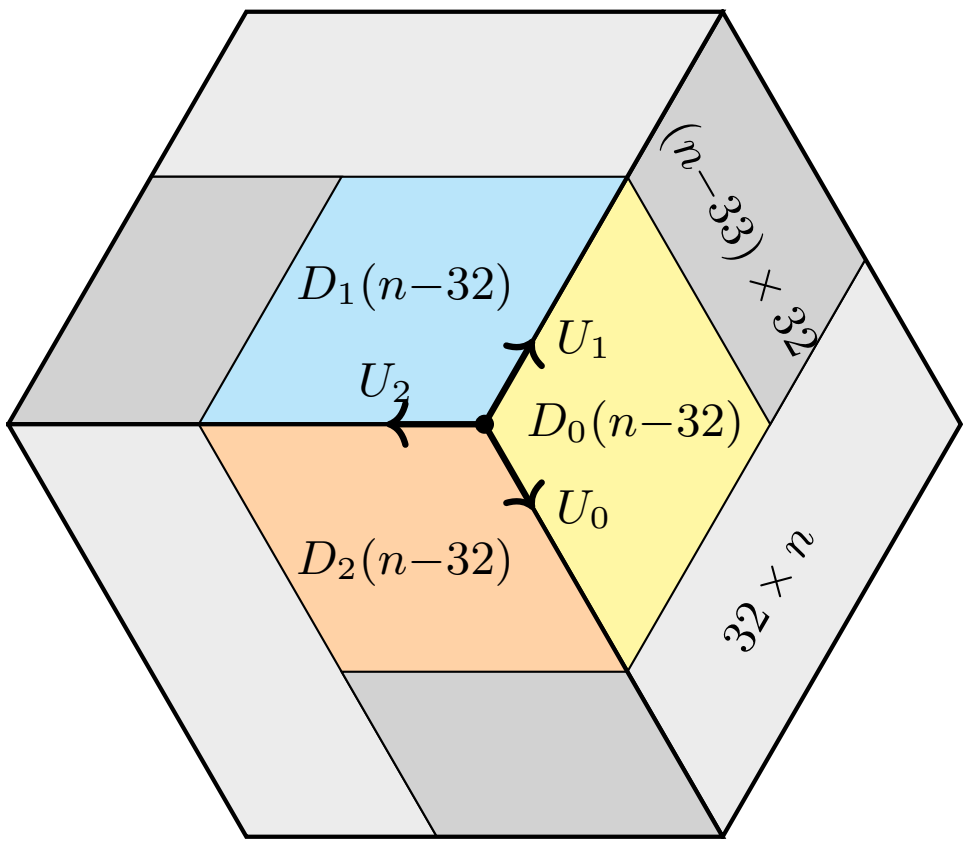
\begin{figure}[H]
\centering
\begin{tikzpicture}[scale=1.05]
\foreach \t/\c in {0/yellow!45,120/cyan!25,240/orange!35}{
\begin{scope}[rotate=\t]
\fill[\c] (0,0)--(-60:1.8)--(0:1.8)--(60:1.8)--cycle;
\filldraw[fill=gray!15,draw=black] (-60:1.8)--(-60:3)--++(60:3)--++(120:1.2)--cycle;
\filldraw[fill=gray!35,draw=black] (60:1.8)--(60:3)--++(-60:1.8)--(0:1.8)--cycle;
\draw[thick] (0,0)--(-60:3)--(0:3)--(60:3)--cycle;
\end{scope}}
\node[font=\footnotesize] at (0:.95) {$D_0(n{-}32)$};
\node[font=\footnotesize] at (120:1.0) {$D_1(n{-}32)$};
\node[font=\footnotesize] at (240:1.0) {$D_2(n{-}32)$};
\node[font=\footnotesize,rotate=60] at (-30:2.08) {$32\times n$};
\node[font=\footnotesize,rotate=-60] at (36:1.98) {$(n{-}33)\times32$};
\fill (0,0) circle (.06);
\draw[->,very thick] (0,0)--(-60:.62) node[right,font=\footnotesize] {$U_0$};
\draw[->,very thick] (0,0)--(60:.62) node[right,font=\footnotesize] {$U_1$};
\draw[->,very thick] (0,0)--(180:.62) node[above,font=\footnotesize] {$U_2$};
\end{tikzpicture}
\caption{The board $\cH_n$ is made of its centre and of three rhombi $(n-1)\times n$. Each rhombus is the rhombus of $\cH_{n-32}$ and two perfect blocks (grey), so $\cH_{n-32}$ is surrounded by stacks of $32$.}
\label{fig:hex-rhombi}
\end{figure}

\begin{figure}[H]
\centering
\input{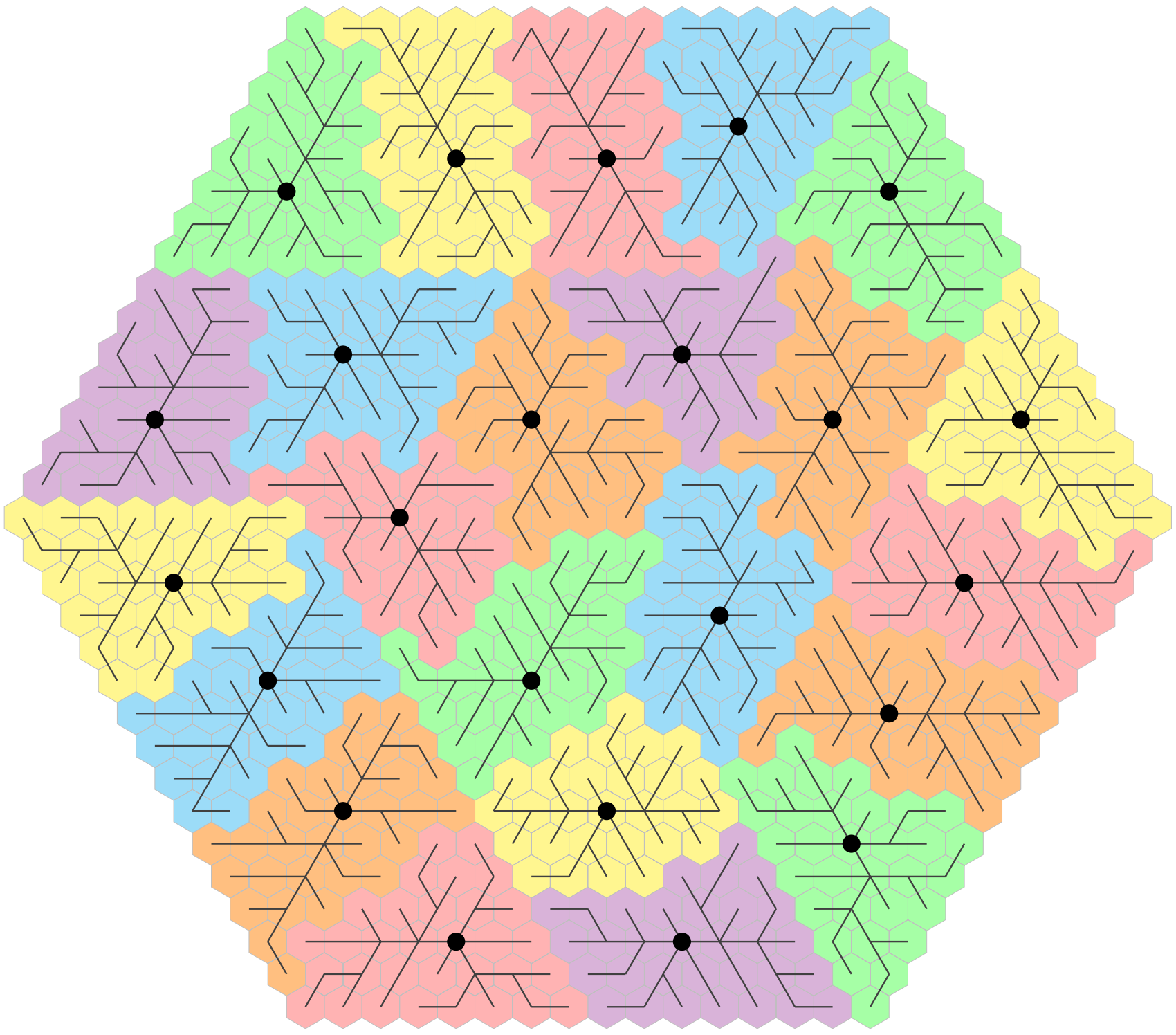}
\caption{A partition of $\cH_{16}$ into $23$ stacks: $12$ stacks of $32$ in three perfect blocks isomorphic to $HP(8,16)$, along three sides, and a core of $337$ cells in $11$ stacks. Same conventions as in Figure~\ref{fig:hp-small}.}
\label{fig:hex16}
\end{figure}

\begin{proof}
The lower bound is Theorem~\ref{thm:hex32full}, and $\cH_5$ is Theorem~\ref{thm:hex5}. For the upper bound, let $U_0=(1,0)$, $U_1=(-1,1)$ and $U_2=(0,-1)$ in the coordinates $(q,r)$, with indices modulo $3$; these three directions are exchanged by the rotation of order $3$.

\emph{Cutting.} The board $\cH_n$ is the disjoint union of its centre and of the three rhombi
\[
D_t(n)=\{(i+1)U_t+jU_{t+1}:\ 0\le i<n-1,\ 0\le j<n\},\qquad t=0,1,2
\]
(Figure~\ref{fig:hex-rhombi}). Indeed $U_t$ and $U_{t+1}$ make an angle of $120^\circ$, so the three sectors they span cover the plane, and the distance from $(i+1)U_t+jU_{t+1}$ to the centre is $\max(i+1,j)$. Since $U_t+U_{t+1}$ is a unit vector, $D_t(n)$ is isomorphic to $HP(n-1,n)$, and a sub-block of $a$ values of $i$ and $b$ values of $j$ is isomorphic to $HP(a,b)$.

\emph{Recursion.} Let $n\ge43$. The rhombus $D_t(n)$ is the union of $D_t(n-32)$, of the block $n-33\le i<n-1$, isomorphic to $HP(32,n)$, and of the block $i<n-33$, $n-32\le j<n$, isomorphic to $HP(n-33,32)$. Since $n-33\ge10$, both blocks are perfect (Lemma~\ref{lem:hp-perfect}); they give $n+(n-33)=2n-33$ stacks. Hence $\at(\cH_n)\le\at(\cH_{n-32})+3(2n-33)$. Since
\[
\frac{(3n^2-3n+1)-(3(n-32)^2-3(n-32)+1)}{32}=3(2n-33),
\]
the formula for $n-32$ implies the formula for $n$. Moreover $n-32\ge11$, so the exceptional case $n=5$ is never used, and it suffices to prove the formula for $n\le42$.

\emph{Bases.} For $n\le12$, see Propositions~\ref{prop:hex-small}, \ref{prop:hex6} and~\ref{prop:hex810}. For $13\le n\le15$ and $n=18,19,22$, the board is partitioned directly, into $15$, $18$, $20$, $29$, $33$ and $44$ stacks. For the other values $16\le n\le42$, we cut off from each rhombus the perfect blocks of Table~\ref{tab:hex-bases}; there remains a \emph{core}, made of the centre and of three blocks, partitioned into the number of stacks given in the table. The case $n=16$ is drawn in Figure~\ref{fig:hex16}. All these partitions are in the data; the complete partitions of $\cH_n$ were assembled and replayed move by move for all $n<110$.
\end{proof}

\begin{table}[H]
\centering
\small
\begin{tabular}{c l c c l c}
\toprule
$n$ & core, per rhombus & cells & stacks & perfect blocks, per rhombus & $\at(\cH_n)$\\
\midrule
$16$ & $7\times16$ & 337 & 11 & $8\times16$ & 23 \\
$17$ & $16\times5$ & 241 & 8 & $16\times12$ & 26 \\
$20$ & $11\times20$ & 661 & 21 & $8\times20$ & 36 \\
$21$ & $20\times13$ & 781 & 25 & $20\times8$ & 40 \\
$23$ & $22\times7$ & 463 & 15 & $22\times16$ & 48 \\
$24$ & $11\times24$ & 793 & 25 & $12\times24$ & 52 \\
$25$ & $24\times5$ & 361 & 12 & $24\times20$ & 57 \\
$26$ & $25\times26$ minus $14\times16$ & 1279 & 40 & $14\times16$ & 61 \\
$27$ & $26\times11$ & 859 & 27 & $26\times16$ & 66 \\
$28$ & $11\times28$ & 925 & 29 & $16\times28$ & 71 \\
$29$ & $28\times13$ & 1093 & 35 & $28\times16$ & 77 \\
$30$ & $13\times30$ & 1171 & 37 & $16\times30$ & 82 \\
$31$ & $30\times15$ & 1351 & 43 & $30\times16$ & 88 \\
$32$ & $8\times8$ & 193 & 7 & $23\times32$, $8\times24$ & 94 \\
$33$ & $8\times8$ & 193 & 7 & $32\times25$, $24\times8$ & 100 \\
$34$ & $17\times34$ & 1735 & 55 & $16\times34$ & 106 \\
$35$ & $34\times19$ minus $20\times8$ & 1459 & 46 & $20\times24$, $14\times16$ & 112 \\
$36$ & $11\times36$ & 1189 & 38 & $24\times36$ & 119 \\
$37$ & $36\times13$ & 1405 & 44 & $20\times24$, $16\times24$ & 125 \\
$38$ & $21\times6$ & 379 & 12 & $16\times38$, $21\times32$ & 132 \\
$39$ & $38\times23$ minus $24\times12$ & 1759 & 55 & $24\times28$, $14\times16$ & 139 \\
$40$ & $7\times8$ & 169 & 6 & $39\times32$, $32\times8$ & 147 \\
$41$ & $8\times5$ & 121 & 4 & $32\times41$, $8\times36$ & 154 \\
$42$ & $9\times10$ & 271 & 9 & $41\times32$, $32\times10$ & 162\\
\bottomrule
\end{tabular}
\caption{Bases of Theorem~\ref{thm:hex-exact}. The core consists of the centre and of three copies of the block of the second column (``minus'' means that a corner block is removed); the third column is the number of its cells and the fourth the number of its stacks. The last column is the total, $\lceil(3n^2-3n+1)/32\rceil$.}
\label{tab:hex-bases}
\end{table}

\begin{remark}[Finding the partitions]
The base partitions were found by simulated annealing on fusion forests with a prescribed number of targets: a move changes the parent of a cell, and the energy measures the violations of the ladder condition. It found in seconds partitions that constraint programming had not found in hours. For $n=26$, $35$, $37$ and $39$ the core was searched among the partitions invariant under the rotation of order $3$ around a central piece: $\cH_7$ in $4$ stacks, or, for $n=37$, $\cH_8$ without $12$ cells, in $5$ stacks.
\end{remark}

\section{Constructible footprints}\label{subsec:hex-footprints}

Unlike the triangular grid (Theorem~\ref{thm:tri19}), the hexagonal grid has too many constructible footprints for the list to be printed. Up to isometry, their numbers are \stX
\begin{center}\small
\begin{tabular}{l|ccccccccccc}
number of cells & 1 & 2 & 3 & 4 & 5 & 6 & 7 & 8 & 9 & 10 & 11\\
\hline
connected sets & 1 & 1 & 3 & 7 & 22 & 82 & 333 & 1448 & 6572 & 30490 & 143552\\
constructible & 1 & 1 & 3 & 7 & 12 & 43 & 95 & 333 & 487 & 1457 & 2729
\end{tabular}
\end{center}
The first set that is not constructible has $5$ cells, and the proportion of constructible sets decreases quickly, to less than $2\%$ for $11$ cells. The enumeration has been carried to the maximum size $32$ by Mitchell~\cite{mitchell2026footprints}, who counts $16\,974\,721$ constructible footprints in all, up to isometry.

\chapter{The Cairo tiling}\label{sec:cairo}
\chaptertoc

The four lattices studied so far have degrees $3$, $4$, $6$ and $8$. The degree $5$ is missing (the degree $7$ too, but for a good reason, see Remark~\ref{rem:degree7}), and it is precisely where the behaviour of the game changes: for $\Delta\le4$ the largest stack reaches the degree bound $2^\Delta$, for $\Delta\ge6$ it does not (Table~\ref{tab:crowns}). On which side does the degree $5$ fall?

The regular pentagon does not tile the plane, so there is no fifth regular grid to turn to. The \emph{Cairo tiling} is a natural substitute: it is made of congruent pentagons, each of them has exactly five neighbours, and all its cells play the same role. The answer is that the degree $5$ is already on the side of the large degrees: the largest stack has $24$ tokens, not $32$ (Theorem~\ref{thm:cairo24}). This is not peculiar to the Cairo tiling: the two other Archimedean lattices of degree $5$ give the same value (Theorem~\ref{thm:degree5}). In the other respects the Cairo tiling behaves as well as the square grid: stacks of $24$ tile the plane, all tori with sides at least $4$ attain the volume bound (Theorem~\ref{thm:cairo-torus}), and so do all boards with both sides at least $9$, with exactly four exceptions (Theorem~\ref{thm:cairo-large}). We also give the exact value for every strip of width at most $8$, so that the total acquisition number is known on all boards.

To our knowledge, total acquisition has not been studied on this tiling before; the paper of \citet{macdonald2014total} deals with the square grid. The cell graph itself is a classical object: it is the snub square lattice, one of the eleven Archimedean lattices, on which other parameters have been studied, for example identifying codes \citep{sampaio2026identifying}.

\section{Cells, coordinates and boards}\label{subsec:cairo-setting}

\begin{figure}[H]
\centering
\input{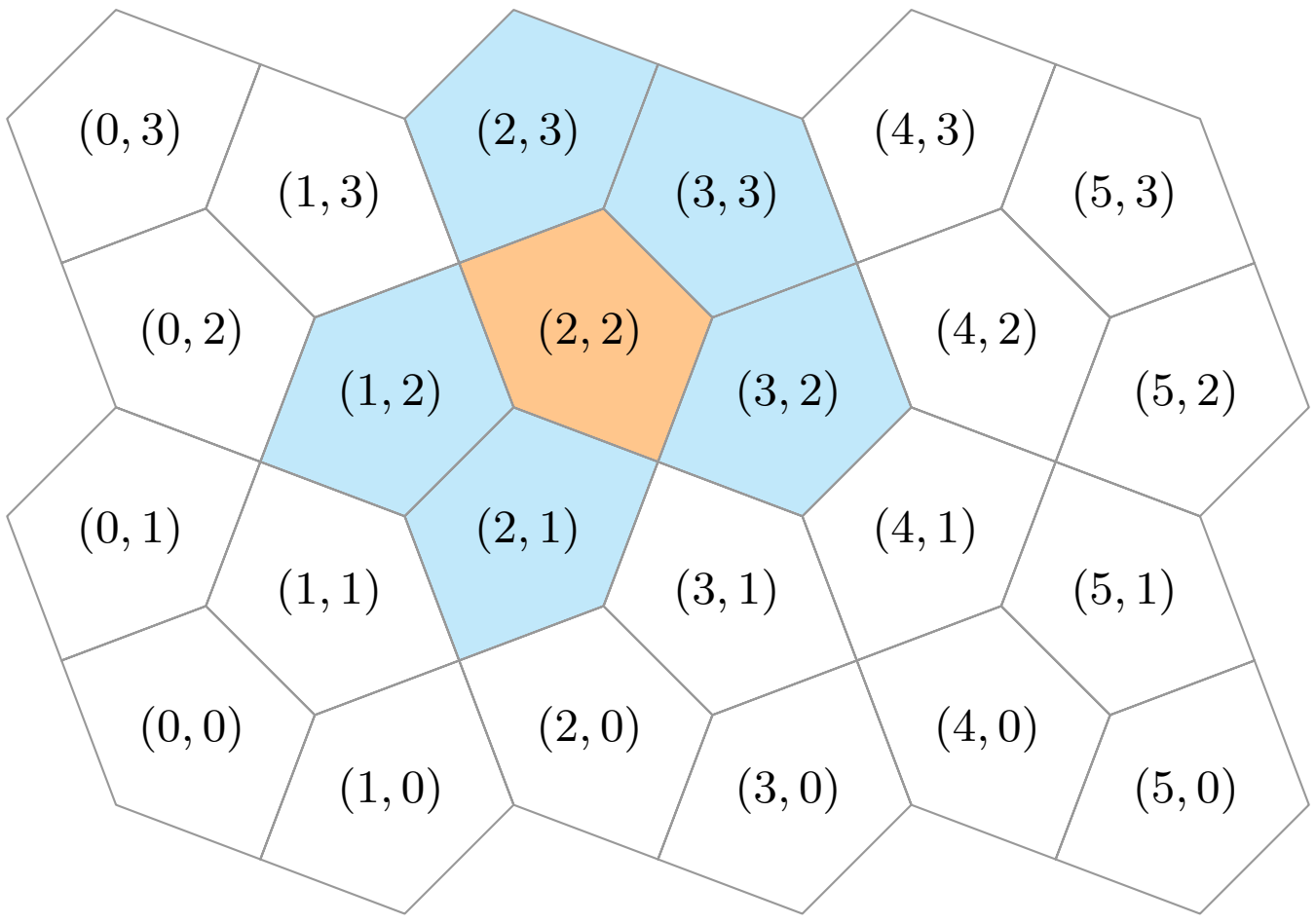}
\caption{Coordinates $(x,y)$ on the Cairo tiling. Columns and rows are those of the square grid, and each cell touches one more cell, in a diagonal direction. In colour: the cell $(2,2)$ (orange) and its five neighbours (blue). The board drawn is $\cC^{\times}_{6,4}$ (defined below).}
\label{fig:cairo-coord}
\end{figure}

The cells of the Cairo tiling are congruent pentagons, and two cells are adjacent when they share a side. We locate them by two integers, as on a slightly deformed square grid (Figure~\ref{fig:cairo-coord}).

The cell $(x,y)$ is adjacent to $(x\pm1,y)$, to $(x,y\pm1)$ and to a fifth cell, which depends on the parities of $x$ and $y$:
\begin{center}
\begin{tabular}{lcccc}
\toprule
$(x,y)$ & (even, even) & (odd, odd) & (even, odd) & (odd, even)\\
\midrule
fifth neighbour & $(x+1,y+1)$ & $(x-1,y-1)$ & $(x-1,y+1)$ & $(x+1,y-1)$\\
\bottomrule
\end{tabular}
\end{center}
In other words, the cell graph is the square lattice $\mathbb Z^2$ with one diagonal added in every other unit square, as on a checkerboard: the square with corners $(i,j)$ and $(i+1,j+1)$ has a diagonal when $i+j$ is even, of direction $(1,1)$ if $i$ is even and $(1,-1)$ if $i$ is odd. The graph is $5$-regular, and it is preserved by the exchange of $x$ and $y$ and by the translations by $2$ in each direction. Its symmetries act transitively on the cells. Around a vertex the faces are, in cyclic order, two triangles, a square, a triangle and a square.

\paragraph{Drawing the pentagons.} The corners of the pentagons are the centres of the unit squares without diagonal and, for each square with a diagonal, of centre $c$, the two points $c\pm\delta(1,-1)$ if the diagonal has direction $(1,1)$, and $c\pm\delta(1,1)$ otherwise. With $\delta=(\sqrt7-1)/6$, the five sides of every pentagon have the same length. All the drawings of the Cairo tiling in this chapter use this value.

\paragraph{Boards.} The \emph{board} $\cC_{a,b}$ is made of the cells of $a$ consecutive columns and $b$ consecutive rows. It has $ab$ cells, and $\cC_{a,b}\cong\cC_{b,a}$. When $a$ or $b$ is odd, it is unique up to symmetry. When $a$ and $b$ are both even, the four corner squares are of the same kind and there are two boards: the board with \emph{bare corners}, written $\cC^{\circ}_{a,b}$, whose corner squares have no diagonal, and the board with \emph{crossed corners}, written $\cC^{\times}_{a,b}$, whose corner squares have one. We write $\cC_{a,b}$ when the statement holds for both.

We often cut a board into smaller ones, by a vertical or a horizontal line. Two remarks are used throughout. If the sides are even, a cut into two boards with even sides keeps the kind of the corners, whereas a cut into two boards of odd width gives boards without a kind. If exactly one side is odd, say $b$, then the two sides of length $a$, at the ends of the odd side, are of different kinds: along one of them both corner squares are bare, along the other both are crossed. We speak of an \emph{end with bare corners} and an \emph{end with crossed corners}.

\section{The largest stack}\label{subsec:cairo24}

\begin{theorem}\label{thm:cairo24}
A stack on the Cairo tiling has at most $24$ tokens, and a stack of $24$ tokens is obtained only with the absorption sequence $[1,2,4,8,8]$. The board $\cC^{\circ}_{6,4}$ can be gathered into one stack of $24$. \stH
\end{theorem}

\begin{figure}[H]
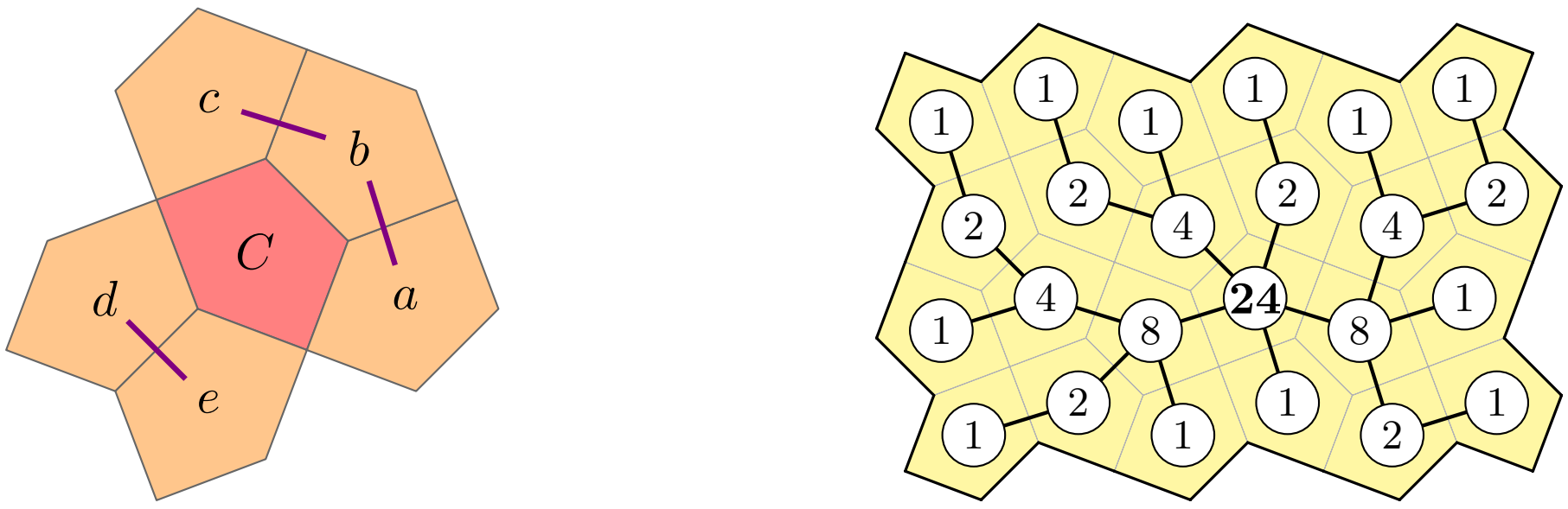

\centering
\begin{minipage}[b]{0.34\textwidth}\centering\input{figures/cairo/fig_cairo_crown}\end{minipage}\hspace{1em}
\begin{minipage}[b]{0.52\textwidth}\centering\input{figures/cairo/fig_cairo_24}\end{minipage}
\caption{Left: a target $C$ and its five neighbours; the violet segments join the neighbours that are adjacent to each other. Right: a stack of $24$ on $\cC^{\circ}_{6,4}$. Each cell carries the size of its stack when it moves; in bold, the target.}
\label{fig:cairo24}
\end{figure}

\begin{proof}
Let $C$ be the target. If at most four neighbours of $C$ move onto $C$, the stack has at most $2^4=16$ tokens by Lemma~\ref{lem:doubling}.

Suppose that the five neighbours move onto $C$, and call them $a,b,c,d,e$ in cyclic order, so that the faces around $C$ are the triangles $Cab$ and $Cbc$, a square, the triangle $Cde$ and a square (Figure~\ref{fig:cairo24}, left). Then $a\sim b$, $b\sim c$ and $d\sim e$: each of the five cells is adjacent to another one. A neighbour $u$ of $C$ has five neighbours; one of them is $C$, and another one moves onto $C$, hence not onto $u$. So $u$ absorbs at most three stacks and brings at most $2^3=8$ tokens.

Let $d_1\le\dots\le d_5$ be the sizes of the five absorbed stacks. The ladder condition gives $d_1=1$, $d_2\le2$, $d_3\le4$, and we have just seen that $d_4,d_5\le8$. The stack has at most $1+1+2+4+8+8=24$ tokens, with equality only for the sequence $[1,2,4,8,8]$. Figure~\ref{fig:cairo24} (right) attains this value.
\end{proof}

So the Cairo tiling is, by increasing degree, the first of our lattices where the largest stack is smaller than $2^\Delta$. The crown budget does not see it: the ball of radius $2$ has $1+5+11=17$ cells, so $L(N)\le16$ and Proposition~\ref{prop:budget} gives only $N\le33$. What makes the difference is the triangles around the target. In Table~\ref{tab:crowns} the ratio $M/2^\Delta$ thus decreases from $1$ to $3/4$, then to $1/2$ and to about $1/4$, as the degree grows.

The Cairo tiling is one of three lattices of degree $5$ in which all vertices are alike and all faces are regular polygons. The two others give the same value.

\begin{figure}[H]
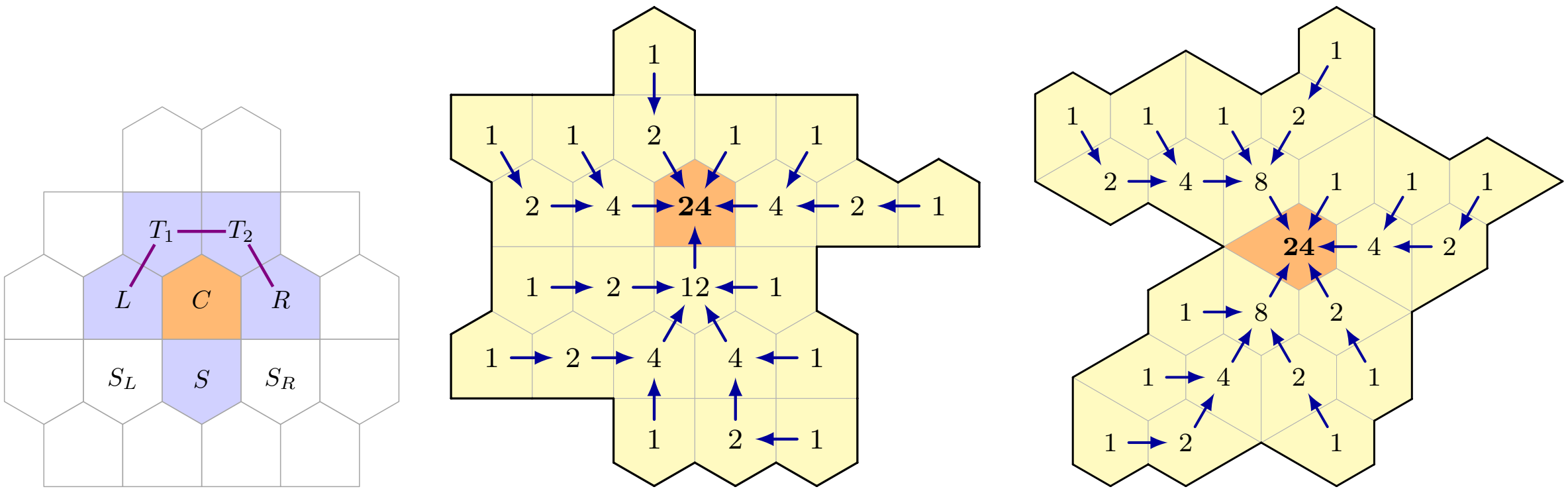

\centering
\begin{minipage}[b]{0.27\textwidth}\centering\resizebox{!}{38mm}{\input{figures/cairo/fig_deg5_crown}}\end{minipage}\hfill
\begin{minipage}[b]{0.33\textwidth}\centering\resizebox{!}{48mm}{\input{figures/cairo/fig_deg5_rows}}\end{minipage}\hfill
\begin{minipage}[b]{0.36\textwidth}\centering\resizebox{!}{48mm}{\input{figures/cairo/fig_deg5_snub}}\end{minipage}
\caption{The two other Archimedean lattices of degree $5$, drawn like the Cairo tiling: each vertex of the lattice is a pentagonal cell, and adjacent vertices are cells with a common side. Left: the neighbours of $C$ in the lattice with three consecutive triangles and two squares. Middle: a stack of $24$ on this lattice. Right: a stack of $24$ on the lattice with four triangles and a hexagon. Each cell carries the size of its stack when it moves.}
\label{fig:degree5}
\end{figure}

\begin{theorem}\label{thm:degree5}
On each of the three Archimedean lattices of degree $5$, the largest stack has exactly $24$ tokens. \stH
\end{theorem}
\begin{proof}
The Cairo tiling is Theorem~\ref{thm:cairo24}. Its proof of the upper bound uses only that the graph has maximum degree $5$ and that each neighbour of the target is adjacent to another one, so it applies to the lattice in which four triangles and a hexagon meet at every vertex.

There remains the lattice in which three triangles and then two squares meet at every vertex. If at most four neighbours of the target $C$ move onto $C$, the stack has at most $16$ tokens. Suppose that all five do, and call them $L\sim T_1\sim T_2\sim R$ on the side of the triangles and $S$ on the side of the squares (Figure~\ref{fig:degree5}, left). Each of $L,T_1,T_2,R$ is adjacent to $C$ and to another neighbour of $C$, so it absorbs at most three stacks and brings at most $8$ tokens.

If $S$ brings at most $8$ tokens, the total is at most $1+1+2+4+8+8=24$ by the ladder condition.

If $S$ brings at least $9$ tokens, it absorbs at least four stacks, that is, all its neighbours except $C$. Let $S_L$ and $S_R$ be the fourth vertices of the squares containing $C,L,S$ and $C,R,S$: they move onto $S$. So $L$ absorbs none of $C,T_1,S_L$, and $T_1$ absorbs none of $C,L,T_2$; each of them absorbs at most two stacks and brings at most $4$ tokens. The same holds for $R$ and $T_2$ by symmetry. By the ladder condition these four stacks have at most $1+2+4+4=11$ tokens in all, and $S$, which moves last, brings at most $1+11=12$ tokens. The total is at most $12+12=24$.

Figure~\ref{fig:degree5} shows stacks of $24$ on the last two lattices.
\end{proof}

\begin{remark}
On the lattice with three consecutive triangles and two squares, a stack of $24$ has the absorption sequence $[1,2,4,8,8]$ or $[1,2,4,4,12]$; on the other two, only $[1,2,4,8,8]$. On each of the three lattices the plane can be tiled by translates of a stack of $24$ (found and checked by program) \stV. We do not study the boards and the tori of the last two lattices here.
\end{remark}

\begin{remark}[Why not the degree $7$]\label{rem:degree7}
Our lattices have the degrees $3$, $4$, $5$, $6$ and $8$. The degree $7$ is missing for a geometric reason. Consider a graph drawn in the plane without crossings and invariant under the translations of a lattice. Its quotient by a sublattice of large index is a graph drawn on the torus, without loops or multiple edges, and it has $V$ vertices and $E$ edges. Every face has at least three sides, so Euler's formula gives $E\le3V$, and the average degree is at most $6$, with equality for example for the triangular lattice, that is, for our hexagonal grid. The king grid has degree $8$ only because its diagonals cross. A graph with seven neighbours at every vertex and no crossing does exist, but in the hyperbolic plane, where seven triangles meet at each vertex. The number of vertices of its balls grows exponentially with the radius, and it is a different problem. \stH
\end{remark}

\begin{proposition}\label{prop:cairo-tiling}
The boards $\cC^{\circ}_{4,6}$ and $\cC^{\circ}_{6,4}$ are gathered into one stack of $24$, and the translates of either of them tile the plane: the density $1/24$ is attained. \stH
\end{proposition}

\begin{proof}
The exchange of the two coordinates preserves the graph and the kind of the corners, so $\cC^{\circ}_{4,6}$ is also gathered into one stack. The translations by $6$ and by $4$ preserve the graph, so all the translates of $\cC^{\circ}_{6,4}$ by $6\mathbb Z\times4\mathbb Z$ are stacks of $24$.
\end{proof}

A board is \emph{perfect} if it can be partitioned into stacks of $24$. Theorem~\ref{thm:cairo24} gives the volume bound $\at(\cC_{a,b})\ge\lceil ab/24\rceil$, with equality for all perfect boards.

\begin{figure}[H]
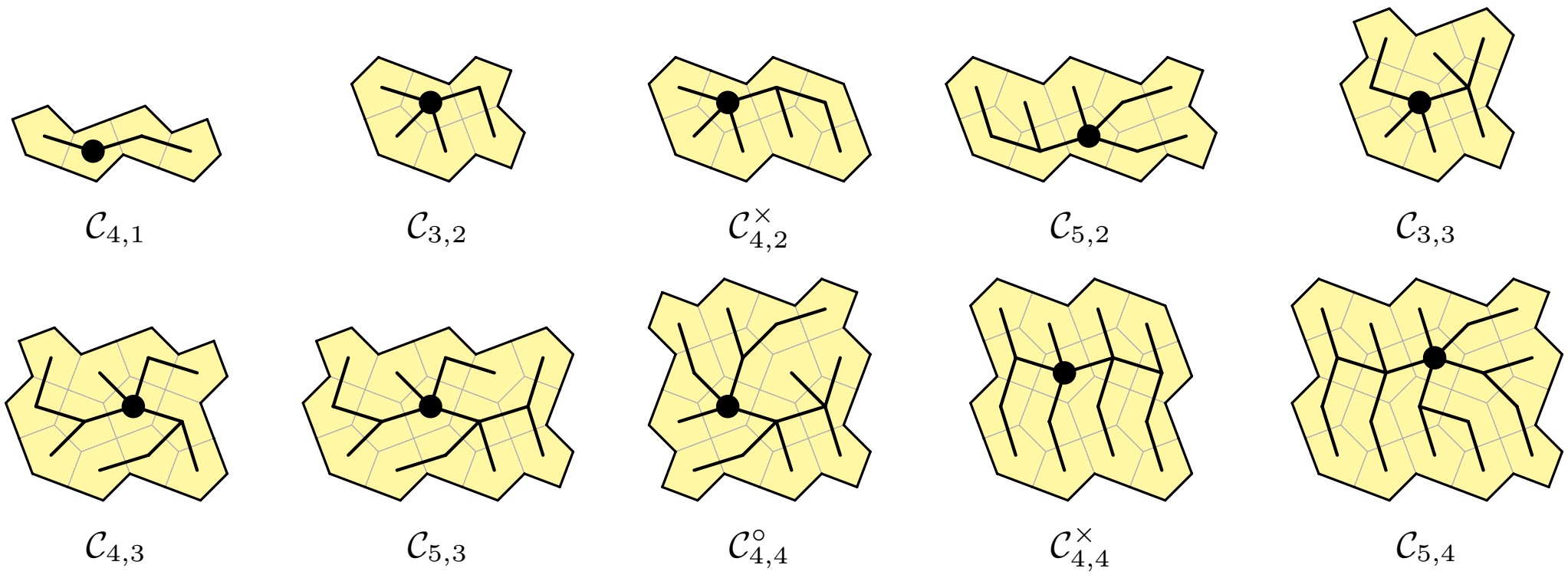

\centering
\setlength{\tabcolsep}{9pt}
\begin{tabular}{ccccc}
\input{figures/cairo/fig_cairo_single_4_1}&\input{figures/cairo/fig_cairo_single_3_2}&\input{figures/cairo/fig_cairo_single_4_2}&\input{figures/cairo/fig_cairo_single_5_2}&\input{figures/cairo/fig_cairo_single_3_3}\\
{\footnotesize $\cC_{4,1}$}&{\footnotesize $\cC_{3,2}$}&{\footnotesize $\cC^{\times}_{4,2}$}&{\footnotesize $\cC_{5,2}$}&{\footnotesize $\cC_{3,3}$}\\[2mm]
\input{figures/cairo/fig_cairo_single_4_3}&\input{figures/cairo/fig_cairo_single_5_3}&\input{figures/cairo/fig_cairo_single_4_4o}&\input{figures/cairo/fig_cairo_single_4_4x}&\input{figures/cairo/fig_cairo_single_5_4}\\
{\footnotesize $\cC_{4,3}$}&{\footnotesize $\cC_{5,3}$}&{\footnotesize $\cC^{\circ}_{4,4}$}&{\footnotesize $\cC^{\times}_{4,4}$}&{\footnotesize $\cC_{5,4}$}
\end{tabular}
\caption{Small boards gathered into one stack. In this figure and the following ones, each colour is a stack, the segments are the edges of its fusion tree and the dot is its target. The size of a stack when it moves is the number of cells of its subtree, and each cell absorbs the stacks it receives by increasing size.}
\label{fig:cairo-small}
\end{figure}

\begin{lemma}\label{lem:cairo-small}
The boards $\cC_{1,k}$ for $k\le4$, $\cC_{2,k}$ and $\cC_{3,k}$ for $k\le5$, both boards $\cC_{4,4}$, and $\cC_{4,5}$ can be gathered into one stack. \stH
\end{lemma}

\begin{proof}
Figure~\ref{fig:cairo-small} shows them, except the shorter paths and the boards of $4$ cells, which are immediate, and $\cC^{\circ}_{2,4}$: there each half, of $4$ cells, is gathered on one of the two middle cells of the first row, and one stack of $4$ moves onto the other.
\end{proof}

\section{Tori and bare corners}\label{subsec:cairo-torus}

For $m,n\ge4$ even, let $CT(m,n)$ be the quotient of the Cairo tiling by the translations of $m\mathbb Z\times n\mathbb Z$. It has $mn$ cells and is $5$-regular. The sides have to be even, since the translations by an odd number of columns or rows do not preserve the tiling.

\begin{theorem}\label{thm:cairo-torus}
\begin{enumerate}
\item For all even $a,b\ge4$, $\at(\cC^{\circ}_{a,b})=\lceil ab/24\rceil$, except $\at(\cC^{\circ}_{8,8})=4$.
\item For all even $m,n\ge4$, $\at(CT(m,n))=\lceil mn/24\rceil$.
\end{enumerate}
\stH
\end{theorem}

\begin{figure}[H]
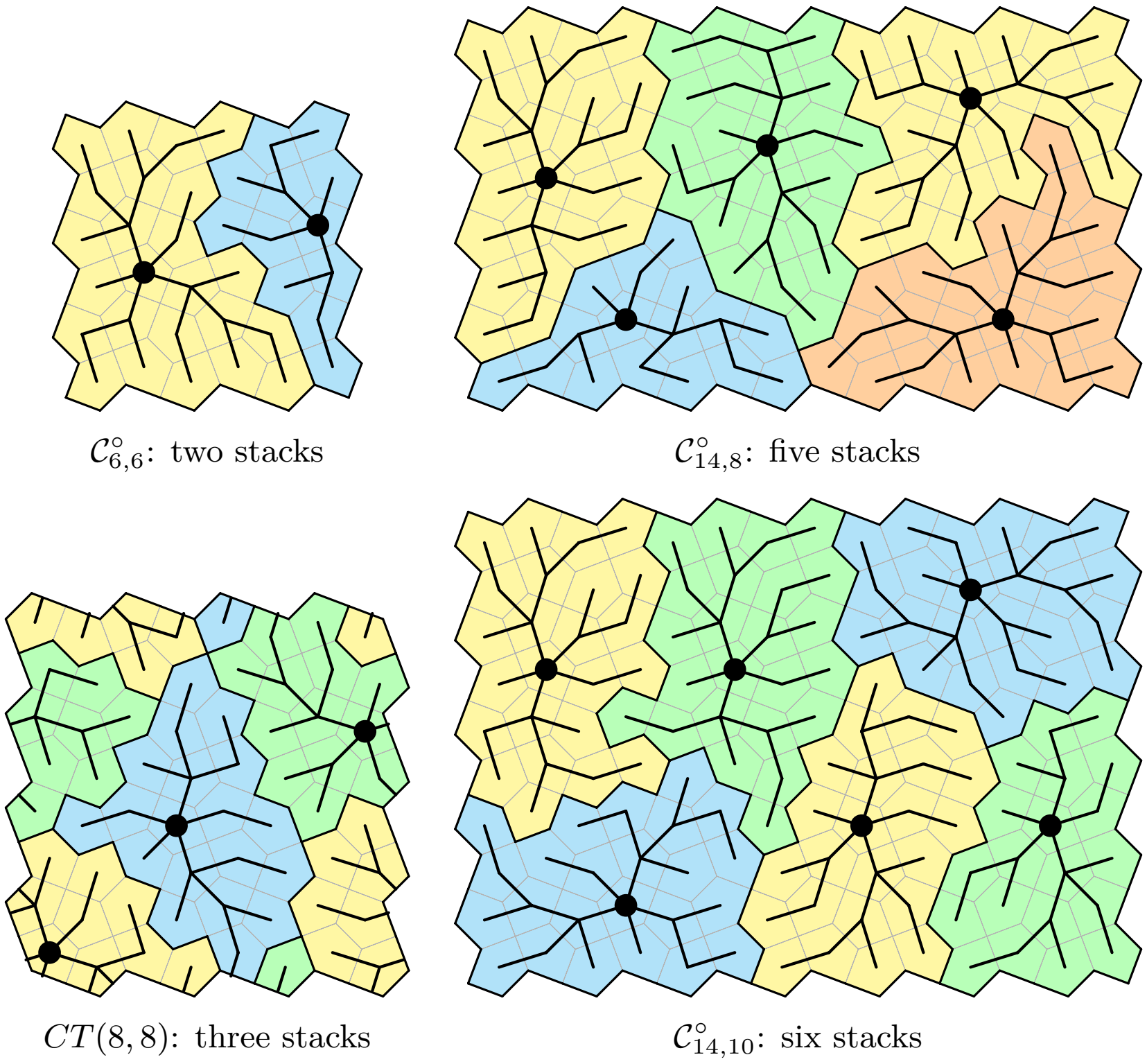

\centering
\begin{tabular}{@{}cc@{}}
\input{figures/cairo/fig_cairo_6_6}&\input{figures/cairo/fig_cairo_14_8}\\
{\footnotesize $\cC^{\circ}_{6,6}$: two stacks}&{\footnotesize $\cC^{\circ}_{14,8}$: five stacks}\\[2mm]
\input{figures/cairo/fig_cairo_torus_8_8}&\input{figures/cairo/fig_cairo_14_10}\\
{\footnotesize $CT(8,8)$: three stacks}&{\footnotesize $\cC^{\circ}_{14,10}$: six stacks}
\end{tabular}
\caption{The four drawings of Theorem~\ref{thm:cairo-torus}. On the torus, a segment that leaves the drawing comes back on the opposite side.}
\label{fig:cairo-torus}
\end{figure}

\begin{proof}
\emph{Lower bounds.} The proof of Theorem~\ref{thm:cairo24} applies word for word to $CT(m,n)$, whose cells have five distinct neighbours with the same adjacencies. So the volume bound holds on boards and on tori. The value for $\cC^{\circ}_{8,8}$ is Proposition~\ref{prop:cairo88} below.

\emph{Perfect boards.} When a board with bare corners is cut into two boards with even sides, both have bare corners. With $\cC^{\circ}_{6,4}$ and $\cC^{\circ}_{4,6}$ we get that $\cC^{\circ}_{12,4}$ and $\cC^{\circ}_{12,6}$ are perfect. Every even $b\ge4$ is a sum of $4$s and $6$s, so $\cC^{\circ}_{12,b}$ is perfect. Hence, if the formula holds for $\cC^{\circ}_{a,b}$, it holds for $\cC^{\circ}_{a+12,b}$.

\emph{Small boards.} It remains to treat $a\le b$ in $\{4,6,8,10,12,14\}$. If one side is $12$, the board is perfect. Figure~\ref{fig:cairo-torus} gives $6\times6$, $8\times14$ and $10\times14$, and $\cC^{\circ}_{4,4}$ is one stack. The other ones are cut as follows, with the number of stacks in brackets:
\begin{center}
\small
\begin{tabular}{lll}
\toprule
$4\times8=4\times4+4\times4$ (2) & $4\times10=4\times6+4\times4$ (2) & $4\times14=4\times10+4\times4$ (3)\\
$6\times8=6\times4+6\times4$ (2) & $6\times10=6\times4+6\times6$ (3) & $6\times14=6\times8+6\times6$ (4)\\
$8\times10=8\times6+8\times4$ (4) & $10\times10=10\times4+10\times6$ (5) & $14\times14=14\times8+14\times6$ (9)\\
\bottomrule
\end{tabular}
\end{center}
Since $8\times8$ is an exception, the induction does not give $8\times20$. But $8\times20=8\times14+8\times6$ has $5+2=7=\lceil160/24\rceil$ stacks, and the induction starts again from there.

\emph{Tori.} Cut $CT(m,n)$ along a column line and a row line chosen so that the board obtained is $\cC^{\circ}_{m,n}$. This settles all the tori but $CT(8,8)$, which is gathered into three stacks in Figure~\ref{fig:cairo-torus}.
\end{proof}

The board $8\times8$ is thus the only one, among boards with bare corners and even sides at least $4$, where the boundary costs a stack; the torus of the same size needs only three.

\begin{proposition}\label{prop:cairo88}
$\at(\cC^{\circ}_{8,8})=4$ \stH, and $\at(\cC^{\times}_{8,8})=4$ \stH.
\end{proposition}

\begin{proof}
\emph{Upper bounds.} $\cC^{\circ}_{8,8}=\cC^{\circ}_{8,4}+\cC^{\circ}_{8,4}$ has $2+2$ stacks. For $\cC^{\times}_{8,8}$, cut it into $\cC_{8,5}$ and $\cC_{8,3}$; each of them is cut into two boards of width $4$, which are single stacks by Lemma~\ref{lem:cairo-small}.

\emph{Lower bounds.} Suppose that there are three stacks. Each of them has at least $64-48=16$ tokens, and one of them contains two of the four corners. By Lemma~\ref{lem:range}, all its cells are at distance at most $4$ from its root. Two opposite corners are at distance at least $10$, so the two corners are on the same side, and since the symmetries of the board act transitively on the sides we may assume that this side is $y=0$. Only three cells are at distance at most $4$ from both corners.

\emph{Bare corners.} Place the board in $1\le x\le8$, $0\le y\le7$. The three cells are $(4,0)$, $(5,0)$ and $(5,1)$.
\begin{itemize}
\item The cell $(5,0)$ has three neighbours, so its stack has at most $8$ tokens.
\item The cell $(5,1)$ is at distance $4$ from both corners. The stack has two cells of depth $4$, so it has $24$ tokens, since $F(23,4)=1$. But $|B_2(5,1)|=14$, whereas $\kappa_2(24)=15$ (Lemma~\ref{lem:profile}).
\item The cell $(4,0)$ has four neighbours, so the stack has exactly $16$ tokens, absorbed as $[1,2,4,8]$. The corner $(8,0)$ is at distance $4$ from the root, so its token arrives with the stack of $8$, brought by a neighbour of $(4,0)$ at distance at most $3$ from the corner. The only one is $(5,0)$, which has only two other neighbours and brings at most $4$ tokens.
\end{itemize}
In each case we get a contradiction.

\emph{Crossed corners.} Place the board in $0\le x,y\le7$. The three cells are $(3,0)$, $(4,0)$ and $(4,1)$. The cell $(3,0)$ has three neighbours, and $(4,0)$ is excluded as above, with the corner $(0,0)$ and the cell $(3,0)$. There remains a stack of $24$ with root $(4,1)$, containing both corners. The end of the proof uses the precise shape of the stacks of $24$, and is given in Section~\ref{subsec:cairo68}, after Lemmas~\ref{lem:cairo-anatomy} and~\ref{lem:cairo-roots}. A program confirms the result: exactly $23$ sets of cells are possible for this stack, and in no case are the $40$ remaining cells gathered into two stacks.
\end{proof}

\section{Large boards}\label{subsec:cairo-large}

\begin{lemma}[Perfect boards]\label{lem:cairo-perfect}
$\cC_{24,b}$ is perfect for $b=5$ and for every $b\ge9$, with either kind of corners when $b$ is even. \stH
\end{lemma}

\begin{figure}[H]
\centering
\input{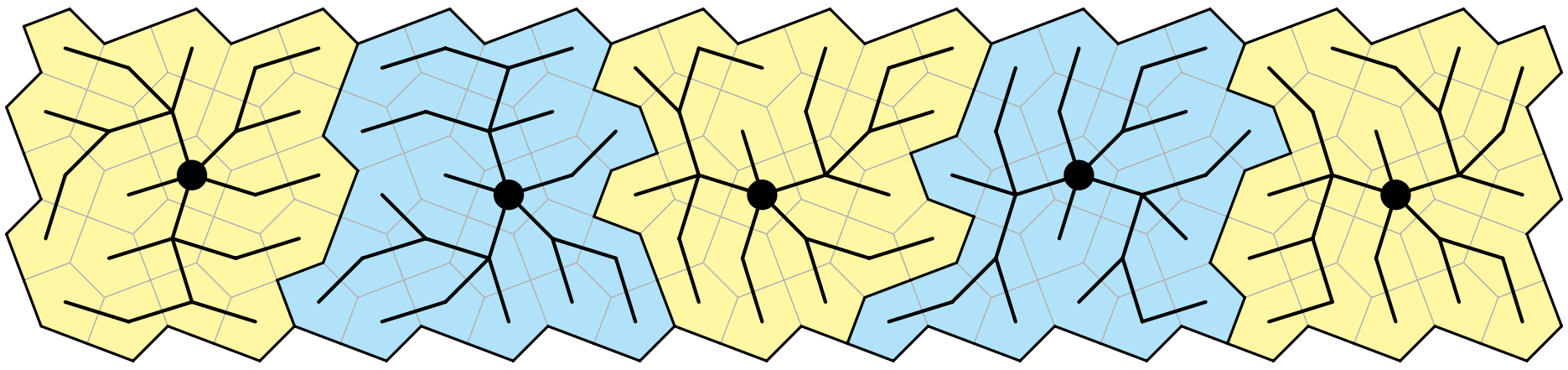}
\caption{$\cC_{24,5}$ is perfect: five stacks of $24$.}
\label{fig:cairo-24-5}
\end{figure}

\begin{figure}[H]
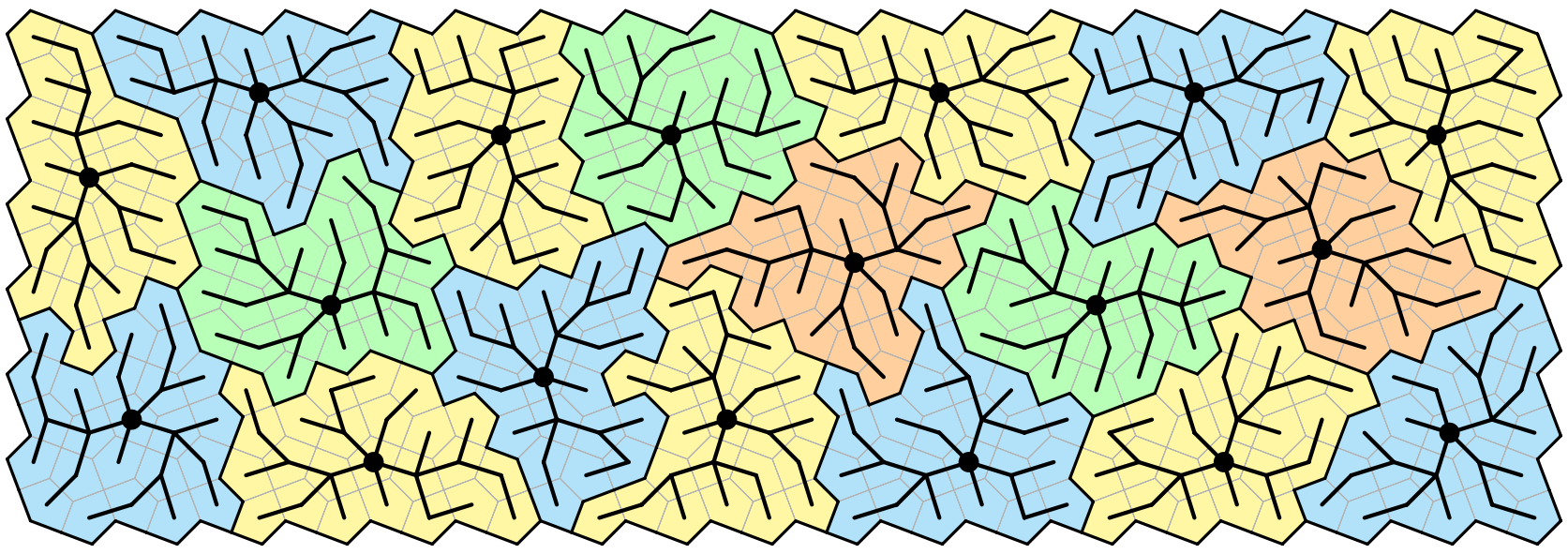

\centering
\begin{tabular}{@{}c@{\hspace{5mm}}c@{}}
\input{figures/cairo/fig_cairo_24_12}&\input{figures/cairo/fig_cairo_20_12}\\
{\footnotesize $\cC^{\times}_{24,12}$: $12$ stacks}&{\footnotesize $\cC^{\times}_{20,12}$: $10$ stacks}
\end{tabular}\\[2mm]
\input{figures/cairo/fig_cairo_26_12}\\{\footnotesize $\cC^{\times}_{26,12}$: $13$ stacks}\\[2mm]
\input{figures/cairo/fig_cairo_34_12}\\{\footnotesize $\cC^{\times}_{34,12}$: $17$ stacks}\\[2mm]
\input{figures/cairo/fig_cairo_36_12}\\{\footnotesize $\cC^{\times}_{36,12}$: $18$ stacks}
\caption{Five boards of width $12$ with crossed corners, all perfect.}
\label{fig:cairo-12}
\end{figure}

\begin{proof}
For $b$ even and bare corners, this is in the proof of Theorem~\ref{thm:cairo-torus}. Figure~\ref{fig:cairo-24-5} gives $b=5$.

Let $b$ be odd. The two sides of length $24$ of $\cC_{24,b}$ are of different kinds: along one of them, the corners are bare. Cutting off four rows along this side leaves $\cC_{24,b-4}$ and a perfect $\cC^{\circ}_{24,4}$, and likewise with six rows. So if $\cC_{24,b}$ is perfect, then $\cC_{24,b+4}$ and $\cC_{24,b+6}$ are perfect. Starting from $5$, we get every odd $b\ge9$.

A board with crossed corners and even $b$ is cut into two boards of odd width. Now $10=5+5$, $14=5+9$, $16=5+11$, $18=9+9$, and every even $b\ge14$ is a sum of two integers of $\{5,9,11,13,\dots\}$. There remains $b=12$, which is the first drawing of Figure~\ref{fig:cairo-12}.
\end{proof}

\begin{theorem}\label{thm:cairo-large}
For all $a,b\ge9$, $\at(\cC_{a,b})=\lceil ab/24\rceil$, except for four boards with crossed corners, which need one more stack:
\[
\at(\cC^{\times}_{10,12})=6,\qquad \at(\cC^{\times}_{12,12})=7,\qquad \at(\cC^{\times}_{12,14})=8,\qquad \at(\cC^{\times}_{12,18})=10 .
\]
\stH\ (cuttings into base boards checked by program), except the lower bounds for the four exceptions \stV.
\end{theorem}

\begin{proof}
The lower bound is Theorem~\ref{thm:cairo24}. By Lemma~\ref{lem:cairo-perfect}, if the formula holds for $\cC_{a,b}$ with $b\ge9$, it holds for $\cC_{a+24,b}$ with the same kind of corners. So it suffices to treat the boards with both sides between $9$ and $36$, and all the boards $\cC^{\times}_{12,b}$. The first ones are obtained by successive cuts from the $43$ drawings of Appendix~\ref{app:cairo} and from the small boards of Lemma~\ref{lem:cairo-small} and Theorem~\ref{thm:cairo24}: the numbers of stacks add up, and the total is $\lceil ab/24\rceil$ each time.

For $\cC^{\times}_{12,b}$ with $b$ even, the formula requires a perfect board, since $24$ divides $12b$. The lengths $16$, $22$, $28$ and $30$ are in Appendix~\ref{app:cairo}, and $20$, $24$, $26$, $34$ and $36$ in Figure~\ref{fig:cairo-12}. The even lengths from $32$ to $46$ follow: $32=16+16$, $38=16+22$, $40=16+24$, $42=16+26$, $44=22+22$, $46=16+30$. Adding $16$ as many times as needed gives all the larger ones.
\end{proof}

\begin{figure}[H]
\centering
\input{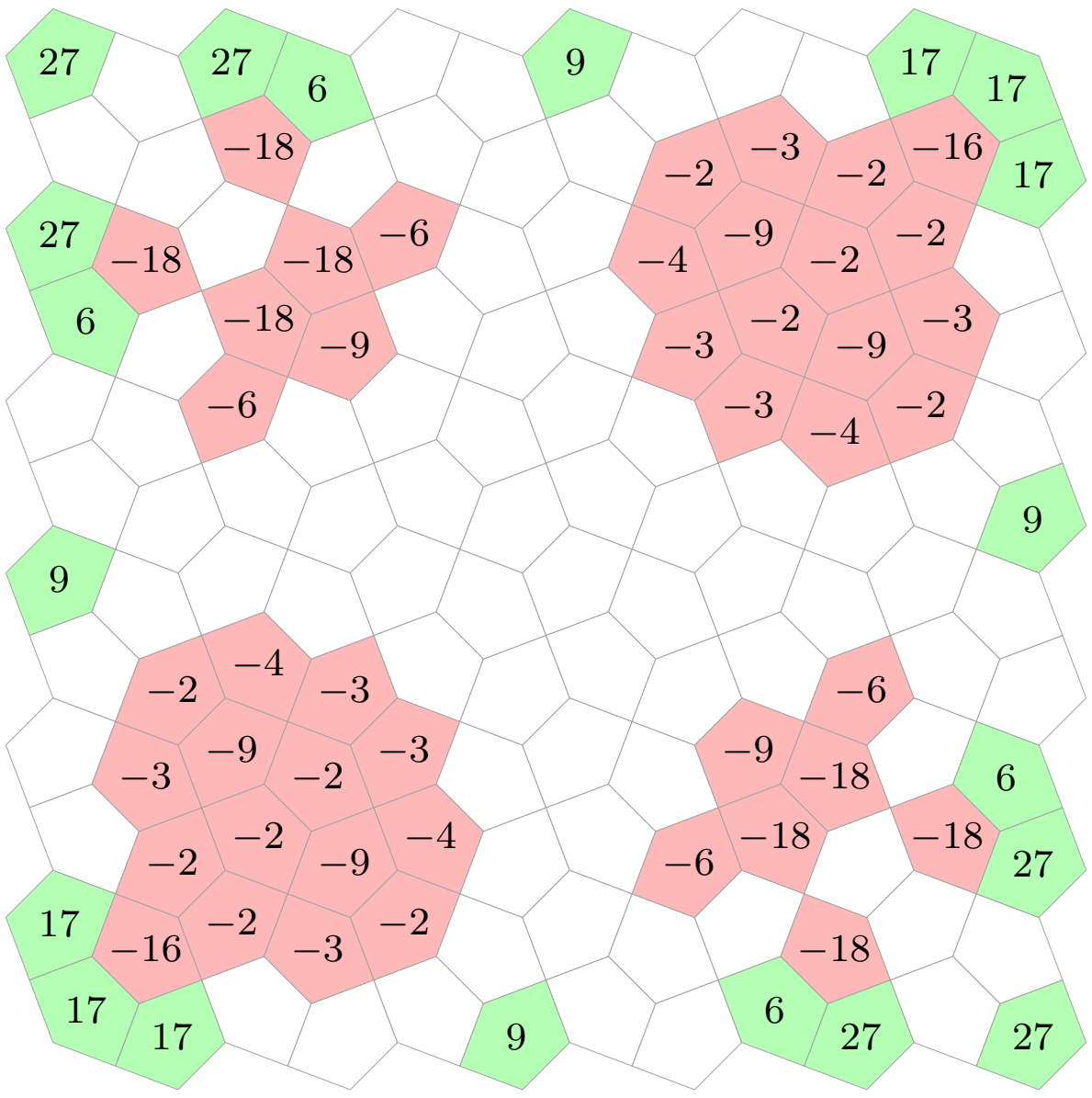}
\caption{Weights for $\cC^{\times}_{12,12}$. The total is $6$, and no stack of $24$ has positive weight. White cells have weight $0$.}
\label{fig:cairo-weights-12}
\end{figure}

\begin{proof}[The four exceptions]
\emph{Upper bounds.} Cutting into two boards of odd width gives $\cC^{\times}_{10,12}=\cC_{5,12}+\cC_{5,12}$ ($3+3$ stacks), $\cC^{\times}_{12,12}=\cC_{12,5}+\cC_{12,7}$ ($3+4$), $\cC^{\times}_{12,14}=\cC_{12,5}+\cC_{12,9}$ ($3+5$) and $\cC^{\times}_{12,18}=\cC_{12,5}+\cC_{12,13}$ ($3+7$).

\emph{Lower bounds.} With one stack fewer, there would be $K=ab/24$ stacks, all of $24$ tokens. We refute this with weights: if every stack of $24$ has weight at most $m$ and if the total weight of the board exceeds $Km$, then $K$ stacks of $24$ do not cover it. Place the board in $0\le x<a$, $0\le y<b$.

\emph{The board $\cC^{\times}_{12,12}$.} One table is enough (Figure~\ref{fig:cairo-weights-12}). It is symmetric and concerns only the four corners. Every stack of $24$ has weight at most $0$, and the total is $6$. \stV

\emph{The board $\cC^{\times}_{10,12}$.} We distinguish four cases, according to the stacks that contain the corners $(0,0)$ and $(9,0)$, with one table for each case (Figure~\ref{fig:cairo-weights-10-12}). In each case only the stacks compatible with the assumption are considered.
\begin{center}\small
\begin{tabular}{c >{\raggedright\arraybackslash}p{8.2cm} c c}
\toprule
case & assumption & weight of a stack & total\\
\midrule
$1$ & the stack of $(0,0)$ contains $(5,3)$ & $\le0$ & $4$\\
$2$ & it does not contain $(5,3)$, but it contains $(4,3)$ & $\le2$ & $11>5\cdot2$\\
$3$ & it contains neither, and the stack of $(9,0)$ contains $(5,3)$ & $\le4$ & $24>5\cdot4$\\
$4$ & none of the above & $\le0$ & $2$\\
\bottomrule
\end{tabular}
\end{center}
In each case the total exceeds five times the largest weight. \stV

\emph{The board $\cC^{\times}_{12,14}$.} We add \emph{triples}. If $S$ is a set of three cells, at most one stack of a partition contains two cells of $S$ or more, since two such stacks would have a common cell. Give to each triple $S$ a penalty $c_S\ge0$, subtracted from the weight of the stacks that contain at least two cells of $S$. If every stack of $24$ has a corrected weight at most $m$, then $K$ stacks that cover the board give a total weight at most $Km+\sum_S c_S$. One table and $76$ triples give a total weight larger than this bound with $K=7$. They are too large to be printed and are given with the data. \stV

\emph{The board $\cC^{\times}_{12,18}$.} The method is the same as for $\cC^{\times}_{10,12}$, with $30$ cases. Either the stack of $(11,17)$ does not contain $(6,16)$ ($23$ cases), or it does; in the second situation, the stack of $(0,0)$ contains $(5,1)$ or not, and if it does not, the half-turn brings us back to the first situation. There remain $7$ cases where both hold. Each case has its table of weights, given with the data. \stV

For these four boards, the tables were checked in integers by two programs written separately, which list all the stacks of $24$ of the board; the check takes less than a minute for each board. Two exhaustive searches, made before the tables were found, give the same result.
\end{proof}

\begin{remark}
For $\cC^{\times}_{10,12}$ one table cannot be enough: there is a fractional partition into stacks of $24$, that is a family of stacks of $24$ with nonnegative coefficients whose sum is $1$ on each cell. The same holds for $\cC^{\times}_{12,14}$, which is why we added the triples. \stX\ A proof by hand of the lower bounds for these four boards is not known. \stO
\end{remark}

\section{Strips of width at most five}\label{subsec:cairo-narrow}

On narrow strips the stacks of $24$ no longer fit well, and the value depends on the width. We begin with the widths where everything is proved by hand.

\begin{proposition}\label{prop:cairo125}
On a strip of width $1$, $2$ and $3$, a stack has at most $4$, $10$ and $18$ tokens respectively. Moreover $\at(\cC_{1,n})=\lceil n/4\rceil$ and $\at(\cC_{2,n})=\lceil n/5\rceil$ for every $n\ge1$, and $\at(\cC_{5,n})=\lceil5n/24\rceil$ for every $n\ge2$. \stH
\end{proposition}

\begin{proof}
\emph{Widths $1$ to $3$.} On a strip of width $1$ a cell has at most two neighbours, so a stack has at most $4$ tokens. On a strip of width $2$ the balls of radius $2$ have at most $9$ cells, so $L(N)\le8$ and $N\le10$ (Proposition~\ref{prop:budget}). On a strip of width $3$ they have at most $13$ cells, so $L(N)\le12$ and $N\le18$. The boards $\cC_{1,k}$, $k\le4$, and $\cC_{2,k}$, $k\le5$, are single stacks (Lemma~\ref{lem:cairo-small}), which gives the two formulas.

\emph{Width $5$.} The lower bound is the volume bound. For the upper bound, $\cC_{5,2}$, $\cC_{5,3}$ and $\cC_{5,4}$ are single stacks, and Appendix~\ref{app:cairo} gives $\cC_{5,9}$, $\cC_{5,14}$, $\cC_{5,19}$ and $\cC_{5,24}$ in $2$, $3$, $4$ and $5$ stacks. Write $n_1=4$, $n_2=9$, $n_3=14$, $n_4=19$, $n_5=24$; for $n\le24$ the formula asks for $i$ stacks when $n_{i-1}<n\le n_i$. If $n=n_{i-1}+k$ with $2\le k\le4$, add $\cC_{5,k}$ to $\cC_{5,n_{i-1}}$. If $n=n_{i-1}+1$, then $n=5=2+3$, or $n=4+(n_{i-2}+2)$ and we add $\cC_{5,4}$ to the previous case. Finally $25=4+21$, and adding perfect boards $\cC_{5,24}$ gives all the larger lengths.
\end{proof}

For the next two widths we use the profile lemma (Lemma~\ref{lem:profile}). The values needed are
\begin{equation}\label{eq:cairo-kappa}
\begin{gathered}
\kappa_2(18)=13,\quad \kappa_2(24)=15,\quad \kappa_3(24)=22,\\
F(18,4)=1,\quad F(23,4)=1,\quad F(24,4)=2,\quad F(24,5)=0 .
\end{gathered}
\end{equation}
Thus a stack of $24$ has at least $15$ cells at distance at most $2$ from its root, at least $22$ at distance at most $3$, at most two at distance $4$ and none beyond.

\begin{theorem}\label{thm:cairo3}
For every $n\ge1$, $\at(\cC_{3,n})=\lceil(n+1)/6\rceil$. \stH
\end{theorem}

\begin{figure}[H]
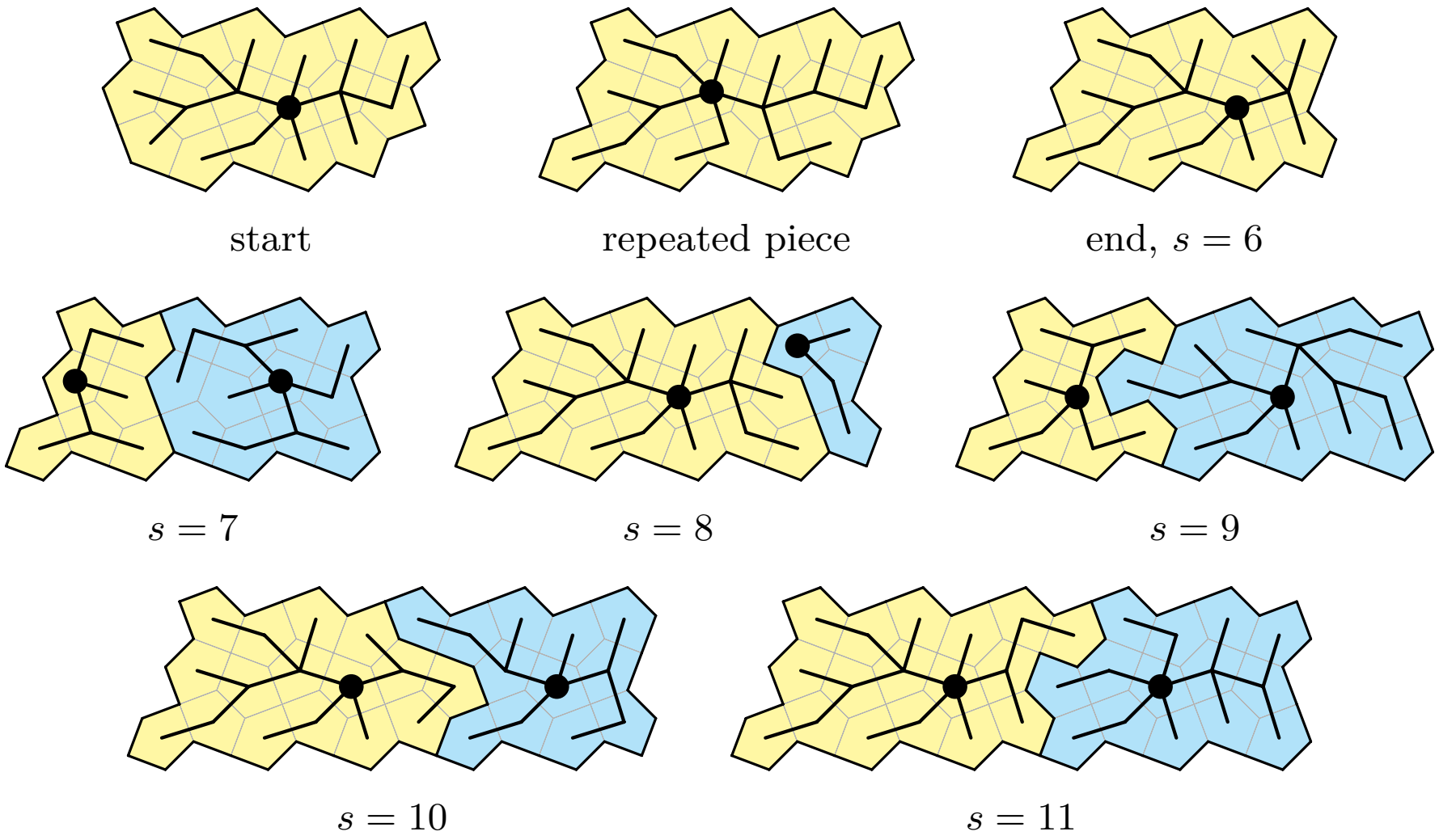

\centering
\begin{tabular}{@{}c@{\hspace{8mm}}c@{\hspace{8mm}}c@{}}
\input{figures/cairo/fig_cairo_w3_start}&\input{figures/cairo/fig_cairo_w3_repeat}&\input{figures/cairo/fig_cairo_w3_end6}\\
{\footnotesize start}&{\footnotesize repeated piece}&{\footnotesize end, $s=6$}
\end{tabular}\\[2mm]
\begin{tabular}{@{}c@{\hspace{6mm}}c@{\hspace{6mm}}c@{}}
\input{figures/cairo/fig_cairo_w3_end7}&\input{figures/cairo/fig_cairo_w3_end8}&\input{figures/cairo/fig_cairo_w3_end9}\\
{\footnotesize $s=7$}&{\footnotesize $s=8$}&{\footnotesize $s=9$}
\end{tabular}\\[2mm]
\begin{tabular}{@{}c@{\hspace{6mm}}c@{}}
\input{figures/cairo/fig_cairo_w3_end10}&\input{figures/cairo/fig_cairo_w3_end11}\\
{\footnotesize $s=10$}&{\footnotesize $s=11$}
\end{tabular}
\caption{Width $3$, drawn horizontally: a start, a piece to repeat and six ends.}
\label{fig:cairo3}
\end{figure}

\begin{proof}
\emph{Upper bound.} For $n\le5$, $\cC_{3,n}$ is a single stack, and a cut gives two stacks for $6\le n\le10$. For $n\ge11$, write $n=5+6m+s$ with $m\ge0$ and $6\le s\le11$. Figure~\ref{fig:cairo3} shows a start (one stack), a piece of $18$ cells that is repeated $m$ times ($m$ stacks), and an end of length $s$, in one stack for $s=6$ and two stacks otherwise. The total is $m+2$ for $s=6$ and $m+3$ for $7\le s\le11$, which is $\lceil(n+1)/6\rceil$ in both cases.

\emph{Lower bound.} A stack has at most $18$ tokens, so at least $\lceil n/6\rceil$ stacks are needed. This is enough unless $n=6k$, where we have to exclude a partition into $k$ stacks of $18$. Suppose that there is one, and place the board in $0\le x\le2$, $0\le y<n$. By~\eqref{eq:cairo-kappa}, a stack of $18$ has at least $13$ cells of depth at most $2$, all of them in the ball of radius $2$ around its root. This ball has at most $13$ cells, and it has $13$ only if the root is $(1,t)$ with $t\ge2$. So the cells of the ball all belong to the stack, and they are exactly its cells of depth at most $2$.

By Lemma~\ref{lem:range}, the stacks that meet the row $y=0$ have their root at distance at most $4$ from it, so $t\in\{2,3,4\}$. The three corresponding balls all contain the row $y=3$. Hence a single stack covers the whole row $y=0$.
\begin{itemize}
\item If $t=2$, the ball of radius $3$ has at most $16$ cells, so the stack has at least two cells of depth at least $4$, whereas $F(18,4)=1$.
\item If $t=4$, the three cells of the row $y=0$ are at distance $4$ from the root: same contradiction.
\item If $t=3$, the row $y=0$ is at distance $3$ and the row $y=1$ at distance $2$ from the root, so the cells of the row $y=1$ have depth exactly $2$. The path in the fusion tree from a cell of the row $y=0$ to the root goes through the row $y=1$, then through a neighbour of the root in the row $y=2$, that is $(0,2)$ or $(1,2)$. Since $18>16$, the five neighbours of the root $(1,3)$ all move onto it. So $(0,2)$ can only absorb $(0,1)$: its other neighbours are the root and $(1,2)$, $(0,3)$, which move onto the root. This stack is the first one it absorbs, so it has one token, and nothing from the row $y=0$ goes through $(0,2)$. So the three cells of the row $y=0$ go through $(1,2)$. The children of $(1,2)$ are among $(1,1)$, $(2,1)$ and $(2,2)$, and beyond them only the cells of the row $y=0$ are not in the ball. Hence $(1,2)$ brings at most $7$ tokens. Three of them come from depth at least $3$, and a stack of at most $6$ tokens has at most two cells of depth at least $2$ ($F(6,2)=2$): so $(1,2)$ brings exactly $7$ tokens.

The stack has $18-13=5$ cells of depth at least $3$, so the four other absorbed stacks, which have $17-7=10$ tokens in all, contain two of them. Now $F(s,2)=0$ for $s\le3$, $F(4,2)=F(5,2)=1$ and $F(6,2)=2$. So one of these four stacks has at least $6$ tokens, or two of them have at least $4$. In the first case the three others have at most $4$ tokens in all, and in the second case the two others have at most $2$. The root thus carries at most $5$, respectively $3$, tokens before absorbing the first stack of at least $6$, respectively $4$: this contradicts the ladder condition. The stack of $7$ brought by $(1,2)$ does not help: it is itself a stack of at least $6$, respectively $4$, so it cannot be absorbed before the others either.\qedhere
\end{itemize}
\end{proof}

\begin{theorem}\label{thm:cairo4}
For every $n\ge1$, $\at(\cC_{4,n})=\lceil n/6\rceil$, except for crossed corners when $6$ divides $n$: $\at(\cC^{\times}_{4,6k})=k+1$ for every $k\ge1$. \stH
\end{theorem}

\begin{proof}
\emph{Upper bound.} Write $n=6q+r$ with $1\le r\le6$. If the corners are bare, or if $n$ is odd, cut off $q$ boards $\cC^{\circ}_{4,6}$ starting from an end with bare corners; there remains a board of length $r$ with $r\le5$, or $\cC^{\circ}_{4,6}$, which is a single stack. If the corners are crossed and $q\ge1$, cut off first a board $\cC_{4,5}$: the rest has odd length and bare corners along the cut. Cut off $q-1$ boards $\cC^{\circ}_{4,6}$ from there; there remains a board of length $r+1$, which is one stack if $r\in\{2,4\}$ and two stacks if $r=6$. This gives $q+1$ stacks for $r\in\{2,4\}$ and $q+2$ for $r=6$, that is $k+1$ for $n=6k$. The same cut $6=5+1$ gives two stacks for $k=1$.

\emph{Lower bound.} The volume bound is $\lceil n/6\rceil$. It remains to show that $\cC^{\times}_{4,6k}$ is not perfect. Suppose it is, and place it in $0\le x\le3$, $0\le y<6k$. By~\eqref{eq:cairo-kappa}, the root of each stack has at least $15$ cells at distance at most $2$ and at least $22$ at distance at most $3$. Consider the cells at distance at most $4$ from the row $y=0$. All of them have $|B_2|\le14$, except $(2,1)$, $(1,2)$, $(2,3)$ and $(1,4)$. Moreover $|B_3(2,1)|\le19$ and $|B_3(1,2)|\le21$. So the stacks that meet the row $y=0$ have their root at $(2,3)$ or $(1,4)$.

If two different stacks meet the row $y=0$, they have at least $15$ cells each in the balls $B_2(2,3)$ and $B_2(1,4)$, hence at least $30$ cells in the rows $1$ to $6$, which have only $24$ cells. So a single stack covers the row $y=0$. If its root is $(2,3)$, three cells of this row are at distance $4$ from it, whereas $F(24,4)=2$. If its root is $(1,4)$, the cell $(3,0)$ is at distance $5$, whereas $F(24,5)=0$.
\end{proof}

In particular $\cC^{\times}_{4,6}$ needs two stacks, although $\cC^{\circ}_{4,6}$ is a single stack of $24$: the kind of the corners matters.

\section{Widths six and eight}\label{subsec:cairo68}

\begin{theorem}\label{thm:cairo68}
Let $n\ge4$.
\begin{enumerate}
\item $\at(\cC_{6,n})=\lceil n/4\rceil$, except $\at(\cC_{6,7})=3$ and $\at(\cC^{\times}_{6,4k})=k+1$ for every $k\ge1$.
\item $\at(\cC_{8,n})=\lceil n/3\rceil$, except in the following cases, where one more stack is needed: $n=8$, with either kind of corners; $n$ odd and divisible by $3$; $n$ divisible by $6$ and crossed corners.
\end{enumerate}
\stH\ for all lengths, except the lower bound for $\cC_{6,7}$ \stV.
\end{theorem}

\begin{figure}[H]
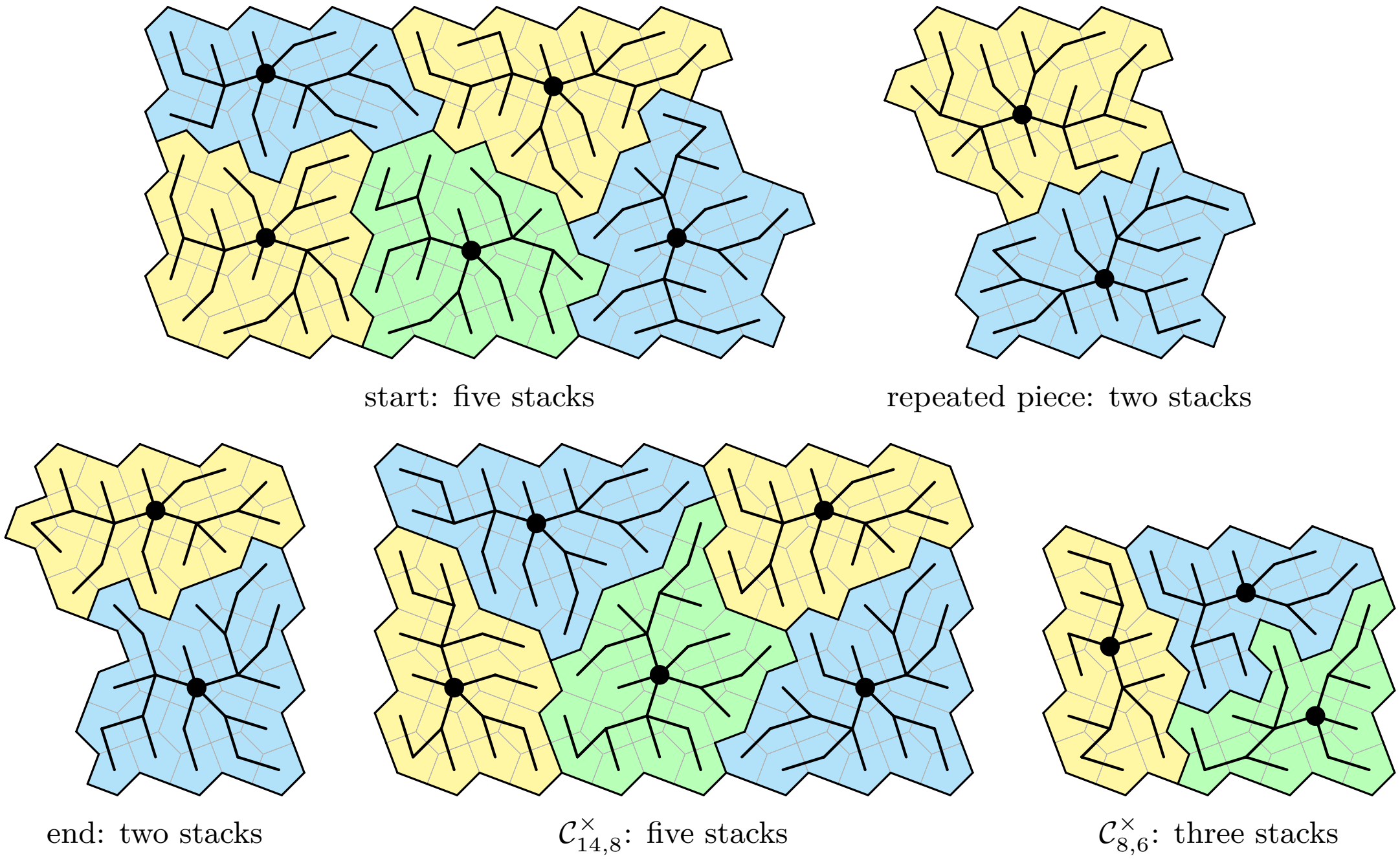

\centering
\begin{tabular}{@{}c@{\hspace{7mm}}c@{}}
\input{figures/cairo/fig_cairo_w8_start}&\input{figures/cairo/fig_cairo_w8_repeat}\\
{\footnotesize start: five stacks}&{\footnotesize repeated piece: two stacks}
\end{tabular}\\[2mm]
\begin{tabular}{@{}c@{\hspace{7mm}}c@{\hspace{7mm}}c@{}}
\input{figures/cairo/fig_cairo_w8_end}&\input{figures/cairo/fig_cairo_14_8x}&\input{figures/cairo/fig_cairo_8_6}\\
{\footnotesize end: two stacks}&{\footnotesize $\cC^{\times}_{14,8}$: five stacks}&{\footnotesize $\cC^{\times}_{8,6}$: three stacks}
\end{tabular}
\caption{Width $8$, crossed corners. The first three drawings give $\cC^{\times}_{20+6m,8}$ in $7+2m$ stacks.}
\label{fig:cairo8}
\end{figure}

\begin{proof}[Upper bounds]
When $n$ is odd, one of the two ends of the strip has bare corners and the other crossed corners. Beyond the bare end, one can add a $\cC^{\circ}_{6,4}$ (one stack) or a $\cC^{\circ}_{8,6}$ (two stacks), which are perfect; the same holds at both ends of a board with bare corners. This increases $n$ by $4$ and the number of stacks by $1$ for the width $6$, and $n$ by $6$ and the number of stacks by $2$ for the width $8$. Boards with crossed corners are cut into two boards of odd length. We use the drawings of Appendix~\ref{app:cairo} and the values already proved for the widths $3$ to $5$.

\emph{Width $6$.} For $n$ odd, start from $\cC_{6,5}$ (two stacks) and $\cC_{6,11}$ (three stacks, in the appendix); $\cC_{6,7}=\cC_{6,4}+\cC_{6,3}$ has three stacks. Bare corners are done in Theorem~\ref{thm:cairo-torus}. For crossed corners and $n=4k$, the value is $k+1$: for $k=1$ by Theorem~\ref{thm:cairo4}, for $k=2$ by Figure~\ref{fig:cairo8}, for $k=3$ by $12=6+6$, and for $k\ge4$ by $4k=5+(4k-5)$, which has $2+(k-1)$ stacks. For crossed corners and $n\equiv2\pmod4$, the lengths $6$, $10$, $14$, $18$ are in the appendix, and $n=11+(n-11)$ has $3+(n-10)/4=\lceil n/4\rceil$ stacks for $n\ge22$.

\emph{Width $8$.} For $n$ odd, start from $\cC_{8,5}$ (two stacks), $\cC_{8,7}$ (three stacks, in the appendix) and $\cC_{8,9}=\cC_{8,5}+\cC_{8,4}$ (four stacks). Bare corners are done in Theorem~\ref{thm:cairo-torus}. For crossed corners: $\cC^{\times}_{8,6}$ has three stacks (Figure~\ref{fig:cairo8}); if $n=6j$ with $j\ge2$, then $n=5+(6j-5)$ has $2+(2j-1)$ stacks; if $n\equiv4\pmod6$, then $n=4$ is in Theorem~\ref{thm:cairo4}, and otherwise $n=5+(n-5)$ has $2+(n-4)/3=\lceil n/3\rceil$ stacks. If $n\equiv2\pmod6$, then $n=8$ is in Proposition~\ref{prop:cairo88}, and Figure~\ref{fig:cairo8} gives $n=14$ in five stacks and, for $n=20+6m$, a start, a piece repeated $m$ times and an end, with $7+2m=\lceil n/3\rceil$ stacks in all.
\end{proof}

\providecommand{\ca}[1]{\mathsf{#1}}
\subsection*{Anatomy of a stack of $24$}

\begin{figure}[H]
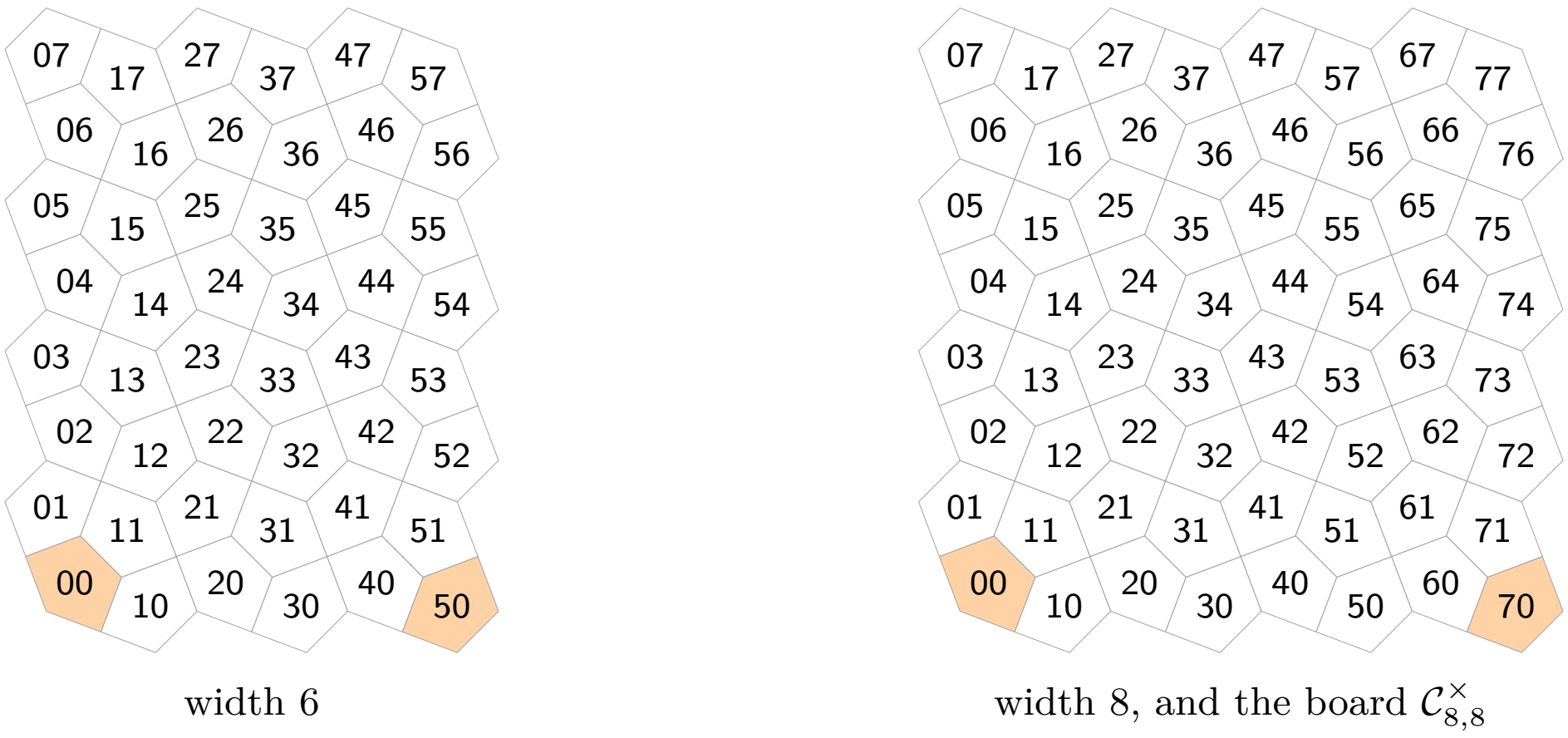

\centering
\begin{minipage}[b]{0.42\textwidth}\centering\input{figures/cairo/fig_cairo_labels_6}\par\smallskip\footnotesize width $6$\end{minipage}\hspace{1em}
\begin{minipage}[b]{0.5\textwidth}\centering\input{figures/cairo/fig_cairo_labels_8}\par\smallskip\footnotesize width $8$, and the board $\cC^{\times}_{8,8}$\end{minipage}
\caption{Names of the cells at the crossed end of a strip. The crossed corners are in orange.}
\label{fig:cairo-labels}
\end{figure}

In the rest of this section, $\ca{xy}$ is the cell $(x,y)$ (Figure~\ref{fig:cairo-labels}). For the additional stacks we use the exact shape of the stacks of $24$.

\begin{lemma}[Anatomy]\label{lem:cairo-anatomy}
Let $C$ be the target of a stack of $24$ tokens. The five neighbours of $C$ are on the board and move onto $C$, with $1,2,4,8,8$ tokens. Call \emph{big} the two that bring $8$ tokens and \emph{small} the three others. A big cell $u$ has five neighbours on the board, exactly one of which is a neighbour of $C$. Its three other neighbours besides $C$, which we call its \emph{outer cells}, move onto $u$ with $1,2,4$ tokens. Moreover:
\begin{enumerate}
\item the two big cells have no common outer cell;
\item call \emph{free} a cell of the board which is neither $C$, nor a neighbour of $C$, nor an outer cell. A small or outer cell that brings $2$ tokens absorbs one free neighbour. One that brings $4$ tokens absorbs at least two free neighbours, and its stack contains at most one cell at two moves from it. Two cells never absorb the same free neighbour;
\item at most two cells of the stack are at distance $4$ from $C$. They arrive through different big cells, each of which is at distance $3$ from the cell it brings.
\end{enumerate}
\stH
\end{lemma}

\begin{proof}
By Theorem~\ref{thm:cairo24} the absorption sequence is $[1,2,4,8,8]$. In its proof we saw that a neighbour of $C$ absorbs at most three stacks. A big cell $u$ absorbs exactly three, with $8=1+1+2+4$, so its neighbours other than $C$ include three cells that are not neighbours of $C$; the fifth neighbour is a common neighbour of $u$ and $C$, which exists since each neighbour of $C$ is adjacent to another one, and which is on the board. Point~1 holds because a cell moves only once. For point~2, the cells absorbed by a small or outer cell are among its neighbours, and those that are not free move elsewhere; a stack of $4$ is $1+1+2$ or $1+1+1+1$. For point~3, a cell at distance $4$ has depth $4$ (Lemma~\ref{lem:range}) and arrives through a chain of stacks of $8,4,2,1$ tokens; a stack of $8$ contains only one such chain.
\end{proof}

So in each group of three cells (the small cells, or the outer cells of one big cell), one brings $1$ token, another $2$, another $4$. We use this in the following form: a group contains at most one \emph{dead end}, that is a cell without free neighbour, and at least one cell with two free neighbours. We write $u\,(v,v',v'')$ for a possible big cell $u$ and its outer cells, and we say that a cell \emph{has only} $v$ when $v$ is its only free neighbour. A cell that has fewer than five neighbours on the board, or two common neighbours with $C$, is never big.

The strip is $0\le x\le a-1$, $y\ge0$, with $a=6$ or $a=8$, and the corners $\ca{00}$ and $(a-1,0)$ are crossed. If the strip is cut at some height, there are fewer cells and fewer neighbours, and all the arguments below remain valid.

\begin{lemma}\label{lem:cairo-roots}
No stack of $24$ has its root at $\ca{11}$, $\ca{21}$, $\ca{31}$, $\ca{12}$, $\ca{13}$, $\ca{15}$, nor at $\ca{42}$ if $a=6$, nor at $\ca{51}$ or $\ca{62}$ if $a=8$. \stH
\end{lemma}

\begin{proof}
The translations by $2$ in $x$ and in $y$ preserve the tiling. So it suffices to look at $\ca{11}$, $\ca{21}$, $\ca{31}$ (which gives $\ca{51}$), $\ca{12}$, $\ca{13}$ (which gives $\ca{15}$) and $\ca{62}$ for $a=8$ (which gives $\ca{42}$ for $a=6$).
\begin{center}\small
\begin{tabular}{@{}c >{\raggedright\arraybackslash}p{6.4cm} >{\raggedright\arraybackslash}p{7.6cm}@{}}
\toprule
$C$ & possible big cells (outer cells) & conclusion\\
\midrule
$\ca{11}$ & $\ca{21}\,(\ca{31},\ca{22},\ca{20})$; $\ca{12}\,(\ca{22},\ca{13},\ca{02})$ & common outer cell $\ca{22}$\\
$\ca{21}$ & $\ca{31}\,(\ca{41},\ca{32},\ca{30})$; $\ca{22}\,(\ca{32},\ca{23},\ca{33})$; $\ca{11}\,(\ca{01},\ca{10},\ca{00})$ & the first two share $\ca{32}$; if $\ca{11}$ is big, it has two dead ends, $\ca{10}$ and $\ca{00}$\\
$\ca{31}$ & $\ca{41}\,(\ca{51},\ca{42},\ca{40})$; $\ca{32}\,(\ca{42},\ca{33},\ca{22})$; $\ca{21}\,(\ca{22},\ca{11},\ca{12})$ & so $\ca{41}$ and $\ca{21}$. Small cells: $\ca{32}$ has only $\ca{33}$, $\ca{20}$ has only $\ca{10}$, $\ca{30}$ has none. None can bring $4$\\
$\ca{12}$ & $\ca{22}\,(\ca{32},\ca{23},\ca{33})$; $\ca{13}\,(\ca{23},\ca{14},\ca{03})$; $\ca{11}\,(\ca{01},\ca{10},\ca{00})$ & the first two share $\ca{23}$; if $\ca{11}$ is big, it has two dead ends, $\ca{01}$ and $\ca{00}$\\
$\ca{13}$ & $\ca{23}\,(\ca{33},\ca{24},\ca{22})$; $\ca{14}\,(\ca{24},\ca{15},\ca{04})$; $\ca{12}\,(\ca{22},\ca{11},\ca{21})$ & so $\ca{14}$ and $\ca{12}$. Small cells: $\ca{23}$ has only $\ca{33}$, $\ca{02}$ has only $\ca{01}$, $\ca{03}$ has none. None can bring $4$\\
$\ca{62}$ & $\ca{63}\,(\ca{64},\ca{53},\ca{54})$; $\ca{52}\,(\ca{53},\ca{42},\ca{51})$; $\ca{61}\,(\ca{71},\ca{51},\ca{60})$ & so $\ca{63}$ and $\ca{61}$. Small cells: $\ca{52}$ has only $\ca{42}$, $\ca{73}$ has only $\ca{74}$, $\ca{72}$ has none. None can bring $4$\\
\bottomrule
\end{tabular}
\end{center}
Each conclusion contradicts Lemma~\ref{lem:cairo-anatomy}.
\end{proof}

\begin{theorem}\label{thm:cairo-ends}
A strip of width $6$ or $8$ with an end whose two corners are crossed has no partition into stacks of $24$, whatever its length. \stH
\end{theorem}

\begin{proof}[Proof for the width $6$]
Every stack considered here has $24$ tokens. Each time, we list the possible roots at distance at most $4$ from a given cell, without those of Lemma~\ref{lem:cairo-roots} and those that do not have five neighbours.

\emph{(A) A stack that contains $\ca{00}$, $\ca{01}$ or $\ca{10}$ contains $\ca{23}$.} The possible roots are $\ca{23}$, its neighbours $\ca{22},\ca{33},\ca{14},\ca{24}$, and $\ca{32}$, $\ca{41}$. We show that \emph{every} stack with root $\ca{32}$ or $\ca{41}$ contains $\ca{23}$.

Root $\ca{32}$. The possible big cells are $\ca{42}\,(\ca{52},\ca{43},\ca{53})$, $\ca{33}\,(\ca{43},\ca{34},\ca{23})$, $\ca{22}\,(\ca{23},\ca{12},\ca{21})$ and $\ca{31}\,(\ca{21},\ca{30},\ca{20})$. If $\ca{23}$ is not in the stack, they are $\ca{42}$ and $\ca{31}$. The small cells $\ca{33}$ and $\ca{22}$ then have only $\ca{34}$ and $\ca{12}$, so $\ca{41}$ brings $4$ and absorbs $\ca{51}$ and $\ca{40}$. Hence $\ca{52}$ and $\ca{30}$ are dead ends, $\ca{53}$ has only $\ca{54}$ and $\ca{20}$ has only $\ca{10}$. So $\ca{43}$ brings $4$ and absorbs $\ca{44}$ and $\ca{34}$, and $\ca{21}$ brings $4$ and absorbs $\ca{11}$ and $\ca{12}$. Then $\ca{33}$ and $\ca{22}$ are two dead ends among the small cells, a contradiction.

Root $\ca{41}$. The big cells are $\ca{42}\,(\ca{52},\ca{43},\ca{53})$ and $\ca{31}\,(\ca{21},\ca{30},\ca{20})$, the only possible ones. The small cells $\ca{51}$ and $\ca{40}$ have only $\ca{50}$, so $\ca{32}$ brings $4$ and absorbs $\ca{22}$ and $\ca{33}$. As before, $\ca{43}$ absorbs $\ca{44}$ and $\ca{34}$, and $\ca{21}$ absorbs $\ca{11}$ and $\ca{12}$. One of the two cells $\ca{22}$, $\ca{33}$ brings $2$ to $\ca{32}$, and the only cell left for it is $\ca{23}$.

\emph{(B) A stack that contains $\ca{30}$ contains $\ca{33}$.} The possible roots are $\ca{33}$, its five neighbours, and $\ca{41}$, for which we have just seen it.

\emph{(C) A stack that contains $\ca{52}$ contains one of the cells $\ca{22},\ca{32},\ca{42},\ca{23},\ca{33}$.} This is clear for the roots $\ca{41},\ca{22},\ca{32},\ca{23},\ca{33},\ca{43},\ca{24},\ca{34}$, which are one of these cells or a neighbour of one. There remain $\ca{44}$, $\ca{35}$ and $\ca{45}$. At $\ca{44}$, the possible big cells are $\ca{45}\,(\ca{46},\ca{35},\ca{36})$, $\ca{34}\,(\ca{35},\ca{24},\ca{33})$ and $\ca{43}\,(\ca{53},\ca{33},\ca{42})$: one of $\ca{34}$, $\ca{43}$ is big, so $\ca{33}$ is taken. At $\ca{35}$, the cell $\ca{52}$ is at distance $4$ and arrives through $\ca{34}$, which is therefore big and takes $\ca{33}$. At $\ca{45}$, it arrives through the big cell $\ca{44}\,(\ca{54},\ca{34},\ca{43})$, then through the outer cell that brings $4$, at distance $2$ from $\ca{52}$. This is not $\ca{34}$, too far, nor $\ca{54}$, which has only $\ca{53}$. So it is $\ca{43}$, which absorbs two of the three cells $\ca{53},\ca{33},\ca{42}$.

\emph{Conclusion.} Suppose that there is a partition, and let $P$ be the stack that contains $\ca{50}$. Its root is $\ca{41},\ca{22},\ca{32},\ca{33}$ or $\ca{43}$.

If it is $\ca{43}$, then $\ca{33}\in P$, so $\ca{30}\in P$ by (B). The cells $\ca{50}$ and $\ca{30}$ are both at distance $4$. The first one arrives through the big cell $\ca{42}\,(\ca{52},\ca{32},\ca{41})$, so the second one arrives through $\ca{33}\,(\ca{23},\ca{32},\ca{22})$, the only other possible big cell at distance $3$ from $\ca{30}$. But then $\ca{32}$ would be a common outer cell.

Otherwise, $P$ contains $\ca{23}$: it is a neighbour of $\ca{22}$ and of $\ca{33}$, and we have seen it for $\ca{41}$ and $\ca{32}$. By (A), $P$ contains $\ca{00}$, $\ca{01}$ and $\ca{10}$.
\begin{itemize}
\item Root $\ca{33}$: $\ca{00},\ca{01},\ca{50}$ are all at distance $4$, one too many.
\item Root $\ca{41}$: $\ca{00}$ and $\ca{01}$ are at distance $4$, and both can arrive only through $\ca{31}$, a contradiction.
\item Root $\ca{32}$: $\ca{00}$ and $\ca{01}$ are at distance $4$, and arrive through $\ca{22}$ and $\ca{31}$, which would be two big cells with the common outer cell $\ca{21}$, a contradiction.
\item Root $\ca{22}$: $\ca{50}$ is at distance $4$ and arrives through the big cell $\ca{32}\,(\ca{42},\ca{31},\ca{41})$, then through $\ca{41}$, which brings $4$: these are exactly $\ca{41},\ca{40},\ca{51},\ca{50}$. So $\ca{31}$ and $\ca{42}$ bring $1$ and $2$, in some order. The other big cell is not $\ca{21}$, which also has $\ca{31}$ as an outer cell.

If it is $\ca{23}\,(\ca{24},\ca{13},\ca{14})$, the cells $\ca{00}$ and $\ca{10}$ can arrive only through the small cells $\ca{12}$ and $\ca{21}$, from which they are at distance $2$ ($\ca{31}$ brings at most $2$, and the other cells are too far). Both would have to be brought by the only small cell that brings $4$, which brings only one cell at two moves from it. Contradiction.

If it is $\ca{12}\,(\ca{13},\ca{02},\ca{11})$, then $P$ already contains the five cells $\ca{22},\ca{32},\ca{42},\ca{23},\ca{33}$. By (B) and (C), it also contains $\ca{30}$ and $\ca{52}$. The cell $\ca{52}$ is at distance at least $3$ from the small cells and from $\ca{31}$, so it can come only through $\ca{42}$, which therefore brings $2$, and $\ca{31}$ brings $1$. Then $\ca{30}$ can come only through $\ca{21}$, from which it is at distance $2$. But $\ca{21}$ has only $\ca{20}$ and brings at most $2$. Contradiction.\qedhere
\end{itemize}
\end{proof}

\begin{proof}[Proof for the width $8$]
Let $K=\{\ca{51},\ca{42},\ca{43}\}$.

\emph{(A) A stack that contains $\ca{50}$ or $\ca{70}$ contains at least two cells of $K$.} The possible roots are $\ca{41},\ca{61},\ca{22},\ca{32},\ca{42},\ca{52},\ca{33},\ca{43},\ca{53},\ca{63},\ca{54}$. For $\ca{41},\ca{42},\ca{52},\ca{43},\ca{53}$, the root and its neighbours are enough.
\begin{itemize}
\item Root $\ca{32}$: $\ca{42}$ is a neighbour. The possible big cells are $\ca{42}$ and $\ca{33}$, which take $\ca{43}$, and $\ca{22}$ and $\ca{31}$, which have $\ca{21}$ in common. So $\ca{43}$ is taken.
\item Roots $\ca{22}$, $\ca{33}$, $\ca{54}$. Only $\ca{50}$ is close enough, at distance $4$. It arrives through the big cell $\ca{32}\,(\ca{42},\ca{31},\ca{41})$ for $\ca{22}$ and $\ca{33}$, and through $\ca{53}\,(\ca{43},\ca{52},\ca{42})$ for $\ca{54}$. This settles $\ca{33}$, a neighbour of $\ca{43}$, and $\ca{54}$. For $\ca{22}$, the cell $\ca{50}$ then goes through $\ca{41}$, which brings $4$ and has only the free neighbours $\ca{51}$ and $\ca{40}$: it absorbs $\ca{51}$.
\item Root $\ca{61}$: the big cells are $\ca{62}\,(\ca{72},\ca{63},\ca{73})$ and $\ca{51}\,(\ca{41},\ca{50},\ca{40})$. The small cells $\ca{71}$ and $\ca{60}$ have only $\ca{70}$, so $\ca{52}$ brings $4$ and absorbs $\ca{53}$ and $\ca{42}$.
\item Root $\ca{63}$: the possible big cells are $\ca{64}\,(\ca{74},\ca{65},\ca{75})$, $\ca{53}\,(\ca{43},\ca{52},\ca{42})$ and $\ca{62}\,(\ca{72},\ca{52},\ca{61})$. If $\ca{53}$ is big, we are done. Otherwise they are $\ca{64}$ and $\ca{62}$, and the small cell $\ca{73}$ is a dead end. So $\ca{53}$ brings at least $2$ and absorbs $\ca{43}$ or $\ca{42}$. If $\ca{52}$ brings at least $2$, it absorbs another cell, $\ca{42}$ or $\ca{51}$. If $\ca{52}$ brings $1$, then $\ca{72}$ brings $2$ and absorbs $\ca{71}$, so $\ca{61}$, which brings $4$, absorbs $\ca{60}$ and $\ca{51}$.
\end{itemize}
Suppose that there is a partition. Since $K$ has only three cells, $\ca{50}$ and $\ca{70}$ are in the same stack $T$. Its root is at distance at most $4$ from $\ca{70}$: it is $\ca{41},\ca{61},\ca{42},\ca{52},\ca{53}$ or $\ca{63}$. For $\ca{63}$, the two cells are at distance $4$, so they arrive through two different big cells at distance $3$ from them; these can only be $\ca{62}$ and $\ca{53}$, which have $\ca{52}$ in common. So $\ca{63}$ is excluded.

\emph{(B) If the root of $T$ is not $\ca{41}$, then $T$ contains $K$.}
\begin{itemize}
\item Roots $\ca{42}$ and $\ca{53}$: only $\ca{51}$ is missing. The cell $\ca{70}$ is at distance $4$ and arrives through the big cell $\ca{52}$, whose outer cells are $\ca{62},\ca{51},\ca{61}$ in both cases.
\item Root $\ca{61}$: we have seen that $\ca{52}$ absorbs $\ca{53}$ and $\ca{42}$. Among the outer cells of $\ca{62}$, $\ca{72}$ is a dead end and $\ca{73}$ has only $\ca{74}$, so $\ca{63}$ absorbs $\ca{64}$ and $\ca{54}$. Among those of $\ca{51}$, $\ca{50}$ is a dead end and $\ca{40}$ has only $\ca{30}$, so $\ca{41}$ absorbs $\ca{31}$ and $\ca{32}$. One of the two cells $\ca{53}$, $\ca{42}$ brings $2$ to $\ca{52}$, and the only cell left for it is $\ca{43}$.
\item Root $\ca{52}$: only $\ca{43}$ is missing. The possible big cells are $\ca{53}$ and $\ca{42}$, which take it, and then $\ca{62}\,(\ca{72},\ca{63},\ca{73})$ and $\ca{51}\,(\ca{41},\ca{50},\ca{40})$. Suppose that they are the last two and that $\ca{43}\notin T$. Then $\ca{53}$ has only $\ca{54}$ and $\ca{42}$ has only $\ca{32}$, so $\ca{61}$ brings $4$ and absorbs $\ca{71}$ and $\ca{60}$. The outer cells $\ca{72}$ and $\ca{50}$ are again dead ends and, as for the previous root, $\ca{63}$ absorbs $\ca{64}$ and $\ca{54}$, and $\ca{41}$ absorbs $\ca{31}$ and $\ca{32}$. Then $\ca{53}$ and $\ca{42}$ are two dead ends, a contradiction.
\end{itemize}

\emph{(C) A stack with root $\ca{14}$ contains $\ca{12}$, and also $\ca{22}$ or $\ca{33}$.} The possible big cells are $\ca{24}\,(\ca{34},\ca{25},\ca{35})$, $\ca{15}\,(\ca{25},\ca{16},\ca{05})$ and $\ca{13}\,(\ca{03},\ca{12},\ca{02})$. The first two have $\ca{25}$ in common, so $\ca{13}$ is big and $\ca{12}$ is taken. Suppose that neither $\ca{22}$ nor $\ca{33}$ is in the stack. Then the small cell $\ca{23}$ brings $1$. If $\ca{15}$ is big, the small cell $\ca{04}$ is a dead end, so it brings $1$ too. If $\ca{24}$ is big, $\ca{04}$ has only $\ca{05}$, so $\ca{15}$ brings $4$ and absorbs $\ca{16}$ and $\ca{05}$, and $\ca{04}$ brings $1$. Contradiction in both cases.

\emph{If the root of $T$ is not $\ca{41}$.} The other stacks avoid $K$. The cell $\ca{00}$ is at distance at least $5$ from the root of $T$, so another stack $P$ contains it.

A stack that avoids $K$ and contains $\ca{00}$ or $\ca{10}$ has root $\ca{23}$ or $\ca{14}$. Indeed, among the possible roots $\ca{14},\ca{22},\ca{23},\ca{32},\ca{33},\ca{41},\ca{42}$, the cells $\ca{41}$, $\ca{32}$, $\ca{33}$ and $\ca{42}$ are in $K$ or adjacent to a cell of $K$. For $\ca{22}$, the possible big cells are $\ca{32}$, which takes $\ca{42}$ and is excluded, $\ca{23}\,(\ca{24},\ca{13},\ca{14})$, $\ca{12}\,(\ca{13},\ca{02},\ca{11})$ and $\ca{21}\,(\ca{31},\ca{11},\ca{20})$. As $\ca{12}$ has an outer cell in common with each of the two others, the big cells are $\ca{23}$ and $\ca{21}$. But then, without $K$, the small cells $\ca{32}$, $\ca{33}$, $\ca{12}$ have only $\ca{41}$, $\ca{34}$, $\ca{02}$, and none can bring $4$.

Suppose $\ca{10}\in T$. The root of $T$ is then $\ca{42}$, the only one at distance at most $4$ from $\ca{10}$. We have seen that $\ca{52}$ is big. The cell $\ca{10}$ arrives through the other big cell, $\ca{41}$ or $\ca{32}$; it is not $\ca{41}$, which has $\ca{51}$ in common with $\ca{52}$. So $\ca{32}$ is big, and $T$ contains $\ca{33}$ and $\ca{22}$. But $P$ contains one of these two cells, by (C) or because they are neighbours of $\ca{23}$. Contradiction.

So $\ca{10}\notin T$. The stack of $\ca{10}$ and the stack $P$ of $\ca{00}$ avoid $K$, so both contain $\ca{23}$: they are the same stack. Its root, $\ca{23}$ or $\ca{14}$, is at distance $4$ from both $\ca{00}$ and $\ca{10}$, which therefore arrive through two different big cells, at distance $3$ from them. For $\ca{14}$, only $\ca{13}$ is suitable. For $\ca{23}$, only $\ca{13}$ and $\ca{22}$ are, but they have $\ca{12}$ in common. Contradiction.

\emph{If the root of $T$ is $\ca{41}$.} The cell $\ca{70}$ is at distance $4$ and arrives through the big cell $\ca{51}\,(\ca{61},\ca{52},\ca{50})$. The other big cell is not $\ca{42}$, which also takes $\ca{52}$: it is $\ca{31}\,(\ca{21},\ca{30},\ca{20})$. The small cell $\ca{40}$ is a dead end, so $\ca{42}$ and $\ca{32}$ bring $2$ and $4$, in some order. Among the outer cells of $\ca{31}$, $\ca{30}$ is a dead end and $\ca{20}$ has only $\ca{10}$, so $\ca{21}$ brings $4$ and absorbs at least two of the three cells $\ca{22},\ca{11},\ca{12}$. Let $L=\{\ca{11},\ca{12},\ca{22},\ca{33},\ca{43}\}$. Then $T$ contains at least four cells of $L$: if $\ca{32}$ brings $4$, it absorbs $\ca{22}$ and $\ca{33}$, and $\ca{21}$ absorbs $\ca{11}$ and $\ca{12}$; if $\ca{42}$ brings $4$, it absorbs $\ca{43}$ and $\ca{53}$, $\ca{32}$ absorbs $\ca{22}$ or $\ca{33}$, and $\ca{21}$ absorbs two other cells of $L$.

The cells $\ca{00}$, $\ca{01}$ and $\ca{70}$ are at distance $4$ from $\ca{41}$, so $T$ does not contain both $\ca{00}$ and $\ca{01}$. Let $P$ be the stack that contains a missing one. It contains at most one cell of $L$, and none of the cells $\ca{41},\ca{31},\ca{32},\ca{42},\ca{51},\ca{40}$. Its root is neither $\ca{32}$, nor $\ca{22}$ or $\ca{33}$, neighbours of $\ca{32}$, nor $\ca{23}$, a neighbour of $\ca{22}$ and of $\ca{33}$, nor $\ca{14}$, by (C). There remains $\ca{24}$, at distance $5$ from $\ca{00}$ and $4$ from $\ca{01}$, which arrives through $\ca{23}$ or $\ca{14}$. If $\ca{23}$ is big, it takes $\ca{22}$ and $\ca{33}$, which is too many. If $\ca{14}\,(\ca{15},\ca{04},\ca{13})$ is big, the other big cell is neither $\ca{25}$, which also takes $\ca{15}$, nor $\ca{23}$, which also takes $\ca{13}$. So it is $\ca{34}$, which takes $\ca{33}$ and $\ca{43}$, again too many. Contradiction.
\end{proof}

\begin{proof}[Proof of Theorem~\ref{thm:cairo68}: lower bounds]
The volume bound gives $\lceil n/4\rceil$ and $\lceil n/3\rceil$. The two boards $8\times8$ are treated in Proposition~\ref{prop:cairo88}, and $\cC_{6,7}$ below. In each of the other exceptional cases, one stack fewer would mean a perfect board, and at least one end of the strip has two crossed corners. Theorem~\ref{thm:cairo-ends} excludes it.
\end{proof}

\begin{figure}[H]
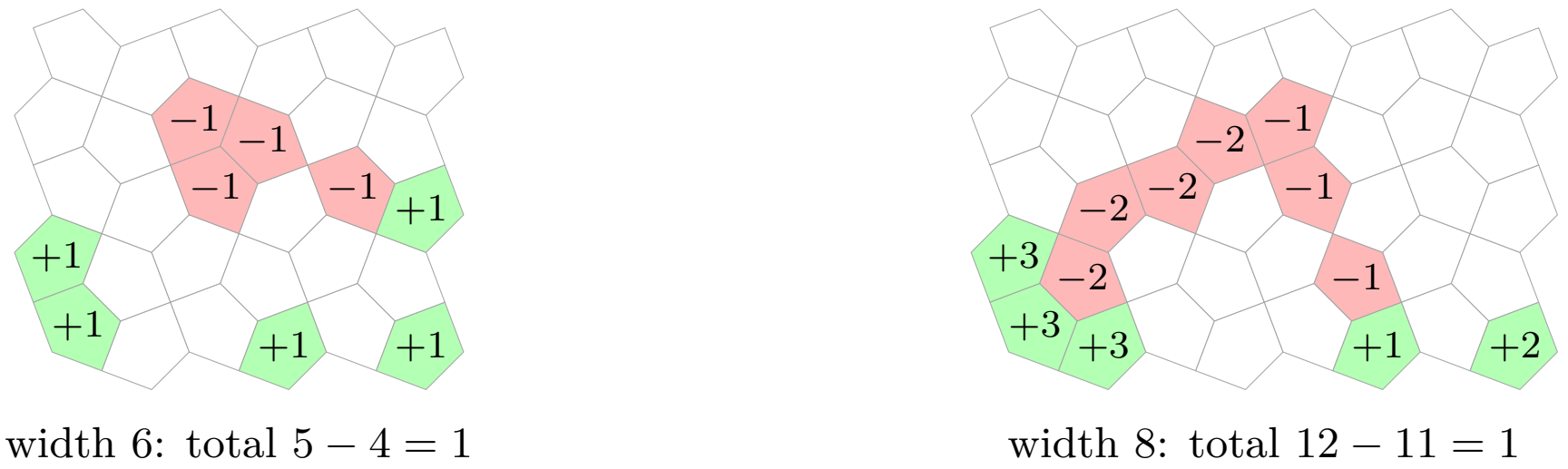

\centering
\begin{minipage}[b]{0.42\textwidth}\centering\input{figures/cairo/fig_cairo_weights_6}\par\smallskip\footnotesize width $6$: total $5-4=1$\end{minipage}\hspace{1em}
\begin{minipage}[b]{0.45\textwidth}\centering\input{figures/cairo/fig_cairo_weights_8}\par\smallskip\footnotesize width $8$: total $12-11=1$\end{minipage}
\caption{Weights of the end of a strip, whose corners are crossed. The strip goes on upwards with zero weights (white cells). Every stack of $24$ has weight at most $0$.}
\label{fig:cairo-weights}
\end{figure}

\begin{remark}[A second argument, with weights]
Give to the cells of the crossed end the weights of Figure~\ref{fig:cairo-weights}, and weight $0$ to all the other cells of the strip. The total weight is $5-4=1$ for the width $6$ and $12-11=1$ for the width $8$, whereas every stack of $24$ contained in the strip has weight at most $0$, wherever it lies. So the board is not perfect. This property is checked by listing the stacks of $24$ that meet the weighted cells. \stV
\end{remark}

\subsection*{The boards $\cC^{\times}_{8,8}$ and $\cC_{6,7}$}

\begin{proof}[End of the proof of Proposition~\ref{prop:cairo88}: crossed corners]
We assumed that three stacks are enough, and found a stack $T$ of $24$ tokens with root $\ca{41}$, which contains the corners $\ca{00}$ and $\ca{70}$, both at distance $4$. The two other stacks have $40$ tokens in all, so each of them has between $16$ and $24$. Recall that a stack of at most $23$ tokens has at most one cell of depth $4$, a stack of $24$ at most two, and that no cell is deeper~\eqref{eq:cairo-kappa}.

\emph{Sharing out the cells.} By Lemma~\ref{lem:cairo-anatomy}, $T$ contains neither $\ca{01}$ nor $\ca{72}$, which are also at distance $4$ from $\ca{41}$. It does not contain $\ca{05},\ca{07},\ca{27},\ca{37},\ca{76},\ca{77}$ either, which are farther away. If a single stack contained $\ca{07}$ and $\ca{77}$, then by the half-turn it would be of the same kind as $T$, with root $\ca{36}$, and it would contain neither $\ca{76}$ nor $\ca{01}$. The last stack would contain both cells, which are at distance $10$: impossible, since two cells of a stack are at distance at most $8$. So there are a stack $X$ that contains $\ca{07}$ and another stack $Y$ that contains $\ca{77}$. Now $\ca{01}$ is at distance $10$ from $\ca{77}$, $\ca{72}$ at distance $10$ from $\ca{07}$, $\ca{76}$ at distance $10$ from $\ca{01}$, and $\ca{05}$ at distance $9$ from $\ca{72}$. Hence
\[X\supset\{\ca{01},\ca{05},\ca{07}\},\qquad Y\supset\{\ca{72},\ca{76},\ca{77}\}.\]

\emph{$Y$ does not contain $\ca{27}$.} Otherwise its root would be at distance at most $4$ from $\ca{72}$, $\ca{77}$ and $\ca{27}$: it is $\ca{44}$ or $\ca{55}$. At $\ca{44}$, the three cells are at distance $4$, one too many. At $\ca{55}$, $\ca{72}$ and $\ca{27}$ are at distance $4$, so $Y$ has $24$ tokens, and these cells arrive through the big cells $\ca{54}$ and $\ca{45}$. They are the only two cells of depth $4$. So $\ca{76}$ and $\ca{77}$, at distance $3$, have depth $3$: they come through a neighbour of $\ca{55}$ at distance $2$ from them, that is through the small cell $\ca{65}$ or the small cell $\ca{56}$. The only small cell that brings $4$ would have to bring both, which is impossible.

So $\ca{27}\in X$. The root of $X$ is at distance at most $4$ from $\ca{01}$ and $\ca{07}$, and has at least four neighbours: it is $\ca{04},\ca{14},\ca{24}$ or $\ca{15}$.
\begin{itemize}
\item Root $\ca{04}$. It has only four neighbours, $\ca{14},\ca{03},\ca{05},\ca{15}$, which bring $1,2,4,8$. The cell $\ca{27}$ is at distance $4$, so it arrives through the neighbour that brings $8$, at distance $3$ from $\ca{27}$: this is $\ca{05}$ or $\ca{15}$. But $\ca{05}$ can absorb only $\ca{06}$, and $\ca{15}$ only $\ca{25}$ and $\ca{16}$. Impossible.
\item Root $\ca{14}$. The cells $\ca{07}$ and $\ca{27}$ are at distance $4$, so $X$ has $24$ tokens, and these cells arrive through two big cells, which are $\ca{15}$ and $\ca{24}$. They have $\ca{25}$ in common. Impossible.
\item Root $\ca{24}$. The cells $\ca{01}$ and $\ca{07}$ are at distance $4$, so $X$ has $24$ tokens. The cell $\ca{07}$ arrives through $\ca{25}\,(\ca{26},\ca{15},\ca{16})$, then through $\ca{16}$, which brings $4$ and brings no other cell at two moves from it. The cell $\ca{01}$ arrives through $\ca{23}$, and not through $\ca{14}$, which also takes $\ca{15}$. Then $\ca{27}$ can come only through $\ca{26}$, which therefore brings at least $2$. The small cell $\ca{14}$ has only $\ca{04}$, so $\ca{05}$ can come only through $\ca{15}$, which also brings at least $2$. So the outer cells of $\ca{25}$ do not bring $1,2,4$. Impossible.
\end{itemize}

\emph{Root $\ca{15}$: $X$ has exactly $20$ tokens, contains $\ca{35}$ and does not contain $\ca{37}$.} By Lemma~\ref{lem:cairo-roots}, $X$ does not have $24$ tokens, so only one cell has depth $4$. It is $\ca{01}$, which is at distance $4$: it arrives through a neighbour of $\ca{15}$ that brings at least $8$, at distance $3$ from $\ca{01}$, that is $\ca{14}$ or $\ca{04}$. Since $X$ has at least $16$ tokens, at least four of the five neighbours of $\ca{15}$ move onto it. So $\ca{04}$ can absorb only $\ca{03}$ and one other neighbour of $\ca{15}$, and it brings at most $4$: the cell is $\ca{14}$. The cells $\ca{07}$ and $\ca{27}$ are at distance $3$, so they have depth $3$. The first one can come only through $\ca{16}$ or $\ca{05}$, the second one only through $\ca{25}$ or $\ca{16}$, and each time it is at two moves from this neighbour, which therefore brings at least $4$.

If only four neighbours moved onto $\ca{15}$, they would bring $1,2,4,8$, and the one that brings $4$ would have to bring both $\ca{07}$ and $\ca{27}$: impossible. So the five neighbours move onto $\ca{15}$, and $\ca{14}$ absorbs $\ca{24},\ca{13},\ca{23}$ and brings exactly $8$. At most $\ca{03}$ is left for $\ca{04}$ and $\ca{06}$ for $\ca{05}$: they bring at most $2$, and $\ca{07}$ comes through $\ca{16}$. For $\ca{25}$, there remain $\ca{35}$ and $\ca{26}$.
\begin{itemize}
\item If $\ca{27}$ comes through $\ca{25}$, this cell brings $4$ and absorbs $\ca{35}$ and $\ca{26}$, the latter with $\ca{27}$. There remain $\ca{17}$ and $\ca{06}$ for $\ca{16}$, which absorbs both, one of them with $\ca{07}$, and brings $4$. So $\ca{05}$ brings $1$. The golden rule requires $4\le1+1+k$, where $k$ is what $\ca{04}$ brings, so $k=2$. The total is $1+1+2+4+4+8=20$.
\item Otherwise $\ca{16}$ brings $\ca{07}$ and $\ca{27}$, both at two moves from it. So it absorbs at least $5$ tokens and its three free neighbours $\ca{26},\ca{17},\ca{06}$, and brings at least $6$. Then $\ca{05}$ brings $1$, $\ca{04}$ at most $2$, and only $\ca{35}$ is left for $\ca{25}$. The golden rule gives at most $1+1+2+2=6$ for $\ca{16}$: equality holds everywhere, $\ca{25}$ absorbs $\ca{35}$, and the total is $1+1+2+2+6+8=20$.
\end{itemize}
In both cases we know all the cells of the branches of $\ca{25}$ and $\ca{16}$, and $\ca{37}$ is not among them; it is too far from the other neighbours of $\ca{15}$.

\emph{End.} So $Y$ has $20$ tokens, contains $\ca{37}$ and does not contain $\ca{35}$. With $20$ tokens, only one cell has depth $4$. The cells with at least four neighbours at distance at most $4$ from $\ca{72}$, $\ca{77}$ and $\ca{37}$ are $\ca{44},\ca{54},\ca{55},\ca{65}$. At $\ca{44}$, $\ca{72}$ and $\ca{77}$ are at distance $4$; at $\ca{54}$, $\ca{77}$ and $\ca{37}$ are; at $\ca{65}$, $\ca{72}$ and $\ca{37}$ are. There remains $\ca{55}$. As $20>16$, its five neighbours move onto it. The cell $\ca{72}$ is at distance $4$ and arrives through $\ca{54}$, which brings $8$ and absorbs $\ca{64},\ca{53},\ca{63}$. So the cells $\ca{37}$, $\ca{76}$ and $\ca{77}$ have depth $3$. The first one comes through $\ca{45}$, which brings at least $4$ and, without $\ca{35}$, absorbs $\ca{46}$ and $\ca{36}$. The two others come through $\ca{65}$ or $\ca{56}$, at two moves. There remain $\ca{75}$ and $\ca{66}$ for $\ca{65}$, and $\ca{66}$ and $\ca{57}$ for $\ca{56}$: each brings at most $4=1+1+2$, hence brings only one cell at two moves from it. So one of them must bring $\ca{76}$ and the other $\ca{77}$, and each must bring exactly $4$. To bring $4$, a cell must absorb two neighbours: $\ca{65}$ needs both $\ca{75}$ and $\ca{66}$, and $\ca{56}$ needs both $\ca{66}$ and $\ca{57}$. But the cell $\ca{66}$ can move onto only one of them. Contradiction, and $\at(\cC^{\times}_{8,8})=4$.
\end{proof}

\begin{figure}[H]
\centering
\begin{minipage}[b]{0.38\textwidth}\centering\input{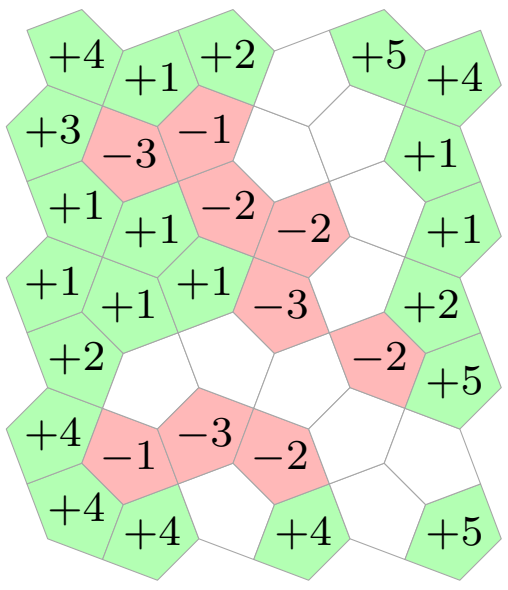}\par\smallskip\footnotesize (a) $\cC_{6,7}$: total $37$, at most $18$ per stack\end{minipage}\hspace{1em}
\begin{minipage}[b]{0.52\textwidth}\centering\input{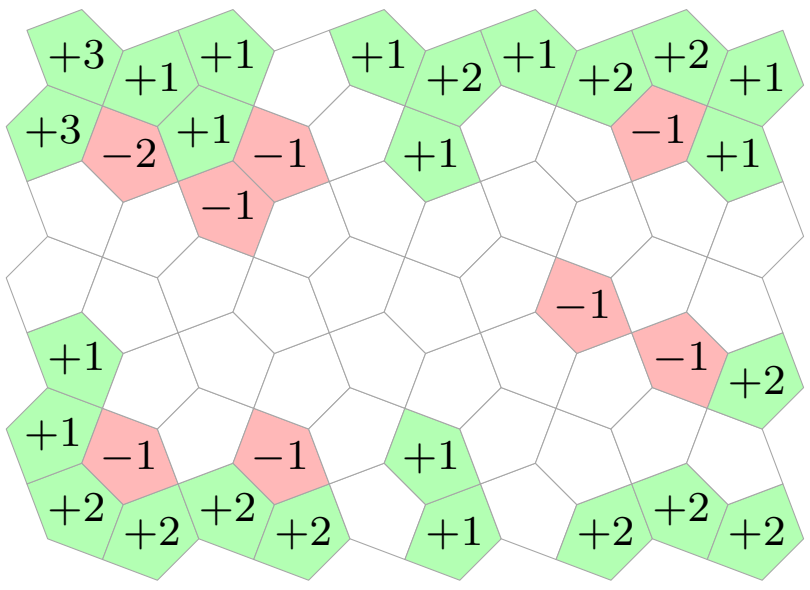}\par\smallskip\footnotesize (b) $\cC_{10,7}$: total $31$, at most $10$ per stack\end{minipage}
\caption{Weights for the boards $6\times7$ and $7\times10$. White cells have weight $0$.}
\label{fig:cairo-weights2}
\end{figure}

\begin{proof}[The board $\cC_{6,7}$]
With the weights of Figure~\ref{fig:cairo-weights2}(a), every stack, of any size, has weight at most $18$, and the total weight is $37>2\cdot18$. By Lemma~\ref{lem:weights}, two stacks are not enough. \stV
\end{proof}

\section{Width seven}\label{subsec:cairo7}

The width $7$ is the only one, from $4$ on, where the value differs from the volume bound by more than a constant: the slope is $5/17$ instead of $7/24$, because at least one token is lost every five stacks.

\begin{theorem}\label{thm:cairo7}
For every $n\ge3$, $\at(\cC_{7,n})=\lceil(5n+7)/17\rceil$, except $\at(\cC_{7,9})=3$. Upper bound \stH, lower bound \stX\ (finite computation, valid for every length).
\end{theorem}

\begin{proof}[Upper bound]
For $n\le6$, use the previous widths; $n=7$, $9$ and $12$ are in Appendix~\ref{app:cairo}, with $3$, $3$ and $4$ stacks. For the other lengths, assemble the drawings of Figure~\ref{fig:cairo7}: a start of two stacks, a piece of five stacks repeated as many times as we want, and an end. The repeated piece advances by $17$ columns and turns the boundary upside down, so the next piece is placed upside down: this is allowed, since the tiling is preserved by a reflection of the strip followed by a translation by an odd number of columns. The $17$ ends are drawn in Appendix~\ref{app:cairo}. They give one length in each class modulo $17$, with the right number of stacks. One more repeated piece adds $17$ to $n$ and $5$ to both sides of the equality.
\end{proof}

\begin{figure}[H]
\centering
\begin{tabular}{@{}c@{\hspace{8mm}}c@{}}
\input{figures/cairo/fig_cairo_w7_start}&\input{figures/cairo/fig_cairo_w7_repeat}\\
{\footnotesize start: $24$ and $20$ tokens}&{\footnotesize repeated piece: $24$, $24$, $24$, $24$ and $23$ tokens}
\end{tabular}\\[3mm]
\input{figures/cairo/fig_cairo_w7_36}\\
{\footnotesize $\cC_{36,7}$ in $11$ stacks: the start, the repeated piece once, and the end of $n=19$ upside down}
\caption{Width $7$, drawn horizontally.}
\label{fig:cairo7}
\end{figure}

\begin{proof}[Lower bound]
Call \emph{loss} of a stack of $k$ tokens the number $24-k$. A partition of $\cC_{7,n}$ into $K$ stacks has total loss $24K-7n$, and
\[
24K-7n\ge\frac{K+49}5\quad\Longleftrightarrow\quad 17K\ge5n+7 .
\]
So it suffices to show that the total loss is at least $(K+49)/5$ when $K\ge4$, and to treat $K\le3$ separately. The stacks are ordered by the first cell they cover, column by column. The computation has three parts and is valid for every length.
\begin{itemize}
\item \emph{In the middle.} Among the stacks of at least $20$ tokens, keep those whose neighbouring cells can all be covered by other such stacks; $129\,064$ positions remain, up to translation. Following all possible boundaries, from an arbitrary starting one, the program finds that at most $12$ stacks of $24$ follow each other, and that afterwards at least one token is lost every five stacks, in a periodic way. With a crude estimate for the stacks of fewer than $20$ tokens, $J$ consecutive stacks always lose at least $(J-24)/5$ tokens.
\item \emph{At the two ends.} The program computes all the boundaries that $k$ stacks can reach from each end, with their loss; the previous point tells which ones can be discarded safely. At both ends the lists are periodic from $k=18$ on: the list for $k+10$ stacks is the list for $k$ stacks, with $2$ more tokens lost.
\item \emph{Gluing.} The two lists are glued for $K=6,\dots,40$. For $K\ge31$, the gluing is made after the thirteenth stack, so that the right part has $K-13\ge18$ stacks. When $K$ increases by $10$, the list of the right part is then the same with $2$ more tokens lost, and the bound $(K+49)/5$ also increases by $2$. So the values $K=31,\dots,40$ settle all the larger ones. The total loss is always at least $(K+49)/5$, with equality for $K=6,11,16,\dots$, that is for $n=19,36,53,\dots$ For $K=4$ and $K=5$, the bounds of the ends and a complete search exclude $n\ge13$ and $n\ge16$ respectively.
\end{itemize}
For $K\le3$, a partition into $K$ stacks needs $7n\le24K$. This leaves, against the formula, only $n=10$ in three stacks, $n=6$ in two stacks and $n=3$ in one stack, besides $n=9$, which is the exception. The case $n=3$ is excluded by Theorem~\ref{thm:cairo3}, the case $n=6$ by Theorem~\ref{thm:cairo68}, and the case $n=10$ by the weights of Figure~\ref{fig:cairo-weights2}(b): three stacks weigh at most $30$, and the total is $31$ \stV.

The computation was made by two programs written separately, which generate the same list of stacks in different ways and place them in different orders. They give the same bound, and both find the boards where equality holds. \stX
\end{proof}

\begin{remark}
We looked for a shorter proof of this lower bound, without success. Weights that are periodic along the strip give only the slope $7/24$. Adding triples, as for $\cC^{\times}_{12,14}$, does not seem to help: a linear program finds a periodic fractional partition of the infinite strip into stacks of $24$ that respects, up to the numerical precision, all the triples contained in a window of nine columns. There is a reason for this: up to twelve stacks of $24$ can follow each other without any loss, over about forty columns, and it is only the thirteenth that is impossible. An argument that looks at a few columns cannot be enough.
\end{remark}

\section{Summary}\label{subsec:cairo-summary}

Table~\ref{tab:cairo-summary} gives the value on all boards, and Table~\ref{tab:cairo-values} lists the first ones.

\begin{table}[H]
\centering
\small
\begin{tabular}{c l >{\raggedright\arraybackslash}p{5.2cm} >{\raggedright\arraybackslash}p{3.2cm}}
\toprule
width & value & exceptions & status\\
\midrule
$1$ & $\lceil n/4\rceil$ & none & \stH\\
$2$ & $\lceil n/5\rceil$ & none & \stH\\
$3$ & $\lceil(n+1)/6\rceil$ & none & \stH\\
$4$ & $\lceil n/6\rceil$ & $+1$ for crossed corners and $6\mid n$ & \stH\\
$5$ & $\lceil5n/24\rceil$, $n\ge2$ & none & \stH\\
$6$ & $\lceil n/4\rceil$, $n\ge4$ & $+1$ for $n=7$, and for crossed corners and $4\mid n$ & \stH, except $\cC_{6,7}$ \stV\\
$7$ & $\lceil(5n+7)/17\rceil$, $n\ge3$ & $-1$ for $n=9$ & lower bound \stX\\
$8$ & $\lceil n/3\rceil$, $n\ge4$ & $+1$ for $n=8$, for $n$ odd and $3\mid n$, and for crossed corners and $6\mid n$ & \stH\\
$a,b\ge9$ & $\lceil ab/24\rceil$ & $+1$ for $\cC^{\times}_{10,12}$, $\cC^{\times}_{12,12}$, $\cC^{\times}_{12,14}$, $\cC^{\times}_{12,18}$ & \stH, exceptions \stV\\
tori & $\lceil mn/24\rceil$, $m,n\ge4$ even & none & \stH\\
\bottomrule
\end{tabular}
\caption{The total acquisition number of the boards $\cC_{a,b}$ (in the first rows, $a$ is the width and $n=b$) and of the tori $CT(m,n)$.}
\label{tab:cairo-summary}
\end{table}

\begin{table}[H]
\centering
\footnotesize\setlength{\tabcolsep}{4.2pt}
\begin{tabular}{c|cccccccccccccccccc}
\toprule
$a\backslash b$ & 1 & 2 & 3 & 4 & 5 & 6 & 7 & 8 & 9 & 10 & 11 & 12 & 13 & 14 & 15 & 16 & 17 & 18\\
\midrule
$1$ & 1 & 1 & 1 & 1 & \textbf{2} & \textbf{2} & \textbf{2} & \textbf{2} & \textbf{3} & \textbf{3} & \textbf{3} & \textbf{3} & \textbf{4} & \textbf{4} & \textbf{4} & \textbf{4} & \textbf{5} & \textbf{5}\\
$2$ &  & 1 & 1 & 1 & 1 & \textbf{2} & \textbf{2} & \textbf{2} & \textbf{2} & \textbf{2} & \textbf{3} & \textbf{3} & \textbf{3} & \textbf{3} & \textbf{3} & \textbf{4} & \textbf{4} & \textbf{4}\\
$3$ &  &  & 1 & 1 & 1 & \textbf{2} & \textbf{2} & \textbf{2} & 2 & 2 & 2 & \textbf{3} & \textbf{3} & \textbf{3} & \textbf{3} & \textbf{3} & 3 & \textbf{4}\\
$4$ &  &  &  & 1 & 1 & 1/\textbf{2} & 2 & 2 & 2 & 2 & 2 & 2/\textbf{3} & 3 & 3 & 3 & 3 & 3 & 3/\textbf{4}\\
$5$ &  &  &  &  & 2 & 2 & 2 & 2 & 2 & 3 & 3 & 3 & 3 & 3 & 4 & 4 & 4 & 4\\
$6$ &  &  &  &  &  & 2 & \textbf{3} & 2/\textbf{3} & 3 & 3 & 3 & 3/\textbf{4} & 4 & 4 & 4 & 4/\textbf{5} & 5 & 5\\
$7$ &  &  &  &  &  &  & 3 & 3 & 3 & \textbf{4} & 4 & 4 & \textbf{5} & 5 & 5 & \textbf{6} & \textbf{6} & 6\\
$8$ &  &  &  &  &  &  &  & \textbf{4} & \textbf{4} & 4 & 4 & 4/\textbf{5} & 5 & 5 & \textbf{6} & 6 & 6 & 6/\textbf{7}\\
$9$ &  &  &  &  &  &  &  &  & 4 & 4 & 5 & 5 & 5 & 6 & 6 & 6 & 7 & 7\\
$10$ &  &  &  &  &  &  &  &  &  & 5 & 5 & 5/\textbf{6} & 6 & 6 & 7 & 7 & 8 & 8\\
$11$ &  &  &  &  &  &  &  &  &  &  & 6 & 6 & 6 & 7 & 7 & 8 & 8 & 9\\
$12$ &  &  &  &  &  &  &  &  &  &  &  & 6/\textbf{7} & 7 & 7/\textbf{8} & 8 & 8 & 9 & 9/\textbf{10}\\
$13$ &  &  &  &  &  &  &  &  &  &  &  &  & 8 & 8 & 9 & 9 & 10 & 10\\
$14$ &  &  &  &  &  &  &  &  &  &  &  &  &  & 9 & 9 & 10 & 10 & 11\\
\bottomrule
\end{tabular}
\caption{Values of $\at(\cC_{a,b})$ for $a\le14$, $b\le18$. When the two kinds of corners give different values, the first one is for bare corners and the second one for crossed corners. In bold: the values above $\lceil ab/24\rceil$.}
\label{tab:cairo-values}
\end{table}

Three conclusions stand out. First, on large boards the boundary costs nothing beyond the rounding, as on the square, hexagonal and king grids; the threshold, $9$, is low. Second, the kind of the corners matters: up to a transposition, all the exceptions with both sides even and at least $4$ have crossed corners, except $\cC^{\circ}_{8,8}$. Third, on the strips of width $6$ and $8$ the additional stack comes from one end only, whatever the length, whereas on the strip of width $7$ the loss is proportional to the length.

\chapter{Toroidal grids}\label{sec:torus}
\chaptertoc

On the lattices of the previous chapters, the density $1/M$ is attained in the plane (Chapter~\ref{sec:compare}), and all the difficulty of $\at$ lies at the boundary. Wrapping a lattice into a torus removes the boundary: the graph becomes regular and vertex-transitive, and the only lower bound left is the volume bound. This chapter asks how far the volume bound is from the truth on tori, and what replaces the boundary as an obstruction. The short answer is: on wide tori, nothing; on narrow tori, the width. The tori of the Cairo tiling were treated with its boards (Theorem~\ref{thm:cairo-torus}); this chapter deals with the four other lattices.

\section{Setting and general tools}\label{subsec:torus-setting}

Each of the four lattices treated here is invariant under the translations of $\mathbb{Z}^2$, in the coordinates below; a \emph{torus} is its quotient by a sublattice $\Lambda$ of $\mathbb{Z}^2$ of finite index, and we mostly use rectangular sublattices.
\begin{itemize}[leftmargin=*]
\item \emph{Square tori} $C_m\square C_n$ (rook adjacency), $4$-regular.
\item \emph{Triangular tori} $TT(m,n)$. A cell of the triangular grid is written $(a,b,t)$ in oblique coordinates (Figure~\ref{fig:coords}(c)), $t=0$ for an upward and $t=1$ for a downward triangle; the upward cell $(a,b,0)$ is adjacent to the downward cells $(a,b,1)$, $(a-1,b,1)$ and $(a,b-1,1)$. $TT(m,n)$ is the quotient by $m\mathbb{Z}e_1+n\mathbb{Z}e_2$: it has $2mn$ cells and is $3$-regular for $m,n\ge2$.
\item \emph{Hexagonal tori} $HT(m,n)$. In the cube coordinates of Chapter~\ref{sec:hex} (Figure~\ref{fig:coords}(a)), write $(q,r)$ for the cell $(q,r,-q-r)$; the six neighbours are $(q\pm1,r)$, $(q,r\pm1)$, $(q+1,r-1)$, $(q-1,r+1)$. $HT(m,n)$ is the quotient by $m\mathbb{Z}\times n\mathbb{Z}$; it has $mn$ cells, and $HT(m,n)\cong HT(n,m)$ since exchanging $q$ and $r$ preserves the six directions.
\item \emph{King tori} $KT(m,n)=C_m\boxtimes C_n$, $8$-regular for $m,n\ge3$.
\end{itemize}
Unless stated otherwise, $m\le n$, and $m$ is called the \emph{width}. We write $M(G)$ for the largest stack on $G$.

\begin{lemma}[Volume]\label{lem:torus-volume}
For every torus $G$, $\at(G)\ge\lceil|V(G)|/M(G)\rceil$, and $M(G)\le2^{\Delta(G)}$. \stH
\end{lemma}

\begin{proof}
Lemma~\ref{lem:doubling}.
\end{proof}

The next two lemmas compare stacks on a torus with stacks in the plane or on a cylinder. A fusion tree on a quotient $G=L/\Lambda$ can be \emph{unfolded}: lift its root to $L$, then lift every vertex along its tree edge from its already lifted parent.

\begin{lemma}[Unfolding]\label{lem:torus-unfold}
Let $T$ be the fusion tree of a stack on $G=L/\Lambda$, of depth $h$. If no two cells of a ball of radius $h$ of $L$ are congruent modulo $\Lambda$, then the unfolded tree is a fusion tree in $L$, with the same sizes and absorption orders; conversely, every stack of $L$ of depth $h$ folds onto $G$. The same holds with a cylinder $L/\langle v\rangle$ in place of $L$ when $\Lambda\supset\langle v\rangle$. \stH
\end{lemma}

\begin{proof}
By Lemma~\ref{lem:range}, the unfolded vertices lie in the ball of radius $h$ around the lifted root; they are pairwise non-congruent, hence distinct, so the unfolded tree is a tree of $L$ whose edges are edges of $L$, and the ladder condition, which only involves sizes, is unchanged. Folding is the reverse operation, and is injective for the same reason.
\end{proof}

\begin{lemma}[Truncation]\label{lem:torus-prefix}
If a stack of $N$ tokens can be built on a vertex $C$, then for every $1\le N'\le N$ a stack of $N'$ tokens can be built on $C$, whose fusion tree is a subtree of the first one containing $C$ (so that every vertex keeps its depth). \stH
\end{lemma}

\begin{proof}
We show by induction on the height that a vertex $v$ bringing $s$ tokens can be made to bring any number $x\in[1,s]$ of tokens by deleting part of its subtree. Let $d_1,\dots,d_k$ be the stacks absorbed by $v$, in order, and $S_i=1+d_1+\dots+d_i$. If $x=1$, delete all the subtree. Otherwise $S_{i-1}<x\le S_i$ for some $i$; keep the first $i-1$ absorptions, delete the subtrees of the absorptions after the $i$-th, and by induction make the $i$-th child bring $x-S_{i-1}\in[1,d_i]$ tokens. The ladder condition still holds, since $x-S_{i-1}\le d_i\le S_{i-1}$.
\end{proof}

The second tool refines the crown budget (Proposition~\ref{prop:budget}) to radius $3$. For $s\ge2$ put
\[
e(s)=s-1-L(s),\qquad e(1)=0,
\]
with $L$ as in Lemma~\ref{lem:cost}; thus $e(s)=0$ for $s\le7$, $e(s)=1$ for $8\le s\le11$, $e(12)=e(13)=2$, $e(14)=3$, $e(15)=4$, $e(s)=5$ for $16\le s\le19$, $e(20)=e(21)=6$.

\begin{lemma}[Deep tokens]\label{lem:torus-deep}
Let a stack of $N$ tokens be built on $C$, and let $s_1,\dots,s_k$ be the stacks absorbed by $C$. At most $\sum_ie(s_i)$ tokens of the stack come from vertices of depth at least $4$; hence at least $N-\sum_ie(s_i)$ of its vertices lie in the ball $B_3(C)$. \stH
\end{lemma}

\begin{proof}
Let $u$ be the child of $C$ bringing $s=s_i\ge2$ tokens, and $t_1,\dots,t_j$ the stacks absorbed by $u$. Each child of $u$ bringing $t$ tokens has at least $\clog{t}$ children (Lemma~\ref{lem:children}), so $u$, its children and its grandchildren, which have depth at most $3$, are at least $1+\sum_l\gamma(t_l)\ge1+L(s)$ by Lemma~\ref{lem:cost}. So at most $s-1-L(s)=e(s)$ vertices of the subtree of $u$ have depth at least $4$. Vertices of depth at most $3$ lie in $B_3(C)$ by Lemma~\ref{lem:range}.
\end{proof}

\begin{lemma}\label{lem:torus-esum}
Let $s_1\le\dots\le s_k$ satisfy the ladder condition, and $S=s_1+\dots+s_k$.
\begin{enumerate}[label=(\alph*)]
\item If $S\le22$, then $\sum_ie(s_i)\le1$.
\item If $S=34$, then $\sum_ie(s_i)\le6$.
\item If $S=42$, then $\sum_ie(s_i)\le7$.
\end{enumerate}
\stH
\end{lemma}

\begin{proof}
Only the terms $s_i\ge8$ contribute. By the ladder condition, the smallest term $x\ge8$ is preceded by terms of total at least $x-1\ge7$, so $t$ terms at least $8$ force $S\ge7+8t$; and a term $y$ is preceded by at least $y-1$, so $S\ge 2y-1$. Let $a=s_k$ be the largest term and $R=S-a$, so that $a\le R+1$.

(a) Two terms at least $8$ would give $S\ge23$, and a single term $y\ge12$ would give $S\ge23$. So at most one term contributes, and it contributes $1$.

(b) Here $a\le17$. If $a\le11$, all contributions are at most $1$ and $t\le3$. If $12\le a\le17$, then $R\le22$, and among the other terms at most one is at least $8$ (two of them would give $R\ge23$), and it is at most $11$ (a term $y\ge12$ is preceded by at least $11$ inside $R$); so the total is at most $e(a)+1\le e(17)+1=6$.

(c) Here $a\le21$. If $a\le11$, then $t\le4$ and the total is at most $4$. If $20\le a\le21$, then $R\le22$ and, as in (b), the total is at most $6+1=7$. If $12\le a\le19$, then $R\le30$, so at most two other terms are at least $8$. If there are two, $x\le y$, then $7+x+y\le R$; for $a\ge16$ this gives $y\le11$ and a total of at most $5+2$; for $a=15$, $y\le12$ and $x\le10$, total at most $4+2+1$; for $a\le14$, $y\le a$ and $x\le11$, total at most $3+3+1$. If there is one, $y$, then $y\le(R+1)/2$, so $e(y)\le e(13)=2$ for $a\ge16$, $e(y)\le e(14)=3$ for $a=15$, and $e(y)\le e(a)$ otherwise; the total is at most $7$ in each case.
\end{proof}

Our upper bounds on tori of width $m$ fixed and $n$ arbitrary come from a single principle. Let $\Pi$ be a tiling of the infinite cylinder of circumference $m$ that is periodic of period $p$ along the cylinder, and let $X$ be the set of stacks of $\Pi$ that cross a cut between two columns. A \emph{base} of length $r$ is a tiling of the torus of size $m\times r$ that contains the stacks of $X$, placed across the cut $0$, and no other stack crossing that cut.

\begin{lemma}[Insertion]\label{lem:torus-insert}
If a base of length $r$ uses $k$ stacks and $\Pi$ uses $c$ stacks per period, then for every $j\ge0$ the torus of size $m\times(r+jp)$ has a tiling with $k+jc$ stacks. \stH
\end{lemma}

\begin{proof}
Cut the base along the cut $0$, insert $j$ periods of $\Pi$ there, and glue back: on each side of each cut the configuration is that of $\Pi$, so the stacks of $X$ fit, and the stacks of the base and of $\Pi$ are unchanged.
\end{proof}

So $p$ bases of consecutive lengths, with the optimal number of stacks, give the value for all large $n$ once the period $\Pi$ has the right density. All the bases and periods below were found by constraint programming, and every resulting tiling was replayed move by move by an independent program for $n\le 60$, $80$ or $100$, as indicated; they are \stH\ in the sense of Chapter~\ref{sec:intro}: each is a finite object that can be checked on its drawing.

For width $3$ the lower bounds are proved by hand below, by a counting of columns based on Lemma~\ref{lem:torus-deep}. They were first obtained with potential certificates on the cylinder, as in Theorem~\ref{thm:sq-6}, which now serve as an independent check: states are the covered cells beyond a cut, and a potential $\Phi$ on the reachable states with $\Phi(t)\le\Phi(s)+Ac-1$ for every transition $s\to t$ placing $c$ stacks shows that a tiling of a long torus, which is a closed walk in the transition graph, has at least one stack per $A$ cells of a column.

\pagebreak
\section{Square tori}\label{subsec:torus-square}

\begin{theorem}\label{thm:torus-square}
Let $3\le m\le n$.
\begin{enumerate}[leftmargin=*]
\item If $m\ge7$, then $\at(C_m\square C_n)=\lceil mn/16\rceil$. \stH
\item $\at(C_4\square C_n)=\lceil n/4\rceil$. \stH
\item $\at(C_5\square C_n)=\lceil 5n/16\rceil$ for $n\ge5$, and $\at(C_6\square C_n)=\lceil 3n/8\rceil$ for $n\ge6$. \stH
\item $\at(C_3\square C_n)=1,1,2$ for $n=3,4,5$, and $\at(C_3\square C_n)=\lceil n/5\rceil$ for $n\ge6$. \stH
\end{enumerate}
Thus the volume bound $\lceil mn/16\rceil$ is attained on every square torus with $m,n\ge4$; the only exceptional family is the width $3$, of density $1/15$.
\end{theorem}

\begin{proof}
The lower bounds of (1)--(3) are Lemma~\ref{lem:torus-volume}. The grid $\cR_{m,n}$ is a spanning subgraph of $C_m\square C_n$, so $\at(C_m\square C_n)\le\at(\cR_{m,n})$, which gives (1) by Theorem~\ref{thm:sq-rect} and (2) by Proposition~\ref{prop:sq-124}.

(3) For $m=5$ the period $\Pi$ is a perfect tiling of $C_5\square C_{16}$ by five stacks of $16$, for $m=6$ a perfect tiling of $C_6\square C_8$ by three stacks of $16$ (Figure~\ref{fig:torus-square}). Lemma~\ref{lem:torus-insert}, with bases of lengths $r=16,\dots,15+p$, gives every $n\ge16$, and the small values of $n$ are direct tilings; $31$ tile shapes are used for $m=6$, $56$ for $m=5$.

(4) The period is a tiling of $C_3\square C_{10}$ into stacks of $16$ and $14$ (Figure~\ref{fig:torus-square}(a)), with bases of lengths $16$ to $25$; $13$ shapes are used. The lower bound is Proposition~\ref{prop:torus-sq3} below.
\end{proof}

\input{figures/fig_torus_square}

The lower bound for width $3$ rests on the shape of the largest stacks. In $C_3\square C_n$ we write $(i,j)$ for the cell of row $i\in\mathbb{Z}/3$ and column $j$; a \emph{full column} of a set is a column of which it contains the three cells.

\begin{lemma}\label{lem:torus-sq3-shape}
Let $n\ge9$. A stack of $15$ or $16$ tokens on $C_3\square C_n$ has four consecutive full columns, and outside them at most two cells on each side, lying in the two columns next to the full ones. For $n=5$ there is no stack of $15$ tokens, so $M(C_3\square C_5)\le14$. \stH
\end{lemma}

\begin{proof}
Let the target be $C=(0,0)$, with neighbours $U=(1,0)$, $D=(2,0)$, $L=(0,-1)$, $R=(0,1)$. The ball $B_2(C)$ consists of the columns $-1,0,1$ and the two \emph{tips} $(0,\pm2)$, so $|B_2(C)|=11$ (for $n\ge5$). Since $L(15)=L(16)=10$, the crown budget is saturated: the ten cells of $B_2(C)\setminus\{C\}$ are exactly the children and grandchildren of $C$, and a child bringing $s$ tokens has exactly $\clog{s}$ children. The absorption sequence has at most four terms, sums to $N-1$ and satisfies the ladder condition: it is $[1,2,4,8]$ for $N=16$ and $[1,2,4,7]$ for $N=15$ (in $[1,2,3,8]$, the stack of $8$ would move onto $7$ tokens). So all four neighbours are children of $C$, one of them brings $7$ or $8$ tokens with three children, and one brings $4$ tokens with two children.

The children of $U$ lie among $(1,-1)$ and $(1,1)$, since $D$ is a child of $C$; likewise for $D$. So the child with three children is $L$ or $R$, say $R$, with children $(1,1)$, $(2,1)$, $(0,2)$; then $U$ and $D$ have at most one child each, the child with two children is $L$, and $U$, $D$ bring $1$ and $2$ tokens. The tip $(0,-2)$ has depth at most $2$, so it is a child of $L$, and the other child of $L$ is a cell of column $-1$; the remaining cell of column $-1$ is the child of the one of $U$, $D$ that brings $2$.

The cell $(1,1)$ has only one neighbour available as a child, namely $(1,2)$ (its other neighbours are $R$, its sibling $(2,1)$ and $U$); similarly for $(2,1)$ and $(2,2)$. So $(1,1)$ and $(2,1)$ bring at most $2$ tokens, the tip $(0,2)$ brings $4$ (sequence $[1,2,4,\cdot]$) or $3$ (sequence $[1,2,3]$ of $R$ when $R$ brings $7$) and has two children. One of $(1,2)$, $(2,2)$ is the child of the one of $(1,1)$, $(2,1)$ that brings $2$; the two children of $(0,2)$ are therefore the other cell of column $2$ and $(0,3)$. Hence the columns $-1,0,1,2$ are full. On the right, the cells outside these columns are $(0,3)$ and, if $(0,2)$ brings $4$, the child of whichever of its two children brings $2$: the cell of column $3$ in the same row if it is the cell of column $2$, and one of $(1,3)$, $(2,3)$, $(0,4)$ if it is $(0,3)$. So there are at most two cells on the right, in columns $3$ and $4$. On the left, the cells outside are $(0,-2)$ and, since $L$ brings $4$, one more cell, the child of whichever child of $L$ brings $2$, in column $-2$ or $-3$. This proves the first statement.

For $n=5$, the argument applies verbatim up to the last paragraph, which places $(0,3)$ in the stack as a child of $(0,2)$ and $(0,-2)$ as a child of $L$; but $(0,3)=(0,-2)$ in $C_3\square C_5$, a contradiction.
\end{proof}

\begin{proposition}\label{prop:torus-sq3}
For every $n\ge3$, $\at(C_3\square C_n)\ge\lceil n/5\rceil$, and $\at(C_3\square C_5)=2$. \stH
\end{proposition}

\begin{proof}
For $n\le8$ the bound is at most $2$, and follows from $M\le16<3n$ for $n\ge6$ and from Lemma~\ref{lem:torus-sq3-shape} for $n=5$. Let $n\ge9$ and consider a partition of $C_3\square C_n$ into footprints. Call a footprint \emph{large} if it has $15$ or $16$ cells (recall $M\le16$), and its four full columns its \emph{block}; the blocks of distinct large footprints are disjoint. Let $k$ be the number of large footprints. If $k=0$, every footprint has at most $14$ cells and there are at least $3n/14\ge n/5$ of them. Otherwise the $k$ blocks cut the cycle of columns into $k$ \emph{gaps} of $g_1,\dots,g_k\ge0$ columns, with $4k+\sum_ig_i=n$. A small footprint (at most $14$ cells) is connected and cannot cross a full column, so it lies in one gap. By Lemma~\ref{lem:torus-sq3-shape}, the two large footprints bordering a gap have at most $2+2$ cells in it, so the small footprints of a gap of $g\ge2$ columns cover at least $3g-4$ cells and are at least $\lceil(3g-4)/14\rceil\ge\lceil(g-1)/5\rceil$ in number (this holds for $2\le g\le5$ since both sides equal $1$, and for $g\ge6$ since $5(3g-4)\ge14(g-1)$ reduces to $g\ge6$). For $g\le1$ the right-hand side is $0$. Hence the number of footprints is at least
\[
k+\sum_i\frac{g_i-1}{5}=\frac{5k+\sum_ig_i-k}{5}=\frac{n}{5}.\qedhere
\]
\end{proof}

Two features deserve a comment. The defect of the square $5\times5$ (Theorem~\ref{thm:sq-55}) disappears on the torus: $C_5\square C_5$ takes two stacks (Figure~\ref{fig:torus-square}(b)), and the strip of width $5$, whose slope is $13/38$ in the plane (Theorem~\ref{thm:sq-5n}), reaches $5/16$. On the other hand, wrapping the width $3$ only improves the density from $1/12$ (Theorem~\ref{thm:sq-3}) to $1/15$: a column of three cells cannot carry the binomial tree $B_4$ efficiently, even around a cycle. The largest stack is $9$, $12$, $14$ on $C_3\square C_n$ for $n=3,4,5$.

\begin{remark}[Cylinders and certificates]
The same computations treat cylinders: for $C_5\times P_n$ (circumference $5$, sharp ends), the value is $\lceil5n/16\rceil$ for $n\ge4$ \stX, by the period of $16$ columns. The potential certificate for width $3$ has period $5$ and slope $1$ on $1\,059$ states, and the tori with $n\le30$ were also solved directly.
\end{remark}

\section{Triangular tori}\label{subsec:torus-tri}

On the triangular grid the plane is tiled by the octiamond $8.1$ (Section~\ref{subsec:tri-upper}), and $TT(2,2)$ is itself a stack of $8$ (Figure~\ref{fig:torus-tri}(a)): its fusion tree uses the wrapping, so it is not a footprint of the plane.

\begin{theorem}\label{thm:torus-tri}
For all $m,n\ge2$, $\at(TT(m,n))=\lceil mn/4\rceil$. The number of missing tokens, $8\at-2mn$, is $0$ if $4\mid mn$, $4$ if $mn\equiv2\pmod4$, $6$ if $mn\equiv1\pmod4$ and $2$ if $mn\equiv3\pmod4$. \stH
\end{theorem}

The lower bound is Lemma~\ref{lem:torus-volume}, since $TT(m,n)$ is $3$-regular and has $2mn$ cells; for $m$ and $n$ even, the translates of the stack $TT(2,2)$ tile $TT(m,n)$. For $\min(m,n)\le9$ we use Lemma~\ref{lem:torus-insert} along $b$ with $a$ fixed: the periods have length $p=4$, except $p=5$ for $m=4$ and $p=3$ for $m=8$, with bases of length at least $8$ (at least $12$ for $m=4,6$). For $m,n\ge10$ we need bases that can be stretched in both directions.

\begin{lemma}[Duplication]\label{lem:torus-tri-dup}
A stack of $8$ on the triangular grid meets at most $4$ consecutive values of $a$ and of $b$. Let $\mathcal{P}$ be a tiling of $TT(R,S)$ into $\lceil RS/4\rceil$ stacks such that
\begin{enumerate}[label=(\roman*)]
\item the stacks crossing the cut $a=0$ are exactly the translates by $(-4,0)$ of those crossing the cut $a=4$, and similarly for $b$ with $(0,-4)$;
\item every stack whose head (its cell of least $a$, or of least $b$) lies in $0\le a<4$, or in $0\le b<4$, has $8$ cells.
\end{enumerate}
Then for all $i,k\ge0$, $TT(R+4i,S+4k)$ has a tiling into $\lceil(R+4i)(S+4k)/4\rceil$ stacks. \stH
\end{lemma}

\begin{proof}
By (i) the set of cells beyond the cut that are already covered is the same at the cuts $0$ and $4$, in each direction, so the band $0\le a<4$ can be repeated $i$ times and the band $0\le b<4$ $k$ times. The stacks of the repeated bands have $8$ cells by (ii), so the number of stacks becomes $\lceil RS/4\rceil+iS+kR+4ik=\lceil(R+4i)(S+4k)/4\rceil$.
\end{proof}

\begin{proof}[Proof of Theorem~\ref{thm:torus-tri} for $m,n\ge10$]
Seven corner bases satisfy the lemma, up to the symmetry $a\leftrightarrow b$ and leaving out the case where $R$ and $S$ are even: $10\times11$, $10\times13$, $11\times11$, $11\times12$, $11\times13$, $12\times13$, $13\times13$ (Figure~\ref{fig:torus-tri-corner} shows $11\times11$). They cover all classes of $(m,n)$ modulo $4$ with $m,n\ge10$. The duplications were built and replayed for $0\le i,k\le6$ ($343$ tori), and the $46$ shapes of stacks used were replayed independently. A direct computation of $175$ tori with $2mn\le256$ (all those with $\min(m,n)\le6$, and $TT(7,n)$ for $n=7,8$ and $10\le n\le13$) agrees with the formula.
\end{proof}

\input{figures/fig_torus_tri}

\begin{remark}\label{rem:torus-tri-cyl}
The corner bases are not a luxury. On cylinders with a sharp boundary in $b$, the volume bound fails for all odd heights when the circumference is large, and for the heights that are multiples of $4$ when the circumference is odd (Propositions~\ref{prop:tri-cyl-odd} and~\ref{prop:tri-cyl-height}, Theorem~\ref{thm:tri-cyl579}; $\mathrm{Cyl}(m,4)$ and $\mathrm{Cyl}(m,8)$ cost exactly one more stack for $m=3,\dots,13$ odd): no stack of more than $4$ tokens has at most one upward and one downward cell in each row, so no efficient tiling is invariant under a shift of one column. On plane parallelograms the boundary is expensive: $10$ stacks for $4\times8$ and $12$ for $5\times8$, against $8$ and $10$. On the contrary, cylinders attain the volume bound for heights $2$ and $6$ (circumference at most $6$), and the plane parallelogram $2\times2$ needs $2$ stacks while $TT(2,2)$ is one. The corner bases took from $6$ seconds ($11\times11$) to $19$ minutes ($11\times13$) of CP-SAT.
\end{remark}

Let $\mathrm{Cyl}(m,h)$ be the cylinder of circumference $m$ (in the direction $a$) formed by the cells with $0\le b<h$; it has $2mh$ cells.

\begin{proposition}\label{prop:tri-cyl-odd}
If $m$ is odd and $4\mid h$, then $\mathrm{Cyl}(m,h)$ cannot be partitioned into stacks of $8$; hence $\at(\mathrm{Cyl}(m,h))\ge mh/4+1$. \stH
\end{proposition}

\begin{proof}
Suppose there is such a partition. The fusion tree of a stack of $8$ is the binomial tree $B_3$, which has a perfect matching (each vertex of even label with the next one, in the labelling of Lemma~\ref{lem:profile}). The two cells of an edge have opposite orientations, so the matching pairs each upward cell of the stack with a downward cell. An edge joins two cells of the same row $b$, or a downward cell of row $b$ to an upward cell of row $b+1$. Hence, for every $b$, among the cells of the stack in the rows $0,\dots,b$, the upward cells are at most as many as the downward cells. The rows $0,\dots,b$ of the cylinder contain as many cells of both kinds, so equality holds for every stack and every $b$: each stack has as many upward as downward cells in every row.

On the list of the footprints of size $8$ (Theorem~\ref{thm:tri19}), in all their orientations, the stacks with this property have, from their lowest row upwards, $(2,2)$ or $(1,2,1)$ upward cells per row. Let $p_b$ and $q_b$ be the numbers of stacks of these two types whose lowest row is $b$. Counting the upward cells of the rows $0$ and $1$ gives
\[
2p_0+q_0=m,\qquad 2p_0+2p_1+2q_0+q_1=m .
\]
Subtracting, $2p_1+q_0+q_1=0$, so $q_0=0$ and $m=2p_0$ is even, a contradiction. Finally the cylinder has $2mh=8\cdot mh/4$ cells, so $mh/4$ stacks would all have $8$ tokens.
\end{proof}

The same count shows that odd heights are never efficient, whatever the parity of the circumference.

\begin{proposition}[Cylinders of odd height]\label{prop:tri-cyl-height}
\begin{enumerate}
\item For every odd $h$ there is a constant $c_h>h/4$ such that $\at(\mathrm{Cyl}(m,h))\ge c_h\,m$ for every $m$. So the volume bound $\lceil mh/4\rceil$ fails for every large $m$. \stH
\item $\at(\mathrm{Cyl}(m,3))=m$ for every $m\ge2$. \stH
\end{enumerate}
\end{proposition}

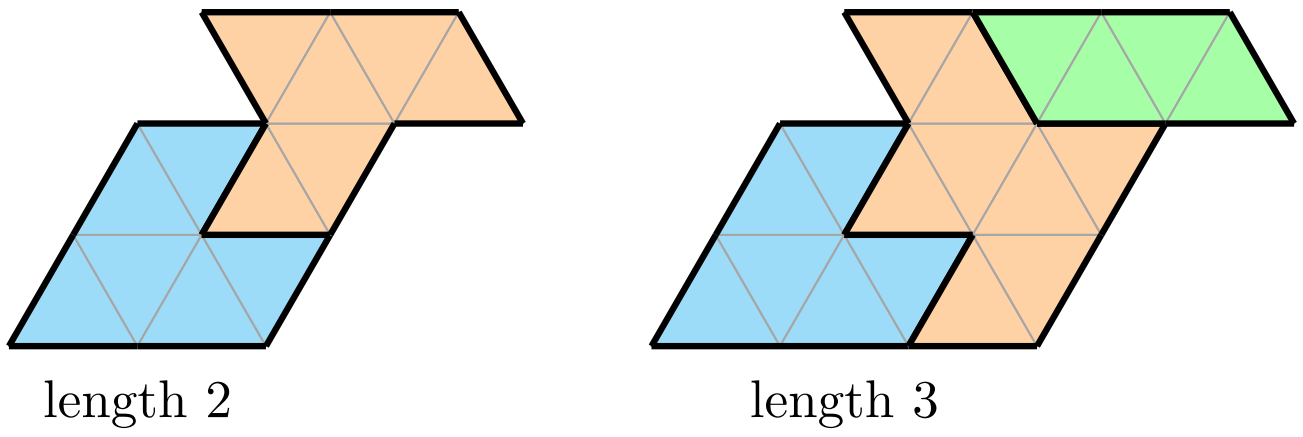
\begin{figure}[H]
\centering
\begin{tikzpicture}[scale=0.85,line join=round]
\draw[gray!70,fill=cyan!35] (0.000,0.000) -- (1.000,0.000) -- (0.500,0.866) -- cycle;
\draw[gray!70,fill=cyan!35] (1.000,0.000) -- (0.500,0.866) -- (1.500,0.866) -- cycle;
\draw[gray!70,fill=cyan!35] (1.000,0.000) -- (2.000,0.000) -- (1.500,0.866) -- cycle;
\draw[gray!70,fill=cyan!35] (2.000,0.000) -- (1.500,0.866) -- (2.500,0.866) -- cycle;
\draw[gray!70,fill=cyan!35] (0.500,0.866) -- (1.500,0.866) -- (1.000,1.732) -- cycle;
\draw[gray!70,fill=cyan!35] (1.500,0.866) -- (1.000,1.732) -- (2.000,1.732) -- cycle;
\draw[very thick] (1.000,0.000)--(0.000,0.000);
\draw[very thick] (0.500,0.866)--(0.000,0.000);
\draw[very thick] (1.000,0.000)--(2.000,0.000);
\draw[very thick] (1.500,0.866)--(2.500,0.866);
\draw[very thick] (2.000,0.000)--(2.500,0.866);
\draw[very thick] (0.500,0.866)--(1.000,1.732);
\draw[very thick] (2.000,1.732)--(1.000,1.732);
\draw[very thick] (2.000,1.732)--(1.500,0.866);
\draw[gray!70,fill=orange!35] (1.500,0.866) -- (2.500,0.866) -- (2.000,1.732) -- cycle;
\draw[gray!70,fill=orange!35] (2.500,0.866) -- (2.000,1.732) -- (3.000,1.732) -- cycle;
\draw[gray!70,fill=orange!35] (2.000,1.732) -- (1.500,2.598) -- (2.500,2.598) -- cycle;
\draw[gray!70,fill=orange!35] (2.000,1.732) -- (3.000,1.732) -- (2.500,2.598) -- cycle;
\draw[gray!70,fill=orange!35] (3.000,1.732) -- (2.500,2.598) -- (3.500,2.598) -- cycle;
\draw[gray!70,fill=orange!35] (3.000,1.732) -- (4.000,1.732) -- (3.500,2.598) -- cycle;
\draw[very thick] (1.500,0.866)--(2.500,0.866);
\draw[very thick] (2.000,1.732)--(1.500,0.866);
\draw[very thick] (3.000,1.732)--(2.500,0.866);
\draw[very thick] (2.000,1.732)--(1.500,2.598);
\draw[very thick] (2.500,2.598)--(1.500,2.598);
\draw[very thick] (2.500,2.598)--(3.500,2.598);
\draw[very thick] (3.000,1.732)--(4.000,1.732);
\draw[very thick] (3.500,2.598)--(4.000,1.732);
\node[font=\small] at (1.00,-0.45) {length $2$};
\draw[gray!70,fill=cyan!35] (5.000,0.000) -- (6.000,0.000) -- (5.500,0.866) -- cycle;
\draw[gray!70,fill=cyan!35] (6.000,0.000) -- (5.500,0.866) -- (6.500,0.866) -- cycle;
\draw[gray!70,fill=cyan!35] (6.000,0.000) -- (7.000,0.000) -- (6.500,0.866) -- cycle;
\draw[gray!70,fill=cyan!35] (7.000,0.000) -- (6.500,0.866) -- (7.500,0.866) -- cycle;
\draw[gray!70,fill=cyan!35] (5.500,0.866) -- (6.500,0.866) -- (6.000,1.732) -- cycle;
\draw[gray!70,fill=cyan!35] (6.500,0.866) -- (6.000,1.732) -- (7.000,1.732) -- cycle;
\draw[very thick] (5.000,0.000)--(6.000,0.000);
\draw[very thick] (5.000,0.000)--(5.500,0.866);
\draw[very thick] (7.000,0.000)--(6.000,0.000);
\draw[very thick] (6.500,0.866)--(7.500,0.866);
\draw[very thick] (7.000,0.000)--(7.500,0.866);
\draw[very thick] (6.000,1.732)--(5.500,0.866);
\draw[very thick] (6.000,1.732)--(7.000,1.732);
\draw[very thick] (6.500,0.866)--(7.000,1.732);
\draw[gray!70,fill=orange!35] (7.000,0.000) -- (8.000,0.000) -- (7.500,0.866) -- cycle;
\draw[gray!70,fill=orange!35] (8.000,0.000) -- (7.500,0.866) -- (8.500,0.866) -- cycle;
\draw[gray!70,fill=orange!35] (6.500,0.866) -- (7.500,0.866) -- (7.000,1.732) -- cycle;
\draw[gray!70,fill=orange!35] (7.500,0.866) -- (7.000,1.732) -- (8.000,1.732) -- cycle;
\draw[gray!70,fill=orange!35] (7.500,0.866) -- (8.500,0.866) -- (8.000,1.732) -- cycle;
\draw[gray!70,fill=orange!35] (8.500,0.866) -- (8.000,1.732) -- (9.000,1.732) -- cycle;
\draw[gray!70,fill=orange!35] (7.000,1.732) -- (6.500,2.598) -- (7.500,2.598) -- cycle;
\draw[gray!70,fill=orange!35] (7.000,1.732) -- (8.000,1.732) -- (7.500,2.598) -- cycle;
\draw[very thick] (7.000,0.000)--(8.000,0.000);
\draw[very thick] (7.000,0.000)--(7.500,0.866);
\draw[very thick] (8.500,0.866)--(8.000,0.000);
\draw[very thick] (6.500,0.866)--(7.500,0.866);
\draw[very thick] (6.500,0.866)--(7.000,1.732);
\draw[very thick] (8.000,1.732)--(9.000,1.732);
\draw[very thick] (8.500,0.866)--(9.000,1.732);
\draw[very thick] (6.500,2.598)--(7.000,1.732);
\draw[very thick] (6.500,2.598)--(7.500,2.598);
\draw[very thick] (8.000,1.732)--(7.500,2.598);
\draw[gray!70,fill=green!35] (8.000,1.732) -- (7.500,2.598) -- (8.500,2.598) -- cycle;
\draw[gray!70,fill=green!35] (8.000,1.732) -- (9.000,1.732) -- (8.500,2.598) -- cycle;
\draw[gray!70,fill=green!35] (9.000,1.732) -- (8.500,2.598) -- (9.500,2.598) -- cycle;
\draw[gray!70,fill=green!35] (9.000,1.732) -- (10.000,1.732) -- (9.500,2.598) -- cycle;
\draw[very thick] (8.000,1.732)--(7.500,2.598);
\draw[very thick] (8.500,2.598)--(7.500,2.598);
\draw[very thick] (8.000,1.732)--(9.000,1.732);
\draw[very thick] (8.500,2.598)--(9.500,2.598);
\draw[very thick] (9.000,1.732)--(10.000,1.732);
\draw[very thick] (9.500,2.598)--(10.000,1.732);
\node[font=\small] at (6.50,-0.45) {length $3$};
\end{tikzpicture}
\caption{The two blocks for the triangular cylinders of height $3$: two stacks of $6$ (left); stacks of $6$, $8$ and $4$ (right).}
\label{fig:tri-cyl3}
\end{figure}

\begin{proof}
(1) The \emph{profile} of a stack is the vector of the numbers of its upward and downward cells in each row. For a given $h$ there are finitely many profiles, and they do not depend on $m$. A partition into $k$ stacks gives numbers $x_v\ge0$, one for each profile $v$, with $\sum_v x_v=k$ and $\sum_v x_v\,v=(m,\dots,m)$. So $k\ge c_h m$, where $c_h$ is the minimum of $\sum_v x_v$ over the real vectors $x\ge0$ with $\sum_v x_v\,v=(1,\dots,1)$. Counting the cells gives $c_h\ge2h/8$. Suppose $c_h=h/4$. Then only profiles of stacks of $8$ tokens are used in a minimum, and the first part of the previous proof applies to these real weights: only the types $(2,2)$ and $(1,2,1)$ occur, with weights $p_b$ and $q_b$. Counting the upward cells of the rows $0$ and $1$ gives, as before, $q_0=p_1=q_1=0$ and $p_0=1/2$. The stacks used so far fill the rows $0$ and $1$ exactly, and the same count applies to the rows $2$ and $3$, and so on: only stacks of type $(2,2)$ starting in an even row are used. But the last row, of even index $h-1$, cannot be covered in this way, because a stack that starts there would need one more row.

(2) \emph{Lower bound.} Count in each stack the upward cells of the first row and the downward cells of the last row. On the list of the footprints (Theorem~\ref{thm:tri19}), in all the orientations that fit in three rows, there are never more than two of them. The board has $2m$ such cells, so at least $m$ stacks are needed. \emph{Construction.} Figure~\ref{fig:tri-cyl3} shows a block of length $2$ made of two stacks of $6$ and a block of length $3$ made of stacks of $6$, $8$ and $4$. Their left and right ends have the same shape, so any sequence of these blocks closes up around the cylinder, and every $m\ge2$ is of the form $2i+3j$.
\end{proof}

For the heights $5$, $7$ and $9$ the exact value has the same form. Give the upward cells of the row $b$ the weight $w_h(b)$, where
\[
w_h(b)=h-3\left\lceil\frac b2\right\rceil\quad(0\le b\le h-2),\qquad w_h(h-1)=0,
\]
and the downward cells of the row $b$ the weight $w_h(h-1-b)$. For example, from the row $0$ to the last one, the upward cells have weights $5,2,2,-1,0$ for $h=5$, $7,4,4,1,1,-2,0$ for $h=7$ and $9,6,6,3,3,0,0,-3,0$ for $h=9$. Weights alone do not give the exact value, and we add the following device. We call \emph{triple} a set of three cells of one of the two forms
\[
\{(a,1,0),(a+1,1,0),(a+1,0,0)\},\qquad\{(a,h-1,1),(a,h-2,1),(a+1,h-2,1)\}.
\]
There are $2m$ triples on $\mathrm{Cyl}(m,h)$. A triple is \emph{caught} by a stack that contains at least two of its three cells, so it is caught by at most one stack of a partition.

\begin{theorem}[Heights $5$, $7$ and $9$]\label{thm:tri-cyl579}
\begin{enumerate}
\item $\at(\mathrm{Cyl}(m,5))=\lceil7m/5\rceil$ for every $m\ge2$.
\item $\at(\mathrm{Cyl}(m,7))=\lceil13m/7\rceil$ for every $m\ge2$.
\item $\at(\mathrm{Cyl}(m,9))=\lceil7m/3\rceil$ for every $m\ge2$ except $m=3$, $6$ and $15$, where $\lceil7m/3\rceil\le\at(\mathrm{Cyl}(m,9))\le7m/3+1$.
\end{enumerate}
The lower bounds are \stV\ and the partitions are \stH.
\end{theorem}

\begin{figure}[H]
\centering
\input{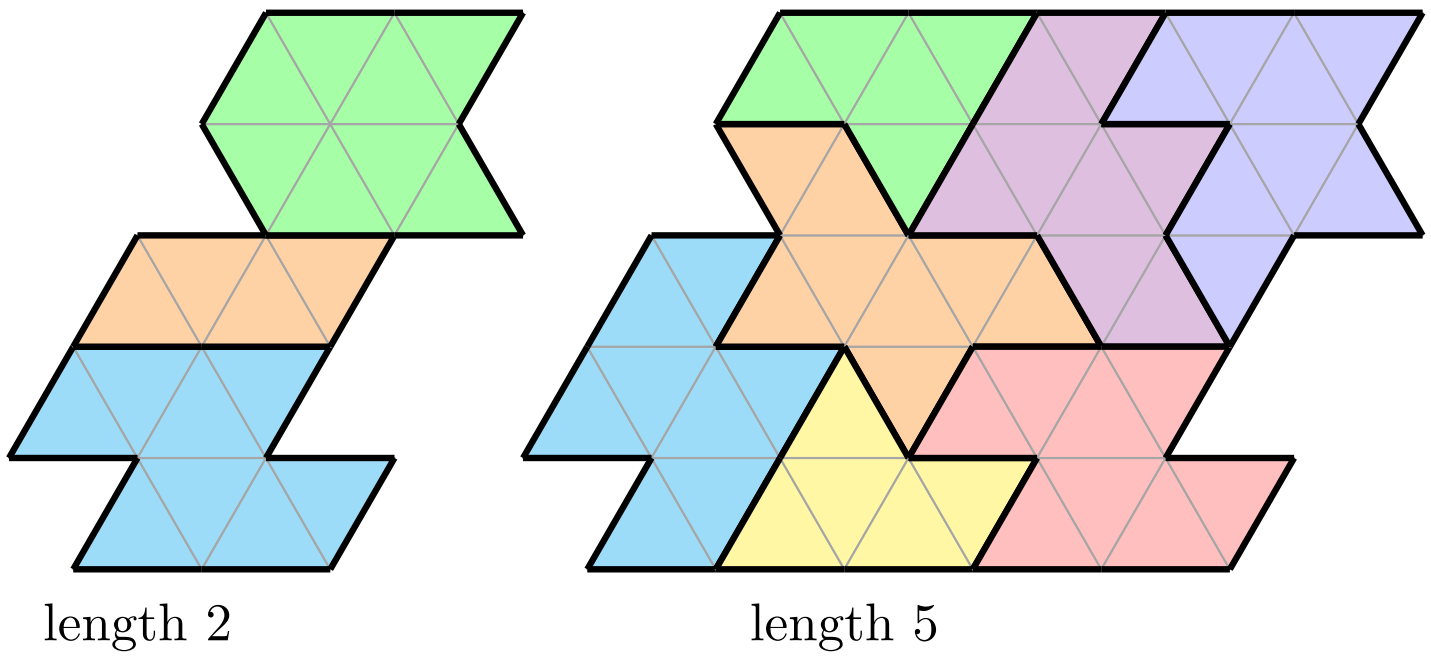}
\caption{The two blocks for the triangular cylinders of height $5$: stacks of $8$, $4$ and $8$ (left); five stacks of $8$ and two of $5$ (right).}
\label{fig:tri-cyl5}
\end{figure}

\begin{figure}[H]
\centering
\input{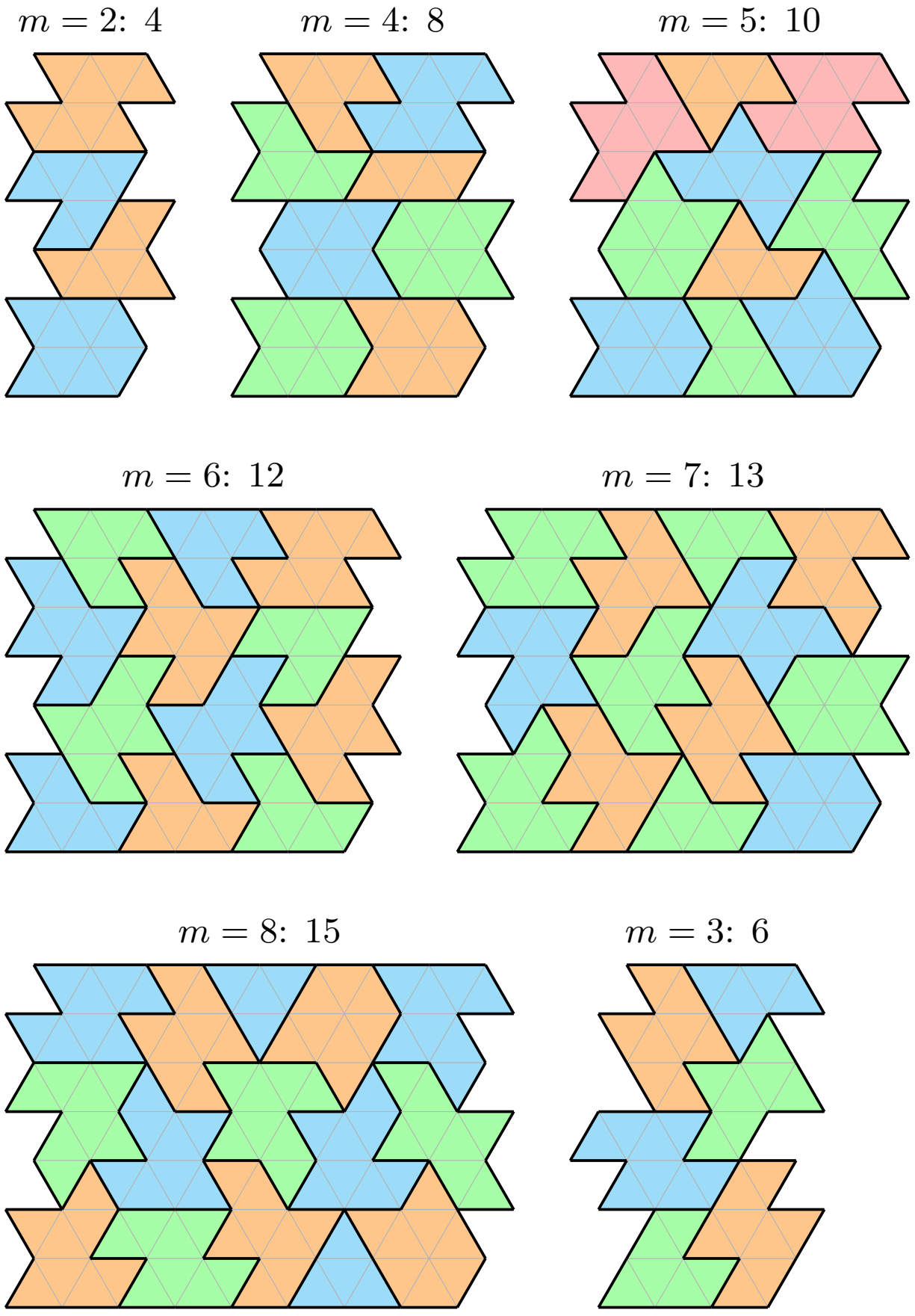}
\caption{Partitions of the triangular cylinders of height $7$: length and number of stacks. The blocks of lengths $2,4,5,6,7,8$ have the same shape at both ends, so they can be juxtaposed in any order. The last one ($m=3$) closes up on itself.}
\label{fig:tri-cyl7}
\end{figure}

\begin{figure}[H]
\centering
\input{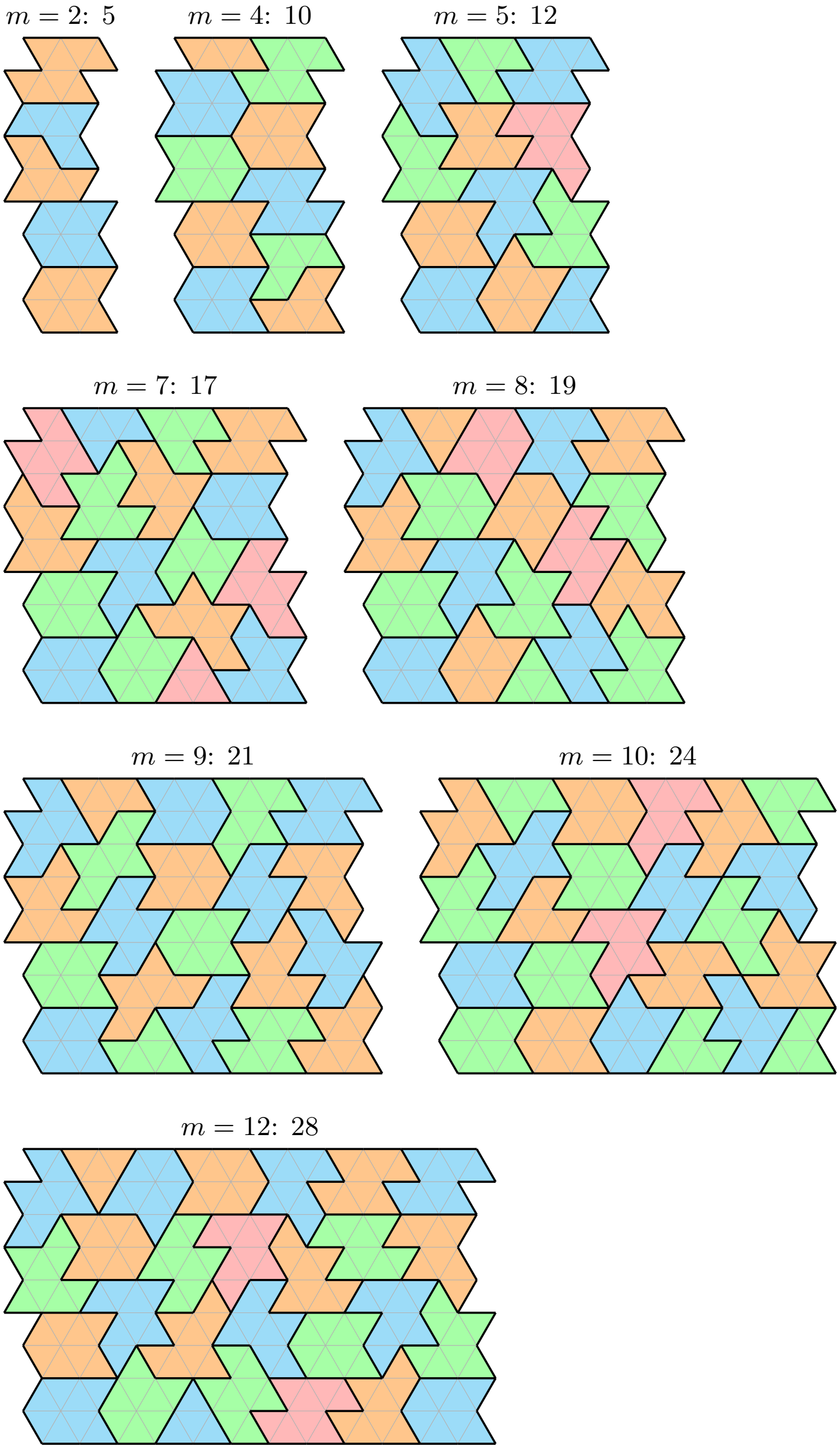}
\caption{Partitions of the triangular cylinders of height $9$: length and number of stacks. All the blocks have the same shape at both ends.}
\label{fig:tri-cyl9}
\end{figure}

\begin{proof}
\emph{Lower bounds.} One checks on the list of the footprints (Theorem~\ref{thm:tri19}; there are $136$ of them when the orientations are distinguished) that, in every position,
\[
\text{weight of a stack}\ \le\ 2h+\frac{h-3}2\cdot(\text{number of triples that it catches}).
\]
For small $m$ this was also checked on the cylinder itself, where a stack may meet both sides of a cut. Add these inequalities over the $k$ stacks of a partition. The cylinder has weight $16m$, $30m$ and $48m$ for $h=5$, $7$ and $9$, and each of the $2m$ triples is caught at most once. So $10k\ge16m-2m=14m$ for $h=5$, $14k\ge30m-4m=26m$ for $h=7$, and $18k\ge48m-6m=42m$ for $h=9$.

\emph{Constructions, height $5$.} Figure~\ref{fig:tri-cyl5} shows a block of length $2$ made of three stacks (of $8$, $4$ and $8$ tokens) and a block of length $5$ made of seven stacks (two of $5$ and five of $8$). Their left and right ends have the same shape, so any sequence of these blocks closes up around the cylinder. Every $m\ge2$ except $3$ is of the form $2i+5j$ with $0\le i\le4$, and the corresponding partition has $3i+7j=(7m+i)/5=\lceil7m/5\rceil$ stacks. For $m=3$, the cylinder is cut into $\mathrm{Cyl}(3,3)$ and $\mathrm{Cyl}(3,2)$, which are gathered into three and two stacks.

\emph{Height $7$.} The blocks of lengths $2,4,5,6,7,8$ of Figure~\ref{fig:tri-cyl7}, with $4,8,10,12,13,15$ stacks, have the same shape at both ends, so they can be juxtaposed in any order. Adding blocks of length $7$ gives every $m\ge2$ except $m=3$ (for the class of $3$ modulo $7$, start from $10=2+8$, with $4+15=19$ stacks). For $m=3$ the figure gives six stacks.

\emph{Height $9$.} The blocks of lengths $2,4,5,7,8,9,10,12$ of Figure~\ref{fig:tri-cyl9}, with $5,10,12,17,19,21,24,28$ stacks, give every $m\ge2$ except $3,6,15$, by adding blocks of length $9$ (for the class of $6$ modulo $9$, start from $24=12+12$, with $28+28=56$ stacks). For $m=3$, the heights $7$ and $2$ give $6+2=8$ stacks; for $m=6$, three blocks of length $2$ give $15$ stacks; for $m=15$, the lengths $5$ and $10$ give $36$. All these partitions were checked by a separate program.
\end{proof}

\begin{proposition}\label{prop:tri-cyl9-exc}
$\at(\mathrm{Cyl}(m,9))=7m/3+1$ for $m\in\{3,6,15\}$. \stX
\end{proposition}

\begin{proof}
The partitions are given by Theorem~\ref{thm:tri-cyl579}. Suppose that $k=7m/3$ stacks are enough. Then $18k=42m$, so all the inequalities of the previous proof are equalities: each stack has weight exactly $18$ plus $3$ times the number of triples that it catches, and each triple is caught exactly once. Up to rotation, only $192$ placements of stacks satisfy the first condition. So we look for a set of these placements that covers exactly once the $18m$ cells and the $2m$ triples. Two programs of different kinds show that there is none for $m=3$, $6$ and $15$: an exact cover solver ($23$ seconds for $m=15$), and a search for closed walks of length $m$ among the sets of cells and triples already covered beyond a full column ($7\,006$ useful states). The second one finds that the lengths $m\le30$ for which it is possible are exactly $9,12,18,21,24,27,30$.
\end{proof}

So the lengths $m$ for which $\mathrm{Cyl}(m,9)$ has a partition into exactly $7m/3$ stacks are the multiples of $3$ of the form $9i+12j$, that is, all the multiples of $3$ except $3$, $6$ and $15$.

\begin{remark}[Slopes]
The three slopes $7/5$, $13/7$ and $7/3$ are the values of $(h^2+3)/(4h)$ for $h=5,7,9$, and the same formula gives the slope $1$ of the height $3$. It exceeds the slope $h/4$ of the volume bound by $3/(4h)$. In particular the volume bound fails on $\mathrm{Cyl}(m,3)$ for every $m\ge4$, and on $\mathrm{Cyl}(m,5)$ it is attained only for $m=2$ and $m=5$ ($3$ and $7$ stacks). The triples are essential in the proof: for the height $5$, the best weights we know, used alone, give only $\at(\mathrm{Cyl}(m,5))\ge15m/11$.
\end{remark}

One could expect the slope $(h^2+3)/(4h)$ for every odd $h$. This is false from the next height on: for $h=11$ the inequality of the proof fails, by one unit, for some stacks, and the slope is smaller.

\begin{proposition}[Height $11$]\label{prop:tri-cyl11}
\begin{enumerate}
\item $\at(\mathrm{Cyl}(m,11))\ge\lceil59m/21\rceil$ for every $m\ge2$. \stV
\item $\at(\mathrm{Cyl}(16j,11))\le45j$ for every $j\ge1$. \stH
\end{enumerate}
\end{proposition}

\begin{figure}[H]
\centering
\input{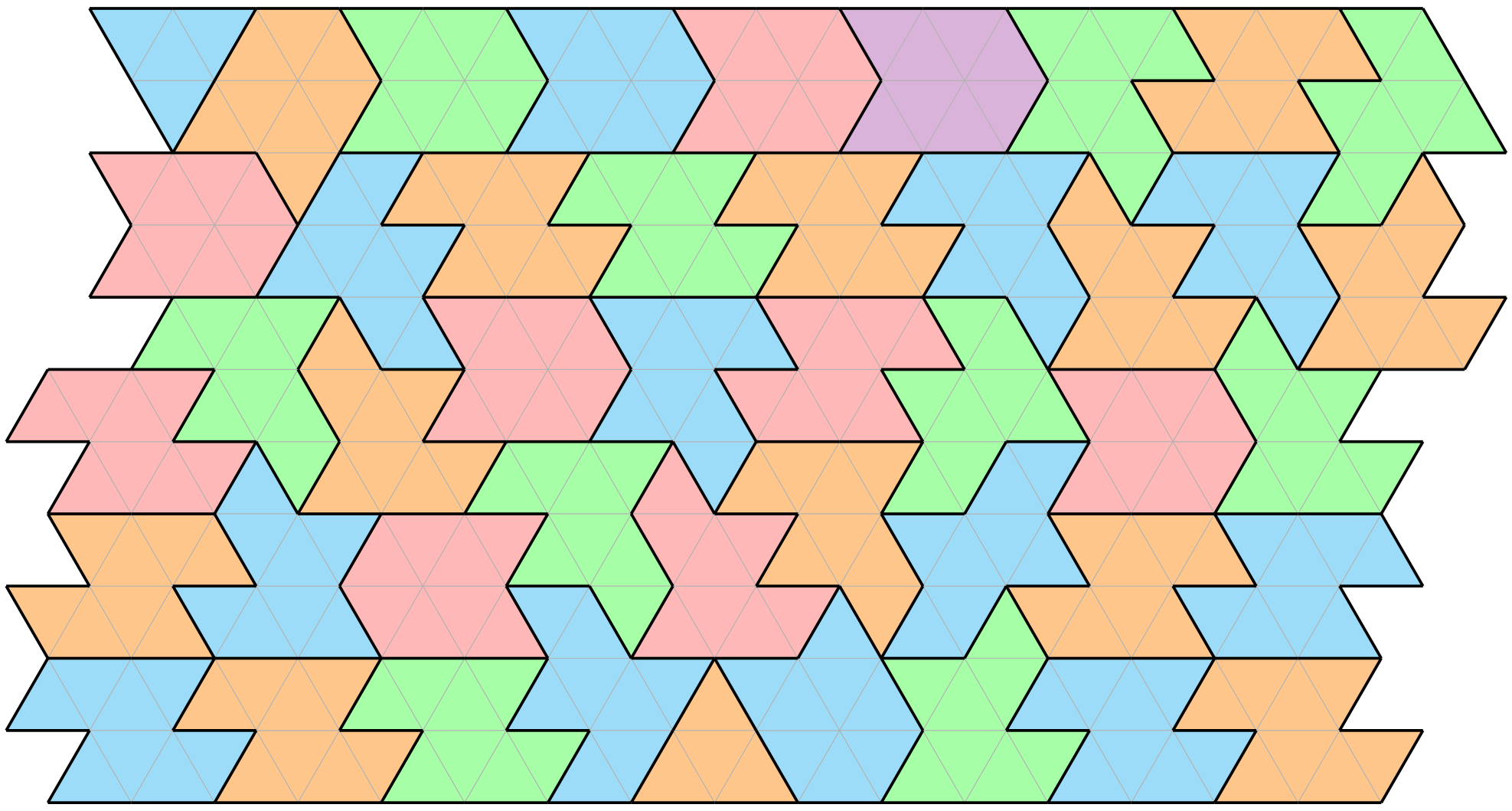}
\caption{A partition of $\mathrm{Cyl}(16,11)$ into $45$ stacks. The left and right ends are glued together.}
\label{fig:tri-cyl11}
\end{figure}

\begin{proof}
(1) From the row $0$ to the row $10$, the upward cells have weights
\[
21,\ 14,\ 14,\ 9,\ 9,\ 4,\ 4,\ -1,\ 0,\ -7,\ 0,
\]
and the downward cells of the row $b$ have the weight of the upward cells of the row $10-b$. There are four families of triples: the two families above, with $h=11$, each triple having cost $7$, and the sets $\{(a,3,0),(a+1,3,0),(a+1,2,0)\}$ and $\{(a,8,1),(a,7,1),(a+1,7,1)\}$, each having cost $1$. On the list of the footprints, the weight of a stack is at most $42$ plus the costs of the triples that it catches. The cylinder has weight $134m$ and the triples cost at most $(7+7+1+1)m=16m$ in all, so $42k\ge118m$.

(2) Figure~\ref{fig:tri-cyl11} gives a partition of $\mathrm{Cyl}(16,11)$ into $45$ stacks, $43$ of $8$ tokens and two of $4$. Repeat it $j$ times.
\end{proof}

So the slope of the height $11$ lies between $59/21\approx2.8095$ and $45/16=2.8125$, below $(11^2+3)/44=31/11\approx2.8182$. The value $59m/21$ is not reached for $m=21$, $42$ and $63$ (exhaustive computation by a single program). \stO

\section{Hexagonal tori}\label{subsec:torus-hex}

\begin{theorem}\label{thm:torus-hex-max}
For $m\le n$, the largest stack on $HT(m,n)$ is
\begin{itemize}[leftmargin=*]
\item $M=3n$ (the whole torus) for $m=3$, $n\le7$, and $M=22$ for $m=3$, $n\ge8$;
\item $M=4n$ for $m=4$, $n\le8$, and $M=32$ for $m=4$, $n\ge8$;
\item $M=25,30$ for $(m,n)=(5,5),(5,6)$, and $M=32$ for $m=5$, $n\ge7$;
\item $M=32$ for $m\ge6$.
\end{itemize}
In particular $M\le32$ on every hexagonal torus. \stH
\end{theorem}

\begin{proof}
\emph{$M\le32$.} The torus is a quotient of the plane: the cells at distance at most $2$ from $C$, and those at distance at most $1$ from $C$ or from a neighbour $s$ of $C$, are the images of the corresponding cells of the plane, so there are at most $19$ and at most $10$ of them. The proof of Proposition~\ref{prop:hex32-short} applies.

\emph{$M\le22$ for $m=3$.} The cells at distance at most $3$ from $C$ are the $21$ cells $(q,r)$ with $|r-r_C|\le3$. If $HT(3,n)$ carried a stack of more than $22$ tokens, it would carry one of exactly $23$ (Lemma~\ref{lem:torus-prefix}); its absorption sequence sums to $22$, so by Lemmas~\ref{lem:torus-deep} and~\ref{lem:torus-esum}(a) at least $22$ of its cells lie in $B_3(C)$, which has $21$ cells.

The other upper bounds are the number of cells.

\emph{Constructions.} For $m=3$, $n\le7$, for $m=4$, $n\le8$, and for $(m,n)=(5,5),(5,6)$, the whole torus is one stack. Maximum stacks were computed by constraint programming, with a model on fusion trees (a parent, a size and an absorption rank for each cell, with the golden rule), for $3\le m\le5$, $m\le n\le13$, for $6\le m\le n\le10$, and for $6\times11$, $6\times12$; each of them was replayed by an independent program. A stack of at most $32$ tokens has depth at most $5$ and meets at most $11$ values of $r$, so a maximum stack of $HT(m,12)$ unfolds to the cylinder of circumference $m$ and folds onto $HT(m,n)$ for every $n\ge11$ (Lemma~\ref{lem:torus-unfold}). For $m\ge7$, $n\ge9$, the stack of $32$ of Theorem~\ref{thm:hex-tiling}, which meets $7$ values of $q$ and $9$ values of $r$, folds onto the torus; the remaining tori $7\times7$, $7\times8$, $8\times8$ are among the computed ones.
\end{proof}

Consequently $\at(HT(m,n))\ge\lceil 3n/22\rceil$ for $m=3$, $\lceil n/8\rceil$ for $m=4$, $\lceil5n/32\rceil$ for $m=5$, and $\lceil mn/32\rceil$ for $m,n\ge6$. The binomial tree $B_5$ spans the tori $\mathbb{Z}^2/\langle(4,0),(0,8)\rangle$ and $\mathbb{Z}^2/\langle(8,0),(0,4)\rangle$ (Figure~\ref{fig:torus-hex}(b)), but neither $2\times16$, $16\times2$, $1\times32$ nor $32\times1$; so $HT(m,n)$ is tiled perfectly by stacks of $32$ when $4\mid m$ and $8\mid n$, or conversely. More generally, $HT(m,n)$ admits a tiling by the translates of a stack spanning $\mathbb{Z}^2/L$, for $L=\langle(d,t),(0,e)\rangle$ of index $32$, only if $d\mid m$, $e\mid n$ and $e\mid(m/d)t$. Among the $63$ lattices of index $32$ none fits an odd $m$ (it would have to be $\langle(1,0),(0,32)\rangle$), nor $m=6$ (the candidates $\langle(1,16),(0,32)\rangle$ and $\langle(2,0),(0,16)\rangle$ fail). Yet $HT(6,16)$ is tiled perfectly by three stacks of $32$, by a tiling that is not a lattice tiling (Figure~\ref{fig:torus-hex}(c)).

On the tori of width $3$ of the hexagonal and king grids we call \emph{columns} the sets of three cells with the same coordinate $r$ (hexagonal) or the same column index (king). In both cases two cells are adjacent only if their columns are equal or consecutive, the ball $B_3(C)$ consists of the $7$ columns at distance at most $3$ from the column of $C$, and a cell at distance $4$ from $C$ lies in one of the $9$ columns at distance at most $4$ (for the hexagonal torus, a cell $(q,r)$ with $|r-r_C|\le3$ has a representative at distance at most $3$ from $C$).

\begin{proposition}\label{prop:torus-w3}
Let $G$ be $HT(3,n)$ or $KT(3,n)$, $n\ge3$. Then $\at(G)\ge\lceil n/7\rceil$. \stH
\end{proposition}

\begin{proof}
We use $M(G)\le22$ (Theorems~\ref{thm:torus-hex-max} and~\ref{thm:torus-king-max}). For $n\le7$ there is nothing to prove, and for $n=8$, $3n=24>22$. Let $n\ge9$, and consider a partition of $G$ into footprints. Call a footprint \emph{large} if it has $21$ or $22$ cells. The absorption sequence of its target sums to at most $21$, so by Lemmas~\ref{lem:torus-deep} and~\ref{lem:torus-esum}(a) at most one of its cells has depth at least $4$, and such a cell has depth exactly $4$ (otherwise its parent would have depth at least $4$ too). Hence a large footprint contains at least $20$ of the $21$ cells of the $7$ columns around its target, its \emph{block}, and at most one cell outside, in a column next to the block. In particular it has at least two cells in each column of its block, so the blocks of distinct large footprints are disjoint.

Let $k$ be the number of large footprints. If $k=0$, all footprints have at most $20$ cells, and there are at least $3n/20$ of them. Otherwise the blocks cut the cycle of columns into $k$ gaps of $g_1,\dots,g_k\ge0$ columns, with $7k+\sum_ig_i=n$. A small footprint is connected, and cannot cross a block, which has at most one cell outside its large footprint; so it lies in a gap, together possibly with such cells. The two large footprints bordering a gap have at most two cells in it. So the small footprints of a gap of $g\ge1$ columns cover at least $3g-2$ cells, and there are at least $\lceil(3g-2)/20\rceil\ge g/7$ of them (for $g\le7$ the left side is at least $1$; for $8\le g\le13$ it is at least $2$; for $g\ge14$, $7(3g-2)\ge20g$). Hence the number of footprints is at least $k+\sum_ig_i/7=n/7$.
\end{proof}

\begin{theorem}\label{thm:torus-hex}
\begin{enumerate}[leftmargin=*]
\item $\at(HT(3,n))=\lceil n/7\rceil$ for every $n\ge3$: the density is $1/21$, although $M=22$. \stH
\item $\at(HT(m,n))=\lceil mn/32\rceil$ for all $m,n\ge4$. \stH\ (base partitions checked by program)
\item A direct computation of the tori $3\times3$ to $3\times22$, $4\times4$ to $4\times16$, $5\times5$ to $5\times16$, $5\times19$, $6\times6$ to $6\times14$, $6\times16$, $7\times7$ to $7\times11$ and $8\times8$ to $8\times11$ gives $\lceil mn/M\rceil$ in every case except $HT(3,22)=4$, which is the first case where $\lceil n/7\rceil>\lceil 3n/22\rceil$. \stX
\end{enumerate}
\end{theorem}

\begin{figure}[H]
\centering
\resizebox{\textwidth}{!}{\input{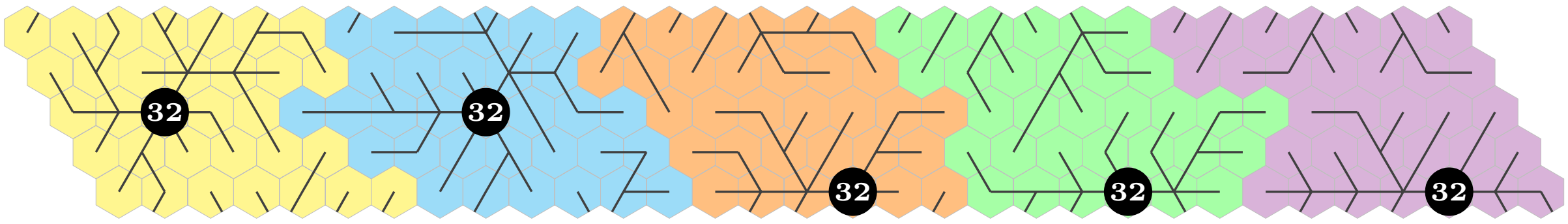}}
\caption{The cylinder of circumference $5$ and length $32$ with sharp ends, partitioned into $5$ stacks of $32$ (same conventions as in Figure~\ref{fig:hp-small}; a segment leaving the figure at the top re-enters at the bottom). Gluing its ends gives a perfect tiling of $HT(5,32)$.}
\label{fig:torus-hex532}
\end{figure}

\begin{proof}
(1) The lower bound is Proposition~\ref{prop:torus-w3}. It was first obtained by a potential certificate, which remains as an independent check: the stacks of the cylinder $C_3\times\mathbb{Z}$ with at most $22$ tokens have $83\,224$ placements, the cell-by-cell transfer graph has $158\,705$ states, and a potential $\Phi$ satisfies $\Phi(v)\le\Phi(u)+21c-1$ on every transition placing $c$ stacks. The upper bound is Lemma~\ref{lem:torus-insert} with a period made of one stack of $21$ every $7$ columns (Figure~\ref{fig:torus-hex}(a) shows such a stack on $HT(3,7)$).

(2) The lower bound is $M\le32$ (Theorem~\ref{thm:torus-hex-max}). Let $m\le n$.

\emph{$m\ge11$.} Cutting the torus along one line in each direction gives the parallelogram $HP(m,n)$, whose edges are edges of the torus; so $\at(HT(m,n))\le\at(HP(m,n))=\lceil mn/32\rceil$ by Theorem~\ref{thm:hp}.

\emph{$m\in\{5,7,9,10\}$.} Let $\mathrm{HC}(L,m)$ be the cylinder of circumference $m$ and length $L$, with sharp ends. We give a partition of $\mathrm{HC}(L,m)$ into $\lceil Lm/32\rceil$ stacks for $32$ consecutive values of $L$: $8\le L\le39$ for $m=5,7,9$ and $10\le L\le41$ for $m=10$. For $L=32$ it consists of $m$ stacks of $32$ (Figure~\ref{fig:torus-hex532} for $m=5$), so adding it to a cylinder of length $L$ adds $m$ to both sides of the formula, and all greater lengths follow. The torus $HT(m,n)$ is obtained by gluing the ends of $\mathrm{HC}(n,m)$. The four remaining tori $HT(5,5)$, $HT(5,6)$, $HT(5,7)$ and $HT(7,7)$ are computed in~(3).

\emph{$m\in\{4,6,8\}$.} We use Lemma~\ref{lem:torus-insert} with the periods $HT(4,8)$ ($p=8$), $HT(6,16)$ ($p=16$) and $HT(8,4)$ ($p=4$); the bases contain the stacks of the period crossing the cut and were found by \emph{local repair}: translates of $\Pi$ are fixed and the rest is solved by constraint programming. These constructions were replayed for $n\le100$.

(3) The model of the proof of Theorem~\ref{thm:torus-hex-max}, with the size bounded by $M(HT(m,n))$ and the cell $0$ as the root of the largest stack, which breaks the symmetry of the torus. Every tiling was replayed independently.
\end{proof}

\input{figures/fig_torus_hex}

Thus the only obstruction on hexagonal tori is the width $3$. The perfect tiling of $HT(5,32)$ is not a lattice tiling, since no lattice of index $32$ fits an odd width.

\section{King tori}\label{subsec:torus-king}

\begin{theorem}\label{thm:torus-king-max}
For $m\le n$, the largest stack on $KT(m,n)$ is given by the following table. \stH
\begin{center}\small
\begin{tabular}{c|ccccccc}
$m$ & $3$ & $4$ & $5$ & $6$ & $7$ & $8$ & $\ge9$\\
\hline
whole torus ($M=mn$) & $n\le7$ & $n\le8$ & $n\le8$ & $n\le9$ & $n\le9$ & $n=8$ & \\
otherwise & $22$ & $34$ & $42$ & $56$ & $66$ & $66$ & $66$
\end{tabular}
\end{center}
In particular $M\le66$ on every king torus.
\end{theorem}

\begin{figure}[H]
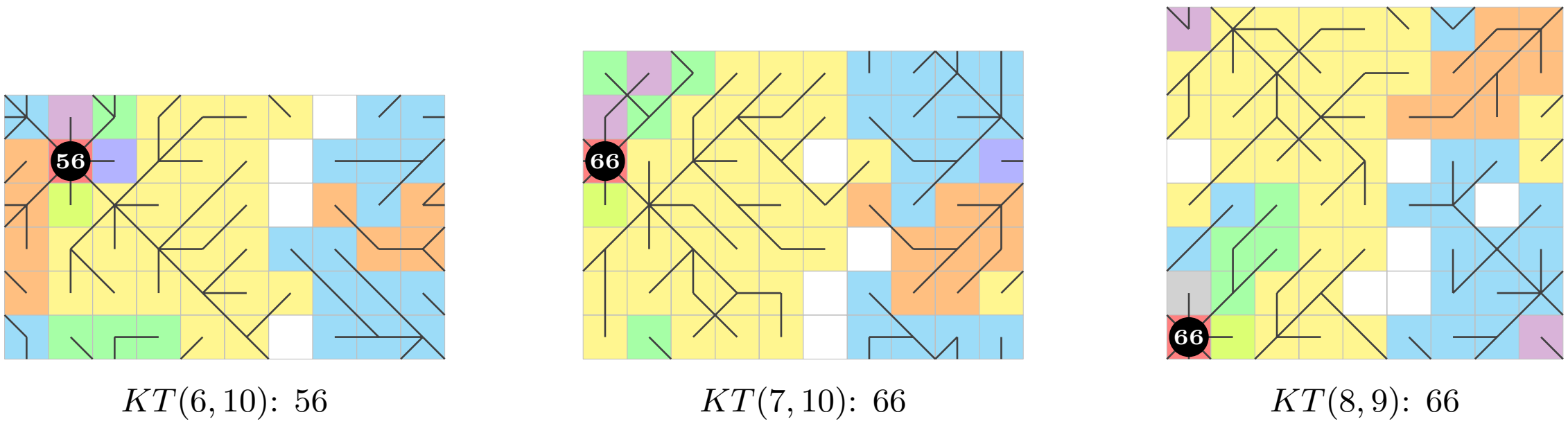

\centering
\begin{minipage}[b]{0.33\textwidth}\centering\input{figures/fig_kt_6_10}\par\smallskip\footnotesize $KT(6,10)$: $56$\end{minipage}\hfill
\begin{minipage}[b]{0.33\textwidth}\centering\input{figures/fig_kt_7_10}\par\smallskip\footnotesize $KT(7,10)$: $66$\end{minipage}\hfill
\begin{minipage}[b]{0.31\textwidth}\centering\input{figures/fig_kt_8_9}\par\smallskip\footnotesize $KT(8,9)$: $66$\end{minipage}
\caption{Maximum stacks on small king tori. The target carries its final size; the segments are the edges of the fusion tree (a segment leaving the board re-enters on the opposite side), each colour is the zone brought by one neighbour of the target, and white cells are not used.}
\label{fig:torus-king-small}
\end{figure}

\begin{proof}
\emph{$M\le66$ for $m\ge5$.} The $25$ cells at distance at most $2$ from $C$ are distinct, and we check that the proof of Theorem~\ref{thm:king66} applies. By Lemma~\ref{lem:torus-prefix} we may consider a stack of exactly $67$ tokens. Steps~1 and~2 only use $|B_2(C)|\le25$. In Step~3, since $m\ge5$, the adjacencies between the cells of the first crown, and between the first and the second crown, are those of the plane; so an orthogonal cell still has only its $3$ doors and $M$ as possible children, and a diagonal cell its $5$ doors and $M$. In Step~4, the grandchildren of $B$ lie outside $B_2(C)$, hence are images of the $9$ cells of Figure~\ref{fig:king-crown3}; so there are at most $9$ of them, and at least $10$ are needed.

\emph{$M\le56$ for $m=6$.} Here $|B_4(C)|\le54$, and $\kappa_4(58)=55$, so $M\le57$. If there were a stack of $57$ tokens, then $n\ge10$, the nine columns at distance at most $4$ from the root are distinct, and the proof of Proposition~\ref{prop:M6}, which only uses the columns of the cells, applies to the unfolded tree.

\emph{Constructions for $m\ge6$.} The boards $6\times9$, $7\times8$ and $8\times8$ are single stacks, and so is $KT(7,9)$, a torus with $63$ cells (in the plane, $\cK_{7,9}$ is not one stack). The stack of $56$ on the strip of width $6$ (Figure~\ref{fig:king-strips}) meets $11$ columns and gives $M=56$ for $m=6$, $n\ge11$. Figure~\ref{fig:torus-king-small} shows stacks of $56$ on $KT(6,10)$ and of $66$ on $KT(7,10)$ and $KT(8,9)$. Stacks of $66$ on $KT(7,n)$ for $n=11,12,13$ and on $KT(8,n)$ for $n=10,\dots,13$ are given in the data. A stack of $66$ has depth at most $6$, so it meets at most $13$ columns, and those of $KT(7,13)$ and $KT(8,13)$ unfold to the cylinder and fold onto all larger $n$ (Lemma~\ref{lem:torus-unfold}). For $m\ge9$, the stack of $66$ of $\cK_9$ folds onto the torus.

\emph{Widths $3$ to $5$, upper bounds.} In $KT(m,n)$ with $m\le5$, the ball $B_3(C)$ consists of the $m$ rows and at most $7$ columns, so $|B_3(C)|\le7m$. If $M(KT(m,n))$ exceeded $K=22$, $34$, $42$ for $m=3$, $4$, $5$, there would be a stack of exactly $K+1$ tokens (Lemma~\ref{lem:torus-prefix}), whose absorption sequence sums to $K$; by Lemmas~\ref{lem:torus-deep} and~\ref{lem:torus-esum}, at least $22$, $29$, $36$ of its cells would lie in $B_3(C)$, which has at most $21$, $28$, $35$ cells. The bounds $3n$, $4n$, $5n$ are the number of cells.

\emph{Widths $3$ to $5$, constructions.} For $m=3$, $n\le7$, for $m=4$, $n\le8$ and for $m=5$, $n\le8$, the whole torus is one stack. Stacks of $22$ on $KT(3,8)$ and $KT(3,9)$, of $34$ on $KT(4,9)$, $KT(4,10)$ and $KT(4,14)$, and of $42$ on $KT(5,9)$, $KT(5,10)$ and $KT(5,11)$ were found by constraint programming and replayed. A stack of $22$ has depth at most $4$ and meets at most $9$ columns, so the stack of $KT(3,9)$ unfolds to the cylinder and folds onto $KT(3,n)$ for every $n\ge9$; likewise a stack of $34$ has depth at most $5$, and the stack of $KT(4,14)$ folds onto $KT(4,n)$ for every $n\ge11$, as does the stack of $42$ of $KT(5,11)$ onto $KT(5,n)$.
\end{proof}

\begin{remark}[Cruder arguments]
Other arguments give less. A stack of $s$ tokens has depth at most $\lfloor\log_2 s\rfloor$; by Lemma~\ref{lem:torus-prefix}, a stack of more than $66$ tokens yields one of exactly $67$ tokens, of depth at most $6$, which unfolds to the plane when $m,n\ge13$: this gives $M=66$ for $m,n\ge13$ without looking at the proof of Theorem~\ref{thm:king66}. The profile lemma alone (Lemma~\ref{lem:profile}, with $|B_3(C)|\le7\min(m,7)$, $\kappa_3(65)=43$ and $\kappa_3(73)=50$) gives $M\le64$ for $m=6$ and $M\le72$ for $m\ge7$.
\end{remark}

\begin{theorem}\label{thm:torus-king}
\begin{enumerate}[leftmargin=*]
\item $\at(KT(3,n))=\lceil n/7\rceil$ for every $n\ge3$; in particular $\at(KT(3,22))=4$. \stH
\item $\at(KT(4,n))=\lceil n/8\rceil$ for every $n\ge4$, and $\at(KT(5,n))=\lceil n/8\rceil$ for every $n\ge5$. \stH
\item $\at(KT(6,n))=\lceil n/9\rceil$ for every $n\ge6$. \stH
\item If $11\mid m$ and $12\mid n$, or $9\mid m$ and $22\mid n$, or $22\mid m$ and $33\mid n$, or $11\mid m$ and $66\mid n$, or $8\mid m$ and $33\mid n$, or $11\mid m$ and $18\mid n$, or $12\mid m$ and $22\mid n$, then $\at(KT(m,n))=mn/66$ (here we do not assume $m\le n$). The smallest perfect tiling is that of $KT(11,12)$ by $2$ stacks of $66$. \stH
\end{enumerate}
\end{theorem}

\begin{proof}
(1) The upper bound cuts the torus into blocks $3\times7$ and one block $3\times r$, each gathered into one stack without fusion edge across the cuts (Figure~\ref{fig:torus-king-blocks}(a)); this was replayed for $3\le n\le100$. The lower bound is Proposition~\ref{prop:torus-w3}. As for the hexagonal torus, a potential certificate gives an independent check: the stacks of at most $22$ tokens on the cylinder $C_3\times\mathbb{Z}$ have $185\,587$ oriented shapes, the transfer graph has $302\,849$ states and $2\,326\,463$ edges, and a potential $\Phi$ satisfies $\Phi(v)\le\Phi(u)+21c-1$ on every edge.

(2) and (3) \emph{Upper bounds.} The rectangles $4\times b$ and $5\times b$ with $b\le8$, and $6\times b$ with $b\le9$, are single stacks (Theorem~\ref{thm:king-one}); cut the torus into such blocks (Figure~\ref{fig:torus-king-blocks}(b) for $m=4$).

\emph{Common setting for the lower bounds.} Let $w=8$ for $m=4,5$ and $w=9$ for $m=6$; note that $mw=32$, $40$, $54$. For $n\le w$ there is nothing to prove, so let $n>w$. In a partition of the torus into stacks, call a stack \emph{big} if it has more than $mw$ tokens. Let $d=3$ for $m=4,5$ and $d=4$ for $m=6$, and call \emph{block} of a big stack the $2d+1$ columns at distance at most $d$ from the column of its root. By Lemma~\ref{lem:profile} the numbers of cells of depth at most $d$ and at least $5$ satisfy:
\begin{center}\small
\begin{tabular}{c|c|c|c|c}
$m$ & big stacks & cells of the block & cells of depth at most $d$ & cells of depth at least $5$\\
\hline
$4$ & $33$, $34$ & $28$ & $\ge27$, $\ge28$ & $\le1$\\
$5$ & $41$, $42$ & $35$ & $\ge34$, $\ge35$ & $\le1$\\
$6$ & $55$, $56$ & $54$ & $\ge53$, $\ge53$ & $\le2$, $\le3$
\end{tabular}
\end{center}
So a big stack contains all the cells of its block but at most one, and the blocks of two big stacks are disjoint. Unfold the fusion tree of a big stack around its root, and let $r$ and $l$ be the numbers of its cells lying at least $d+1$ columns to the right, respectively to the left, of its root. A cell $d+1$ columns away has depth at least $d+1$, so $r,l\le m+1$ for $m=4,5$ and $r,l\le3$ for $m=6$.

Let $K$ be the number of big stacks and $k$ the number of the others. If $K=0$, then $mn\le mwk$ and we are done. Otherwise the blocks cut the cycle of columns into $K$ gaps. A small stack is connected and cannot cross a block, so it meets at most one gap. If a gap has $g$ columns and is met by $s$ small stacks, and if the big stacks on its left and on its right send $r$ and $l'$ cells towards it, then
\begin{equation}\label{eq:kt-gap}
mg\le mws+r+l',\qquad\text{so}\qquad g\le ws+\Bigl\lfloor\frac{r+l'}{m}\Bigr\rfloor .
\end{equation}

(2) \emph{Lower bound.} Let $c=1$ for $m=4$ and $c=2$ for $m=5$. We claim that a big stack never has both $r>c$ and $l>c$. Granting this, let $h(x)=\frac12$ if $x\le c$ and $h(x)=-\frac12$ if $x>c$. As $r,l'\le m+1$, the quotient $\lfloor(r+l')/m\rfloor$ is $0$ if $r,l'\le c$, at most $1$ if exactly one of them exceeds $c$, and at most $2$ otherwise; so by~\eqref{eq:kt-gap} $1+8s-g\ge h(r)+h(l')$ for every gap. Summing over the gaps, and grouping the terms of each big stack,
\[
8(K+k)-n=\sum_{\text{gaps}}(1+8s-g)\ \ge\sum_{\text{big stacks}}\bigl(h(r)+h(l)\bigr)\ \ge0,
\]
since $n=7K+\sum g$. This is the required bound.

\emph{Proof of the claim.} A cell counted in $r$ is at least $4$ columns to the right of the root $C$. Its path from $C$ goes through a child $x$ of $C$ which lies in the column on the right of $C$, and then the cell has depth at least $3$ in the subtree of $x$; or in the column of $C$, and then it has depth $5$, there is at most one such cell in the whole tree, and it has depth $4$ in the subtree of $x$, which has at least $16$ cells. A child on the right of $C$ contributes nothing to $l$, and conversely. A subtree with $v$ cells has at most $F(v,3)$ cells of depth at least $3$, and
\begin{center}\small
\begin{tabular}{c|cccccc}
$v$ & $\le7$ & $8$--$11$ & $12$, $13$ & $14$ & $15$ & $16$\\
\hline
$F(v,3)$ & $0$ & $1$ & $2$ & $3$ & $4$ & $5$
\end{tabular}
\end{center}
Moreover, by the ladder condition, the children smaller than a child of size $v$ have at least $v-1$ cells in all.

Let $m=4$ and suppose $r,l\ge2$; the children of $C$ have at most $33$ cells in all. If no child in the column of $C$ contributes, each side needs a child of at least $12$ cells or two children of at least $8$ cells. With the smaller children required by the ladder condition, the total is at least $11+12+12=35$, or $7+8+8+12=35$, or $7+4\cdot8=39$. If a child of at least $16$ cells contributes the cell of depth $5$, the other side still needs $12$ or $8+8$ cells, and this side $8$ more: the total is at least $16+12+8=36$. All these numbers exceed $33$.

Let $m=5$ and suppose $r,l\ge3$; the children of $C$ have $40$ or $41$ cells in all. A side that needs $3$ cells requires a child of at least $14$ cells, or two children of at least $12$ and $8$, or three of at least $8$. If a child in the column of $C$ contributes, the total is at least $16+14+12=42$. Otherwise it is at least $13+14+14=41$, and at least $7+8+12+14=41$ if a side uses several children; this excludes the stack of $41$ tokens. For the stack of $42$ tokens, at least $42-35=7$ cells are outside the block, so $r+l\ge7$ and one side needs $4$ cells: a child of at least $15$, or two of at least $12$, or $14$ and $8$, or more. The total is then at least $13+14+15=42$ or $7+8+12+15=42$, more than $41$. (An enumeration of all the absorption sequences by a program confirms the claim.)

(3) \emph{Lower bound.} We claim that $r,l\le2$ for every big stack. Then $r+l'\le4<6$, so $g\le9s$ for every gap by~\eqref{eq:kt-gap}, and $n=9K+\sum g\le9(K+k)$.

\emph{Proof of the claim.} Suppose $r\ge3$. By the table the stack has $56$ tokens, $r=3$, its three cells of depth $5$ are $5$ columns to the right of the root $C$, and one cell of the block is missing. So each of the two extreme columns of the block, at distance $4$ from $C$, contains at least $5$ cells of the stack, of depth exactly $4$. A path of length $d$ covering $d$ columns goes in one direction, so the cells on the right descend from children of $C$ on its right, where the three deepest ones have depth $4$, and the cells of the left extreme column descend from children on its left, where they have depth $3$. The children of $C$ have $55$ cells in all, each at most $28$. We have $F(v,4)=0$ for $v\le15$, $1$ for $16\le v\le23$, $2$ for $24\le v\le27$ and $3$ for $v=28$. So the children on the right include either one of $28$ cells, or two of at least $16$ and $24$ (three of at least $16$ would need $15+48>55$ cells). In the second case the ladder condition gives at least $15+16+24=55$ cells, so the other children have $15$ cells in all, each has at most $8$, and at most one of them has a cell of depth $3$, namely one. In the first case the other children have $27$ cells in all, so each has at most $14$; if the largest has $a$ cells, the next one has at most $(28-a)/2$. Hence they have at most $3$ cells of depth at least $3$: $3$ for $a=14$, since the others have at most $7$; $2$ for $a=13$; $2+1$ for $a=12$; and $1+1$ for $8\le a\le11$, since a third child has at most $5$. In both cases fewer than $5$: a contradiction. The case $l\ge3$ is symmetric.

(4) Figure~\ref{fig:torus-king-1112} gives perfect tilings of $KT(11,12)$ and $KT(9,22)$, which lift to all their multiples. For the families of $KT(22,33)$ and $KT(11,66)$, let $\Lambda=\langle(d_1,0),(s,d_2)\rangle$ be a lattice of index $66$. If a stack of $66$ spans $\mathbb{Z}^2/\Lambda$, its translates by $\Lambda$ tile the plane, and the tiling folds onto $KT(m,n)$ whenever $(m,0),(0,n)\in\Lambda$. Of the $144$ lattices of index $66$ in Hermite normal form, $52$ are spanned by a stack of $66$; for instance $\langle(22,0),(6,3)\rangle$ contains $(22,0)$ and $(0,33)$, and $\langle(11,0),(3,6)\rangle$ contains $(11,0)$ and $(0,66)$. The tilings of $KT(22,33)$ and $KT(11,66)$ were lifted and replayed; Figure~\ref{fig:torus-king-66} shows the first one. For $8\times33$, the rectangle itself is perfect (Lemma~\ref{lem:king-drawings}); a perfect tiling of the torus $KT(8,33)$ was also given by Mitchell~\cite{mitchell2026halfplane}. The value $3$ for $KT(11,18)$ was first obtained by Mitchell~\cite{mitchell2026boards}, who also announced that $KT(12,22)$ has a perfect tiling (personal communication). The perfect tilings of these two tori given in the data, by three and four stacks, were found by our programs and replayed move by move; the second one is invariant under a half-turn. The lower bound is $M\le66$ (Theorem~\ref{thm:torus-king-max}). Finally, a perfect tiling needs $M=66$, so $m,n\ge7$, and $66\mid mn$; no torus with $m,n\ge7$ has $66$ cells, and the only one with $132$ cells is $KT(11,12)$.
\end{proof}

\input{figures/fig_torus_king}

\begin{figure}[H]
\centering
\begin{minipage}[b]{0.4\textwidth}\centering\input{figures/fig_kt_11_12}\par\smallskip\footnotesize $KT(11,12)$: $2$ stacks\end{minipage}\hfill
\begin{minipage}[b]{0.58\textwidth}\centering\input{figures/fig_kt_9_22}\par\smallskip\footnotesize $KT(9,22)$: $3$ stacks\end{minipage}
\caption{Two perfect tilings of king tori by stacks of $66$ which are not lattice tilings. Each colour is a stack; same conventions as in Figure~\ref{fig:torus-king-small}.}
\label{fig:torus-king-1112}
\end{figure}

For $m,n\ge7$ the only lower bound we prove is the volume bound $\lceil mn/66\rceil$. It is attained on all large tori, and on almost all the small ones.

\begin{corollary}\label{cor:king-tori-exact}
For all $m,n\ge132$, $\at(KT(m,n))=\lceil mn/66\rceil$; more generally, this holds for all $m,n\ge95$, except possibly for the five pairs of dimensions excepted in Theorem~\ref{thm:king-exact}. \stH\ (as in Theorem~\ref{thm:king-exact})
\end{corollary}

\begin{proof}
The board $\cK_{m,n}$ is a spanning subgraph of $KT(m,n)$, so a partition of the board into stacks is also one of the torus. The lower bound is $M\le66$ (Theorem~\ref{thm:torus-king-max}).
\end{proof}

\begin{proposition}\label{prop:king-tori-small}
Let $7\le m\le n$ with $mn\le198$. Then $\at(KT(m,n))=\lceil mn/66\rceil$ \stH\ (partitions checked by program), except for $KT(7,28)$, where the value is $4$ \stX, and possibly for $KT(14,14)$, where it is $3$ or $4$ \stH.
\end{proposition}

\begin{proof}
The lower bound is $M\le66$. The one-stack tori are in Theorem~\ref{thm:torus-king-max}. For the other tori, the partitions into $2$ or $3$ stacks are in the data, or come from rectangles gathered into one or two stacks (Theorems~\ref{thm:king-one} and~\ref{thm:king-two}). For $KT(11,18)$ the value was first obtained by Mitchell~\cite{mitchell2026boards}; the partition in the data was found by our program. The two exceptions are cut into four $7\times7$ rectangles.

It remains to exclude three stacks on $KT(7,28)$. Their sizes would be between $64$ and $66$, and Lemma~\ref{lem:joint} holds on the torus with the balls of the torus. With all radii, it leaves $314$ configurations of sizes and roots, up to translations and symmetries. Exhaustive searches with fixed roots exclude all of them. Both steps, the list and the exclusion, were done twice, by programs written separately. The value was also announced by E.~Mitchell (personal communication).
\end{proof}

\begin{remark}[Data on king tori]
\emph{Lattices.} Of the $144$ lattices $\langle(d_1,0),(s,d_2)\rangle$ of index $66$, $52$ are spanned by a stack of $66$ \stX: for $d_1=11$, $s=3,\dots,8$; for $d_1=22$, $s=6$--$9$ and $13$--$16$; for $d_1=33$, $s=7$--$10$, $12$, $13$, $20$, $21$, $23$--$26$; for $d_1=66$, $s=7$--$10$, $12$, $15$, $18$--$20$, $24$, $25$, $28$, $29$, $37$, $38$, $41$, $42$, $46$--$48$, $51$, $54$, $56$--$59$. Forty are impossible, $36$ were left undecided ($90$ seconds each), and the remaining $16$ have fewer than $8$ distinct neighbours. Besides $KT(22,33)$ and $KT(11,66)$, they tile perfectly $KT(22,66)$, $KT(33,44)$, $KT(33,66)$, $KT(44,66)$, $KT(55,66)$, $KT(66,66)$, $KT(66,77)$, among others. \emph{Further announcements.} We searched without success for a partition of $KT(14,14)$ into $3$ stacks. E.~Mitchell announced (personal communication) that there is one, and that $\at(KT(7,n))\ge14n/131$ for every $n\ge28$, by a computer-assisted proof. The last bound exceeds the volume bound $\lceil 7n/66\rceil$ for every $n\ge1208$, so that the volume bound would fail infinitely often in width $7$. We have not checked these two statements, and nothing in this paper relies on them.
\end{remark}

\section{Summary}\label{subsec:torus-summary}

\begin{table}[H]
\centering
\small
\begin{tabular}{>{\raggedright}p{2.6cm} >{\raggedright}p{1.9cm} >{\raggedright}p{5.6cm} >{\raggedright\arraybackslash}p{3.2cm}}
\toprule
torus & $M$ (wide tori) & $\at$ on wide tori & width $3$\\
\midrule
square $C_m\square C_n$ & $16$ & $\lceil mn/16\rceil$ for $m,n\ge4$ \stH & $\lceil n/5\rceil$, density $1/15$\\
triangular $TT(m,n)$ & $8$ & $\lceil mn/4\rceil$ for $m,n\ge2$ \stH & (no exception)\\
Cairo $CT(m,n)$, $m,n$ even & $24$ & $\lceil mn/24\rceil$ for $m,n\ge4$ \stH & (no exception)\\
hexagonal $HT(m,n)$ & $32$ ($m,n\ge6$) & $\lceil mn/32\rceil$ for $m,n\ge4$ \stH & $\lceil n/7\rceil$, density $1/21$\\
king $KT(m,n)$ & $66$ ($m,n\ge7$, $mn\ge70$) & $\lceil n/8\rceil$ for $m=4,5$, $\lceil n/9\rceil$ for $m=6$ \stH; $\lceil mn/66\rceil$ for $m,n\ge132$ \stH & $\lceil n/7\rceil$, density $1/21$\\
\bottomrule
\end{tabular}
\caption{The game on tori.}
\label{tab:torus}
\end{table}

On the square, triangular, hexagonal and Cairo tori, the volume bound is attained as soon as the width is at least $4$ (resp.\ $2$, $4$, $4$): without boundary there is no loss at all. On narrow tori a new obstruction appears, the \emph{width}: on a torus of width $3$ the largest stack ($16$, $22$, $22$) does not tile, and the best density ($1/15$, $1/21$, $1/21$) comes from the shape of the largest stacks: they contain a block of full columns ($4$ or $7$) and almost nothing else, and the columns between blocks cannot be filled efficiently. This was first found with potential certificates on the cylinder, never with weights. The king tori of width $4$ to $6$ show the same phenomenon: the largest stacks ($34$, $42$, $56$) fill $7$ or $9$ columns and overflow a little, and one stack for every $8$, $8$ or $9$ columns is the best possible. Some perfect tilings are not lattice tilings ($HT(6,16)$, $HT(5,32)$, $KT(11,12)$). On king tori the volume bound is attained as soon as both sides are at least $132$ (Corollary~\ref{cor:king-tori-exact}); between the widths $7$ and $131$ the exact value is known only in part.

\chapter{Comparing the five lattices}\label{sec:compare}
\chaptertoc

\section{The largest stack and the density}

Table~\ref{tab:crowns} shows two regimes, with the degree $5$ at the hinge. For $\Delta\le4$ the degree bound $2^\Delta$ is attained, and the crowns do not intervene. For $\Delta=5$, on the Cairo tiling, the crown budget $33$ would still allow the degree bound $32$, but the triangles around the target do not: each neighbour of the target is adjacent to another one, so it brings at most $8$ tokens, and $M=24$. The two other Archimedean lattices of degree $5$ also give $M=24$ (Theorem~\ref{thm:degree5}). For $\Delta=6$ and $8$ the crowns are too small for the stacks to double at each step: on the hexagonal grid one absorption of the target is lost to a lateral fusion ($M=2^5$), and on the king grid the target absorbs all eight neighbours but the stacks they bring are limited by the third crown ($M=66$, far from $2^8$).

On all five lattices the density $1/M$ is attained in the plane: the $4\times4$ square tiles the square grid, the octiamond $8.1$ tiles the triangular grid (Section~\ref{subsec:tri-upper}), the stack of $66$ of Theorem~\ref{thm:king-tiling} tiles the king grid, the stack of $32$ of Theorem~\ref{thm:hex-tiling} tiles the hexagonal grid, and the $6\times4$ board with bare corners tiles the Cairo tiling (Proposition~\ref{prop:cairo-tiling}). Hence in each case $\at=|V|/M+O(\text{boundary})$, and all the difficulty lies at the boundary. It turns out that, on large boards, the boundary costs nothing beyond the rounding on four of the five lattices, and a linear term on the triangular grid only.

\section{The cost of the boundary}

The five lattices behave differently.
\begin{itemize}[leftmargin=*]
\item \emph{Square grid}: the boundary costs nothing as soon as both sides are at least $7$ ($\at=\lceil mn/16\rceil$), but strips of width $5$ pay a constant per column ($13/38$ instead of $5/16$), and strips of width $6$ an additive constant ($\lceil(3n+4)/8\rceil$ instead of $\lceil 3n/8\rceil$).
\item \emph{Triangular grid}: the cost is linear, and exactly $n/8+O(1)$ on top of $n^2/8$ (Proposition~\ref{prop:tri-lower} and Theorem~\ref{thm:tri-ring}). The linear term does not come from the boundary itself but from the excess of up cells over down cells. The additive constant comes from the three corners and from the middles of the sides; it is known up to one stack for every $n$ (Corollary~\ref{cor:tri-gap}), and exactly when $n\equiv3,4\pmod8$ and $n\ge91$ (Theorem~\ref{thm:tri-14}).
\item \emph{King grid}: $\lceil ab/66\rceil$ fails for $\cK_{10}$, $\cK_{11}$, $\cK_{10,11}$, $\cK_{11,12}$, $\cK_{12}$, $\cK_{13}$, $\cK_{14}$ and others, but it is the exact value as soon as $a,b\ge132$ (Theorem~\ref{thm:king-exact}): the boundary of a large board costs nothing.
\item \emph{Hexagonal grid}: $\at(\cH_5)=3>\lceil61/32\rceil$, but $\at(\cH_n)=\lceil(3n^2-3n+1)/32\rceil$ for every $n\ne5$ (Theorem~\ref{thm:hex-exact}), and the volume bound is attained on all parallelograms with both sides at least $11$ (Theorem~\ref{thm:hp}): as on the square and king grids, the boundary of a large board costs nothing beyond the rounding.
\item \emph{Cairo tiling}: the boundary costs nothing as soon as both sides are at least $9$, except on four boards (Theorem~\ref{thm:cairo-large}). Among the strips of width at least $4$, only the width $7$ pays a linear cost ($5/17$ per column instead of $7/24$).
\end{itemize}
The tori of Chapter~\ref{sec:torus} confirm that the boundary is the only obstruction for wide boards: once it is removed, the volume bound is attained on all square and hexagonal tori of width at least $4$, on all triangular tori, on all Cairo tori with even sides at least $4$, and on king tori with both sides at least $132$ or with a suitable period. What remains on narrow tori is an obstruction of width: on tori of width $3$ the largest stack does not tile, and on king tori of width $4$ to $6$ it exceeds by a few tokens what can be repeated; the densities $1/15$ and $1/21$ are proved by counting columns around the blocks of the largest stacks (Propositions~\ref{prop:torus-sq3} and~\ref{prop:torus-w3}), after potential certificates had found them.

\section{When does the boundary cost nothing?}\label{subsec:boundary}

The half-plane is tiled by maximum stacks on the five lattices, including the triangular one, where the boundary has a cost. The right condition concerns the strips.

Let $G$ be a graph periodic in two directions: its vertex set is $\mathbb Z^2\times V$ with $V$ finite, its degrees are bounded, and it is invariant under the translations of $\mathbb Z^2$. Let $M$ be the largest size of a stack on $G$ (it is finite by Lemma~\ref{lem:doubling}). Since $V$ is finite, the degrees are bounded and $G$ is invariant, there is an integer $R$ such that the two ends of an edge differ by at most $R$ in each of the two coordinates of $\mathbb Z^2$. The \emph{board} $P(a,b)$ is induced by $\{0,\dots,a-1\}\times\{0,\dots,b-1\}\times V$; it is \emph{perfect} if it can be partitioned into stacks of $M$ tokens. We say that \emph{the boundary costs nothing} if $\at(P(a,b))\le\frac{|V|\,ab}M+C$ for some constant $C$ and all large $a,b$. The \emph{strip} of width $a$ in either direction is $\{0,\dots,a-1\}\times\mathbb Z\times V$ or $\mathbb Z\times\{0,\dots,a-1\}\times V$.

\begin{proposition}\label{prop:boundary}
\begin{enumerate}
\item If there are integers $p,q,c\ge1$ such that $P(p,b)$ is perfect for every $b\ge c$ and $P(a,q)$ is perfect for every $a\ge c$, then the boundary costs nothing.
\item If the boundary costs nothing, then for every large $a$ the two strips of width $a$ are partitioned into stacks of $M$ tokens, periodically along the strip. \stH
\end{enumerate}
\end{proposition}

\begin{proof}
\emph{1.} Let $a,b\ge c$. Write $a=a'+ip$ and $b=b'+jq$ with $c\le a'<c+p$ and $c\le b'<c+q$. Cut $P(a,b)$ into $i$ copies of $P(p,b)$, $j$ copies of $P(a',q)$ and one copy of $P(a',b')$. All of them are perfect except the last one, which has fewer than $|V|(c+p)(c+q)$ vertices. So $\at(P(a,b))\le\frac{|V|\,ab}M+|V|(c+p)(c+q)$.

\emph{2.} Fix $a$ and let $b$ tend to infinity; a \emph{column} is a set $\{0,\dots,a-1\}\times\{x\}\times V$. By Lemma~\ref{lem:range}, a stack lies in a ball of radius $\lfloor\log_2M\rfloor$, so it is contained in $D=2R\lfloor\log_2M\rfloor+1$ consecutive columns.

In a partition of $P(a,b)$ into at most $\frac{|V|ab}M+C$ stacks, the sum of $M-|P|$ over the stacks $P$ is at most $CM$. So at most $CM$ stacks have fewer than $M$ tokens, and they have vertices in at most $CMD$ columns. For $b$ large, there is therefore an arbitrarily long interval $[l,r]$ of columns such that every stack with a vertex in one of these columns has $M$ tokens. For $l+D\le x\le r-D$, let the \emph{trace} at $x$ be the set of the vertices in columns $x,\dots,x+D$ that belong to a stack with a vertex in a column before $x$. Up to translation, there are finitely many traces, so if $r-l$ is large, two columns $x<x'$ with $l+D\le x<x'\le r-D$ have the same one.

For $y\in\{x,x'\}$, let $A_y$ be the union of the vertices of the strip in columns before $y$ and of the trace at $y$. A stack with a vertex before $y$ has no vertex after column $y+D$, so the part of $A_y$ inside the board is the union of the stacks with a vertex in a column before $y$. Put $t=x'-x$ and let $\tau$ be the translation by $t$ columns: then $A_{x'}=\tau(A_x)$, and $A_x\subset A_{x'}$. So $\tau(A_x)\setminus A_x$ is partitioned by the stacks that have a vertex in a column before $x'$ and none in a column before $x$. Each of them has a vertex in one of the columns $x,\dots,x'-1$, which belong to $[l,r]$, so it has $M$ tokens. The sets $\tau^i(A_x)$, $i\in\mathbb Z$, increase with $i$, their union is the strip and their intersection is empty; so the translates $\tau^i\bigl(\tau(A_x)\setminus A_x\bigr)$, $i\in\mathbb Z$, partition the strip, and so do the translates of these stacks. The other direction is identical.
\end{proof}

On the square grid, part~1 applies with $p=q=16$ and $c=7$, since $\at(\cR_{16,b})=b$ for $b\ge7$; on the hexagonal grid it applies with $p=q=32$ and $c=10$ (Lemma~\ref{lem:hp-perfect}); on the king grid it applies with $p=q=66$ and $c=56$ (part~(a) of the proof of Lemma~\ref{lem:king-perfect}). On the Cairo tiling it applies as well: $\cC_{24,b}$ is perfect for every $b\ge9$, with either kind of corners (Lemma~\ref{lem:cairo-perfect}). On the triangular grid, part~2 shows that the boundary of the parallelograms $P(a,b)$ has a cost: a periodic partition of a strip of odd width $h$ into stacks of $8$ would give partitions of the cylinders $\mathrm{Cyl}(m,h)$, for all the large multiples $m$ of the period, that attain the volume bound, which is excluded by Proposition~\ref{prop:tri-cyl-height}(1). The tiling of the half-plane is thus necessary but not sufficient, and what matters is whether \emph{all} the wide strips are tiled.

The same pigeonhole argument applies to a graph that is periodic in one direction only, such as $C_3\square\mathbb Z$ or any strip or cylinder: if such a graph is partitioned into maximum stacks, it has a periodic partition into maximum stacks, and the existence of a partition is decidable, since the traces are the vertices of a finite graph in which one looks for a circuit.

\section{Integral versus fractional obstructions}

By Lemma~\ref{lem:weights}, every weighting of the vertices gives a lower bound, and the best one is the linear relaxation of the exact cover problem of Theorem~\ref{thm:reformulation}. A recurring phenomenon of this paper is that the true value is often out of reach of all weightings.
\begin{itemize}[leftmargin=*]
\item On the triangular grid, the relaxation exceeds $n(n+1)/8$ by about $1.81$ for $16\le n\le40$, whereas the true value exceeds it by at least $2.25$ for $n\ge12$ (Theorem~\ref{thm:tri-hand}) and at least $3.5$ for $n\ge30$ (Theorem~\ref{thm:tri-28}).
\item On the strip of width $5$, the relaxation gives slope $1/3$ per column, below the true slope $13/38$ \citep{hh5xn}.
\item On the strip of width $6$, no weighting proves the value for $n=10,15,18,23$ (Remark~\ref{rem:sq-frac6}).
\item On the king grid, the constant weighting (the volume bound) is optimal on all large boards. The small boards that do not attain it, such as $\cK_{10}$ and $\cK_{14}$, need the arguments below.
\end{itemize}
The successful lower bounds beyond weights are of three kinds. Potential certificates on transfer-matrix states ($6\times n$, $5\times n$) are still linear, but on states rather than cells, and encode integrality along a scan. Weights completed by inequalities on triples of cells, of which at most one stack can contain two, give the exact value of the triangular cylinders of heights $5$, $7$ and $9$ (Theorem~\ref{thm:tri-cyl579}) and settle a board of the Cairo tiling (Theorem~\ref{thm:cairo-large}). The profile lemma and the joint budget of several stacks (Lemmas~\ref{lem:profile} and~\ref{lem:joint}) use the positions of the roots: they prove $\at(\cK_{10})=3$, $\at(\cK_{11})=\at(\cK_{12})=4$, $\at(\cH_5)=3$, $\at(HP(8,8))=3$ and $\at(HP(9,9))=\at(HP(9,10))=4$; applied inside one stack, the joint budget gives in a few lines the largest stacks $8$, $16$ and $32$ of three of the lattices (Proposition~\ref{prop:hex32-short}). In the same spirit the deep tokens lemma proves $\at(\cR_{5,5})=3$. These arguments are global but elementary, and they are the main tool for exact values on boards of moderate size.

\chapter{Open questions}\label{sec:open}

We collect the questions raised in the text.

\paragraph{All lattices.}
\begin{enumerate}[leftmargin=*,widest=10]
\item On the five lattices, maximum stacks tile the half-plane: by $4\times4$ squares on the square grid, by strips parallel to the side on the triangular grid, by strips of width $8$ on the hexagonal grid (Remark~\ref{rem:hex-side}), by the perfect $8\times33$ rectangle on the king grid (Section~\ref{subsec:king-exact}), and by the perfect boards $\cC_{24,b}$ on the Cairo tiling (Lemma~\ref{lem:cairo-perfect}). Yet the boundary has a cost on the triangular grid and none on the four others. Proposition~\ref{prop:boundary} explains it in part: if the boundary costs nothing, then all the wide strips are tiled by maximum stacks, periodically along the strip, and this fails on the triangular grid. Conversely, if all the wide strips of a lattice are tiled by maximum stacks, does the boundary cost nothing?
\item In which periodic graphs does a maximum stack tile the graph? It does on the five lattices studied here, but not always. The cylinder $C_3\square\mathbb Z$ is vertex-transitive, its largest stack has $16$ tokens, but the tori $C_3\square C_n$ need at least $n/5$ stacks (Proposition~\ref{prop:torus-sq3}), which excludes a tiling by stacks of $16$ with a period along the cylinder. Another example: attach a leaf to the vertices of a sparse sublattice of the square grid. A stack of $17$ exists, since a vertex carrying a leaf can absorb $1,1,2,4,8$; a stack without leaf has at most $16$ tokens, so every maximum stack contains a leaf, and the leaves are too rare for such stacks to cover the graph. Is there a simple criterion?
\end{enumerate}

\paragraph{Triangular grid.}
\begin{enumerate}[leftmargin=*,widest=10,resume]
\item Determine $\at(\cT_n)$ for large $n$. It is $\lceil(n^2+n+28)/8\rceil$ or one more (Corollary~\ref{cor:tri-gap}), and it is one more for $n\equiv3,4\pmod8$ (Theorem~\ref{thm:tri-14}). In each of the six other classes modulo $8$, a single value of the total deficit is undecided (Question~\ref{q:tri-gap}).
\item Give proofs by hand of the finite computations behind Theorems~\ref{thm:tri-28} and~\ref{thm:tri-14}. They now concern only the tips when $n$ is large: the first eleven rows of a tip lose at least $4$ (Lemma~\ref{lem:tri-eleven}; by hand we know that the first five rows lose at least $3$, Lemma~\ref{lem:tri-five}), a tip of deficit $4$ starts a band of type $0$ or $2$ (Lemma~\ref{lem:tri-tip4}), and the scans of Section~\ref{subsec:tri-14}. The sides are treated by hand (Lemmas~\ref{lem:tri-types} and~\ref{lem:tri-joint}).
\item Determine $\at(\cT_n)$ for the smaller values of $n$ that remain open: $n=17$, $21$ to $24$ and $26$ to $29$ first (Table~\ref{tab:tri-summary}). In all these cases the two bounds differ by one stack.
\end{enumerate}

\pagebreak
\paragraph{Square grid.}
\begin{enumerate}[leftmargin=*,widest=10,resume]
\item Explain the slope $13/38$ of the strip of width $5$, which rests on a large certificate (Theorem~\ref{thm:sq-5n}); Remark~\ref{rem:sq-5n-hand} explains why the method used for the tori of width $3$ does not apply. Give also a proof by hand of $\at(\cR_{5,26})=10$ and $\at(\cR_{5,29})=11$, for which we have a short exhaustive enumeration (Proposition~\ref{prop:sq-defect}).
\item Give a proof of the completeness of the list of tiles of sizes $1$ to $16$ that does not rely on exhaustive enumeration.
\end{enumerate}

\paragraph{Hexagonal grid.}
\begin{enumerate}[leftmargin=*,widest=10,resume]
\item Theorems~\ref{thm:hp} and~\ref{thm:hp-narrow} settle the parallelograms with both sides at least $11$, the widths $6$, $7$, $8$ and, up to one board, the width $10$; for the width $5$, see Theorem~\ref{thm:hp5}. For $m=9$ the formula $\lceil mn/32\rceil$ fails for $n=9$, $10$ and $17$. Does it hold for every other $n\ge11$? The undecided cases are $n=24$, $31$, $32$, $38$, $39$ and $n\ge45$. Can $HP(10,22)$ be gathered into $7$ stacks? Give proofs by hand for the three exceptional boards $HP(8,11)$, $HP(9,17)$ and $HP(10,16)$, for which we have tables of weights.
\item Describe the constructible footprints of the hexagonal grid without a list. Up to isometry, there are $16\,974\,721$ of them~\cite{mitchell2026footprints}.
\end{enumerate}

\paragraph{Cairo tiling and other lattices of degree $5$.}
\begin{enumerate}[leftmargin=*,widest=10,resume]
\item Give proofs by hand of the lower bounds for the four exceptional boards with crossed corners, $10\times12$, $12\times12$, $12\times14$ and $12\times18$ (Theorem~\ref{thm:cairo-large}), for which we only have tables of weights, and a short proof, by hand or with a certificate, of the lower bound for the strip of width $7$ (Theorem~\ref{thm:cairo7}), which rests on a long computation.
\item Determine $\at$ on the boards and the tori of the two other Archimedean lattices of degree $5$, whose largest stack also has $24$ tokens (Theorem~\ref{thm:degree5}).
\end{enumerate}

\paragraph{King grid.}
\begin{enumerate}[leftmargin=*,widest=10,resume]
\item Determine $\at(\cK_n)$ for the $24$ values of $n$ left open by Theorem~\ref{thm:king-squares}, the first ones being $21$, $28$ and $29$ (Question~\ref{q:king-small}). More generally, find the least $s$ such that $\at(\cK_{a,b})=\lceil ab/66\rceil$ for all $a,b\ge s$; we know that $15\le s\le132$.
\end{enumerate}

\paragraph{Tori.}
\begin{enumerate}[leftmargin=*,widest=10,resume]
\item For which $m,n\ge7$ is $\at(KT(m,n))>\lceil mn/66\rceil$? There is no such torus with $m,n\ge132$ (Corollary~\ref{cor:king-tori-exact}). In width $7$, $KT(7,28)$ needs $4$ stacks instead of $3$. The first undecided case is $KT(14,14)$, in $3$ stacks (Proposition~\ref{prop:king-tori-small}).
\item Determine $\at(\mathrm{Cyl}(m,h))$ for the triangular cylinders of odd height $h\ge11$. The volume bound is never attained for large circumferences (Proposition~\ref{prop:tri-cyl-height}). The slope is $(h^2+3)/(4h)$ for $h=3$, $5$, $7$ and $9$ (Theorem~\ref{thm:tri-cyl579}), but it is smaller for $h=11$, where it lies between $59/21$ and $45/16$ (Proposition~\ref{prop:tri-cyl11}). What is it for $h=11$, and how does it behave when $h$ tends to infinity?
\end{enumerate}

\chapter*{Methods, data and acknowledgements}
\addcontentsline{toc}{chapter}{Methods, data and acknowledgements}

\paragraph{Tools.} The computations use six tools: constraint programming (CP-SAT, OR-Tools) for exact covers and for fusion trees with fixed roots, min-plus transfer matrices for strips, linear programming for weights and relaxations, backtracking searches for periodic tilings, simulated annealing on fusion forests for large partitions, and exhaustive searches on fusion trees with fixed roots and sizes, pruned by flows (a flow must be able to send the cells to the roots within the depths allowed by Lemma~\ref{lem:profile}). The searches of the last kind, which prove $\at(KT(7,28))=4$ and confirm the proofs by hand of $M_7=64$, $\at(\cK_{7,18})=3$, $\at(\cK_{11})=4$ and $\at(\cK_{12})=4$, were run with two programs written separately. The bounds of Sections~\ref{subsec:tri-28} and~\ref{subsec:tri-14} on the tips and the sides of $\cT_n$ come from exhaustive scans of the board, cell by cell, which keep all possible sets of covered cells and a bounded total deficit. The steps of Section~\ref{subsec:tri-14} were checked again with a SAT solver (Kissat). The sharpest weights of Chapters~\ref{sec:hex}, \ref{sec:cairo} and~\ref{sec:torus} were found by linear programming, with new constraints added until no stack violates the bound; the largest weight of a stack is computed exactly, from the list of the footprints or by a minimum cost flow. The guiding principle is that every computer result used in a proof is checked by a program independent of the one that found it: every construction is replayed move by move under the golden rule, every weight certificate is checked by listing the positions of the tiles, and every potential certificate by a single pass over the transitions.

\paragraph{Data.} Programs, certificates and solutions (optimal partitions of $\cT_n$ for $n\le16$, the partitions of Theorem~\ref{thm:tri-phases} for $n\le207$, the partitions of Proposition~\ref{prop:tri-mid} and the $24$ base partitions of Theorem~\ref{thm:tri-36}, the programs of Sections~\ref{subsec:tri-28} and~\ref{subsec:tri-14}, stackings of the square and king grids, the rectangles and the cuttings behind Theorems~\ref{thm:king-squares}, \ref{thm:king-exact} and~\ref{thm:king-exact-hand}, with the programs that assemble and replay them, the tiles of $66$ and $32$, the optimal partitions of $\cH_6,\dots,\cH_{12}$, the base partitions of Theorems~\ref{thm:hp} and~\ref{thm:hex-exact} with the programs that assemble and replay them, the tables of weights of $HP(8,11)$, $HP(9,17)$ and $HP(10,16)$ with the program that checks them, the two programs of Theorem~\ref{thm:hp5} and those of Proposition~\ref{prop:sq-defect}, the weights of $\cT_5$, $\cT_6$, $\cT_{12}$; the partitions, the programs and the tables of weights of the Cairo tiling, including the certificates for $\cC^{\times}_{10,12}$, $\cC^{\times}_{12,12}$, $\cC^{\times}_{12,14}$ and $\cC^{\times}_{12,18}$ (Chapter~\ref{sec:cairo}); the tilings, bases and certificates of the tori of Chapter~\ref{sec:torus}, including the maximum stack of $42$ tokens on $KT(5,11)$ and the tables of the bound $\Phi_r$; the partitions and the checks of weights of the triangular cylinders of odd height; the profiles of the stacks of $15$ and $16$ tokens on $C_3\times\mathbb Z$ and in the strip of width $5$) are distributed with this paper, as ancillary files of its arXiv deposit and as annex files of its HAL deposit (archive \texttt{stacking\_data.zip}, whose README describes the contents and formats).

\paragraph{Origin of the computations.} The list of tiles of the square grid was first obtained by a C++ program written by Dimitri Lajou within the Maths à Modeler project. In 2020, Sébastien Labbé pointed out to the author that the problem reduces to tiling, and suggested Dancing Links and the tiling and MILP tools of SageMath. The tiling of the $13\times13$ square is due to J.~Blasselle.

\section*{Declaration of generative AI and AI-assisted technologies in the manuscript preparation process}

This paper collects work carried out by the author over several years. The author chose the questions, directed the research throughout, and asked for statements valid for every $n$ and for proofs by hand wherever possible. During its preparation, the author used Claude (Anthropic) to merge and harmonize his earlier documents, to examine the arguments critically, and to write and run the programs behind the exhaustive searches, the certificates and the explicit constructions, starting in part from C++ programs supplied by the author; these results were checked by independent verification programs. For the results added in the third and fourth versions, the tool also assisted in exploring constructions and drafting candidate proofs. The author reviewed and edited the content as needed and takes full responsibility for the content of the article.

\paragraph{Acknowledgements.} The author thanks Mickael Da Ronch, co-author of~\cite{daho2026aa,daho2026b,daho2026c,daho2026tri}, Paul Dorbec and Claire Perrot (née Pennarun), who introduced him to the problem, Dimitri Lajou, Théo Pierron, Rohan Fossé, Paul Ouvrard, Alexandre Blanché, Tobias Castanet, Jason Schoeters, Antonin Lentz, Sébastien Labbé and J.~Blasselle, as well as all the people met through Maths à Modeler, in Aquitaine and throughout France.

I warmly thank Ethan Mitchell, whose counterexample to a conjecture of an earlier version, careful remarks (in particular on the proof of Lemma~\ref{lem:profile}) and independent work gave me fresh motivation to keep working on this subject.

\clearpage\phantomsection\addcontentsline{toc}{chapter}{\bibname}
\bibliographystyle{plainnat}
\bibliography{reference}

\appendix
\chapter{Rectangles with both sides at least 7}\label{app:sq}

The $136$ rectangles $a\times b$ with $7\le a\le b\le22$, sorted by the argument that proves them good (Lemma~\ref{lem:sq-rules}); each rule is applied to a square, a perfect rectangle, a base, or a rectangle of smaller area listed before. Rule $R_{16}$ is only needed for $b\ge23$. In the cuts, rectangles with a side $4$ are good by Proposition~\ref{prop:sq-124}.

\begin{small}
\textbf{Squares} (Theorem~\ref{thm:sq-nn}): $7^2$,\ $8^2$,\ $9^2$,\ $10^2$,\ $11^2$,\ $12^2$,\ $13^2$,\ $14^2$,\ $15^2$,\ $16^2$,\ $17^2$,\ $18^2$,\ $19^2$,\ $20^2$,\ $21^2$,\ $22^2$.

\textbf{Perfect tilings} (Lemma~\ref{lem:sq-perfect} and cuts into perfect pieces): $7\times16$,\ $8\times10$,\ $8\times12$,\ $8\times14$,\ $8\times16$,\ $8\times18$,\ $8\times20$,\ $8\times22$,\ $9\times16$,\ $10\times16$,\ $11\times16$,\ $12\times16$,\ $12\times20$,\ $13\times16$,\ $14\times16$,\ $15\times16$,\ $16\times17$,\ $16\times18$,\ $16\times19$,\ $16\times20$,\ $16\times21$,\ $16\times22$.

\textbf{Bases} (Figures~\ref{fig:sq-rect-bases} to~\ref{fig:sq-rect-bases-4}): $7\times8$,\ $7\times9$,\ $7\times10$,\ $7\times11$,\ $7\times12$,\ $7\times13$,\ $7\times14$,\ $7\times15$,\ $8\times9$,\ $9\times10$,\ $9\times11$,\ $9\times12$,\ $9\times13$,\ $10\times11$,\ $10\times12$,\ $10\times13$,\ $10\times14$,\ $11\times13$,\ $13\times17$.

\textbf{Rule $R_8$} (strip of width $8$): $8\times15$ $\leftarrow$ $8\times7$,\ $8\times17$ $\leftarrow$ $8\times9$,\ $8\times19$ $\leftarrow$ $8\times11$,\ $8\times21$ $\leftarrow$ $8\times13$,\ $10\times15$ $\leftarrow$ $10\times7$,\ $10\times17$ $\leftarrow$ $10\times9$,\ $10\times18$ $\leftarrow$ $10\times10$,\ $10\times19$ $\leftarrow$ $10\times11$,\ $10\times20$ $\leftarrow$ $10\times12$,\ $10\times21$ $\leftarrow$ $10\times13$,\ $10\times22$ $\leftarrow$ $10\times14$,\ $12\times15$ $\leftarrow$ $12\times7$,\ $12\times17$ $\leftarrow$ $12\times9$,\ $12\times18$ $\leftarrow$ $12\times10$,\ $12\times19$ $\leftarrow$ $12\times11$,\ $12\times21$ $\leftarrow$ $12\times13$,\ $12\times22$ $\leftarrow$ $12\times14$,\ $14\times15$ $\leftarrow$ $14\times7$,\ $14\times17$ $\leftarrow$ $14\times9$,\ $14\times18$ $\leftarrow$ $14\times10$,\ $14\times19$ $\leftarrow$ $14\times11$,\ $14\times20$ $\leftarrow$ $14\times12$,\ $14\times21$ $\leftarrow$ $14\times13$,\ $14\times22$ $\leftarrow$ $14\times14$,\ $18\times19$ $\leftarrow$ $18\times11$,\ $18\times20$ $\leftarrow$ $18\times12$,\ $18\times21$ $\leftarrow$ $18\times13$,\ $18\times22$ $\leftarrow$ $18\times14$,\ $20\times21$ $\leftarrow$ $20\times13$,\ $20\times22$ $\leftarrow$ $20\times14$,\ $15\times18$ $\leftarrow$ $7\times18$,\ $15\times20$ $\leftarrow$ $7\times20$,\ $15\times22$ $\leftarrow$ $7\times22$,\ $17\times18$ $\leftarrow$ $9\times18$,\ $17\times20$ $\leftarrow$ $9\times20$,\ $17\times22$ $\leftarrow$ $9\times22$,\ $19\times20$ $\leftarrow$ $11\times20$,\ $19\times22$ $\leftarrow$ $11\times22$,\ $21\times22$ $\leftarrow$ $13\times22$.

\textbf{Rule $R_{\mathrm{frame}}$} ($a$ and $b$ odd): $15\times17$ $\leftarrow$ $7\times9$,\ $15\times19$ $\leftarrow$ $7\times11$,\ $15\times21$ $\leftarrow$ $7\times13$,\ $17\times19$ $\leftarrow$ $9\times11$,\ $17\times21$ $\leftarrow$ $9\times13$,\ $19\times21$ $\leftarrow$ $11\times13$.

\textbf{Rule $R_{\mathrm{cut}}$}: $7\times17$ $=7\times8+7\times9$ ($4+4=8$),\ $7\times18$ $=7\times9+7\times9$ ($4+4=8$),\ $7\times19$ $=7\times8+7\times11$ ($4+5=9$),\ $7\times20$ $=7\times9+7\times11$ ($4+5=9$),\ $7\times21$ $=7\times8+7\times13$ ($4+6=10$),\ $7\times22$ $=7\times9+7\times13$ ($4+6=10$),\ $8\times11$ $=8\times4+8\times7$ ($2+4=6$),\ $8\times13$ $=8\times4+8\times9$ ($2+5=7$),\ $9\times14$ $=9\times7+9\times7$ ($4+4=8$),\ $9\times15$ $=9\times7+9\times8$ ($4+5=9$),\ $9\times17$ $=9\times7+9\times10$ ($4+6=10$),\ $9\times18$ $=9\times7+9\times11$ ($4+7=11$),\ $9\times19$ $=9\times7+9\times12$ ($4+7=11$),\ $9\times20$ $=9\times7+9\times13$ ($4+8=12$),\ $9\times21$ $=9\times7+9\times14$ ($4+8=12$),\ $9\times22$ $=9\times7+9\times15$ ($4+9=13$),\ $11\times14$ $=11\times7+11\times7$ ($5+5=10$),\ $11\times15$ $=11\times7+11\times8$ ($5+6=11$),\ $11\times17$ $=11\times7+11\times10$ ($5+7=12$),\ $11\times18$ $=11\times7+11\times11$ ($5+8=13$),\ $11\times19$ $=11\times7+11\times12$ ($5+9=14$),\ $11\times20$ $=11\times7+11\times13$ ($5+9=14$),\ $11\times21$ $=11\times7+11\times14$ ($5+10=15$),\ $11\times22$ $=11\times7+11\times15$ ($5+11=16$),\ $12\times13$ $=12\times4+12\times9$ ($3+7=10$),\ $12\times14$ $=12\times4+12\times10$ ($3+8=11$),\ $13\times14$ $=13\times7+13\times7$ ($6+6=12$),\ $13\times15$ $=13\times7+13\times8$ ($6+7=13$),\ $13\times18$ $=13\times7+13\times11$ ($6+9=15$),\ $13\times19$ $=13\times7+13\times12$ ($6+10=16$),\ $13\times20$ $=13\times7+13\times13$ ($6+11=17$),\ $13\times21$ $=13\times7+13\times14$ ($6+12=18$),\ $13\times22$ $=13\times11+13\times11$ ($9+9=18$),\ $11\times12$ $=4\times12+7\times12$ ($3+6=9$).

\end{small}

The list was produced and checked by a program (parity, sizes, numbers of tiles); each base rectangle was replayed move by move.

\chapter{Constructions on the king grid}\label{app:king}

This appendix gives the games used in Chapter~\ref{sec:king}. Figures~\ref{fig:king-one} and~\ref{fig:king-two} show the footprints; the following figures give the fusion trees. In a fusion tree, each cell carries the size of its stack when it moves, arrows show the moves, colours show the depth (root in red, thick border), and each cell absorbs the stacks it receives by increasing size. Every figure can be checked by hand, move by move; all of them were also replayed by a program.

\begin{figure}[H]
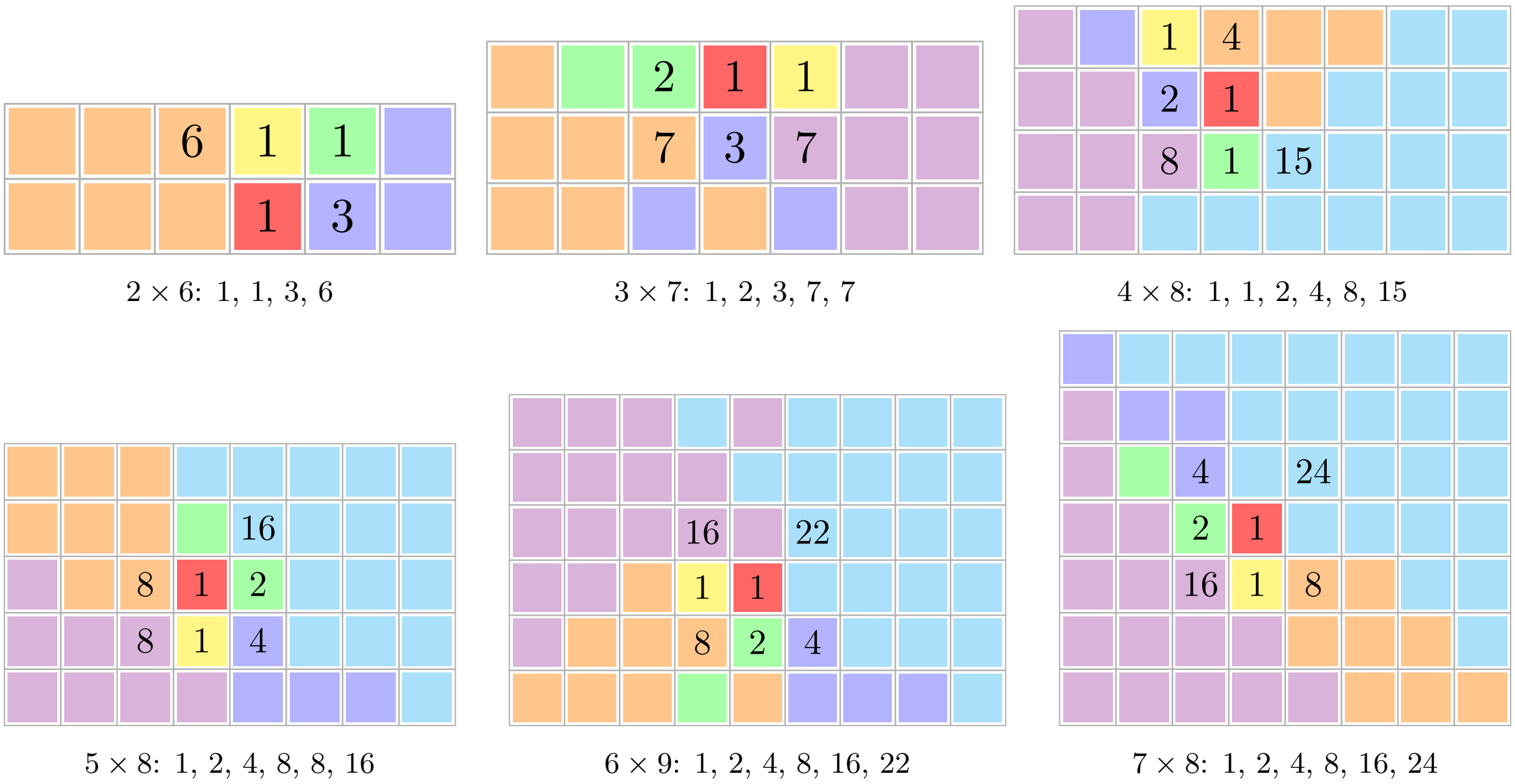

\centering
\begin{minipage}[b]{0.3\textwidth}\centering\resizebox{\textwidth}{!}{\kingrect{2}{6}{0.6}{1/0/orange!45/{}, 1/1/orange!45/{}, 1/2/orange!45/{6}, 1/3/yellow!60/{1}, 1/4/green!35/{1}, 1/5/blue!30/{}, 0/0/orange!45/{}, 0/1/orange!45/{}, 0/2/orange!45/{}, 0/3/red!60/{1}, 0/4/blue!30/{3}, 0/5/blue!30/{}}}\par\smallskip\footnotesize $2\times6$: 1, 1, 3, 6\end{minipage}\hfill
\begin{minipage}[b]{0.33\textwidth}\centering\resizebox{\textwidth}{!}{\kingrect{3}{7}{0.6}{2/0/orange!45/{}, 2/1/green!35/{}, 2/2/green!35/{2}, 2/3/red!60/{1}, 2/4/yellow!60/{1}, 2/5/violet!30/{}, 2/6/violet!30/{}, 1/0/orange!45/{}, 1/1/orange!45/{}, 1/2/orange!45/{7}, 1/3/blue!30/{3}, 1/4/violet!30/{7}, 1/5/violet!30/{}, 1/6/violet!30/{}, 0/0/orange!45/{}, 0/1/orange!45/{}, 0/2/blue!30/{}, 0/3/orange!45/{}, 0/4/blue!30/{}, 0/5/violet!30/{}, 0/6/violet!30/{}}}\par\smallskip\footnotesize $3\times7$: 1, 2, 3, 7, 7\end{minipage}\hfill
\begin{minipage}[b]{0.33\textwidth}\centering\resizebox{\textwidth}{!}{\kingrect{4}{8}{0.6}{3/0/violet!30/{}, 3/1/blue!30/{}, 3/2/yellow!60/{1}, 3/3/orange!45/{4}, 3/4/orange!45/{}, 3/5/orange!45/{}, 3/6/cyan!30/{}, 3/7/cyan!30/{}, 2/0/violet!30/{}, 2/1/violet!30/{}, 2/2/blue!30/{2}, 2/3/red!60/{1}, 2/4/orange!45/{}, 2/5/cyan!30/{}, 2/6/cyan!30/{}, 2/7/cyan!30/{}, 1/0/violet!30/{}, 1/1/violet!30/{}, 1/2/violet!30/{8}, 1/3/green!35/{1}, 1/4/cyan!30/{15}, 1/5/cyan!30/{}, 1/6/cyan!30/{}, 1/7/cyan!30/{}, 0/0/violet!30/{}, 0/1/violet!30/{}, 0/2/cyan!30/{}, 0/3/cyan!30/{}, 0/4/cyan!30/{}, 0/5/cyan!30/{}, 0/6/cyan!30/{}, 0/7/cyan!30/{}}}\par\smallskip\footnotesize $4\times8$: 1, 1, 2, 4, 8, 15\end{minipage}\par\medskip
\begin{minipage}[b]{0.3\textwidth}\centering\resizebox{\textwidth}{!}{\kingrect{5}{8}{0.6}{4/0/orange!45/{}, 4/1/orange!45/{}, 4/2/orange!45/{}, 4/3/cyan!30/{}, 4/4/cyan!30/{}, 4/5/cyan!30/{}, 4/6/cyan!30/{}, 4/7/cyan!30/{}, 3/0/orange!45/{}, 3/1/orange!45/{}, 3/2/orange!45/{}, 3/3/green!35/{}, 3/4/cyan!30/{16}, 3/5/cyan!30/{}, 3/6/cyan!30/{}, 3/7/cyan!30/{}, 2/0/violet!30/{}, 2/1/orange!45/{}, 2/2/orange!45/{8}, 2/3/red!60/{1}, 2/4/green!35/{2}, 2/5/cyan!30/{}, 2/6/cyan!30/{}, 2/7/cyan!30/{}, 1/0/violet!30/{}, 1/1/violet!30/{}, 1/2/violet!30/{8}, 1/3/yellow!60/{1}, 1/4/blue!30/{4}, 1/5/cyan!30/{}, 1/6/cyan!30/{}, 1/7/cyan!30/{}, 0/0/violet!30/{}, 0/1/violet!30/{}, 0/2/violet!30/{}, 0/3/violet!30/{}, 0/4/blue!30/{}, 0/5/blue!30/{}, 0/6/blue!30/{}, 0/7/cyan!30/{}}}\par\smallskip\footnotesize $5\times8$: 1, 2, 4, 8, 8, 16\end{minipage}\hfill
\begin{minipage}[b]{0.33\textwidth}\centering\resizebox{\textwidth}{!}{\kingrect{6}{9}{0.6}{5/0/violet!30/{}, 5/1/violet!30/{}, 5/2/violet!30/{}, 5/3/cyan!30/{}, 5/4/violet!30/{}, 5/5/cyan!30/{}, 5/6/cyan!30/{}, 5/7/cyan!30/{}, 5/8/cyan!30/{}, 4/0/violet!30/{}, 4/1/violet!30/{}, 4/2/violet!30/{}, 4/3/violet!30/{}, 4/4/cyan!30/{}, 4/5/cyan!30/{}, 4/6/cyan!30/{}, 4/7/cyan!30/{}, 4/8/cyan!30/{}, 3/0/violet!30/{}, 3/1/violet!30/{}, 3/2/violet!30/{}, 3/3/violet!30/{16}, 3/4/violet!30/{}, 3/5/cyan!30/{22}, 3/6/cyan!30/{}, 3/7/cyan!30/{}, 3/8/cyan!30/{}, 2/0/violet!30/{}, 2/1/violet!30/{}, 2/2/orange!45/{}, 2/3/yellow!60/{1}, 2/4/red!60/{1}, 2/5/cyan!30/{}, 2/6/cyan!30/{}, 2/7/cyan!30/{}, 2/8/cyan!30/{}, 1/0/violet!30/{}, 1/1/orange!45/{}, 1/2/orange!45/{}, 1/3/orange!45/{8}, 1/4/green!35/{2}, 1/5/blue!30/{4}, 1/6/cyan!30/{}, 1/7/cyan!30/{}, 1/8/cyan!30/{}, 0/0/orange!45/{}, 0/1/orange!45/{}, 0/2/orange!45/{}, 0/3/green!35/{}, 0/4/orange!45/{}, 0/5/blue!30/{}, 0/6/blue!30/{}, 0/7/blue!30/{}, 0/8/cyan!30/{}}}\par\smallskip\footnotesize $6\times9$: 1, 2, 4, 8, 16, 22\end{minipage}\hfill
\begin{minipage}[b]{0.3\textwidth}\centering\resizebox{\textwidth}{!}{\kingrect{7}{8}{0.6}{6/0/blue!30/{}, 6/1/cyan!30/{}, 6/2/cyan!30/{}, 6/3/cyan!30/{}, 6/4/cyan!30/{}, 6/5/cyan!30/{}, 6/6/cyan!30/{}, 6/7/cyan!30/{}, 5/0/violet!30/{}, 5/1/blue!30/{}, 5/2/blue!30/{}, 5/3/cyan!30/{}, 5/4/cyan!30/{}, 5/5/cyan!30/{}, 5/6/cyan!30/{}, 5/7/cyan!30/{}, 4/0/violet!30/{}, 4/1/green!35/{}, 4/2/blue!30/{4}, 4/3/cyan!30/{}, 4/4/cyan!30/{24}, 4/5/cyan!30/{}, 4/6/cyan!30/{}, 4/7/cyan!30/{}, 3/0/violet!30/{}, 3/1/violet!30/{}, 3/2/green!35/{2}, 3/3/red!60/{1}, 3/4/cyan!30/{}, 3/5/cyan!30/{}, 3/6/cyan!30/{}, 3/7/cyan!30/{}, 2/0/violet!30/{}, 2/1/violet!30/{}, 2/2/violet!30/{16}, 2/3/yellow!60/{1}, 2/4/orange!45/{8}, 2/5/orange!45/{}, 2/6/cyan!30/{}, 2/7/cyan!30/{}, 1/0/violet!30/{}, 1/1/violet!30/{}, 1/2/violet!30/{}, 1/3/violet!30/{}, 1/4/orange!45/{}, 1/5/orange!45/{}, 1/6/orange!45/{}, 1/7/cyan!30/{}, 0/0/violet!30/{}, 0/1/violet!30/{}, 0/2/violet!30/{}, 0/3/violet!30/{}, 0/4/violet!30/{}, 0/5/orange!45/{}, 0/6/orange!45/{}, 0/7/orange!45/{}}}\par\smallskip\footnotesize $7\times8$: 1, 2, 4, 8, 16, 24\end{minipage}
\caption{The maximal rectangles that can be gathered into one stack. Each colour is a zone first gathered into one stack, whose number gives its size and position; the target (red) then absorbs these stacks by increasing size, in the order indicated.}
\label{fig:king-one}
\end{figure}

\begin{figure}[H]
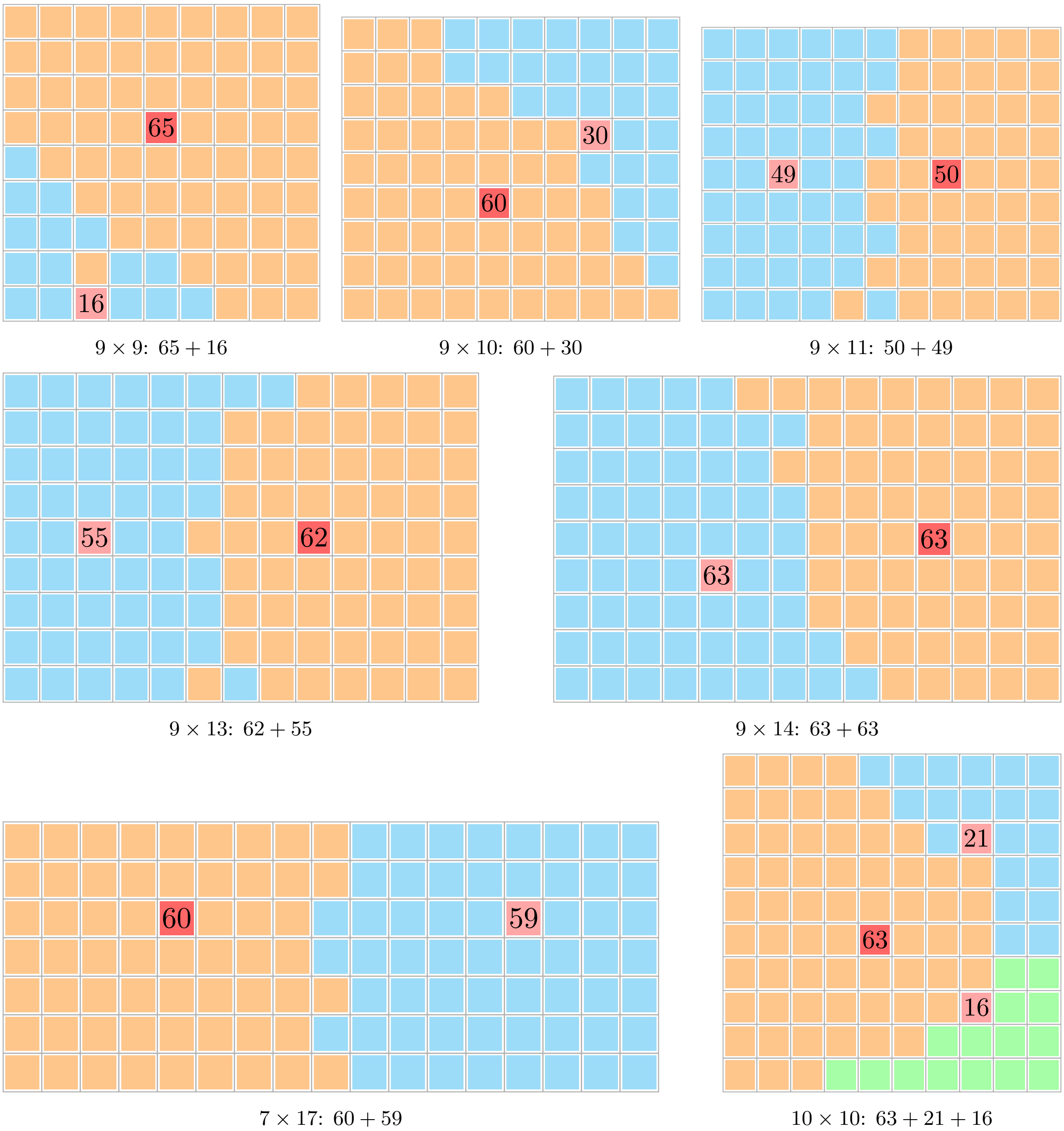

\centering
\begin{minipage}[b]{0.3\textwidth}\centering\resizebox{\textwidth}{!}{\kingrect{9}{9}{0.5}{8/0/orange!45/{}, 8/1/orange!45/{}, 8/2/orange!45/{}, 8/3/orange!45/{}, 8/4/orange!45/{}, 8/5/orange!45/{}, 8/6/orange!45/{}, 8/7/orange!45/{}, 8/8/orange!45/{}, 7/0/orange!45/{}, 7/1/orange!45/{}, 7/2/orange!45/{}, 7/3/orange!45/{}, 7/4/orange!45/{}, 7/5/orange!45/{}, 7/6/orange!45/{}, 7/7/orange!45/{}, 7/8/orange!45/{}, 6/0/orange!45/{}, 6/1/orange!45/{}, 6/2/orange!45/{}, 6/3/orange!45/{}, 6/4/orange!45/{}, 6/5/orange!45/{}, 6/6/orange!45/{}, 6/7/orange!45/{}, 6/8/orange!45/{}, 5/0/orange!45/{}, 5/1/orange!45/{}, 5/2/orange!45/{}, 5/3/orange!45/{}, 5/4/red!60/{65}, 5/5/orange!45/{}, 5/6/orange!45/{}, 5/7/orange!45/{}, 5/8/orange!45/{}, 4/0/cyan!35/{}, 4/1/orange!45/{}, 4/2/orange!45/{}, 4/3/orange!45/{}, 4/4/orange!45/{}, 4/5/orange!45/{}, 4/6/orange!45/{}, 4/7/orange!45/{}, 4/8/orange!45/{}, 3/0/cyan!35/{}, 3/1/cyan!35/{}, 3/2/orange!45/{}, 3/3/orange!45/{}, 3/4/orange!45/{}, 3/5/orange!45/{}, 3/6/orange!45/{}, 3/7/orange!45/{}, 3/8/orange!45/{}, 2/0/cyan!35/{}, 2/1/cyan!35/{}, 2/2/cyan!35/{}, 2/3/orange!45/{}, 2/4/orange!45/{}, 2/5/orange!45/{}, 2/6/orange!45/{}, 2/7/orange!45/{}, 2/8/orange!45/{}, 1/0/cyan!35/{}, 1/1/cyan!35/{}, 1/2/orange!45/{}, 1/3/cyan!35/{}, 1/4/cyan!35/{}, 1/5/orange!45/{}, 1/6/orange!45/{}, 1/7/orange!45/{}, 1/8/orange!45/{}, 0/0/cyan!35/{}, 0/1/cyan!35/{}, 0/2/red!35/{16}, 0/3/cyan!35/{}, 0/4/cyan!35/{}, 0/5/cyan!35/{}, 0/6/orange!45/{}, 0/7/orange!45/{}, 0/8/orange!45/{}}}\par\smallskip\footnotesize $9\times9$: $65+16$\end{minipage}\hfill
\begin{minipage}[b]{0.32\textwidth}\centering\resizebox{\textwidth}{!}{\kingrect{9}{10}{0.5}{8/0/orange!45/{}, 8/1/orange!45/{}, 8/2/orange!45/{}, 8/3/cyan!35/{}, 8/4/cyan!35/{}, 8/5/cyan!35/{}, 8/6/cyan!35/{}, 8/7/cyan!35/{}, 8/8/cyan!35/{}, 8/9/cyan!35/{}, 7/0/orange!45/{}, 7/1/orange!45/{}, 7/2/orange!45/{}, 7/3/cyan!35/{}, 7/4/cyan!35/{}, 7/5/cyan!35/{}, 7/6/cyan!35/{}, 7/7/cyan!35/{}, 7/8/cyan!35/{}, 7/9/cyan!35/{}, 6/0/orange!45/{}, 6/1/orange!45/{}, 6/2/orange!45/{}, 6/3/orange!45/{}, 6/4/orange!45/{}, 6/5/cyan!35/{}, 6/6/cyan!35/{}, 6/7/cyan!35/{}, 6/8/cyan!35/{}, 6/9/cyan!35/{}, 5/0/orange!45/{}, 5/1/orange!45/{}, 5/2/orange!45/{}, 5/3/orange!45/{}, 5/4/orange!45/{}, 5/5/orange!45/{}, 5/6/orange!45/{}, 5/7/red!35/{30}, 5/8/cyan!35/{}, 5/9/cyan!35/{}, 4/0/orange!45/{}, 4/1/orange!45/{}, 4/2/orange!45/{}, 4/3/orange!45/{}, 4/4/orange!45/{}, 4/5/orange!45/{}, 4/6/orange!45/{}, 4/7/cyan!35/{}, 4/8/cyan!35/{}, 4/9/cyan!35/{}, 3/0/orange!45/{}, 3/1/orange!45/{}, 3/2/orange!45/{}, 3/3/orange!45/{}, 3/4/red!60/{60}, 3/5/orange!45/{}, 3/6/orange!45/{}, 3/7/orange!45/{}, 3/8/cyan!35/{}, 3/9/cyan!35/{}, 2/0/orange!45/{}, 2/1/orange!45/{}, 2/2/orange!45/{}, 2/3/orange!45/{}, 2/4/orange!45/{}, 2/5/orange!45/{}, 2/6/orange!45/{}, 2/7/orange!45/{}, 2/8/cyan!35/{}, 2/9/cyan!35/{}, 1/0/orange!45/{}, 1/1/orange!45/{}, 1/2/orange!45/{}, 1/3/orange!45/{}, 1/4/orange!45/{}, 1/5/orange!45/{}, 1/6/orange!45/{}, 1/7/orange!45/{}, 1/8/orange!45/{}, 1/9/cyan!35/{}, 0/0/orange!45/{}, 0/1/orange!45/{}, 0/2/orange!45/{}, 0/3/orange!45/{}, 0/4/orange!45/{}, 0/5/orange!45/{}, 0/6/orange!45/{}, 0/7/orange!45/{}, 0/8/orange!45/{}, 0/9/orange!45/{}}}\par\smallskip\footnotesize $9\times10$: $60+30$\end{minipage}\hfill
\begin{minipage}[b]{0.34\textwidth}\centering\resizebox{\textwidth}{!}{\kingrect{9}{11}{0.5}{8/0/cyan!35/{}, 8/1/cyan!35/{}, 8/2/cyan!35/{}, 8/3/cyan!35/{}, 8/4/cyan!35/{}, 8/5/cyan!35/{}, 8/6/orange!45/{}, 8/7/orange!45/{}, 8/8/orange!45/{}, 8/9/orange!45/{}, 8/10/orange!45/{}, 7/0/cyan!35/{}, 7/1/cyan!35/{}, 7/2/cyan!35/{}, 7/3/cyan!35/{}, 7/4/cyan!35/{}, 7/5/cyan!35/{}, 7/6/orange!45/{}, 7/7/orange!45/{}, 7/8/orange!45/{}, 7/9/orange!45/{}, 7/10/orange!45/{}, 6/0/cyan!35/{}, 6/1/cyan!35/{}, 6/2/cyan!35/{}, 6/3/cyan!35/{}, 6/4/cyan!35/{}, 6/5/orange!45/{}, 6/6/orange!45/{}, 6/7/orange!45/{}, 6/8/orange!45/{}, 6/9/orange!45/{}, 6/10/orange!45/{}, 5/0/cyan!35/{}, 5/1/cyan!35/{}, 5/2/cyan!35/{}, 5/3/cyan!35/{}, 5/4/cyan!35/{}, 5/5/cyan!35/{}, 5/6/orange!45/{}, 5/7/orange!45/{}, 5/8/orange!45/{}, 5/9/orange!45/{}, 5/10/orange!45/{}, 4/0/cyan!35/{}, 4/1/cyan!35/{}, 4/2/red!35/{49}, 4/3/cyan!35/{}, 4/4/cyan!35/{}, 4/5/orange!45/{}, 4/6/orange!45/{}, 4/7/red!60/{50}, 4/8/orange!45/{}, 4/9/orange!45/{}, 4/10/orange!45/{}, 3/0/cyan!35/{}, 3/1/cyan!35/{}, 3/2/cyan!35/{}, 3/3/cyan!35/{}, 3/4/cyan!35/{}, 3/5/orange!45/{}, 3/6/orange!45/{}, 3/7/orange!45/{}, 3/8/orange!45/{}, 3/9/orange!45/{}, 3/10/orange!45/{}, 2/0/cyan!35/{}, 2/1/cyan!35/{}, 2/2/cyan!35/{}, 2/3/cyan!35/{}, 2/4/cyan!35/{}, 2/5/cyan!35/{}, 2/6/orange!45/{}, 2/7/orange!45/{}, 2/8/orange!45/{}, 2/9/orange!45/{}, 2/10/orange!45/{}, 1/0/cyan!35/{}, 1/1/cyan!35/{}, 1/2/cyan!35/{}, 1/3/cyan!35/{}, 1/4/cyan!35/{}, 1/5/orange!45/{}, 1/6/orange!45/{}, 1/7/orange!45/{}, 1/8/orange!45/{}, 1/9/orange!45/{}, 1/10/orange!45/{}, 0/0/cyan!35/{}, 0/1/cyan!35/{}, 0/2/cyan!35/{}, 0/3/cyan!35/{}, 0/4/orange!45/{}, 0/5/cyan!35/{}, 0/6/orange!45/{}, 0/7/orange!45/{}, 0/8/orange!45/{}, 0/9/orange!45/{}, 0/10/orange!45/{}}}\par\smallskip\footnotesize $9\times11$: $50+49$\end{minipage}\par\medskip
\begin{minipage}[b]{0.45\textwidth}\centering\resizebox{\textwidth}{!}{\kingrect{9}{13}{0.5}{8/0/cyan!35/{}, 8/1/cyan!35/{}, 8/2/cyan!35/{}, 8/3/cyan!35/{}, 8/4/cyan!35/{}, 8/5/cyan!35/{}, 8/6/cyan!35/{}, 8/7/cyan!35/{}, 8/8/orange!45/{}, 8/9/orange!45/{}, 8/10/orange!45/{}, 8/11/orange!45/{}, 8/12/orange!45/{}, 7/0/cyan!35/{}, 7/1/cyan!35/{}, 7/2/cyan!35/{}, 7/3/cyan!35/{}, 7/4/cyan!35/{}, 7/5/cyan!35/{}, 7/6/orange!45/{}, 7/7/orange!45/{}, 7/8/orange!45/{}, 7/9/orange!45/{}, 7/10/orange!45/{}, 7/11/orange!45/{}, 7/12/orange!45/{}, 6/0/cyan!35/{}, 6/1/cyan!35/{}, 6/2/cyan!35/{}, 6/3/cyan!35/{}, 6/4/cyan!35/{}, 6/5/cyan!35/{}, 6/6/orange!45/{}, 6/7/orange!45/{}, 6/8/orange!45/{}, 6/9/orange!45/{}, 6/10/orange!45/{}, 6/11/orange!45/{}, 6/12/orange!45/{}, 5/0/cyan!35/{}, 5/1/cyan!35/{}, 5/2/cyan!35/{}, 5/3/cyan!35/{}, 5/4/cyan!35/{}, 5/5/cyan!35/{}, 5/6/orange!45/{}, 5/7/orange!45/{}, 5/8/orange!45/{}, 5/9/orange!45/{}, 5/10/orange!45/{}, 5/11/orange!45/{}, 5/12/orange!45/{}, 4/0/cyan!35/{}, 4/1/cyan!35/{}, 4/2/red!35/{55}, 4/3/cyan!35/{}, 4/4/cyan!35/{}, 4/5/orange!45/{}, 4/6/orange!45/{}, 4/7/orange!45/{}, 4/8/red!60/{62}, 4/9/orange!45/{}, 4/10/orange!45/{}, 4/11/orange!45/{}, 4/12/orange!45/{}, 3/0/cyan!35/{}, 3/1/cyan!35/{}, 3/2/cyan!35/{}, 3/3/cyan!35/{}, 3/4/cyan!35/{}, 3/5/cyan!35/{}, 3/6/orange!45/{}, 3/7/orange!45/{}, 3/8/orange!45/{}, 3/9/orange!45/{}, 3/10/orange!45/{}, 3/11/orange!45/{}, 3/12/orange!45/{}, 2/0/cyan!35/{}, 2/1/cyan!35/{}, 2/2/cyan!35/{}, 2/3/cyan!35/{}, 2/4/cyan!35/{}, 2/5/cyan!35/{}, 2/6/orange!45/{}, 2/7/orange!45/{}, 2/8/orange!45/{}, 2/9/orange!45/{}, 2/10/orange!45/{}, 2/11/orange!45/{}, 2/12/orange!45/{}, 1/0/cyan!35/{}, 1/1/cyan!35/{}, 1/2/cyan!35/{}, 1/3/cyan!35/{}, 1/4/cyan!35/{}, 1/5/cyan!35/{}, 1/6/orange!45/{}, 1/7/orange!45/{}, 1/8/orange!45/{}, 1/9/orange!45/{}, 1/10/orange!45/{}, 1/11/orange!45/{}, 1/12/orange!45/{}, 0/0/cyan!35/{}, 0/1/cyan!35/{}, 0/2/cyan!35/{}, 0/3/cyan!35/{}, 0/4/cyan!35/{}, 0/5/orange!45/{}, 0/6/cyan!35/{}, 0/7/orange!45/{}, 0/8/orange!45/{}, 0/9/orange!45/{}, 0/10/orange!45/{}, 0/11/orange!45/{}, 0/12/orange!45/{}}}\par\smallskip\footnotesize $9\times13$: $62+55$\end{minipage}\hfill
\begin{minipage}[b]{0.48\textwidth}\centering\resizebox{\textwidth}{!}{\kingrect{9}{14}{0.5}{8/0/cyan!35/{}, 8/1/cyan!35/{}, 8/2/cyan!35/{}, 8/3/cyan!35/{}, 8/4/cyan!35/{}, 8/5/orange!45/{}, 8/6/orange!45/{}, 8/7/orange!45/{}, 8/8/orange!45/{}, 8/9/orange!45/{}, 8/10/orange!45/{}, 8/11/orange!45/{}, 8/12/orange!45/{}, 8/13/orange!45/{}, 7/0/cyan!35/{}, 7/1/cyan!35/{}, 7/2/cyan!35/{}, 7/3/cyan!35/{}, 7/4/cyan!35/{}, 7/5/cyan!35/{}, 7/6/cyan!35/{}, 7/7/orange!45/{}, 7/8/orange!45/{}, 7/9/orange!45/{}, 7/10/orange!45/{}, 7/11/orange!45/{}, 7/12/orange!45/{}, 7/13/orange!45/{}, 6/0/cyan!35/{}, 6/1/cyan!35/{}, 6/2/cyan!35/{}, 6/3/cyan!35/{}, 6/4/cyan!35/{}, 6/5/cyan!35/{}, 6/6/orange!45/{}, 6/7/orange!45/{}, 6/8/orange!45/{}, 6/9/orange!45/{}, 6/10/orange!45/{}, 6/11/orange!45/{}, 6/12/orange!45/{}, 6/13/orange!45/{}, 5/0/cyan!35/{}, 5/1/cyan!35/{}, 5/2/cyan!35/{}, 5/3/cyan!35/{}, 5/4/cyan!35/{}, 5/5/cyan!35/{}, 5/6/cyan!35/{}, 5/7/orange!45/{}, 5/8/orange!45/{}, 5/9/orange!45/{}, 5/10/orange!45/{}, 5/11/orange!45/{}, 5/12/orange!45/{}, 5/13/orange!45/{}, 4/0/cyan!35/{}, 4/1/cyan!35/{}, 4/2/cyan!35/{}, 4/3/cyan!35/{}, 4/4/cyan!35/{}, 4/5/cyan!35/{}, 4/6/cyan!35/{}, 4/7/orange!45/{}, 4/8/orange!45/{}, 4/9/orange!45/{}, 4/10/red!60/{63}, 4/11/orange!45/{}, 4/12/orange!45/{}, 4/13/orange!45/{}, 3/0/cyan!35/{}, 3/1/cyan!35/{}, 3/2/cyan!35/{}, 3/3/cyan!35/{}, 3/4/red!35/{63}, 3/5/cyan!35/{}, 3/6/cyan!35/{}, 3/7/orange!45/{}, 3/8/orange!45/{}, 3/9/orange!45/{}, 3/10/orange!45/{}, 3/11/orange!45/{}, 3/12/orange!45/{}, 3/13/orange!45/{}, 2/0/cyan!35/{}, 2/1/cyan!35/{}, 2/2/cyan!35/{}, 2/3/cyan!35/{}, 2/4/cyan!35/{}, 2/5/cyan!35/{}, 2/6/cyan!35/{}, 2/7/orange!45/{}, 2/8/orange!45/{}, 2/9/orange!45/{}, 2/10/orange!45/{}, 2/11/orange!45/{}, 2/12/orange!45/{}, 2/13/orange!45/{}, 1/0/cyan!35/{}, 1/1/cyan!35/{}, 1/2/cyan!35/{}, 1/3/cyan!35/{}, 1/4/cyan!35/{}, 1/5/cyan!35/{}, 1/6/cyan!35/{}, 1/7/cyan!35/{}, 1/8/orange!45/{}, 1/9/orange!45/{}, 1/10/orange!45/{}, 1/11/orange!45/{}, 1/12/orange!45/{}, 1/13/orange!45/{}, 0/0/cyan!35/{}, 0/1/cyan!35/{}, 0/2/cyan!35/{}, 0/3/cyan!35/{}, 0/4/cyan!35/{}, 0/5/cyan!35/{}, 0/6/cyan!35/{}, 0/7/cyan!35/{}, 0/8/cyan!35/{}, 0/9/orange!45/{}, 0/10/orange!45/{}, 0/11/orange!45/{}, 0/12/orange!45/{}, 0/13/orange!45/{}}}\par\smallskip\footnotesize $9\times14$: $63+63$\end{minipage}\par\medskip
\begin{minipage}[b]{0.62\textwidth}\centering\resizebox{\textwidth}{!}{\kingrect{7}{17}{0.5}{6/0/orange!45/{}, 6/1/orange!45/{}, 6/2/orange!45/{}, 6/3/orange!45/{}, 6/4/orange!45/{}, 6/5/orange!45/{}, 6/6/orange!45/{}, 6/7/orange!45/{}, 6/8/orange!45/{}, 6/9/cyan!35/{}, 6/10/cyan!35/{}, 6/11/cyan!35/{}, 6/12/cyan!35/{}, 6/13/cyan!35/{}, 6/14/cyan!35/{}, 6/15/cyan!35/{}, 6/16/cyan!35/{}, 5/0/orange!45/{}, 5/1/orange!45/{}, 5/2/orange!45/{}, 5/3/orange!45/{}, 5/4/orange!45/{}, 5/5/orange!45/{}, 5/6/orange!45/{}, 5/7/orange!45/{}, 5/8/orange!45/{}, 5/9/cyan!35/{}, 5/10/cyan!35/{}, 5/11/cyan!35/{}, 5/12/cyan!35/{}, 5/13/cyan!35/{}, 5/14/cyan!35/{}, 5/15/cyan!35/{}, 5/16/cyan!35/{}, 4/0/orange!45/{}, 4/1/orange!45/{}, 4/2/orange!45/{}, 4/3/orange!45/{}, 4/4/red!60/{60}, 4/5/orange!45/{}, 4/6/orange!45/{}, 4/7/orange!45/{}, 4/8/cyan!35/{}, 4/9/cyan!35/{}, 4/10/cyan!35/{}, 4/11/cyan!35/{}, 4/12/cyan!35/{}, 4/13/red!35/{59}, 4/14/cyan!35/{}, 4/15/cyan!35/{}, 4/16/cyan!35/{}, 3/0/orange!45/{}, 3/1/orange!45/{}, 3/2/orange!45/{}, 3/3/orange!45/{}, 3/4/orange!45/{}, 3/5/orange!45/{}, 3/6/orange!45/{}, 3/7/orange!45/{}, 3/8/cyan!35/{}, 3/9/cyan!35/{}, 3/10/cyan!35/{}, 3/11/cyan!35/{}, 3/12/cyan!35/{}, 3/13/cyan!35/{}, 3/14/cyan!35/{}, 3/15/cyan!35/{}, 3/16/cyan!35/{}, 2/0/orange!45/{}, 2/1/orange!45/{}, 2/2/orange!45/{}, 2/3/orange!45/{}, 2/4/orange!45/{}, 2/5/orange!45/{}, 2/6/orange!45/{}, 2/7/orange!45/{}, 2/8/orange!45/{}, 2/9/cyan!35/{}, 2/10/cyan!35/{}, 2/11/cyan!35/{}, 2/12/cyan!35/{}, 2/13/cyan!35/{}, 2/14/cyan!35/{}, 2/15/cyan!35/{}, 2/16/cyan!35/{}, 1/0/orange!45/{}, 1/1/orange!45/{}, 1/2/orange!45/{}, 1/3/orange!45/{}, 1/4/orange!45/{}, 1/5/orange!45/{}, 1/6/orange!45/{}, 1/7/orange!45/{}, 1/8/cyan!35/{}, 1/9/cyan!35/{}, 1/10/cyan!35/{}, 1/11/cyan!35/{}, 1/12/cyan!35/{}, 1/13/cyan!35/{}, 1/14/cyan!35/{}, 1/15/cyan!35/{}, 1/16/cyan!35/{}, 0/0/orange!45/{}, 0/1/orange!45/{}, 0/2/orange!45/{}, 0/3/orange!45/{}, 0/4/orange!45/{}, 0/5/orange!45/{}, 0/6/orange!45/{}, 0/7/orange!45/{}, 0/8/orange!45/{}, 0/9/cyan!35/{}, 0/10/cyan!35/{}, 0/11/cyan!35/{}, 0/12/cyan!35/{}, 0/13/cyan!35/{}, 0/14/cyan!35/{}, 0/15/cyan!35/{}, 0/16/cyan!35/{}}}\par\smallskip\footnotesize $7\times17$: $60+59$\end{minipage}\hfill
\begin{minipage}[b]{0.32\textwidth}\centering\resizebox{\textwidth}{!}{\kingrect{10}{10}{0.5}{9/0/orange!45/{}, 9/1/orange!45/{}, 9/2/orange!45/{}, 9/3/orange!45/{}, 9/4/cyan!35/{}, 9/5/cyan!35/{}, 9/6/cyan!35/{}, 9/7/cyan!35/{}, 9/8/cyan!35/{}, 9/9/cyan!35/{}, 8/0/orange!45/{}, 8/1/orange!45/{}, 8/2/orange!45/{}, 8/3/orange!45/{}, 8/4/orange!45/{}, 8/5/cyan!35/{}, 8/6/cyan!35/{}, 8/7/cyan!35/{}, 8/8/cyan!35/{}, 8/9/cyan!35/{}, 7/0/orange!45/{}, 7/1/orange!45/{}, 7/2/orange!45/{}, 7/3/orange!45/{}, 7/4/orange!45/{}, 7/5/orange!45/{}, 7/6/cyan!35/{}, 7/7/red!35/{21}, 7/8/cyan!35/{}, 7/9/cyan!35/{}, 6/0/orange!45/{}, 6/1/orange!45/{}, 6/2/orange!45/{}, 6/3/orange!45/{}, 6/4/orange!45/{}, 6/5/orange!45/{}, 6/6/orange!45/{}, 6/7/orange!45/{}, 6/8/cyan!35/{}, 6/9/cyan!35/{}, 5/0/orange!45/{}, 5/1/orange!45/{}, 5/2/orange!45/{}, 5/3/orange!45/{}, 5/4/orange!45/{}, 5/5/orange!45/{}, 5/6/orange!45/{}, 5/7/orange!45/{}, 5/8/cyan!35/{}, 5/9/cyan!35/{}, 4/0/orange!45/{}, 4/1/orange!45/{}, 4/2/orange!45/{}, 4/3/orange!45/{}, 4/4/red!60/{63}, 4/5/orange!45/{}, 4/6/orange!45/{}, 4/7/orange!45/{}, 4/8/cyan!35/{}, 4/9/cyan!35/{}, 3/0/orange!45/{}, 3/1/orange!45/{}, 3/2/orange!45/{}, 3/3/orange!45/{}, 3/4/orange!45/{}, 3/5/orange!45/{}, 3/6/orange!45/{}, 3/7/orange!45/{}, 3/8/green!35/{}, 3/9/green!35/{}, 2/0/orange!45/{}, 2/1/orange!45/{}, 2/2/orange!45/{}, 2/3/orange!45/{}, 2/4/orange!45/{}, 2/5/orange!45/{}, 2/6/orange!45/{}, 2/7/red!35/{16}, 2/8/green!35/{}, 2/9/green!35/{}, 1/0/orange!45/{}, 1/1/orange!45/{}, 1/2/orange!45/{}, 1/3/orange!45/{}, 1/4/orange!45/{}, 1/5/orange!45/{}, 1/6/green!35/{}, 1/7/green!35/{}, 1/8/green!35/{}, 1/9/green!35/{}, 0/0/orange!45/{}, 0/1/orange!45/{}, 0/2/orange!45/{}, 0/3/green!35/{}, 0/4/green!35/{}, 0/5/green!35/{}, 0/6/green!35/{}, 0/7/green!35/{}, 0/8/green!35/{}, 0/9/green!35/{}}}\par\smallskip\footnotesize $10\times10$: $63+21+16$\end{minipage}
\caption{The rectangles of Table~\ref{tab:king-two} gathered into two stacks, and $\cK_{10}$ gathered into three stacks. Each colour is the set of cells whose tokens end on the same stack; the number gives the size and position of the stack.}
\label{fig:king-two}
\end{figure}

\begin{figure}[H]
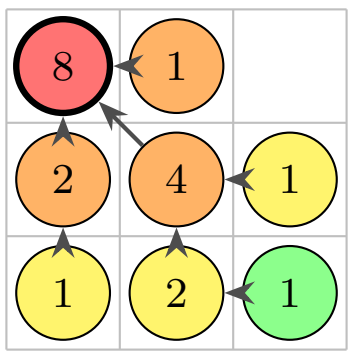

\centering

\caption{A stack of $8$ tokens in a corner.}
\label{fig:king-tree-coin_8}
\end{figure}

\begin{figure}[H]
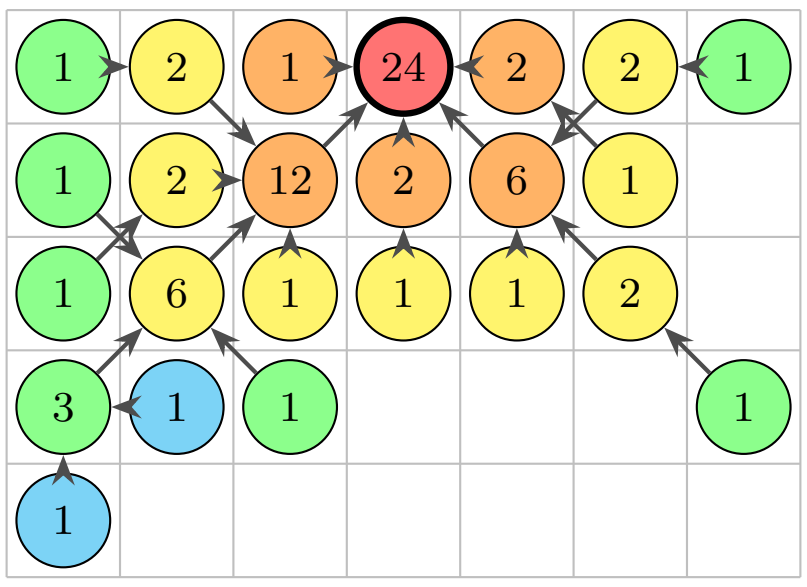

\centering
%
\caption{A stack of $24$ tokens, root on the first row.}
\label{fig:king-tree-bord_24}
\end{figure}

\begin{figure}[H]
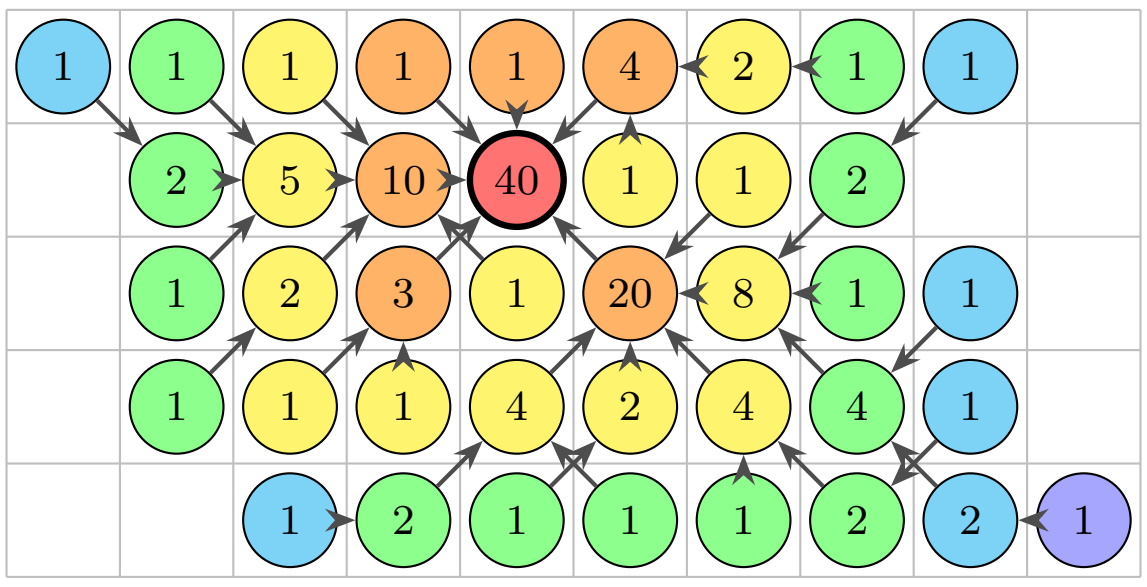

\centering
%
\caption{A stack of $40$ tokens, root on the second row.}
\label{fig:king-tree-bord_40}
\end{figure}

\begin{figure}[H]
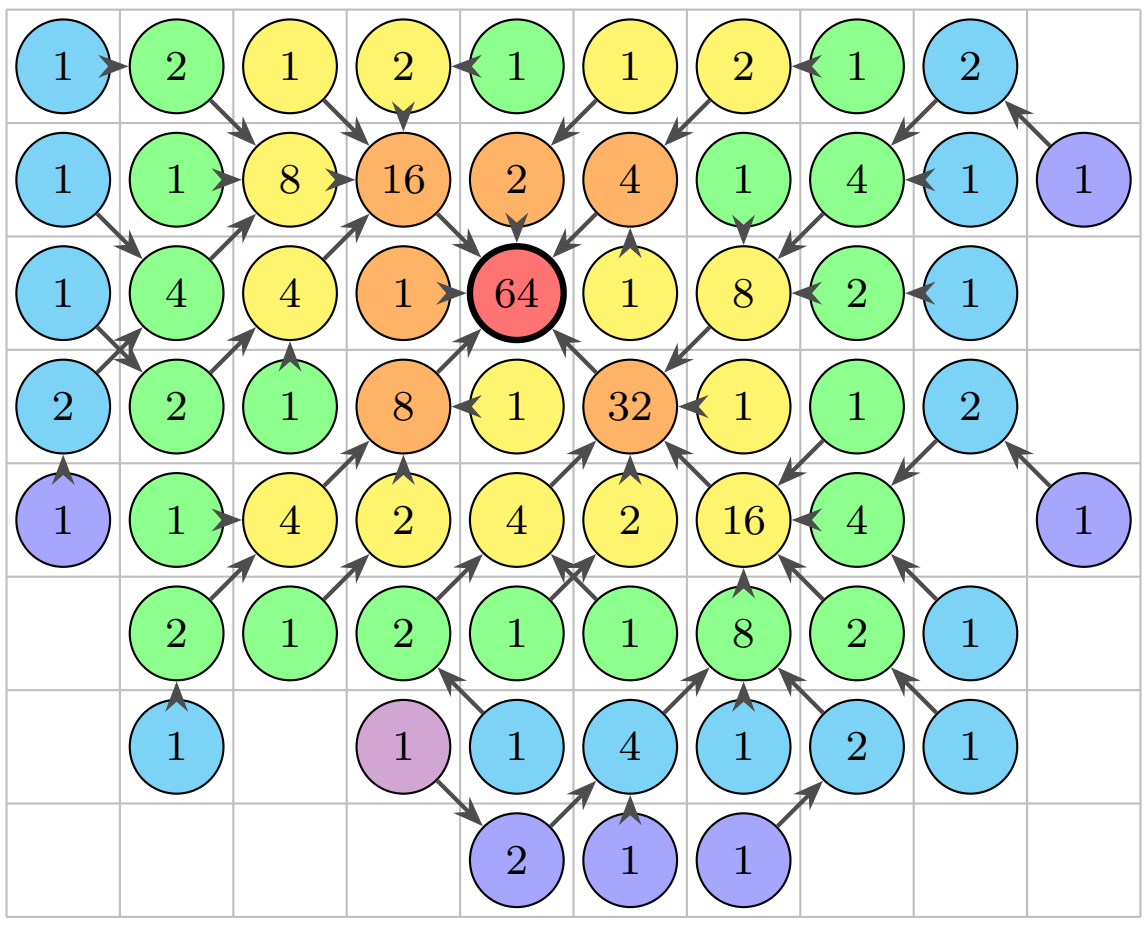

\centering
%
\caption{A stack of $64$ tokens, root on the third row.}
\label{fig:king-tree-bord_64}
\end{figure}

\begin{figure}[H]
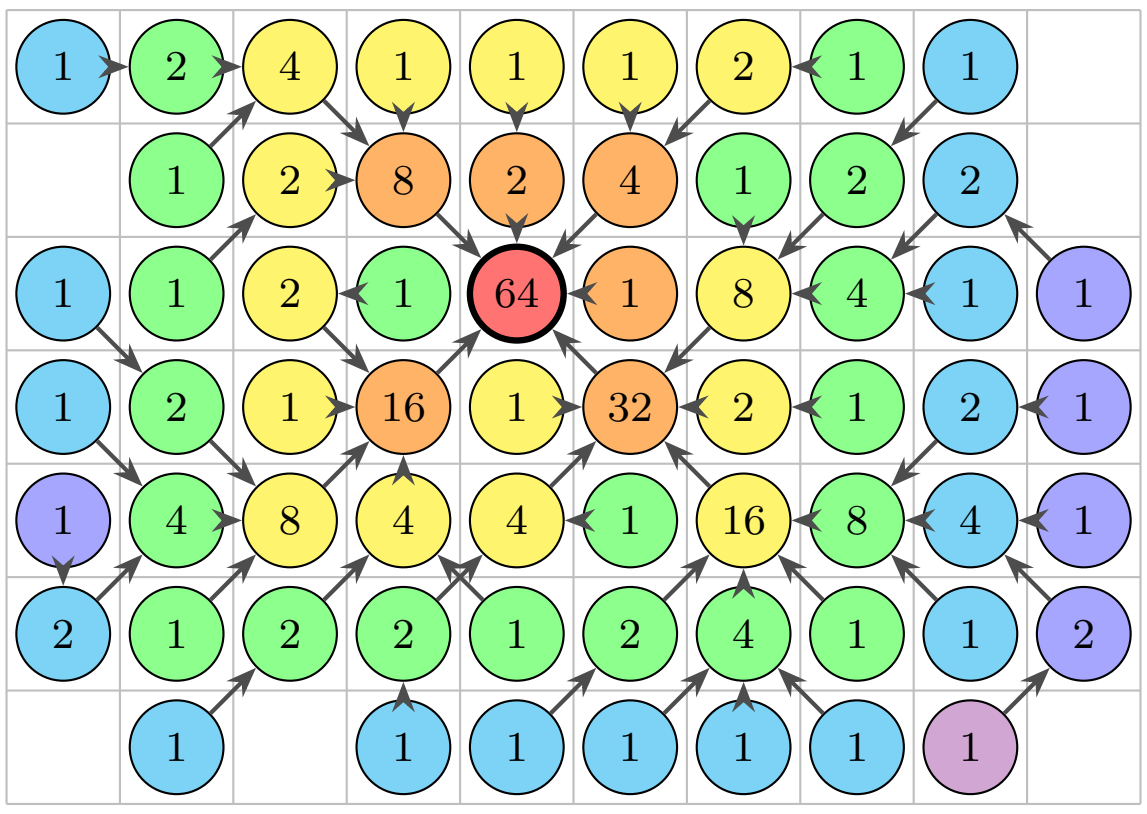

\centering
%
\caption{A stack of $64$ tokens on a strip of width $7$ (board $7\times13$, columns $2$ to $11$ shown), root on the third row; the root absorbs $1,2,4,8,16,32$.}
\label{fig:king-tree-w7_64}
\end{figure}

\begin{figure}[H]
\centering
%
\caption{A stack of $22$ tokens on a strip of width $3$ (Figure~\ref{fig:king-strips}).}
\label{fig:king-tree-band3}
\end{figure}

\begin{figure}[H]
\centering
%
\caption{A stack of $34$ tokens on a strip of width $4$ (Figure~\ref{fig:king-strips}).}
\label{fig:king-tree-band4}
\end{figure}

\begin{figure}[H]
\centering
%
\caption{A stack of $42$ tokens on a strip of width $5$ (Figure~\ref{fig:king-strips}).}
\label{fig:king-tree-band5}
\end{figure}

\begin{figure}[H]
\centering
%
\caption{The rectangle $1\times4$ gathered into one stack of $4$ tokens.}
\label{fig:king-tree-one1x4}
\end{figure}

\begin{figure}[H]
\centering
%
\caption{The rectangle $2\times2$ gathered into one stack of $4$ tokens.}
\label{fig:king-tree-one2x2}
\end{figure}

\begin{figure}[H]
\centering
%
\caption{The rectangle $2\times3$ gathered into one stack of $6$ tokens.}
\label{fig:king-tree-one2x3}
\end{figure}

\begin{figure}[H]
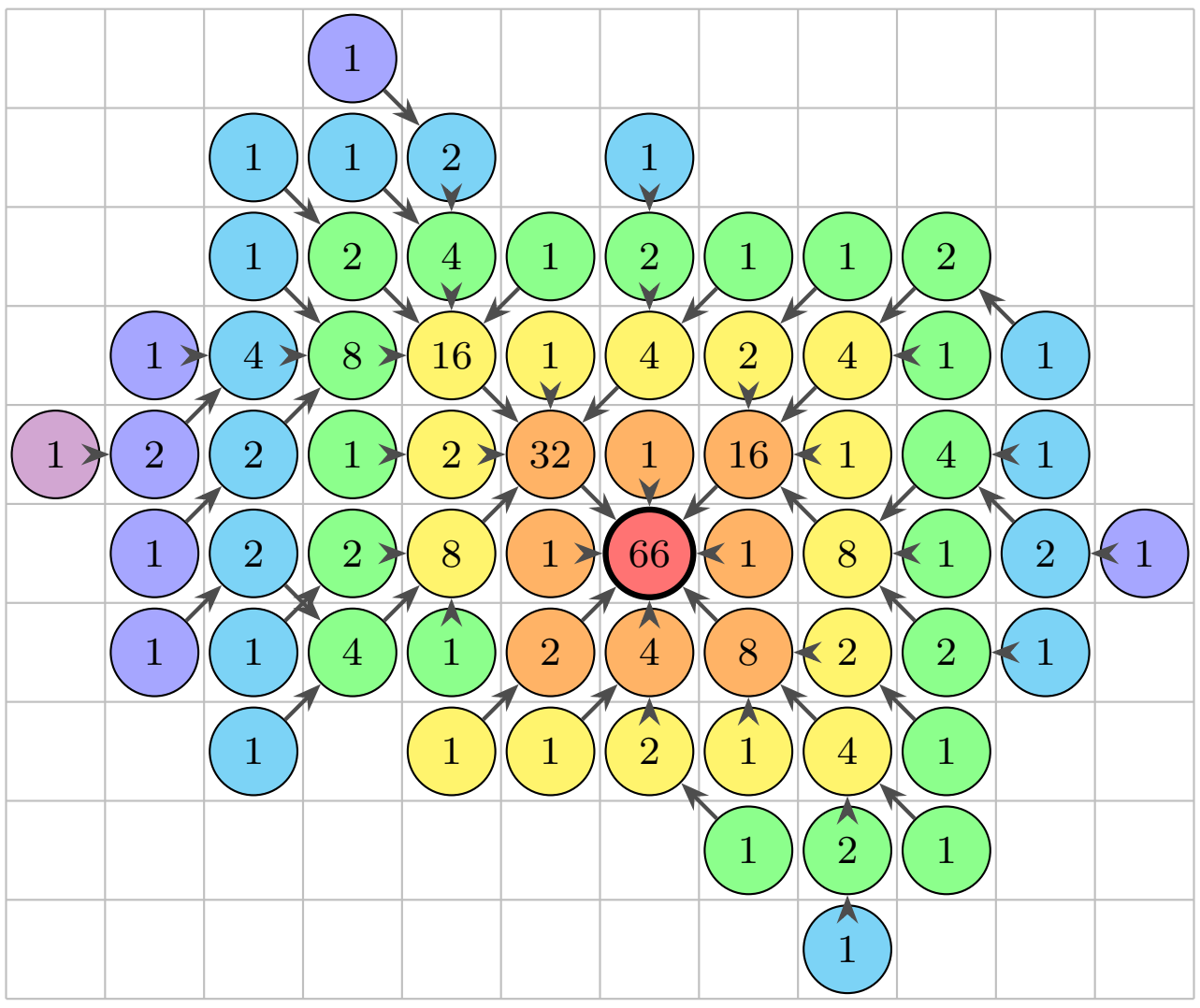

\centering
%
\caption{The stack $P$ of $66$ tokens that tiles the plane (Figure~\ref{fig:king-tiling}).}
\label{fig:king-tree-tile}
\end{figure}

\begin{figure}[H]
\centering
%
\caption{Two stacks ($65+16$) on $\cK_9$.}
\label{fig:king-tree-two9x9}
\end{figure}

\begin{figure}[H]
\centering
%
\caption{Two stacks ($60+30$) on the rectangle $9\times10$.}
\label{fig:king-tree-two9x10}
\end{figure}

\begin{figure}[H]
\centering
%
\caption{Two stacks ($50+49$) on the rectangle $9\times11$.}
\label{fig:king-tree-two9x11}
\end{figure}

\begin{figure}[H]
\centering
%
\caption{Two stacks ($62+55$) on the rectangle $9\times13$.}
\label{fig:king-tree-two9x13}
\end{figure}

\begin{figure}[H]
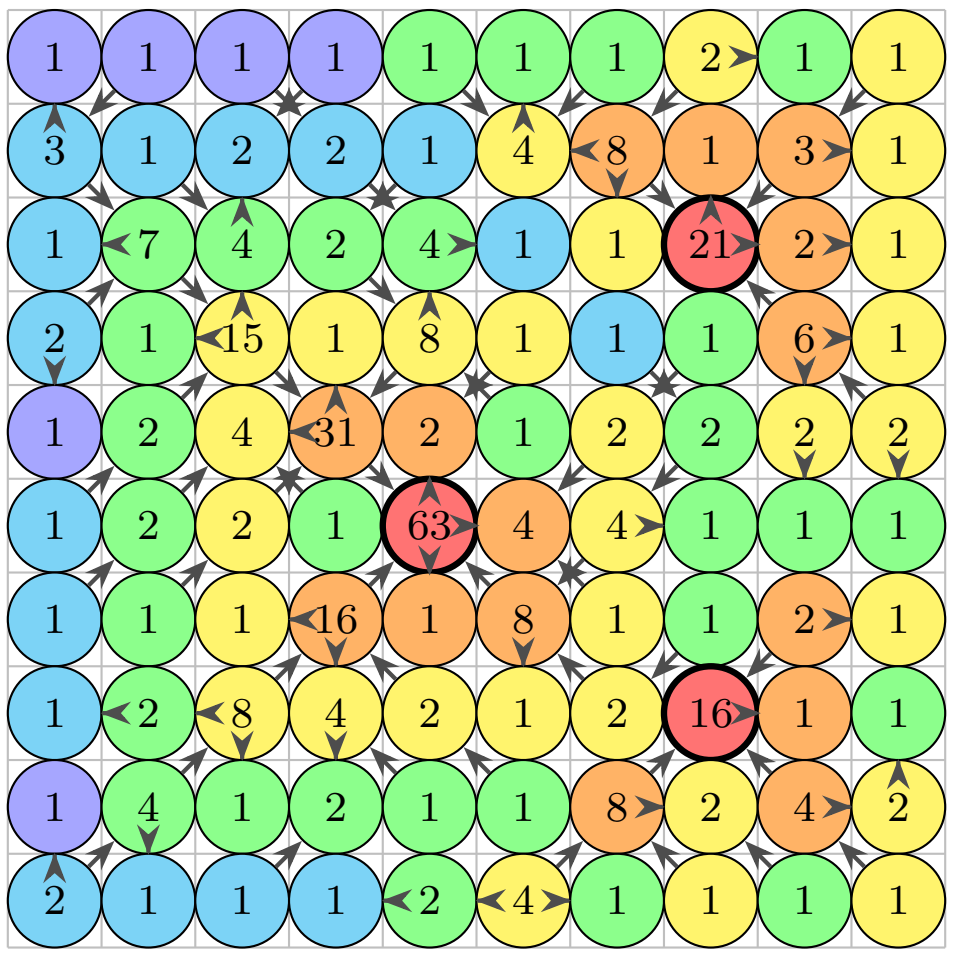

\centering
%
\caption{Three stacks ($63+21+16$) on $\cK_{10}$.}
\label{fig:king-tree-two10x10}
\end{figure}

\chapter{Constructions on the Cairo tiling}\label{app:cairo}

\section{The base drawings}

The following $43$ drawings, together with the small boards of Lemma~\ref{lem:cairo-small} and the stack of $24$ of Theorem~\ref{thm:cairo24}, give by successive cuts all the boards with sides between $9$ and $36$ used in the proof of Theorem~\ref{thm:cairo-large}. The number after each name is the number of stacks. Conventions of Figure~\ref{fig:cairo-small}.

\begin{center}\setlength{\parskip}{3mm}
\begin{tabular}[b]{@{}c@{}}\input{figures/cairo/fig_cairo_base_3_11}\\[-1pt]{\scriptsize $\cC_{3,11}$: 2}\end{tabular}
\hspace{4mm}\begin{tabular}[b]{@{}c@{}}\input{figures/cairo/fig_cairo_base_6_6x}\\[-1pt]{\scriptsize $\cC^{\times}_{6,6}$: 2}\end{tabular}
\hspace{4mm}\begin{tabular}[b]{@{}c@{}}\input{figures/cairo/fig_cairo_base_6_6o}\\[-1pt]{\scriptsize $\cC^{\circ}_{6,6}$: 2}\end{tabular}
\hspace{4mm}\begin{tabular}[b]{@{}c@{}}\input{figures/cairo/fig_cairo_base_5_9}\\[-1pt]{\scriptsize $\cC_{5,9}$: 2}\end{tabular}
\hspace{4mm}\begin{tabular}[b]{@{}c@{}}\input{figures/cairo/fig_cairo_base_7_7}\\[-1pt]{\scriptsize $\cC_{7,7}$: 3}\end{tabular}
\hspace{4mm}\begin{tabular}[b]{@{}c@{}}\input{figures/cairo/fig_cairo_base_3_17}\\[-1pt]{\scriptsize $\cC_{3,17}$: 3}\end{tabular}
\hspace{4mm}\begin{tabular}[b]{@{}c@{}}\input{figures/cairo/fig_cairo_base_7_8}\\[-1pt]{\scriptsize $\cC_{7,8}$: 3}\end{tabular}

\begin{tabular}[b]{@{}c@{}}\input{figures/cairo/fig_cairo_base_6_10x}\\[-1pt]{\scriptsize $\cC^{\times}_{6,10}$: 3}\end{tabular}
\hspace{4mm}\begin{tabular}[b]{@{}c@{}}\input{figures/cairo/fig_cairo_base_7_9}\\[-1pt]{\scriptsize $\cC_{7,9}$: 3}\end{tabular}
\hspace{4mm}\begin{tabular}[b]{@{}c@{}}\input{figures/cairo/fig_cairo_base_6_11}\\[-1pt]{\scriptsize $\cC_{6,11}$: 3}\end{tabular}
\hspace{4mm}\begin{tabular}[b]{@{}c@{}}\input{figures/cairo/fig_cairo_base_5_14}\\[-1pt]{\scriptsize $\cC_{5,14}$: 3}\end{tabular}
\hspace{4mm}\begin{tabular}[b]{@{}c@{}}\input{figures/cairo/fig_cairo_base_7_12}\\[-1pt]{\scriptsize $\cC_{7,12}$: 4}\end{tabular}
\hspace{4mm}\begin{tabular}[b]{@{}c@{}}\input{figures/cairo/fig_cairo_base_6_14x}\\[-1pt]{\scriptsize $\cC^{\times}_{6,14}$: 4}\end{tabular}
\hspace{4mm}\begin{tabular}[b]{@{}c@{}}\input{figures/cairo/fig_cairo_base_5_19}\\[-1pt]{\scriptsize $\cC_{5,19}$: 4}\end{tabular}

\begin{tabular}[b]{@{}c@{}}\input{figures/cairo/fig_cairo_base_7_15}\\[-1pt]{\scriptsize $\cC_{7,15}$: 5}\end{tabular}
\hspace{4mm}\begin{tabular}[b]{@{}c@{}}\input{figures/cairo/fig_cairo_base_6_18x}\\[-1pt]{\scriptsize $\cC^{\times}_{6,18}$: 5}\end{tabular}
\hspace{4mm}\begin{tabular}[b]{@{}c@{}}\input{figures/cairo/fig_cairo_base_8_14o}\\[-1pt]{\scriptsize $\cC^{\circ}_{8,14}$: 5}\end{tabular}
\hspace{4mm}\begin{tabular}[b]{@{}c@{}}\input{figures/cairo/fig_cairo_base_8_14x}\\[-1pt]{\scriptsize $\cC^{\times}_{8,14}$: 5}\end{tabular}
\hspace{4mm}\begin{tabular}[b]{@{}c@{}}\input{figures/cairo/fig_cairo_base_9_13}\\[-1pt]{\scriptsize $\cC_{9,13}$: 5}\end{tabular}
\hspace{4mm}\begin{tabular}[b]{@{}c@{}}\input{figures/cairo/fig_cairo_base_5_24}\\[-1pt]{\scriptsize $\cC_{5,24}$: 5}\end{tabular}

\begin{tabular}[b]{@{}c@{}}\input{figures/cairo/fig_cairo_base_11_13}\\[-1pt]{\scriptsize $\cC_{11,13}$: 6}\end{tabular}
\hspace{4mm}\begin{tabular}[b]{@{}c@{}}\input{figures/cairo/fig_cairo_base_9_16}\\[-1pt]{\scriptsize $\cC_{9,16}$: 6}\end{tabular}
\hspace{4mm}\begin{tabular}[b]{@{}c@{}}\input{figures/cairo/fig_cairo_base_7_22}\\[-1pt]{\scriptsize $\cC_{7,22}$: 7}\end{tabular}
\hspace{4mm}\begin{tabular}[b]{@{}c@{}}\input{figures/cairo/fig_cairo_base_10_16x}\\[-1pt]{\scriptsize $\cC^{\times}_{10,16}$: 7}\end{tabular}
\hspace{4mm}\begin{tabular}[b]{@{}c@{}}\input{figures/cairo/fig_cairo_base_8_20x}\\[-1pt]{\scriptsize $\cC^{\times}_{8,20}$: 7}\end{tabular}
\hspace{4mm}\begin{tabular}[b]{@{}c@{}}\input{figures/cairo/fig_cairo_base_11_15}\\[-1pt]{\scriptsize $\cC_{11,15}$: 7}\end{tabular}

\begin{tabular}[b]{@{}c@{}}\input{figures/cairo/fig_cairo_base_7_25}\\[-1pt]{\scriptsize $\cC_{7,25}$: 8}\end{tabular}
\hspace{4mm}\begin{tabular}[b]{@{}c@{}}\input{figures/cairo/fig_cairo_base_12_16x}\\[-1pt]{\scriptsize $\cC^{\times}_{12,16}$: 8}\end{tabular}
\hspace{4mm}\begin{tabular}[b]{@{}c@{}}\input{figures/cairo/fig_cairo_base_7_28}\\[-1pt]{\scriptsize $\cC_{7,28}$: 9}\end{tabular}
\hspace{4mm}\begin{tabular}[b]{@{}c@{}}\input{figures/cairo/fig_cairo_base_10_26x}\\[-1pt]{\scriptsize $\cC^{\times}_{10,26}$: 11}\end{tabular}
\hspace{4mm}\begin{tabular}[b]{@{}c@{}}\input{figures/cairo/fig_cairo_base_12_22x}\\[-1pt]{\scriptsize $\cC^{\times}_{12,22}$: 11}\end{tabular}

\begin{tabular}[b]{@{}c@{}}\input{figures/cairo/fig_cairo_base_12_28x}\\[-1pt]{\scriptsize $\cC^{\times}_{12,28}$: 14}\end{tabular}
\hspace{4mm}\begin{tabular}[b]{@{}c@{}}\input{figures/cairo/fig_cairo_base_17_21}\\[-1pt]{\scriptsize $\cC_{17,21}$: 15}\end{tabular}
\hspace{4mm}\begin{tabular}[b]{@{}c@{}}\input{figures/cairo/fig_cairo_base_10_36x}\\[-1pt]{\scriptsize $\cC^{\times}_{10,36}$: 15}\end{tabular}
\hspace{4mm}\begin{tabular}[b]{@{}c@{}}\input{figures/cairo/fig_cairo_base_18_20x}\\[-1pt]{\scriptsize $\cC^{\times}_{18,20}$: 15}\end{tabular}

\begin{tabular}[b]{@{}c@{}}\input{figures/cairo/fig_cairo_base_12_30x}\\[-1pt]{\scriptsize $\cC^{\times}_{12,30}$: 15}\end{tabular}
\hspace{4mm}\begin{tabular}[b]{@{}c@{}}\input{figures/cairo/fig_cairo_base_20_20x}\\[-1pt]{\scriptsize $\cC^{\times}_{20,20}$: 17}\end{tabular}

\begin{tabular}[b]{@{}c@{}}\input{figures/cairo/fig_cairo_base_14_36x}\\[-1pt]{\scriptsize $\cC^{\times}_{14,36}$: 21}\end{tabular}
\hspace{4mm}\begin{tabular}[b]{@{}c@{}}\input{figures/cairo/fig_cairo_base_18_28x}\\[-1pt]{\scriptsize $\cC^{\times}_{18,28}$: 21}\end{tabular}

\begin{tabular}[b]{@{}c@{}}\input{figures/cairo/fig_cairo_base_17_31}\\[-1pt]{\scriptsize $\cC_{17,31}$: 22}\end{tabular}
\hspace{4mm}\begin{tabular}[b]{@{}c@{}}\input{figures/cairo/fig_cairo_base_23_25}\\[-1pt]{\scriptsize $\cC_{23,25}$: 24}\end{tabular}

\begin{tabular}[b]{@{}c@{}}\input{figures/cairo/fig_cairo_base_20_30x}\\[-1pt]{\scriptsize $\cC^{\times}_{20,30}$: 25}\end{tabular}
\hspace{4mm}\begin{tabular}[b]{@{}c@{}}\input{figures/cairo/fig_cairo_base_23_27}\\[-1pt]{\scriptsize $\cC_{23,27}$: 26}\end{tabular}

\end{center}

\section{The seventeen ends of the strip of width seven}

Each end is placed after the start of Figure~\ref{fig:cairo7}, or after any number of repeated pieces, upside down if this number is odd. The length $n$ is that of the board without repeated piece, start included; the number of stacks is that of the end alone. For $n=9$ this gives four stacks, one more than the optimum, but the end is used for $n=26,43,\dots$

\begin{tabular}{@{}c@{}}\input{figures/cairo/fig_cairo_w7_end8}\\{\small $n=8$: 1 stack}\end{tabular}\hfill \begin{tabular}{@{}c@{}}\input{figures/cairo/fig_cairo_w7_end9}\\{\small $n=9$: 2 stacks}\end{tabular}\hfill \begin{tabular}{@{}c@{}}\input{figures/cairo/fig_cairo_w7_end10}\\{\small $n=10$: 2 stacks}\end{tabular}\hfill \begin{tabular}{@{}c@{}}\input{figures/cairo/fig_cairo_w7_end11}\\{\small $n=11$: 2 stacks}\end{tabular}\hfill \begin{tabular}{@{}c@{}}\input{figures/cairo/fig_cairo_w7_end13}\\{\small $n=13$: 3 stacks}\end{tabular}\par\smallskip
\begin{tabular}{@{}c@{}}\input{figures/cairo/fig_cairo_w7_end14}\\{\small $n=14$: 3 stacks}\end{tabular}\hfill \begin{tabular}{@{}c@{}}\input{figures/cairo/fig_cairo_w7_end15}\\{\small $n=15$: 3 stacks}\end{tabular}\hfill \begin{tabular}{@{}c@{}}\input{figures/cairo/fig_cairo_w7_end16}\\{\small $n=16$: 4 stacks}\end{tabular}\hfill \begin{tabular}{@{}c@{}}\input{figures/cairo/fig_cairo_w7_end17}\\{\small $n=17$: 4 stacks}\end{tabular}\par\smallskip
\begin{tabular}{@{}c@{}}\input{figures/cairo/fig_cairo_w7_end18}\\{\small $n=18$: 4 stacks}\end{tabular}\hfill \begin{tabular}{@{}c@{}}\input{figures/cairo/fig_cairo_w7_end19}\\{\small $n=19$: 4 stacks}\end{tabular}\hfill \begin{tabular}{@{}c@{}}\input{figures/cairo/fig_cairo_w7_end20}\\{\small $n=20$: 5 stacks}\end{tabular}\par\smallskip
\begin{tabular}{@{}c@{}}\input{figures/cairo/fig_cairo_w7_end21}\\{\small $n=21$: 5 stacks}\end{tabular}\hfill \begin{tabular}{@{}c@{}}\input{figures/cairo/fig_cairo_w7_end22}\\{\small $n=22$: 5 stacks}\end{tabular}\par\smallskip
\begin{tabular}{@{}c@{}}\input{figures/cairo/fig_cairo_w7_end23}\\{\small $n=23$: 6 stacks}\end{tabular}\hfill \begin{tabular}{@{}c@{}}\input{figures/cairo/fig_cairo_w7_end24}\\{\small $n=24$: 6 stacks}\end{tabular}\par\smallskip
\begin{tabular}{@{}c@{}}\input{figures/cairo/fig_cairo_w7_end29}\\{\small $n=29$: 7 stacks}\end{tabular}

\section{Weights for the board $\cC^{\times}_{10,12}$}

\begin{figure}[H]
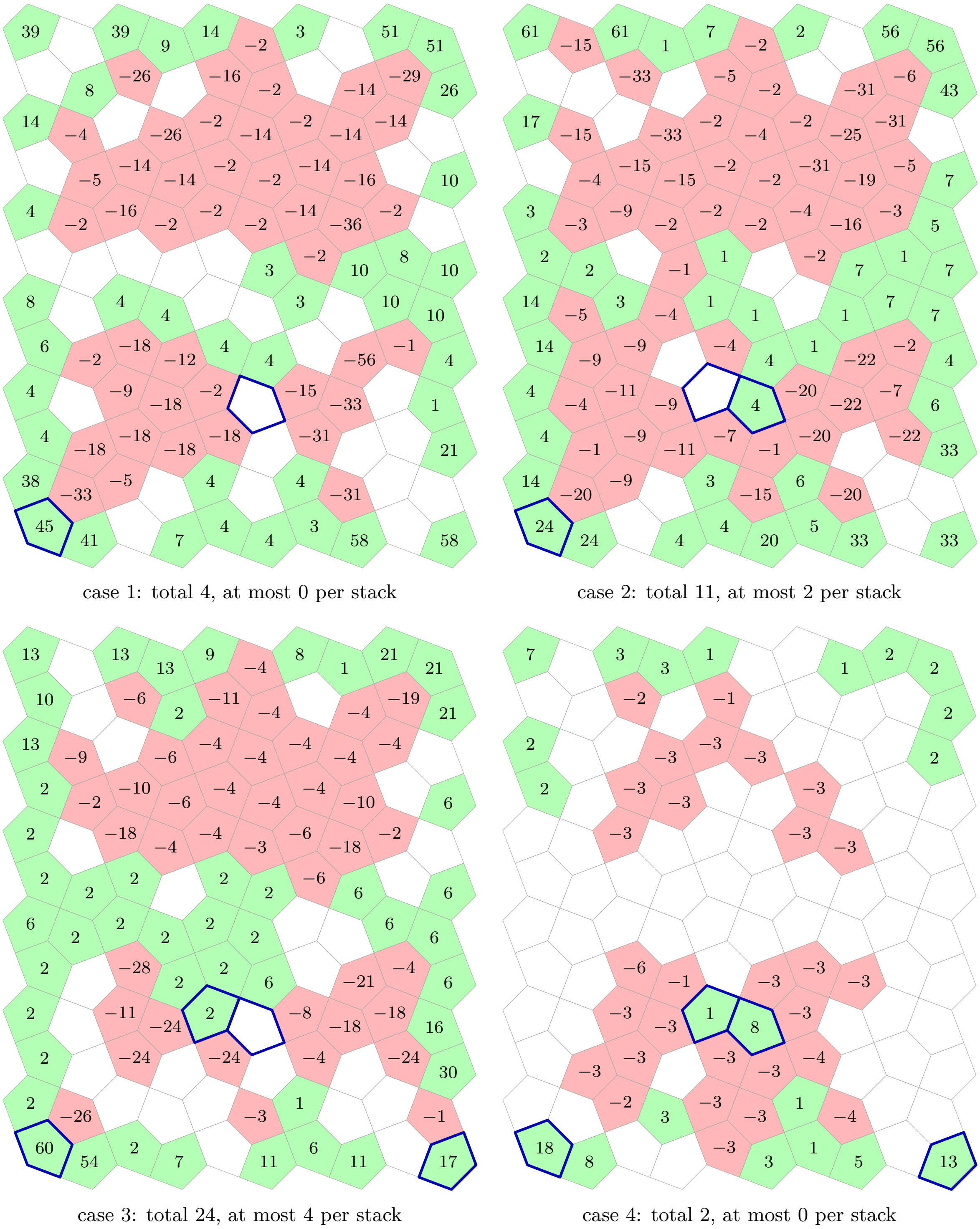

\centering
\begin{tabular}{@{}c@{\hspace{4mm}}c@{}}
\resizebox{0.47\textwidth}{!}{\input{figures/cairo/fig_cairo_weights_10_12_c1}}&\resizebox{0.47\textwidth}{!}{\input{figures/cairo/fig_cairo_weights_10_12_c2}}\\
{\footnotesize case $1$: total $4$, at most $0$ per stack}&{\footnotesize case $2$: total $11$, at most $2$ per stack}\\[3mm]
\resizebox{0.47\textwidth}{!}{\input{figures/cairo/fig_cairo_weights_10_12_c3}}&\resizebox{0.47\textwidth}{!}{\input{figures/cairo/fig_cairo_weights_10_12_c4}}\\
{\footnotesize case $3$: total $24$, at most $4$ per stack}&{\footnotesize case $4$: total $2$, at most $0$ per stack}
\end{tabular}
\caption{Weights for $\cC^{\times}_{10,12}$, in the four cases of the proof of Theorem~\ref{thm:cairo-large}. The cells that define the case are in blue.}
\label{fig:cairo-weights-10-12}
\end{figure}

\end{document}